\documentclass[letterpaper, 11pt,  reqno]{amsart}

\usepackage[margin=1.1in,marginparwidth=1.5cm, marginparsep=0.5cm]{geometry}

\usepackage{amsmath,amssymb,amscd,amsthm,amsxtra, esint, stmaryrd,mathtools, mathabx, enumerate}
\usepackage{nccmath} %
\usepackage{mathrsfs} 

\usepackage[implicit=true]{hyperref}

\usepackage{color}
\usepackage{graphicx} 
\usepackage[makeroom]{cancel}
\newcommand{\Old}[1]{}

\definecolor{purple}{rgb}{0.5,0,0.5}

\allowdisplaybreaks[2]

\definecolor{gr}{rgb}   {0.,   0.69,   0.23 }
\definecolor{bl}{rgb}   {0.,   0.5,   1. }
\definecolor{mg}{rgb}   {0.85,  0.,    0.85}
\definecolor{yl}{rgb}   {0.8,  0.7,   0.}
\definecolor{or}{rgb}  {0.7,0.2,0.2}

\newtheorem{theorem}{Theorem} [section]

\newtheorem{lemma}[theorem]{Lemma}
\newtheorem{proposition}[theorem]{Proposition}
\newtheorem{remark}[theorem]{Remark}

\newtheorem{definition}[theorem]{Definition}
\newtheorem{corollary}[theorem]{Corollary}

\DeclareMathOperator*{\supp}{supp}

\DeclareMathOperator{\Id}{Id}

\newcommand{\I}{\hspace{0.5mm}\text{I}\hspace{0.5mm}}

\newcommand{\noi}{\noindent}
\newcommand{\Z}{\mathbb{Z}}
\newcommand{\R}{\mathbb{R}}

\newcommand{\T}{\mathbb{T}}

\let\Re=\undefined\DeclareMathOperator*{\Re}{Re}
\let\Im=\undefined\DeclareMathOperator*{\Im}{Im}

\let\P= \undefined
\newcommand{\P}{\mathbf{P}}

\newcommand{\E}{\mathbb{E}}

\renewcommand{\L}{\mathcal{L}}

\def\norm#1{\|#1\|}

\newcommand{\al}{\alpha}
\newcommand{\be}{\beta}
\newcommand{\dl}{\delta}

\newcommand{\nb}{\nabla}

\newcommand{\Dl}{\Delta}
\newcommand{\eps}{\varepsilon}
\newcommand{\kk}{\kappa}
\newcommand{\g}{\gamma}
\newcommand{\G}{\Gamma}
\newcommand{\ld}{\lambda}
\newcommand{\Ld}{\Lambda}
\newcommand{\s}{\sigma}

\newcommand{\ft}{\widehat}

\newcommand{\wt}{\widetilde}
\newcommand{\cj}{\overline}
\newcommand{\dx}{\partial_x}
\newcommand{\dt}{\partial_t}

\newcommand{\embeds}{\hra}
\newcommand{\LRA}{\Longrightarrow}

\newcommand{\ta}{\theta}

\renewcommand{\l}{\ell}
\renewcommand{\o}{\omega}
\renewcommand{\O}{\Omega}

\newcommand{\les}{\lesssim}
\newcommand{\ges}{\gtrsim}

\newcommand{\jb}[1]
{\langle #1 \rangle}

\renewcommand{\b}{\be}
\newcommand{\ind}{\mathbf 1}

\newcommand{\M}{\mathcal{M}}

\newcommand{\N}{\mathbb{N}}

\newcommand{\NN}{\mathcal{N}}

\newcommand{\A}{\mathcal{A}}

\newcommand{\GG}{\mathcal{G}}

\newcommand{\J}{\mathcal{J}}

\newcommand{\EE}{\mathcal{E}}

\newcommand{\Hrho}{\mathaccent"7D\rho} %

\numberwithin{equation}{section}
\numberwithin{theorem}{section}

\newcommand{\HS}{\mathfrak{J}_{2}} %

\newcommand{\PP}{\mathbb{P}}

\newcommand{\C}{\mathcal{C}}

\DeclareMathOperator{\Law}{Law}

\newcommand{\hra}{\hookrightarrow}

\newcommand{\V}{\mathcal{V}}
\newcommand{\W}{\mathcal{W}}
\newcommand{\U}{\mathcal{U}}

\newcommand{\dr}{\theta}
\newcommand{\Dr}{\Theta}

\newcommand{\Ha}{\mathbb{H}_a}

\newcommand{\CC}{\mathbb{C}}

\newcommand{\vp}{\varphi}

\newcommand{\TT}{\mathcal{T}}

\newcommand{\ef}{\mathfrak{e}}
\newcommand{\wick}{\mathscr{W}}

\newcommand{\Cf}{\mathfrak{C}}
\newcommand{\tr}{\text{tr}\,}
\newcommand{\vk}{\varkappa}

\begin{document}
\baselineskip = 14pt

\title[Soliton condensation Part I]
{Soliton condensation for focusing NLS. \\
Part I: Large scales and new invariant states on the torus}

\author[J.~Forlano, T.~Oh, M.~Okamoto, and L.~Tolomeo]
{Justin Forlano, Tadahiro Oh, Mamoru Okamoto, and Leonardo Tolomeo}

\address{Justin Forlano,
School of Mathematics, Monash University, VIC 3800, Australia}

\email{justin.forlano@monash.edu}

\address{
Tadahiro Oh\\ School of Mathematics, \\ 
The University of Edinburgh\\
 and The Maxwell
Institute for the Mathematical Sciences\\
James Clerk Maxwell Building\\
The King's Buildings \\
Peter Guthrie Tait Road \\Edinburgh \\EH9 3FD \\United Kingdom \\
and School of Mathematics
and Statistics \\
Beijing Institute of Technology \\
Beijing 100081 \\
China}

\email{hiro.oh@ed.ac.uk}

\address{
Mamoru Okamoto\\
Department of Mathematics \\ 
Graduate School of Advanced Science and Engineering \\
Hiroshima University \\
1-3-1 Kagamiyama \\
Higashi-Hiroshima, 739-8526 \\
Japan}
\email{okamoto@math.sci.osaka-u.ac.jp}

\address{
Leonardo Tolomeo\\ 
School of Mathematics\\
The University of Edinburgh\\
and The Maxwell Institute for the Mathematical Sciences\\
James Clerk Maxwell Building\\
The King's Buildings\\
Peter Guthrie Tait Road\\
Edinburgh\\ 
EH9 3FD\\
 United Kingdom}

\email{l.tolomeo@ed.ac.uk}



\begin{abstract}

We study the Gibbs measures of the one-dimensional focusing cubic nonlinear Schr\"odinger equation and of the focusing modified Korteweg--de Vries equation on a torus of length $L\to\infty$, with a cut-off on the mass, at the critical scaling of the parameters. After rescaling to the unit torus, this amounts to the high-temperature limit $\beta\to0$ of the measures
$$\rho_{\beta,\sigma,K}(u)\sim\exp\Big(\sigma\beta\int|u|^4-\frac\beta2\int|\partial_xu|^2-\frac12\int|u|^2\Big)\mathbf 1_{\{\int|u|^2\le K\beta^{-1/2}\}}.$$
We show that these measures undergo a phase transition at an explicit threshold $\sigma_*(K)$. For $\sigma<\sigma_*(K)$, they converge to a white noise. For $\sigma>\sigma_*(K)$, a positive fraction of the mass condenses into a soliton, and the measures converge to the sum of a white noise of smaller variance and an independent Dirac delta, uniformly distributed in position and phase. We also obtain the asymptotics of the partition function in both regimes.

This gives a statistical counterpart of the soliton resolution conjecture, and the limits provide a new class of candidate invariant states for the cubic NLS on the torus. The small-scale behaviour of the same measures is studied in Part II.
\end{abstract}

\date{\today}

\maketitle

\tableofcontents

\section{Introduction}

In this paper and in its companion paper \cite{FHT}, we study the equilibrium statistical mechanics of the one-dimensional focusing nonlinear Schr\"odinger equation 
\begin{equation} \tag{NLS} \label{NLS}
 i \partial_t u = \partial_x^2 u + p\s |u|^{p-2} u, 
\end{equation}
and of the generalised Korteweg--de Vries equation
\begin{equation} \tag{gKdV}\label{gKdV}
\partial_t u = \partial_x^3 u + p\s\partial_x(|u|^{p-2}u),
\end{equation}
at the scale in which both solitons and radiation are visible at equilibrium. More precisely, on a large domain $D$ of size $L \gg1$, that we fix as $D = L\T$ to be practical, we consider the (generalised) grand-canonical ensemble 
\begin{equation} \label{LRSmeasure}
 P_L \sim \exp\Big( \be_L \s \int_D |u|^p - \frac {\be_L} 2 \int_D |\partial_x u|^2 - \frac{\alpha_L}{2} \int_D |u|^2 \Big) \ind_{\{\int_D |u|^2 \le K\}}, 
\end{equation}
where the parameters $\be_L = \alpha_L = L$ are \emph{critical} (in terms of their dependency on $L$), 
and we perform two separate scalings of this measure as  $|D| \to \infty$, in order to study its large-scale behaviour and its small-scale behaviour respectively.\footnote{Here and in the following, we often omit $dx$ in the integrals, as well as the (formal) Lebesgue measure $du$ in the formal expressions for the measures, which are defined up to a normalisation constant.}

The large-scale behaviour is the object of study of this paper. More specifically, we perform the scaling 
$$ u \mapsto L\,u(L\,\cdot\,), $$
in such a way that in these variables the domain remains unchanged across the limit. Proceeding this way, the limit $L \to \infty$ corresponds to the limit $\be\to 0$ for the measure
\begin{equation}\label{mainMeasurep}
\rho_{\be,\s,K}(u) \sim \exp\Big(\s \be^{\frac{p-2}{2}}\int_{\T}|u|^p - \frac\be2 \int_\T |\partial_x u|^2 - \frac12 \int_\T |u|^2 \Big)\ind_{\{M(u)\leq K\be^{-\frac12}\}}.
\end{equation}
Here $\be = L^{-2}$, see Subsection~\ref{INTRO:SUBSEC:scaling}, and $M(u):=\int|u|^2dx$. However, we prefer to work with the parameter $\be \to 0$, since when $p=4$, this corresponds exactly to the high-temperature limit of the grand-canonical ensemble for \eqref{NLS} on the torus. 

In the companion paper \cite{FHT}, {we perform instead the dilation $ u \mapsto L^{\frac12} u$, leading to} the measure 
\begin{equation} \label{companionMeasure}
\rho_{L,p,\s}(u) \sim \exp\Big(\s L^{1 - \frac{p}{2}}\int_{L\T}|u|^p - \frac12 \int_{L\T} |\partial_x u|^2 - \frac12 \int_{L\T} |u|^2 \Big)\ind_{\{M(u)\leq KL\}}.
\end{equation}
We note that for fixed $L$, the measure \eqref{LRSmeasure} corresponds to the Gibbs measure introduced by Lebowitz, Rose, and Speer in their seminal paper \cite{LRS}. In the same paper, the authors performed a number of Monte Carlo simulations to explore possible phase transitions of the measure \eqref{LRSmeasure}, depending on the parameters $\be_L$ and $K$. These simulations were somewhat inconclusive, and sparked further interest in the study of these measures for various ranges of the parameters. The question turned out to be subtle, and for a long time there was no consensus on the answer. Further numerical simulations performed by Burlakov in their PhD thesis \cite{Burlakov} indicated the lack of a phase transition. Moreover, McKean \cite{McKean1996} proposed a proof of the fact that the thermodynamic limit does not exist, due to non-uniqueness of the limiting points. However, his proof contained an error.  Rider \cite{Rider} finally showed that the measure 
$$ \rho_L \sim \exp\Big(\s \int_{L\T}|u|^4 - \frac12 \int_{L\T} |\partial_x u|^2 - \frac{1}2 \int_{L\T} |u|^2 \Big)\ind_{\{M(u)\leq KL\}}$$
concentrates around the $0$-distribution in the limit $L \to \infty$. A similar result was proven by Chatterjee in \cite{Chatterjee14} for a discretisation of the microcanonical ensemble. However, these results fail to capture the simulations by Lebowitz, Rose and Speer, since they study a different region of the parameters, see \cite[Fig.~2]{LRS}. In the variables of that figure, Rider's regime corresponds to the limit $\log[(\beta N)^{-1}]\to -\infty$, which is far from the range of the simulations.

In \cite{TW}, the last author and Weber studied the measure 
$$ \rho_{L,\gamma} \sim \exp\Big(\s L^{-\gamma} \int_{L\T}|u|^4 - \frac12 \int_{L\T} |\partial_x u|^2 - \frac{1}2 \int_{L\T} |u|^2 \Big)\ind_{\{M(u)\leq KL\}},$$
where they showed that $\gamma = 1$ is critical. Namely, for $\g > 1$, as $L \to \infty$, the measure converges to the natural Ornstein--Uhlenbeck measure (under a natural constraint on $K$), while for $\g < 1$, the measure exhibits the same concentration as the one observed in Rider's result \cite{Rider}. 
Moreover, when $\gamma = 1$, the measure exhibits a phase transition: for $\s$ small, the limit is still the same Ornstein--Uhlenbeck measure, while for $\s$ large, the limit \emph{cannot} be the same measure. Note how for $\g = 1$, this measure coincides exactly with \eqref{companionMeasure}. 

While this settles the question posed by Lebowitz, Rose, and Speer, it poses several more questions, namely identifying the critical value of the parameter $\s_*(K)$ at which the phase transition occurs, and describing the limiting object when $\s > \s_*(K)$. This is exactly what we achieve in this paper and its companion \cite{FHT}.

\subsection{Soliton resolution and concentration of the measure}
\label{INTRO:SUBSEC:NLS}

Before describing our main result, it is helpful to discuss the \emph{soliton resolution conjecture} in the setting of the focusing nonlinear Schr\"odinger equation on the real line,
\begin{align}
\begin{cases}
i\dt u+\dx^2u+|u|^{p-2}u=0,\\
u|_{t=0}=u_0,
\end{cases}
\label{INTRO:NLS}
\end{align}
where $p>2$ and $u:\R\times \R\to\CC$. This equation has two natural families of solutions.
\begin{itemize}
\item When $u$ is small, then approximately $i\dt u+\dx^2u = 0$. In turn linear solutions satisfy the dispersive estimate $\|u(t)\|_{L^\infty} \les t^{-\frac12}$. Therefore, if $S(t) u_0$ is a linear solution, then it is also an approximate solution of \eqref{INTRO:NLS}, and so there should be a solution $u$ such that 
$$ \lim_{t \to \infty} u(t) - S(t) u_0 = 0 $$
in some suitable sense. These are called \emph{scattering solutions}. This is a very general phenomenon: for instance, when $p>4$, solutions with small and sufficiently localised initial data scatter, see \cite{CazenaveWeissler92} and the references therein. More generally, it is enough for the $L^\infty$ norm of the solution to decay fast enough as $t \to \infty$ for it to scatter, see \cite[Chapter~7]{Cazenave}.
\item Due to the focusing nature of the equation, there are travelling wave solutions of the form 
$$u(t,x) = e^{i(\omega t + \frac c2 x - \frac{c^2}{4}t)}Q(x - ct), $$
where $Q$ solves the elliptic equation 
$$\partial_x^2 Q - \omega Q + Q^{p-1} = 0.$$
These solutions are called \emph{solitons}. It is immediate to check that solitons are never scattering solutions, as soon as $Q \neq 0$. 
\end{itemize}
The \emph{soliton resolution conjecture} states, roughly speaking, that these two behaviours will describe every generic solution of \eqref{INTRO:NLS}. Slightly more precisely, but still informally, for every generic solution of \eqref{INTRO:NLS}, there should exist a linear solution $u_{\mathrm{rad}}(t)$, a family of non-interacting solitons $Q_1, \dotsc, Q_j, \dotsc$, together with a family of phases and centres $\ta_1(t), \dotsc, \ta_j(t), \dotsc$, $x_1(t), \dotsc, x_j(t), \dotsc$, such that
\begin{align}\label{SRC}
u(t)\approx u_{\textup{rad}}(t)+\sum_{j}e^{i\ta_j(t)}Q_{j}(\cdot-x_j(t))
\end{align}
as $t \to \infty$, 
where $u_{\textup{rad}}$ is a radiation term and the $Q_j$ are solitons travelling at different speeds. We note that this conjecture is not restricted to \eqref{INTRO:NLS}, but it is presumed to hold for a wide class of Hamiltonian PDEs, including \eqref{gKdV}, up to some caveats that do not alter the spirit of the conjecture. 
For instance, already in the case of \eqref{INTRO:NLS}, for $p \le 4$ the term $u_{\mathrm{rad}}(t)$ needs to be multiplied by a phase $e^{i\ta_0(t)}$ as well, leading to the notion of modified scattering \cite{HayashiNaumkin98, KatoPusateri11, IfrimTataru15, HPTV15}. Despite its generality, the conjecture has been proven only in very special situations, and only in situations where the family of soliton solutions is very well understood: for the Benjamin--Ono equation \cite{GGM26}, using its integrable structure, and, among non-integrable equations, for the energy-critical wave equation with radial data \cite{DKM13, DKMM22, JendrejLawrie23}, for the equivariant energy-critical wave maps \cite{DKMM22, JendrejLawrie25}, and for the equivariant self-dual Chern--Simons--Schr\"odinger equation \cite{KKO25}. Moreover, for the Calogero--Moser derivative NLS, soliton resolution has been proven in \cite{KimKwon24}. See \cite{Jendrej25} for a recent survey. We also refer to the results for the focusing cubic NLS \cite{BJM18}, the derivative NLS \cite{JLPS18}, and the modified Korteweg--de Vries equation \cite{ChenLiu21}, which show a weaker form of \eqref{SRC} on specific space-time regions, once again exploiting the completely integrable structure.

In this paper and in its companion \cite{FHT}, we follow a different approach, which adopts the point of view of Chatterjee \cite{Chatterjee14}. We know that the equation \eqref{NLS} is a Hamiltonian equation, with Hamiltonian given by 
$$E(u)=\frac12\int_D|\dx u|^2dx-\s\int_D|u|^pdx, $$
and the flow conserves the total mass, given by 
$$M(u)=\int_D|u|^2dx. $$
Therefore, it (formally) admits the family of invariant measures given by the formula in \eqref{LRSmeasure}, for every choice of the parameters $\be_L$, $\al_L$, and $K$. Therefore, if the soliton resolution conjecture holds for \eqref{NLS}, then it should manifest itself as a concentration of measure statement for the measure \eqref{LRSmeasure}, or equivalently for the measure \eqref{mainMeasurep}, of the same form as \eqref{SRC}.
This is already the case in the results by Chatterjee \cite{Chatterjee14} and Rider \cite{Rider}, where the triviality result is due to concentration around a single soliton. We also highlight the results by Seong and Sosoe \cite{SS24} and by Seong, Shen, and Sosoe \cite{SSS25} (for the sine--Gordon measure), who show that the corresponding Gibbs measures admit Gaussian fluctuations around the (multi-)soliton manifold. 
This already goes in the direction of the soliton resolution \eqref{SRC} for the measure, since the Gaussian measure is invariant for the linear flow. However, we remark that in these results, the Gaussian measure contains only a microscopic portion of the total mass, so it does not capture the radiation term in \eqref{SRC}.

\subsection{\texorpdfstring{Scaling of linear solutions and solitons}{Scaling of linear solutions and solitons}}
\label{INTRO:SUBSEC:scaling}

The discussion above leads us to the scaling in \eqref{LRSmeasure}, \eqref{mainMeasurep}, and \eqref{companionMeasure}. This also provides a heuristic explanation of why the regime $\g = 1$ in \cite{TW} (corresponding to \eqref{companionMeasure}) is \emph{critical}. 

Suppose that for large $L$, the parameters $\be_L$, $\al_L$ are such that the measure \eqref{LRSmeasure} exhibits a resolution analogous to \eqref{SRC} with at least a radiation term and at least a soliton term. Then, from the formula for the linear solution 
$$ S(t)u_0 = \frac{1}{\sqrt{4\pi i t}}\,e^{i\frac{x^2}{4t}} \ast u_0, $$
we see that $u_{\rm{rad}}$ is a wavepacket with typical size $\sim t^{-\frac12}$ and typical support of size $\sim t$. Since the measure \eqref{LRSmeasure} is invariant by translations in space, and $\| u_{\rm{rad}} \|_{L^2(L \T)}^2 \sim 1$ from our assumption on the radiation term, one must have that 
$$\E | u_{\rm{rad}}(x) |^2 \sim L^{-1}. $$ 
By comparison, this forces $L^{-1} \sim t^{-1}$, or $t \sim L$. Note that this is also coherent with the support of the wave-packet, which is an interval of size $t \sim L$. In particular, in order to obtain a non-trivial limit for the radiation term as $L \to \infty$, we must dilate the field $u$ by $L^\frac12$, i.e.\ consider the measure 
$$ (u \mapsto L^\frac12 u)_{\#} P_L \sim \exp\Big( (L^{-\frac p2}\be_L) \s \int_D |u|^p - \frac {L^{-1}\be_L} 2 \int_D |\partial_x u|^2 - \frac{L^{-1}\alpha_L}{2} \int_D |u|^2 \Big) \ind_{\{L^{-1}\int_D |u|^2 \le K\}}. $$
Moreover, if we want this object to have a non-trivial limit as $L \to \infty$ when $\s = 0$ (in the linear setting), this forces $\be_L \sim \alpha_L \sim L$. After the concrete choice $\be_L = \al_L = L$, this leads immediately to the measure \eqref{companionMeasure}. 

We now move this back to the unit torus. For a function $v$ on $L\T$, we define the function $\Ld_Lv$ on $\T$ by
\begin{align}
\Ld_Lv(x)=L^{\frac12}v(Lx). \label{INTRO:Lambda}
\end{align}
Then, we have
\begin{align*}
 \int_{\T} |\Ld_Lv|^2dx&=\int_{L\T}|v|^2dy,\\
 \int_{\T}|\dx\Ld_Lv|^2dx&=L^2 \int_{L\T}|\partial_yv|^2dy,\\
  \s\int_{\T}|\Ld_Lv|^pdx&=\s L^{\frac p2-1}\int_{L\T}|v|^pdy.
\end{align*}
Hence, we have that the pushforward of the measure \eqref{companionMeasure} under $\Ld_L$ is the measure
\begin{align}
(\Ld_L)_\# \eqref{companionMeasure} \sim  \exp\Big( L^{1-\frac p2} L^{1-\frac p2} \s \int_\T |u|^p - \frac {L^{-2}} 2 \int_{\T} |\partial_x u|^2 - \frac{1}{2} \int_{\T} |u|^2 \Big) \ind_{\{\int_{\T} |u|^2 \le K L\}},
\label{INTRO:formalL}
\end{align}
which, after replacing $\be = L^{-2}$, is exactly the measure \eqref{mainMeasurep}. Moreover, if we track a soliton $L^\frac12 Q(x)$ via the map $\Lambda_L$, we obtain 
$$  \Lambda_L (L^\frac12 Q)(x) = L Q(L x) \to \Big(\int Q(x) dx\Big) \delta_0(x)$$
as a distribution. Therefore, a soliton resolution of the form \eqref{SRC} should manifest as a decomposition of the measure 
\begin{equation}\label{solitonDecompositionMeasure}
\rho_{\be,\s,K} \approx \Law\Big(U_{\rm{rad}} + \sum_{j} c_j e^{i\Theta_j} \delta_{Y_j}\Big), 
\end{equation}
 where $\Theta_j \in [0,2\pi]$, $Y_j \in \T$ are allowed to be random variables, and $\Law(U_{\rm{rad}})$ is invariant for the \emph{linear} flow. 
 
 \subsection{Main results}
\label{INTRO:SUBSEC:main}

\begin{figure}[ht]
\centering
\includegraphics[width=0.6\textwidth]{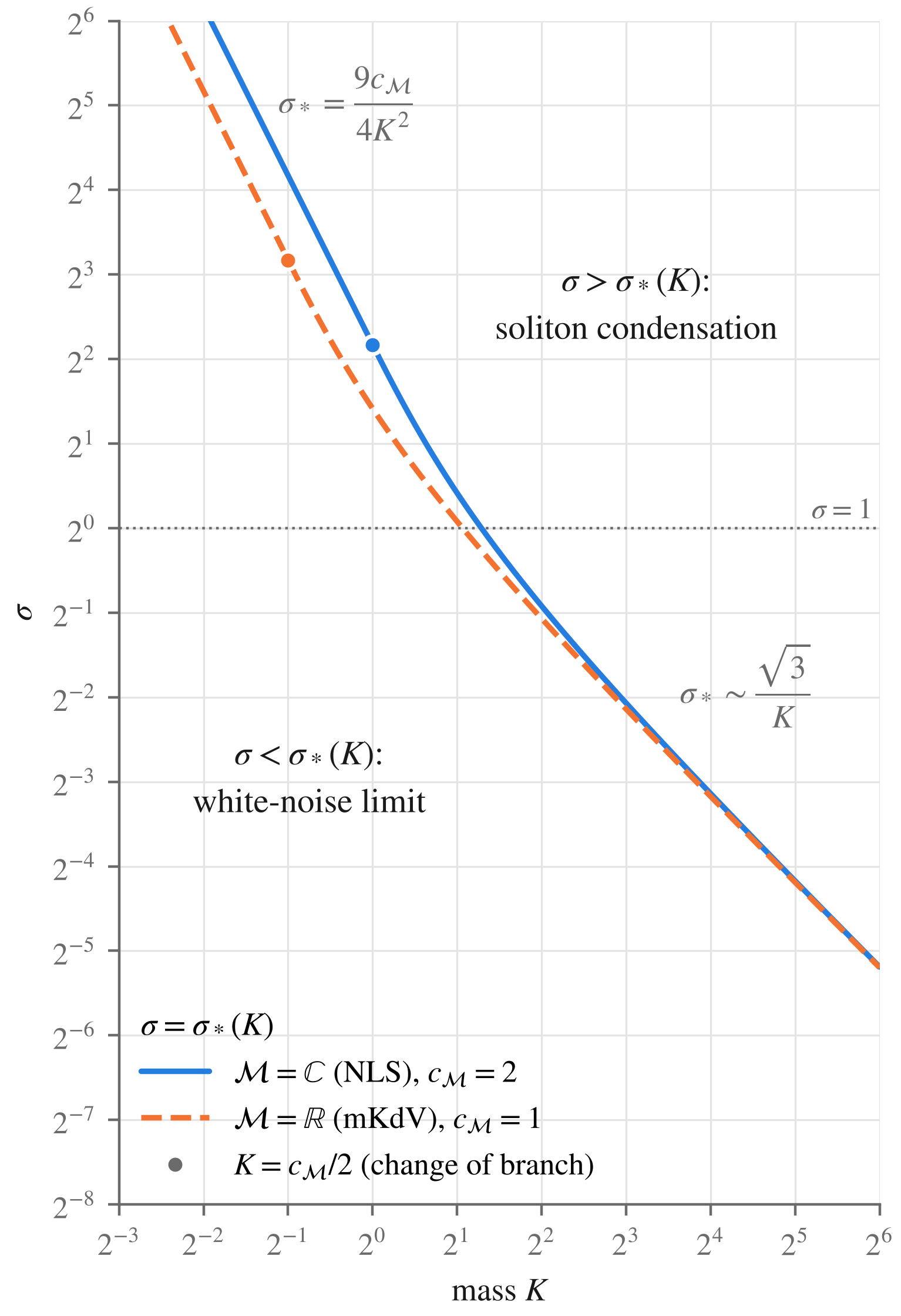}
\caption{The threshold $\s_*(K)$ in \eqref{INTRO:sstar}, for $\M=\CC$ (solid line) and $\M=\R$ (dashed line), in logarithmic scale on both axes. For $\s<\s_*(K)$, the measure $\rho_{\be,\s,K}$ converges to a white noise (Theorem~\ref{INTRO:THM:main}\,(i)), for $\s>\s_*(K)$, a soliton condenses on top of a different white noise (Theorem~\ref{INTRO:THM:main}\,(ii)). The dots mark the points $K=\frac{c_{\M}}{2}$, at which the formula \eqref{INTRO:sstar} changes.}\label{FIG:sstar}
\end{figure}

We are now ready to present the main results of this paper and of the companion paper \cite{FHT}. 
For convenience of notation, we define the constant 
\begin{align*}
c_{\M}=
\begin{cases}
1 & \text{if }\M=\R,\\
2 & \text{if }\M=\CC.
\end{cases}
\end{align*}
Here, $\M=\CC$ in the complex-valued setting of \eqref{NLS}, and $\M=\R$ in the real-valued setting of \eqref{gKdV}, which, for $p=4$, is the focusing modified Korteweg--de Vries equation.
The main result of this paper is the following.
\newpage
\begin{theorem}\label{INTRO:THM:main}
Let $p = 4$ and $\M\in\{\R,\CC\}$. Let $K,\s > 0$, and consider the measure 
\begin{equation}\label{mainMeasure}
\rho_{\be,\s,K}(u) \sim \exp\Big(\s \be \int_{\T}|u|^4 - \frac\be2 \int_\T |\partial_x u|^2 - \frac12 \int_\T |u|^2 \Big)\ind_{\{M(u)\leq K\be^{-\frac12}\}}.
\end{equation}
This measure is rigorously defined in \eqref{Gibbs2} below, as a weighted Gaussian measure.
For $\ld>0$, let $\mu_{\ld}$ be the centred Gaussian measure on $\M$-valued distributions on $\T$ formally given by 
\begin{equation}
\mu_{\ld} \sim \exp\Big(-\ld \int_\T |u|^2\Big),
\end{equation}
i.e.\ the Gaussian measure with covariance $(2\ld)^{-1}\Id$.
There exists $\s_* = \s_*(K)$, given explicitly by \eqref{INTRO:sstar} below, such that the following holds: 
\begin{enumerate}[(i)]
\item 
If $0 < \s < \s_*$, then 
\begin{equation}
\rho_{\be,\s,K} \rightharpoonup 
\begin{cases}
\mu_{\frac{c_{\M}^2}{8K^2}} &  \text{ if } K \le \frac{c_{\M}}{2},\\
\mu_{\frac12} &  \text{ if } K \ge \frac{c_{\M}}{2}.
\end{cases}
\end{equation}
\item If $\s > \s_*$, let $x_1=x_1(\s,K):=\frac K2+\frac12\sqrt{K^2-\frac{2c_{\M}}{\s}}$, and let $Q_{x_1} \in H^1(\R)$ be the positive, even optimiser of
\begin{align*}
\sup_{\|v\|_{L^2(\R)}^2=x_1}\bigg\{\s\int_{\R}|v|^4dx-\frac12\int_{\R}|\dx v|^2dx-\frac12\int_{\R}|v|^2dx\bigg\}.
\end{align*}
Let 
\begin{align*}
U_{\mathrm{rad}} &\sim \mu_{\frac{c_{\M}^2}{8(K-x_1)^2}},\\
\Theta &\sim \begin{cases}
\mathrm{Unif}(\{0,\pi\}) & \text{ if } \M = \R, \\
\mathrm{Unif}([0,2\pi]) & \text{ if } \M = \CC,
\end{cases}\\
Y &\sim \mathrm{Unif}(\T)
\end{align*}
be independent random variables. Then
\begin{equation}
\rho_{\be,\s,K} \rightharpoonup \Law\Big( U_{\mathrm{rad}} + \Big(\int_\R Q_{x_1}(x) dx\Big)\, e^{i\Theta}\delta_Y\Big). \label{INTRO:limitlaw}
\end{equation}
\end{enumerate}
Here, all convergences are intended as weak convergence over the space of probability measures on distributions,
and $\s_*(K)$ is given by
\begin{align}
\s_*(K):=
\begin{cases}
\dfrac{9c_{\M}}{4K^2} & \text{if }0<K<\frac{c_{\M}}{2},\\[4mm]
\dfrac{2\big(c_{\M}+\sqrt{3K^2-3c_{\M}K+c_{\M}^2}\big)^2}{K^2\big(c_{\M}+2\sqrt{3K^2-3c_{\M}K+c_{\M}^2}\big)} & \text{if }K\geq\frac{c_{\M}}{2}.
\end{cases}
\label{INTRO:sstar}
\end{align}

\end{theorem}
See Figure~\ref{FIG:sstar} for a plot of $\s_*(K)$, and Subsection~\ref{SUBSEC:thresholds} for a detailed analysis of \eqref{INTRO:sstar} and the related thresholds. 

Informally, what Theorem \ref{INTRO:THM:main} shows is that, in the case $p=4$, not only do we have that the decomposition \eqref{solitonDecompositionMeasure} holds, but we give an explicit description of the joint law of the various random variables involved. Moreover, we also have precise asymptotics on the partition function of the measure $\rho_{\be,\s,K}$. 
This also fixes a mistake in \cite{OQV}, who incorrectly claimed that the partition function stays bounded for every value of $K > 0$.

\begin{theorem}[Partition function]\label{INTRO:THM:Z}
Let $p=4$, $\M\in\{\R,\CC\}$, and $\s,K>0$, and let $Z_{\be,\s,K}$ be the partition function of $\rho_{\be,\s,K}$, i.e.\ 
$$ Z_{\be,\s,K} = \int e^{\s\be\int_{\T}|u|^4dx}\,\ind_{\{M(u)\leq K\be^{-\frac12}\}}\,d\mu^{\M}_{\be}(u), $$
where $\mu^{\M}_{\be}$ is the centred Gaussian measure on $\M$-valued distributions on $\T$ formally given by $\mu^{\M}_{\be}\sim\exp\big(-\frac\be2\int_{\T}|\dx u|^2-\frac12\int_{\T}|u|^2\big)$.
\begin{enumerate}[(i)]
\item If $\s<\s_*(K)$ and $K<\frac{c_{\M}}{2}$, then
\begin{align}
\lim_{\be\to0}\be^{-\frac14}e^{\be^{-\frac12}\frac{(c_{\M}-2K)^2}{8K}}Z_{\be,\s,K}=\frac{4c_{\M}\sqrt{K}}{\sqrt{2\pi}\,\big(c_{\M}^2-4K^2\big)}\,e^{(1+\frac{2}{c_{\M}})\s K^2}. \label{INTRO:Zbelow}
\end{align}
\item If $\s<\s_*(K)$ and $K\ge \frac{c_{\M}}{2}$, then 
\begin{equation} \label{partitionFinite}
0<\liminf_{\be\to0}Z_{\be,\s,K}\leq\limsup_{\be \to 0} Z_{\be,\s,K}<\infty. 
\end{equation}
\item If $\s>\s_*(K)$, then
\begin{align}
\lim_{\be\to0}\be^{\frac12}\log Z_{\be,\s,K}=\sup_{0<x<K}\bigg[\frac{\s^2x^3}{6}-\frac x2-\frac{\big(c_{\M}-2(K-x)\big)_+^2}{8(K-x)}\bigg]. \label{INTRO:Zrate}
\end{align}
\end{enumerate}
\end{theorem}

In particular, Theorem \ref{INTRO:THM:main} (i) in the case $K > c_\M/2$ will follow {directly from \eqref{partitionFinite}}, see \cite{OQV} and Corollary~\ref{COR:belowlimit}. On the other hand, while \eqref{INTRO:Zbelow}  and \eqref{INTRO:Zrate} strongly suggest the remaining part of Theorem \ref{INTRO:THM:main}, the proof requires substantially more work, and it will be performed in Section~\ref{SEC:low} for (i), and in Sections~\ref{SEC:convabove0} and~\ref{SEC:convabove} for (ii) respectively. 

One might wonder why we restrict our attention to the case $p = 4$ in this paper, rather than studying the whole regime $2 < p < 6$. 
The main reason for this is that we can prove the precise result about the joint law of $U_{\mathrm{rad}}, \Theta$ and $Y$ only in this case, due to various complications in the analysis performed in Sections~\ref{SEC:convabove0} and~\ref{SEC:convabove}, see Subsection~\ref{INTRO:SUBSEC:strategy}.
A weaker result (where we do not characterise the joint law of $U_{\mathrm{rad}}, \Theta, Y$) can be proven using the same techniques that we develop in this paper. Moreover, a leading-order version of the decomposition \eqref{solitonDecompositionMeasure}, valid for every $2<p<6$, is one of the main results of \cite{FHT}, which we present here.

\begin{theorem}[{\cite[Theorem~1.3 and Theorem~1.6]{FHT}}]\label{INTRO:THM:FHT}
Let $2<p<6$, $\M\in\{\R,\CC\}$, $K>0$, and $\s>0$, and let $\rho_{L,p,\s}$ be the measure in \eqref{companionMeasure}, extended periodically to the whole of~$\R$. 

For any interval $I \subseteq \R$ symmetric around $0$, let $\mu_{\ld,I}$ be the centred Gaussian measure on $\M$-valued distributions on $I \subseteq \R$ formally given by 
\begin{equation}
\mu_{\ld,I} \sim \exp\Big(-\frac12 \int_I |\partial_x u|^2 -\ld \int_I |u|^2\Big),
\end{equation}
extended periodically to the whole of $\R$ (when $I \neq \R$).
Define, for $0<K\leq\frac{c_{\M}}{2}$,
\begin{align*}
\s_p(K) &:= \frac{1}{K^2} \cdot \frac{c_{\M}^{\frac{6-p}{2}}(p+2)^2}{2^{\frac{8-p}{2}}(6-p)^{\frac{6-p}{2}}(p-2)^{p-2}}\bigg(\frac{\sqrt{\pi}\,\Gamma\big(\frac{2}{p-2}\big)}{\Gamma\big(\frac{p+2}{2(p-2)}\big)}\bigg)^{\frac{p-2}{2}},
\end{align*}
and, for $K>\frac{c_{\M}}{2}$,
\begin{align*}
\s_p(K) &:= \frac{2^{p-5}\Big(4c_{\M}+\sqrt{(p+2)(6-p)(2K-c_{\M})^2+(p-2)^2c_{\M}^2}\Big)^2}{(6-p)^{\frac{6-p}{2}}\,K^2}\\
&\phantom{:=\ }\times\bigg(\frac{\sqrt{\pi}\,\Gamma\big(\frac{2}{p-2}\big)}{(p-2)\,\Gamma\big(\frac{p+2}{2(p-2)}\big)\Big((p-2)c_{\M}+\sqrt{(p+2)(6-p)(2K-c_{\M})^2+(p-2)^2c_{\M}^2}\Big)}\bigg)^{\frac{p-2}{2}},
\end{align*}
where $\Gamma$ is the Gamma function. Note that $\s_4(K)=\s_*(K)$ in \eqref{INTRO:sstar}.
\begin{enumerate}[(i)]
\item If $0 < \s < \s_p(K)$, then there exist random variables $\wt X_L \sim \rho_{L,p,\s}$ and $X_L \sim \mu_{\ld,[-\frac L2,\frac L2]}$, with $\ld=\max\big\{\frac12,\frac{c_{\M}^2}{8K^2}\big\}$, defined on a common probability space, such that 
$$ \mathbb{P} \Big( \| \wt X_L - X_L \|_{H^1(L\T)}^2 > \dl L \Big) \to 0\qquad\text{as }L\to\infty,$$
for every $\dl>0$.
\item If $\s>\s_p(K)$, let $\bar x=\bar x(\s,K)\in\big(0,\frac{c_{\M}}{2}\big)$ be the unique maximiser on $(0,K]$ of
$$ \mathscr{F}_\s(x):=A_p\s^{\frac{4}{6-p}}(K-x)^{\frac{p+2}{6-p}}-\frac{K-x}{2}-\frac{(c_{\M}-2x)^2}{8x}, $$
where
\begin{align*}
A_p&:=\sup_{\|v\|_{L^2(\R)}=1}\Big\{\int_{\R}|v|^pdx-\frac12\int_{\R}|\dx v|^2dx\Big\}\\
&=\frac{2(6-p)}{(p+2)(p-2)^2}\bigg(\frac{(p-2)^2}{2}\bigg(\frac{\Gamma\big(\frac{p+2}{2(p-2)}\big)}{\sqrt{\pi}\,\Gamma\big(\frac{2}{p-2}\big)}\bigg)^{\frac{p-2}{2}}\bigg)^{\frac{4}{6-p}}
\end{align*}
(see \cite{Weinstein, DELL14}),
and let $Q$ be the unique positive, even minimiser of 
$$ \inf_{\|v\|_{L^2(\R)}^2=K-\bar x}\bigg\{\frac12\int_{\R}|\dx v|^2dx-\s\int_{\R}|v|^pdx\bigg\}. $$
Then there exist random variables $\wt X_L \sim \rho_{L,p,\s}$, $X_L \sim \mu_{\frac{c_{\M}^2}{8\bar x^2},[-\frac L2,\frac L2]}$, $\Theta_L \in [0,2\pi]$ (with $\Theta_L\in\{0,\pi\}$ if $\M=\R$) and $Y_L \in [-\frac L2,\frac L2]$, defined on a common probability space, such that 
$$ \mathbb{P} \Big( \| \wt X_L - X_L - L^\frac12 e^{i\Theta_L} Q(\cdot - Y_L) \|_{H^1(L\T)}^2 > \dl L \Big) \to 0\qquad\text{as }L\to\infty,$$
for every $\dl > 0$. 
\end{enumerate}
\end{theorem}

By the computations in Subsection~\ref{INTRO:SUBSEC:scaling}, Theorem~\ref{INTRO:THM:FHT} describes the measure $\rho_{\be,\s,K}$ in \eqref{mainMeasurep}, namely the pushforward of $\rho_{L,p,\s}$ under the map $\Ld_L$ in \eqref{INTRO:Lambda} (with $\be=L^{-2}$), at leading order, for every $2<p<6$. More specifically, when $\s<\s_p(K)$, it converges suitably to the Gaussian measure $\mu_{\max\{\frac12,\frac{c_{\M}^2}{8K^2}\}}$, and, when $\s>\s_p(K)$, to 
$$ \Law\Big( U_{\mathrm{rad}} + \int_\R Q(x) dx\, e^{i\Theta}\delta_Y\Big),$$ where 
$$U_{\mathrm{rad}}\sim\mu_{\frac{c_{\M}^2}{8\bar x^2}},$$ 
and $\bar x$ and $Q$ are as in Theorem~\ref{INTRO:THM:FHT}\,(ii) (when $p=4$, $\bar x=K-x_1$ and $Q=Q_{x_1}$). However, this convergence is strictly weaker than the standard weak convergence, and more importantly, Theorem~\ref{INTRO:THM:FHT} does not determine the joint law of $(U_{\mathrm{rad}}, \Theta, Y)$. We also want to remark here that the main goal of the companion paper \cite{FHT} is not to extend the result to $2 < p < 6$, but it is instead to study the small scale behaviour of the limiting measure, and more specifically, 
the short-range correlation structure of the Gaussian radiation term given by $\mu_{\lambda,\R}$. 

We also wish to stress that in order to give a precise meaning to the expansion \eqref{SRC}, the ``correct'' scaling to study the radiation term is the one in \cite{FHT}, while in this paper we work at an ``intermediate'' scale, which allows us to study the interaction between the soliton term and the radiation background.

\begin{remark}[A new class of invariant states for cubic NLS]\rm\label{INTRO:REM:dynamics}
The result of Theorem \ref{INTRO:THM:main}\,(ii) implies that the measure in \eqref{INTRO:limitlaw}, which we can suggestively denote by
$$ \mu_{\frac{1}{2(K-x_1)^2}} \Asterisk \frac{1}{2\pi}\int_{\T}\int_0^{2\pi} \dl_{\big(e^{i\ta} \int_\R Q_{x_1}(x) dx\big) \dl_y} d\ta dy,$$
is the limit of invariant measures for the cubic \eqref{NLS} on the torus, 
$$ i\partial_t u = \partial_x^2 u + 4\s |u|^2u. $$
This formally implies that, for an initial datum of the form $u_0=\xi_0+ce^{i\ta_0}\dl_{y_0}$, with $\xi_0$ a white noise, the solution should take the form $u(t)=\xi_t+ce^{i\ta(t)}\dl_{y(t)}$, with $\xi_t$ again a white noise. A byproduct of the soliton resolution \eqref{SRC}, when read at this statistical equilibrium, would imply the invariance of this measure under the flow of the equation. 
 
However, making sense of such dynamics is a challenging problem. Already without the white-noise term, the Dirac delta is a scaling-critical initial datum for the cubic NLS. Several results treat the cubic NLS with Dirac delta initial data \cite{KPV01, BanicaVega12, dlHV14, BanicaVega20, BravinVega22} (see also the survey \cite{BanicaVega24}), but they go in a very different direction, as the solution immediately disperses, instead of keeping its shape. 
On $\R$, the solutions with initial data given by sums of Dirac deltas constructed in \cite{BanicaVega20} are smooth for $t>0$, and display a Talbot effect. The initial datum $\dl_0$ on the torus $\T$ corresponds to the initial datum $\sum_{k\in\Z}\dl_k$ on $\R$, with a Dirac delta at every point of the integer lattice. In this case, a candidate solution was proposed in \cite{dlHV14} (see also \cite{BravinVega22}). However, such a solution does not keep the shape of a single delta: for almost every time, it is a distribution of higher regularity, namely it belongs to $C^{-\frac12-\eps}(\T)$ for every $\eps>0$ (see \cite{CET15}). Moreover, the initial value problem is ill-posed \cite{KPV01}.
On the other hand, even when the $\delta$ term is suppressed, the equation with white noise data is \emph{critical} also from the probabilistic point of view of \cite{DNY}, which prevents one from obtaining a solution theory with the existing techniques. 
\end{remark}

\subsection{Soliton condensation and soliton rain in lasers}
\label{INTRO:SUBSEC:lasers}

Unbeknownst to the authors when they started the project, the phenomenon of \emph{soliton condensation} on top of a noisy background had already been observed in the physical literature, and more specifically in the context of explaining why lasers transition from producing continuous light to very short pulses. 

This study emerges from an apparently ``well-known'' phenomenon, that lasers, when turned on, usually produce ``ordinary'' continuous light rather than pulses, and they start producing pulses as the energy of the system increases.
While we could not locate the original source for this claim, which we read in \cite{GordonVSF03}, it seems that similar phenomena have already been observed in the '60s, see for instance \cite{Crowell65, WilbrandtWeber75, KaufmannMarowsky76, HausIppen91, KBS91}.

In \cite{GordonFischer03, GatGordonFischer05}, Gordon and Fischer, and Gat, Gordon and Fischer, studied the very measure \eqref{mainMeasure}, or more precisely its variant with fixed mass, as the invariant measure of the noisy equation which models these lasers, in order to provide an explanation for this phenomenon. 
Indeed, first for a coarse-grained version of this measure \cite{GatGordonFischer04}, and then for the measure itself \cite{GatGordonFischer05}, they showed that in the ``strong noise'' regime, the emissions are roughly uniform, while in the ``weak noise'' regime, a positive fraction of the total power concentrates in a single pulse, with a heuristic (mean-field) argument.
Up to a matching of the parameters, this corresponds exactly to the transition observed in Theorem~\ref{INTRO:THM:main}. We also refer to \cite{GordonFischer02, GordonFischer03, Katz06, Weill07} for more results along these directions. 

Following the original observations, more experiments have been performed in order to measure this phenomenon. In \cite{ChouliGrelu10}, the authors directly measured this in a fibre laser. More precisely, they observed that as they increase the energy of the system, the system moves from a noisy state to a state with \emph{less} noise, but with a strong concentration around a single localised structure, see \cite[Figure~2]{ChouliGrelu10}. 

What is interesting is the intermediate regime: in this setting, the experiments observe a ``soliton rain'', in which small solitons form near the soliton condensate, with which they eventually merge. See \cite{ChouliGrelu09, Niang14, Sulimany18, Guo23} (see also \cite{GordonVSF03, Vodonos04} for experiments in which the noise level is varied directly) for more experimental results in this direction.

While the experimental results match Theorem~\ref{INTRO:THM:main}\,(i) and (ii) for low and high energy respectively, the techniques of this paper are not suitable to identify and describe the ``soliton rain'' regime. We believe that this would require a much more precise analysis of the fluctuations around the tail of the main soliton as $\be \to 0$. 
However, from a mathematical point of view, we want to stress that the soliton rain is probably the factor that makes the arguments of this paper so delicate. More specifically, if this mechanism is confirmed, it implies that the error terms in the convergence of Theorem~\ref{INTRO:THM:main} have the same leading order as the main terms, up to an $o(1)$ prefactor. 
From a more technical point of view, the soliton rain should be contained in the terms $W_{\be,\dl^{\frac12}}-W_{\be,\dl}$ in the decomposition of Remark~\ref{RMK:3decomp}, for suitable values of $\dl$. This is why the proof of Proposition~\ref{PROP:Upper} requires a pigeonholing argument in $\dl$, which guarantees that at least one of the soliton sizes is not represented. As a consequence, even a fully quantitative version of our arguments would give \emph{at best} a logarithmic rate of convergence in Theorem~\ref{INTRO:THM:main}.

\subsection{Heuristic and strategy of the proof}
\label{INTRO:SUBSEC:strategy}

We now attempt to describe the main heuristics behind the results of Theorems~\ref{INTRO:THM:Z} and~\ref{INTRO:THM:main}, and the main ideas of the proof. For concreteness, we focus on the complex case.

\subsubsection{A variational formula for the measure}
We recall here that the soliton $Q_{x_1}$ can be defined as the minimiser of the energy 
$$ E(u) = \frac12 \int_\R |\dx u|^2-\s \int_\R |u|^4, $$
under the condition $M(u) = x_1$ fixed. This immediately suggests that in order to prove soliton condensation, it is convenient to have a variational characterisation of the measure \eqref{mainMeasure}. 

Fortunately, such a characterisation is available, and it is based on the Bou\'e--Dupuis formula \cite{BD, Z, Ust}, which was introduced in the study of Gibbs measures in constructive quantum field theory by Barashkov and Gubinelli \cite{BG}. 
This has since been used to study focusing Gibbs measures with extreme success, see, for instance, \cite{OOT, OST2, TW}. 
We present the actual formula in Lemma~\ref{LEM:var3}, but for the purpose of this heuristic, we can \emph{pretend} that 
\begin{equation}\label{variationalFalse}
 \log Z_{\be,\s,K} = \sup_{V_\be} \E\Big[ \s\be\int_\T |Y_\be+V_\be|^4 \ind_{M(Y_\be + V_\be) \le K \be^{-\frac12}}- \frac\be2 \int_\T |\partial_x V_\be|^2 - \frac12\int_\T |V_\be|^2  \Big],  
\end{equation}
where $V_\be$ is taken in an appropriate space of random variables, and $Y_\be$ is a Gaussian random variable such that $\Law(Y_\be)=\mu_\be \sim\exp\big(-\frac\be2\int_{\T}|\dx u|^2-\frac12\int_{\T}|u|^2\big)$.
Moreover, if $V_\be$ is an optimiser for \eqref{variationalFalse}, then $\rho_{\be,\s,K} = \Law(Y_\be + V_\be)$. It is not automatic that such optimisers exist, but if $V_\be$ is an $\eps$-almost-optimiser, it is still true that 
$$ \|\rho_{\be,\s,K} - \Law(Y_\be + V_\be)\|_{\rm{TV}} \les \eps^\frac12,$$
see Proposition~\ref{PROP:TV}. 

We observe that, if we ignore the terms involving $Y_\be$, the expression in \eqref{variationalFalse} only involves the energy and the mass of $V_\be$. Up to rescaling, this would force $V_\be$ to be a soliton. Moreover, if $V_\be$ is a soliton of the right size (as in Subsection~\ref{INTRO:SUBSEC:scaling}), then 
$$ \s\be\int_\T |V_\be|^4 \sim \frac\be2 \int_\T |\partial_x V_\be|^2 \sim \frac12\int_\T |V_\be|^2 \sim \be^{-\frac12},$$
while 
$$ \s\be\int_\T |Y_\be|^4 = O(1). $$
Therefore, in first approximation, we can write 
\begin{equation}\label{variationalFalse2}
 \log Z_{\be,\s,K} \approx \sup_{V_\be} \E\Big[ \s\be\int_\T |V_\be|^4 \ind_{M(Y_\be + V_\be) \le K \be^{-\frac12}}- \frac\be2 \int_\T |\partial_x V_\be|^2 - \frac12\int_\T |V_\be|^2  \Big],  
\end{equation}
and moreover almost optimisers for \eqref{variationalFalse2} are also almost optimisers for \eqref{variationalFalse}, with an error of size $o(\be^{-\frac12})$. However, this does not imply that $V_\be$ is close to a soliton (and indeed, the optimal $V_\be$ will never be close to a soliton), due to the leftover interaction $M(Y_\be + V_\be) \le K \be^{-\frac12}$.

\subsubsection{Concentration compactness for $V_\be$}
Observing the expression \eqref{variationalFalse2}, we see that the part 
$$\s\be\int_\T |V_\be|^4 - \frac\be2 \int_\T |\partial_x V_\be|^2 - \frac12\int_\T |V_\be|^2$$
is optimised by a very concentrated profile, while the condition 
$$ M(Y_\be + V_\be) \le K \be^{-\frac12} $$
involves the very delocalised piece $Y_\be$. This \emph{suggests} that $V_\be$ admits a decomposition 
$$ V_\be = W_\be + U_\be, $$
where $U_\be$ is a concentrated profile that maximises the term
\begin{equation}\label{energyTermIntro}
\s\be\int_\T |U_\be|^4 - \frac\be2 \int_\T |\partial_x U_\be|^2 - \frac12\int_\T |U_\be|^2, 
\end{equation}
under the condition 
$$  M(U_\be) \le K \be^{-\frac12} - M(Y_\be + W_\be), $$
where $W_\be$ is a delocalised piece that makes $M(Y_\be + W_\be)$ as small as possible. Under these assumptions on $W_\be$ and $U_\be$, the terms in the expression \eqref{variationalFalse} do indeed decouple, and we obtain 
\begin{equation}\label{variationalFalse3}
\begin{multlined}
\eqref{variationalFalse2} \approx \sup_{U_\be, W_\be} \E\Big[ \s\be\int_\T |U_\be|^4 \ind_{M(U_\be) \le K \be^{-\frac12} - M(Y_\be + W_\be)}- \frac\be2 \int_\T |\partial_x U_\be|^2 - \frac12\int_\T |U_\be|^2  \\
- \frac\be2 \int_\T |\partial_x W_\be|^2 - \frac12\int_\T |W_\be|^2\Big].
\end{multlined}
\end{equation}
We can then perform the supremum in $U_\be$ first, and obtain 
\begin{equation}\label{variationalFalse4}
\eqref{variationalFalse3} \approx \sup_{W_\be} \E\Big[ \be^{-\frac12}H\big(K-\be^{\frac12}M(Y_\be + W_\be)\big)_+
- \frac\be2 \int_\T |\partial_x W_\be|^2 - \frac12\int_\T |W_\be|^2\Big],
\end{equation}
where $H$, defined in \eqref{H}, is a deterministic function that describes the maximum of the energy term
\eqref{energyTermIntro} under the mass constraint $M(U_\be)\leq K\be^{-\frac12}-M(Y_\be+W_\be)$ (see \eqref{Arescale}).

This analysis is essentially correct (up to, once again, error terms of order $o(\be^{-\frac12})$), however, it strongly relies on being able to decompose
$$V_\be = \text{ localised pieces} + \text{ delocalised piece}. $$
These statements are the core of the concentration-compactness techniques introduced by Lions \cite{Lions84a, Lions84b}, which culminated in the various profile decomposition statements, see \cite{Gerard98}, and \cite[Proposition~3.1]{HmidiKeraani05} for the version used in \cite{TW}. 
Unfortunately, the classical profile decomposition is not directly applicable to this setting. 
One of the issues arises from the correct formulation of the variational formula, which adds an extra time direction under which the necessary compactness does not hold. 
Another niche but substantial issue is that while the profile decomposition might be applied pathwise, its proof requires taking a countable number of subsequences and weak limits, and it is unclear if the procedure can be performed in such a way that the outcome stays measurable. 

To circumvent both issues, we perform the decomposition ``by hand'', defining $W_{\be,\dl}$ as a measurable function of $V_\be$ via the formula \eqref{Wdef}, at the cost of another parameter $\dl$. This creates a series of technical problems, the most important of which is that in order to obtain \eqref{variationalFalse3}, one needs the term $W_{\be,\dl^\frac12} - W_{\be,\dl}$ to be small in an appropriate sense. We achieve this via a pigeonholing over separated scales, see the proof of Proposition~\ref{PROP:Upper}. 

\subsubsection{Large deviations for $M(u)$}

What is left to understand is the expression \eqref{variationalFalse4}, together with several properties of its almost optimisers. 
However, in this setting we cannot use the incorrect variational formula, since it would lead to an incorrect result. 
One could try to work with the actual variational formula (namely, \eqref{Wopt00}), but this seems to be problematic whenever the optimiser cannot be treated as a perturbation of an explicit object. What instead works in this setting is to observe that the expression \eqref{variationalFalse4} is exactly the variational formula applied to the probability measure $\nu_{\be,A}$ 
$$ d\nu_{\be,A}(u)\sim \exp\Big(\be^{-\frac12}H\big(K-\be^{\frac12}M(u)\big)_+\Big) d\mu_\be(u). $$
Since $\be^\frac12 M(u) \to \frac{c_{\M}}{2}$ in probability under $\mu_\be$ (see \eqref{ab2}), we can analyse this measure by (a tweak of) Cram\'er's theory, from which we deduce that the measure concentrates around the tilted Gaussian measure of Subsection~\ref{SUBSEC:tilted}
$$ d\mu_{\be,\ld}(u)=\frac{e^{-\ld M(u)}}{\E_{\mu_\be}\big[e^{-\ld M(u)}\big]}\,d\mu_\be(u)\sim\exp\Big(-\frac\be2\int_\T|\dx u|^2-\frac{1+2\ld}{2}\int_\T|u|^2\Big),$$
where

\begin{align*}
\ld=\operatorname*{argmax}_{\ld\geq0}\bigg[\frac{\s^2}{6}\Big(K-\frac{c_{\M}}{2\sqrt{1+2\ld}}\Big)^3-\frac12\Big(K-\frac{c_{\M}}{2\sqrt{1+2\ld}}\Big)-\frac{c_{\M}\big(\sqrt{1+2\ld}-1\big)^2}{4\sqrt{1+2\ld}}\bigg].
\end{align*}
Up to the change of variables $x=K-\frac{c_{\M}}{2\sqrt{1+2\ld}}$, which will correspond to the mass of the soliton term $U_\be$, this is exactly the function in \eqref{INTRO:Zrate}.

This argument leads to the proof of Theorem~\ref{INTRO:THM:Z}, up to checking that the supremum built in this way is actually realised (see Subsection~\ref{SUBSEC:lower}), and the appropriate modifications in the case $K < c_\M/2$ (Subsection~\ref{SUBSEC:smallK}), where the correct threshold is $\lambda \ge \frac12\big(\frac{c_{\M}^2}{4K^2}-1\big)$. In the case $K > c_\M/2$, the proof of Theorem~\ref{INTRO:THM:main}\,(i) follows from the partition function bound, which (by increasing $\s$) shows that the density $\frac{d\rho_{\be,\s,K}}{d\mu_\be}$ is uniformly integrable, see Corollary~\ref{COR:belowlimit}, which follows the arguments of \cite{OQV}. In the case $K \le c_\M/2$,
it follows by comparing $\rho_{\be,\s,K}$ with the Gaussian measure $\mu_\be$ conditioned on $\{ M(u) = K\be^{-\frac12} + o(\be^{-\frac12})\}$, which we analyse via the tilted measure $\mu_{\be,\ld}$, see Section~\ref{SEC:low}.

\subsubsection{Independence of the soliton and the Gaussian background}
We now describe the main ideas that feed into the proof of Theorem~\ref{INTRO:THM:main}\,(ii). From the argument described above, we have that, in total variation, 
$$ \rho_{\be,\s,K} \approx \Law(Y_\be + W_\be + U_\be), $$
where $U_\be$ is close to a soliton with mass $\be^{-\frac12} x_1(\s,K)$, and $\Law(Y_\be + W_\be) \rightharpoonup \mu_{\frac{1}{2(K-x_1)^2}}$. The proof of this is quite delicate (see Section~\ref{SEC:convabove0}), since, among other things, we need to check various compatibilities of  Proposition~\ref{PROP:TV} with Cram\'er's approach for the Gaussian part.  

However, even after performing this proof, we do not gain any insight into what the joint law 
$$\Law(Y_\be + W_\be, U_\be)$$ 
converges to. 
We can first understand the limiting law of $U_\be$ via a soft argument: since the measure $\rho_{\be,\s,K}$ is invariant under spatial translation and phase rotation, we can build $U_\be$ in such a way that its law inherits this property, see Lemma~\ref{LEM:Sinv} and the discussion at the beginning of Subsection~\ref{SUBSEC:jointlaw}. From the fact that $U_\be$ is close to a soliton, we deduce that 
\begin{equation} \label{UbeConvergeneIntro}
 U_\be \xrightarrow{\text{d}} \Big(\int_\R Q_{x_1}(x) dx\Big) e^{i\Theta}\dl_{Y} 
\end{equation}
for some random variable $(\Theta, Y) \in (\R/2\pi \Z) \times \T$. By the symmetry invariance, we must then have that $(\Theta,Y)$ is uniformly distributed on $(\R/2\pi\Z)\times\T$. In particular, $\Theta$ and $Y$ are independent.

Therefore, Theorem~\ref{INTRO:THM:main}\,(ii) follows if we show that 
$$ \Law\bigg(Y_\be + V_\be - \Big(\int_\R Q_{x_1}(x) dx\Big) e^{i\ta}\dl_{y}\bigg| \Theta = \ta, Y = y\bigg) \rightharpoonup \mu_{\frac{1}{2(K-x_1)^2}}, $$
independently of $\ta, y$. However, trying to set up things in this way has several problems. One of them is that the random variables $\Theta, Y$ do not belong to the same probability space as $Y_\be$ and $V_\be$. 
We solve this problem by replacing the limiting objects with the map $\Phi = (\Phi_1,\Phi_2)$, which looks for the closest soliton and selects its parameters $(y,\ta)$. This is defined via an orthogonal decomposition around the soliton manifold, see Proposition~\ref{orthogonalDecomposition} and Lemma~\ref{LEM:ThetaLaw}. 
The more substantial problem is that the variational techniques used across the paper are entropy-based, but the convergence \eqref{UbeConvergeneIntro} does not hold in total variation (nor does the convergence $\Law(Y_\be + W_\be) \rightharpoonup \mu_{\frac{1}{2(K-x_1)^2}}$). The main idea to overcome this obstacle is to use the Markov property of the measure $\rho_{\be,\s,K}$ (see Lemma~\ref{LEM:Vmarkov}).

The Markov property plays a fundamental structural role in constructive quantum field theory; see, for instance, \cite{Nelson73, Simon}. 
It has recently been exploited in the context of $\Phi^4$ measures by Barashkov and Gunaratnam \cite{BaGu}, and more topically in the paper by the second and last authors, together with Tzvetkov and Wang, \cite{OTTW}, where it was used, jointly with the variational formula, to analyse a Gibbs type measure in total variation away from an isolated singularity. 

We apply this property to our measure in the following way. The soliton term $U_\be$ will be concentrated on an interval of size $\sim \be^{\frac12}$. Therefore, we can chop up the domain into disjoint intervals $I^k_-$ of size $\gg \be^{\frac12}$ (see Subsection~\ref{SUBSEC:jointlaw}), 
and condition the measure $\rho_{\be,\s,K}$ on the event $\{ \Phi_1 \in I^k_-,\, d(\Phi_1, \partial I^k_-) \gg \be^{\frac12}  \}$, namely, $\Phi_1(U_\be)$ is within $I^k_-$ and far enough from the boundary (see \eqref{Ekh} and the proof of Proposition~\ref{PROP:Eprob}).\footnote{We actually perform a similar decomposition for $\Phi_2$ at the same time, with the intervals $J^h_-$, but it is not relevant in this heuristic.} 
Exploiting the symmetry invariance of the law of $U_\be$, we can also show that the union of these events has high probability (see Lemma~\ref{LEM:ThetaLaw} and Proposition~\ref{PROP:Eprob}). 
What this allows us to do is that, if we restrict the measure $\rho_{\be,\s,K}$ to $I^k_+=\T\setminus \overline{I^k_-}$ (see \eqref{rhoouter}), the restriction will depend on $u$ inside $I^k_-$ only via its values at the boundary $u|_{\partial I^k_-}$ and the quantity 
$$ \int_{I^k_-} |u|^2 \sim \be^{-\frac12} x_1(\s,K). $$
This leads to the study of the ``radiation'' measure 
$$ {\rho_+} \approx \exp\Big( \s \be \int_{I^k_+} |u_+|^4 - \frac \be 2 \int_{I^k_+} |\partial_x u_+|^2 - \frac12 \int_{I^k_+} |u_+|^2 \Big) \ind_{\{M(u_+) \le K\be^{-\frac12} - \int_{I^k_-} |u_-|^2\}}, $$
with boundary conditions provided by the values of $u_-$ at the boundary. Since $\be^{\frac12}\big(K\be^{-\frac12}-\int_{I^k_-}|u_-|^2\big)\approx K-x_1$ and
$$ K-x_1<\min\Big\{\frac{c_{\M}}{2},K_{*,\M}(\s)\Big\}, $$
namely, $\s<\s_*(K-x_1)$ (see \eqref{INTRO:sstar}), if we did not have boundary conditions, then the convergence of $\rho_+$ to $\mu_{\frac{1}{2(K-x_1)^2}}$ would follow directly from Theorem~\ref{INTRO:THM:main}\,(i). 
Unfortunately, the best that we can claim about the boundary conditions is that they are $\ll \be^{-\frac12}$ due to the rapid decay of the soliton, but not any smaller, because of the size of the interval $I^k_-$.\footnote{Enlarging the size of the intervals is not possible, since every error in the analysis of $U_\be$ has the critical size $o(\be^{-\frac12})$.} Therefore, after removing the boundary conditions, the measure $\rho_+$ becomes 
$$ {\rho_+} \approx \exp\Big( \s \be \int_{I^k_+} |u_+ + h_\be|^4 - \frac \be 2 \int_{I^k_+} |\partial_x u_+|^2 - \frac12 \int_{I^k_+} |u_+|^2 \Big) \ind_{\{M(u_++h_\be) \le K\be^{-\frac12} - \int_{I^k_-} |u_-|^2\}}, $$
where now $u_+$ has $0$ boundary conditions, and $h_\be$, which carries the boundary conditions $y_a$ and $y_b$, i.e.\ the values of $u_-$ at the endpoints $a$ and $b$ of $I^k_+$, and is given by $h_\be=h_{\be,1,a,b}[y_a,y_b]$ in Definition~\ref{DEF:harmonic} (see also \eqref{COVlinear}).
Expanding the potential, this creates several terms that do not go to $0$ as $\be \to 0$, see the discussion after \eqref{X4expand}.  We remove these terms via a non-linear (in $h$) change of variable in the measure, see Proposition~\ref{PROP:vconstruction}. We stress that this is the step in which the assumption $p=4$ is fundamentally exploited (see also the discussion after Theorem~\ref{INTRO:THM:Z}). Indeed, since the potential is quartic, its expansion contains finitely many terms, and the problematic ones, which are linear and quadratic in $u_+$, can be absorbed into a change of the mean and of the covariance of the Gaussian measure. While we suspect that a similar argument applies to every $p$ in the range $2 < p < 6$, when the potential is not polynomial the remainders are substantially harder to control, from a technical point of view.
 
The price that we pay is that after the change of variables, the new Gaussian has mean $v_\be$ and covariance $L(\be,1+2\ld_\be)^{-1}$ (see \eqref{COVop} and Proposition~\ref{PROP:COV}), where $L$ has the expression \eqref{Lbe}
$$ L(\be,\ld)=\begin{bmatrix}\ld-\be\dx^2 & 0\\ 0 & \ld-\be\dx^2\end{bmatrix}-4\s\be\begin{bmatrix}3f_1^2+f_2^2 & 2f_1f_2\\ 2f_1f_2 & f_1^2+3f_2^2\end{bmatrix}, $$
with 
$$ f_1+if_2=v_\be+h_\be, $$
and where we see $L^2(I^k_+) = \Re L^2(I^k_+) \oplus \Im L^2(I^k_+)$ as a real Hilbert space. Note that these are Gaussian processes on the intervals $I^k_+$, which themselves depend on $\be$, and so this dependence has to be handled with care.
Therefore, before repeating the analysis of Section~\ref{SEC:low}, we need to study several spectral properties of the covariance operator. While it would be possible (in principle) to conclude the proof by proving a central limit theorem directly and with precise convergence rates (as for Theorem~\ref{INTRO:THM:main}\,(i)), in order to keep the length of the argument under control, 
we rely on a variant of the celebrated fourth moment theorem of Nualart and Peccati \cite{NuPe}, see Proposition~\ref{PROP:3thm}.

\subsection{Organisation of the paper}\label{SUBSEC:organisation}

In Subsection~\ref{INTRO:SUBSEC:notation} below, we introduce the notation used throughout the paper, the Gaussian measures, the measures \eqref{mainMeasure}, and the Wick renormalisation. In Section~\ref{SEC:2},  we collect deterministic results: Gagliardo--Nirenberg--Sobolev type inequalities, the variational problems for the energy and the stability of their optimisers, namely the solitons, and the study of the function $G_{\M}$ in \eqref{G} and of the thresholds in Definition~\ref{DEF:admis}. In Section~\ref{SEC:3}, we collect probabilistic tools: some results from stochastic analysis, the Markov property, the fourth moment theorem, the variational formula, and changes of covariance for Gaussian measures. In Sections~\ref{SEC:upper} and~\ref{SEC:upperlower}, we prove the upper and lower bounds for the partition function. In Section~\ref{SEC:low}, we prove Theorem~\ref{INTRO:THM:main}\,(i) when $K\leq\frac{c_{\M}}{2}$, and, in Subsection~\ref{SUBSEC:proofsintro}, we complete the proofs of Theorem~\ref{INTRO:THM:main}\,(i) and of Theorem~\ref{INTRO:THM:Z}. In Section~\ref{SEC:convabove0}, we state Theorem~\ref{THM:CFconv}, which implies Theorem~\ref{INTRO:THM:main}\,(ii), we study the almost optimisers of the variational problem for inadmissible pairs,  show that the measure concentrates around configurations containing a single soliton, and reduce the proof to the study of a radiation measure. Finally, in Section~\ref{SEC:convabove}, we study the radiation measure, and prove Theorems~\ref{THM:CFconv} and~\ref{INTRO:THM:main}\,(ii).

\subsection{\texorpdfstring{Notation}{Notation}}\label{INTRO:SUBSEC:notation}\label{SUBSEC:notation}

We write $\N:=\{1,2,3,\dots\}$ and, for $a,b\in \R$, $a\wedge b := \min(a,b)$ and $a\vee b := \max(a,b)$. We write $A\les B$ if $A\leq CB$ for some constant $C>0$ independent of the asymptotic parameters (in particular, of $\be$), $A\ges B$ if $B\les A$, and $A\sim B$ if $A\les B\les A$. We write $A\ll B$ (resp.~$A\gg B$) if $A\leq cB$ (resp.~$A\geq c^{-1}B$) for a sufficiently small constant $c>0$. Dependence of the implicit constants on parameters is indicated by subscripts or stated explicitly. We also write $X= O(Y)$ to mean that $|X|\leq CY$ for some constant $C>0$ independent of the asymptotic parameters, whose dependence on important underlying parameters will always be made explicit through the choice of $Y$, and we use the notation $o_{\be}(1)$ to denote terms $C_{\be}$ such that $C_{\be}\to 0$ as $\be\to 0$. For $x\in \R$ and $r>0$, we denote $B(x,r)=\{ y\, :\, |x-y|<r\}$, and, for $A\subseteq \R$, we denote by $d(x,A):=\inf_{y\in A}|x-y|$ the distance of $x$ from $A$. We use $\ind_{A}$ to denote the indicator function of the set $A$.

We define $\T: = \R/ \Z$, which we identify with $[-\frac 12, \frac 12)$ with periodic boundary conditions. When $(y,\ta)$ denotes a pair of translation and phase parameters, $\T^2$ is understood as $\T\times(\R/2\pi\Z)$, the phase acting through multiplication by $e^{i\ta}$.
For complex-valued functions $f,g$, we use the usual complex-valued inner product:
\begin{align*}
\jb{f,g}_{\CC} = \int_{\T} \cj{f} g dx.
\end{align*}
This then defines a real inner product by taking the real part:
\begin{align}
\jb{f,g}_{L^2} =  \text{Re} \int_{\T} \cj{f}g dx. \label{realinner}
\end{align}
We then view $L^2(\T)$ as a real vector space with the inner product given in \eqref{realinner}.
For $f\in L^2(\T)$, we have the Fourier series expansion:
\begin{align*}
f(x) = \sum_{n\in \Z} \ft f(n) e_{n}(x), \quad \text{where} \quad e_{n}(x) : = e^{2\pi i nx}
\end{align*}
and
\begin{align*}
\ft f(n) : = \jb{ e_n,f}_{\CC}.
\end{align*}
With respect to the real inner product $\jb{\cdot, \cdot}_{L^2}$, the set $\{ e_n, ie_n\}_{n\in \Z}$ forms a complete orthonormal basis for the {\it real} Hilbert space $(L^2(\T;\CC), \jb{\cdot, \cdot}_{L^2})$. We then have the Fourier expansion
\begin{align*}
f(x) = \sum_{n\in \Z} (\text{Re} \ft f(n)) e_n +(\text{Im} \ft f(n))(ie_n), \quad \text{Re} \, \ft f(n) = \jb{f,e_n}_{L^2}, \quad \text{Im} \, \ft f(n) = \jb{f,ie_n}_{L^2}.
\end{align*}
For $N\in\N$, we denote by $\pi_N$ the projection onto the frequencies $\{|n|\leq N\}$, namely $\pi_N f:=\sum_{|n|\leq N}\ft f(n)e_n$.

Given $\be>0$, we define
\begin{align}
\jb{n}_\be = \sqrt{1+ (2\pi)^2 \be n^2},
\label{be2}
\end{align}
the Fourier multiplier operator
\begin{align}
\jb{\dx}_\be = \sqrt{1- \be \dx^2},
\label{be1}
\end{align}
and the norm
\begin{align*}
\|f\|_{H^{1}_{\be}}^{2}=\| \jb{\dx}_{\be}f\|_{L^2}^{2} = \|f\|_{L^2}^{2} + \be \|\dx f\|_{L^2}^{2}.
\end{align*}
More generally, for $s\in\R$, we define the $L^2$-based Sobolev spaces $H^{s}_{\be}(\T)$ via the norm
\begin{align*}
\|f\|_{H^s_\be}:=\|\jb{\dx}_\be^s f\|_{L^2} = \bigg(\sum_{n\in\Z}\jb{n}_\be^{2s}|\ft f(n)|^2\bigg)^{\frac12},
\end{align*}
and we write $H^{s}(\T):=H^{s}_{1}(\T)$; as for $L^2(\T)$, these are viewed as real Hilbert spaces. For an interval $J\subseteq\R$ (or $J=\R$), we set $\|f\|_{H^1_\be(J)}^2:=\|f\|_{L^2(J)}^2+\be\|\dx f\|_{L^2(J)}^2$, and, both on $\T$ and on $\R$, the homogeneous Sobolev norm is $\|f\|_{\dot H^s}:=\||\dx|^sf\|_{L^2}$. For $s\in\R$ and $1\leq p\leq \infty$, $W^{s,p}$ denotes the $L^p$-based Sobolev (Bessel potential) space with norm $\|f\|_{W^{s,p}}:=\|(1-\dx^2)^{\frac s2}f\|_{L^p}$; for $p\in\{1,\infty\}$ and $k\in\N$, we use instead the classical norm $\|f\|_{W^{k,p}}:=\sum_{j=0}^{k}\|\dx^j f\|_{L^p}$ (for $1<p<\infty$ and $s=k\in\N$, the two definitions give equivalent norms). 

Given an integral operator $\mathcal{K}: L^2(\T)\to L^2(\T)$ with integral kernel $K(x,y)$, we define the Hilbert--Schmidt norm by
\begin{align*}
\| \mathcal{K}\|_{\HS} = \bigg(\iint_{\T\times \T} |K(x,y)|^2 dx dy\bigg)^{\frac 12}.
\end{align*}
The same definition is used for integral operators on $L^2(I)$, $I\subseteq \T$, and for operators on $L^2(I)\times L^2(I)$ with matrix-valued kernels. In the latter case, $|K(x,y)|$ denotes the Frobenius norm of the matrix $K(x,y)$; namely
\begin{align*}
|K(x,y)| = \bigg(\sum_{i=1}^{2}\sum_{j=1}^{2} |K_{ij}(x,y)|^2 \bigg)^{\frac 12}.
\end{align*}

In the following, we need to make a distinction between real-valued and complex-valued functions and probability measures on such functions.
For $\M\in\{\R,\CC\}$ denoting the real or complex-valued setting, we formally define the interpolation measure $\rho^{\M}_{\be,\s,K}$:
\begin{align}
d \rho^{\M}_{\be,\s,K}
= (Z^{\M}_{\be,\s,K})^{-1}
\ind_{\{ \int_{\T} |u|^2  dx\leq K \b^{-\frac{1}{2}} \}}
 e^{\s \b \int_\T| u|^4 dx - \frac\be 2 \int_\T |\dx u|^2 dx - \frac 12 \int_\T |u|^2 dx} du.
\label{Gibbs1}
\end{align}
We let $\mu^{\M}_\be$ be the induced probability measure under the map:
\begin{align}
\o\in \O \longmapsto u^{\M}_{\be}(\o;x) = \sum_{n \in \Z } \frac{ g^{\M}_n(\o)}{\jb{n}_{\be}} e^{2\pi i n x}.
\label{gauss2}
\end{align}
Here, $\{ g^{\CC}_{n}\}_{n\in \Z}$ are defined as
\begin{align*}
g^{\CC}_{n}  = X_{n} +iY_{n}
\end{align*}
where $\{X_n, Y_n\}_{n\in \Z}$ are independent real-valued $\mathcal{N}(0,1)$-random variables. In particular, for $n,m\in \Z$ it follows that
\begin{align*}
\E[g^{\CC}_{n}]=0, \quad \E[ g^{\CC}_{n}\cj{g^{\CC}_{m}}]= 2\dl_{nm}, \quad  \E[ g^{\CC}_{n} g^{\CC}_{m}] =0,
\end{align*}
where $\dl_{nm}$ denotes the Kronecker delta.
On the other hand, $\{ g^{\R}_{n}\}_{n\in \Z}$ are defined as
\begin{align*}
g^{\R}_0 = \wt{X_0}, \quad g^{\R}_{n} = \tfrac{\wt{X_n}-i\wt{Y_n}}{\sqrt{2}} \quad n\geq 1
\end{align*}
where $\{\wt{X_0}, (\wt{X}_n, \wt{Y}_n)_{n\in \mathbb{N}}\}$ are independent $\mathcal{N}(0,1)$ random variables. For $n\in \mathbb{N}$, we define $g^{\R}_{-n}:= \cj{g^{\R}_n}$.  Then, we have  $\E[ g^{\R}_{n}g^{\R}_{m}]= \dl_{n,-m}$. 
Then, $\mu^{\M}_\be$ is the Gaussian measure with the formal density:
\begin{align}
d \mu^{\M}_\be
= Z_{\be}^{-1}
 e^{- \frac\be 2 \int_\T |\dx u|^2 dx - \frac 12 \int_\T |u|^2 dx} du.
\label{gauss1}
\end{align}
We then rigorously define
the interpolation measure $\rho^{\M}_{\be,\s,K}$ in \eqref{Gibbs1} as
\begin{align}
d \rho^{\M}_{\be,\s,K}
= (Z^{\M}_{\be,\s,K})^{-1}
\ind_{\{ \int_{\T} |u|^2  dx\leq K \b^{-\frac{1}{2}} \}}
 e^{\s \b \int_{\T} |u|^4dx}d \mu^{\M}_\be,
\label{Gibbs2}
\end{align}
where the partition function $Z^{\M}_{\be,\s,K}$ is given by
\begin{align*}
Z^{\M}_{\be,\s,K} = \int \ind_{\{ \int_{\T} |u|^2  dx\leq K \b^{-\frac{1}{2}} \}}
 e^{\s \b \int_{\T} |u|^4dx}d \mu^{\M}_\be(u).
\end{align*}
This measure is well defined for every $\be>0$ by \cite{BO94}. For $\be,K>0$, we denote by $M_{\be,K}:=\big\{u\,:\,\int_{\T}|u|^2dx\leq K\be^{-\frac12}\big\}$ the mass cut-off event (see also \eqref{MbeK}). In the following, we often drop the superscript $\M$ when no confusion arises.

Given $\be  > 0$, define $a^{\M}_\be$ by
\begin{align}
a^{\M}_{\be} = \E_{\mu^{\M}_\be}\bigg[\int_{\T} |u|^2 dx \bigg]
= \sum_{n \in \Z} \frac{c_{\M}}{1 + 4\pi^2 \be n^2},
\label{ab1}
\end{align}
where we recall 
{\begin{align*}
c_{\M} =
\begin{cases}
1 \quad & \text{if}  \quad \M= \R, \\
2 \quad & \text{if}  \quad \M= \CC.
\end{cases}
\end{align*}}
For $a \neq 0$, we have the identity
\begin{align}
\sum_{n\in \Z} \frac{1}{a^2+n^2} = \frac{\pi}{a} \coth(\pi a), \label{cothformula}
\end{align}
which can be established using the residue theorem. Since $\coth(x)-1=2e^{-2x}(1-e^{-2x})^{-1}$, we then find that
\begin{align}
\be^{\frac 12} a^{\M}_{\be}=  \tfrac{1}{2}c_{\M} + \mathcal{C}_{\M}(\be) \to \tfrac{1}{2}c_{\M}  \label{ab2}
\end{align}
as $\be\to0$, where
\begin{align}
\mathcal{C}_{\M}(\be) : =c_{\M}   e^{-\be^{-\frac 12}}(1-e^{-\be^{-\frac 12}})^{-1} = O( e^{-\be^{-\frac 12}}),
\end{align}
as $\be\to 0$.

We now define Wick renormalised powers, which depend on the setting $\M \in \{\R, \mathbb{C}\}$. For this purpose, given a variance parameter $\g>0$, we define the Hermite polynomials $H_k(x;\g)$ and the (rescaled) Laguerre polynomials $L_k(x;\g)$, $k\geq 0$, through the generating functions
\begin{align}
e^{tx-\frac{\g}{2}t^2}&=\sum_{k=0}^{\infty}H_k(x;\g)\frac{t^k}{k!}, \qquad t,x\in\R,\label{Hermite}\\
\frac{1}{1-\g t}\exp\Big(-\frac{tx}{1-\g t}\Big)&=\sum_{k=0}^{\infty}L_k(x;\g)t^k, \qquad x\in\R, \ |t|<\g^{-1}. \label{Laguerre}
\end{align}
Equivalently, $H_k(x;\g)=\g^{\frac k2}H_k(\g^{-\frac12}x;1)$ and $L_k(x;\g)=\g^kL_k(\g^{-1}x)$, where $L_k(x)=\sum_{j=0}^k\binom{k}{j}\frac{(-x)^j}{j!}$ is the standard Laguerre polynomial. For example, $H_2(x;\g)=x^2-\g$, $H_4(x;\g)=x^4-6\g x^2+3\g^2$, $L_1(x;\g)=\g-x$, and $2L_2(x;\g)=x^2-4\g x+2\g^2$.

Consider first the real-valued setting $\M=\R$. For $k \in \N$, we define the renormalised power $:\! u^k \!:$
for $\Law(u) = \mu^{\R}_\be$ by
\begin{align}
:\! u^k(x) \!: \, = H_k(u(x);  a_\be),
\label{ab3}
\end{align}
where $H_k(x; \g)$ is the Hermite polynomial of degree $k$
with variance parameter $\g$ in \eqref{Hermite}.
In the complex-valued case $\M=\mathbb{C}$, we define the even Wick powers $:\! |u|^{2k} \!:$ by
\begin{align}
 :\! |u(x)|^{2k} \!: = (-1)^{k}k! L_{k}( |u(x)|^2; a_{\be}),
\end{align}
where $L_{k}(x;\g)$ is the (rescaled) Laguerre polynomial of degree $k$ with variance parameter $\g$ in \eqref{Laguerre}.
	In particular, by the examples above, we have:
	\begin{align*}
	:\! u^{2} \!:\, = u^2 -a_{\be}   \quad &\text{and} \quad
:\! |u|^{2} \!: \,= |u|^2 - a_{\be}, \\
:\! u^{4} \!: \,= u^4 -6 a_{\be}u^2 +3a_{\be}^{2} \quad &\text{and} \quad :\! |u|^{4} \!: \,= |u|^4 - 4 a_{\be} |u|^2 +2a_{\be}^{2},
\end{align*}
where we have omitted the superscript $\M$ on $a_{\be}^{\M}$ as the context is clear.
	These imply:
\begin{align}
 u^4 = :\! u^{4} \!: +6 a_{\be} :\! u^{2} \!: + 3a_{\be}^{2} \quad \text{and} \quad  |u|^4 = :\! |u|^{4} \!: +\, 4a_{\be}  :\! |u|^{2} \!: \, +2a_{\be}^{2}. \label{wick4}
\end{align}
In the complex-valued case, we define the Wick renormalisation of the cubic nonlinearity $|u|^2u$, which we denote (with a slight abuse of notation) by $:\! u^{3} \!:$, as
\begin{align}
:\! u^{3} \!: = ( |u|^2 -2a_{\be})u.
\end{align}
In the real-valued case $\M=\R$, we use the same notation as in the complex-valued case, namely, we write $:\!|u|^{2k}\!:\,:=\,:\!u^{2k}\!:$ for $k\in\N$ and $:\!|u|^2u\!:\,:=\,:\!u^{3}\!:$, while, in the complex-valued case, $:\!|u|^2u\!:\,:=\,:\!u^{3}\!:\,=(|u|^2-2a_{\be})u$. This allows us to write some formulas simultaneously for $\M=\R$ and $\M=\CC$.

\subsection*{Acknowledgements}
J.F. was partially supported by the ARC project FT230100588. T.O.~was supported by the European Research Council (grant no.~864138 ``SingStochDispDyn''). 
M.O.~was supported by JSPS KAKENHI  Grant number JP26K00613. 
L.T.~was funded by the European Union, via the ERC Starting Grant ``CritPDEsRand'', grant agreement no.~101219486. 

Views and opinions expressed are however those of the authors only and do not necessarily reflect those of the European Union or the European Research Council Executive Agency. Neither the European Union nor the granting authority can be held responsible for them. 

J.F. would like to thank The University of Edinburgh, where part of this work was developed, for its kind hospitality.
The authors would like to thank Fabian H\"{o}fer for careful proofreading of an earlier version of this paper.

\subsection{Declaration on the use of AI}\label{SUBSEC:AI}
A complete first draft of this paper, with full arguments including technical steps, was written before any use of AI. 
We wish to remark that this project started in 2023, and its results have been presented in talks by the last author since June 2024, in the case of the results up to Section~\ref{SEC:low}, and, from August 2026, for the complete results of this paper. We also wish to add that the companion paper \cite{FHT} constitutes a large portion of F.~H\"ofer's Ph.D. thesis, and that he has disseminated the result starting from September 2025.

After completing the first draft, we used the AI assistant Claude Opus~5.5 (Anthropic), with the ``Extra'' reasoning setting, to proofread the manuscript and to help us fix the errors and gaps that it found, as well as to improve the exposition and to aid the literature review. On top of pointing out a number of minor gaps in the proofs, the non-trivial mathematical contributions of this system have been 
\begin{itemize}
\item to check the bookkeeping and fix the various formulas for $\s_*, K_*,$ and $G_\M$, which are now summarised in Propositions~\ref{LEM:maxima} and~\ref{PROP:admthr}, and have since been streamlined by the authors;
\item to check which statements require a different proof in the case $K_{*,\M}(\s)<K<\frac{c_{\M}}{2}$, and implement the bookkeeping of this case in the rest of the paper. 
\end{itemize}

The same model has also been used to produce the plot of Figure~\ref{FIG:sstar}.

\section{Preliminary deterministic lemmas}
\label{SEC:2}

In this section, we recall deterministic results which are to be used in the rest of this paper.

\subsection{Deterministic estimates}

We recall the following interpolation inequality
and fractional Leibniz rule.

\begin{lemma}\label{LEM:prod}
The following estimates hold.

\noi
\textup{(i) (interpolation)} 
Let $s, s_1, s_2 \in \R$ and $p, p_1, p_2 \in (1,\infty)$
such that $s = \ta s_1 + (1-\ta) s_2$ and $\frac 1p = \frac \ta{p_1} + \frac{1-\ta}{p_2}$
for some $0< \ta < 1$.
Then, we have\footnote{We use the convention that the symbol $\lesssim$ indicates that inessential constants are suppressed in the inequality.}
\begin{equation}
\| u \|_{W^{s,  p}} \les \| u \|_{W^{s_1, p_1}}^\ta \| u \|_{W^{s_2, p_2}}^{1-\ta}.
\label{interp}
\end{equation}

\smallskip
	
\noi 
\textup{(ii) (fractional Leibniz rule)} Let $0\le s \le 1$. Suppose that 
$1<p_j,q_j,r < \infty$, $\frac1{p_j} + \frac1{q_j}= \frac1r$, $j = 1, 2$. 
Then, we have  
\begin{equation}  
\| \jb{\nb}^s (fg) \|_{L^r(\T)} 
\les \Big( \| f \|_{L^{p_1}(\T)} 
\| \jb{\nb}^s g \|_{L^{q_1}(\T)} + \| \jb{\nb}^s f \|_{L^{p_2}(\T)} 
\|  g \|_{L^{q_2}(\T)}\Big),
\label{bilinear+}
\end{equation}

\noi
where $\jb{\nb} = \sqrt{1 - \Dl}$.

\end{lemma}

The interpolation inequality \eqref{interp} follows from complex interpolation of the Bessel potential spaces $W^{s,p}$. As for the second estimate \eqref{bilinear+}, 
see \cite[Lemma 3.4]{GKO}.

We also recall the Gagliardo--Nirenberg--Sobolev inequalities on subsets of $\R$. 
\begin{lemma}\label{LEM:GNS}
For any $u\in H^{1}(\R)$, 
\begin{align}
\|u\|_{L^4(\R)}^{4} \leq C_{\textup{GNS}}(4)\|\dx u\|_{L^2(\R)} \|u\|_{L^2(\R)}^{3}, \label{GNSR}
\end{align}
where $C_{\textup{GNS}}(4)$ is the sharp constant.
On $\T$, we have the following almost optimal version: given any $\dl>0$, there exists $C(\dl)>0$ such that 
\begin{align}
\|u\|_{L^4(\T)}^{4} \leq (C_{\textup{GNS}}(4)+\dl)\|\dx u\|_{L^2(\T)} \|u\|_{L^2(\T)}^{3}+C(\dl)\|u\|_{L^2(\T)}^{4} \label{GNST}
\end{align}
for any $u\in H^{1}(\T)$.
Finally, if $I\subset \R$ is a bounded, closed interval, then for any $u\in H^{1}(I)$ such that $\int_{I}u \, dx=0$, it holds that 
\begin{align}
\|u\|_{L^4(I)}^{4} \leq 2C_{\textup{GNS}}(4)\|\dx u\|_{L^2(I)}\|u\|_{L^2(I)}^{3}. \label{GNSI}
\end{align}

Moreover, for any $u\in H^{1}(I)$ \textup{(}not necessarily with zero mean\textup{)}, we have
\begin{align} \label{GNSInomean}
    \|u\|_{L^4(I)}^4 \les |I|^{-1} \| u\|_{L^2(I)}^4 + \|\dx u\|_{L^2(I)}\|u\|_{L^2(I)}^{3},
\end{align}
where the implicit constant is independent of $I$. 
\end{lemma}
Whilst \eqref{GNSI} may not be optimal, it is sufficient for our purposes.

\begin{proof}
 For \eqref{GNST}, see \cite[Lemma 3.3]{OST}. 
 We prove \eqref{GNSI}. First, we consider the real-valued case. Let $I=[a,b]$ with $a<b$. 
 As $u\in H^{1}(I)$ with zero mean, there exists $x_0\in I$ such that $u(x_0)=0$. Define $\psi:\R\to \R$ by 
 \begin{align*}
\psi(x) = 
\begin{cases}
u(x) \quad & \text{if} \quad x\in I,\\
u(2a-x) \quad & \text{if} \quad x\in [2a-x_0,a),\\
u(2b-x)\quad & \text{if} \quad x\in (b,2b-x_0],\\
0 \quad & \text{otherwise}.
\end{cases}
\end{align*}
Then, $\psi\in H^{1}(\R)$ and satisfies 
\begin{align*}
\|\psi\|_{L^{p}(\R)}^{p}=2\|u\|_{L^p(I)}^{p} \quad \text{and} \quad \|\psi'\|_{L^2 (\R)}^{2} = 2\|u'\|_{L^2(I)}^{2}.
\end{align*}
Then \eqref{GNSI} follows from applying \eqref{GNSR} with $\psi$.

Now we consider the complex-valued case of \eqref{GNSI}. Given $u\in H^{1}(I)$ with zero mean, we write $u=u_1+iu_2$, where $u_1: = \text{Re} \,u$ and $u_2: =\text{Im}\,  u$. Then, $u_1$ and $u_2$ are real-valued mean zero functions in $H^{1}(I)$. Then, by Minkowski's inequality, \eqref{GNSI} for $u_1,u_2$, and H\"{o}lder's inequality, we have 
\begin{align*}
\| u\|_{L^{4}(I)}^{4}& = \| u_1^2 +u_{2}^{2}\|_{L^{2}(I)}^{2} \\
& \leq  \bigg( \sum_{j=1}^{2} \|u_j\|_{L^{4}(I)}^{2} \bigg)^{2} \\
& \leq 2 C_{\text{GNS}}(4)\bigg( \sum_{j=1}^{2} \| \dx u_j\|_{L^{2}(I)}^{\frac 12} \|u_j\|_{L^{2}(I)}^{\frac 32} \bigg)^{2} \\
& \leq 2 C_{\text{GNS}}(4)\bigg( \sum_{j=1}^{2} \| \dx u_j\|_{L^{2}(I)}^{2} \bigg)^{\frac 12} \bigg( \sum_{j=1}^{2} \|  u_j\|_{L^{2}(I)}^{2}\bigg)^{\frac 32} =  2 C_{\text{GNS}}(4)\| \dx u\|_{L^{2}(I)} \| u\|_{L^{2}(I)}^{3},
\end{align*}
which proves \eqref{GNSI} in the complex-valued case.

Now we move to proving \eqref{GNSInomean}. We simply write 
$$ u = \bigg(u - \frac{1}{|I|} \int_I u dx\bigg) + \frac{1}{|I|} \int_I u dx. $$
By \eqref{GNSI}, we have that 
\begin{align*}
    \Big\|u - \frac{1}{|I|} \int_I u dx \Big\|_{L^4(I)}^4 &\le 2 C_{\text{GNS}}(4) \Big\|\dx \Big(u - \frac{1}{|I|} \int_I u dx \Big)\Big\|_{L^2(I)}\Big\|u - \frac{1}{|I|} \int_I u dx\Big\|_{L^2(I)}^{3} \\
    &\le 16 C_{\text{GNS}}(4)\| \dx u\|_{L^{2}(I)} \| u\|_{L^{2}(I)}^{3}.
\end{align*}
Moreover, by H\"older we have that 
\begin{align*}
    \Big\|\frac{1}{|I|} \int_I u  dx \Big\|_{L^4(I)}^4 &= \frac{1}{|I|^3} \Big| \int_I u dx \Big|^4 \\
    & \le \frac{1}{|I|^3} (|I|^\frac12\|u\|_{L^2(I)})^4 \\
    & = |I|^{-1} \| u\|_{L^2(I)}^4.
\end{align*}
Therefore, 
$$\|u\|_{L^4(I)}^4 \les \Big\|u - \frac{1}{|I|} \int_I u dx \Big\|_{L^4(I)}^4 + \Big\|\frac{1}{|I|} \int_I u dx \Big\|_{L^4(I)}^4 \les |I|^{-1} \| u\|_{L^2(I)}^4 + \| \dx u\|_{L^{2}(I)} \| u\|_{L^{2}(I)}^{3}. $$
\end{proof}

We will also make use of the following improved Gagliardo--Nirenberg inequality.

\begin{lemma}\label{LEM:GNimproved}
    Let $0 < \eta, \be < 1$, and let $J\subseteq \R$ be a bounded interval with $\eta^{-1}\be^{\frac 12} \le |J|$. Let $u\in H^1(J)$ be a function such that for every interval $I \subseteq J$ with $|I| = \eta^{-1}\be^\frac12$, we have that 
    $$ \be \int_I |u|^4 dx \le \frac\eta2 \be^{-\frac12}. $$
    Then,
\begin{align}
 \be \| u \|_{L^4(J)}^4 \les \eta^\frac12  \big(\| u\|_{L^2(J)}^2 + \be \| \partial_x u\|_{L^2(J)}^2\big).
 \label{GNSJ}
\end{align}
\end{lemma}
\begin{proof}

    Let $I_1, \dotsc, I_{\l^{\ast}} \subseteq J$, with $\l^{\ast}\in \N$, be intervals covering $J$ such that $|I_j|=\eta^{-1}\be^\frac12$ and $I_k \cap I_{\l} = \emptyset$ unless $|k-\l| \in \{0,1\}$. Define the set
    $$ \L = \{ 1 \le \l \le \l^{\ast}: \| u\|_{L^2(I_{\l})}^2 \ge \eta^\frac12 \be^{-\frac 12}\}.$$
    Then,
    \begin{align*}
3\|u\|_{L^2(J)}^{2} \geq  \sum_{\l=1}^{\l^{\ast}} \|u\|_{L^2(I_{\l})}^{2} \geq \sum_{\l\in \L}   \|u\|_{L^2(I_{\l})}^{2} \geq |\L| \eta^{\frac 12}\be^{-\frac 12},
\end{align*}
and hence
    $$|\L| \les \eta^{-\frac12} \be^{\frac 12}\|u\|_{L^2(J)}^2. $$
    Therefore, by \eqref{GNSInomean} and Young's inequality, we have that 
    \begin{align*}
        \be \|u\|_{L^4(J)}^4 &\les \sum_{\l=1}^{\l^*} \be \|u\|_{L^{4}(I_{\l})}^4 \\
        &\les \sum_{\l \in \L} \frac\eta2 \be^{-\frac12} + \sum_{\l \not\in \L} \big(\eta \be^{\frac12} \|u\|_{L^2(I_{\l})}^4 + \be \|u\|_{L^2(I_{\l})}^3 \|\dx u\|_{L^2(I_{\l})}\big) \\
        &\le \sum_{\l \in \L} \frac\eta2 \be^{-\frac12} + \sum_{\l \not\in \L} \big(\eta^\frac32 \|u\|_{L^2(I_{\l})}^2 + \eta^\frac12 \be^{\frac12} \|u\|_{L^2(I_{\l})} \|\dx u\|_{L^2(I_{\l})}\big) \\
        &\les |\L| \eta \be^{-\frac12} + \sum_{\l \not\in \L} \big( (\eta^\frac32 + \eta^\frac12) \|u\|_{L^2(I_{\l})}^2 +  \eta^\frac12\be \|\dx u\|_{L^2(I_{\l})}^2\big) \\
        &\les \eta^{\frac12} \|u\|_{L^2(J)}^2 + \eta^\frac12 \be \|\dx u\|_{L^2(J)}^2,
    \end{align*}
    which establishes \eqref{GNSJ}.
\end{proof}

\subsection{Energy functionals}

For $L,\be,\s, \g>0$, let
\begin{align}
A_{\g}(L,\be,\s) &= \sup_{ \|v\|^{2}_{L^2(\R)}=L} \EE_{\be, \s, \g,\R}(v) \notag \\
&= \sup_{ \|v\|^{2}_{L^2(\R)}=L} \bigg\{  \be \s \int_{\R} |v|^4 dx  - \g \be \int_{\R} |\dx v|^2 dx - \g\int_{\R} |v|^2dx  \bigg\}, \label{Adef}
\end{align}
and $A_{\g}(L,\be,\s)=0$ for $L\leq 0$. When $\g=\frac 12$, we simply write $A(L,\be,\s)$ in place of $A_{\frac 12}(L,\be,\s)$. 
We define 
\begin{align}
A_{\g}(L,\be,\s)_{+}&:= \max( A_{\g}(L,\be,\s),0), \notag \\
B_{\g, \R}(L,\be,\s) &= \sup_{ \|v\|^{2}_{L^2(\R)}\leq L} \bigg\{  \be \s \int_{\R} |v|^4 dx - \g \be \int_{\R} |\dx v|^2 dx - \g\int_{\R} |v|^2dx  \bigg\}, \\
B_{\g, \T}(L,\be,\s) & =\sup_{ \|v\|^{2}_{L^2(\T)}\leq L, \int_{\T}v dx = 0} \EE_{\be,\s,\g,\T}(v) \notag \\
& = \sup_{ \|v\|^{2}_{L^2(\T)}\leq L, \int_{\T}v dx = 0} \bigg\{  \be \s \int_{\T} |v|^4 dx -\g \be \int_{\T} |\dx v|^2 dx - \g\int_{\T} |v|^2dx  \bigg\}. \label{BTdef}
\end{align}

\begin{lemma}
Let $\g,\be,\s>0$. Then, 
\begin{align}
A_{\g}(L, \be,\s) = L(\be \s^2 A^{\g}_0 L^2 -\g)\label{Arescale}
\end{align}
for $L\geq 0$, 
where 
\begin{align}
A^{\g}_{0}=\sup_{\|v\|_{L^2(\R)}=1} \bigg\{ \int_{\R} |v|^4 dx -  \g \int_{\R}|\dx v|^2 dx \bigg\}. \label{A0}
\end{align}
In particular,
\begin{align}
0<A_0^{\g} <\infty \quad \text{and} \quad A_{0}^{\g}  = (2\g)^{-1}A_0,\label{AA01}  
\end{align}
where we have defined $A_{0}:=A_{0}^{1/2}$.
Furthermore,
\begin{align}
B_{\g, \T}(L,\be,\s)\leq B_{\g, \R}(L,\be,\s)= A_{\g}(L,\be,\s)_{+}.\label{AA02} 
\end{align}
\end{lemma}
\begin{proof}
We first show \eqref{Arescale}. For $a,b>0$, we define 
\begin{align}
E_{a,b,\M}(v) = a\int_{\R} |v|^{4} dx- b \int_{\R} |\dx v|^2 dx, \quad \M\in \{\R,\CC\}. 
\end{align}
For $r>0$, consider the $L^2$-invariant scaling operation 
\begin{align}
T_{r} f( x ) : = r^{-\frac 12} f(\tfrac{x}{r}) \quad \text{with} \quad T^{-1}_{r}f(x) = r^{\frac 12} f(rx).
\end{align}
Then, it follows that 
\begin{align}
E_{a,b,\M}(f)  =  \tfrac{1}{r} E_{a, \frac{b}{r}, \M}(T_{r}^{-1}f) \quad \text{and} \quad E_{a,b,\M}(f) = r^{2}E_{\frac{a}{r},b,\M}(T_{r}f). \label{Er}
\end{align}
Moreover, if $\ld>0$, we have 
\begin{align}
E_{a,b,\M}(  f)  =  \ld^2 E_{ a\ld^2 , b, \M}(\ld^{-1} f). \label{Er2}
\end{align}

Now, given $u\in H^{1}(\R)$ such that $\|u\|_{L^2(\R)}^{2}=L$, we define  
\begin{align*}
v(x) = L^{-\frac 12} T_{\s L}u(x)= (L\s^{\frac{1}{2}})^{-1} u((L\s)^{-1}x).
\end{align*}
Then, $\|v\|_{L^2(\R)}^{2}=1$ and \eqref{Er} and \eqref{Er2} imply
\begin{align}
E_{\be \s, \be \g, \M}(u) =\be E_{\s, \g,\M}(u)=  \be \s^2 L^3 E_{1,\g,\M}(v). \label{Arescale2}
\end{align}
Thus, $A_{\g}(L,\be,\s)\leq L(\be\s^{2}A^{\g}_0 L^2-\g)$. As the above reasoning can be reversed, we get the other inequality and hence the equality in \eqref{Arescale}.

 The finiteness of $A^{\g}_0$ follows from the Sobolev inequality, interpolation and Young's inequality. For the positivity claim, let $f\in H^{1}(\R)$  real-valued such that $\|f\|_{L^2}=1$. For $\ld>0$,  we then have
\begin{align*}
A^{\g}_{0} \geq \int_{\R} (T_{\ld}f)^{4} \, dx - \g \int_{\R} (\dx (T_{\ld} f))^{2} \,dx &=  \frac{1}{\ld}\int_{\R} f^4 dx - \frac{ \g}{\ld^2} \int_{\R} (\dx f)^2 \, dx >0
\end{align*}
by taking $\ld\gg 1$ sufficiently large. This proves the first claim in \eqref{AA01}. The second claim in \eqref{AA01} follows from \eqref{Er} since 
\begin{align*}
E_{1, \g,\M}(T_{2\g}f) =  \tfrac{1}{2\g} E_{1,\frac 12,\M}(f).
\end{align*}

We move on to \eqref{AA02}, first proving the equality. For fixed $\be,\s$, \eqref{Arescale} and \eqref{AA01} show that $A_{\g}(L,\be,\s)$ is a cubic in $L$, which, when restricted to the half-line $\{ L\geq 0\}$, has only two zeros: one at $L=0$ and another at $L=L_0>0$. On $\{L\geq L_0\}$, $A_{\g}(L,\be,\s)$ 
is non-negative and strictly increasing, while on $\{0\leq L\leq L_0\}$, $A_{\g}(L,\be,\s)\leq 0$. 
Thus,
\begin{align}
\sup_{0\leq L'\leq L_0} A_{\g}(L',\be,\s)=0 \quad \text{and} 
\quad \sup_{L_0 \leq L' \leq L}A_{\g}(L',\be,\s) =A_{\g}(L,\be,\s). \label{Arels}
\end{align}
Moreover, we have 
\begin{align}
\begin{split}
B_{\g, \R}(L,\be,\s) &= \sup_{0\leq L'\leq L} \sup_{\|v\|_{L^2(\R)}^{2} = L'}\bigg\{ \be \s \int_{\R} |v|^4 dx -\g \be \int_{\R} |\dx v|^2 dx - \g\int_{\R} |v|^2dx \bigg\} \\
&=\sup_{0\leq L'\leq L} A_{\g}(L',\be,\s).
\end{split} \label{AB}
\end{align}
Combining \eqref{Arels} with \eqref{AB}, we get the equality in \eqref{AA02}.

It remains to prove the first inequality in \eqref{AA02}. This is the same argument as in \cite[Lemma 2.3 (iii)]{TW}. We focus on the real-valued case. Let $f\in H^{1}(\T)$ be such that $\int_{\T} f dx = 0$ and $\|f\|_{L^2(\T)}^{2} \leq L$. As $f$ is continuous, the Intermediate Value Theorem on $[-1/2,1/2]\sim \T$ implies there exists $x_0\in [-1/2,1/2]$ such that $f(x_0)=0$. Define $F_{f}:\R\to \R$ by 
\begin{align*}
F_{f}(x)  = 
\begin{cases}
0 \quad &\text{if} \quad x\leq x_0,\\
f(x) \quad& \text{if} \quad x_0 \leq x\leq \frac{1}{2},\\
f(x-1) \quad &\text{if} \quad \frac{1}{2} \leq x\leq 1+x_0,\\
0 \quad &\text{if} \quad x>1+x_0.
\end{cases}
\end{align*}
Then, $F_{f}\in H^{1}(\R)$ and 
\begin{align*}
\int_{\R} |F_{f}(x)|^{p} dx =\int_{\T} |f(x)|^{p}dx \quad \text{and} \quad \int_{\R} (F_{f}'(x))^{2} dx =  \int_{\T} (f'(x))^2 dx 
\end{align*}
for any $1\leq p<\infty$. It then follows that 
\begin{align*}
 \be \s \int_{\T} f^4 dx - \g \be \int_{\T} (f')^2 dx - \g\int_{\T} f^2dx  &= \be \s \int_{\R} F_{f}^4 dx -\g \be \int_{\R} (F_{f}')^2 dx - \g\int_{\R} F_{f}^2dx \\
 &  \leq B_{\g, \R}(L,\be,\s).
\end{align*}
As $f$ was arbitrary, we have shown the first inequality in \eqref{AA02}. To extend this to the complex-valued case, see \cite[Lemma 2.3 (iii)]{TW}.
\end{proof}

Next, we state a Lipschitz-type property of the map $L\mapsto A_{\g}(L,\be,\s)_{+}$.
\begin{lemma}
Fix $\g,\be,\s>0$. Then, 
\begin{align}
|A_{\g}(L_1 , \be, \s)_{+}-A_{\g}(L_2, \be, \s)_{+}| \leq 4 \be \s^2 A_0^{\g} \max(L_1^2, L_2^2) |L_1- L_2| \label{ALip}
\end{align} for any $L_1,L_2\in \R$.
\end{lemma}

\begin{proof}
 We may assume that $L_1 >L_2$ and consider a number of cases.  First, since $A_{\g}(L, \be,\s)_{+}=0$ if $L\leq L_0 =\big(\frac{\g}{\be\s^2A_0^{\g}}\big)^{\frac12}$, we may assume that $L_1 >L_0$. If $L_2\geq L_0$, then \eqref{Arescale} gives

 \begin{align*}
A_{\g}(L_1 , \be, \s)_{+}-A_{\g}(L_2, \be, \s)_{+} &= \be \s^2 A_0^{\g} (L_1^3-L_2^3) -\g (L_1-L_2) \\&\leq 2\be \s^2 A_0^{\g} (L_1^2 +L_2^2) (L_1-L_2) -\g (L_1-L_2),
\end{align*} 
which implies \eqref{ALip}. If instead $L_2 <L_0$, then \eqref{Arescale} also gives

\begin{align*}
A_{\g}(L_1 , \be, \s)_{+}-A_{\g}(L_2, \be, \s)_{+}  &= A_{\g}(L_1 , \be, \s)  \\
& = A_{\g}(L_1 , \be, \s) - A_{\g}(L_0 , \be, \s) \\
& \leq 4\be \s^2 A_0^{\g} L^2_1 (L_1-L_0) - \g (L_1 - L_0) \\
& \leq 4\be \s^2 A_0^{\g} L^2_1 (L_1-L_2) .
\end{align*}
This completes the proof.
\end{proof}

Finally, we will need some information about optimisers for \eqref{Adef}.

\begin{lemma}\label{LEM:Qbe}
There exists $Q\in H^{1}(\R;\R)$, $\|Q\|_{L^{2}(\R)}=1$, even, positive, and decaying exponentially as $|x|\to \infty$ such that $Q$ is an optimiser for  $E_{1,\frac 12, \M}(v)$
under the constraint $v\in H^{1}(\R)$ with $\|v\|_{L^2(\R)}^{2}\leq 1$. Furthermore, the following hold true:

\noi
\textup{(i)} If $R\in H^{1}(\R)$ is such that $\|R\|_{L^2(\R)}^{2}\leq 1$ and is an optimiser for $E_{1,\frac 12, \CC}$, then there exist $x_{R}\in \R$ and $\ta \in [0,2\pi)$ such that $R(x) = e^{i\ta} Q(x-x_{R})$. Similarly, if $R$ is an optimiser for $E_{1,\frac 12, \R}$, then there exist $x_{R}\in \R$ and $\mathfrak{s}\in \{-1,1\}$ such that $R(x) = \mathfrak{s} Q(x-x_R)$.
In particular, 
\begin{align}
\sup_{ \substack{v\in H^{1}(\R; \M) \\ \| v\|_{L^{2}(\R)}^{2} \leq 1}} E_{1,\frac 12, \M}(v)  =\sup_{ \substack{v\in H^{1}(\R; \M) \\ \| v\|_{L^{2}(\R)}^{2} = 1}} E_{1,\frac 12, \M}(v)=  A_0, \label{Eopteq}
\end{align}
and the sets of optimisers for both problems coincide.

\noi
\textup{(ii)}  Let $L,\be,\g,\s>0$ be such that $L>L_{0}:= \big( \frac{\g}{\be \s^2 A_0^{\g}}\big)^{\frac 12}$.  Define 
\begin{align*}
Q_{L,\g}(x) : = L^{\frac 12}T_{\s L}^{-1}T_{2\g}Q(x).
\end{align*}
If $R \in H^{1}(\R; \CC)$ is such that $\|R\|_{L^2(\R)}^{2} = L$ and $R$ is an optimiser for $A_{\g}(L,\be,\s)$ in \eqref{Adef}, then there exist $x_{R}\in \R$ and $\ta\in [0,2\pi)$ such that 
\begin{align}
R(x)  = e^{i\ta} Q_{L,\g}(x-x_{R}). \label{RC}
\end{align}
Similarly, if $R\in H^{1}(\R;\R)$ is an optimiser for $A_{\g}(L,\be,\s)$, then  there exist $x_{R}\in \R$ and $\mathfrak{s}\in \{-1,1\}$ such that
\begin{align}
R(x)  = \mathfrak{s} Q_{L,\g}(x-x_{R}). \label{RR}
\end{align}
In particular, the choices $x_{R}$, $\ta$, and $\mathfrak{s}$ do not depend on $\be, L, \g,\s$.
\end{lemma}
\begin{proof}
By \cite[Lemma 2.4]{TW}, there exists $Q\in H^{1}(\R;\R)$, $\|Q\|_{L^2(\R)}=1$, which is an optimiser for $E_{1,\frac 12, \M}$ for both choices of $\M\in \{\R,\CC\}$. Moreover, they also prove that every optimiser must have $L^2$-norm equal to one and must be a translated and phase rotated (in the complex-valued case) version of $Q$. The real-valued case follows from these arguments. 

We claim that $Q$ can be chosen in such a way that it is even, positive and exponentially decaying. 
That $Q$ can be taken as even follows by showing that its symmetric decreasing rearrangement is also an optimiser. This follows from the P\'olya--Szeg\accent"7D o inequality. For positivity and the exponential decay, we argue similarly to \cite[Appendix A]{Frank}.

To show \eqref{Eopteq}, we note that 
\begin{align*}
\sup_{\|v\|_{L^2}\leq 1} E_{1,\frac 12, \M}(v) = E_{1,\frac 12, \M}(Q).
\end{align*} 
On the other hand, we clearly have 
\begin{align*}
\sup_{\|v\|_{L^2}= 1} E_{1,\frac 12, \M}(v) \geq   E_{1,\frac 12, \M}(Q).
\end{align*} 
Combining these we see that 
\begin{align*}
\sup_{\|v\|_{L^2}\leq 1} E_{1,\frac 12, \M}(v) \leq \sup_{\|v\|_{L^2}=1} E_{1,\frac 12, \M}(v).
\end{align*}

As the reverse inequality is trivially true, we obtain the first equality in \eqref{Eopteq}, while the second equality is just the definition of $A_0^{\frac 12}$ in \eqref{A0}. The sets of optimisers for both problems are equal, since this is directly implied by the classification of the optimisers in part (i). 

We move on to part (ii). We first note that if $u$ is an optimiser for the problem \eqref{A0} with $\g=\frac 12$, then 
$$u_{L}(x) : =  L^{\frac 12} T_{\s L}^{-1}T_{2\g}u(x) = \tfrac{L \s^{\frac 12}}{  (2\g)^{\frac 12}}u( \tfrac{L\s}{2\g} x)$$
 is an optimiser for \eqref{Adef}. This follows from \eqref{Arescale}. 
Moreover, the reverse is true: if $u_{L}$ is an optimiser for \eqref{Adef}, then $u(x) : = L^{-\frac 12}T_{\s L}T^{-1}_{2\g}u_{L}(x)$ is an optimiser for \eqref{A0} with $\g=\frac 12$. The representations of the optimisers in \eqref{RC} and \eqref{RR} and the independence of the symmetry parameters $x_{R}$, $\ta$, and $\mathfrak{s}$ of $\be$ follow from part (i).
\end{proof}

We will use the following special case of Lemma~\ref{LEM:Qbe} which amounts to choosing $L\be^{-\frac12}$ in place of $L$. Namely,
\begin{align}
Q_{\be,L,\g}(x) :=Q_{L\be^{-\frac 12},\g}(x)= L\be^{-\frac 12}  (\tfrac{\s}{2\g})^{\frac 12} Q(  \tfrac{\s}{2\g} L \be^{-\frac{1}{2}} x) \label{Qbe}
\end{align}
is an optimiser for $A_{\g}(L\be^{-\frac 12} , \be ,\s)$.

\begin{lemma}[Stability of optimisers for $\EE_{\be,\R}$]\label{LEM:Stability}
Let $L,\be, \s>0$ be such that $L>x_0(\s)$, where 
\begin{align}
x_0 = x_0 (\s) := \frac{1}{ \s \sqrt{2A_0}} \label{x0}
\end{align}
is the positive root of the function  $x\mapsto A_{\frac 12}(x\be^{-\frac 12} , \be ,\s)$, and let $\g\in (\frac 14, \frac 12]$.
Then, there exists $\eta_0>0$ such that the following holds:  for all $0<\eta<\eta_0$, there exists $\mathfrak{e}(\eta)>0$
with $\ef(\eta)\to 0$ as $\eta\to 0$ such that for all $u\in H^{1}(\R)$, $u\neq 0$, if 
\begin{align}
|M(u) -L\be^{-\frac 12}|< \eta L \be^{-\frac{1}{2}} \quad 
\text{and} \quad A_{\g}(L\be^{-\frac 12},\be,\s)_+-\eta \be^{-\frac 12}<\EE_{\be,\s,\g , \R}(u), 
\label{Stabu}
\end{align}
then there exist $y_0\in \R$ and $\ta\in [0,2\pi)$
such that
\begin{align}
\| u - e^{i\ta}Q_{\be,L,\g}(x-y_0) \|_{H_{\be}^{1}(\R)} <\mathfrak{e}(\eta)\be^{-\frac 14}. \label{Stabu2}
\end{align}
Moreover, $\eta_0=\eta_0(\s,L)$ and $\mathfrak{e}(\eta)$ 
are independent of $\be>0$ and of $\g\in (\frac 14,\frac 12]$.
\end{lemma}

\begin{proof}
We first prove a similar stability statement, which we call \textsf{(Stab1)}, for the optimisation problem \eqref{A0} with $\g=\frac 12$, namely: there exists $\eta_0>0$ such that the following holds: for all $0<\eta<\eta_0$, there exists $\mathfrak{e}(\eta)>0$ with $\mathfrak{e}(\eta)\to 0$ as $\eta\to 0$ such that for all $u\in H^{1}(\R)$, $u\neq 0$, if 
\begin{align*}
M(u) \leq 1+ \eta \quad \text{and} \quad E_{1,\frac 12,\M}(u) >A_0-\eta,
\end{align*}
then there exist $y_0\in \R$ and $\ta\in [0,2\pi)$ such that 
\begin{align*}
\|u - e^{i\ta}Q(\cdot - y_0) \|_{H^{1}}<  \mathfrak{e}(\eta).
\end{align*}
Suppose, in order to obtain a contradiction, that \textsf{(Stab1)} does not hold. Then, there is a sequence $(u_n)$ in $H^{1}(\R)$, $u_n \neq 0$ such that 
\begin{align}
M(u_n) \leq  1+\tfrac 1n \quad \text{and}  \quad  E_{1,\frac 12, \M}(u_n)\geq  A_0 -\tfrac 1n, \label{Evn0}
\end{align}
and there is a $\dl>0$ such that for all $n\in \N$,
\begin{align}
\inf_{y_0 \in \R, \, \ta\in [0,2\pi)} \| u_n -e^{i\ta} Q(\cdot - y_0)\|_{H^{1}}>\dl. \label{Eun}
\end{align}
Let $\ld_n = (1+\frac{1}{n})^{1/2}$ and $v_n : = \ld_{n}^{-1} u_n$. Then, $v_n \in H^{1}$, $v_n\neq 0$, $M(v_n)\leq 1$,  and we claim that 
\begin{align}
\lim_{n\to \infty} E_{1,\frac 12, \M}(v_n) = A_0,  \label{Evn}
\end{align}
and there is $n_0=n_0 (\dl)$ sufficiently large such that for all $n\geq n_0$,
\begin{align}
 \inf_{y_0 \in \R, \, \ta\in [0,2\pi)} \| v_n -e^{i\ta} Q(\cdot - y_0)\|_{H^{1}}>\tfrac{\dl}{2}. \label{Evn2}
\end{align}
First, it follows from \eqref{Evn0} that $\int |\dx u_n|^{2}dx$ is uniformly bounded in $n$, and thus by the Gagliardo--Nirenberg inequality, both $\int |\dx v_n|^2 dx$ and $\int |v_n|^4 dx$ are also uniformly bounded in $n$. Now since $\ld_n\to1$ as $n\to\infty$, the triangle inequality and \eqref{Eun} prove \eqref{Evn2}.
For \eqref{Evn}, we note that 
\begin{align*}
E_{1,\frac 12, \M}(u_n) = E_{1,\frac 12,\M}(v_n)  + \ld_n^2 (\ld_n^2-1) \int |v_n|^{4}dx  + (\ld_{n}^{2}-1)E_{1,\frac 12, \M}(v_n),
\end{align*}
and thus \eqref{Evn} follows from \eqref{Evn0}, $\ld_n \to 1$, and that $E_{1,\frac 12, \M}(v_n)\leq A_0$ for all $n$.

Now, from \eqref{Eopteq}, we see that $(v_n)$ is an optimising sequence for $A_0$.  It follows from the proof in \cite[Lemma 2.4]{TW} that, up to a subsequence, there are $(x_n)$ and $\psi\in H^{1}$, $M(\psi)=1$, such that 
\begin{align*}
\| v_n (\cdot + x_n) -\psi\|_{H^{1}}\to 0,
\end{align*}
and $\psi$ is an optimiser for $A_0$.\footnote{{Strictly speaking, the $H^{1}$ convergence of optimising sequences is not shown in  \cite[Lemma 2.4]{TW}. However, this follows since it is known that in the profile decomposition, the remainder $r_n^{1}$ satisfies $r_n^{1}(\cdot +x_n) \to 0$ weakly in $H^1$. See for instance \cite[Theorem 4.6]{KV} and the discussion preceding it. Since $\|v_n (\cdot +x_n)\|_{H^1}\to \|\psi\|_{H^1}$ (which follows from $M(v_n)\leq 1=M(\psi)$, the Gagliardo--Nirenberg inequality, \eqref{Evn}, and $E_{1,\frac 12,\M}(\psi)=A_0$), a Radon--Riesz argument implies $r_n^1 (\cdot +x_n) \to 0$ strongly in $H^{1}$. This gives the claimed strong $H^1$-convergence of $v_n (\cdot + x_n)$  to $\psi$.}
}
Now from Lemma~\ref{LEM:Qbe} (i), there are $y_0$ and $\ta$ such that $\psi= e^{i\ta} Q(\cdot -y_0)$. Thus, 
\begin{align*}
\| v_n (\cdot + (x_n+y_0)) -e^{i\ta}Q\|_{H^1}\to 0
\end{align*}
as $n\to \infty$, which contradicts \eqref{Evn2}. This completes the proof of \textsf{(Stab1)}.

Let $u\in H^{1}(\R)$, $u\neq 0$, satisfy \eqref{Stabu} for some $\eta>0$.
Define
\begin{align}
v(x)   =    (L\be^{-\frac 12})^{-\frac 12} T_{\s L \be^{-\frac 12}} \circ T_{2\g}^{-1} u(x).     
 \label{vtou}
\end{align}
Then, $|M(v) - 1| <\eta$ and 
\begin{align*}
\EE_{\be, \s, \g, \R}(u) = L\be^{-\frac 12}\{ \tfrac{\s^2 L^2}{2\g} E_{1,\frac{1}{2}, \M}(v)  - \g M(v)\},
\end{align*}
and since $L>x_0$ and by \eqref{Arescale} and \eqref{AA01}, we have
\begin{align*}
\tfrac{\s^2 A_0 L^2}{2\g}-\g -\tfrac{\eta}{L} < \tfrac{\s^2 L^2}{2\g} E_{1,\frac 12,\M}(v)- \g M(v)
\end{align*}

and hence by $M(v) > 1-\eta$, we have
\begin{align*}
A_0 -   \eta \tfrac{2\g(\g+L^{-1})}{\s^2 L^2} < E_{1,\frac 12,\M}(v).
\end{align*}
As $\g\in (\frac 14,\frac{1}{2}]$, we further obtain
\begin{align*}
A_0 -   \eta \tfrac{L+2}{2\s^2 L^3} < E_{1,\frac 12,\M}(v).
\end{align*}
Up to making $\eta_0$ smaller, we can apply \textsf{(Stab1)} with $\wt{\eta}: = \max(1, \frac{L+2}{2 \s^2 L^3}) \eta$. %
We then get $\wt{\mathfrak{e}}(\wt{\eta})$, $\wt{y}_0\in \R$ and $\ta\in [0,2\pi)$ for which
\begin{align*}
\| v- e^{i\ta} Q(\cdot - \wt{y}_0)\|_{H^{1}}<\wt{\mathfrak{e}}(\wt{\eta}).
\end{align*}
With $\mathfrak{e}(\eta) : =\wt{\mathfrak{e}}(\wt{\eta})L^{\frac 12} \max(1,2\s L)$ and passing back to $u$ using the rescaling \eqref{vtou} and \eqref{Qbe} and the fact that  for any $\ld>0$ it holds that
\begin{align*}
\|u(\ld \be^{\frac 12} x)\|_{H^1} \geq \frac{\min(1,\ld)}{(\ld \be^{\frac 12})^{\frac 12}}  \|u\|_{H^{1}_{\be}},
\end{align*} and $\g>\frac 14$,
we obtain \eqref{Stabu2} with $y_0 : = \frac{2\g \be^{1/2}}{L\s}\wt{y_0}$.
\end{proof}

We now give a version of Lemma~\ref{LEM:Stability} in the periodic case.  For $u:\T\to \mathbb{C}$, $a\in \T$, we let $(\tau_{a}u)(x)= u(x-a)$ for $x-a\in \T$.  Let $\chi \in C^\infty_c(\R)$ be a nonnegative radially decreasing cutoff function such that $\chi(x) \equiv 1$ for $|x| < \frac14$ and $\chi(x) \equiv 0$ for $|x| > \frac 38$. For $\be, \g, L >0$, define the function 
\begin{align}
    Q^{\chi}_{\be,L,\g}(x) = \chi(x) Q_{\be,L,\g}(x). \label{Qrho}
\end{align}
    Since $\supp(Q^{\chi}_{\be,L,\g}) \subseteq [-\frac38, \frac38]$, we see $Q^{\chi}_{\be,L,\g} \in C^\infty(\T)$. 

\begin{lemma}\label{LEM:StabilityT}
Let $L,\s>0$ be such that $L>x_0(\s)$. 
Then, there exist $\eps_0(\s, L)>0$, $\eta_0>0$, and $\mathfrak{e}(\eta)>0$, defined for $0<\eta<\eta_0$, not depending on $\eps$, and with $\ef(\eta)\to 0$ as $\eta\to 0$, such that the following holds: for all $0<\eps<\eps_0(\s,L)$, $\g=\frac{1-\eps}{2}$, and $0<\eta<\eta_0$, there exists $\be_0 = \be_0(\s,L, \eta)>0$ such that for all $0<\be <\be_0$ and all $u\in H^{1}(\T)$, $u\neq 0$, $\int_{\T}u \, dx = 0$, if 
\begin{align}
|M(u) -L\be^{-\frac 12}|< \eta L \be^{-\frac{1}{2}} \quad 
\text{and} \quad A_{\g}(L\be^{-\frac 12},\be,\s)_+-\eta \be^{-\frac 12}<\EE_{\be,\s, \g, \T}(u), 
\label{StabuT}
\end{align}
then there exist $y_0\in [-\frac 12,\frac 12)$ and $\ta\in [0,2\pi)$
such that
\begin{align}
\| u - e^{i\ta}\tau_{y_0}Q^{\chi}_{\be,L, \frac 12} \|_{H_{\be}^{1}(\T )} <C(\s,L)[\mathfrak{e}(\eta)+\eps]\be^{-\frac 14}. \label{Stabu22}
\end{align}
\end{lemma}
\begin{proof}

Since $2\g=1-\eps\leq 1$ and $\g\leq \frac 12$, \eqref{Arescale} with \eqref{AA01} imply that
\begin{align*}
A_{\g}(L\be^{-\frac 12},\be, \s) = L\be^{-\frac 12}\Big(\tfrac{\s^{2} A_0 L^{2}}{2\g}-\g\Big) \geq \big(\s^{2} A_0 L^{2}-\tfrac 12\big) L\be^{-\frac 12}.
\end{align*}
Choosing $\eps_0(\s,L)\leq \frac 12$ small enough so that $\s^{2} A_0 L^2 -\frac 12 > \eps_0 (\s^2 A_0 L^2 +1)$, which is possible since $L>x_0(\s)$, we obtain
 \begin{align*}
A_{\g}(L\be^{-\frac 12},\be, \s)  \geq \tfrac{\eps_0}{2}(1+\s^2 A_0 L^2) L\be^{-\frac 12}.
\end{align*}
Then, by reducing $\eta_0$ if necessary, we obtain
\begin{align*}
\EE_{\be,\s,\g,\T}(u)  \geq \tfrac{\eps_0}{2}(1+\s^2 A_0 L^2) L\be^{-\frac 12} - \eta \be^{-\frac 12} \geq \tfrac{\eps_0}{4} L\be^{-\frac 12}(1+\s^2 A_0 L^2).
\end{align*}

Then, by recalling the definition \eqref{BTdef} (note that $\EE_{\be,\s,\g,\T}(u)>0$) and using \eqref{GNSI} on $[-\frac 12,\frac 12]$ (recall that $\int_{\T}u\,dx=0$) and the first bound in \eqref{StabuT}, we obtain
\begin{align*}
\g \|u\|_{H^{1}_{\be}}^{2} < \be \s \|u\|_{L^4}^{4} &\leq 2C_{\textup{GNS}}(4)\, \be \s \|\dx u\|_{L^2} \|u\|_{L^2}^{3}  \leq  2C_{\textup{GNS}}(4)\,\s (2L)^{\frac 32} \be^{-\frac 14} \|u\|_{H^{1}_{\be}}
\end{align*}
and hence, since $\g>\frac 14$,
\begin{align}
\| u\|_{H^{1}_{\be}(\T)}^2 \leq \big(8C_{\textup{GNS}}(4)\,\s (2L)^{\frac 32}\big)^2 \be^{-\frac 12} \leq C(\s,L)\be^{-\frac 12},\label{Stabu11}
\end{align}
where the constant $C(\s,L):= \max\big(1, L^{-1}, (8C_{\textup{GNS}}(4)\s (2L)^{\frac 32})^2\big)$ is uniform in $0<\eps<\eps_0$.
We want to extend $u$ to a function $U:\R\to \mathbb{C}$.  For $N\in \N$, $N\geq 2$ to be chosen later, set 

\begin{align}
B_{-}: = [-\tfrac{1}{2}, -\tfrac{1}{2}+\tfrac{1}{2N}] \quad \text{and} \quad B_{+}: = [\tfrac{1}{2}-\tfrac{1}{2N}, \tfrac{1}{2}].
\end{align}
For $n\in \{0,\ldots, N-1\}$, define 
\begin{align*}
g(n) : = \| u\|_{H^{1}_{\be}(J_{n})}^{2} 
\end{align*}
where $J_{n} : = [-\frac 12 + \frac{n}{N}, -\frac 12  + \frac{n+1}{N}]$. Then, from \eqref{Stabu11} we have
\begin{align*}
\sum_{n=0}^{N-1} g(n)  = \|u\|_{H^{1}_{\be}(\T)}^{2} \leq C(\s,L)\be^{-\frac 12}. 
\end{align*}
It follows that 
\begin{align}
\min_{0\leq n \leq N-1}g(n)\leq \tfrac{C(\s,L)}{ N\be^{\frac 12}}. \label{Stabu12}
\end{align}
Set 
\begin{align*}
n_{\ast} : = \min\{ n\in \{0,\ldots, N-1\}\, :\, g(n) = \min_{0\leq n'\leq N-1}g(n')\}
\end{align*}

and define $u_{\ast} : = \tau_{-s_{\ast}} u$, where $s_\ast:=\frac{1}{N}(n_{\ast}+\frac 12)$, i.e.\ $u_\ast(x)=u(x+s_\ast)$. 
Let $\chi_{N}\in C_{c}^{\infty}(\R)$ be such that $0\leq \chi_N\leq 1$, $\chi_{N}\equiv 1$ on $[-\frac 12+\frac{1}{2N},\frac 12 -\frac{1}{2N}]$,  $\supp \chi_{N} \subset [-\frac 12,\frac 12]$, and $|\dx \chi_{N}|\les N$. We then define
\begin{align}
U (x) : = \chi_{N}(x) u_{\ast}(x), \quad x\in \R, \label{StabU}
\end{align}
with $u_{\ast}$ above given by its periodic extension to $\R$.

We now compare relevant norms of $u_\ast$ and $U$. 
First, by \eqref{Stabu12}, we have
\begin{align}
\bigg| \int_{\R} |U(x)|^2 dx - \int_{\T} |u_{\ast}(x)|^2 dx \bigg| &\leq \int_{B_{-}\cup B_{+}} (1-\chi_{N}(x)^2) |u_{\ast}(x)|^2 dx  \notag \\
& \leq \int_{B_{-}\cup B_{+}}  |u_{\ast}(x)|^2 dx  \notag \\
& \leq 2 g(n_{\ast}) \notag  \\
& \leq 2C(\s,L) (N\be^{\frac 12})^{-1}. \label{StabUL2}
\end{align}
Similarly, we have 

\begin{align}
&\be \bigg| \int_{\R} |\dx U(x)|^2 dx - \int_{\T} |\dx u_{\ast}(x)|^2 dx \bigg|  \notag  \\
& \leq \be \int_{B_{-}\cup B_{+}} (1-\chi_{N}^2)  |\dx u_{\ast}(x)|^2 dx + \be \int_{B_{-}\cup B_{+}} (\dx \chi_{N})^2 |u_{\ast}|^2 dx + 2\be \int_{B_{-}\cup B_{+}} | \chi_{N}\dx \chi_{N}| |u_{\ast}| |\dx u_{\ast}| dx  \notag \\
& \les  \| u\|_{H^{1}_{\be} (J_{n_{\ast}})}^{2} + \be N^{2} \| u\|_{L^{2}(J_{n_{\ast}})}^{2} + \be^{\frac 12} N  \| u\|_{L^{2}(J_{n_{\ast}})}   \| u\|_{H^{1}_{\be}(J_{n_{\ast}})} \notag \\
&\les C(\s,L) \Big\{  \tfrac{1}{N\be^{\frac 12}} + N\be^{\frac 12} +1   \Big\}. \label{StabUH1}
\end{align}
To shorten notation, let $[u]_{J_{\ast}}:= \frac{1}{|J_{ n_{\ast}}|} \int_{J_{n_{\ast}}} u  \, dx$ which, by Cauchy--Schwarz and \eqref{Stabu12}, satisfies 
\begin{align}
|[u]_{J_{\ast}}| \les N^{\frac 12} \| u\|_{L^{2}(J_{n_{\ast}})} \les \be^{-\frac 14}. \label{Stabumean}
\end{align}
Then, by \eqref{Stabu12} and \eqref{GNSI}, 

\begin{align}
\be  \bigg| \int_{\R} | U(x)|^4 dx - \int_{\T} | u_{\ast}(x)|^4 dx \bigg| & \les \be \int_{B_{-}\cup B_{+}} |u_{\ast}|^{4} dx   \notag  \\
& \les \be \| u -[u]_{J_{\ast}}\|_{L^{4}(J_{n_{\ast}})}^{4}  + \be |J_{n_{\ast}}| |[u]_{J_{\ast}}|^{4} \notag \\
& \les \be^{\frac 12} \| u \|_{H^{1}_{\be} (J_{n_{\ast}})} \| u -[u]_{J_{\ast}}\|_{L^{2}(J_{n_{\ast}})}^{3} +  N^{-1}  \notag\\
&\les \tfrac{1}{N^2 \be^{\frac 12}} + N^{-1} \notag \\
&\les \tfrac{1}{N\be^{\frac 12}} + N^{-1}. \label{StabUL4}
\end{align}
Therefore, by combining \eqref{StabUL2}, \eqref{StabUH1}, and \eqref{StabUL4}, the conditions \eqref{StabuT} yield for $U$: 

\begin{align}
|M(U) -L\be^{-\frac 12}| < ( \eta L +C_{\ast}(\s,L)N^{-1})\be^{-\frac 12} ,  \label{MU}  \\
 A_{\g}(L\be^{-\frac 12},\be,\s)_+-(\eta +C_{\ast}(\s,L)\{ N^{-1}+ \be^{\frac 12}+N\be \}  ) \be^{-\frac 12}<\EE_{\be,\s, \g, \R}(U), \label{EU}
\end{align}
for some constant $C_\ast(\s,L)\geq C(\s,L)$ depending only on $\s$ and $L$.

By choosing
\begin{align}
N:= \bigg\lceil \frac{3 C_\ast(\s,L)^{2}}{\eta}\bigg\rceil \quad \text{and} \quad \be_0 := \frac{\eta^2}{12\, C_\ast(\s,L)^3}, \label{Nbe0}
\end{align}
we see that for all $0<\be <\be_0$ and $0<\eta<1$,
\begin{align*}
C_\ast(\s,L) \{ N^{-1} +\be^{\frac 12}+N\be \} \leq \eta \quad \text{and} \quad C_\ast(\s,L)N^{-1}\leq \eta L.
\end{align*}
Consequently, \eqref{MU} and \eqref{EU} imply
\begin{align}
|M(U) -L\be^{-\frac 12}| <2\eta L\be^{-\frac 12} ,  \label{MU1}  \\
 A_{\g}(L\be^{-\frac 12},\be,\s)_+-2\eta  \be^{-\frac 12}<\EE_{\be,\s, \g, \R}(U). \label{EU1}
\end{align}

In particular, since $u_\ast-U=(1-\chi_N)u_\ast$ is supported in $B_-\cup B_+$, viewing $U$ as a function on $\T\cong[-\frac 12,\frac 12)$, we have from \eqref{Stabu12} and \eqref{Nbe0} that
\begin{align}
\| u_\ast - U\|_{H^{1}_{\be}(\T)} \leq \wt{C}(\s,L) \eta^{\frac 12} \be^{-\frac 14}. \label{uUcompare}
\end{align}

Now, applying  Lemma~\ref{LEM:Stability} (with $2\eta$ in place of $\eta$) for $U$ we find that there exist $y_0\in \R$ and $\ta \in [0,2\pi)$ such that 
\begin{align}
\| U - e^{i\ta} Q_{\be,L,\g}(\cdot -y_0)\|_{H^{1}_{\be}(\R)} <\mathfrak{e}(2\eta) \be^{-\frac 14}. \label{Usoliton}
\end{align}
We now claim that in fact $y_0\in (-\frac 12,\frac 12)$. 
Indeed, if instead $y_0\geq \frac 12$, then by definition of $U$ and the fact that $Q_{\be,L,\g}$ is an even function,  we would have
\begin{align*}
\| U - e^{i\ta} Q_{\be,L,\g}(\cdot - y_0)\|_{L^2(\R)}^{2}  \geq \int_{\frac 12}^{\infty} |Q_{\be,L,\g}(x-y_0)|^{2}dx \geq \int_{0}^{\infty}  |Q_{\be,L,\g}(x)|^{2}dx =\tfrac 12 L\be^{-\frac 12}.
\end{align*}
As $\ef(2\eta)\to 0$ as $\eta\to 0$, we obtain a contradiction to \eqref{Usoliton} by reducing $\eta_0>0$ if necessary, depending only on $\s$ and $L$ but not on $\be$. Similarly, if $y_0\leq -\frac 12$, we would have 
\begin{align*}
\| U - e^{i\ta} Q_{\be,L,\g}(\cdot - y_0)\|_{L^2(\R)}^{2}  \geq \int_{-\infty}^{-\frac 12} |Q_{\be,L,\g}(x-y_0)|^{2}dx \geq \int_{-\infty}^{0}  |Q_{\be,L,\g}(x)|^{2}dx =\tfrac 12 L\be^{-\frac 12},
\end{align*}
again yielding a contradiction by reducing $\eta_0$, if necessary.

Now we ``remove'' the $\g$-dependence of the soliton in \eqref{Usoliton}. From \eqref{Qbe}, we may write $Q_{\be,L,\g} = T_{2\g}Q_{\be,L,\frac 12}$. Then, since $Q_{\be,L, \frac 12}$ is smooth and exponentially decaying, the mean-value theorem combined with the fact that $\g= \frac{1-\eps}{2}$ with $0<\eps \ll 1$ implies 
\begin{align}
\| Q_{\be,L,\g}  - Q_{\be,L,\frac 12}\|_{H^{1}_{\be}(\R)} \leq C_0(\s, L) \eps \be^{-\frac 14},\label{gQdiff}
\end{align}
for some constant $C_0(\s,L)>0$.
Then, by \eqref{Usoliton}, \eqref{gQdiff}, and the triangle inequality, we find
\begin{align}
\| U - e^{i\ta} Q_{\be,L,\frac 12}(\cdot -y_0)\|_{H^{1}_{\be}(\R)}  \leq \ef(2\eta)\be^{-\frac{1}{4}} +C_0 (\s ,L)\eps \be^{-\frac 14}. \label{Usoliton2}
 \end{align}
 
Similarly, by using the exponential decay of $Q$ (see Lemma~\ref{LEM:Qbe}), a short computation shows that 
 \begin{align}
     \| Q_{\be,L,\frac 12} -Q^{\chi}_{\be,L,\frac 12}\|_{H^{1}_{\be}( \R)} \les e^{-c\be^{-\frac 12}}. \label{Qrhodiff}
 \end{align}

Let $\wt y_0:=y_0+s_\ast$, understood modulo $1$ as an element of $\T\cong[-\frac 12,\frac 12)$, so that $u=\tau_{s_\ast}u_\ast$ and $\tau_{\wt y_0}=\tau_{s_\ast}\tau_{y_0}$. Moreover, if $f\in H^1(\R)$ is supported in an interval of length at most $2$, its periodisation $\sum_{k\in\mathbb{Z}}f(\cdot+k)$ satisfies $\|\sum_{k}f(\cdot+k)\|_{H^{1}_{\be}(\T)}\leq \sqrt 2\,\|f\|_{H^{1}_{\be}(\R)}$. We apply this to $f=U-e^{i\ta}Q^{\chi}_{\be,L,\frac 12}(\cdot-y_0)$, whose periodisation is $U-e^{i\ta}\tau_{y_0}Q^{\chi}_{\be,L,\frac 12}$ on $\T$. Hence, by \eqref{Usoliton2}, \eqref{uUcompare}, and \eqref{Qrhodiff}, we find that
\begin{align*}
\| u-e^{i\ta}\tau_{\wt y_0}&Q^{\chi}_{\be,L,\frac 12}\|_{H^{1}_{\be}( \T)}
= \| u_\ast-e^{i\ta}\tau_{y_0}Q^{\chi}_{\be,L,\frac 12}\|_{H^{1}_{\be}( \T)} \\
& \leq \| u_\ast-U\|_{H^{1}_{\be}(\T)} + \sqrt 2\,\| U -e^{i\ta} Q_{\be,L,\frac 12}(\cdot-y_0)\|_{H^{1}_{\be}(\R)}+\sqrt 2\,\| Q_{\be,L,\frac 12} -Q^{\chi}_{\be,L,\frac 12}\|_{H^{1}_{\be}( \R)}  \\
&\leq C_{1}(\s,L) [ \ef(2\eta)+ \eps +\eta^{\frac 12}] \be^{-\frac 14},
\end{align*}
which implies \eqref{Stabu22} (with $\wt y_0$ in place of $y_0$) upon absorbing the factor $\eta^{\frac 12}$ into $\ef(2\eta)$ and, with an abuse of notation, relabelling $\ef(2\eta)+\eta^{\frac 12}$ as simply $\ef(\eta)$.
\end{proof}

The next result establishes that if two modulated and translated solitons are close (with respect to $\be^{\frac14}\|\cdot\|_{L^2}$), then their parameters must also be close. Note that the opposite direction is easier to establish.

\begin{lemma}\label{LEM:solparam}
Let $\s,L,\g>0$, and write $Q=Q^{\chi}_{\be,L,\g}$. There exist $\be_0>0$ and $C>0$, depending only on $\s$, $L$, and $\g$, such that, for all $0<\be\leq\be_0$, $\al\in\R$, and $y\in\R$,
\begin{align}
|\al|_{2\pi}+\min\big(1,\be^{-\frac12}|y|_{\T}\big)\leq C\be^{\frac14}\|Q-e^{i\al}Q(\cdot-y)\|_{L^2(\T)}, \label{solparam}
\end{align}
where $|\al|_{2\pi}:=\textup{dist}(\al,2\pi\mathbb{Z})$ and $|y|_{\T}:=\textup{dist}(y,\mathbb{Z})$.
\end{lemma}

\begin{proof}
With a slight abuse of notation, we write $Q_o:=Q_{1,L,\g}$, so that $Q_{\be,L,\g}(x)=\be^{-\frac12}Q_o(\be^{-\frac12}x)$ by \eqref{Qbe}. Recall that $Q_o$ is nonnegative, radially decreasing, and has exponential decay. Consider the quantity 
$$ r(y) = \int |Q_o(x-y) - Q_o(x)| dx. $$
Differentiating under the integral sign, we have that 
$$ r'(y) = -\int \mathrm{sgn}(Q_o(x-y)-Q_o(x)) Q_o'(x) dx. $$
Since $Q_o$ is nonnegative and radially decreasing, for $y> 0$, there exists $0 < y_* < y$ such that $-\mathrm{sgn}(Q_o(x-y)-Q_o(x)) = \mathrm{sgn} (y_*-x)$. Moreover, $y_*$ is nondecreasing in $y$. Therefore, for $y_1 > y_2$, 
$$ r'(y_1) - r'(y_2) = 2 \int_{y_*(y_2)}^{y_*(y_1)} Q_o'(x) dx < 0.$$
Moreover, as $y\downarrow 0$, we have that 
$$ r'(y) \to -\int \mathrm{sgn}(x) Q_o'(x) dx = \int |Q_o'(x)| dx > 0,$$
and as $y \to + \infty$, by dominated convergence we have 
$$ r'(y) \to \int Q_o'(x) dx = 0.$$
Since $r(0) = 0$, and $r$ is even, we obtain that 
$$r(y) \ge r'(|y|)|y| > 0. $$
For $R > 0$, define
$$ r_R(y) = \int_{-R}^R |Q_o(x-y) - Q_o(x)| dx.$$
For $R$ big enough, since $Q_o$ and its derivative have exponential decay, we also have that 
$$ r_R'(y) \ge \frac{r'(1)}{2}$$
as long as $0 \le y \le 1$, which implies that 
$$r_R(y) \ge \frac{r'(1)}{2}|y| $$
for $|y| \le 1$. We now move to the bound in $y$ for \eqref{solparam}. When $\be^{-\frac12} |y|_\T \ge 1$, by a simple scaling argument (together with the exponential decay of $Q$, and the fact that $Q_o$ is even and strictly decreasing on $[0,\infty)$) we have that 
$$ \|Q-e^{i\al}Q(\cdot-y)\|_{L^2(\T)} \ge \|Q-Q(\cdot-y)\|_{L^2(\T)} \gtrsim \be^{-\frac14}.$$
When $\be^{-\frac12} |y|_\T \le 1$, we pick the representative modulo $\Z$ with $\be^{-\frac12} |y| \le 1$, and we have that 
\begin{align*} 
\|Q-e^{i\al}Q(\cdot-y)\|_{L^2(\T)} &\ge \|Q-Q(\cdot-y)\|_{L^2(\T)}\\
&\ge \|Q-Q(\cdot-y)\|_{L^2([-\be^\frac12 R, \be^\frac12 R])} \\
&= \be^{-\frac14} \|Q_o-Q_o(\cdot-\be^{-\frac12}y)\|_{L^2([-R, R])} \\
&\gtrsim \be^{-\frac14} \|Q_o-Q_o(\cdot-\be^{-\frac12}y)\|_{L^1([-R, R])} \\
&= \be^{-\frac14} r_R(\be^{-\frac12}y) \\
&\gtrsim \be^{-\frac14} (\be^{-\frac12}|y|_\T),
\end{align*}
as long as $\be^\frac12 (R+1) \le \frac14$, so that $Q=Q_{\be,L,\g}$ and $Q(\cdot-y)=Q_{\be,L,\g}(\cdot-y)$ on $[-\be^\frac12 R, \be^\frac12 R]$.
Putting the last two inequalities together, we get that 
$$ \be^{\frac14}\|Q-e^{i\al}Q(\cdot-y)\|_{L^2(\T)} \gtrsim \min(1, \be^{-\frac12}|y|_\T). $$
We now consider the phase, by taking the imaginary and real parts of $Q-e^{i\al}Q(\cdot-y)$. Since $Q$ is real-valued and nonnegative, 
$$\Im\big(Q-e^{i\al}Q(\cdot-y)\big)=-\sin\al\, Q(\cdot-y).$$ 
Since $\be^{\frac14}\|Q\|_{L^2(\T)}\geq\|Q_o\|_{L^2(-1,1)}=:c_0>0$, we have that $|\sin\al|\leq c_0^{-1}\dl$, where $\dl:=\be^{\frac14}\|Q-e^{i\al}Q(\cdot-y)\|_{L^2(\T)}$. If $\dl\geq c_0$, then $|\al|_{2\pi}\leq\pi\leq\pi c_0^{-1}\dl$. If $\dl<c_0$, then either $|\al|_{2\pi}\leq \frac\pi2c_0^{-1}\dl$ or $|\al - \pi|_{2\pi}\leq \frac\pi2c_0^{-1}\dl<\frac\pi2$. However, in the latter case, we would have that $\cos(\alpha) < 0$, and then 
$$\Re\big(Q-e^{i\al}Q(\cdot-y)\big)\geq Q,$$
and we obtain a contradiction taking $L^2$ norms. 
\end{proof}

One of the key inputs for Sections~ \ref{SEC:convabove0} and \ref{SEC:convabove} is the following orthogonal decomposition around the soliton manifold.

\begin{proposition}\label{orthogonalDecomposition}
   For $\eps > 0$, define 
    \begin{align}
     \mathcal{U}_{\eps}^\be = \bigg\{ u \in L^2(\T): \inf_{x_0 \in \R, \ta \in [0,2\pi]} \be^\frac14\| u - e^{i\ta}Q^{\chi}_{\be,L,\g}(\cdot-x_0)\|_{L^2(\T)} < \eps \bigg\},  \label{Ueps}  
    \end{align}
and define the space
\begin{align}
  V = \bigg\{ f \in L^2(\T): \Im \int f Q^{\chi}_{\beta,L,\g} =0, \quad \Re \int f \partial_x Q^{\chi}_{\beta,L,\g} = 0\bigg\}. \label{Vset}
\end{align}
    
Then, there exists $\beta_0=\be_0(\s,L,\g)>0$ such that for every $0<\beta \le \beta_0$, the map $\Psi: V \times (\R/2\pi\mathbb{Z}) \times \T \to L^2(\T)$,
    \begin{equation} \label{normalBundleInjection}
        \Psi(v,\ta,x_0) = e^{i\ta} v(\cdot - x_0) +  e^{i\ta} Q^\chi_{\beta,L,\g}(\cdot - x_0)
    \end{equation}
    satisfies the following, where the constants $\eps_1,\eps_2,C>0$ below depend only on $\s,L,\g$ (and not on $\be$):
    \begin{enumerate}
        \item There exists $\eps_1 > 0$ such that the map $\Psi$ restricted to the open set
        $$ V_{\eps_1}\times (\R/2\pi\mathbb{Z}) \times \T, \qquad V_{\eps_1} := \{ v\in V:\ \be^\frac14 \| v \|_{L^2} < \eps_1 \}, $$
        is injective (and continuous).
        \item There exists $\eps_2 >0 $ such that $\Psi(V_{\eps_1}\times (\R/2\pi\mathbb{Z}) \times \T) \supseteq \mathcal{U}_{\eps_2}^\be$. Moreover, the inverse map $\Psi^{-1}: \mathcal{U}_{\eps_2}^\be \to V \times (\R/2\pi\mathbb{Z}) \times \T$ is continuous, and there exists $C>0$ such that for every $0<\eps_* \le \eps_2$,
        \begin{equation} \label{coordinatesContractionBound}
            \Psi^{-1}(\mathcal{U}_{\eps_*}^\be) \subseteq V_{C\eps_*}\times (\R/2\pi\mathbb{Z}) \times \T.
        \end{equation}
    \end{enumerate}
\end{proposition}

\begin{proof}
For simplicity of notation, throughout the proof we write $Q = Q^{\chi}_{\be,L,\g}$. Define the map 
\begin{equation}\label{Ptaxdef}
    P_{x_0,\ta} f = f - \frac{\Im \int f e^{-i\ta}Q(\cdot - x_0)}{\|Q\|_{L^2}^2} i e^{i\ta}Q(\cdot-x_0) - \frac{\Re \int f e^{-i\ta}\partial_x Q(\cdot-x_0)}{\|\partial_x Q\|_{L^2}^2} e^{i\ta}\partial_x Q(\cdot - x_0).
\end{equation}

Here and in the rest of the proof, $\jb{f,g}_{\R}=\Re\int_{\T} f\cj{g}\,dx$ denotes the real inner product on $L^2(\T)$. Note that $P_{x_0,\ta}$ is the orthogonal projection, with respect to $\jb{\cdot,\cdot}_{\R}$, onto the real subspace
\begin{align*}
V^{\ta,x_0} := \mathrm{span}_{\R}\big(i e^{i\ta}Q(\cdot-x_0), e^{i\ta}\partial_x Q(\cdot - x_0)\big)^\perp.
\end{align*}
In particular, $\|P_{x_0,\ta}\|_{L^2\to L^2}\leq 1$, $V=V^{0,0}$, and $V^{\ta,x_0}=\{e^{i\ta}f(\cdot-x_0):\, f\in V\}$.

Consider the map $\wt \Psi: V \times \R \times \R \to L^2(\T)$ given by
$$ \wt\Psi(v,\ta,x_0) = P_{\be^{\frac12}x_0,\ta}v  + e^{i\ta} Q(\cdot - \be^\frac12 x_0). $$
Here, the translation parameter $x_0$ is measured in units of $\be^{\frac12}$, which is the spatial scale of $Q$ (see \eqref{Qbe}). With this normalisation, all the estimates below are uniform in $\be$. 
Since $Q$ is smooth, $\wt\Psi$ is continuously Fr\'echet differentiable. Given $(v_*,\ta_*,x_*)\in V\times\R\times\R$, we set $y_*:=\be^{\frac12}x_*$ and
\begin{align*}
Q_*:=e^{i\ta_*}Q(\cdot-y_*), \qquad Q_*':=e^{i\ta_*}\dx Q(\cdot-y_*), \qquad Q_*'':=e^{i\ta_*}\dx^2 Q(\cdot-y_*),
\end{align*}
so that $P_{y_*,\ta_*}f=f-\|Q\|_{L^2}^{-2}\jb{f,iQ_*}_{\R}\, iQ_*-\|\dx Q\|_{L^2}^{-2}\jb{f,Q_*'}_{\R}\, Q_*'$. Differentiating both the coefficients and the vectors in $P_{\be^{1/2}x_0,\ta}v_*$, the differential of $\wt\Psi$ is given by

\begin{align}
D\wt\Psi(v_*,\ta_*,x_*)[v,\ta,x_0] = P_{y_*,\ta_*}v + \ta\big( iQ_* + B_{\ta}(v_*)\big) + x_0\big( -\be^{\frac12}Q_*' + B_{x}(v_*)\big), \label{DPsi}
\end{align}
where
\begin{align*}
B_{\ta}(v_*) & := \frac{\jb{v_*,Q_*}_{\R}\,iQ_* + \jb{v_*,iQ_*}_{\R}\,Q_*}{\|Q\|_{L^2}^2} - \frac{\jb{v_*,iQ_*'}_{\R}\,Q_*' + \jb{v_*,Q_*'}_{\R}\,iQ_*'}{\|\dx Q\|_{L^2}^2}, \\
B_{x}(v_*) & := \be^{\frac12}\,\frac{\jb{v_*,iQ_*'}_{\R}\,iQ_* + \jb{v_*,iQ_*}_{\R}\,iQ_*'}{\|Q\|_{L^2}^2} + \be^{\frac12}\,\frac{\jb{v_*,Q_*''}_{\R}\,Q_*' + \jb{v_*,Q_*'}_{\R}\,Q_*''}{\|\dx Q\|_{L^2}^2}
\end{align*}
are the derivatives of $(\ta,x_0)\mapsto P_{\be^{1/2}x_0,\ta}v_*$ with respect to $\ta$ and $x_0$ at $(\ta_*,x_*)$.

By \eqref{Qbe} and the exponential decay of $Q_{1,L,\g}$ and its derivatives (cf.\ \eqref{Qrhodiff}), we have, for $k=0,1,2$,
\begin{align}
\|\dx^k Q\|_{L^2(\T)} = \be^{-\frac14-\frac k2}\big( \|\dx^k Q_{1,L,\g}\|_{L^2(\R)} + O(e^{-c\be^{-\frac12}})\big) \sim \be^{-\frac14 - \frac k 2}. \label{Qscaling}
\end{align}
Hence, by Cauchy--Schwarz, each of the eight terms in $B_{\ta}(v_*)$ and $B_x(v_*)$ has $L^2$-norm $\les \|v_*\|_{L^2}$. For instance,
$\be^{\frac12}|\jb{v_*,Q_*''}_{\R}|\,\|Q_*'\|_{L^2}\|\dx Q\|_{L^2}^{-2}\leq \be^{\frac12}\|\dx^2 Q\|_{L^2}\|\dx Q\|_{L^2}^{-1}\|v_*\|_{L^2}\les \|v_*\|_{L^2}$.
We endow $V\times\R\times\R$ with the norm $\|(v,\ta,x_0)\|:=\be^{\frac14}\|v\|_{L^2}+|\ta|+|x_0|$, and we denote by $\be^{-\frac14}L^2$ the space $L^2(\T)$ endowed with the norm $\be^{\frac14}\|\cdot\|_{L^2}$. Then, since also $\be^{\frac14}\|Q\|_{L^2}+\be^{\frac34}\|\dx Q\|_{L^2}\les 1$, we have that, as long as $\be^\frac14\| v_*\|_{L^2}\les 1$,
\begin{equation}
    \| D \wt\Psi(v_*,\ta_*,x_*) \|_{V \times \R \times \R \to \be^{-\frac14} L^2 } \les 1. \label{DPsibd}
\end{equation}
We now estimate $\| (D \wt\Psi)^{-1} \|.$ Consider the auxiliary operator 
\begin{equation}\label{auxAdef}
    A[v,\ta,x_0] = v + \ta i Q -\be^\frac12 x_0 \partial_x Q.
\end{equation} 

Since $L^2(\T)=V\oplus \mathrm{span}_{\R}(iQ)\oplus \mathrm{span}_{\R}(\dx Q)$ is an orthogonal decomposition with respect to $\jb{\cdot,\cdot}_{\R}$, the operator $A$ is a bijection from $V\times\R\times\R$ onto $L^2(\T)$ 
and we have
\begin{align*}
    v &= P_{0,0} A[v,\ta,x_0], \\
    \ta &= \frac{\jb{A[v,\ta,x_0],iQ}_{\R}}{\|Q\|_{L^2}^2}=\frac{\Im \int A[v,\ta,x_0] Q}{\|Q\|_{L^2}^2}, \\
    x_0 &= -\be^{-\frac12}\frac{\jb{A[v,\ta,x_0],\dx Q}_{\R}}{\|\partial_x Q\|_{L^2}^2}=-\be^{-\frac12}\frac{\Re \int A[v,\ta,x_0] \partial_x Q}{\|\partial_x Q\|_{L^2}^2}.
\end{align*}
In particular, by \eqref{Qscaling}, $|\ta|\leq \|A[v,\ta,x_0]\|_{L^2}\|Q\|_{L^2}^{-1}\les \be^{\frac14}\|A[v,\ta,x_0]\|_{L^2}$ and $|x_0|\leq \be^{-\frac12}\|A[v,\ta,x_0]\|_{L^2}\|\dx Q\|_{L^2}^{-1}\les \be^{\frac14}\|A[v,\ta,x_0]\|_{L^2}$, so that $\|A^{-1}\|_{\be^{-\frac14}L^2 \to V \times \R \times \R} \les 1$. Moreover, by \eqref{DPsi}, we have that

\begin{align}
    &D\wt\Psi(v_*,\ta_*,x_*)[v,\ta,x_0] - A[v,\ta,x_0] \notag \\
    &= (P_{y_*,\ta_*} - P_{0,0})v \label{vdiff} \\
    &\phantom{=\ }+ \ta \big( i(Q_*-Q) + B_{\ta}(v_*)\big) \label{tadiff}\\
    &\phantom{=\ }+ x_0 \big( -\be^{\frac12}(Q_*'-\dx Q) + B_{x}(v_*)\big). \label{x0diff}
\end{align}

For $v \in V$, we have $\jb{v,iQ}_{\R}=\jb{v,\dx Q}_{\R}=0$, and so, by the mean value theorem and \eqref{Qscaling},
\begin{align*}
    \big| \jb{v,iQ_*}_{\R} \big| &=\big| \jb{v,i(Q_*-Q)}_{\R} \big|
    \leq  \|v\|_{L^2} \big(|\ta_*| \| Q\|_{L^2} + \be^\frac12 |x_*| \|\partial_x Q\|_{L^2}\big)
    \les \be^{-\frac12} (\be^\frac14 \|v\|_{L^2}) \big(|\ta_*| + |x_*|\big),
\end{align*}
and similarly, 
$$
    \big| \jb{v,Q_*'}_{\R} \big| 
    \les \be^{-1} (\be^\frac14 \|v\|_{L^2}) \big(|\ta_*| + |x_*|\big),
$$
from which we obtain
$$\be^{\frac14}\|\eqref{vdiff}\|_{L^2} \les (|\ta_*|+|x_*|)\,\be^\frac14 \| v \|_{L^2}.$$
Similarly, by the mean value theorem, $\be^{\frac14}\|Q_*-Q\|_{L^2}+\be^{\frac34}\|Q_*'-\dx Q\|_{L^2}\les |\ta_*|+|x_*|$, while $\be^{\frac14}(\|B_{\ta}(v_*)\|_{L^2}+\|B_x(v_*)\|_{L^2})\les \be^{\frac14}\|v_*\|_{L^2}$ as shown above. Therefore, there exists $C_1=C_1(\s,L,\g)>0$ such that, as long as $\be^\frac14\|v_*\|_{L^2} + |\ta_*| + |x_*| \leq 1$,
\begin{align}
\| D\wt\Psi(v_*,\ta_*,x_*) - A\|_{V \times \R \times \R \to \be^{-\frac14} L^2 } \leq C_1\big(\be^\frac14\|v_*\|_{L^2} + |\ta_*| + |x_*|\big). \label{DPsiA}
\end{align}
In particular, under the condition $\be^\frac14\|v_*\|_{L^2} + |\ta_*| + |x_*| \leq (2C_1\|A^{-1}\|)^{-1}$,
$$ \| A^{-1} D\wt\Psi(v_*,\ta_*,x_*) - \mathrm{id}\| \leq \| A^{-1}\| \| D\wt\Psi(v_*,\ta_*,x_*) - A\| \leq \tfrac12. $$
This implies that the operator $A^{-1} D\wt\Psi(v_*,\ta_*,x_*)$ is invertible with
$$ \| (A^{-1} D\wt\Psi(v_*,\ta_*,x_*))^{-1} \| \leq 2,$$
which together with invertibility of $A$, implies that
$$ \| D\wt\Psi(v_*,\ta_*,x_*)^{-1} \| \leq 2\|A^{-1}\|\les 1$$
under the same condition.

Therefore, by the inverse function theorem, for every $0<\eps_0 \leq \min\big(1,(4C_1\|A^{-1}\|)^{-1}\big)$ (in particular, $\eps_0$ depends only on $\s,L,\g$), defining the open set
$$ U = \{ (v,\ta,x_0)\in V\times\R\times\R:\ \be^\frac14\|v\|_{L^2} + |\ta| + |x_0| < \eps_0\}, $$
the map $\wt\Psi: U \to \be^{-\frac14}L^2(\T)$ is a homeomorphism onto the open set $\wt\Psi(U)$, and there exists $C \sim 1$, independent of $\be$, such that for every $(v, \ta, x_0), (v', \ta', x_0') \in U$, 
\begin{equation} \label{Lip1}
    \begin{aligned}
    C^{-1} (\be^\frac14\|v-v'\|_{L^2} + |\ta - \ta'| + |x_0 - x_0'|) &\le \be^\frac14 \| \wt\Psi(v, \ta, x_0) -  \wt\Psi(v', \ta', x_0')\|_{L^2}\\
    &\le C (\be^\frac14\|v-v'\|_{L^2} + |\ta - \ta'| + |x_0 - x_0'|),
\end{aligned}
\end{equation}

and moreover
$$\wt\Psi(U) \supseteq \{ u \in L^2(\T): \be^\frac14 \| u - Q \|_{L^2} < C^{-1}\eps_0\} =: B_{C^{-1}\eps_0}. $$
Here we used the quantitative version of the inverse function theorem, see for instance \cite[Chapter I, Lemma 5.4]{Lang}, applied to $F:=A^{-1}(\wt\Psi-Q)$ with $r=\frac12\eps_0$ and $s=\frac12$. Note that all the constants above are independent of $\be$.
Now suppose that $u \in \mathcal{U}^\be_{C^{-1}\eps_0}$, and let $\ta_*, x_*$ be such that 
$$ \be^\frac14\|u - e^{i\ta_*}Q(\cdot - x_*) \|_{L^2} < C^{-1}\eps_0.$$
Then we also have that 
$$ \be^\frac14\|e^{-i\ta_*}u(\cdot + x_*) - Q \|_{L^2} < C^{-1}\eps_0,$$
or equivalently that 
$$ e^{-i\ta_*}u(\cdot + x_*) \in B_{C^{-1}\eps_0}.$$

Therefore, $(v,\ta,x_0):=\wt\Psi^{-1}(e^{-i\ta_*}u(\cdot + x_*)) \in U$ is well defined and satisfies
$$ e^{-i\ta_*}u(\cdot + x_*) = P_{\be^{\frac12}x_0,\ta} v + e^{i\ta}Q(\cdot - \be^\frac12 x_0).$$

By definition of $P$, we have $P_{\be^{\frac12}x_0,\ta} v\in V^{\ta,\be^{\frac12}x_0}=\{e^{i\ta}f(\cdot-\be^{\frac12}x_0):\, f\in V\}$, and so
$$ e^{-i\ta} (P_{\be^{\frac12}x_0,\ta} v)(\cdot + \be^{\frac12}x_0) \in V. $$
Therefore, there exists $$(v^*, \ta^*, x^*) \in V \times (\R/2\pi\mathbb{Z}) \times \T $$
such that
\begin{equation} \label{decomposition1}
    u = e^{i\ta^*}v^*(\cdot - x^*) + e^{i\ta^*}Q(\cdot - x^*)=\Psi(v^*,\ta^*,x^*),
\end{equation}
namely
\begin{align}
    v^* &= e^{-i\ta} (P_{\be^{\frac12}x_0,\ta} v)(\cdot + \be^{\frac12}x_0), \label{decomposition2}\\
    \ta^* &= \ta + \ta_*, \label{decomposition3}\\
    x^* &= x_* + \be^\frac12 x_0. \label{decomposition4}
\end{align}

Note that since $\| P_{\be^{\frac12}x_0,\ta}\|_{L^2 \to L^2} \le 1$, by \eqref{Lip1} applied with $(v',\ta',x_0')=(0,0,0)$ (recall that $\wt\Psi(0,0,0)=Q$), we have
\begin{align}
\be^{\frac14}\|v^*\|_{L^2}\leq \be^{\frac14}\|v\|_{L^2}\leq C\be^{\frac14}\|e^{-i\ta_*}u(\cdot + x_*) - Q \|_{L^2}= C\be^{\frac14}\|u - e^{i\ta_*}Q(\cdot - x_*) \|_{L^2}. \label{decompbound}
\end{align}
We now show that there exists $\eps_1 >0$ such that this representation is unique among those with $\be^{\frac14}\|v^*\|_{L^2}<\eps_1$.
If there are two distinct representations 

$$ e^{i\ta}v(\cdot - \be^\frac12 x_0) + e^{i\ta}Q(\cdot-\be^\frac12 x_0) = u = e^{i\ta'}v'(\cdot - \be^\frac12 x_0') + e^{i\ta'}Q(\cdot-\be^\frac12 x_0') $$
with $\be^\frac14 \|v\|_{L^2}, \be^\frac14\|v'\|_{L^2} \le \eps_1$, then 
$$\be^\frac14 \| e^{i\ta}Q(\cdot-\be^\frac12 x_0) - e^{i\ta'}Q(\cdot-\be^\frac12 x_0')\|_{L^2} \le 2C\eps_1. $$

In particular, by Lemma~\ref{LEM:solparam} above, there exists another constant $C' > 0$ such that, if $2CC'\eps_1<1$, then
$$|\ta - \ta'| + |x_0 - x_0'| \le 2CC'\eps_1, $$
where $\ta-\ta'$ and $\be^{\frac12}(x_0-x_0')$ are understood modulo $2\pi$ and $1$, respectively. Moreover, by the mean value theorem and \eqref{Qscaling}, there exists $C''>0$ such that $\|P_{y,\al}-P_{0,0}\|_{L^2\to L^2}\leq C''(|\al|+\be^{-\frac12}|y|)$ for all $\al,y\in\R$. If $C''(|\al|+\be^{-\frac12}|y|)\leq\frac12$, then $\|P_{y,\al}v\|_{L^2}\geq\frac12\|v\|_{L^2}$ for $v\in V$, and $\|P_{y,\al}P_{0,0}g-g\|_{L^2}\leq\frac12\|g\|_{L^2}$ for $g\in V^{\al,y}$; hence, $P_{y,\al}$ maps $V$ bijectively onto $V^{\al,y}$, and its inverse $P_{y,\al}^{-1}:V^{\al,y}\to V$ has norm at most $2$. Therefore, as long as $2(CC'+1)\eps_1 < \eps_0$ and $2CC'C''\eps_1\leq\frac12$, we have that 

$$ (v, 0, 0), (P_{\be^{1/2}(x_0'-x_0),\ta' -\ta}^{-1}(e^{i (\ta' - \ta)} v'(\cdot - \be^{\frac12}(x_0' - x_0))), \ta' -\ta, x_0' - x_0) \in U, $$
and 

\begin{equation} \label{injectivity0}
    \wt \Psi(v, 0, 0) = \wt \Psi (P_{\be^{1/2}(x_0'-x_0),\ta' -\ta}^{-1}(e^{i (\ta' - \ta)} v'(\cdot - \be^{\frac12}(x_0' - x_0))), \ta' -\ta, x_0' - x_0) = e^{-i\ta}u(\cdot + \be^{\frac12}x_0).
\end{equation} 
Since the map $\wt \Psi$ is injective on $U$, we must have that $\ta'=\ta, x_0'=x_0$, and $v'=v$, i.e.\ the representation is unique. This shows that the map $\Psi$ in \eqref{normalBundleInjection} is injective on $V_{\eps_1}$. Moreover, by uniqueness and by \eqref{decomposition1}, \eqref{decomposition2}, \eqref{decomposition3}, \eqref{decomposition4}, and \eqref{Lip1}, we have that for every $\eps \le \eps_1, $

\begin{align*}
\Psi\big(V_{\eps}\times (\R/2\pi\mathbb{Z}) \times \T\big) \supseteq \mathcal{U}^{\be}_{C^{-1}\eps}
\end{align*}
and so, by injectivity,
\begin{align*}
\Psi^{-1}(\mathcal{U}^{\be}_{C^{-1}\eps})\subseteq V_{\eps}\times (\R/2\pi\mathbb{Z}) \times \T,
\end{align*}
which gives us \eqref{coordinatesContractionBound} for $\eps_2 = C^{-1} \eps_1$ (taking $\eps=C\eps_*$).  We are just left with showing that the map $\Psi^{-1}$ is continuous. Let $u_n \in \mathcal{U}^\be_{\eps_2}$ be a sequence that converges to $u \in \mathcal{U}^\be_{\eps_2}$ in the space $L^2(\T)$. 
Let $\ta,x_0$ be such that 
$$ \be^\frac14\| u - e^{i\ta}Q(\cdot - x_0) \|_{L^2} < \eps_2.$$ Therefore, for $n$ large enough, we also have that 
$$ e^{-i\ta}u_n(\cdot + x_0) \in B_{C^{-1}\eps_0}, $$
and 
$$e^{-i\ta}u_n(\cdot + x_0) \to e^{-i\ta}u(\cdot + x_0). $$
Therefore, by \eqref{decomposition1}, we have that 
$$ u_n = e^{i\ta^*_n}v^*_n(\cdot - x^*_n) + e^{i\ta^*_n}Q(\cdot - x^*_n),$$
and by \eqref{decomposition2}--\eqref{decomposition4}, the map 
$$ u_n \mapsto (v^*_n, \ta^*_n, x^*_n) = \Psi^{-1}(u_n)$$
is continuous; here, $(v^*_n, \ta^*_n, x^*_n) = \Psi^{-1}(u_n)$ by uniqueness, since, for $n$ large enough, $\be^\frac14\| u_n - e^{i\ta}Q(\cdot - x_0) \|_{L^2} < \eps_2$, and so $\be^{\frac14}\|v^*_n\|_{L^2}<C\eps_2=\eps_1$ by \eqref{decompbound} (the same holds for $u$). Therefore, there exists a limit 
$$\lim_{n\to\infty}(v^*_n, \ta^*_n, x^*_n)=(v^*,\ta^*,x^*)$$
such that 
$$ u = e^{i\ta^*}v^*(\cdot - x^*) + e^{i\ta^*}Q(\cdot - x^*), $$
which in particular implies that 
$$ \lim_{n\to\infty}\Psi^{-1}(u_n) = (v^*,\ta^*,x^*) = \Psi^{-1}(u),$$
hence $\Psi^{-1}$ is continuous.
\end{proof}

\subsection{The thresholds for $\be$-finite and admissible pairs}\label{SUBSEC:thresholds}

For $\M\in\{\R,\CC\}$, we define $I_{\M}:(0,\infty)\to[0,\infty)$ by
\begin{align}
I_{\M}(y):=
\begin{cases}
\frac{(c_{\M}-2y)^2}{8y} & \text{if } 0<y<\frac{c_{\M}}{2},\\
0 & \text{if } y\geq \frac{c_{\M}}{2}.
\end{cases}
\label{IMdef}
\end{align}

\begin{definition}\rm \label{DEF:admis}
 We define the set $\mathcal{G}\subset (0,\infty)^2 $ by
\begin{align*}
\mathcal{G} := \GG_{1}\cup \GG_{2}= \{ (\s, K) :  K>x_{0}(\s) \,\, \text{and} \,\, G(\s,K)<-I_{\M}(K)\} \cup\{ (\s,K) \, :\,  K\leq x_{0}(\s)\}
\end{align*}
and call $\mathcal{G}$ \textit{the set of admissible pairs}, where 
\begin{align}
G_{\M}(\s, K)   = \max_{x\in [x_0(\s), K)}\big[ x\big(\s^2A_0x^2-\tfrac12\big) - I_{\M}(K-x) \big], \qquad K>x_0(\s). \label{G}
\end{align}
When there is no risk of confusion, we simply write $G=G_{\M}$.
 We say that the pair $(\s, K)$ is \textit{admissible} if $(\s,K)\in \mathcal{G}$. When the pair $(\s,K)$ is \textit{not} admissible, then $K>x_{0}(\s)$ and $G(\s,K)\geq -I_{\M}(K)$. We say that the pair $(\s,K)$ is \textit{inadmissible} if $K>x_0(\s)$ and $G(\s,K)>-I_{\M}(K)$. Moreover, we say that the pair $(\s,K)$ is \textit{$\be$-finite} if either $K\leq x_0(\s)$, or $K>x_0(\s)$ and $G(\s,K)<0$, and that it is \textit{$\be$-infinite} if $K>x_0(\s)$ and $G(\s,K)>0$.
\end{definition}

Since $I_{\M}(K)=0$ for $K\geq\frac{c_{\M}}{2}$ (see \eqref{IMdef}), the threshold in Definition~\ref{DEF:admis} is $G(\s,K)=0$ when $K\geq\frac{c_{\M}}{2}$. When $K<\frac{c_{\M}}{2}$, the threshold $-I_{\M}(K)$ is the exponential rate of the probability $\mu_{\be}(M_{\be,K})$ of the mass cut-off event (see \eqref{MbKmeas}), which is a lower bound for $Z_{\be,\s,K}$; when $(\s,K)$ is inadmissible, the exponential rate of $Z_{\be,\s,K}$ is instead $G(\s,K)>-I_{\M}(K)$, by Proposition~\ref{PROP:ZGK} below. Since $I_{\M}(K)\geq 0$, every admissible pair is $\be$-finite, but the converse does not hold in general when $K<\frac{c_{\M}}{2}$, while the two notions coincide when $K\geq\frac{c_{\M}}{2}$ (see Proposition~\ref{PROP:admthr}). By Proposition~\ref{LEM:maxima}, $(\s,K)$ is $\be$-finite if and only if $K<K_{c,\M}(\s)$, and $\be$-infinite if and only if $K>K_{c,\M}(\s)$; by Proposition~\ref{THM:Z}, the partition function $\wt{Z}_{\be,\s,K}$ in \eqref{rhotilde} remains bounded as $\be\to0$ if $(\s,K)$ is $\be$-finite, and diverges if $(\s,K)$ is $\be$-infinite. In this paper, we will only study the cases when $G(\s,K)\neq -I_{\M}(K)$. Namely, we only consider pairs $(\s,K)$ which are either admissible or inadmissible.

In this subsection, we describe the sets of $\be$-finite and of admissible pairs $(\s,K)$.

We define a function $H:\R \to [0,\infty)$ by 
\begin{align}
H(x) =
\begin{cases}
x(\s^{2}A_0 x^2- \tfrac 12) & \quad \text{for} \quad x>x_0, \\
0 & \quad \text{for} \quad x\leq x_0,
\end{cases} \label{H}
\end{align}
where $x_0(\s)$ is the positive root of $\s^2 A_0 x^2-\frac 12$ defined in \eqref{x0}.
Note that $H$ is locally absolutely continuous and is differentiable at every $x\neq x_0$ with derivative
\begin{align}
H'(x) =
\begin{cases}
3\s^{2}A_0 x^2- \tfrac{1}{2} & \quad \text{for} \quad x>x_0, \\
0 & \quad \text{for} \quad x< x_0.
\end{cases} \label{Hderiv}
\end{align}
The significance of $H$ is that from \eqref{Arescale}, we have 
\begin{align}
H(x) = \be^{\frac 12}A_{\frac 12}(x\be^{-\frac 12}, \be, \s)_{+}. \label{HtoA}
\end{align}
When $x>x_0$, we may write $H(x)$ more conveniently as
\begin{align}
H(x) = H(x;x_0) = \frac{x ( x^2 -x_0^2)}{2x_0^2} . \label{Hx0}
\end{align}
It is clear from this formulation that, for each fixed $x>0$, the map $x_0 \mapsto H(x;x_0)$ is decreasing.

Recall the function $G_{\M}$ and the notions of admissible and $\be$-finite pairs in Definition~\ref{DEF:admis}. Note that, in view of \eqref{H}, we have
\begin{align}
G_{\M}(\s,K)=\max_{x\in[x_0,K)}\big[H(x)-I_{\M}(K-x)\big]
\label{GHform}
\end{align}
for $K>x_0(\s)$.

\begin{proposition}\label{LEM:maxima}   
The function $(\s,K)\mapsto G_{\M}(\s,K)$
is continuous and locally Lipschitz on $\{ (\s,K) \,: \, K>x_0 (\s)\}$. Moreover, if we fix $K>0$, and define
\begin{align}
\s_{\textup{crit}} (K): = \frac{1}{\sqrt{2A_0}\,x_{0,\textup{crit}}(K)}, \qquad x_{0,\textup{crit}}(K):=\frac{\sqrt3\, K^2\big(c_{\M}+2\sqrt{3K^2-3c_{\M}K+c_{\M}^2}\big)}{2\big(c_{\M}+\sqrt{3K^2-3c_{\M}K+c_{\M}^2}\big)^2}, \label{scritK}
\end{align}
then
\begin{align}
\Sigma_{\M}^{K}:=\{ \s>0 \, :\, (\s,K) \text{ is $\be$-finite}\} =(0, \s_{\textup{crit}}(K)). \label{scritKset}
\end{align}
Furthermore, $K\mapsto \s_{\textup{crit}}(K)$ is a continuous and strictly decreasing bijection of $(0,\infty)$, and its inverse function $K_{c,\M}(\s)$ is given by
\begin{align}
K_{c,\M}(\s) = \frac{c_{\M}(2y-\sqrt3)}{\sqrt3(y^2-1)}, \label{scritinv}
\end{align}
where $y=y(\s)>1$ is the unique solution of
$$\frac{c_{\M}(\sqrt3 y-1)^2}{2\sqrt3\, y^2(y^2-1)}=x_0(\s).$$
The function $\s\mapsto K_{c,\M}(\s)$ is also continuous and strictly decreasing, it satisfies 
$$x_0(\s)<K_{c,\M}(\s)<x_0(\s)+\frac{c_{\M}}{2},$$ 
and
\begin{align}
\mathcal{K}^{\s}_{\M} := \{ K>x_{0}(\s)\,:\, G_{\M}(\s,K)<0\} = (x_0(\s), K_{c,\M}(\s)). \label{KcMinterval}
\end{align}
In particular, $(\s,K)$ is $\be$-finite if and only if $K<K_{c,\M}(\s)$, and $\be$-infinite if and only if $K>K_{c,\M}(\s)$.
\end{proposition}

\begin{proof}
We first show that $G_{\M}$ is locally Lipschitz (and hence continuous) on $\{(\s,K): K>x_0(\s)\}$. From the definition of $I_\M$ in \eqref{IMdef}, we have that $I_\M$ is continuous on $(0,\infty)$, and Lipschitz on $[y_*,\infty)$ for every $y_*>0$, and $I_{\M}(y)\to \infty$ as $y\to 0^+$. Writing $H=H_{\s}$ to stress its dependence on $\s$, and changing variables $y=K-x$ in \eqref{G}, we have
\begin{align*}
G_{\M}(\s,K)=\sup_{y\in (0,K-x_0(\s)]}\big[H_{\s}(K-y)-I_\M(y)\big].
\end{align*}
Since $0\leq H_{\s}(K-y)\leq H_{\s}(K)$ is bounded, and $I_{\M}(y)\to \infty$ as $y\to 0^+$, we can restrict the supremum above to $y\in [y_*,K-x_0(\s)]$ for some $y_* > 0$, which can be chosen uniformly for $(\s,K)$ in a compact subset of $\{(\s,K): K>x_0(\s)\}$. Therefore, we can write 
$$  G_{\M}(\s,K)=\sup_{y\in [y_*,\infty)} \wt G(\s,K,y), $$
for some function $\wt G$ which is Lipschitz in its parameters (here $\wt G(\s,K,\cdot)$ is extended to be constant on $[K-x_0(\s), \infty)$).
This implies that $G_\M$ is locally Lipschitz, see for instance \cite[Lemma~6.3]{Heinonen}.

Fix $\s>0$. We consider a number of cases depending on the value of $K$.

\medskip
\noi
$\bullet$ \textbf{Case 1:} $K-x_0 <\frac{c_{\M}}{2}$.

\smallskip
\noi
In this regime, we have $0<K-x<\frac{c_{\M}}{2}$ for all $x\in [x_0,K)$, and so, by \eqref{G} and \eqref{IMdef},
\begin{align*}
G_{\M}(\s,K) =\max_{x\in [x_0, K)} \Big[H(x)-\frac{(c_{\M}-2(K-x))^2}{8(K-x)}\Big] =: \max_{x\in [x_0, K)} h_{\M}(x).
\end{align*}
Note that
\begin{align}
\lim_{x\to K^-} \Big[H(x)-\frac{(c_{\M}-2(K-x))^2}{8(K-x)}\Big] = -\infty \label{endpt1}
\end{align}
and
\begin{align}
h_{\M}(x_0)=-\frac{(c_{\M}-2(K-x_0))^2}{8(K-x_0)} < 0. \label{endpt2}
\end{align}
In order to test the sign of $G_{\M}(\s,K)$, it remains to check critical points of $h_{\M}$ within the interval $(x_0,K)$. Using \eqref{Hderiv} and $\s^2A_0=\frac{1}{2x_0^2}$, we compute
\begin{align*}
h_{\M}'(x) = \frac{3x^2}{2x_0^2}-\frac{c_{\M}^2}{8(K-x)^2}=\frac{3\big(x(K-x)-\frac{c_{\M}x_0}{2\sqrt3}\big)\big(x(K-x)+\frac{c_{\M}x_0}{2\sqrt3}\big)}{2x_0^2(K-x)^2},
\end{align*}
so that the critical points of $h_{\M}$ are the solutions of
\begin{align}
x(K-x) = \frac{c_{\M} x_0}{2\sqrt3}, \label{critpts}
\end{align}
and $h_{\M}'(x)$ has the same sign as $x(K-x)-\frac{c_{\M}x_0}{2\sqrt3}$. Moreover,
\begin{align*}
h_{\M}''(x) = \frac{3x}{x_0^2}-\frac{c_{\M}^2}{4(K-x)^3},
\end{align*}
so, substituting $c_\M$ using \eqref{critpts}, we obtain
\begin{align}
h_{\M}''(x)=\frac{3x(K-2x)}{x_0^2(K-x)} \qquad \text{if $x$ satisfies \eqref{critpts}}. \label{gsecond}
\end{align}
When $K^{2}\leq \frac{2}{\sqrt3}c_{\M}x_0$, we have $x(K-x)\leq\frac{K^2}{4}\leq \frac{c_{\M}x_0}{2\sqrt3}$, so that $h_{\M}$ is nonincreasing on $[x_0,K)$. In view of \eqref{endpt2}, the maximum in \eqref{G} is then attained only at $x=x_0$, and $G_{\M}(\s,K)<0$.

We now assume that $K^2 > \frac{2}{\sqrt3}c_{\M}x_0$, so that \eqref{critpts} has the two distinct roots
\begin{align}
x_{\pm} = \tfrac{K}{2} \pm \tfrac{1}{2} \sqrt{ K^2 - \tfrac{2}{\sqrt3}c_{\M}x_0}. \label{caseroot}
\end{align}
Then $h_{\M}$ is decreasing on $(0,x_-]$, increasing on $[x_-,x_+]$ and decreasing on $[x_+,K)$; by \eqref{gsecond}, $x_+$ is a non-degenerate local maximum (as $x_+>\frac K2$) and $x_-$ is a local minimum. If $x_+\leq x_0$, then $h_{\M}$ is decreasing on $[x_0,K)$ and, as before, $G_{\M}(\s,K)=h_{\M}(x_0)<0$. If $x_+>x_0$, then
\begin{align*}
G_{\M}(\s,K)=\max\big(h_{\M}(x_0),h_{\M}(x_+)\big),
\end{align*}
and so, by \eqref{endpt2}, $G_{\M}(\s,K)\geq 0$ if and only if $h_{\M}(x_+)\geq 0$, in which case the maximum in \eqref{G} is attained only at $x_1=x_+$, which satisfies $h_{\M}''(x_1)<0$ and $K-x_1<K-x_0<\frac{c_{\M}}{2}$.

It remains to determine the sign of $h_{\M}(x_+)$ when $x_+>x_0$. In the following, it will be convenient to change variables. We define
\begin{align}
y= \tfrac{x_+}{x_0}, \quad z=\tfrac{K-x_+}{x_0}, \quad r= \tfrac{c_{\M}}{2\sqrt3x_0}, \label{yzr}
\end{align}
so that $y>1$ and, by \eqref{critpts}, $yz=r$. Using \eqref{Hx0} and $c_{\M}=2\sqrt3 rx_0$, a computation shows that
\begin{align}
\frac{h_{\M}(x_+)}{x_0} = \frac12\Big[ y(y^2-1)-3ry+2\sqrt3 r-\frac ry\Big]=\frac{1}{2y}\Big[ y^2(y^2-1)-r(\sqrt3y-1)^2\Big]. \label{hxplus}
\end{align}
Hence, $h_{\M}(x_+)>0$, $=0$, or $<0$ according to whether $r<r_*(y)$, $r=r_*(y)$, or $r>r_*(y)$, where
\begin{align}
r_*(y):=\frac{y^2(y^2-1)}{(\sqrt3y-1)^2}, \qquad y>1. \label{ry-}
\end{align}
The function $r_*$ is a strictly increasing bijection of $(1,\infty)$ onto $(0,\infty)$; indeed, $\frac{d}{dy}\log r_*(y)=\frac2y+\frac{2(\sqrt3-y)}{(y^2-1)(\sqrt3y-1)}$, which is clearly positive for $1<y\leq\sqrt3$, and also for $y>\sqrt3$ since then $$(y^2-1)(\sqrt3 y-1)>y^2-1 = (y+1)(y-1)>y(y-\sqrt3).$$

Suppose now that $h_{\M}(x_+)=0$. Then, $r=r_*(y)$. Inserting \eqref{caseroot} into the formula for $y$ \eqref{yzr}, and writing $x_0$ in terms of $r=r_*(y)$, we can solve for $K$ and $x_0$ and obtain
\begin{align}
K =\frac{c_{\M}}{2\sqrt3 r_*(y)}\Big(y+\frac{r_*(y)}{y}\Big)= \frac{c_{\M}(2y-\sqrt3)}{\sqrt3(y^2-1)} \qquad \text{and}\qquad x_0=\frac{c_{\M}}{2\sqrt3r_*(y)}=\frac{c_{\M}(\sqrt3y-1)^2}{2\sqrt3\,y^2(y^2-1)}. \label{Kcrity1}
\end{align}
The first identity in \eqref{Kcrity1} is the quadratic equation $\sqrt3Ky^2-2c_{\M}y+\sqrt3(c_{\M}-K)=0$, whose roots are $\frac{c_{\M}\pm \sqrt{3K^2-3c_{\M}K+c_{\M}^2}}{\sqrt3 K}$. It is straightforward to check that the discriminant is positive, and that the smaller root is strictly smaller than $1$. Therefore, inserting the larger root into the second identity in \eqref{Kcrity1}, a computation shows that $h_{\M}(x_+)=0$ (with $x_+>x_0$) can only occur if
\begin{align}
x_{0} = x_{0,\text{crit}}(K)= \frac{\sqrt3 K^2\big(c_{\M}+2\sqrt{3K^2-3c_{\M}K+c_{\M}^2}\big)}{2\big(c_{\M}+\sqrt{3K^2-3c_{\M}K+c_{\M}^2}\big)^2}, \label{Kcrity12}
\end{align}
with $x_{0,\text{crit}}(K)$ as in \eqref{scritK}. We identify the sign of $G_{\M}(\s,K)$ for all $x_0$ at the end of the proof, after treating Case 2.

\par\medskip
\noi
$\bullet$ \textbf{Case 2:} $K-x_0 \geq\frac{c_{\M}}{2}$.

\smallskip
\noi
In this case, $I_{\M}(K-x)=0$ for $x\in[x_0,K-\frac{c_{\M}}{2}]$, by \eqref{IMdef}, so that, since $H$ is increasing on $[x_0,\infty)$,
\begin{align*}
\max_{x\in [x_0, K-\frac{c_{\M}}{2} ]}\big[ H(x) -I_{\M}(K-x) \big] = H(K-\tfrac{c_{\M}}{2})\geq 0.
\end{align*}
On the region $(K-\frac{c_{\M}}{2}, K)$, where $0<K-x<\frac{c_{\M}}{2}$, the function in \eqref{G} coincides with the function $h_{\M}$ defined in Case 1, and
\begin{align}
\lim_{x\to K^-}h_{\M}(x) = -\infty. \label{divergencehM}
\end{align}
Moreover, since $K-\frac{c_{\M}}{2}\geq x_0$, the point $x=K-\frac{c_{\M}}{2}$ satisfies $x(K-x)=\frac{c_{\M}}{2}(K-\frac{c_{\M}}{2})\geq\frac{c_{\M}x_0}{2}>\frac{c_{\M}x_0}{2\sqrt3}$. As $x\mapsto x(K-x)$ is concave and vanishes at $x=K$, it follows that $x(K-x)>\frac{c_{\M}x_0}{2\sqrt3}$ on $[K-\frac{c_{\M}}{2},x_+)$ and $x(K-x)<\frac{c_{\M}x_0}{2\sqrt3}$ on $(x_+,K)$, where $x_+\in(K-\frac{c_{\M}}{2},K)$ is the larger root in \eqref{caseroot} (in particular, $K^2>\frac{2}{\sqrt3}c_{\M}x_0$). Hence, $h_{\M}'(x)>0$ for $K-\frac{c_{\M}}{2}<x<x_{+}$, while $h_{\M}'(x)<0$ for $x_{+}<x<K$. Therefore, $x_{+}$ is the unique global maximum of $h_{\M}$ on $[K-\frac{c_{\M}}{2},K)$, and
\begin{align*}
h_{\M}(x_{+}) > h_{\M}(K-\tfrac{c_{\M}}{2})=H(K-\tfrac{c_{\M}}{2})\geq 0.
\end{align*}
Thus, the maximum in \eqref{G} is attained only at $x_{1}=x_{+}$, and $G_{\M}(\s,K)=h_{\M}(x_+)>0$; in particular, $(\s,K)$ is inadmissible. As $x_1\in(K-\frac{c_{\M}}{2}, K)$, we have $K-x_1<\frac{c_{\M}}{2}$, and, as $x_1>\frac K2$, \eqref{gsecond} gives $h_{\M}''(x_1)<0$. This completes Case 2.

To summarise: In both Cases 1 and 2, whenever $G_{\M}(\s,K)>0$, the maximum in \eqref{G} is attained at the unique point $x_1=x_+$ given by \eqref{caseroot}, which satisfies $K-x_1<\frac{c_{\M}}{2}$ and $h_{\M}''(x_1)<0$. 
Note that the function in \eqref{G} coincides with the smooth function $h_{\M}$ near $x_1$, since $K-x_1<\frac{c_{\M}}{2}$, and that $h_{\M}''(x_1)=\frac{3x_1(K-2x_1)}{x_0^2(K-x_1)}$ by \eqref{gsecond}.

It remains to identify the sign of $G_{\M}(\s,K)$. Fix $K>0$ and view $h_{\M}=h_{\M}(x;x_0)$ and $G_{\M}$ as functions of $x_0\in(0,K)$; recall that $\s\mapsto x_0(\s)=\frac{1}{\s\sqrt{2A_0}}$ is a decreasing bijection of $(0,\infty)$, and that $G_{\M}$ is continuous. By \eqref{Hx0}, for every $x>x_0$, the map $x_0\mapsto H(x;x_0)$ is strictly decreasing, and $H(x;x_0)\leq H(K;x_0)$ for $x\in[x_0,K)$. Since $I_{\M}$ is decreasing, we deduce that
\begin{align*}
G_{\M}\leq H(K;x_0)-I_{\M}(K-x_0)\longrightarrow -\infty \quad \text{as } x_0\to K^-,
\end{align*}
while $G_{\M}\geq H(\frac K2;x_0)-I_{\M}(\frac K2)\to\infty$ as $x_0\to0^+$. Hence, there exists $\cj{x_0}\in(0,K)$ with $G_{\M}=0$. By Case 2 and \eqref{endpt2}, any such $\cj{x_0}$ belongs to Case 1 with $x_+>\cj{x_0}$ and $h_{\M}(x_+)=0$, and so $\cj{x_0}=x_{0,\text{crit}}(K)$ by \eqref{Kcrity12}. In particular, $K-\frac{c_{\M}}{2}<x_{0,\text{crit}}(K)<K$, and $G_{\M}=0$ if and only if $x_0(\s)=x_{0,\text{crit}}(K)$. 

Let $x_1^{\text{crit}}\in(x_{0,\text{crit}}(K),K)$ be the maximiser in \eqref{G} for $x_0=x_{0,\text{crit}}(K)$. If $x_0<x_{0,\text{crit}}(K)$, then
\begin{align*}
G_{\M}\geq h_{\M}(x_1^{\text{crit}};x_0)>h_{\M}(x_1^{\text{crit}};x_{0,\text{crit}}(K))=0.
\end{align*}
If $x_0>x_{0,\text{crit}}(K)$, then $K-x_0<\frac{c_{\M}}{2}$, and, for $x\in(x_0,K)$, $h_{\M}(x;x_0)<h_{\M}(x;x_{0,\text{crit}}(K))\leq 0$, while $h_{\M}(x_0;x_0)<0$ by \eqref{endpt2}; as the maximum in \eqref{G} is attained by \eqref{endpt1}, $G_{\M}<0$. Therefore, when $x_0(\s)<K$, we have $G_{\M}(\s,K)<0$ if and only if $x_0(\s)\in (x_{0,\text{crit}}(K),K)$, $G_{\M}(\s,K)=0$ if and only if $x_{0}(\s)=x_{0,\text{crit}}(K)$, and $G_{\M}(\s,K)>0$ if and only if $x_{0}(\s)<x_{0,\text{crit}}(K)$. As $x_{0,\text{crit}}(K)<K$ (see above), it follows that $\s\in\Sigma^{K}_{\M}$ if and only if $x_0(\s)>x_{0,\text{crit}}(K)$, and so, using $x_0 =\frac{1}{\s \sqrt{2A_0}}$, we obtain \eqref{scritK} and \eqref{scritKset}.

Next, we show that $K\mapsto x_{0,\text{crit}}(K)$ is strictly increasing. Let $0<K<K'$ and $x_0=x_{0,\text{crit}}(K)$, with maximiser $x_1^{\text{crit}}$ as above. As $I_{\M}$ is strictly decreasing on $(0,\frac{c_{\M}}{2}]$ and $K-x_1^{\text{crit}}<\frac{c_{\M}}{2}$, we have
\begin{align*}
G_{\M}(\s,K')\geq H(x_1^{\text{crit}};x_0)-I_{\M}(K'-x_1^{\text{crit}})>H(x_1^{\text{crit}};x_0)-I_{\M}(K-x_1^{\text{crit}})=0,
\end{align*}
and so $x_{0,\text{crit}}(K)<x_{0,\text{crit}}(K')$. Since $x_{0,\text{crit}}$ is continuous by \eqref{scritK}, and $K-\frac{c_{\M}}{2}<x_{0,\text{crit}}(K)<K$, it is a strictly increasing bijection of $(0,\infty)$, and so $\s_{\textup{crit}}$ is a continuous and strictly decreasing bijection of $(0,\infty)$. Its inverse $K_{c,\M}(\s)$ is thus continuous and strictly decreasing, and it is characterised by $x_{0,\text{crit}}(K_{c,\M}(\s))=x_0(\s)$; in particular, $x_0(\s)<K_{c,\M}(\s)<x_0(\s)+\frac{c_{\M}}{2}$ and $\mathcal{K}^{\s}_{\M}=(x_0(\s),K_{c,\M}(\s))$; moreover, by the above, $G_{\M}(\s,K)>0$ if and only if $K>K_{c,\M}(\s)$. Finally, by \eqref{Kcrity1}, $K=K_{c,\M}(\s)$ if and only if $K=\frac{c_{\M}(2y-\sqrt3)}{\sqrt3(y^2-1)}$ for the unique $y>1$ such that $\frac{c_{\M}}{2\sqrt3 r_*(y)}=x_0(\s)$ (recall that $r_*$ is a strictly increasing bijection of $(1,\infty)$ onto $(0,\infty)$), which is \eqref{scritinv}.
\end{proof}

\begin{proposition}\label{PROP:admthr}
Let $\s,K>0$, and let $K_{c,\M}(\s)$ be as in Proposition~\ref{LEM:maxima}. Then:

\smallskip
\noi
\textup{(i)} If $K\geq \frac{c_{\M}}{2}$, then $I_{\M}(K)=0$, so that $(\s,K)$ is admissible if and only if it is $\be$-finite; namely, by Proposition~\ref{LEM:maxima}, $(\s,K)$ is admissible if and only if $K<K_{c,\M}(\s)$, and inadmissible if and only if $K>K_{c,\M}(\s)$. 

\smallskip
\noi
\textup{(ii)} 
If $0<K<\frac{c_{\M}}{2}$, then $(\s,K)$ is admissible if and only if $K<K_{*,\M}(\s)$, and inadmissible if and only if $K>K_{*,\M}(\s)$, where
\begin{align}
K_{*,\M}(\s):=\tfrac{3^{\frac34}}{2}\sqrt{c_{\M}\,x_0(\s)}. \label{Kstar}
\end{align}
The function $\s\mapsto K_{*,\M}(\s)$ is continuous and strictly decreasing, and $K_{*,\M}(\s)<K_{c,\M}(\s)$ whenever $K_{*,\M}(\s)<\frac{c_{\M}}{2}$.

\smallskip
\noi
\textup{(iii)} 
When $(\s,K)$ is inadmissible, the maximum in the definition of $G_{\M}(\s,K)$ is attained at a unique point $x_1 \in (x_0,K)$, given by
\begin{align}
x_1=x_1(\s,K)=\tfrac{K}{2}+\tfrac12\sqrt{K^2-\tfrac{2}{\sqrt3}c_{\M}x_0(\s)}, \label{x1formula}
\end{align}
which also satisfies
\begin{align}
 K-x_1 <\tfrac{c_{\M}}{2}. \label{K-x1}
\end{align}
Moreover, $x\mapsto H(x)-I_{\M}(K-x)$ is smooth in a neighbourhood of $x_1$, and its second derivative at $x_1$ is strictly negative.
\end{proposition}

\begin{proof}
We use the notation and the results of the proof of Proposition~\ref{LEM:maxima}. If $K\geq\frac{c_{\M}}{2}$, then $I_{\M}(K)=0$ by \eqref{IMdef}, and so, by Proposition~\ref{LEM:maxima} and its proof, $(\s,K)$ is admissible if and only if $x_0(\s)>x_{0,\text{crit}}(K)$, namely, $K<K_{c,\M}(\s)$, while $(\s,K)$ is inadmissible if and only if $x_0(\s)<x_{0,\text{crit}}(K)$, namely, $K>K_{c,\M}(\s)$. In the latter case, $G_{\M}(\s,K)>0$, and the claims on $x_1$ were proved in the proof of Proposition~\ref{LEM:maxima} (see the paragraph after Case~2).

Let now $0<K<\frac{c_{\M}}{2}$.  We first note that it follows immediately from \eqref{Kstar} that 
\begin{align}
K_{*,\M}(\s)>\min(x_0(\s),\tfrac{c_{\M}}{2}). \label{Kstar1}
\end{align}
 In particular, if $K\leq x_0$, then $(\s,K)$ is admissible and $K<K_{*,\M}(\s)$.

Suppose now that $x_0<K<\frac{c_{\M}}{2}$. Notice that we are always in Case 1 of the proof of Proposition~\ref{LEM:maxima} and we follow the case separations that occurred there. Recall that we showed there that
 if $K^2\leq\frac{2}{\sqrt3}c_{\M}x_0$, or if $K^2>\frac{2}{\sqrt3}c_{\M}x_0$ and $x_+\leq x_0$, then 
 $$G_{\M}(\s,K)=h_{\M}(x_0)= -I_{\M}(K-x_0)<-I_{\M}(K).$$
 Here, the inequality holds since $I_{\M}$ is strictly decreasing on $(0,\frac{c_{\M}}{2}]$ and $0<K-x_0<K<\frac{c_{\M}}{2}$. Thus, in these cases, $(\s,K)$ is admissible.
 
Now consider when $K^2>\frac{2}{\sqrt3}c_{\M}x_0$ and $x_+>x_0$, and recall that here we have $G_{\M}(\s,K)=\max(h_{\M}(x_0),h_{\M}(x_+))$. We set $t:=\frac{x_+}{K}\in(\frac12,1)$, so that $x_0=\frac{2\sqrt3}{c_{\M}}K^2t(1-t)$ by \eqref{critpts}. Then, a computation using \eqref{Hx0} and \eqref{IMdef} shows that
\begin{align}
h_{\M}(x_+)+I_{\M}(K)=\frac{c_{\M}^2}{24K}\cdot\frac{t(3t-2)}{(1-t)^2}, \label{hplusI}
\end{align}
while, by \eqref{Kstar}, $K_{*,\M}(\s)^2=\frac92K^2t(1-t)$, so that $K^2-K_{*,\M}(\s)^2=\frac12K^2(3t-1)(3t-2)$ has the same sign as $3t-2$.
If $K\geq K_{*,\M}(\s)$, then $K^2\geq K_{*,\M}(\s)^2>\frac{2}{\sqrt3}c_{\M}x_0$ and $t\geq\frac23$. 
Note that $K-x_+=(1-t)K\leq\frac K3<\frac{c_{\M}}{6}$, and so, by \eqref{critpts}, $x_0=\frac{2\sqrt3}{c_{\M}}x_+(K-x_+)<\frac{x_+}{\sqrt3}<x_+$. 
Hence, by \eqref{hplusI}, $$G_{\M}(\s,K)=\max(h_{\M}(x_0),h_{\M}(x_+))\geq -I_{\M}(K),$$ with equality if and only if $t=\frac23$, namely, $K=K_{*,\M}(\s)$. 
Moreover, if $K>K_{*,\M}(\s)$, then $h_{\M}(x_+)>-I_{\M}(K)>h_{\M}(x_0)$, so that the maximum in \eqref{G} is attained only at $x_1=x_+$, which is given by \eqref{x1formula}, satisfies \eqref{K-x1}, and $h_{\M}''(x_1)<0$ by \eqref{gsecond}.

 If $K<K_{*,\M}(\s)$, then either $G_{\M}(\s,K)=h_{\M}(x_0)<-I_{\M}(K)$, or $x_+>x_0$ and $t<\frac23$, in which case $G_{\M}(\s,K)<-I_{\M}(K)$ by \eqref{hplusI}. 
 
Thus, we have shown that for $0<K<\frac{c_{\M}}{2}$, the pair $(\s,K)$ is admissible if and only if $K<K_{*,\M}(\s)$, and inadmissible if and only if $K>K_{*,\M}(\s)$, as well as the claims on $x_1$ in this case. 
By \eqref{Kstar} and \eqref{x0}, $\s\mapsto K_{*,\M}(\s)$ is continuous and strictly decreasing.

Finally, suppose that $K_{*,\M}(\s)<\frac{c_{\M}}{2}$. Then, by \eqref{Kstar1}, $K_{*,\M}(\s)>x_0(\s)$, and, by the above, $G_{\M}(\s,K_{*,\M}(\s))=-I_{\M}(K_{*,\M}(\s))<0$. Hence, by \eqref{KcMinterval}, $K_{*,\M}(\s)\in\mathcal{K}^{\s}_{\M}=(x_0(\s),K_{c,\M}(\s))$.
\end{proof}

\begin{remark}\rm\label{RMK:sstar}
Since $p=4$ and $d=1$, the various implicit constants can be written down explicitly. These expressions are not used in the rest of the paper, except in the introduction and in Subsection~\ref{SUBSEC:proofsintro}, as the rest of the paper does not rely on their numerical value. Nevertheless, in order to write the explicit expressions in Theorems~\ref{INTRO:THM:main} and~\ref{INTRO:THM:Z}, it is necessary to be aware of them. 

The main fact is that the optimiser in Lemma~\ref{LEM:Qbe} is 
$$Q(x)=2^{-\frac12}\operatorname{sech}(x),$$ 
see \cite{Weinstein}. Since 
$$\int_{\R}Q^4dx=\int_{\R}|\dx Q|^2dx=\frac13,$$ 
we have
$$A_0=E_{1,\frac12,\M}(Q)=\tfrac13-\tfrac16=\tfrac16.$$
Hence, $x_0(\s)=\frac{\sqrt3}{\s}$ in \eqref{x0}, and the function $H$ in \eqref{H} is given by $H(x)=\frac{\s^2x^3}{6}-\frac x2$ for $x\geq x_0(\s)$. In particular, \eqref{scritK} gives
$$\s_{\textup{crit}}(K)=\frac{\sqrt3}{x_{0,\textup{crit}}(K)}=\frac{2\big(c_{\M}+\sqrt{3K^2-3c_{\M}K+c_{\M}^2}\big)^2}{K^2\big(c_{\M}+2\sqrt{3K^2-3c_{\M}K+c_{\M}^2}\big)},$$
which is the expression for $\s_*(K)$ in \eqref{INTRO:sstar} when $K\geq\frac{c_{\M}}{2}$. Moreover, \eqref{Kstar} gives $K_{*,\M}(\s)=\frac32\big(\frac{c_{\M}}{\s}\big)^{\frac12}$, so that $K<K_{*,\M}(\s)$ if and only if $\s<\frac{9c_{\M}}{4K^2}$, which is the expression for $\s_*(K)$ in \eqref{INTRO:sstar} when $0<K<\frac{c_{\M}}{2}$. 

Finally, \eqref{x1formula} reads $x_1=\frac K2+\frac12\sqrt{K^2-\frac{2c_{\M}}{\s}}$, as in Theorem~\ref{INTRO:THM:main}. Therefore, by Proposition~\ref{PROP:admthr}, the pair $(\s,K)$ is admissible if and only if $\s<\s_*(K)$, and inadmissible if and only if $\s>\s_*(K)$.
\end{remark}

\section{Preliminary probabilistic tools}\label{SEC:3}

\subsection{Tools from stochastic analysis}

We recall the Wiener chaos estimate (Lemma~\ref{LEM:hyp}).
For this purpose, we first recall 
basic definitions
from stochastic analysis;
see \cite{Bog, Shige}. 
Let $(H, B, \mu)$ be an abstract Wiener space.
Namely, $\mu$ is a Gaussian measure on a separable Banach space $B$
with $H \subset B$ as its Cameron--Martin space.
Given  a complete orthonormal system $\{e_j \}_{ j \in \N} \subset B^*$ of $H^* = H$, 
we  define a polynomial chaos of order
$k$ to be an element of the form $\prod_{j = 1}^\infty H_{k_j}(\jb{x, e_j})$, 
where $x \in B$, $k_j \ne 0$ for only finitely many $j$'s, $k= \sum_{j = 1}^\infty k_j$, 
$H_{k_j}$ is the Hermite polynomial of degree $k_j$, 
and $\jb{\cdot, \cdot} = \vphantom{|}_B \jb{\cdot, \cdot}_{B^*}$ denotes the $B$--$B^*$ duality pairing.
We then 
denote the closure  of 
polynomial chaoses of order $k$ 
under $L^2(B, \mu)$ by $\mathcal{H}_k$.
The elements in $\mathcal{H}_k$ 
are called homogeneous Wiener chaoses of order $k$.
We also set
\begin{align}
\mathcal{H}_{\leq k} = \bigoplus_{j = 0}^k \mathcal{H}_j
\notag
\end{align}

\noi
for $k \in \N$.

Let $L = \Dl -x \cdot \nabla$ be 
the Ornstein--Uhlenbeck operator.\footnote{For simplicity, 
we write the definition of the Ornstein--Uhlenbeck operator $L$
when $B = \R^d$.}
Then, 
it is known that 
any element in $\mathcal H_k$ 
is an eigenfunction of $L$ with eigenvalue $-k$.
Then, as a consequence
of the  hypercontractivity of the Ornstein--Uhlenbeck
semigroup $U(t) = e^{tL}$ due to Nelson \cite{Nelson}, 
we have the following Wiener chaos estimate
\cite[Theorem~I.22]{Simon}.

\begin{lemma}\label{LEM:hyp}
Let $k \in \N$.
Then, we have
\begin{equation*}
\|X \|_{L^p(\O)} \leq (p-1)^\frac{k}{2} \|X\|_{L^2(\O)}
\end{equation*}
	
\noi
for any $p \geq 2$
and any $X \in \mathcal{H}_{\leq k}$.
	
\end{lemma}

\begin{lemma}\label{LEM:Wick2}
Let $f$ and $g$ be jointly Gaussian random variables with mean zero 
and variances $\g_f$
and $\g_g$.
Then, we have 
\begin{align*}
\E\big[ H_k(f; \g_f) H_\l(g; \g_g)\big] = \dl_{k\l} k! \big\{\E[ f g] \big\}^k, 
\end{align*}

\noi
where
 $H_k (x;\g)$ denotes the Hermite polynomial of degree $k$ with variance parameter $\g$.
\end{lemma}

\subsection{Markov property} 
The goal of this subsection is the study of the Markov property for the Gaussian measures 

\begin{equation}\label{mubeldMarkov}
    d\mu_{\be,\ld} \sim \exp\Big( - \frac \be 2 \int_\T |\partial_x u|^2 dx - \frac \ld2 \int_\T |u|^2 dx\Big) du
\end{equation}
where $\ld>0$.

This property was first observed by Nelson \cite{Nelson73}. Informally speaking, it states that for a ``nice'' open domain $U \subset \T$, and for every observable $F$ that depends only on $u|_{U}$, one has that
 $$ \E\big[F(u) \big| u|_{U^c}\big] = \E\big[F(u)\big|u|_{\partial U}\big], $$
 where expectations are taken with respect to the Gaussian measure.
 Equivalently, one has the following disintegration of the measure $\mu_{\be,\ld}$:
 $$ \mu_{\be,\ld} = \int \mu^{U}_{\be,\ld}[\vp] \otimes \mu^{U^c}_{\be,\ld}[\vp] \, d\nu(\vp), $$
 where, for each boundary datum $\vp$ (a function on $\partial U$), $\mu^{U}_{\be,\ld}[\vp]$ and $\mu^{U^c}_{\be,\ld}[\vp]$ are Gaussian measures on functions defined on $U$ and on $U^c$, respectively, with boundary values $\vp$ on $\partial U$, and $\nu$ is the (Gaussian) law of the boundary values $u|_{\partial U}$ under $\mu_{\be,\ld}$.
 
In the following, we will need this property only in the case where $I \subseteq \T$ is an interval, but at the same time we will use the precise description of the Gaussian measures above. We then give a self-contained presentation of this result here. More specifically, we fix $-\frac 12 \le a < b < \frac12,$ and we denote $I_- = I_-(a,b) = (a,b) \subseteq \T$,  $I_+ =I_+(a,b)= (b,a+1) \subseteq \T$, $\partial I = \partial I(a,b) = \{a,b\}$, where the addition is intended modulo $1$.
 
For $u\in H^1(\T)$, we denote by $H^1_{\be,\ld}$ the equivalent norm given by 
\begin{equation}
    \|u\|_{H^1_{\be,\ld}}^2 := \be \int_\T |\partial_x u|^2 dx +\ld  \int_\T |u|^2 dx. 
\end{equation}
We also denote by $H^1_{\be,\ld,0}(I_\pm)$ the closure of smooth functions compactly supported on $I_\pm$ in the space $H^1_{\be,\ld}$. We note that the spaces $H^1_{\be,\ld,0}(I_+), H^1_{\be,\ld,0}(I_-)$ are orthogonal in $H^1_{\be,\ld}(\T)$, and so we have an orthogonal decomposition 
\begin{equation}\label{H1orthogonal}
    H^1_{\be,\ld}(\T) = H^1_{\be,\ld,0}(I_+) \oplus H^1_{\be,\ld,0}(I_-) \oplus V
\end{equation}
where the space $V$ has dimension 2 (over $\M$). 
\begin{definition}\rm
\label{DEF:harmonic}
Given $-\frac 12 \le a < b < \frac 12$, and $y_a,y_b \in \mathbb C$, we define the function $h_{\be,\ld,a,b}[y_a,y_b]$ to be the solution of 
\begin{equation} \label{hharmonic}
    \begin{cases}
        (\ld - \be \partial_x^2) h(x) = 0 & \text{ on } (a,b) \cup (b, a+1), \\
        h(a) = y_a, \\
        h(b) = y_b.
    \end{cases}
\end{equation}
Equivalently, 
\begin{equation} \label{hformula}
\begin{aligned}
        &h_{\be,\ld,a,b}[y_a,y_b](x) \\
        &=
    \begin{cases}
        y_a \frac{e^{-\ld^\frac12\be^{-\frac12}(x-a)} - e^{-\ld^\frac12\be^{-\frac12}(2b-a-x)}}{1 - e^{-2\ld^\frac12\be^{-\frac12}(b-a)}} + y_b \frac{e^{-\ld^\frac12\be^{-\frac12}(b-x)} - e^{-\ld^\frac12\be^{-\frac12}(b+x-2a)}}{1 - e^{-2\ld^\frac12\be^{-\frac12}(b-a)}} & \text{ if } x \in I_-, \\
        y_a \frac{e^{-\ld^\frac12\be^{-\frac12}(a+1-x)} - e^{-\ld^\frac12\be^{-\frac12}(a+1+x-2b)}}{1 - e^{-2\ld^\frac12\be^{-\frac12}(a+1-b)}} + y_b \frac{e^{-\ld^\frac12\be^{-\frac12}(x-b)} - e^{-\ld^\frac12\be^{-\frac12}(2a +2 -x - b)}}{1 - e^{-2\ld^\frac12\be^{-\frac12}(a+1-b)}} & \text{ if } x \in I_+,
    \end{cases}
\end{aligned}
\end{equation}
extended periodically.
\end{definition}
From \eqref{hharmonic}, one can easily check that indeed $V = \{ h_{\be,\ld,a,b}[y_a,y_b] : y_a,y_b \in \M\}$. The orthogonal decomposition \eqref{H1orthogonal} in turn corresponds to a splitting of the measure $\mu_{\be,\ld}$ into the law of the sum of three independent Gaussian random variables.  
\begin{definition} \rm\label{3GaussianDecomposition}

Given $-\frac 12\leq a<b<\frac 12$,
    we define, for $x,y\in I_-$, the function
    \begin{equation}\label{boundarycov}
        \mathfrak C_{\be,\ld}(x,y)  = \tfrac 12\ld^{-\frac 12}\be^{-\frac12} \Big( e^{-\ld^\frac12 \be^{-\frac12}|x-y|} - h_{\be,\ld,a,b}[e^{-\ld^\frac12\be^{-\frac12}|y-a|}, e^{-\ld^\frac12\be^{-\frac12}|y-b|}](x) \Big).
    \end{equation}
    Note that $\mathfrak C_{\be,\ld}(\cdot,y)$ solves the equation 
    \begin{align*}
        (\ld- \be \partial_x^2) \mathfrak{C}_{\be,\ld}(\cdot,y) = \dl_y
    \end{align*}
    with boundary conditions $\mathfrak{C}_{\be,\ld}(a,y) = \mathfrak{C}_{\be,\ld}(b,y) =0$.
By using \eqref{hformula}, we see that 
\begin{align}
\mathfrak C_{\be,\ld}(x,y) = \ld^{-\frac 12}\be^{-\frac 12} \frac{  \sinh( \ld^{\frac 12}\be^{-\frac 12}(  \min(x,y)-a) ) \sinh( \ld^{\frac 12}\be^{-\frac 12}(  b- \max(x,y))) }{   \sinh( \ld^{\frac 12}\be^{-\frac 12}(b-a) ) }. \label{Greens1}
\end{align}
For $x,y\in I_+$, we define $\mathfrak C_{\be,\ld}(x,y)$ analogously as the Green's function of $\ld-\be\dx^2$ on $I_+$ with Dirichlet boundary conditions; namely, $\mathfrak C_{\be,\ld}(x,y)$ is given by \eqref{Greens1} with $(a,b)$ replaced by $(b,a+1)$ (identifying $I_+$ with $(b,a+1)\subset\R$). Finally, we set $\mathfrak C_{\be,\ld}(x,y)=0$ if $x$ and $y$ do not belong to the same interval $I_-$ or $I_+$.
    
   In particular, when $x,y\in I_{\pm}$, we have the Fourier representation
    \begin{align}
\mathfrak{C}_{\be,\ld}(x,y) = \sum_{n=1}^{\infty} \frac{e^{\pm}_{n}(x) e^{\pm}_{n}(y)}{  \mathsf{k}_{n, \pm}^2  }, \label{Cxy}
\end{align}
    where
    \begin{align}
e^{\pm}_{n}(x) = \sqrt{  \tfrac{2}{L_{\pm}}  }\sin \big(  \tfrac{\pi n}{L_{\pm}}(x- (\partial I_{\pm})_{-})\big), \quad \text{with} \quad \mathsf{k}_{n,\pm}^{2}:=  \ld+ \be(\tfrac{\pi n}{L_{\pm}})^{2}, \quad n\in \mathbb{N}, \label{Ifourier}
\end{align}
and $\{e^{\pm}_n\}_{n\in\N}$ is an orthonormal basis of $L^2(I_\pm)$ consisting of eigenfunctions of $\ld-\be\dx^2$ on $I_{\pm}$ with Dirichlet boundary conditions, $L_{\pm}:= |I_{\pm}|$, and $(\partial I_{\pm})_{-}$ is the left endpoint of $I_{\pm}$ (namely, $a$ for $I_-$ and $b$ for $I_+$).

    We denote by $X_- = X_-[a,b]$, $X_+ = X_+[a,b]$, $X_\partial = X_\partial[a,b]$ a triple of three independent Gaussian random variables with values in $L^2(\T)$ (real-valued if $\M=\R$, and complex-valued if $\M=\CC$), such that:
    \begin{enumerate}
        \item $X_-$ is supported on $I_-$, $\E[X_-(x)] =0$ for every $x \in I_-$, and for every $x,y\in I_-$,
        \begin{equation} \label{X-cov}
            \E[X_-(x) \cj{X_-(y)}] = c_{\M}\mathfrak{C}_{\be,\ld}(x,y), \quad \text{and} \quad \E[X_-(x) {X_-(y)}] = 0 \ \text{ if } \M=\CC.
        \end{equation}
        \item $X_+$ is supported on $I_+$,  $\E[X_+(x)] =0$ for every $x \in I_+$, and for every $x,y\in I_+$,
        \begin{equation} \label{X+cov}
            \E[X_+(x) \cj{X_+(y)}] = c_{\M}\mathfrak{C}_{\be,\ld}(x,y), \quad \text{and} \quad \E[X_+(x) {X_+(y)}] = 0 \ \text{ if } \M=\CC.
        \end{equation}
        In particular, when $\M=\CC$, writing $X_{\pm}(x)  = \text{Re} X_{\pm}(x) + i \text{Im} X_{\pm}(x)$, the processes $\text{Re} X_{\pm}$ and $\text{Im} X_{\pm}$ are independent, mean zero real-valued Gaussian processes satisfying
        \begin{align*}
\E[ \text{Re} X_{\pm}(x)  \cdot\text{Re} X_{\pm}(y) ] =\E[ \text{Im} X_{\pm}(x) \cdot \text{Im} X_{\pm}(y) ]= \tfrac{1}{2}c_{\M}\mathfrak{C}_{\be,\ld}(x,y), \quad  \E[ \text{Re} X_{\pm}(x)  \cdot\text{Im} X_{\pm}(y) ] =0.
\end{align*}
        \item There is a Gaussian vector $(g_a,g_b)$ with values in $\M^2$, independent from both $X_-$ and $X_+$, such that
        $\E[g_j] = 0$ for $j\in \{a,b\}$,
        \begin{align}
            \E[|g_a|^2]=\E[|g_b|^2] &= \tfrac{1}{2}c_{\M}\ld^{-\frac12}\be^{-\frac12} \frac{1 + e^{-\ld^\frac12\be^{-\frac12}}}{1 - e^{-\ld^\frac12\be^{-\frac12}}},\\
            \E[g_a \cj{g_b}] &= \tfrac{1}{2}c_{\M}\ld^{-\frac12}\be^{-\frac12} \frac{e^{-\ld^\frac12\be^{-\frac12}(b-a)} + e^{-\ld^\frac12\be^{-\frac12}(1-(b-a))}}{1 - e^{-\ld^\frac12\be^{-\frac12}}}, \label{gagbcov} \\
            \E[g_a^2] = \E[g_b^2] = \E[ g_{a}g_{b}]&=0 \quad \text{if } \M=\CC,
        \end{align}
        and we set
        \begin{equation} \label{Xpartialdef}
            X_\partial(x) = h_{\be,\ld,a,b}[g_a,g_b](x).
        \end{equation}
    \end{enumerate}
\end{definition}
With this definition, we have the following.
\begin{proposition} \label{Markov1}
    Consider the Gaussian measure $\mu_{\be,\ld}$ on $L^2 (\T)$ defined in \eqref{mubeldMarkov}, namely the mean-zero Gaussian measure with $\E[u(x)\cj{u(y)}] = c_{\M}(\ld - \be \partial_x^2)^{-1}(x,y)$ (with periodic boundary conditions). Let $-\frac12 \le a < b < \frac12$, and let $X_-,X_+, X_\partial$ be as in Definition \ref{3GaussianDecomposition}. Then 
    $$\mu_{\be,\ld} = \Law(X_- + X_+ + X_\partial). $$
\end{proposition}
\begin{proof}
    It is enough to check that the Gaussian random variable $X:= X_- + X_+ + X_\partial$ has the correct covariance structure, that is, for every $x,y \in \T$,

    \begin{align}
        &\E[ X(x)] = 0, \quad \text{and} \quad \E[X(x) X(y)] = 0 \ \text{ if } \M=\CC, \label{covzeros} \\
        \E[X(x) \cj{X(y)}] &= c_{\M}\int_\T  \big(\ld - \be \partial_x^2\big)^{-1}\dl_x(z) \dl_y(z)dz \notag \\ 
    &=\tfrac{1}{2}c_{\M}\ld^{-\frac12}\be^{-\frac12} \frac{e^{-\ld^\frac12\be^{-\frac12}|x-y|} + e^{-\ld^\frac12\be^{-\frac12}(1-|x-y|)}}{1 - e^{-\ld^\frac12\be^{-\frac12}}}. \label{covgreen}
    \end{align}
    \eqref{covzeros} is immediate from the definition of $X_-, X_+,$ and $ X_\partial$. Similarly, \eqref{covgreen} follows from \eqref{boundarycov}, \eqref{hformula}, \eqref{X-cov}, \eqref{X+cov}, \eqref{Xpartialdef}, after a straightforward (albeit tedious) computation.
\end{proof}

While Proposition \ref{Markov1} already provides a decomposition of the Gaussian measure $\mu_{\be,\ld}$, it is more convenient to decompose it in a slightly different way. To this end, we define

\begin{align}
\begin{split}
\mu_{-,\ld}[y_a,y_b] &= \Law (X_- + h_{\be,\ld, a,b}[y_a,y_b] \ind_{I_-} ),\\
\mu_{+,\ld}[y_a,y_b] &= \Law (X_+ + h_{\be,\ld, a,b}[y_a,y_b] \ind_{I_+} ).
\end{split}
\label{mu_pm}
\end{align}
When $\ld=1$, or when the value of $\ld$ is clear from the context, we omit the dependence on $\ld$ in the notation, writing $\mu_{\pm}[y_a,y_b]:=\mu_{\pm,\ld}[y_a,y_b]$ (and similarly $\mu_{\partial}:=\mu_{\partial,\ld}$ for the measure in \eqref{mu_b} below).

\noi 
We also define a measure for the boundary values
\begin{align}
\label{mu_b}
\mu_{\partial,\ld} & = \Law  (X_\partial(a), X_\partial(b)).
\end{align}
Finally, we define the natural restriction map $R_{I_\pm}: L^2(\T) \to L^2(I_\pm)$ by
\begin{align}
\label{R_res}
R_{I_\pm} f(x) := f(x).
\end{align} 

For a pair of functions $f_\pm \in L^2(I_\pm)$, we define $f_- \oplus f_+$ to be the unique function in $L^2(\T)$ such that $R_{I_\pm}(f_- \oplus f_+) = f_\pm$.
\noi 
Then, we have the following disintegration result.
\begin{proposition}
We have that 
\begin{gather} \label{eq:disintegration}
(R_{I_-}, R_{I_+})_\#\mu_{\be,\ld} = \int \mu_{-,\ld}[y_a,y_b] \otimes \mu_{+,\ld}[y_a,y_b] d\mu_{\partial ,\ld}(y_a,y_b),
\end{gather}
or equivalently, for every bounded measurable functional $F:L^2(\T) \to \R$, we have that 
\begin{equation} \label{eq:disintegrationExtended}
    \int F(u) d \mu_{\be,\ld}(u) = \int \Big(\iint F(u_- \oplus u_+) d\mu_{-,\ld}[y_a,y_b](u_-)  d\mu_{+,\ld}[y_a,y_b](u_+)\Big) d\mu_{\partial,\ld} (y_a, y_b).
\end{equation}
\end{proposition}

\begin{proof}
We show \eqref{eq:disintegrationExtended}. Let $F:L^2(\T) \to \R$ be a bounded and measurable functional. By Proposition \ref{Markov1}, independence of $X_-, X_+, X_\partial$, and the definitions \eqref{mu_pm} and \eqref{mu_b}, we have that 
\begin{align*}
    &\int F(u) d \mu_{\be,\ld}(u) \\
    &= \E\Big[ F(X_- + X_+ + X_\partial)\Big] \\
    &=\E\Big[ F(X_- + X_+ + h_{\be,\ld,a,b}[g_a,g_b])\Big] \\
    &= \E\Big[ F\big((X_- + h_{\be,\ld,a,b}[g_a,g_b]\ind_{I_-}) \oplus (X_+ + h_{\be,\ld,a,b}[g_a,g_b]\ind_{I_+})\big)\Big] \\
    &= \E\bigg[ \E\Big[F\big((X_- + h_{\be,\ld,a,b}[g_a,g_b]\ind_{I_-}) \oplus (X_+ + h_{\be,\ld,a,b}[g_a,g_b]\ind_{I_+})\big)\Big|g_a,g_b\Big]\bigg] \\
    &= \int \E\Big[F\big((X_- + h_{\be,\ld,a,b}[g_a,g_b]\ind_{I_-}) \oplus (X_+ + h_{\be,\ld,a,b}[g_a,g_b]\ind_{I_+})\big)\Big|g_a,g_b\Big] d\mu_\partial(g_a,g_b) \\
    &=  \int \Big(\iint F(u_- \oplus u_+) d\mu_-[g_a,g_b](u_-)  d\mu_+[g_a,g_b](u_+)\Big) d\mu_\partial (g_a, g_b),
\end{align*}
which is exactly \eqref{eq:disintegrationExtended}, up to renaming the variables.
\end{proof}

For $\be>0$ and $\eta\geq 0$, we define the event 
\begin{align}
\mathcal{B}_{\be,\eta}=\bigg\{  \max_{y\in \{a,b\}} \bigg|\lim_{\eps\to 0} \frac{1}{2\eps} \int_{y-\eps}^{y+\eps} u(x)dx \bigg|  \leq \eta\be^{-\frac 12}\bigg\}. \label{bdryevent}
\end{align}
Then, we have the following result:

\begin{lemma}\label{LEM:bdrysmall}
For any $\be>0$, $\eta \geq 0$, it holds that
\begin{align}
\ind_{C^{0}(\T)\cap \mathcal{B}_{\be,\eta}}(u_{-}\oplus u_+)= \ind_{\{|y_a|,|y_b|\leq \eta \be^{-\frac 12}\}}(y_a,y_b) \label{bdryident}
\end{align}
for a.e. $(u_-,u_+, y_a,y_b)$ with respect to the measure in \eqref{eq:disintegration}.
\end{lemma}
\begin{proof}
Using \eqref{mu_pm}, for each fixed $(y_a,y_b)$, we have
\begin{align*}
\mu_{+}[y_a,y_b] \bigg( \lim_{\eps \to 0} \frac{1}{2\eps} \int_{a-\eps}^{a}u_{+}(x) dx =\frac 12 y_a \bigg) & = \mathbb{P}\bigg(  \lim_{\eps \to 0} \frac{1}{2\eps} \int_{a-\eps}^{a} X_{+}(x) dx =0 \bigg) \\
& = \mathbb{P}\bigg( \bigg\{ \lim_{\eps \to 0} \frac{1}{2\eps} \int_{a-\eps}^{a} X_{+}(x) dx =0 \bigg\} \bigcap C^{\frac 12-}(\T)  \bigg) \\
& = 1.
\end{align*}
Similar arguments establish 
\begin{align*}
\mu_{+}[y_a,y_b] \bigg( \lim_{\eps \to 0} \frac{1}{2\eps} \int_{b}^{b+\eps}u_{+}(x) dx =\frac 12 y_b \bigg) &= 1 ,  \\
\mu_{-}[y_a,y_b] \bigg( \lim_{\eps \to 0} \frac{1}{2\eps} \int_{b-\eps}^{b}u_{-}(x) dx =\frac 12 y_b \bigg) &=\mu_{-}[y_a,y_b] \bigg( \lim_{\eps \to 0} \frac{1}{2\eps} \int_{a}^{a+\eps}u_{-}(x) dx =\frac 12 y_a \bigg)  =  1.
\end{align*}
This motivates defining
\begin{align*}
\text{Lim}(y_a,y_b) = \bigg\{   \lim_{\eps \to 0} \frac{1}{2\eps} \int_{b-\eps}^{b+\eps}(u_{-} \oplus u_+)(x) dx =y_b\bigg\} \bigcap  \bigg\{   \lim_{\eps \to 0} \frac{1}{2\eps} \int_{a-\eps}^{a+\eps}(u_{-} \oplus u_+)(x) dx =y_a\bigg\} 
\end{align*}
which has $\mu_{-}[y_a,y_b]\otimes \mu_{+}[y_a,y_b]$-measure equal to one.
On the event $\text{Lim}(y_a,y_b)$, we then have the identity
\begin{align}
\ind_{C^{0}(\T)\cap \mathcal{B}_{\be,\eta}}(u_- \oplus u_+) = \ind_{C^{0}(\T)}(u_- \oplus u_+) \ind_{\{|y_a|,|y_b|\leq \eta \be^{-\frac 12}\}}(y_a,y_b). \label{bdryevent1}
\end{align}
Moreover, using that $\mu_{\be,\ld}(C^0(\T))=1$ and \eqref{eq:disintegrationExtended}, we have that 
\begin{align}
\mu_{-}[y_a,y_b]  \otimes \mu_{+}[y_a,y_b]  \big( u_- \oplus u_+ \in C^0(\T)\big) = 1
\label{bdryevent2}
\end{align}
for a.e. $y_a,y_b$.
Thus, by \eqref{bdryevent1}, and \eqref{bdryevent2}, we have 
\begin{align*}
\int &\bigg(  \iint \ind_{C^{0}(\T)\cap \mathcal{B}_{\be,\eta}}(u_{-}\oplus u_+) d\mu_{-}[y_a,y_b](u_-) d\mu_{+}[y_a,y_b](u_+) \bigg) d\mu_{\partial}(y_a,y_b) \\
& =  \int  \bigg(  \iint \ind_{C^{0}(\T)\cap \mathcal{B}_{\be,\eta} \cap \text{Lim}(y_a,y_b) }(u_{-}\oplus u_+) d\mu_{-}[y_a,y_b](u_-) d\mu_{+}[y_a,y_b](u_+) \bigg) d\mu_{\partial}(y_a,y_b)  \\
& =  \int  \ind_{\{|y_a|,|y_b|\leq \eta \be^{-\frac 12}\}}(y_a,y_b)  \bigg(  \iint \ind_{C^{0}(\T) }(u_{-}\oplus u_+) d\mu_{-}[y_a,y_b](u_-) d\mu_{+}[y_a,y_b](u_+) \bigg) d\mu_{\partial}(y_a,y_b) \\
& =   \int  \ind_{\{|y_a|,|y_b|\leq \eta \be^{-\frac 12}\}} (y_a,y_b)\, d\mu_{\partial}(y_a,y_b).
\end{align*}
Since, by \eqref{bdryevent1}, the two sides of \eqref{bdryident} coincide on the set $\text{Lim}(y_a,y_b)\cap\{u_-\oplus u_+\in C^0(\T)\}$, which, by \eqref{bdryevent2}, has full $\mu_{-}[y_a,y_b]\otimes\mu_{+}[y_a,y_b]$-measure for $\mu_\partial$-a.e.~$(y_a,y_b)$, this proves \eqref{bdryident}.
\end{proof}

Finally, we deduce a similar decomposition for measures that are absolutely continuous with respect to $\mu_{\be,\ld}$.

\begin{lemma}\label{LEM:Vmarkov}
    Let $\mathcal{V}: L^2(\T) \to \R$ be a nonnegative measurable functional, and let $\mathcal{V}_-: L^2(I_-) \to \R$ be another nonnegative measurable functional. Suppose, moreover, that
    \begin{align}
        \int \mathcal{V}(u) \mathcal{V}_-(R_{I_-}u) d \mu_{\be,\ld}(u) = 1. 
        \label{Vmuassumption}
    \end{align}
    Define the family of probability measures on $L^2(I_+)$ (indexed by $u_-, y_a, y_b$) given by  
    $$d \rho_\mathcal{V}[u_-,y_a,y_b](u_+) = \frac{\mathcal{V}(u_- \oplus u_+)}{\int \mathcal{V}(u_- \oplus u_+) d \mu_+[y_a,y_b](u_+)} d \mu_+[y_a,y_b](u_+), $$
    with the understanding that $ \rho_\mathcal{V}$ is defined only when the denominator is non-zero.
    Then, there exist a family of probability measures $\nu_-[y_a,y_b]$ on $L^2(I_-)$ concentrated on the set $\{\mathcal{V}_->0\}$, and a probability measure $\nu_\partial$ on $\M^2$, such that, for every bounded measurable functional $F:L^2(\T) \to \R$, 
    \begin{equation} \label{eq:MarkovFinal}
    \begin{aligned}
                &\int F(u) \mathcal{V}(u) \mathcal{V}_-(R_{I_-}u) d\mu_{\be,\ld}(u) \\
                &= \iint_{\{\mathcal{V_-} > 0\}} \Big(\int_{\{\mathcal{V} > 0\}} F(u_- \oplus u_+) d \rho_\mathcal{V}[u_-,y_a,y_b](u_+)\Big) d\nu_-[y_a,y_b](u_-) d\nu_\partial(y_a,y_b).
    \end{aligned}
    \end{equation}
    Moreover, 

    \begin{align}
        d\nu_-[y_a,y_b](u_-) &= \frac{\mathcal{V}_-(u_-) \int \mathcal{V}(u_- \oplus u_+) d \mu_+[y_a,y_b](u_+) }{ \iint \mathcal{V}(u_- \oplus u_+) \mathcal{V}_-(u_-)d \mu_+[y_a,y_b](u_+) d \mu_-[y_a,y_b](u_-)}\, d\mu_-[y_a,y_b](u_-),\\
        d\nu_\partial(y_a,y_b) &= \Big(\iint \mathcal{V}(u_- \oplus u_+) \mathcal{V}_-(u_-)d \mu_+[y_a,y_b](u_+) d \mu_-[y_a,y_b](u_-)\Big) d\mu_\partial(y_a,y_b).
    \end{align}
\end{lemma}
\begin{proof}
    We have that \eqref{eq:MarkovFinal} follows immediately from the definition of $\nu_-,\nu_\partial$ and \eqref{eq:disintegrationExtended}, so we just need to check that $\nu_-,\nu_\partial$ are probability measures. This is immediate for $\nu_-$ by definition. Moreover, by \eqref{eq:disintegrationExtended} once again, we have that 
    \begin{align*}
        &\int d \nu_\partial(y_a,y_b) \\
        &= \int \Big(\iint \mathcal{V}(u_- \oplus u_+) \mathcal{V}_-(u_-)d \mu_+[y_a,y_b](u_+) d \mu_-[y_a,y_b](u_-) \Big) d\mu_\partial(y_a,y_b) \\
        &= \int \mathcal{V}(u) \mathcal{V}_-(R_{I_-}u) d\mu_{\be,\ld}(u) = 1
    \end{align*}
    by the assumption \eqref{Vmuassumption}.
\end{proof}

\subsection{Fourth moment theorem}

We will need the following version of the celebrated fourth moment theorem by Nualart--Peccati \cite{NuPe}.

\begin{proposition}\label{PROP:3thm}

    Let $(X_n,Y_n)$ be a sequence of $\R^2$-valued random variables such that $X_n \in \mathcal{H}_1$ and $Y_n \in \mathcal{H}_1 \oplus \mathcal{H}_2$.
    Let $Y^{(2)}_n = \Pi_2(Y_n)$ be the component of $Y_n$ in the homogeneous Wiener chaos of order $2$. Suppose that there exist $a_{11}, a_{22}, a' \in \R$ such that
    \begin{equation}\label{eq:3theoremHP}
    \begin{aligned}
        \lim_{n \to \infty} \E[X_n^2] &= a_{11} > 0, \\
        \lim_{n \to \infty} \E[X_n Y_n] &= 0, \\
        \lim_{n \to \infty} \E[Y_n^2] &= a_{22}, \\
        \lim_{n \to \infty} \E[ \Pi_{2}(Y_n)^2] &= a' > 0,\\
        \lim_{n \to \infty} \E[ \Pi_{2}(Y_{n})^4] &= 3 (a')^{2}.
    \end{aligned}
    \end{equation}
Then, for $n$ large enough, the law of the random variable $(X_n,Y_n)$ admits a density $\rho_n(x,y)$, and 
\begin{equation} \label{eq:3theoremBound}
    \lim_{n \to \infty} \bigg\| \rho_n(x,y) - \frac{1}{2\pi \sqrt{a_{11} a_{22}}} \exp\Big(-\frac{x^2}{2a_{11}} - \frac{y^2}{2a_{22}}\Big)\bigg\|_{C^{1}(\R^2)\cap W^{1,1}(\R^2)} = 0.
\end{equation} 
\end{proposition}
\begin{proof}
    The proof is a collection of known results. First of all, by \cite[Theorem 2.1]{CaNoNu}, we have that 
    $(X_n,Y_n)$ converges in law to 
    $$\mathcal{N}\left(0,
    \begin{pmatrix}
        a_{11} & 0 \\
        0 & a_{22}
    \end{pmatrix}
    \right).$$
    Moreover, $(X_n,\Pi_{2}(Y_n))$ converges in law to 
    $$ \mathcal{N}\left(0,
    \begin{pmatrix}
        a_{11} & 0 \\
        0 & a'
    \end{pmatrix}
    \right).$$
    Therefore, by \cite[Theorem 11]{HeMaPo}, followed by \cite[Lemma 23]{HeMaPo}, we have that for $n$ large enough, $\rho_n(x,y)$ exists and 
    $$ \limsup_{n \to \infty}\|\rho_n\|_{W^{q,1}} < \infty $$
    for every $q > 0$. Denote by $\rho_\infty$ the Gaussian density appearing in \eqref{eq:3theoremBound}. By L\'evy's continuity theorem, convergence in law is equivalent to pointwise convergence of the characteristic functions $\widehat{\rho}_n(\xi) = \E[e^{i\xi\cdot(X_n,Y_n)}]$. Since $|\widehat{\rho}_n|\le 1$, the dominated convergence theorem gives
    $$ \|\rho_n-\rho_\infty\|_{H^{-2}(\R^2)}^2 \les \int_{\R^2}\frac{|\widehat{\rho}_n(\xi)-\widehat{\rho}_\infty(\xi)|^2}{(1+|\xi|^2)^{2}}\,d\xi \longrightarrow 0, $$
    as $n\to\infty$. Moreover, by the Sobolev embedding $W^{1,1}(\R^2)\subset L^2(\R^2)$, we have $\limsup_{n\to\infty}\|\rho_n\|_{H^q(\R^2)}<\infty$ for every $q>0$. Therefore, by interpolation, for every $s\ge -2$, we obtain
    $$ \lim_{n \to \infty} \|\rho_n - \rho_\infty\|_{H^{s}(\R^2)} = 0,$$
    and the convergence in $C^1(\R^2)$ in \eqref{eq:3theoremBound} follows from the Sobolev embedding $H^s(\R^2)\subset C^1(\R^2)$, $s>2$. Finally, since $\rho_n$ and $\rho_\infty$ are probability densities and $\rho_n\to\rho_\infty$ pointwise, we have that $\rho_n\to\rho_\infty$ in $L^1(\R^2)$. As $\limsup_{n\to\infty}\|\rho_n-\rho_\infty\|_{W^{2,1}(\R^2)}<\infty$, the interpolation inequality $\|\nabla g\|_{L^1(\R^2)}\les\|g\|_{L^1(\R^2)}^{\frac12}\|\nabla^2 g\|_{L^1(\R^2)}^{\frac12}$ then gives the convergence in $W^{1,1}(\R^2)$. 
\end{proof}

\begin{remark}\rm \label{RMK:3thm1d}
If only the second component is considered, Proposition~\ref{PROP:3thm} reads as follows. Let $\{Y_n\}_{n\in\N}$ be a sequence of real-valued random variables such that $Y_n\in\mathcal{H}_1\oplus\mathcal{H}_2$, and suppose that there exist $a_{22},a'\in\R$ such that $\lim_{n\to\infty}\E[Y_n^2]=a_{22}$, $\lim_{n\to\infty}\E[\Pi_2(Y_n)^2]=a'>0$, and $\lim_{n\to\infty}\E[\Pi_2(Y_n)^4]=3(a')^2$. Then, for $n$ large enough, the law of $Y_n$ admits a density $f_n$, and
\begin{equation}\label{eq:3theorem1d}
\lim_{n\to\infty}\bigg\|f_n(y)-\frac{1}{\sqrt{2\pi a_{22}}}\exp\Big(-\frac{y^2}{2a_{22}}\Big)\bigg\|_{C^{1}(\R)}=0.
\end{equation}
The proof of this fact is virtually identical, but we can also obtain it by adding an artificial, independent random variable $X \sim \mathcal{N}(0,1)$, and applying Proposition \ref{PROP:3thm} to the sequence $(X_n, Y_n)$, with $X_n \equiv X$.
\end{remark}

\subsection{Variational formulation}
\label{SUBSEC:var}

We rely heavily on the
 variational formula for the partition function
as in \cite{TW, OOT}.
Let us first introduce some notation.
Let $B^{\M}$ be a cylindrical Wiener process on $L^2(\T)$, 
given by 
\begin{align}
B^{\M}(t) = \sum_{n \in \Z} B^{\M}_n(t) e_n,
\label{P1}
\end{align}

\noi
where  
$\{B^{\R}_n\}_{n \in \Z}$ is a sequence of mutually independent complex-valued
Brownian motions subject to the condition $\cj{B^{\R}_n}= B^{\R}_{-n}$, $n \in \Z$, and normalised so that $\E[|B_{n}^{\R}(t)|^2]=t$, while $\{B^{\CC}_n\}_{n \in \Z}$ is a sequence of mutually independent complex-valued Brownian motions normalised such that $\E[|B^{\CC}_n(t)|^2] = 2t$ (namely, $B^{\CC}_n = W_n + i \wt{W}_n$, where $\{W_n, \wt{W}_n\}_{n\in\Z}$ are independent standard real-valued Brownian motions). 
Then, given $\be > 0$, define a centred Gaussian process $Y_\be$
by 
\begin{align}
Y_\be(t)
=  \jb{\dx}_\be^{-1}B^{\M}(t), 
\label{P2}
\end{align}

\noi
where $\jb{\dx}_\be$ is as in \eqref{be1}. Note that we do not carry around a superscript $\M$ on $Y_{\be}$.
For each $\be > 0$, 
the process  $Y_\be$
is a cylindrical Wiener process on
$\jb{\dx}_\be^{-1} L^2(\T) \, (= H^1(\T))$.
Furthermore, 
note that 
we have $\Law(Y_\be(1)) = \mu^{\M}_\be$, 
where $\mu^{\M}_\be$ is as in~\eqref{gauss1}.

We now state the  Bou\'e--Dupuis variational formula \cite{BD,Z, Ust,   TW}.
Under assumption \textup{(i)} below, this version is Proposition A.2 in \cite{TW}, while, under assumption \textup{(ii)}, see \cite{Ust} and, for this formulation, \cite{OOT}.

\begin{lemma}\label{LEM:var3}
Given $\be > 0$, let $Y_\be$ be as in \eqref{P2}.
Given small $\eps > 0$, suppose that  $F:H^{\frac 12 - \eps}(\T) \to \R$
is a measurable function that is either \textup{(i)} bounded from below or \textup{(ii)} $\E[ |F(u)|^{q}] <\infty$ and $\E[ (e^{ |F(u)|})^{p}] <\infty$ for some $1<p,q<\infty$ satisfying $\frac 1q +\frac 1p=1$.
Then, we have
\begin{align}
 \log \E_{\mu^{\M}_\be}\Big[e^{F(u)}\Big]
= \sup_{\dr \in \mathbb H_a}
\E_{\PP}\bigg[ F(Y_\be(1) +  I_\be(\dr)(1)) - \frac{1}{2} \int_0^1 \| \dr(t) \|_{L^2_x}^2 dt \bigg], 
\label{P3}
\end{align}

\noi
where  
 $\Ha$ denotes the space of drifts, 
consisting of  progressively measurable processes 
\textup{(}with respect to the filtration induced by $Y_\be$\textup{)}
belonging to
$L^2([0,1]; L^2(\T))$ with $\E_{\PP}\big[\int_0^1\|\dr(t)\|_{L^2_x}^2dt\big]<\infty$,
and 
$I_\be(\dr)$ is  defined by 
\begin{align}
 I_\be(\dr)(t) = \int_0^t \jb{\dx}^{-1}_\be \dr(t') dt'.
\label{P3a}
\end{align}

\end{lemma}

This particular version of the variational formula allows us to proceed
without introducing a frequency cutoff or a truncation in size of $F$ in \eqref{P3}.
Compare this with the situations in \cite{OOT, OOT2, OST2},
where both a frequency cutoff and a truncation in size of the potential energies
were required.

In the  formulation above, 
we used the facts that 
$\big(\jb{\dx}_\be^{-1} L^2(\T), \jb{\dx}_\be^{-\frac 12 + \eps} L^2(\T), \mu^{\M}_\be\big)$
is an abstract Wiener space and 
that 
$\jb{\dx}_\be^{-\frac 12 + \eps} L^2(\T) = H^{\frac 12 - \eps}(\T)$
for each $\be > 0$.

For simplicity, we denote  $Y_\be(1)$ and $I_\be(\dr)(1)$ by  $Y_\be$
and $\Dr_\be = I_\be(\dr)$, respectively,  
  in the following.
We next state a lemma on the  pathwise regularity bounds  of 
$Y_\be$ and $I_\be(\dr)$.

\begin{lemma}  \label{LEM:Dr}
	
\textup{(i)} 
Let $1 \le p, r < \infty$.
Then, 
we have 
\begin{align}
\E 
\Bigg[ &
\Bigg( \be^\frac 14\|Y_\be\|_{L^r}
+ \be^\frac 12\|:\!|Y_\be|^2\!:\|_{L^r}
+ 
\be^\frac 34\| :\! |Y_\be|^2 Y_{\be} \!:  \|_{L^r}
+ \be^\frac 34\Big|\int_\T:\!|Y_\be|^4\!:dx\Big|\Bigg)^p
\Bigg]
\leq C_{p, r} <\infty,
\label{P4}
\end{align}

\noi
uniformly in small $\b > 0$. Moreover, 
\begin{align}
    \E[ ( \be^{\frac 14+}\|Y_{\be}\|_{L^{\infty}})^{p}] \leq C_{p} <\infty. \label{YLinfty}
\end{align}
	
\smallskip
	
\noi
\textup{(ii)} 
Let $0 < \be \le 1$ and $0 \le s \le 1$. Then, for any $\dr \in \Ha$, we have
\begin{align}
\| I_\be (\dr)(1) \|_{H^{s}}^2 \les \be^{-s} \int_0^1 \| \dr(t) \|_{L^2}^2dt, 
\label{CM}
\end{align}

\noi
where the implicit constant is independent of $0 < \be \le 1$.

\end{lemma}

\begin{proof}
Let $p \ge r$.
Then, 
from Minkowski's inequality followed by Lemma~\ref{LEM:hyp}, Lemma~\ref{LEM:Wick2}, 
\eqref{P2}, and a Riemann sum approximation, we have 

\begin{align}
\begin{split}
\be^\frac k4 \Big\|\|:\!|Y_\be|^k\!:\|_{L^r_x}\Big\|_{L^p(\O)}
& \leq\be^\frac k4 \Big\|\|:\!|Y_\be|^k(x)\!:\|_{L^p(\O)}\Big\|_{L^r_x}
\leq p^\frac{k}{2} \be^\frac k4 \Big\|\|:\!|Y_\be|^k(x)\!:\|_{L^2(\O)}\Big\|_{L^r_x}\\
& \les p^\frac{k}{2} \be^\frac k4 \Big\| \|Y_\be(x)\|_{L^2(\O)}^k\Big\|_{L^r_x}
 =  p^\frac{k}{2}
\bigg(\sum_{n \in \Z} \frac{c_{\M}\be^\frac 12}{1 + 4\pi^2 \be n^2}\bigg)^\frac k 2 \les p^\frac{k}{2},
\end{split} \label{P41}
\end{align}
for $k=2$. Similar computations hold for $Y_{\be}$ and for $:\! |Y_{\be}|^2 Y_{\be}\!:$.
This handles the first three terms in \eqref{P4}.
As for the last term in \eqref{P4}, see 
Lemma 2.1 in \cite{OQV}. The bound for \eqref{YLinfty} follows from a similar argument as in \eqref{P41} but first using Sobolev inequality to embed into a finite index $L^r$-space at the cost of a small amount of derivatives, which are ultimately responsible for the worse rate $\be^{-\frac 14-}$.

As for Part (ii), 
first note that 
\begin{align}
\frac{\jb{n}^{2s}}{\jb{n}_\be^{2}} 
\le \frac {(1+ 4\pi^2 n^2)^s}
{(1+ 4\pi^2 \be n^2)^s}
 \les \be^{-s}
\label{be3}
\end{align}

\noi
for $ 0\le s \le 1$.
Then, 
the estimate \eqref{CM}
follows  from Minkowski's and Cauchy--Schwarz' inequalities
together with \eqref{be3}.
See the proof of Lemma 4.7 in \cite{GOTW}.
\end{proof}

Given $\be > 0$, define $R_\be$ by 
\begin{align}
R_\be (u )  & = 
 \s\be \int_{\T}  :\! |u|^4 \!:   dx.
\label{RR1}
\end{align}
Then, under the condition $\int_{\T} |u|^2  dx\leq K \b^{-\frac{1}{2}}$,
it follows from
the definition of the Wick powers (see \eqref{wick4}) and \eqref{ab2} that
there exists a (deterministic) constant $C_0 > 0$ such that
\begin{align}
\bigg| \s\be \int_{\T}   |u|^4    dx - R_\be(u)\bigg|
 \le 6  \s \be^\frac12 a_\be \cdot \be^\frac 12 \int_\T |u|^2 dx + 3\s \be a_\be^2
\le  C_0(1+K)\s
 \label{RR2}
 \end{align}

\noi
for any small $\be > 0$. Here, we used that $u^4 - :\!u^4\!: \, = 6a_\be u^2 - 3a_\be^2$ in the real-valued case, while $|u|^4 - :\!|u|^4\!: \, = 4a_\be |u|^2 - 2a_\be^2$ in the complex-valued case.

Note that, in the real-valued case $\M=\R$, we have
\begin{align}
\begin{split}
R_\be (Y_\be + \Dr_\be )  & =
 \s\be \int_{\T}  :\! Y_\be^4 \!:   dx
+ 4\s\be \int_{\T}  :\! Y_\be^3 \!:  \Dr_\be  \, dx
+6\s \be \int_{\T}  :\! Y_\be^2 \!:  \Dr_\be ^2 \, dx
\\
&\hphantom{X}
+ 4\s \be \int_{\T} Y_\be  \Dr_\be ^3 \, dx
+ \s \be \int_{\T} \Dr_\be ^4 \, dx.
\end{split}
\label{RR3}
\end{align}
In the complex-valued case $\M=\CC$, we have instead
\begin{align}
\begin{split}
R_\be (Y_\be + \Dr_\be )  & =
 \s\be \int_{\T}  :\! |Y_\be|^4 \!:   dx
+ 4\s\be \int_{\T}  \Re\big(\cj{:\! |Y_\be|^2 Y_\be \!:}\, \Dr_\be\big)  \, dx
+4\s \be \int_{\T}  :\! |Y_\be|^2 \!:  |\Dr_\be| ^2 \, dx
\\
&\hphantom{X}
+2\s \be \int_{\T}  \Re\big(\cj{Y_\be}^{\,2}  \Dr_\be ^2\big) \, dx
+ 4\s \be \int_{\T} \Re\big(\cj{Y_\be}  \Dr_\be\big) |\Dr_\be|^2 \, dx
+ \s \be \int_{\T} |\Dr_\be| ^4 \, dx,
\end{split}
\label{RR3C}
\end{align}
where $:\! |Y_\be|^2 Y_\be \!: \, = (|Y_\be|^2-2a_\be)Y_\be$ is the Wick renormalised cubic power defined in Subsection~\ref{INTRO:SUBSEC:notation}. The terms in \eqref{RR3C} are estimated exactly as the corresponding terms in \eqref{RR3} (see Lemma~\ref{LEM:Dr1} below), since $\be^{\frac12}\|Y_\be^2\|_{L^r}$ satisfies the same bound as $\be^{\frac12}\|:\!|Y_\be|^2\!:\|_{L^r}$ in \eqref{P4}.

The following pathwise bounds follow
from an elementary computation.
Note that the terms on the right-hand sides
appear with the correct powers of $\beta$
so that they 
may be controlled by Lemma \ref{LEM:Dr}
or the $L^2$-cutoff.

\begin{lemma} \label{LEM:Dr1}
Let $\dl > 0$.
There exist $c(\dl) > 0$ and $C> 0$ such that 
\begin{align}
\begin{split}
\bigg| \be \int_{\T}  :\! Y_\be^3 \!:  \Dr_\be dx  \bigg|
&\les  \|\be^{\frac 34} :\! Y_\be^3 \!: \|_{L^2}^2  
+ 
 \| \be^\frac 14\Dr_\be \|_{ L^2}^2,   
\end{split}
\label{Y1}\\
\bigg| \be \int_{\T}  :\! Y_\be^2 \!: \Dr_\be ^2 dx \bigg|
&\le c(\dl) \| \be^{\frac 12} :\! Y_\be^2 \!: \|_{L^3}^3  
+ C \dl \Big(
\| \be^\frac 14\Dr_\be \|_{ H^{\frac 12}}^2 + 
\|\be^\frac 14 \Dr_\be  \|_{L^2}^4   \Big),   
\label{Y2} \\
\begin{split}
\bigg| \be  \int_{\T}  Y_\be \Dr_\be ^3    dx\bigg|
&\le c(\dl) \|\be^{\frac 14}  Y_\be \|_{L^7}^7
+ C\dl \Big( \| \be^\frac 14 \Dr_\be \|_{ H^{\frac 12}}^2 + 
\| \be^\frac 14 \Dr_\be  \|_{L^2}^8   \Big), 
\end{split}
\label{Y3}
\end{align}

\noi
uniformly in $\be > 0$.

\end{lemma}

\begin{proof}
By writing $\be   :\! Y_\be^3 \!:  \Dr_\be 
= (\be^\frac 34  :\! Y_\be^3 \!:) (\be^\frac 14  \Dr_\be)$, 
the first bound \eqref{Y1} follows from Cauchy's inequality.
By Young's inequality, 
we have
\begin{align}
\bigg| \be \int_{\T}  :\! Y_\be^2 \!: \Dr_\be ^2 dx \bigg|
\le c(\dl)   \| \be^{\frac 12}:\! Y_\be^2 \!: \|_{L^3}^3  
+ \dl \| \be^\frac 14 \Dr_\be\|_{L^3}^3.
\label{Y4}
\end{align}

\noi
By Sobolev's inequality, interpolation (Lemma \ref{LEM:prod}\,(i)), 
and Cauchy's inequality, we have
\begin{align}
\begin{split}
\| \be^\frac 14 \Dr_\be\|_{L^3}^3
& \les 
\| \be^\frac 14 \Dr_\be\|_{H^\frac 16}^3
\les 
\| \be^\frac 14 \Dr_\be\|_{H^\frac 12}
\| \be^\frac 14 \Dr_\be\|_{L^2}^2\\
& \les 
\| \be^\frac 14 \Dr_\be\|_{H^\frac 12}^2
+ 
\| \be^\frac 14 \Dr_\be\|_{L^2}^4.
\end{split}
\label{Y5}
\end{align}

\noi
The second bound \eqref{Y2} then follows
from \eqref{Y4} and \eqref{Y5}.
Similarly, by Young's inequality, we have 
\begin{align}
\bigg| \be  \int_{\T}  Y_\be \Dr_\be ^3    dx\bigg|
\le c(\dl)  \|\be^{\frac 14}  Y_\be \|_{L^7}^7
+  \dl \|\be^{\frac 14}  \Dr_\be \|_{L^\frac 72}^\frac 72.
\label{Y6}
\end{align}

\noi
By Sobolev's inequality, interpolation (Lemma \ref{LEM:prod}\,(i)), 
and Young's  inequality, we have
\begin{align}
\begin{split}
 \|\be^{\frac 14}  \Dr_\be \|_{L^\frac 72}^\frac 72
&  \les  \|\be^{\frac 14}  \Dr_\be \|_{H^\frac{3}{14}}^\frac 72
\les   \|\be^{\frac 14}  \Dr_\be \|_{H^\frac1{2}}^\frac 32
 \|\be^{\frac 14}  \Dr_\be \|_{L^2}^2\\
 & \les 
   \|\be^{\frac 14}  \Dr_\be \|_{H^\frac1{2}}^2
   + 
\|\be^{\frac 14}  \Dr_\be \|_{L^2}^8.
\end{split}
\label{Y7}
\end{align}

\noi
Then, the third  bound \eqref{Y3} follows
from \eqref{Y6} and \eqref{Y7}.
\end{proof}

Later on it will be advantageous to be able to assume that the law of an almost optimiser to the variational formulation for \eqref{Gibbs1} is invariant under the transformation:
\begin{align}
    \TT_{y,\phi} : V \mapsto e^{i\phi}V(\cdot -y) \label{Smap}
\end{align}

for $(y,\phi)\in \T \times (\R/2\pi\Z)$, endowed with the normalised Lebesgue measure $dy\,d\phi$. In the real-valued case $\M=\R$, we only consider $\phi\in\{0,\pi\}$, namely, the maps $V\mapsto \pm V(\cdot-y)$. We also replace $\T \times (\R/2\pi\Z)$ by $\T\times\{0,\pi\}$, endowed with the product of the normalised Lebesgue measure and of the normalised counting measure. We say that a functional $F$ is $\TT$-invariant if for any $(y,\phi)\in \T \times (\R/2\pi\Z)$, it holds that 
\begin{align}
    F(\TT_{y,\phi}u) = F(u). \label{Sinv}
\end{align}
Similarly, given a probability measure $\rho$ on $L^2(\T)$, we say that it is $\mathcal{T}$-invariant if 
\begin{align}
(\mathcal{T}_{y,\phi})_{\ast}\rho=\rho \label{Tinv}
\end{align}
 for all $(y,\phi)\in \T \times (\R/2\pi\Z)$.

\begin{lemma}\label{LEM:Sinv}
Given small $\eps>0$, suppose that $F:H^{\frac 12-\eps}(\T)\to \R$ is a measurable, $\TT$-invariant functional that is bounded from below. Define the expanded probability space
\begin{align}
    \wt{\Omega}:= \Omega \times \T \times (\R/2\pi\Z),  \quad \wt{\mathcal{F}}:= \mathcal{F}\otimes \mathcal{B}(\T \times (\R/2\pi\Z)), \quad  \wt{\PP}:= \PP \otimes dy d\phi \label{enlarged}
\end{align}
and given a random variable $V(\o;x)$ on $(\O,\mathcal{F},\PP)$ we lift it to a measurable random variable on the probability space $(\wt{\O}, \wt{\mathcal{F}}, \wt{\PP})$ by defining
\begin{align*}
    \wt{V}(\o, y,\phi;x) := \TT_{y,\phi}V(\o;x).
\end{align*}
Then, we have 
\begin{align}
 \log \E_{\mu_\be}\Big[e^{F(u)}\Big]
= \sup_{\wt{\dr} \in \wt{\mathbb H_a}}
\E_{\wt{\PP}}\bigg[ F(\wt{Y}_\be(1) +  \wt{I_\be(\dr)(1)}) - \frac{1}{2} \int_0^1 \| \wt{\dr}(t) \|_{L^2_x}^2 dt \bigg], 
\label{P32}
\end{align}
\noi
where $\wt{\Ha}$ denotes the space of drifts,
consisting of  progressively measurable processes
\textup{(}with respect to the filtration generated by $(y,\phi)$ and $\wt{Y}_\be$\textup{)}
belonging to
$L^2([0,1]; L^2(\T))$ with $\E_{\wt{\PP}}\big[\int_0^1\|\wt{\dr}(t)\|_{L^2_x}^2dt\big]<\infty$,
with 
$\wt{I_\be(\dr)}= I_{\be}(\wt{\dr})$ and such that the law of $\wt{I_\be(\dr)}$ is $\TT$-invariant; namely,
\begin{align}
    \textup{Law}( \TT_{y,\phi}\wt{I_\be(\dr)}) = \textup{Law}( \wt{I_\be(\dr)})
    \label{Slaw}
\end{align}
for any $(y,\phi)\in \T \times (\R/2\pi\Z)$.
\end{lemma}
\begin{proof}
As $Y_{\be}$ is a mean-zero Gaussian process whose covariance $\E[Y_\be(t,x)\cj{Y_\be(t',x')}]$ depends only on $t\wedge t'$ and $x-x'$ and which, when $\M=\CC$, satisfies $\E[Y_\be(t,x)Y_\be(t',x')]=0$, the law of the process $Y_\be$ is $\TT$-invariant; in particular, we clearly have that $\text{Law}( \wt{Y_{\be}(1)})=\mu_{\be}$. 

As $F$ is $\TT$-invariant, it follows from the definitions in \eqref{enlarged} that
\begin{align*}
    \E_{\wt{\PP}}\bigg[ F(\wt{Y}_\be(1) +  \wt{I_\be(\dr)(1)}) - \frac{1}{2} \int_0^1 \| \wt{\dr}(t) \|_{L^2_x}^2 dt \bigg]  = \E_{\PP}\bigg[ F(Y_\be(1) +  I_\be(\dr)(1)) - \frac{1}{2} \int_0^1 \| \dr(t) \|_{L^2_x}^2 dt \bigg],
\end{align*}
which shows that the right-hand side of \eqref{P32} is bounded from below by the right-hand side of \eqref{P3} (the lifted drift $\wt{\dr}=\TT_{y,\phi}\dr$ belongs to $\wt{\Ha}$, and its law satisfies \eqref{Slaw}, as verified below). The reverse inequality follows from \eqref{P3} applied conditionally on $(y,\phi)$, since $(y,\phi)$ is independent of $\wt{Y}_\be$ and $\Law(\wt{Y}_\be)=\Law(Y_\be)$. This proves \eqref{P32}.

Lastly, we verify \eqref{Slaw}. Indeed, for any bounded measurable test function $G$, we have
\begin{align*}
    \int G(\TT_{y,\phi}\wt{V})d\wt{\PP} & = \iint G( \TT_{y,\phi} \TT_{y',\phi'}V) d\PP dy' d\phi' \\ 
    &= \iint G( \TT_{y+y',\phi+\phi'} V) d\PP dy' d\phi' \\
    & = \iint G( \TT_{y+y',\phi+\phi'} V)dy' d\phi' d\PP \\
    & = \iint G(\TT_{y',\phi'}V) dy' d\phi' d\PP \\
    & = \iint G( \wt{V}) d\wt{\PP}.
\end{align*}
This completes the proof.
\end{proof}

\begin{remark}\rm \label{RMK:Sinv}
In view of Lemma~\ref{LEM:Sinv} and the fact that the functional
\begin{align*}
    F(u) = \ind_{\{ \int_{\T} |u|^2 dx \leq K\be^{-\frac 12} \}} \s \be \int_{\T}|u|^4 dx 
\end{align*}
is $\TT$-invariant, whenever we utilise the variational formula for $e^{F(u)}$, we may always enlarge the probability space and assume that all drifts $\wt{I_{\be}(\ta)}$ have $\TT$-invariant laws. To not overburden the notation, from now on we work on this expanded probability space and no longer write the tildes.
\end{remark}

We can also convert information on the almost optimisers into information on the measure (in total variation). More specifically, we have the following result.

\begin{proposition}\label{PROP:TV}
    
Let $\eps_0>0$ be small, and let $F: H^{\frac 12 - \eps_0}(\T) \to \R$ be a measurable function that is bounded from below. Suppose that 
    $$ \log \E_{\mu_\be}\Big[e^{F(u)}\Big] < \infty.$$
    Let $0 < \eps \le 1$, and let $\dr^*$ be an $\eps$-almost optimiser for the expression \eqref{P3}, in the sense that 

    $$ \sup_{\dr \in \mathbb H_a}
    \E_{\PP}\bigg[ F(Y_\be(1) +  I_\be(\dr)(1)) - \frac{1}{2} \int_0^1 \| \dr(t) \|_{L^2_x}^2 dt \bigg] \le  \eps + \E_{\PP}\bigg[ F(Y_\be(1) +  I_\be(\dr^*)(1)) - \frac{1}{2} \int_0^1 \| \dr^*(t) \|_{L^2_x}^2 dt \bigg].$$
    Define the probability measures 
    \begin{align*}
        \rho_F := \frac{e^F}{\int e^F d \mu_\be} d \mu_\be \quad \text{and} \quad 
        \rho_{\dr^*} := \Law(Y_\be(1) + I_\be(\dr^{\ast})(1)).
    \end{align*}  
    Then, 
    \begin{align}
        \| \rho_F - \rho_{\dr^*}\|_{\mathrm{TV}} \les \eps^\frac12,  
    \end{align}
    or equivalently, for any bounded measurable function $G$, we have that 
    $$ \Big|\int G(u) d\rho_F(u) - \int G(u) d\rho_{\dr^*}(u)\Big| \les \eps^\frac12 \|G\|_{L^\infty}. $$
\end{proposition}
\begin{proof}
    We have that
    $$ \| \rho_F - \rho_{\dr^*}\|_{\mathrm{TV}} = \max_{G:\ \| G \|_{L^\infty} \le 1} \int G(u) d\rho_{\dr^*}(u) - \int G(u) d\rho_F(u).$$
    Let $G$ be a functional that realises this maximum, and let $\ld \ll 1$. Since $|G| \le 1$, we have that 
    $$ \int G(u) d\rho_F(u) = \frac{1}{\ld} \log \frac{\int \exp(\ld G(u) + F(u)) d \mu_\be(u)}{\int \exp(F(u)) d \mu_\be(u)} + O(\ld). $$
    By \eqref{P3} applied to $\ld G + F$ and $F$ respectively, we also have that 

    \begin{align*}
       & \log \frac{\int \exp(\ld G(u) + F(u)) d \mu_\be(u)}{\int \exp(F(u)) d \mu_\be(u)} \\
       &= \sup_{\dr \in \mathbb H_a}
    \E_{\PP}\bigg[ \ld G(Y_\be(1) +  I_\be(\dr)(1)) + F(Y_\be(1) +  I_\be(\dr)(1)) - \frac{1}{2} \int_0^1 \| \dr(t) \|_{L^2_x}^2 dt \bigg]\\
    &\phantom{=\ }- \sup_{\dr \in \mathbb H_a}
    \E_{\PP}\bigg[ F(Y_\be(1) +  I_\be(\dr)(1)) - \frac{1}{2} \int_0^1 \| \dr(t) \|_{L^2_x}^2 dt \bigg] \\
    &\ge \sup_{\dr \in \mathbb H_a}
    \E_{\PP}\bigg[ \ld G(Y_\be(1) +  I_\be(\dr)(1)) + F(Y_\be(1) +  I_\be(\dr)(1)) - \frac{1}{2} \int_0^1 \| \dr(t) \|_{L^2_x}^2 dt \bigg]\\
    &\phantom{=\ }- \eps - \E_{\PP}\bigg[ F(Y_\be(1) +  I_\be(\dr^*)(1)) - \frac{1}{2} \int_0^1 \| \dr^*(t) \|_{L^2_x}^2 dt \bigg] \\
    & \ge \E_{\PP}\bigg[ \ld G(Y_\be(1) +  I_\be(\dr^*)(1)) + F(Y_\be(1) +  I_\be(\dr^*)(1)) - \frac{1}{2} \int_0^1 \| \dr^*(t) \|_{L^2_x}^2 dt \bigg]\\
    &\phantom{=\ }- \eps - \E_{\PP}\bigg[ F(Y_\be(1) +  I_\be(\dr^*)(1)) - \frac{1}{2} \int_0^1 \| \dr^*(t) \|_{L^2_x}^2 dt \bigg] \\
    &= \E_{\PP}\Big[ \ld G(Y_\be(1) +  I_\be(\dr^*)(1))\Big] - \eps \\
    &= \ld \int G(u) d \rho_{\dr^*}(u) - \eps.
    \end{align*}
    Therefore, by choosing $\ld \sim \eps^\frac 12,$ we have that 
    \begin{align*}
         \| \rho_F - \rho_{\dr^*}\|_{\mathrm{TV}} 
        &= \int G(u) d\rho_{\dr^*}(u) - \int G(u) d\rho_F(u) \\
        &= \int G(u) d\rho_{\dr^*}(u) - \frac{1}{\ld} \log \frac{\int \exp(\ld G(u) + F(u)) d \mu_\be(u)}{\int \exp(F(u)) d \mu_\be(u)} + O(\ld) \\
        &\le \int G(u) d\rho_{\dr^*}(u) - \int G(u) d \rho_{\dr^*}(u) + \frac\eps\ld + O(\ld) \\
        &\le \frac\eps\ld + O(\ld) \\
        &\les \eps^\frac12,
    \end{align*}
    which completes the proof.
\end{proof}

\subsection{Some elementary estimates}

For $x\in I_{\pm}$, the function $h_{\be,\ld,a,b}[y_a,y_b](x)$ decays exponentially fast away from the boundary of $I_{\pm}$. More precisely, we have
\begin{align*}
h_{\be,\ld,a,b}[y_a,y_b](x) = 
\begin{cases}
 y_b e^{-\be^{-\frac 12}\ld^{\frac 12}(b-x)}+y_a e^{-\be^{-\frac12}\ld^{\frac 12}(x-a)}+O( (|y_a|\vee |y_b|)e^{-\be^{-\frac 12} \ld^{\frac 12} L_{-}}) &\quad x\in I_-, \\
 y_a e^{-\be^{-\frac 12}\ld^{\frac 12}(a+1-x)}+y_b e^{-\be^{-\frac12}\ld^{\frac 12}(x-b)}+O( (|y_a|\vee |y_b|)e^{-\be^{-\frac 12} \ld^{\frac 12} L_+})  &\quad  x\in I_{+}
 \end{cases} 
\end{align*}
where $L_- =|I_-|= b-a$ and $L_{+} = |I_{+}| = a+1-b$ which satisfy $L_- + L_+=1$.
In particular, we have the useful bound
\begin{align}
 |h_{\be,\ld,a,b}[y_a,y_b](x)| \les (|y_a|\vee |y_b|)e^{-\be^{-\frac 12}\ld^{\frac 12} d( x,\partial I_{\pm})}. \label{hbound}
\end{align}

\begin{lemma}\label{LEM:beta1bd}
Let $I=(a,b)$ for $a,b\in \R$, $\be>0$, and $\g>0$. Then,

\begin{align}
\int_{I} \int_{I} e^{-\g \be^{-\frac 12}d(x,\partial I)}e^{-\g\be^{-\frac 12}d(y,\partial I)} e^{-\g \be^{-\frac 12} |x-y|} dx dy
=\tfrac{1}{\g^2} \be +O\big( (b-a+\g^{-1}\be^{\frac12})^2 e^{-\g \be^{-\frac 12}(b-a)}\big) . \label{beta1bd}
\end{align}
\end{lemma}
\begin{proof}
We may assume that $\g=1$ by passing to $\wt{\be}=\g^{-2}\be$. We simply denote $\wt{\be}$ by $\be$ in the following. 
By symmetry, we write 

\begin{align*}
\text{LHS} \eqref{beta1bd} & =2 \int_{I} \int_{I} \ind_{\{x\geq y\}} e^{-\be^{-\frac 12}d(x,\partial I)}e^{-\be^{-\frac 12}d(y,\partial I)} e^{- \be^{-\frac 12} |x-y|} dx dy \\
& =  2 \int_{a}^{\frac{a+b}{2}} e^{-\be^{-\frac 12}(x-a)}   \int_{a}^{x} e^{-\be^{-\frac 12}(y-a)}  e^{- \be^{-\frac 12} (x-y)} dy dx \\
&  \hphantom{XX} + 2 \int_{\frac{a+b}{2}}^{b} e^{-\be^{-\frac 12}(b-x)}   \int_{a}^{\frac{a+b}{2}} e^{-\be^{-\frac 12}(y-a)}  e^{- \be^{-\frac 12} (x-y)} dy dx \\
&  \hphantom{XX} + 2 \int_{\frac{a+b}{2}}^{b} e^{-\be^{-\frac 12}(b-x)}   \int_{\frac{a+b}{2}} ^{x}e^{-\be^{-\frac 12}(b-y)}  e^{- \be^{-\frac 12} (x-y)} dy dx \\
&=  2 \int_{a}^{\frac{a+b}{2}} (x-a) e^{-2\be^{-\frac 12}(x-a)}    dx + \frac{(b-a)^2}{2} e^{-\be^{-\frac 12}(b-a)}
+ 2\int_{\frac{a+b}{2}}^{b} \int_{\frac{a+b}{2}}^{x} e^{-2\be^{-\frac 12}(b-y)} dy dx \\
& = \tfrac{1}{2}\be + \tfrac{1}{2}\be +O\big( (b-a+\be^{\frac12})^2 e^{-\be^{-\frac 12}(b-a)}\big),
\end{align*}
which proves \eqref{beta1bd}.
\end{proof}

\begin{lemma}

Assume that $|I_{+}|\geq \frac 12$ and $0<\be\leq 1$. Then, it holds that
\begin{align}
2 \int_{I_{+}} \mathfrak{C}_{\be,\ld}(x,x)dx = \ld^{-\frac 12}\be^{-\frac 12}|I_{+}|  + O( \ld^{-1}).
\label{Wickmass}
\end{align}
\end{lemma}
\begin{proof}

By \eqref{Greens1} (with $(a,b)$ replaced by $(b,a+1)$), we have, for $x\in I_{+}$,
\begin{align*}
2\mathfrak{C}_{\be,\ld}(x,x) & = 2\ld^{-\frac 12}\be^{-\frac 12}\frac{\sinh( \ld^{\frac 12}\be^{-\frac 12}(x-b))\sinh( \ld^{\frac 12}\be^{-\frac 12}(a+1-x))}{\sinh( \ld^{\frac 12}\be^{-\frac 12}L_+)}\\
& = \tfrac{\ld^{-\frac 12} \be^{-\frac 12}}{ 1- e^{-2 \be^{-\frac 12}\ld^{\frac 12}L_{+}}} \bigg\{ 1-  e^{-2 \be^{-\frac 12}\ld^{\frac 12}(a+1-x)} -e^{-2 \be^{-\frac 12}\ld^{\frac 12}(x-b)}    + e^{-2 \be^{-\frac 12}\ld^{\frac 12}L_{+}} \bigg\}.
\end{align*}
In particular, since $( 1- e^{-2 \be^{-\frac 12}\ld^{\frac 12}L_{+}})^{-1} = 1 + O( e^{-2 \be^{-\frac 12}\ld^{\frac 12}L_{+}})$, we find that
\begin{align*}
\mathfrak{C}_{\be,\ld}(x,x) =  \tfrac{1}{2}\ld^{-\frac 12} \be^{-\frac 12} \bigg[ 1 -  e^{-2 \be^{-\frac 12}\ld^{\frac 12}(a+1-x)} -e^{-2 \be^{-\frac 12}\ld^{\frac 12}(x-b)}    + O( e^{- \be^{-\frac 12}\ld^{\frac 12}} ) \bigg].
\end{align*}
Moreover, integrating the exact expression above over $I_+$ and using
\begin{align*}
\int_{I_+}  e^{-2 \be^{-\frac 12}\ld^{\frac 12}(a+1-x)}  dx = \int_{I_+}  e^{-2 \be^{-\frac 12}\ld^{\frac 12}(x-b)}  dx  = \tfrac{1}{2}\be^{\frac 12}\ld^{-\frac 12} \big(1- e^{-2\be^{-\frac 12}\ld^{\frac 12}L_{+}}\big),
\end{align*}
we obtain \eqref{Wickmass}. 
\end{proof}

\subsection{Tilted Gaussian measures}\label{SUBSEC:tilted}

A technical but fundamental part of the arguments in the following sections consists of change-of-covariance formulas for Gaussian measures. Until Section~\ref{SEC:convabove}, we will only need to change the covariance in a very mild way, by a constant shift of the mass; in this case, it is possible to simply verify the change-of-measure formula by direct computation using the random Fourier series \eqref{gauss2}. In Section~\ref{SEC:convabove}, we will change the mass by a varying amount with a {\it function}, and we will also need results for $L^2(I)$, for some interval $I\subset [-\frac 12,\frac 12)$. Thus, we first recall some general results regarding Gaussian measures on general Hilbert spaces. Our reference for this is \cite[Chapter 1]{DZ1}.

Let $(H,\jb{\cdot,\cdot})$ be a real separable Hilbert space, with norm $\|\cdot \|$. 
Denote by $\mathcal{B}(H)$ the Borel sigma algebra on $H$ and $\mathcal{L}(H)$ the space of all bounded linear operators on $H$. We define the subset $\mathcal{L}^{+}(H)$ of $\L(H)$ to consist of all nonnegative symmetric operators.
We say that $T\in \L(H)$ is of trace-class if there are sequences $(a_n), (b_n)$ in $H$ such that for any $x\in H$,
\begin{align}
Tx = \sum_{n=1}^{\infty} \jb{x, a_n}b_n, \quad \text{with} \quad \sum_{n=1}^{\infty} \|a_n\| \|b_n\| <\infty.
\end{align}
Let $\mathcal{J}_1 (H)$ be the subset of $\L(H)$ consisting of trace class operators and define $\J^{+}_{1} (H)  := \mathcal{J}_1 (H) \cap \L^{+}(H)$. Trace class operators are compact.
We define $\mathcal{J}_{2}(H)$ to be those $T\in \L(H)$ (the Hilbert--Schmidt operators) such that 
\begin{align}
\sum_{j,k=1}^{\infty} | \jb{T e_{k},e_j}|^2 <\infty
\end{align}
for some (equivalently, any) complete orthonormal basis $(e_k)$ of $H$. It follows that the composition of two Hilbert--Schmidt operators yields an operator of trace class. Given a compact self-adjoint operator $S\in \J_1(H)$, we define 
\begin{align}
\det (1+S)  =\prod_{k=1}^{\infty} (1+s_k) \label{determinant}
\end{align}
where $(s_k)$ is the sequence of eigenvalues of $S$, repeated with multiplicity.

Given $Q\in \J^+_{1}(H)$, there exists a complete orthonormal system $(e_k)_{k\in \N}$ on $H$ and nonnegative $(\ld_k)_{k\in \N}$ such that $Qe_k = \ld_k e_k$. We then define the finite dimensional truncation $\P_{n}x = \sum_{k=1}^{n} x_k e_k$ for $x\in H$, where $x_k := \jb{x,e_k}$. The map $x\mapsto (x_k)$ identifies $H$ with $\l^{2}(\N)$.

Given $x\in H$ and $Q\in \J^{+}_{1}(H)$, there is a unique probability measure $\mu_{x,Q}$ on $(H,\mathcal{B}(H))$ such that 
\begin{align}
\int_{H} e^{i \jb{ y, h}} d\mu_{x,Q}(y) = e^{i \jb{x,h}} e^{-\frac 12 \jb{ Qh, h}}, \quad h\in H.
\end{align}
Moreover, $\mu_{x,Q}$ is the restriction to $H$ of the product measure 
\begin{align*}
\bigotimes_{k=1}^{\infty}  \NN( x_{k}, \ld_k)
\end{align*}
where $ \NN( x_{k}, \ld_k)$ is the Gaussian measure on $\R$ with mean $x_k$ and variance $\ld_k$.
See \cite[Theorem 1.2.1]{DZ1}. We call $\mu_{x,Q}$ a Gaussian measure on $H$ with mean $x$ and covariance $Q$. 

For $T\in \J_1(H)$ and $Q\in \J_{1}^{+}(H)$, the limit
\begin{align}
\jb{ T Q^{-\frac 12} y, Q^{-\frac 12}y} : = \lim_{n\to \infty} \jb{TQ^{-\frac 12}\P_{n}y, Q^{-\frac 12}\P_{n}y}
\end{align}
exists $\mu_{0,Q}$-a.e. See \cite[Proposition 1.2.10]{DZ1}.

We now recall some well-known results on the relationship of Gaussian measures with different mean (but same covariance), or different covariance (with zero mean). More broadly, these results discuss the question of equivalence versus singularity of such measures. 
These are encapsulated by the Cameron--Martin theorem and the Feldman--H\'ajek theorem. We will only concern ourselves with results about the equivalence of such measures.

We begin by recalling the equivalence part of the Cameron--Martin theorem, which considers shifts in the mean. See \cite[Theorem 1.3.6]{DZ1}.

\begin{proposition} \label{PROP:CM}   
Consider the Gaussian measures $\mu_{0,Q}$ and $\mu_{x,Q}$ on $H$.
If $x\in Q^{\frac 12}(H)$, then $\mu_{0,Q}$ and $\mu_{x,Q}$ are equivalent and 
\begin{align}
\frac{ d \mu_{x,Q}}{d\mu_{0,Q}}(y) = \exp\Big(   -\tfrac 12 \|Q^{-\frac 12}x\|^2 + \jb{Q^{-\frac 12}x, Q^{-\frac 12}y}   \Big), \quad y\in H.
\end{align}
\end{proposition}

We now consider the case of a shift in the covariance. Given $T\in \L(H)$, we say $T<1$ if 
\begin{align}
\jb{ Tx, x} <\|x\|^2 \quad \text{for all} \quad x\in H\setminus\{0\}. 
\label{Op<1}
\end{align}
The following result can be found in \cite[Proposition 1.3.11]{DZ1}.

\begin{proposition} \label{PROP:covshift}   
Let $Q,R\in \J_1^{+}(H)$, such that $\textup{Ker}\,  Q= \textup{Ker}\, R=\{0\}$ and suppose that $R=Q^{\frac 12}(I-S)Q^{\frac 12}$ for some $S\in \J_1(H)$ with $S<1$. Then, the Gaussian measures $\mu_{0,Q}$ and $\mu_{0,R}$ are equivalent and 
\begin{align}
\frac{d\mu_{0,R}}{d\mu_{0,Q}}(y)  = \frac{1}{ \sqrt{\det (I -S)}} \exp\bigg\{ -\frac 12 \jb{ S(I-S)^{-1}Q^{-\frac 12}y, Q^{-\frac 12}y} \bigg\}, \quad y\in H.
\end{align}
\end{proposition}

\begin{remark}\rm   
Under the assumptions of both Proposition~\ref{PROP:CM} and Proposition~\ref{PROP:covshift}, it is clear that we can simultaneously perform a change of mean and a change of covariance and obtain the density $\frac{d\mu_{x,R}}{d\mu_{0,Q}}$.
Later in Section~\ref{SEC:convabove}, we will instead want $\frac{d\mu_{0,Q}}{d\mu_{x,R}} $
and by the equivalences of the measures in  Proposition~\ref{PROP:CM} and Proposition~\ref{PROP:covshift}, we have 
\begin{align}
\frac{d\mu_{0,Q}}{d\mu_{x,R}} = \frac{ d\mu_{0,Q}}{d\mu_{0,R}} \frac{ d\mu_{0,R}}{d\mu_{x,R}}. 
\label{Gaussfullchange}
\end{align}
\end{remark} 

When context is appropriate, we use extra notation to distinguish the real- and complex-valued settings.

For $\ld>-\tfrac{1}{2}$, we consider the Gaussian measure on $L^2(\T)$ with covariance operator $(1+2\ld -\be \dx^2)^{-1}$, which corresponds to $\mu_{\be,1+2\ld}$ from \eqref{mubeldMarkov}. To simplify the notation, from now on, we simply write $\mu_{\be,\ld}$ for the measure $\mu_{\be,1+2\ld}$.
We then have the change-of-covariance formula.

\begin{lemma}\label{LEM:tilted}   
For any $\ld>-\frac{1}{2}$, it holds that 
\begin{align}
\E_{\mu_{\be}}\big[ e^{-\ld \|u\|_{L^2}^{2}}\big] \E_{\mu_{\be,\ld}}\big[e^{\ld \|u\|_{L^2}^{2}}\big]=1, \label{titled1}
\end{align}
and hence 
\begin{align}
d\mu_{\be} =  \E_{\mu_{\be}}[ e^{-\ld \|u\|_{L^2}^{2}}] \exp( \ld \|u\|_{L^2}^{2})d\mu_{\be,\ld}. \label{titled2}
\end{align}
\end{lemma}
\begin{proof}
Ultimately, \eqref{titled2} follows in a careful but straightforward way by directly computing the characteristic functions of the measures on both sides using the random Fourier series \eqref{gauss2}. However, to pre-empt arguments later on, we will prove \eqref{titled2} as a consequence of Proposition~\ref{PROP:covshift}. 

Let $R=(1-\be\dx^2)^{-1}$ and $Q= (1+2\ld-\be\dx^2)^{-1}$. We then see that $\mu_{\be,
\ld} = \mu_{0,Q}$ and $\mu_{\be}= \mu_{0,R}$. The condition $\ld>-\frac 12$ ensures that both $R$ and $Q$ are well-defined and invertible. Moreover, they both belong to $\J_{1}^{+}(L^2 (\T))$. We set $S= -2\ld R$ and notice that $R=Q^{\frac 12}(I-S)Q^{\frac 12}$, where we used that $R$ and $Q$ commute. It is clear that $S<1$ and
\begin{align*}
\jb{ S(I-S)^{-1}Q^{-\frac 12}u, Q^{-\frac 12}u} = -2\ld \|u\|_{L^2(\T)}^{2}.
\end{align*}
Proposition~\ref{PROP:covshift} then implies that 
\begin{align*}
 \int F(u) d\mu_{\be} =  \frac{1}{ \sqrt{\det (I -S)}} \int F(u) e^{\ld\|u\|_{L^2}^2} d\mu_{\be,\ld}
\end{align*} 
so that by choosing $F(u) \equiv 1$, we find 
\begin{align*}
\sqrt{\det (I -S)} = \E_{\mu_{\be,\ld}}[ e^{\ld \|u\|_{L^2}^2}].
\end{align*}
Moreover, by choosing $F(u) = e^{-\ld \|u\|_{L^2}^2}$, we conclude \eqref{titled1} and hence also \eqref{titled2}. Note that this last choice of $F$ belongs to $L^1(\mu_{\be})$ since $\ld >-\frac 12$.
\end{proof}

\begin{lemma}\label{LEM:tiltedmass}   
For any $\ld>-\frac{1}{2}$, it holds that\begin{align}
\E_{\mu^{\M}_{\be,\ld}}[\|u\|_{L^2}^{2}] =  \frac{c_{\M}}{2\be^{\frac{1}{2}}\sqrt{1+2\ld}} + \be^{-\frac 12}\mathcal{C}(\be,\ld),\label{tiltedL2}
\end{align}
where
\begin{align}
\mathcal{C}(\be,\ld) := \frac{c_{\M}\exp( -\be^{-\frac 12}\sqrt{1+2\ld})}{\sqrt{1+2\ld}\,\big(1-\exp( -\be^{-\frac 12}\sqrt{1+2\ld})\big)}. \label{abeld2}
\end{align}
Moreover, $0<\mathcal{C}(\be,\ld)\les (1+2\ld)^{-\frac 12}  e^{-\be^{-\frac 12}\sqrt{1+2\ld}}$, uniformly in $\be^{\frac 12}\leq \sqrt{1+2\ld}$, and $\mathcal{C}(\be,0)=\mathcal{C}_{\M}(\be)$ (see \eqref{ab2}).
In particular, 
\begin{align}
\be^{\frac 12} \E_{\mu_{\be,\ld}}[\|u\|_{L^2}^{2}] \to \frac{c_{\M}}{2\sqrt{1+2\ld}} \label{abeld}
\end{align}
as $\be\to 0$. 
\end{lemma}

\begin{proof}
Note that samples of the tilted Gaussian measures $\mu_{\be,\ld}$ admit a Fourier series representation of the form
\begin{align*}
u_{\be,\ld}^{\M}(x) = \sum_{n\in \Z} \frac{g_{n}^{\M}(\o)}{ (1+2\ld +4\pi^2 \be n^2)^{\frac 12}}e^{2\pi i n x}.
\end{align*}
Therefore, by \eqref{cothformula}, we have 
\begin{align*}
\E_{\mu^{\M}_{\be,\ld}}[\|u\|_{L^2}^{2}] = \sum_{n\in \Z} \frac{c_{\M}}{1+2\ld + 4\pi^2 \be n^{2}} =\frac{c_{\M}}{2\be^{\frac{1}{2}}\sqrt{1+2\ld}}\coth\Big( \frac{\sqrt{1+2\ld}}{2\be^{\frac 12}}\Big).
\end{align*}
This gives \eqref{tiltedL2}, with $\mathcal{C}(\be,\ld)$ as in \eqref{abeld2}. Finally, the bound on $\mathcal{C}(\be,\ld)$ follows from $1-e^{-y}\geq 1-e^{-1}$ for $y=\be^{-\frac 12}\sqrt{1+2\ld}\geq 1$.
\end{proof}

For $\ld>-\frac{1}{2}$, let
\begin{align}
F_{\be, \mathcal{M}}(\ld) = \be^{\frac{1}{2}}\log \E_{\mu^{\M}_{\be}} \big[ e^{-\ld \|u\|_{L^2}^{2}}\big],\label{Fbedef}
\end{align}
where $\M\in \{ \R, \mathbb{C}\}$.
We have the following properties.

\begin{lemma}\label{LEM:Fbe}    Let $\ld>-\frac 12$ and suppose that $\be^{\frac 12}<\frac{\sqrt{1+2\ld}}{\log 2}$. Then, there exist functions $R_{\be,\M}(\ld)$ and a constant $C_{R}>0$ which is uniform in $0<\be<1$, such that
\begin{align}
|R_{\be, \M}(\ld)| \leq C_{R} \big[ |\log(1+2\ld)|+ e^{-\sqrt{1+2\ld}\be^{-\frac 12}}+e^{-\be^{-\frac 12}}\big] \label{Rbebd}
\end{align}
and such that in the real-valued case,
\begin{align}
\begin{split}
F_{\be,\R}(\ld) &=  \be^{\frac 12}\log\frac{  \sinh( \tfrac{1}{2} \be^{-\frac 12})  }{ \sinh( \tfrac 12 \be^{-\frac 12}\sqrt{1+2\ld})  }=\tfrac12\big(1-\sqrt{1+2\ld}\big)+\be^{\frac{1}{2}}R_{\be, \R}(\ld),
\end{split} \label{Fbe}
\end{align}
while in the complex-valued case
\begin{align}
\begin{split}
F_{\be, \CC}(\ld) &= 2F_{\be,\R}(\ld)  =1-\sqrt{1+2\ld}+\be^{\frac{1}{2}}R_{\be, \CC}(\ld), \quad \text{with} \quad R_{\be,\CC}(\ld)=2R_{\be,\R}(\ld).
\end{split} \label{FbeC}
\end{align}
\end{lemma}

\begin{proof}[Proof of Lemma~\ref{LEM:Fbe}]
We proceed formally, noting that the computations can be made rigorous by first truncating $u$ to $\pi_{N}u$, computing the truncated version of $F_{\be}(\ld)$, and then taking $N\to \infty$ using the monotone convergence theorem.

Fix $\ld>-\frac{1}{2}$. Consider the real-valued case first. By the independence of the family of Gaussian random variables $\{g_{n}\}_{n\in \N\cup \{0\}}$ and the condition $\cj{g_n}=g_{-n}$ for $n\in \N$, we have
\begin{align*}
\E_{\mu_{\be}}[e^{-\ld \|u\|_{L^2}^{2}}] & = \E_{\PP} [ e^{-\ld g_0^2}] \cdot \prod_{n\in \N}\E_{\PP} [\exp(-\ld \jb{n}_{\be}^{-2}(\sqrt{2}\text{Re}\, g_n)^2)] \E_{\PP} [\exp(-\ld \jb{n}_{\be}^{-2}(\sqrt{2}\text{Im}\, g_n)^2)]    \\
& =  \E_{\PP} [ e^{-\ld |g_0|^2}]\bigg( \prod_{n\in  \N} \E_{\PP} [ \exp( -\ld \jb{n}^{-2}_{\be}g_0^2)] \bigg)^2 ,
\end{align*}
where we used that $\text{Re} \, g_n$ and  $\text{Im}\, g_n$ are independent and identically distributed and that, since
 $\text{Re} \, g_n\sim \mathcal{N}(0,\frac 12)$, we have $\sqrt{2} \, \text{Re} \, g_n\sim \mathcal{N}(0,1)$.
Recall that $g_0\sim \mathcal{N}(0,1)$, and hence
\begin{align}
\E_{\PP} [ e^{-\ld |g_0|^2}] = \tfrac{1}{\sqrt{1+2\ld}}. \label{g0comp}
\end{align}
Thus, we have 
\begin{align*}
\E_{\mu_{\be}}[e^{-\ld \|u\|_{L^2}^{2}}]   =  \frac{1}{\sqrt{1+2\ld}} \prod_{n\in\N} \frac{ \jb{n}_{\be}^{2}  }{  \jb{n}_{\be}^{2}+2\ld   }  .
\end{align*}
We recall the infinite product formula for $\sinh$: 
\begin{align}
\frac{\sinh z }{z} = \prod_{n=1}^{\infty} \Big( 1+ \frac{z^2}{\pi^2 n^2}\Big).
\label{sinh}
\end{align}
Using \eqref{sinh}, we see that 
\begin{align*}
\E_{\mu^{\R}_{\be}}[e^{-\ld \|u\|_{L^2}^{2}}]  = \frac{  \sinh( \tfrac{1}{2} \be^{-\frac 12})  }{ \sinh( \tfrac 12 \be^{-\frac 12}\sqrt{1+2\ld})  }.
\end{align*}
Taking a logarithm of both sides and multiplying by $\be^{\frac{1}{2}}$%
, we obtain 
\begin{align}
F_{\be}(\ld)  & =\tfrac12\big(1-\sqrt{1+2\ld}\big) + \be^{\frac 12} \log(1-e^{-\be^{-\frac 12}}) -\be^{\frac 12} \log(1-e^{-\sqrt{1+2\ld}\be^{-\frac 12}}). \label{FRbe}
\end{align}
We then use the estimate $| \log(1-x)+x| \leq 2x^2 $
for any $0\leq x\leq \frac 12$ to control the error terms in \eqref{FRbe}. This proves \eqref{Fbe}.

As for \eqref{FbeC}, recall that $\{g^{\CC}_n\}_{n\in\Z}$ are independent and $|g^{\CC}_n|^2=X_n^2+Y_n^2$ with $X_n,Y_n\sim\mathcal{N}(0,1)$ independent, so that $\E_{\PP}[e^{-a|g^{\CC}_n|^2}]=(1+2a)^{-1}$ for $a>-\frac 12$. Hence, we have
\begin{align*}
\E_{\mu^{\CC}_{\be}}[e^{-\ld \|u\|_{L^{2}}^{2}}] & = \prod_{n\in\Z} \E_{\PP} \big[  e^{-\ld \jb{n}_{\be}^{-2}|g^{\CC}_n|^2} \big] = \prod_{n\in\Z}\tfrac{ \jb{n}_{\be}^{2}}{ \jb{n}_{\be}^{2}+2 \ld}\\
& = \tfrac{1}{1+2\ld} \bigg(\prod_{n=1}^{\infty} \tfrac{ \jb{n}_{\be}^{2}}{ \jb{n}_{\be}^{2}+2 \ld} \bigg)^2 \\
&= \E_{\mu_{\be}^{\R}}[e^{-\ld \|u\|_{L^2}^2}]^{2}.
\end{align*}
Taking a logarithm of both sides and multiplying by $\be^{\frac 12}$, we obtain $F_{\be,\CC}(\ld)=2F_{\be,\R}(\ld)$, and \eqref{FbeC} then follows from \eqref{Fbe} with $R_{\be,\CC}=2R_{\be,\R}$.
\end{proof}

We define
\begin{align}
F_{0,\R}(\ld):= \tfrac12\big(1-\sqrt{1+2\ld}\big) \quad \text{and} \quad F_{0,\CC}(\ld):= 2F_{0,\R}(\ld)=1-\sqrt{1+2\ld}, \label{F0def}
\end{align}
that is, $F_{0,\M}(\ld)=\frac{c_{\M}}{2}\big(1-\sqrt{1+2\ld}\big)$. Note that $-F_{0,\M}'(0)=\frac{c_{\M}}{2}=\lim_{\be\to0}\be^{\frac12}a^{\M}_{\be}$, in agreement with \eqref{ab2}, and that $F_{0,\M}''(\ld)=\frac{c_{\M}}{2}(1+2\ld)^{-\frac32}$ is the limiting variance in Lemma~\ref{LEM:CLT}. Moreover, as $F_{0,\M}$ is strictly convex, for every $y>0$ we have
\begin{align}
\min_{\ld\geq 0}\big\{F_{0,\M}(\ld)+\ld y\big\} = -I_{\M}(y), \label{IMvar}
\end{align}
namely, $I_{\M}(y)=\sup_{\ld\geq 0}\{-\ld y-F_{0,\M}(\ld)\}$ is the Legendre transform of $F_{0,\M}$ (restricted to $[0,\infty)$), evaluated at $-y$.
Here $I_{\M}$ is as in \eqref{IMdef}, and the minimum is attained at $\ld=\frac12\big(\frac{c_{\M}^2}{4y^2}-1\big)$ (that is, $\frac{c_{\M}}{2\sqrt{1+2\ld}}=y$) if $y<\frac{c_{\M}}{2}$, and at $\ld=0$ if $y\geq \frac{c_{\M}}{2}$. Note that $I_{\M}$ is continuous, strictly decreasing on $(0,\frac{c_{\M}}{2}]$, and $I_{\M}(y)\to\infty$ as $y\to0^+$.

In order to obtain sharp rates for the probability of certain events, we need to study the law of the random variable $\be^{\frac 14}\wick_{\be,\ld}(u)$ with $u\sim \mu_{\be,\ld}$.

\begin{lemma}[Central limit theorem for $\be^{\frac 14}\wick_{\be,\ld}(u)$]\label{LEM:CLT}   
Let $\ld>-\frac{1}{2}$ and $u$ be distributed according to $\mu_{\be,\ld}$, and let
\begin{align}
\wick_{\be,\ld}(u)  := \|u\|_{L^2}^2 - \E_{\mu_{\be,\ld}}[\|u\|_{L^{2}}^2]
\label{Wickld}
\end{align}
be the mass Wick-ordered with respect to $\mu_{\be,\ld}$.
Then, there exists $\be_0>0$ small such that for all $0<\be <\be_0$, the following hold: \\
\textup{(i)} $\textup{Law}\big(\be^{\frac 14}\wick_{\be,\ld}(u)\big)$ converges weakly to
\begin{align}
\mathcal{N}\Big(0, \tfrac{c_{\M}}{2(1+2\ld)^{\frac 32}}\Big) \label{normallimit}
\end{align}
as $\be \to 0$.\\
\textup{(ii)} $\textup{Law}\big(\be^{\frac 14}\wick_{\be,\ld}(u)\big)$ has a density $f_{\be,\ld;\M}$ with respect to Lebesgue measure on $\R$. Moreover, $f_{\be,\ld;\M}\in C^{1}(\R)$ with $\|f_{\be,\ld;\M}\|_{C^1(\R)}\les 1$, and
\begin{align}
f_{\be,\ld;\M}(0) \ges 1, \label{density0}
\end{align}
uniformly in $\be$.\\
\textup{(iii)}  $f_{\be,\ld;\M}\to f_{0,\ld;\M}$ in $C^1(\R)$ as $\be\to0$, where $f_{0,\ld;\M}$ is the density of \eqref{normallimit}.
\end{lemma}

\begin{proof}

One could prove this lemma by a careful estimation of the characteristic function of the random variable $\be^{\frac 14}\wick_{\be,\ld}(u)$. However, since we will need Proposition~\ref{PROP:3thm} in the following, we present a short proof using this result.

By the Fourier series representation of $u$ in the proof of Lemma~\ref{LEM:tiltedmass}, we have
\begin{align}
\be^{\frac 14}\wick_{\be,\ld}(u) = \sum_{n\in\Z} \frac{\be^{\frac 14}}{1+2\ld+4\pi^2\be n^2}\big(|g^{\M}_n|^2-c_{\M}\big). 
\label{CLTseries}
\end{align}
Recalling the definition of $\{g^{\M}_n\}_{n\in\Z}$ after \eqref{gauss2} (and that $g^{\R}_{-n}=\cj{g^{\R}_n}$), we see that the right-hand side of \eqref{CLTseries} is a sum of independent random variables of the form $a_n(Z^2-1)$, where $a_n:=\be^{\frac 14}(1+2\ld+4\pi^2\be n^2)^{-1}$ and $Z\sim\mathcal{N}(0,1)$. In particular, $\be^{\frac 14}\wick_{\be,\ld}(u)$ belongs to the homogeneous Wiener chaos $\mathcal{H}_2$. Since $Z^2-1$ has variance $2$ and fourth cumulant $\E[(Z^2-1)^4]-3\E[(Z^2-1)^2]^2=48$, we obtain, by a Riemann sum approximation,
\begin{align}
\begin{split}
\E\big[(\be^{\frac 14}\wick_{\be,\ld}(u))^2\big] & = 2c_{\M}\be^{\frac 12}\sum_{n\in\Z}\frac{1}{(1+2\ld+4\pi^2\be n^2)^2} \\
& \longrightarrow \frac{c_{\M}}{\pi}\int_{\R}\frac{dx}{(1+2\ld+x^2)^2} = \frac{c_{\M}}{2(1+2\ld)^{\frac 32}}
\end{split}
\label{CLTvar}
\end{align}
as $\be\to0$. Moreover, arguing as in \eqref{CLTvar},
\begin{align}
\begin{split}
&\E\big[(\be^{\frac 14}\wick_{\be,\ld}(u))^4\big]-3\E\big[(\be^{\frac 14}\wick_{\be,\ld}(u))^2\big]^2 \\
&= 48c_{\M}\sum_{n\in\Z}\Big(\frac{\be^{\frac 14}}{1+2\ld+4\pi^2\be n^2}\Big)^4 \\
&= 48\be^{\frac 12}c_{\M} \Big(\be^{\frac 12}\sum_{n\in\Z}\frac{1}{(1+2\ld+4\pi^2\be n^2)^4}\Big) \\
&\les \be^{\frac 12}.
\end{split}
\label{CLTcum}
\end{align}
Note that in order to show that (iii) holds, it is enough to show that it holds for every sequence $\be_j \to 0$, and then (i) and (ii) follow immediately.
 Let $\{\be_j\}_{j\in\N}$ be any sequence with $\be_j\to0$. By \eqref{CLTseries}, \eqref{CLTvar}, and \eqref{CLTcum}, the assumptions of Remark~\ref{RMK:3thm1d} hold for $Y_j:=\be_j^{\frac 14}\wick_{\be_j,\ld}(u)\in\mathcal{H}_2$, with $a_{22}=a'=\frac{c_{\M}}{2(1+2\ld)^{3/2}}$, so that the limiting density in \eqref{eq:3theorem1d} is $f_{0,\ld;\M}$. Hence, for all $j$ sufficiently large, $\textup{Law}(Y_j)$ has a density $f_{\be_j,\ld;\M}$, and $f_{\be_j,\ld;\M}\to f_{0,\ld;\M}$ in $C^1(\R)$ as $j\to\infty$.

\end{proof}

\begin{lemma} \label{LEM:ldx}   
Given $\max(K-\frac{c_{\M}}{2},0)\leq x<K$, let $\ld_{x}$ be the unique solution to the equation
\begin{align}
\E_{\mu^{\M}_{\be,\ld_x}}\big[ \|u\|_{L^2}^{2} \big]=\frac{c_{\M}}{2\be^{\frac{1}{2}}\sqrt{1+2\ld_x}}\coth\Big( \frac{\sqrt{1+2\ld_x}}{2\be^{\frac 12}}\Big)= (K-x)\be^{-\frac{1}{2}}. \label{ldxdef}
\end{align}
If $0\leq x<\max(K-\frac{c_{\M}}{2},0)$, we define $\ld_x = 0$.
Then, 
\begin{align}
\log \mu_{\be}^{\M}\big( \|u\|_{L^2}^{2}\leq (K-x)\be^{-\frac{1}{2}}\big) \leq \be^{-\frac{1}{2}}( F_{\be}(\ld_{x})+\ld_x (K-x)). \label{mubeFupper}
\end{align}
\end{lemma}
\noi
Whilst $\ld_x$ depends on $\be$ (and also $K$), we will not make this dependence explicit.
\begin{proof}
The function $g: (0,\infty) \to (0,\infty)$ defined by $g(t) =t^{-1} \coth((2\be^{\frac12})^{-1}t)$ is a strictly decreasing bijection, so there is a unique $\ld_x>-\frac 12$ satisfying \eqref{ldxdef}. Moreover, since $\coth>1$ on $(0,\infty)$ and $K-x\leq \frac{c_{\M}}{2}$, we have $\ld_x>0$.
By \eqref{titled2} and \eqref{Fbedef},
\begin{align*}
\mu_{\be}\big( \|u\|_{L^2}^{2} \leq (K-x)\be^{-\frac{1}{2}}\big) &= \int_{\{ \|u\|_{L^2}^{2} \leq (K-x)\be^{-\frac{1}{2}}\}}1 d\mu_{\be} \\
& =e^{\be^{-\frac{1}{2}}F_{\be}(\ld_x)}\int_{\{ \|u\|_{L^2}^{2} \leq (K-x)\be^{-\frac{1}{2}}\}} e^{\ld_x \|u\|_{L^2}^{2}} d\mu_{\be, \ld_x}  \\
& \leq e^{\be^{-\frac 12}(F_{\be}(\ld_x)+\ld_x (K-x))}\mu_{\be,\ld_x} \big( \|u\|_{L^2}^{2} \leq \be^{-\frac{1}{2}}(K-x)\big)\\
& \leq  e^{\be^{-\frac 12}(F_{\be}(\ld_x)+\ld_x (K-x))}.
\end{align*}
This completes the proof.
\end{proof}

The exact equality in \eqref{ldxdef} is useful in ensuring that \eqref{mubeFupper} is essentially sharp. The drawback is that $\ld_x$ here depends on $\be$ and we cannot solve \eqref{ldxdef} explicitly for $\ld_x$. However, this dependency is only due to the $\coth$ term in \eqref{ldxdef} which converges to $1$ as $\be\to 0$. We thus introduce a version of $\ld_{x}$ which solves the ``limiting'' version of \eqref{ldxdef}.

\begin{lemma}   
For $0\leq x<K$ with $x>K-\frac{c_{\M}}{2}$, let $\eta_x>0$ be the unique solution to the equation 
\begin{align}
\frac{c_{\M}}{2\sqrt{1+2\eta_x}} = K-x, \label{ld0}
\end{align}
while for $0\leq x\leq K-\frac{c_{\M}}{2}$ (which can only occur if $K\geq \frac{c_{\M}}{2}$), define $\eta_x \equiv 0$. Then, for every $0<\be<1$,
\begin{align}
\log \mu_{\be}\big( \|u\|_{L^2}^{2}\leq (K-x)\be^{-\frac{1}{2}}\big) \leq C\log(2+\eta_x) +  \be^{-\frac{1}{2}}( F_{0,\M}(\eta_{x})+\eta_x (K-x)). \label{LDP1}
\end{align}
\end{lemma}

Note that $\eta_x$ does not depend on $\be$. Moreover, as $x\to K$, $\eta_x\to \infty$.

\begin{proof}
When $0\leq x\leq K-\frac{c_{\M}}{2}$, we have $\eta_x=0$ and \eqref{LDP1} is trivial, since its right-hand side is non-negative. When $0\leq x<K$ and $x>K-\frac{c_{\M}}{2}$, \eqref{ldxdef} and \eqref{ld0} show that
\begin{align}
\begin{split}
\frac{|\ld_x - \eta_x|}{\sqrt{1+2\eta_x}} &\les |\coth( (2\be^{\frac 12})^{-1}\sqrt{1+2\ld_x})-1 | (1+\sqrt{|\ld_x|+ |\eta_{x}|}) \\
&\les  \exp\big( -\be^{-\frac 12}\sqrt{1+2\ld_{x}}\big)(1+\sqrt{|\ld_x|+ |\eta_{x}|}) \\
& \les \be \frac{1+\sqrt{|\ld_x|+ |\eta_{x}|}}{1+|\ld_x|} \les \be. 
\end{split}
\label{ldeta1}
\end{align}
In the last inequality, we used that $\ld_x>\eta_x>0$, so that $\frac{1+\sqrt{|\ld_x|+|\eta_x|}}{1+|\ld_x|}\leq \frac{1+\sqrt{2\ld_x}}{1+\ld_x}\leq 2$. 
Then, by \eqref{ldeta1}, \eqref{Fbe}, \eqref{Rbebd}, we have 
\begin{align}
\begin{split}
| F_{\be}(\ld_x) +&\max(\ld_x,0) (K-x) - F_{0}(\eta_x) -\max( \eta_x,0) (K-x)| \\
& \leq |F_{0}(\ld_x)-F_{0}(\eta_x)| + \be^{\frac{1}{2}}|R_{\be}(\ld_x)| + \frac{|\ld_x - \eta_x|}{\sqrt{1+2\eta_x}}  \\
& \les \frac{|\ld_x-\eta_x|}{\sqrt{1+2\ld_x}+\sqrt{1+2\eta_x}}+ \be^{\frac 12}\log(2+\eta_x) +\be \\
& \les \be + \be^{\frac 12} \log(2+\eta_x) \\
& \les \be^{\frac 12} \log(2+\eta_x).
\end{split} \label{errorFbe}
\end{align}
The claim \eqref{LDP1} then follows from these estimates using \eqref{mubeFupper}.
\end{proof}

We need some precise asymptotics for the probabilities of the event $M_{\be, K}$, which is the purpose of the next lemma.

\begin{lemma}\label{LEM:MbKmeas}  
For $0<K<\frac{c_{\M}}{2}$, it holds that
\begin{align}
\lim_{\be \to 0}  \big[\mu_{\be}( M_{\be,K}) e^{\be^{-\frac{1}{2}}I_{\M}(K)} \be^{-\frac 14} \big] =  \frac{f_{0,\ld;\M}(0)}{\ld}=f_{0,\ld;\M}(0) \frac{8K^2}{c_{\M}^2-4K^2}, \label{MbKmeas}
\end{align}
where $\ld:=\frac12\big(\frac{c_{\M}^2}{4K^2}-1\big)>0$ (that is, $\frac{c_{\M}}{2\sqrt{1+2\ld}}=K$), $f_{0,\ld;\M}$ is the density of \eqref{normallimit}, and
\begin{align*}
I_{\M}(K)= \frac{(c_{\M}-2K)^{2}}{8K}>0
\end{align*}
is as in \eqref{IMdef}.
\end{lemma}
\begin{proof}
Using \eqref{titled2} with this choice of $\ld$, \eqref{Fbedef}, \eqref{FRbe} (which gives $F_{\be,\M}(\ld)=F_{0,\M}(\ld)+o(\be^{\frac12})$), \eqref{Wickld}, and \eqref{tiltedL2}, we have (where $a_{\be,\ld}:=\E_{\mu_{\be,\ld}}[\|u\|_{L^2}^{2}]$ is given by \eqref{tiltedL2}) 
\begin{align}
\begin{split}
&\mu_{\be}( M_{\be,K})   \\
&= \exp( \be^{-\frac 12}F_{\be, 
\M}(\ld)) \int_{\{\be^{\frac 14}  \wick_{\be,\ld}(u) \leq -\be^{-\frac 14}\C(\be,\ld)\}} e^{\ld  \wick_{\be,\ld}(u)} e^{\ld a_{\be,\ld}} d\mu_{\be,\ld}(u) \\
& = \exp(o_{\be}(1))\exp( \be^{-\frac 12} \{ F_{0, \M}(\ld) +\ld \be^{\frac 12}a_{\be,\ld}  \})  
 \int_{\{\be^{\frac 14}  \wick_{\be,\ld}(u) \leq -\be^{-\frac 14}\C(\be,\ld)\}} 
 e^{\ld  \wick_{\be,\ld}(u)}d\mu_{\be,\ld}(u)  \\
&= \exp(o_{\be}(1))\exp( \be^{-\frac 12} \{ F_{0, \M}(\ld) +\tfrac{\ld c_{\M}}{2\sqrt{1+2\ld}} \})  \int_{-\infty}^{-\be^{-\frac 14}\C(\be,\ld)} e^{\ld \be^{-\frac 14}y} f_{\be,\ld;\M}(y) dy,
\end{split} \label{MbKmeas0}
\end{align}
where $f_{\be,\ld;\M}$ is the probability density function of the random variable $\be^{\frac 14}\wick_{\be,\ld}(u)$, with $\textup{Law}(u)=\mu_{\be,\ld}$, as in Lemma~\ref{LEM:CLT}.

We now focus on the integral term. By the change of variables $y\mapsto -y$, we get
\begin{align}
\begin{split}
 \int_{-\infty}^{-\be^{-\frac 14}\C(\be,\ld)} e^{\ld \be^{-\frac 14}y} f_{\be,\ld;\M}(y) dy & =  \int^{\infty}_{\be^{-\frac 14}\C(\be,\ld)} e^{-\ld \be^{-\frac 14}y} f_{\be,\ld;\M}(-y) dy  \\
 &=  \int_{0}^{\infty} e^{-\ld \be^{-\frac 14}y} f_{\be,\ld;\M}(-y) dy  + o(\be^{\frac 14}),
 \end{split} \label{MbKmeas1}
\end{align}
where we used that $\|f_{\be,\ld;\M}\|_{L^{\infty}}\les 1$ and $\be^{-\frac14}\C(\be,\ld)=o(\be^{\frac14})$.
We now claim that 
\begin{align}
\lim_{\be\to 0} \frac{\int_{0}^{\infty} e^{-\ld \be^{-\frac 14}y} f_{\be,\ld;\M}(-y) dy}{\int_{0}^{\infty} e^{-\ld \be^{-\frac 14}y} f_{0,\ld;\M}(y) dy} = 1. \label{intratio}
\end{align}
By a change of variables, we have 
\begin{align}
\begin{split}
\frac{\int_{0}^{\infty} e^{-\ld \be^{-\frac 14}y} f_{\be,\ld;\M}(-y) dy}{\int_{0}^{\infty} e^{-\ld \be^{-\frac 14}y} f_{0,\ld;\M}(y) dy} &  =\frac{\int_{0}^{\infty} e^{-\ld y} f_{\be,\ld;\M}(-\be^{\frac 14}y) dy}{\int_{0}^{\infty} e^{-\ld y} f_{0,\ld;\M}(\be^{\frac 14}y) dy} \\
&= \frac{\int_{0}^{\infty} e^{-\ld y} f_{0,\ld;\M}(0) dy +\int_{0}^{\infty} e^{-\ld y} [f_{\be,\ld;\M}(-\be^{\frac 14}y)-f_{0,\ld;\M}(0)] dy }{\int_{0}^{\infty} e^{-\ld y} f_{0,\ld;\M}(\be^{\frac 14}y) dy}.
\end{split} \label{MbKmeas2}
\end{align}
By continuity of $f_{0,\ld;\M}$ and dominated convergence,
\begin{align}
\int_{0}^{\infty} e^{-\ld y} f_{0,\ld;\M}(\be^{\frac 14}y) dy \to   \int_{0}^{\infty} e^{-\ld y} f_{0,\ld;\M}(0)  dy \label{MbKmeas3}
\end{align}
as $\be\to 0$. For each fixed $y\in \R$, by the uniform convergence in Lemma~\ref{LEM:CLT} (iii) and the continuity and evenness of $f_{0,\ld;\M}$, we have 
\begin{align*}
|f_{\be,\ld;\M}(-\be^{\frac 14}y) - f_{0,\ld;\M}(0)| \leq |f_{\be,\ld;\M}(-\be^{\frac 14}y) - f_{0,\ld;\M}(-\be^{\frac 14}y)|  +|f_{0,\ld;\M}(\be^{\frac 14}y)- f_{0,\ld;\M}(0)|  \to 0 
\end{align*}
as $\be\to0$. By dominated convergence, the second term in the numerator in \eqref{MbKmeas2} vanishes as $\be\to 0$, at which point, \eqref{MbKmeas2} and \eqref{MbKmeas3} then yield \eqref{intratio}. Now with \eqref{intratio}, we get 
\begin{align*}
\eqref{MbKmeas1} &= \exp( o_{\be}(1)) \int_{0}^{\infty} e^{-\ld \be^{-\frac 14}y} f_{0,\ld;\M}(y)dy + o(\be^{\frac 14}) \\
&  = \be^{\frac 14} \exp( o_{\be}(1)) f_{0,\ld;\M}(0) \ld^{-1} +o(\be^{\frac 14}).
\end{align*} 
Inserting this into \eqref{MbKmeas0} and recalling that $F_{0,\M}(\ld)+\frac{\ld c_{\M}}{2\sqrt{1+2\ld}}=F_{0,\M}(\ld)+\ld K=-I_{\M}(K)$ by the choice of $\ld$ and \eqref{IMvar} completes the proof of \eqref{MbKmeas}.
\end{proof}

When $K=\frac{c_{\M}}{2}$, we have the following replacement for \eqref{MbKmeas}. By Lemma~\ref{LEM:CLT} with $\ld=0$ (with $\C(\be,0)$ as in \eqref{abeld2}), we have
\begin{align}
\mu_{\be}(M_{\be,\frac{c_{\M}}{2}}) = \mu_{\be}\big( \be^{\frac 14}\wick_{\be,0}(u) \leq -\be^{-\frac 14}\C(\be,0)\big) = \int_{-\infty}^{0} f_{\be,0;\M}(y)dy +o_{\be}(1) =  \frac{1}{2}+o_{\be}(1), \label{mub1/2}
\end{align}
where we used $\|f_{\be,0;\M}\|_{L^{\infty}}\les 1$ and $\be^{-\frac14}\C(\be,0)\to 0$ in the second equality, and the convergence in law to a centred Gaussian in Lemma~\ref{LEM:CLT}\,(i) in the last one.

In Section~\ref{SEC:upperlower}, we will need to use the variational formula (Lemma~\ref{LEM:var3}) with respect to the tilted Gaussian measure $\mu_{\be,\ld}$, where $\ld>-\frac 12$. To this end, we need to restate some important properties as in Subsection~\ref{SUBSEC:var}.
Given $\be > 0$ and $\ld>-\frac 12$, define a centred Gaussian process $Y_{\be,\ld}$
by 
\begin{align}
Y_{\be,\ld}(t)
=  \jb{\dx}_{\be,\ld}^{-1}B^{\M}(t), 
\label{YW}
\end{align}

\noi
where $\jb{\dx}_{\be,\ld}: = (1+2\ld-\be\dx^2)^{\frac12}$.
Thus, for each $\be > 0$ and $\ld>-\frac 12$, 
the process  $Y_{\be,\ld}$
is a cylindrical Wiener process on
$\jb{\dx}_{\be,\ld}^{-1} L^2(\T) \, (= H^1(\T))$ and we have that $\Law(Y_{\be, \ld}(1)) = \mu_{\be,\ld}$. When it is clear from context, we simply write $Y_{\be,\ld}$ in place of $Y_{\be,\ld}(1)$.
Recall that $a_{\be,\ld} = \E_{\mu_{\be,\ld}}[\|u\|_{L^2}^{2}]$. For $\text{Law}(u)=\mu_{\be,\ld}$, we define the Wick powers $:\! u^{k}\!:_{\ld}$, $k\in\N$, when $\M=\R$, and $:\! |u|^{2k}\!:_{\ld}$, $k\in\N$, and $:\! |u|^{2}u\!:_{\ld}$ when $\M=\CC$, as in Subsection~\ref{INTRO:SUBSEC:notation}, with $a_{\be}$ replaced by $a_{\be,\ld}$; namely,
\begin{align}
:\! u^{k}\!:_{\ld} = H_{k}(u(x); a_{\be,\ld}) \qquad \text{and} \qquad :\! |u|^{2k}\!:_{\ld} = (-1)^{k}k!\,L_{k}( |u(x)|^2; a_{\be,\ld}), \label{Wickld5}
\end{align}
and $:\! |u|^{2}u\!:_{\ld} = ( |u|^2 -2a_{\be,\ld})u$. When $\M=\R$, we also write $:\! |u|^{2k}\!:_{\ld}=\,:\! u^{2k}\!:_{\ld}$ and $:\! |u|^{2}u\!:_{\ld}=\,:\! u^{3}\!:_{\ld}$.
Recall that by \eqref{abeld}, for each fixed $\ld>-\frac 12$,
\begin{align}
\lim_{\be\to 0} \be^{\frac 12} a_{\be,\ld} = \tfrac{c_{\M}}{2\sqrt{1+2\ld}}. \label{abeld5}
\end{align}
\begin{lemma}  \label{LEM:Drld}   Let $\ld>-\frac 12$ and $1 \le p, r < \infty$.
Then, we have
\begin{align}
\begin{split}
\E
\Bigg[
\Bigg( & \be^\frac 14\|Y_{\be,\ld}\|_{L^r}
+ \be^\frac 12\|:\!|Y_{\be,\ld}|^2\!:_{\ld}\|_{L^r} \\
& +
\be^\frac 34\| :\! |Y_{\be,\ld}|^2 Y_{\be,\ld} \!:_{\ld}  \|_{L^r}
+ \be^\frac 34\Big|\int_\T:\!|Y_{\be,\ld}|^4\!:_{\ld}dx\Big|\Bigg)^p
\Bigg]
\leq C_{p, r,\ld} <\infty,
\end{split}
\label{Ybds}
\end{align}

\noi
uniformly in small $\be > 0$.

\end{lemma}

\begin{proof}
We argue as in the proof of (i) in Lemma~\ref{LEM:Dr}.
Let $p \ge r$.
From Minkowski's integral inequality, Lemma~\ref{LEM:hyp}, Lemma~\ref{LEM:Wick2}, \eqref{YW}, and \eqref{abeld5}, we have
\begin{align*}
\be^\frac k4 \Big\|\|:\!|Y_{\be,\ld}|^k\!:_{\ld}\|_{L^r_x}\Big\|_{L^p(\O)}
\les
p^{\frac k2} (\be^{\frac 12}a_{\be,\ld})^{\frac k2} \les_{\ld} p^{\frac k2}
\end{align*}
for $k=2$, uniformly in small $\be>0$. Similar computations hold for $Y_{\be,\ld}$ and for $:\! |Y_{\be,\ld}|^2 Y_{\be,\ld}\!:_{\ld}$.
This handles the first three terms in \eqref{Ybds}.
The last term in \eqref{Ybds} also follows from a similar computation as in
Lemma 2.1 in \cite{OQV}.
\end{proof}

\section{Upper bound for the partition function}\label{SEC:upper}

Let $\wt{\rho}^{\M}_{\be,\s,K}$ denote the probability measure 
\begin{align}
d\wt{\rho}^{\M}_{\be,\s,K} = \wt{Z}_{\be, \s, K}^{-1} \exp\bigg(\bigg(\s \be \int_{\T}|u|^4 dx\bigg)\ind_{\{  \int_{\T}|u|^2 dx \leq K\be^{-\frac{1}{2}}  \}}(u)\bigg)d\mu^{\M}_{\be}. \label{rhotilde}
\end{align}
Recall the identity
\begin{align}
e^{h}\ind_{E}=e^{h \ind_{E}}-\ind_{E^{c}}, \label{expind}
\end{align} 
which implies that 
\begin{align}
Z_{\be,\s,K}= \wt{Z}_{\be,\s,K} - \mu_{\be}^{\M}(M_{\be,K}^{c}). \label{ZZtildes}
\end{align}
The purpose of this section is to  identify the threshold for uniform normalisability as a function of the pair $(\s,K)$.

\begin{theorem}\label{THM:41}
Fix $\s>0$ and $\M=\R$ or $\M=\CC$. If $(\s,K)$ is $\be$-finite (see Definition~\ref{DEF:admis}), then
\begin{align}
\limsup_{\be \to 0^{+}} Z_{\be,\s,K} <\infty, \label{THMZZ}
\end{align}
while if $(\s,K)$ is $\be$-infinite, then $\liminf_{\be \to 0^{+}} Z_{\be,\s,K}= +\infty$.
\end{theorem} 

With the uniform bound \eqref{THMZZ}, and when $K>\frac{c_{\M}}{2}$, we follow the arguments in \cite{OQV} to obtain a convergence result for the measures.

\begin{corollary}\label{COR:belowlimit}
Let $\s>0$, $\dl>0$, and $\M=\R$ or $\M=\CC$. Then, when $K>\frac{c_{\M}}{2}$ and $(\s,K)$ is admissible, the probability measure $\rho_{\be,\s,K}$ converges weakly as $\be\to 0$ in $H^{-\frac{1}{2}-\dl}(\T)$ to the white noise with unit covariance.
\end{corollary}

\begin{proof}[Proof of Corollary~\ref{COR:belowlimit}]
We follow \cite{OQV}, using Theorem~\ref{THM:41}.
Let $(\s,K)$ be admissible with $K>\frac{c_{\M}}{2}$. By Proposition~\ref{PROP:admthr}\,(i) and \eqref{scritKset}, we have $\s<\s_{\textup{crit}}(K)$, and so there exists $p>1$ such that $(p\s,K)$ is also admissible, and hence $\be$-finite.
Let $u_{\be}=u^{\M}_{\be}$ be as in \eqref{gauss2}, so that $\Law(u_\be)=\mu_\be$, and let $u_0:=\sum_{n\in\Z}g^{\M}_ne^{2\pi inx}$ be the white noise with unit covariance.
By Theorem~\ref{THM:41} applied to the pair $(p\s,K)$, we have
\begin{align*}
\limsup_{\be\to0}\E\big[\big(e^{\s\be\int_{\T}|u_\be|^4dx}\ind_{M_{\be,K}}(u_\be)\big)^{p}\big]=\limsup_{\be\to0}Z_{\be,p\s,K}<\infty,
\end{align*}
and so the family $\{e^{\s\be\int_{\T}|u_\be|^4dx}\ind_{M_{\be,K}}(u_\be)\}$ is uniformly integrable.
Next, by \eqref{wick4}, we have
\begin{align*}
\s\be\int_{\T}|u_\be|^4dx=\s\be\int_{\T}:\!|u_\be|^4\!:dx+2\big(1+\tfrac{2}{c_{\M}}\big)\s\be a_{\be}\int_{\T}:\!|u_\be|^2\!:dx+\big(1+\tfrac{2}{c_{\M}}\big)\s\be a_{\be}^2.
\end{align*}
By \eqref{ab2}, $\big(1+\frac{2}{c_{\M}}\big)\s\be a_\be^2\to\frac{c_{\M}(c_{\M}+2)}{4}\s$, while, by Wick's theorem,
\begin{align*}
&\E\bigg[\Big(\be\int_{\T}:\!|u_\be|^4\!:dx\Big)^2\bigg]\les\be^2\int_{\T}|\Sigma_\be(x)|^4dx\les\be^{\frac12}, \\
&\E\bigg[\Big(\be a_\be\int_{\T}:\!|u_\be|^2\!:dx\Big)^2\bigg]\les\be^2a_\be^2\int_{\T}|\Sigma_\be(x)|^2dx\les\be^{\frac12},
\end{align*}
where $\Sigma_\be(x):=\sum_{n\in\Z}\frac{c_{\M}}{\jb{n}_\be^2}e^{2\pi inx}$ is the covariance kernel of $\mu_\be$, which satisfies $\|\Sigma_\be\|_{L^\infty}\les\be^{-\frac12}$ and $\|\Sigma_\be\|_{L^2}^2\les\be^{-\frac12}$. Hence, $\s\be\int_{\T}|u_\be|^4dx\to\frac{c_{\M}(c_{\M}+2)}{4}\s$ in $L^2(\PP)$. Similarly, $\be^{\frac12}\int_{\T}|u_\be|^2dx\to\frac{c_{\M}}{2}<K$ in $L^2(\PP)$, and so $\ind_{M_{\be,K}}(u_\be)\to1$ in probability. Therefore, 
$$e^{\s\be\int_{\T}|u_\be|^4dx}\ind_{M_{\be,K}}(u_\be)\to e^{\frac{c_{\M}(c_{\M}+2)}{4}\s}$$ 
in probability and, by uniform integrability, in $L^1(\PP)$. In particular, $Z_{\be,\s,K}\to e^{\frac{c_{\M}(c_{\M}+2)}{4}\s}$.
Finally, $u_\be\to u_0$ in $L^2(\PP;H^{-\frac12-\dl}(\T))$, by dominated convergence. Hence, for every bounded and continuous $F:H^{-\frac12-\dl}(\T)\to\R$,
\begin{align*}
\E_{\rho_{\be,\s,K}}[F(u)]&=\frac{1}{Z_{\be,\s,K}}\E\Big[F(u_\be)\,e^{\s\be\int_{\T}|u_\be|^4dx}\ind_{M_{\be,K}}(u_\be)\Big]\\
&=\frac{e^{\frac{c_{\M}(c_{\M}+2)}{4}\s}\E[F(u_\be)]}{Z_{\be,\s,K}}+O\bigg(\frac{\|F\|_{L^\infty}}{Z_{\be,\s,K}}\E\Big|e^{\s\be\int_{\T}|u_\be|^4dx}\ind_{M_{\be,K}}(u_\be)-e^{\frac{c_{\M}(c_{\M}+2)}{4}\s}\Big|\bigg)\\
&\longrightarrow\E[F(u_0)],
\end{align*}
which proves the claim.
\end{proof}

In view of \eqref{expind}, Theorem~\ref{THM:41} is an immediate consequence of the following proposition.

\begin{proposition}\label{THM:Z}
Fix $\s>0$ and $\M=\R$ or $\M=\CC$. If $(\s,K)$ is $\be$-finite, then
\begin{align}
\limsup_{\be \to 0^{+}} \wt{Z}_{\be,\s,K} <\infty, \label{THMZ1}
\end{align}
while if $(\s,K)$ is $\be$-infinite, we have 
\begin{align}
\liminf_{\be \to 0^+}  \wt{Z}_{\be,\s,K} =+\infty. \label{THMZ2}
\end{align}
\end{proposition}

The proof of Proposition~\ref{THM:Z} is split over this section and Section~\ref{SEC:upperlower}.
In this section, we prepare the key upper bound on the partition function $\wt{Z}_{\be,\s,K}$, which culminates in Proposition~\ref{PROP:Upper}. The proof of this result is based on some pathwise bounds on the main quantity \eqref{Idefn} that appears in the expectation when using the variational formula (Lemma~\ref{LEM:var3}). By viewing the Gaussian part in the variational formula as a lower order contribution,  we isolate the ``bulk contribution'' to \eqref{Idefn} and prove the key pathwise upper bound in Proposition~\ref{PROP:part3}. 

We take up the estimation of the resulting expectation in the \textit{upper} bound in Section~\ref{SEC:upperlower}. 
We then show that this threshold is sharp by showing that the partition function necessarily diverges strictly above this threshold. This requires a \textit{lower} bound on the partition function $Z_{\be,\s,K}$ (and hence on $\wt{Z}_{\be,\s,K}$), which also occurs in Section~\ref{SEC:upperlower}.

Except for Subsection~\ref{SUBSEC:smallK}, this section is devoted to upper bounds on $\wt{Z}_{\be,\s,K}$, which hold for all pairs $(\s,K)$, and which suffice when $K\geq\frac{c_{\M}}{2}$. When $K<\frac{c_{\M}}{2}$, the partition function $Z_{\be,\s,K}$ may instead be exponentially small in $\be^{-\frac12}$; in Subsection~\ref{SUBSEC:smallK}, 
we discuss the modifications of the arguments of this section which are needed in this case in order to obtain a sharp upper bound on $Z_{\be,\s,K}$ itself, 
which will then be used in Proposition~\ref{PROP:ZGK} for inadmissible pairs with $K<\frac{c_{\M}}{2}$.

\subsection{Preliminaries} \label{SEC:Upperprelims}

We first consider some preliminary computations.
Define 
$$\mathscr{W}_{\be}(u):=\int_{\T} :\! |u|^2 \!: dx$$ 
so that
\begin{align}
\int_{\T} |u|^2 dx = \wick_{\be}(u) + a^{\M}_{\be}, \label{L2Wick}
\end{align}
where $a^{\M}_{\be}$ is defined in \eqref{ab1}.
By Riemann sum approximation,
\begin{align}
\E[ |\be^{\frac 14}\wick_{\be}(u)|^{2}] = \be^{\frac 12} \sum_{n\in \Z} \frac{2c_{\M}}{\jb{n}_{\be}^{4}} = \int_{\R} \frac{2c_{\M}}{(1+4\pi^2 x^2)^2}dx + o(1) \quad \text{as} \,\, \be\to 0. \label{Wickdecay}
\end{align}
For each fixed $\be>0$, we apply the variational formula (Lemma~\ref{LEM:var3}) yielding 
\begin{align}
\log \wt{Z}_{\be, \s, K} = \sup_{\dr \in \mathbb H_a}
\E\bigg[ \bigg(  \s \be \int_{\T}|Y_{\be}+\Dr_{\be}|^4 dx\bigg)
\cdot\ind_{\{  \int_{\T}|Y_{\be}+\Dr_{\be}|^2 dx \leq K\be^{-\frac{1}{2}}  \}}
- \frac{1}{2} \int_0^1 \| \dr(t) \|_{L^2_x}^2 dt \bigg].
\label{varwtZ}
\end{align}
Fix $\ta \in \mathbb{H}_{a}$ and consider the change of variables $V_{\be}(t) = I_{\be}(\ta)(t)$. Then, by the fact that $V_{\be}(0)=0$, Minkowski's integral inequality, and the Cauchy--Schwarz inequality in time,
\begin{align}
 \|V_{\be}(t)\|_{H_{\be}^{s}}^{2}  \leq \int_{0}^{t} \|\dot{V}_{\be}(t')\|_{H^{s}_{\be}}^{2}dt' \label{Vbebd1}
\end{align}
for any $t\in [0,1]$ and $0\leq s\leq 1$.
Let $Y_{\be}(t)$ be as in \eqref{P2}. 
We define 
\begin{align*}
\wt{G}(Y_{\be}, V_{\be})&:=\bigg( \s \be \int_{\T} |Y_{\be}(1)+V_{\be}(1)|^{4} dx\bigg) \ind_{\{ \int_{\T} |Y_{\be}(1)+V_{\be}(1)|^2 dx \leq K\be^{-\frac 12}  \}} - \frac{1}{2} \int_{0}^{1} \|\dot{V}_{\be}(t)\|_{H^{1}_{\be}}^{2}dt.
\end{align*}
Given a fixed $\be < 1$, we let $V_{\be}$ be a $\be$-almost optimiser for the variational formula \eqref{varwtZ}. Namely,  it holds that 
\begin{align}
\log \wt{Z}_{\be, \s, K}-\be \leq \E_{\mu_{\be}}[ \wt{G}(Y_{\be}, V_{\be})] \leq \log \wt{Z}_{\be, \s, K}. \label{almostopt}
\end{align}
In the following, we denote $Y_{\be}(1)$ and $V_{\be}(1)$ by $Y_{\be}$ and $V_{\be}$, respectively.
Let now
\begin{align*}
G(Y_{\be}, V_{\be})&:= \bigg(\s \be \int_{\T} :\! |Y_\be (1)+V_{\be}(1)|^{4} \!: dx \bigg) \ind_{\{ \int_{\T} |Y_{\be}(1)+V_{\be}(1)|^2 dx \leq K\be^{-\frac 12}  \}} - \frac{1}{2} \int_{0}^{1} \|\dot{V}_{\be}(t)\|_{H^{1}_{\be}}^{2}dt.
\end{align*}
In view of \eqref{RR2}, we have 
\begin{align*}
|G(Y_{\be},V_{\be})-\wt{G}(Y_{\be},V_{\be})|\leq C (1+K)\s,
\end{align*}
so that \eqref{almostopt} implies 
\begin{align}
 |\E_{\mu_{\be}}[ G(Y_{\be}, V_{\be})]-\log \wt{Z}_{\be, \s, K}|  \leq \be+C(1+K)\s \label{almostopt21}
\end{align}
for all sufficiently small $\be>0$.

By Lemma~\ref{LEM:Dr1}, we have 
\begin{align*}
\bigg|R_{\be}(Y_{\be}+V_{\be})-\s\be \int_{\T} |V_{\be}|^{4} dx \bigg| \leq & \s \be\bigg| \int_{\T} :\! |Y_{\be}|^{4}\!: dx \bigg|  \\
& + C(\dl)\big\{ \| \be^{\frac{3}{4}}:\! |Y_{\be}|^{2} Y_{\be} \!:\|_{L^2}^2 + \| \be^{\frac{1}{2}}:\! |Y_{\be}|^{2} \!:\|_{L^3}^3 + \|\be^{\frac{1}{4}}Y_{\be}\|_{L^7}^{7}\big\} \\
& + \s \dl \big\{ \|\be^{\frac{1}{4}}V_{\be}\|_{L^2}^{8} + \|\be^{\frac{1}{4}}V_{\be}\|_{H^{\frac 12}}^{2} +1\big\}
\end{align*}
for any $\dl>0$.
Thus, on $\{ \int_{\T} |Y_{\be}+V_{\be}|^2 dx \leq K\be^{-\frac{1}{2}}\}$, we have 
\begin{align}
\bigg|R_{\be}(Y_{\be}+V_{\be})-\s\be \int_{\T} |V_{\be}|^{4} dx \bigg| \leq B_{\be}(K,Y_{\be},\dl) + \s \dl\| \be^{\frac{1}{4}}V_{\be}\|_{H^{\frac{1}{2}}}^{2},
\end{align}
where \eqref{P4} implies
\begin{align}
\E[ B_{\be}(K,Y_{\be},\dl)^{p}]\leq C(K,\dl,p)<\infty \label{Bbd}
\end{align}
for any $1\leq p<\infty$ and uniformly in small $\be>0$.
For fixed $\eps>0$, we choose $\dl=\dl(\s,\eps)>0$ sufficiently small so that 
\begin{align}
G(Y_{\be},V_{\be}) \leq B_{\be}(K,Y_{\be},\eps)+I(Y_{\be},V_{\be}),
\label{Gbd1}
\end{align}
where
\begin{align}
I(Y_{\be},V_{\be}):=\s \be\|V_{\be}\|_{L^4}^{4} \ind_{\{ \int_{\T}|Y_{\be}+V_{\be}|^2 dx \leq K\be^{-\frac 12} \}}-\frac{1-\frac{\eps}{2}}{2} \int_{0}^{1} \| \dot{V}_{\be}(t)\|_{H^{1}_{\be}}^{2}dt. 
\label{Idefn}
\end{align}

By an elementary argument, we can obtain some first information on these almost optimisers.

\begin{lemma}\label{LEM:unifbdV} Given $K\geq 0$ and $\s>0$, there exists $\be_0=\be_0(\s,K)>0$ such that the following holds: if, for each $0<\be<\be_0$, $V_{\be}$ is a $\be$-almost optimiser of the supremum in \eqref{varwtZ} in the sense that \eqref{almostopt} holds, then we have
\begin{align}
 \sup_{0<\be <\be_0}\E[ \| \be^{\frac{1}{4}}V_{\be}(1)\|_{L^2}^{p}] \leq C(p,K,\s) 
\label{unifbdopts}
\end{align}
for any $1\leq p<2$ and some constant $C(p,K,\s)>0$.
\end{lemma}

\begin{proof}
By \eqref{almostopt}, \eqref{almostopt21}, \eqref{Gbd1}, and \eqref{Vbebd1},
\begin{align*}
\log \wt{Z}_{\be,\s,K}\leq C(K,\s) + \E_{\mu_{\be}}\big[  \s \be \|V_{\be}\|_{L^4}^{4} \ind_{\{\|Y_{\be}+V_{\be}\|_{L^2}^{2} \leq K\be^{-\frac{1}{2}}\}} - \tfrac{1}{4}\|V_{\be}\|_{H^{1}_{\be}}^{2} \big]  = C(K,\s) + E_1 +E_2,
\end{align*}
where, for $M>0$,
\begin{align*}
E_1 : =  \E_{\mu_{\be}}\big[  \big(  \s \be \|V_{\be}\|_{L^4}^{4} \ind_{\{\|Y_{\be}+V_{\be}\|_{L^2}^{2} \leq K\be^{-\frac{1}{2}}\}} - \tfrac{1}{4}\|V_{\be}\|_{H^{1}_{\be}}^{2} \big) \ind_{\{ \|\be^{\frac{1}{4}}V_{\be}\|_{L^2}^{2}\geq M\}} \big],  \\
E_2 : =  \E_{\mu_{\be}}\big[  \big(  \s \be \|V_{\be}\|_{L^4}^{4} \ind_{\{\|Y_{\be}+V_{\be}\|_{L^2}^{2} \leq K\be^{-\frac{1}{2}}\}} - \tfrac{1}{4}\|V_{\be}\|_{H^{1}_{\be}}^{2} \big) \ind_{\{ \|\be^{\frac{1}{4}}V_{\be}\|_{L^2}^{2}< M\}} \big].
\end{align*}
Note that on the event $\{\|Y_{\be}+V_{\be}\|_{L^2}^{2} \leq K\be^{-\frac{1}{2}}\}$, the triangle inequality implies 
\begin{align}
    \|\be^{\frac 14}V_{\be}\|_{L^{2}}\les K^{\frac 12}+\|\be^{\frac 14}Y_{\be}\|_{L^2}. \label{DX3}
\end{align}
By Sobolev embedding, interpolation,  \eqref{DX3} and \eqref{P4}, we have 
\begin{align*}
E_{1} & \leq  \E_{\mu_{\be}}\big[  \big(  \s \be \|V_{\be}\|_{L^4}^{4} - \tfrac{1}{8}\|V_{\be}\|_{H^{1}_{\be}}^{2} \big) \ind_{\{ \|\be^{\frac{1}{4}}V_{\be}\|_{L^2}^{2}\geq M\}} \ind_{\{\|Y_{\be}+V_{\be}\|_{L^2}^{2} \leq K\be^{-\frac{1}{2}}\}} \big] \\ 
& \hphantom{XX}-\tfrac{1}{8}M\be^{-\frac{1}{2}} \PP\big( \|\be^{\frac{1}{4}}V_{\be}\|_{L^2}^{2}\geq M\big) \\
& \leq \E_{\mu_{\be}}\big[ C\s^2 K^3 \be^{-\frac{1}{2}} + C\s^2 \be^{-\frac{1}{2}}\|\be^{\frac{1}{4}}Y_{\be}\|_{L^2}^{6} \big] -\tfrac{1}{8}M\be^{-\frac{1}{2}} \PP\big( \|\be^{\frac{1}{4}}V_{\be}\|_{L^2}^{2}\geq M\big) \\
& \leq C\s^2(1+K^3)\be^{-\frac{1}{2}}  -\tfrac{1}{8}M\be^{-\frac{1}{2}} \PP\big( \|\be^{\frac{1}{4}}V_{\be}\|_{L^2}^{2}\geq M\big).
\end{align*}
Arguing as in $E_1$, we also get
\begin{align*}
E_{2} \leq C\s^2(1+K^3)\be^{-\frac{1}{2}},
\end{align*}
and thus 
\begin{align}
 \PP\big( \|\be^{\frac{1}{4}}V_{\be}\|_{L^2}^{2}\geq M\big) +\frac{8 \be^{\frac{1}{2}}\log \wt{Z}_{\be,\s,K}}{M} \leq \frac{C(\s,K)}{M}. \label{probbd0}
\end{align}
Since the exponent in \eqref{rhotilde} is non-negative, we have $\wt{Z}_{\be,\s,K}\geq 1$, that is, $\log \wt{Z}_{\be,\s,K}\geq 0$. Hence, \eqref{probbd0} implies that, for all sufficiently small $\be>0$,
\begin{align}
\PP\big( \|\be^{\frac{1}{4}}V_{\be}\|_{L^2}^{2}\geq M\big) \leq \frac{C(\s,K)}{M}. \label{probbd}
\end{align}
Now, \eqref{unifbdopts} follows from Fubini's theorem and \eqref{probbd}.
\end{proof}

\subsection{Pathwise bounds}
In the following sections, we fix $\s,K>0$ and $\eps>0$. Eventually, in the proof of Proposition~\ref{THM:Z}, we will make a concrete choice for $\eps$.  The goal of this section is to obtain some pathwise bounds on $I(Y_{\be},V_{\be})$.

We further decompose
\begin{align}
I(Y_{\be},V_{\be}) = I(Y_{\be},V_{\be}) \ind_{ \{ \| \be^{\frac{1}{4}} Y_{\be}\|_{L^2}^{2} <K_{\max}\} } +  I(Y_{\be},V_{\be}) \ind_{ \{ \| \be^{\frac{1}{4}} Y_{\be}\|_{L^2}^{2} \geq K_{\max}\} },\label{Idecomp}
\end{align}
where $K_{\max}:=\max(K,2)$.
The first term above constitutes the main difficulty. We dispense with the second term in the following lemma.

\begin{lemma}\label{LEM:part0} There exists $\be_0>0$ such that for all $0<\be\leq \be_0$, the following holds: there exists a non-negative random variable $B_0 (Y_{\be},K,\s,\eps,\be)$ satisfying
\begin{align*}
\E[ B_{0}(Y_{\be},K,\s,\eps,\be)^{p}] <\infty
\end{align*}
uniformly in $0<\be\leq \be_0$ and for any $1\leq p<\infty$ and such that 
\begin{align*}
I(Y_{\be},V_{\be}) \ind_{ \{ \| \be^{\frac{1}{4}} Y_{\be}\|_{L^2}^{2} \geq K_{\max}\} } \leq  -\tfrac{1-\eps}{2}  \|\dot{V}_{\be}\|_{L^2_{t}([0,1];H^1_{\be})}^{2}   \ind_{ \{ \| \be^{\frac{1}{4}} Y_{\be}\|_{L^2}^{2} \geq K_{\max}\} } + B_{0}(Y_{\be},K,\s, \eps,\be).
\end{align*}
\end{lemma}
\begin{proof}
By \eqref{Vbebd1}, we have 
\begin{align}
I(Y_{\be},V_{\be}) \ind_{ \{ \| \be^{\frac{1}{4}} Y_{\be}\|_{L^2}^{2} \geq K_{\max}\} } \leq  &-\tfrac{1-\eps}{2} \|\dot{V}_{\be}\|_{L^2_{t}([0,1];H^1_{\be})}^{2}\ind_{ \{ \| \be^{\frac{1}{4}} Y_{\be}\|_{L^2}^{2} \geq K_{\max}\} }    \label{Ibdstart} \\
& + \big\{ \s \be\|V_{\be}\|_{L^4}^{4}  -\tfrac{\eps}{4}\|V_{\be}\|_{H^{1}_{\be}}^{2}  \big\} \ind_{\{ \int_{\T}|Y_{\be}+V_{\be}|^2 dx \leq K\be^{-\frac 12},  \| \be^{\frac{1}{4}} Y_{\be}\|_{L^2}^{2} \geq K_{\max}\} }. \notag
\end{align}
We then write
\begin{align*}
\big\{& \s \be\|V_{\be}\|_{L^4}^{4}  -\tfrac{\eps}{4}\|V_{\be}\|_{H^{1}_{\be}}^{2}  \big\} \ind_{\{ \int_{\T}|Y_{\be}+V_{\be}|^2 dx \leq K\be^{-\frac 12} \}} \ind_{ \{ \| \be^{\frac{1}{4}} Y_{\be}\|_{L^2}^{2} \geq K_{\max}\} } \\
& = \sum_{N\in 2^{\Z_{\geq 0}}} \big\{ \s \be\|V_{\be}\|_{L^4}^{4}  -\tfrac{\eps}{4}\|V_{\be}\|_{H^{1}_{\be}}^{2}  \big\} \ind_{\{ \int_{\T}|Y_{\be}+V_{\be}|^2 dx \leq K\be^{-\frac 12} \}}  \ind_{ \{ NK_{\max} \leq \| \be^{\frac{1}{4}} Y_{\be}\|_{L^2}^{2}<2N K_{\max}\} } .
\end{align*}
On the event $\{ \|Y_{\be}+V_{\be}\|_{L^2}^{2} \leq K\be^{-\frac{1}{2}}\}$, Cauchy's inequality implies 
\begin{align}
\|V_{\be}\|_{L^2}^{2} \leq 2\be^{-\frac{1}{2}}  ( K + \| \be^{\frac{1}{4}}Y_{\be}\|_{L^2}^{2}), \label{L2constraint}
\end{align}
and thus further restricted to the event $\{ NK_{\max} \leq \| \be^{\frac{1}{4}} Y_{\be}\|_{L^2}^{2}<2N K_{\max}\}$, we have 
\begin{align} 
\|V_{\be}\|_{L^2}^{2} \leq 6 \be^{-\frac{1}{2}}K_{\max}N. \label{L2bdM}
\end{align}

By the Gagliardo--Nirenberg--Sobolev inequality (Lemma~\ref{LEM:GNS}), \eqref{L2bdM}, and Cauchy's inequality, we have 
\begin{align*}
& \s \be\|V_{\be}\|_{L^4}^{4}  \leq \ld\|\dx V_{\be}\|_{L^2}^{2}  + \tfrac{C\s^2 K_{\max}^3 N^3 \be^{\frac 12}}{4\ld} +C\s K_{\max}^2 N^2,
\end{align*}
and choosing $\ld=\frac{\eps}{4}\be$, we obtain  
\begin{align*}
&\sum_{N\in 2^{\Z_{\geq 0}}} \big\{ \s \be\|V_{\be}\|_{L^4}^{4}  -\tfrac{\eps}{4}\|V_{\be}\|_{H^{1}_{\be}}^{2}  \big\} \ind_{\{ \int_{\T}|Y_{\be}+V_{\be}|^2 dx \leq K\be^{-\frac 12} \}}  \ind_{ \{ NK_{\max} \leq \| \be^{\frac{1}{4}} Y_{\be}\|_{L^2}^{2}<2N K_{\max}\} } \\
& \leq\sum_{N\in 2^{\Z_{\geq 0}}}   \bigg( \frac{C\s^2 K_{\max}^3 N^3}{\eps \be^{\frac 12}} + C\s K_{\max}^2 N^2 \bigg)\ind_{ \{ NK_{\max} \leq \| \be^{\frac{1}{4}} Y_{\be}\|_{L^2}^{2}<2N K_{\max}\} } =: B_{0}(Y_{\be},K,\s,\eps,\be).
\end{align*}
Given $N\in 2^{\Z_{\geq 0}}$, it follows from \eqref{L2Wick}, \eqref{ab2} with $\be$ sufficiently small (so that $\be^{\frac 12}a_{\be}\leq \frac 32\leq \frac34 NK_{\max}$), and Lemma~\ref{LEM:hyp} and \eqref{Wickdecay}, that 
\begin{align}
\PP( \{ NK_{\max} \leq \| \be^{\frac{1}{4}} Y_{\be}\|_{L^2}^{2}<2N K_{\max}\}) &\leq \PP\bigg( NK_{\max}-\be^{\frac{1}{2}}a_{\be}< \be^{\frac{1}{2}}\wick_{\be}(Y_{\be}) \bigg) \notag \\ 
& \leq \PP\Big( \tfrac{1}{4} NK_{\max}< \Big|\be^{\frac{1}{2}}\wick_{\be}(Y_{\be}) \Big| \Big) \notag\\
& \leq  \exp\big(-cNK_{\max}\be^{-\frac{1}{4}}\big), \label{L2probY}
\end{align} 
and thus 
\begin{align*}
&\E_{\mu_{\be}} \big[ B_{0}(Y_{\be},K,\s,\eps,\be)^{p}\big] \\
& \leq \bigg( \sum_{N\in 2^{\Z_{\geq 0}}}\bigg( \frac{C\s^2 K_{\max}^3 N^3}{\eps \be^{\frac 12}}  + C\s K_{\max}^2 N^2 \bigg) \exp\bigg(- \frac{cNK_{\max}}{p\be^{\frac{1}{4}}}\bigg) \bigg)^{p}  \\
&\leq C(K,\s,\eps)<\infty,
\end{align*}
uniformly in $\be>0$ sufficiently small.
\end{proof}

We perform another decomposition in the norms of $Y_{\be}$. We further write  
\begin{align}
I(Y_{\be},V_{\be}) \ind_{ \{ \| \be^{\frac{1}{4}} Y_{\be}\|_{L^2}^{2} <K_{\max}\} } =I(Y_{\be},V_{\be}) \ind_{ \{ \| \be^{\frac{1}{4}} Y_{\be}\|_{L^4}^{2} <K_{\max} \} }   + I(Y_{\be},V_{\be}) \ind_{ \{ \| \be^{\frac{1}{4}} Y_{\be}\|_{L^2}^{2} <K_{\max}\leq \|\be^{\frac{1}{4}}Y_{\be}\|_{L^4}^{2} \} }. \label{Idecomp2}
\end{align}
As in Lemma~\ref{LEM:part0}, we can satisfactorily control the second term on the right-hand side of \eqref{Idecomp2}.
In the following, we work on the event
\begin{align*}
\{ \|Y_{\be}+V_{\be}\|_{L^2}^{2} \leq K\be^{-\frac{1}{2}}, \quad \| \be^{\frac{1}{4}} Y_{\be}\|_{L^2}^{2} <K_{\max}\},
\end{align*}
and thus, by \eqref{L2constraint}, we have a deterministic control on the $L^2$-norm of $V_{\be}$: 
\begin{align}
\|V_{\be}\|_{L^2}^{2} \leq 4\be^{-\frac{1}{2}}K_{\max}. \label{L2control}
\end{align}

\begin{lemma}\label{LEM:part01}
There exists $\be_0>0$, independent of $K$, such that, given $K>0$ and $0<\be\leq \be_0$, it holds that 
\begin{align}
    \PP \big( \|\be^{\frac 14}Y_{\be}\|_{L^{4}}^{2}>K_{\max}\big) \leq e^{-C\be^{-\frac{1}{8}}}, \label{Dbprob}
\end{align}
where $C>0$ is uniform in $K$.
Moreover, 
there exists $\be_0(\s,K)>0$ such that for all $0<\be\leq\be_0(\s,K)$, the following holds: there exists a non-negative random variable $B_1 (Y_{\be},K,\s,\eps,\be)$ satisfying
\begin{align}
\E[ B_{1}(Y_{\be},K,\s,\eps,\be)^{p}] <\infty \label{B1unif}
\end{align}
uniformly in $0<\be\leq \be_0 (\s,K)$ and for any $1\leq p<\infty$ and such that 
\begin{align*}
I(Y_{\be},V_{\be})& \ind_{ \{ \| \be^{\frac{1}{4}} Y_{\be}\|_{L^2}^{2} <K_{\max}\leq \|\be^{\frac{1}{4}}Y_{\be}\|_{L^4}^{2} \} }  \\
&\leq -\tfrac{1-\eps}{2}\|\dot{V}_{\be}\|_{L^2H_{\be}^{1}}^{2}\ind_{ \{ \| \be^{\frac{1}{4}} Y_{\be}\|_{L^2}^{2} <K_{\max}\leq \|\be^{\frac{1}{4}}Y_{\be}\|_{L^4}^{2} \} } +B_{1}(Y_{\be},K,\s,\eps,\be).
\end{align*} 
\end{lemma}

\begin{proof}
We detail the proof in the complex-valued case, the real-valued case is analogous.
Noting that
\begin{align}
\be \int_{\T} |Y_{\be}|^{4} dx = \be \int_{\T} :\! |Y_{\be}|^{4} \!: dx +4 \be a_{\be}\int_{\T}:\! |Y_{\be}|^{2}\!: dx +2\be a_{\be}^{2}, \label{L4int}
\end{align}
\eqref{P4} and \eqref{ab2} imply
\begin{align*}
    \PP( \| \be^{\frac{1}{4}}Y_{\be}\|_{L^4}^{2}>K_{\max})   &\leq  \PP\bigg( \bigg|\be^{\frac34} \int_{\T} :\! |Y_{\be}|^{4} \!: dx +4 \be^{\frac34} a_{\be}\int_{\T}:\! |Y_{\be}|^{2}\!: dx\bigg| >\be^{-\frac14}(K_{\max}^2-2\be a_{\be}^{2})\bigg) \\
    & \leq e^{-C(K_{\max}^2-2\be a_{\be}^{2})^{\frac 12}\be^{-\frac{1}{8}}},
\end{align*}
where in the last step we used Lemma~\ref{LEM:hyp} and Chebyshev's inequality.
This establishes \eqref{Dbprob} since, by \eqref{ab2}, it holds that $K_{\max}^{2}-2\be a_{\be}^{2} \geq 4-2\be a_{\be}^{2}\geq 1$ for all sufficiently small $\be>0$.
Next, by following the same argument as in deriving \eqref{Ibdstart}, we reduce to controlling
\begin{align}
\big\{& \s \be\|V_{\be}\|_{L^4}^{4}  -\tfrac{\eps}{4}\|V_{\be}\|_{H^{1}_{\be}}^{2}  \big\} \ind_{\{ \int_{\T}|Y_{\be}+V_{\be}|^2 dx \leq K\be^{-\frac 12} \}} \ind_{ \{  \| \be^{\frac{1}{4}} Y_{\be}\|_{L^2}^{2} < K_{\max}\leq\| \be^{\frac{1}{4}} Y_{\be}\|_{L^4}^{2}\} }.  \label{Ibdstart2}
\end{align}
By Sobolev embedding, interpolation, Young's inequality and \eqref{L2control}, we have the bound
\begin{align*}
\eqref{Ibdstart2} \leq C(\eps,\s) K_{\max}^3 \be^{-\frac{1}{2}} \ind_{ \{   K_{\max}\leq\| \be^{\frac{1}{4}} Y_{\be}\|_{L^4}^{2}\} }=: B_{1}(Y_{\be},K,\s,\eps,\be).
\end{align*}

Then by \eqref{Dbprob}, we have
\begin{align}
\begin{split}
\E[B_{1}(Y_{\be},K,\s,\eps,\be)^{p}] & = (C(\eps,\s) K_{\max}^3 \be^{-\frac{1}{2}})^{p} \PP( \| \be^{\frac{1}{4}}Y_{\be}\|_{L^4}^{2}>K_{\max}) \\
& \leq C(K,\s,\eps) \be^{-\frac{p}{2}}e^{-C\be^{-\frac{1}{8}}}
\end{split} 
\label{L4largeprob}
\end{align}
which is uniformly bounded in $0<\be<\be_0$ as we defined $K_{\max}=\max(K,2)$.
\end{proof}

\subsection{Bulk contribution} \label{SEC:bulk}

Our main goal in this section is to control the bulk contribution, which is done in Proposition~\ref{PROP:part3}. The proof involves a number of auxiliary results.

When convenient, we will view functions on $\T$ as $1$-periodic functions on $\R$.
Let 
\begin{align}
D_{\be}=\{  \| \be^{\frac{1}{4}} Y_{\be}\|_{L^4}^{2} <K_{\max}\} \label{Dbe}
\end{align} 
 and for $M>1$, let 
\begin{align}
E_{\be,M} : = \bigg\{ M^{-1} \be^{-\frac 12} \leq \int_{0}^{1} \| \dot{V}_{\be}(t)\|_{H^{1}_{\be}}^{2} dt \leq M\be^{-\frac 12} \bigg\}. \label{EbM}
\end{align}
We control $I(Y_{\be},V_{\be})$ on $E_{\be,M}^{c}$. To this end, we decompose $E_{\be,M}^{c}$ as the disjoint union $E_{\be,M, >}\cup E_{\be,M,<}$, where 
\begin{align}
E_{\be,M, >} &: = \bigg\{ \int_{0}^{1} \| \dot{V}_{\be}(t)\|_{H^{1}_{\be}}^{2} dt > M\be^{-\frac 12} \bigg\}, \label{E>}\\
E_{\be,M,<}& : = \bigg\{ \int_{0}^{1} \| \dot{V}_{\be}(t)\|_{H^{1}_{\be}}^{2} dt < M^{-1}\be^{-\frac 12} \bigg\}. \label{E<}
\end{align}

\begin{lemma}\label{LEM:part3F} 
There exists $\be_0 =\be_0(\s,K)>0$ such that for all $0<\be<\be_0(\s,K)$, we have 
\begin{align}
\PP ( E_{\be,M,>}) \leq C(\s,K)M^{-1}. \label{FbMc}
\end{align}
Moreover, given $0<\eps\ll 1$ sufficiently small, there exists $M_0=M_0(\eps, \s)>0$ such that for all $M\geq M_0$, it holds that
\begin{align}
I(Y_{\be},V_{\be})\ind_{ D_{\be}\cap E_{\be,M}^{c}} \leq -\frac{1-\frac{3\eps}{4}}{2}\|\dot{V}_{\be}\|_{L^2_{t}H^{1}_{\be}}^{2}\ind_{ D_{\be}\cap E_{\be,M}^{c}} +C\eps^{-1}\s^2 K_{\max}^3  \be^{-\frac{1}{2}}\ind_{E_{\be,M,>}}. \label{onFbeMc}
\end{align}
\end{lemma}
\begin{proof}
The proof of \eqref{FbMc} follows the same argument as in Lemma~\ref{LEM:unifbdV}. As for \eqref{onFbeMc}, Sobolev embedding, interpolation, Cauchy's inequality, \eqref{Vbebd1} and \eqref{L2control} give 
\begin{align*}
\s \be\|V_{\be}(1)\|_{L^{4}}^{4} &\leq C\s \be \|V_{\be}(1)\|_{L^2}^{3} \|V_{\be}(1)\|_{H^{1}} \\
& \leq C\s \be^{\frac 12} \|V_{\be}(1)\|_{L^2}^{3} \|V_{\be}(1)\|_{H_{\be}^{1}}\\ 
& \leq C\eps^{-1}\s^2 \be \|V_{\be}(1)\|_{L^2}^{6} + \tfrac{\eps}{8} \|\dot{V}_{\be}\|_{L^2_{t} H^{1}_{\be} }^{2} \\
& \leq C\eps^{-1} \s^{2} K_{\max}^{3} \be^{-\frac{1}{2}} + \tfrac{\eps}{8} \|\dot{V}_{\be}\|_{L^2_{t} H^{1}_{\be} }^{2}.
\end{align*}
Inserting this bound into \eqref{Idefn} yields the contribution to \eqref{onFbeMc} on $E_{\be,M,>}$. As for the contribution on $E_{\be,M,<}$, as above we have 
\begin{align*}
\s \be\|V_{\be}(1)\|_{L^{4}}^{4}  \leq C\s \be^{\frac{1}{2}} \|V_{\be}(1)\|_{L^2}^{2} \|V_{\be}(1)\|_{H^{1}_{\be}}^{2} \leq C\s M^{-1} \|V_{\be}(1)\|_{H^{1}_{\be}}^{2}  \leq \tfrac{\eps}{8}\|\dot{V}_{\be}\|_{L^{2}_{t}H^{1}_{\be}}^{2},
\end{align*}
by \eqref{Vbebd1} and choosing $M_0(\eps,\s)= 8C\s \eps^{-1}$. In both cases, \eqref{onFbeMc} follows since $\frac{1-\frac{\eps}{2}}{2}-\frac{\eps}{8}=\frac{1-\frac{3\eps}{4}}{2}$.
\end{proof}

We consider the following change of variables in the drift $V_{\be}$.

\begin{lemma}\label{LEM:Wdrift}
Let $0<\al< \frac{1}{2}$ and $0<\dl<1$. Define $W_{\be,\dl}:[0,1]\times \T\to \M$ by
\begin{align}
W_{\be,\dl}(t,x) := \int_{0}^{t} \chi_{\dl, \be} \bigg( \int_{0}^{s}\int_{\R}e^{-\be^{-\frac{1}{2}+\al}|x-y|} |\dot{V}_{\be}(s',y)|^2 dy ds'  \bigg)\dot{V}_{\be}(s,x)ds, \label{Wdef}
\end{align}
where  $\chi_{\dl,\be}(x):= \chi(\dl^{-1} \be^{\frac 12}x)$, and $\chi$ is a smooth even function supported on $[-2,2]$, $\chi\equiv 1$ on $[-1,1]$ and decreasing on $[1,2]$.  We also write $\chi'_{\dl,\be}(x):= \chi'(\dl^{-1} \be^{\frac 12}x)$.
Then, $W_{\be,\dl}\in \mathbb{H}_{a}^{1}$: that is, $W_{\be,\dl}(0,x)=0$, $\dot{W}_{\be,\dl}\in L^2([0,1],H^{1}_{\be}(\T))$, 
\begin{align*}
\E_{\mu_{\be}}\bigg[ \int_{0}^{1} \|\dot{W}_{\be,\dl}(t)\|_{H^{1}_{\be}(\T)}^{2}dt\bigg] <\infty,
\end{align*}
 and $W_{\be,\dl}$ is progressively measurable with respect to the filtration induced by $Y_{\be}$.
\end{lemma}

Note that $W_{\be,\dl}$ is a valid choice of drift. Namely, it is well-defined and has the properties stated on all of $\Omega$ and not just on $D_{\be}\cap E_{\be,M}$. We make final choices of $\al$ and $\dl$ in Proposition~\ref{PROP:Upper}.

\begin{proof}
It is clear that $W_{\be,\dl}$ is jointly continuous in $(t,x)$, so that the point-wise definition in \eqref{Wdef} is well-defined, and that $W_{\be,\dl}$ is adapted. Moreover, since $\dot V_\be=\jb{\dx}_\be^{-1}\ta$ with $\ta\in\mathbb{H}_a$, we have $\E\big[\int_0^1\|\dot V_\be(t)\|_{H^1_\be}^2dt\big]=\E\big[\int_0^1\|\ta(t)\|_{L^2}^2dt\big]<\infty$. To complete the proof, it is enough to prove that there exists $C>0$ independent of $\eps$, $\be$, and $\dl$ such that
\begin{align}
\int_{0}^{1} \|\dot{W}_{\be,\dl}(t)\|_{H^{1}_{\be}(\T)}^{2} dt\leq (1+\eps+C\eps^{-1}\be^{2\al}) \int_{0}^{1} \|\dot{V}_{\be}(t)\|_{H^{1}_{\be}}^{2}dt . \label{WbyV}
\end{align}
To simplify notation, we let 
\begin{align}
F(s,x):=\int_{0}^{s}\int_{\R}e^{-\kk|x-y|}| \dot{V}_{\be}(s',y)|^2 dy ds', \label{F}
\end{align}
where $\kk:=\be^{-\frac{1}{2}+\al}$. We write 
\begin{align}
\int_{0}^{1} \|\dot{W}_{\be,\dl}(t)\|_{H^{1}_{\be}(\T)}^{2} dt   = \|\dot{W}_{\be,\dl}\|_{L^2_{t,x}}^{2} +  \be \|\dx \dot{W}_{\be,\dl}\|_{L^2_{t,x}}^{2}. \label{WbyVdecomp}
\end{align}

The $L^2$ contribution of \eqref{WbyV} in \eqref{WbyVdecomp} is obvious from 
\begin{align*}
\dot{W}_{\be,\dl} = (\chi_{\dl,\be}\circ F)\dot{V}_{\be}
\end{align*}
and the definition of $\chi$. We need to show that $\dx \dot{W}_{\be,\dl}$ exists, for which we first verify that $\dx F(s,x)$ exists on $\R$. Given $\eta>0$, we let $\dot{V}_{\be,\eta}(t,x)= \rho_{\eta}\ast \dot{V}_{\be}(t,x)$, where $\{\rho_{\eta}(t)\}_{0<\eta<1}$ is a family of standard mollifiers on $[0,1]$ and define $F_{\eta}$ as in \eqref{F} with $\dot{V}_{\be,\eta}$ in place of $\dot{V}_{\be}$. Note that Fubini's theorem and the dominated convergence theorem imply
\begin{align}
\| \dot{V}_{\be}-\dot{V}_{\be,\eta}\|_{L^{2}([0,1];L^2(\T))}\to 0 \label{convVeps}
\end{align}
as $\eta\to 0$.
As $(2\kk)^{-1}e^{-\kk |x-y|}$ is the kernel of the operator $(-\dx^2+\kk^2)^{-1}$, for each fixed $(t,x)$, we have that $\dx F_{\eta}(t,x)$ exists and 
\begin{align*}
\dx F_{\eta}(t,x) = 2\kk \int_{0}^{t} \dx (-\dx^2+\kk^2)^{-1}[ |\dot{V}_{\be,\eta}|^{2}](s,x)ds.
\end{align*}
We also write 
\begin{align*}
I[U,V]=I[U,V](t,x) :&=2\kk \int_{0}^{t}   (-\dx^2+\kk^2)^{-1} [U\cj{V}](s,x)  ds
\end{align*}
with
\begin{align*}
\dx I[U,V](t,x) = -\kk \int_{0}^{t} \int_{\R} \text{sign}(x-y)e^{-\kk|x-y|} U(s,y)\cj{V}(s,y) dyds.
\end{align*}
Using the inequality 
\begin{align}
\| (-\dx^2+\kk^2)^{-1}[fg]\|_{L^{\infty}(\T)} \les  \kk^{-1}\|f\|_{L^2(\T)}\|g\|_{L^2(\T)}
\end{align}
for $\kk\geq 1$, we get
\begin{align}
\|I[U,V]\|_{L^{\infty}_{t,x}} & \les \| U\|_{L^2_{t}L^2_{x}}\| V\|_{L^2_{t}L^2_{x}}. \label{bilinI}
\end{align}
Note that Cauchy--Schwarz implies
\begin{align}
|\dx I[U,V]| \leq \kk I[U,U]^{\frac{1}{2}}I[V,V]^{\frac{1}{2}}. \label{derivI}
\end{align}
Thus, 
\begin{align}
|\dx I[ \dot{V}_{\be},\dot{V}_{\be}]-\dx I[\dot{V}_{\be,\eta},\dot{V}_{\be,\eta}]| \les \kk \|\dot{V}_{\be}\|_{L^2_{t,x}}\| \dot{V}_{\be}-\dot{V}_{\be,\eta}\|_{L^2_{t,x}}. \label{dxIdiff}
\end{align}
Fix $(t,x)\in [0,1]\times \R$ and for $0<|h|<1$, define the difference quotient
\begin{align*}
D_{h}F(t,x) = \frac{F(t,x+h)-F(t,x)}{h}.
\end{align*}
Note that by the mean value theorem and \eqref{bilinI},
\begin{align}
\sup_{x\in \R}|D_{h} I[U,V](x)| \les \kk e^{\kk |h|}\|U\|_{L^{2}_{t}L^{2}_{x}}\|V\|_{L^{2}_{t}L^{2}_{x}}. \label{xhIbd}
\end{align}
Therefore, by \eqref{bilinI} and \eqref{xhIbd}, we have 
\begin{align}
|D_h F(t,x)-D_{h}F_{\eta}(t,x)| &\leq  \big| D_{h} I[ \dot{V}_{\be}, \dot{V}_{\be} - \dot{V}_{\be, \eta}](x) +  D_{h} I[ \dot{V}_{\be} - \dot{V}_{\be, \eta}, \dot{V}_{\be,\eta}](x)\big| \notag \\
& \les  \kk e^{\kk |h|}\|\dot{V}_{\be}\|_{L^2_{t,x}}\|\dot{V}_{\be}-\dot{V}_{\be,\eta}\|_{L^2_{t,x}} \label{DhFFeps}
\end{align}
uniformly in $0<|h|<1$. By the triangle inequality, \eqref{dxIdiff} and \eqref{DhFFeps},
\begin{align*}
|D_{h}F(t,x)-\dx I[\dot{V}_{\be},\dot{V}_{\be}](t,x)| & \leq |D_h F(t,x)-D_{h}F_{\eta}(t,x)|+|D_{h}F_{\eta}(t,x)-\dx I[\dot{V}_{\be,\eta},\dot{V}_{\be,\eta}](t,x)| \\
& \hphantom{XX} + |\dx I[ \dot{V}_{\be},\dot{V}_{\be}] (t,x)-\dx I[\dot{V}_{\be,\eta},\dot{V}_{\be,\eta}](t,x)| \\
& \les \kk e^{\kk |h|} \|\dot{V}_{\be}\|_{L^2_{t,x}}\|\dot{V}_{\be}-\dot{V}_{\be,\eta}\|_{L^2_{t,x}} + |D_{h}F_{\eta}(t,x)-\dx I[\dot{V}_{\be,\eta},\dot{V}_{\be,\eta}](t,x)|.
\end{align*}
Hence,
\begin{align*}
\limsup_{h\to 0} |D_{h}F(t,x)-\dx I[\dot{V}_{\be},\dot{V}_{\be}](t,x)| \les \kk \|\dot{V}_{\be}\|_{L^2_{t,x}}\|\dot{V}_{\be}-\dot{V}_{\be,\eta}\|_{L^2_{t,x}},
\end{align*}
and by taking $\eta\to 0$ using \eqref{convVeps}, we see that $\dx F$ exists and 
\begin{align}
\dx F(t,x) = \dx I[\dot{V}_{\be},\dot{V}_{\be}](t,x). \label{dxF}
\end{align}
By the product rule in $H^{1}(\R)$ (see for example \cite[Corollary 8.10]{Brezis}), we have 
\begin{align}
\dx \dot{W}_{\be,\dl} = (\chi_{\dl,\be}\circ F)\dx\dot{V}_{\be} + \dl^{-1}\be^{\frac 12}(\dx F)(\chi_{\dl,\be}'\circ F)\dot{V}_{\be}. \label{dxW}
\end{align}
By Cauchy's inequality, to bound \eqref{WbyVdecomp}, we just need to bound each of these terms separately.
Clearly, the first term on the right-hand side is acceptable for \eqref{WbyV}.
Fix $x_0\in \R$. Note that
\begin{align}
e^{-\kk|x-y|}\geq e^{-1}\ind_{B(x,\kk^{-1})}(y) \label{locale}
\end{align}
for any $\kk>0$.
Then, by \eqref{dxF}, \eqref{derivI}, the boundedness of $\chi'$, and the bound $e^{-1}F(t,x_0)\leq F(t,x)\leq eF(t,x_0)$ for $|x-x_0|<\kk^{-1}$ (which follows from $e^{-\kk|x_0-y|}\leq e^{\kk|x-x_0|}e^{-\kk|x-y|}$; see \eqref{exp1} below), we have 
\begin{align*}
\int_{B(x_0,\kk^{-1})}& |(\dx F)(t,x)\chi_{\dl,\be}'(F(t,x))\dot{V}_{\be}(t,x)|^{2} dx \notag \\ 
& \les \ind_{\{ t: \, F(t,x_0)\les \dl \be^{-\frac{1}{2}} \}} \int_{B(x_0,\kk^{-1})} |(\dx F)(t,x)\dot{V}_{\be}(t,x)|^{2} dx \notag \\
& \leq \ind_{\{ t: \, F(t,x_0)\les \dl \be^{-\frac{1}{2}} \}}  \bigg( \int_{B(x_0,\kk^{-1})}|\dot{V}_{\be}(t,x)|^2 dx\bigg) \sup_{x\in B(x_0, \kk^{-1})}|(\dx F)(t,x)|^{2}\notag \\
& \les 2\kk^2 |F(t,x_0)|^2 \ind_{\{ t: \, F(t,x_0)\les \dl \be^{-\frac{1}{2}} \}}\bigg( \int_{B(x_0,\kk^{-1})}|\dot{V}_{\be}(t,x)|^2 dx\bigg) \notag \\
& \les  \dl^2 \be^{-2+2\al}\ind_{\{ t: \, F(t,x_0)\les \dl \be^{-\frac{1}{2}} \}} \bigg( \int_{B(x_0,\kk^{-1})}|\dot{V}_{\be}(t,x)|^2 dx\bigg).  
\end{align*}
Decomposing $\T\sim [-1/2,1/2]$ into disjoint subintervals $I_j$ of width $\sim \kk^{-1}$ and applying the previous bound on each $I_{j}$ (with $x_0$ the centre of $I_j$), we get 
\begin{align}
\int_{\T} |(\dx F)(t,x)\chi_{\dl,\be}'(F(t,x))\dot{V}_{\be}(t,x)|^{2} dx \les \dl^2 \be^{-2+2\al}\int_{\T} |\dot{V}_{\be}(t,x)|^2 dx. \label{dxWdot1}
\end{align}
Integrating over $t\in [0,1]$ now gives 
\begin{align}
\int_{0}^{1} \int_{\T} |(\dx F)(t,x)\chi_{\dl,\be}'(F(t,x))\dot{V}_{\be}(t,x)|^{2} dx  dt \les \dl^2 \be^{-2+2\al}\|\dot{V}_{\be}\|_{L^2_{t,x}}^{2} \label{dxWdot2}
\end{align} 
and this bound shows that the second term on the right-hand side of \eqref{dxW} is acceptably bounded. This completes the verification of \eqref{WbyV} and thus the proof of the lemma.
\end{proof}

\begin{proposition}\label{PROP:part3}
Let $\frac{1}{6} \leq \al <\frac{1}{2}$, $0<\eps<1$, and $M\geq M_{0}$, where $M_0=M_0(\eps,\s)$ is as in Lemma~\ref{LEM:part3F}.
There exist parameters
\begin{align*}
0<\dl_{\ast}&=\dl_{\ast}(K,M,\eps,A_0,\s) \ll_{K,\s}\eps^{100}, \\
0<\eps_2 &=\eps_2(K,M,\eps,A_0,\s), \\
0<\eps_3 &= \eps_3 (\dl,K,M,\eps,A_0,\s),\\
0<\eps_4 &=\eps_4(M,\eps),
\end{align*}
such that for all $0<\be \ll 1$, for all $0<\dl<\dl_{\ast}$, and for all $0<\eps_1\leq 1$, on the event
\begin{align}
 D_{\be} \cap E_{\be,M}, \label{bigevent}
\end{align}
we have 
\begin{align}
\begin{split}
I(Y_{\be},V_{\be}) &\leq  A_{\g}(K\be^{-\frac 12} -\| Y_{\be}(1) + W_{\be,\dl}(1)\|_{L^2}^{2}, \be, (1+\eps_1)\s)_{+} - \tfrac{1 - \eps}{2} \|\dot{W}_{\be,\dl}\|_{L^{2}_{t}H^{1}_{\be}}^{2} \\
&\hphantom{X}  -\tfrac{\eps}{8} \|\dot{V}_{\be}\|_{L^{2}_{t}H^{1}_{\be}}^{2} +C\s^2  A_0\eps_{2}^{-1}(K_{\max}^2+M^2)\|\dot{W}_{\be,\dl}-\dot{W}_{\be,\dl^{\frac 12}}\|_{L^2_{t} H^{1}_{\be}}^{2}\\
&\hphantom{X}+C\eps_{1}^{-3}\s M^2 \min(1,M^2 \dl^{-1} \be^{1-2\al})+[\eps_{3}^{-\frac{7+2\al}{1-2\al}}+\eps_4^{-\frac{1-\al}{\al}}]\be^{\frac 12},
\end{split} \label{LEM3}
\end{align}
where $A_{\g}$ is defined in \eqref{Adef} with $\g=\frac{1-\eps}{2}$, and $K_{\max}=\max(K,2)$.
\end{proposition}

The exponent $100$ in the choice $\dl_{\ast}\ll \eps^{100}$ is not important in this section but will be used much later in Proposition~\ref{PROP:Eprob}.

In the following, we will state and prove some preliminary results which will be used in the proof of Proposition~\ref{PROP:part3}. It is therefore understood that all results hold on the event in \eqref{bigevent}.

\begin{lemma}[Properties of $W_{\be,\dl}$] Let 
\begin{align}
\EE_{\dl}:= \{ x \in [-\tfrac{1}{2},\tfrac{1}{2}] \,: \, V_{\be}(1,x)=W_{\be,\dl}(1,x)\}.
\end{align}
Then, 
\begin{align}
\textup{Leb}(\EE_{\dl}^{c} +B(0,\be^{\frac 12-\al})) \leq \min(1, C M\dl^{-1}\be^{\frac{1}{2}-\al}), \label{Edl}
\end{align}
where $\textup{Leb}(A)$ denotes the Lebesgue measure of the measurable set $A\subseteq \R$.
 In particular, we have
\begin{align}
\textup{Leb}(\EE_{\dl}^{c}) &\leq \min(1, C M\dl^{-1}\be^{\frac{1}{2}-\al}), \label{Edl0} \\
\big|\jb{Y_{\be}(1), V_{\be}(1)-W_{\be,\dl}(1)}_{L^2(\T)} \big| &\les K_{\max}^{\frac 12}M^{\frac 12}\be^{-\frac 12}\min(1, M^{\frac 14}\dl^{-\frac 14}\be^{\frac 18 - \frac{\al}{4}}), \label{Wfact1}\\
\big|\jb{Y_{\be}(1), W_{\be,\dl}(1)-W_{\be,\dl^{\frac{1}{2}}}(1)}_{L^2(\T)} \big|& \les K_{\max}^{\frac 12}M^{\frac 12}\be^{-\frac 12}\min(1, M^{\frac 14}\dl^{-\frac 14}\be^{\frac 18 - \frac{\al}{4}})\label{Wfact2},\\
\sup_{x\in \R}\int_{0}^{1} \|\dot{W}_{\be,\dl}(t)\|^2_{L^2(B(x,\be^{\frac{1}{2}-\al}))}dt &\les \dl \be^{-\frac{1}{2}}, \label{Wfact3}\\
\sup_{x\in \R}\sup_{t\in [0,1]} \|W_{\be,\dl}(t)\|_{L^2(B(x,\be^{\frac{1}{2}-\al}))}^{2} &\les \dl \be^{-\frac{1}{2}}. \label{Wfact31}
\end{align}
\end{lemma}

\begin{proof}
We first prove \eqref{Edl0} as it is central to the arguments for \eqref{Wfact1}, \eqref{Wfact2}, \eqref{Wfact3}, and Lemma~\ref{LEM:Uprops}. Using the periodicity of $y\mapsto \dot{V}_{\be}(t,y)$, Fubini's theorem, and recalling that we are on the event $E_{\be,M}$, we have 
\begin{align*}
\int_{-\frac 12}^{\frac 12} \int_{0}^{1} \int_{\R} e^{-\be^{-\frac{1}{2}+\al}|x-y|} |\dot{V}_{\be}(t,y)|^2 dy dt dx & = \int_{0}^{1} \int_{-\frac{1}{2}}^{\frac12} |\dot{V}_{\be}(t,y)|^2 \int_{-\frac{1}{2}}^{\frac{1}{2}} \sum_{\l\in \Z}e^{-\be^{-\frac12 +\al}|x-y-\l|} \, dxdydt \\
& \les \be^{\frac{1}{2}-\al} \int_{0}^{1}\|\dot{V}_{\be}(t)\|_{L^2_{x}}^{2}dt \\
& \les M\be^{-\al}.
\end{align*}
Thus, from Markov's inequality, 
\begin{align*}
\text{Leb}(\EE_{\dl}^{c}) & \leq \text{Leb}\bigg( \bigg\{ x \in [-\tfrac{1}{2},\tfrac{1}{2}]\,:\, \int_{0}^{1}\int_{\R}e^{-\be^{-\frac{1}{2}+\al}|x-y|}|\dot{V}_{\be}(t,y)|^2 dy dt >\dl \be^{-\frac{1}{2}} \bigg\} \bigg) \leq CM\dl^{-1}\be^{\frac{1}{2}-\al},
\end{align*}
which proves \eqref{Edl0}.

Now, by \eqref{Edl0}, H\"{o}lder's inequality and the restrictions to $D_{\be}$ and $E_{\be,M}$,
\begin{align*}
\big|\jb{Y_{\be}(1), V_{\be}(1)-W_{\be,\dl}(1)}_{L^2(\T)} \big| & \les \|Y_{\be}\|_{L^{4}}|\EE_{\dl}^c|^{\frac{1}{4}}( \|V_{\be}(1)\|_{L^2}+\|W_{\be,\dl}(1)\|_{L^2})  \\
& \les K_{\max}^{\frac 12} \be^{-\frac14}\min(1, C M\dl^{-1}\be^{\frac{1}{2}-\al})^{\frac 14}(M\be^{-\frac{1}{2}})^{\frac{1}{2}} \\
& \les K_{\max}^{\frac 12}M^{\frac 12}\be^{-\frac 12}\min(1, M^{\frac 14}\dl^{-\frac 14}\be^{\frac 18 - \frac{\al}{4}}),
\end{align*}
which proves \eqref{Wfact1}. Then, \eqref{Wfact2} follows from \eqref{Wfact1} and the triangle inequality. 

We move on to the last claim \eqref{Wfact3}. Note that for any $t\in [0,1]$, 
\begin{align*}
\{x: \dot{W}_{\be,\dl}(t,x)\neq 0\} \subseteq \bigg\{ x \, : \, \int_{0}^{t} \int_{B(x,\be^{\frac{1}{2}-\al})} |\dot{V}_{\be}(s,y)|^2 dy ds < 2e\dl \be^{-\frac{1}{2}}\bigg\},
\end{align*}
where we used \eqref{locale}. Given $x\in \R$, we have 
\begin{align*}
\int_{0}^{1} |\dot{W}_{\be,\dl}(s,x)|^{2} ds \leq \int_{0}^{1} \ind\{(s,x)\,: F(s,x)<2\dl\be^{-\frac12}\} |\dot{V}_{\be}(s,x)|^2ds.
\end{align*}
Given fixed $x_0\in \R$, we integrate over the interval $B(x_0,\be^{\frac{1}{2}-\al})$ and use that the weight $e^{-\kk|x|}$, $\kk>0$, satisfies
\begin{align}
e^{-\kk |x-y|}\leq e^{-\kk|x-z|}e^{\kk|y-z|} \label{exp1}
\end{align}
for all $x,y,z\in \R$, so that if $|x_0-x|<\be^{\frac{1}{2}-\al}$, we have 
\begin{align}
e^{-\be^{-\frac{1}{2}+\al}|x_0-y|}\leq  e^{1-\be^{-\frac{1}{2}+\al}|x-y|}. \label{exp2}
\end{align}
Thus, we obtain 
\begin{align*}
&\int_{B(x_0,\be^{\frac{1}{2}-\al})}\int_{0}^{1} |\dot{W}_{\be,\dl}(s,x)|^{2} dsdx\\
 & \leq \int_{B(x_0,\be^{\frac{1}{2}-\al})}\int_{0}^{1} \ind\{(s,x)\,: F(s,x)<2\dl\be^{-\frac12}\} |\dot{V}_{\be}(s,x)|^2 dsdx \\
& = \int_{0}^{1}\int_{B(x_0,\be^{\frac{1}{2}-\al})}\ind\{(s,x)\,: F(s,x)<2\dl\be^{-\frac12}\} |\dot{V}_{\be}(s,x)|^2 dxds \\
& \leq \int_{0}^{1}\int_{B(x_0,\be^{\frac{1}{2}-\al})}\ind\{s\,: F(s,x_0)<2e\dl\be^{-\frac12}\} |\dot{V}_{\be}(s,x)|^2 dxds \\
& = \int_{0}^{1} \ind\{s\,: F(s,x_0)<2e\dl\be^{-\frac12}\} \bigg( \int_{B(x_0,\be^{\frac{1}{2}-\al})}|\dot{V}_{\be}(s,x)|^2 dx \bigg) ds \\
& \leq \int_{0}^{1} \ind\bigg\{ t: \int_{0}^{t}\|\dot{V}_{\be}(s)\|_{L^2(B(x_0,\be^{\frac12 -\al}))}^{2} ds<2e^2 \dl\be^{-\frac{1}{2}}  \bigg\} \|\dot{V}_{\be}(t)\|_{L^2(B(x_0,\be^{\frac12 -\al}))}^{2}dt.
\end{align*}
As we are on the event $E_{\be,M}$ and the map
\begin{align*}
t\mapsto \int_{0}^{t}\|\dot{V}_{\be}(s)\|_{L^2(B(x_0,\be^{\frac12 -\al}))}^{2}ds
\end{align*}
is continuous on $[0,1]$ with value zero at $t=0$, we may define
\begin{align}
T(x_0)=\sup \bigg\{ t\in [0,1]: \int_{0}^{t}\|\dot{V}_{\be}(s)\|_{L^2(B(x_0,\be^{\frac12 -\al}))}^{2}ds<2e^2 \dl\be^{-\frac{1}{2}}  \bigg\}, \label{Tx}
\end{align}
with $T(x_0)>0$.
Continuing, we have 
\begin{align*}
&  \int_{0}^{1} \ind\bigg\{ t: \int_{0}^{t}\|\dot{V}_{\be}(s)\|_{L^2(B(x_0,\be^{\frac12 -\al}))}^{2} ds<2e^2 \dl\be^{-\frac{1}{2}}  \bigg\} \|\dot{V}_{\be}(t)\|_{L^2(B(x_0,\be^{\frac12 -\al}))}^{2}dt \\
 & = \int_{0}^{T(x_0)}\|\dot{V}_{\be}(t)\|_{L^2(B(x_0,\be^{\frac12 -\al}))}^{2}dt \\
 & \leq 2e^2 \dl\be^{-\frac{1}{2}},
\end{align*}

which completes the proof of \eqref{Wfact3}. Note that, by the definition of $\dot{W}_{\be,\dl}$ and Cauchy--Schwarz, \eqref{Wfact3} implies \eqref{Wfact31}.

It remains to prove \eqref{Edl}, namely: 
\begin{align}
\text{Leb}(\EE_{\dl}^{c} +B(0,\be^{\frac 12-\al})) \leq \min(1, C M\dl^{-1}\be^{\frac{1}{2}-\al}). \label{Edl2}
\end{align}
It follows from \eqref{exp1} and \eqref{exp2} that 
\begin{align*}
\EE_{\dl}^{c} +B(0,\be^{\frac 12-\al}) \subseteq \bigg\{ x \in [-\tfrac{1}{2},\tfrac{1}{2}]\,:\, \int_{0}^{1}\int_{\R}e^{-\be^{-\frac{1}{2}+\al}|x-y|}|\dot{V}_{\be}(t,y)|^2 dy dt >e^{-1} \dl \be^{-\frac{1}{2}} \bigg\}.
\end{align*}
We then obtain \eqref{Edl2} by using Markov's inequality as in the proof of \eqref{Edl0}. 
\end{proof}

Define 
\begin{align}
U_{\be,\dl}(t,x) = V_{\be}(t,x)-W_{\be, \dl^{1/2}}(t,x). \label{U}
\end{align}
We point out that $U_{\be,\dl}$ defined above in \eqref{U} is with respect to $W_{\be,\dl^{1/2}}$ and not $W_{\be,\dl}$ as would seem natural. This choice ensures the crucial orthogonality property \eqref{Uorthog}, which is a consequence of the fact that, for $a<1$ and $\dl$ sufficiently small, the functions $1-\chi(\dl^{-a}y)$ and $\chi(\dl^{-1}y)$ have disjoint supports in $[0,\infty)$. A power $a<1$ is also needed to ensure that the overlap in \eqref{Ufact3}  is $\ll \be^{-\frac 12}$.

\begin{lemma}[Properties of $U_{\be,\dl}$]\label{LEM:Uprops}
The following hold: 
\begin{align}
|\jb{Y_{\be}(1), U_{\be,\dl}(1)}_{L^2(\T)}| & \les K_{\max}^{\frac 12}M^{\frac 12}\be^{-\frac 12}\min(1, M^{\frac 14}\dl^{-\frac 18}\be^{\frac 18 - \frac{\al}{4}}), \label{Ufact1}\\
|\jb{U_{\be,\dl}(1), W_{\be,\dl}(1)}_{L^2(\T)}| & \les M\dl^{\frac{1}{4}}\be^{-\frac{1}{2}}. \label{Ufact3}
\end{align}
Moreover, there exists $\dl_0>0$ such that for all $0<\dl<\dl_0$, 
\begin{align}
\int_{0}^{1} \jb{\dot{U}_{\be,\dl}(t),\dot{W}_{\be,\dl}(t)}_{H^{1}_{\be}(\T)}dt = 0. \label{Uorthog}
\end{align}
Finally, 
\begin{align}
\be \|U_{\be,\dl}(1)-V_{\be}(1)\|_{L^4(\T)}^{4} \les M\dl^{\frac 12}\be^{-\frac{1}{2}}. \label{UL4}
\end{align}
\end{lemma}

\begin{proof}
By the definition of $U_{\be,\dl}$ and \eqref{Wfact1} we get \eqref{Ufact1}. 

We move on to \eqref{Ufact3}. By \eqref{Edl}, 
\begin{align}
|\EE^{c}_{\dl^{\frac{1}{2}}}+B(0,\be^{\frac{1}{2}-\al})|\leq 4CM\dl^{-\frac12}\be^{\frac12 -\al}. \label{Esumball}
\end{align}
We partition $\T\sim [-\frac12, \frac12]$ into disjoint intervals $\{I_{j}\}_{j=1}^{J}$ of width $\be^{\frac{1}{2}-\al}$, where $J\sim \be^{-\frac{1}{2}+\al}$. By \eqref{Esumball}, we have 
\begin{align}
|\{0\leq j\leq J \,: \, I_j \cap \EE^{c}_{\dl^{\frac{1}{2}}}\neq \emptyset\}| \les M\dl^{-\frac{1}{2}}. \label{jcount}
\end{align}
Hence, by \eqref{Wfact31} and \eqref{jcount},
\begin{align}
\begin{split}
\int_{\EE^{c}_{\dl^{\frac12}}}|W_{\be,\dl}(1)|^2 dx & = \sum_{j=0}^{J} \int_{I_{j}\cap \EE^{c}_{\dl^{\frac12}}}|W_{\be,\dl}(1)|^{2}dx \\
& \leq \sum_{j\in \{ k: \, I_k \cap \EE^{c}_{\dl^{\frac12}}\neq \emptyset\}}\int_{I_j}|W_{\be,\dl}(1)|^2 dx \\
& \leq CM\dl^{\frac12}\be^{-\frac12}.
\end{split} \label{WonEdl}
\end{align}
Then, by Cauchy--Schwarz, \eqref{WonEdl} and by virtue of being on the event $E_{\be,M}$, we get
\begin{align*}
|\jb{U_{\be,\dl}(1), W_{\be,\dl}(1)}_{L^2(\T)}| & \les \|U_{\be,\dl}(1)\|_{L^2} \|W_{\be,\dl}(1)\ind_{\EE^{c}_{\dl^{\frac12}}}\|_{L^2} \leq CM\dl^{\frac 14}\be^{-\frac12},
\end{align*}
which proves \eqref{Ufact3}.

We now consider \eqref{Uorthog}. Given $t\in [0,1]$, we have 
\begin{align}
\jb{\dot{U}_{\be,\dl}(t), \dot{W}_{\be,\dl}(t)}_{H^{1}_{\be}}& = \jb{(1-\chi_{\dl^{\frac{1}{2}},\be}(F(t,\cdot)))\dot{V}_{\be}(t), \chi_{\dl,\be}(F(t,\cdot)) \dot{V}_{\be}(t)}_{L^2} \label{orthog1} \\
&\hphantom{XX}+\be \jb{\dx[(1-\chi_{\dl^{\frac{1}{2}},\be}(F(t,\cdot)))\dot{V}_{\be}(t)], \dx[\chi_{\dl,\be}(F(t,\cdot)) \dot{V}_{\be}(t)]}_{L^2}. \label{orthog2}
\end{align}
By choosing $\dl<1$ small enough so that $\dl^{\frac{1}{2}}>2\dl$, \eqref{orthog1} is identically zero because of the identity 
\begin{align}
(1-\chi(\dl^{-\frac{1}{2}}y))\chi(\dl^{-1}y) =0 \quad \text{for all} \quad y>0. \label{orthogdisjoint}
\end{align}
By the product rule, we have 
\begin{align}
\eqref{orthog2}  =& \be\jb{ (\dx \dot{V}_{\be}(t))(1-\chi_{\dl^{\frac{1}{2}},\be}(F(t,\cdot))), \dx[ \chi_{\dl,\be}(F(t,\cdot))] \dot{V}_{\be}(t) }_{L^2} \label{orthog3} \\
&-\be\jb{ \dx[\chi_{\dl^{\frac{1}{2}},\be}(F(t,\cdot))] \dot{V}_{\be}(t), \dx[\chi_{\dl,\be}(F(t,\cdot))] \dot{V}_{\be}(t ) }_{L^2} \label{orthog4} \\
& + \be\jb{ \dx[\dot{V}_{\be}(t)](1-\chi_{\dl^{\frac{1}{2}},\be}(F(t,\cdot))), \chi_{\dl,\be}(F(t,\cdot))\dx[\dot{V}_{\be}(t)]    }_{L^2} \label{orthog5} \\
& - \be\jb{\dx[\chi_{\dl^{\frac{1}{2}},\be}(F(t,\cdot))]  \dot{V}_{\be}(t), \chi_{\dl,\be}(F(t,\cdot))\dx[\dot{V}_{\be}(t)] }_{L^2}. \label{orthog6}
\end{align}
Now \eqref{orthog5} vanishes precisely because of \eqref{orthogdisjoint} and the same for \eqref{orthog3} with a variant of \eqref{orthogdisjoint}. We also see that \eqref{orthog4} vanishes because of 
\begin{align}
\chi'(\dl^{-\frac 12}y)\chi'(\dl^{-1}y) = 0 \label{orthogdisjoint2}
\end{align}
for all $y\in \R$, and \eqref{orthog6} vanishes because \eqref{orthogdisjoint2} still holds if we replace $\chi'(\dl^{-1}y)$ by $\chi(\dl^{-1}y)$. This proves \eqref{Uorthog}.

Finally, we consider \eqref{UL4}. Since \eqref{U} implies $U_{\be,\dl}(1)-V_{\be}(1)=-W_{\be,\dl^{\frac{1}{2}}}(1)$, it suffices to show that $\be \|W_{\be,\dl}(1)\|_{L^4}^{4}\les M\dl\be^{-\frac12}$ for every $0<\dl<1$, and then to apply this bound with $\dl^{\frac 12}$ in place of $\dl$.
By partitioning $\T\sim [-\frac12, \frac12)$ into disjoint intervals $\{I_{j}\}_{j=1}^{J}$ of width $\be^{\frac{1}{2}-\al}$, where $J\sim \be^{-\frac{1}{2}+\al}$, and using the triangle inequality, we get 
\begin{align}
\be \|W_{\be,\dl}(1)\|_{L^4}^{4} &\les \be \sum_{j=1}^{J} \bigg\|W_{\be,\dl}(1)-\frac{1}{|I_j|}\int_{I_j}W_{\be,\dl}(1)dx\bigg\|_{L^4 (I_{j})}^{4} \label{WL41}\\
& \hphantom{XX}+ \be \sum_{j=1}^{J} \frac{1}{|I_j|^{3}}\bigg|  \int_{I_j}W_{\be,\dl}(1)dx\bigg|^{4}. \label{WL42}
\end{align}
We first control \eqref{WL42}. By Cauchy--Schwarz, \eqref{Wfact31}, \eqref{Wdef}, and \eqref{EbM}, we have
\begin{align*}
\eqref{WL42} & \les \be \sum_{j=1}^{J} \frac{1}{|I_j|}  \| W_{\be,\dl}(1)\|_{L^2(I_j)}^{4}   \\
& \les \dl \be^{\al} \sum_{j=1}^{J} \| W_{\be,\dl}(1)\|_{L^2(I_j)}^{2}  \\
&\les \dl \be^{\al} \| W_{\be,\dl}(1)\|_{L^{2}(\T)}^{2} \\
& \les  \dl \be^{\al} \|\dot{V}_{\be}\|_{L^{2}_{t}L^{2}_{x}}^{2}  \les  M\dl \be^{-\frac 12 +\al}.
\end{align*}
For \eqref{WL41}, we apply \eqref{GNSI} on each interval $I_j$:
\begin{align}
\eqref{WL41} &\les  \be \sum_{j=1}^{J} \|\dx W_{\be,\dl}(1)\|_{L^2(I_j)} \bigg\|W_{\be,\dl}(1)-\frac{1}{|I_j|}\int_{I_j}W_{\be,\dl}(1)dx\bigg\|_{L^2(I_j)}^{3}  \notag \\
& \les \be \sum_{j=1}^{J}  \|\dx W_{\be,\dl}(1)\|_{L^2(I_j)} \|W_{\be,\dl}(1)\|_{L^2(I_j)}^{3}. \label{WL43}
\end{align}
By Minkowski's integral inequality and \eqref{dxW}, we have 
\begin{align*}
\|\dx W_{\be,\dl}(1)\|_{L^2(I_j)} \leq \int_{0}^{1} \|w_{1}(t)\|_{L^2(I_j)}dt+ \int_{0}^{1} \|w_{2}(t)\|_{L^2(I_j)} dt,
\end{align*}
where 
\begin{align*}
w_{1}(t,x)& : = \chi_{\dl,\be}(F(t,x))\dx \dot{V}_{\be}(t,x), \\
w_{2}(t,x)&: = \dl^{-1}\be^{\frac 12}(\dx F)(t,x) \chi'_{\dl,\be}(F(t,x))\dot{V}_{\be}(t,x).
\end{align*}
We first consider the contribution to \eqref{WL43} coming from $w_1$, which is bounded by 
\begin{align*}
 \dl \be^{\frac{1}{2}} \sum_{j=1}^{J} \| \dx \dot{V}_{\be}\|_{L^2_{t}L^2_{x}(I_j)} \|W_{\be,\dl}(1)\|_{L^2(I_j)}  
& \les \dl \be^{\frac{1}{2}}\| \dx \dot{V}_{\be}\|_{L^2_{t,x}}\|W_{\be,\dl}(1)\|_{L^2_{x}} \\
&\les M^{\frac{1}{2}}\dl\be^{\frac 14}\| \dx \dot{V}_{\be}\|_{L^2_{t,x}} \\
& \les M^{\frac{1}{2}}\dl\be^{-\frac 14}\|  \dot{V}_{\be}\|_{L^2_{t}H^{1}_{\be}} \\
 & \les M\dl\be^{-\frac{1}{2}}.
\end{align*}
Now we consider the contribution to \eqref{WL43} from $w_2$. 
By the proof of \eqref{dxWdot1} (applied on each interval $I_j$, of length $\kk^{-1}=\be^{\frac12-\al}$), we have
\begin{align*}
\int_{I_j} |w_{2}(t,x)|^{2} dx \les \be^{-1+2\al} \|\dot{V}_{\be}(t)\|_{L^2(I_j)}^{2},
\end{align*}
and hence by \eqref{Wfact31}, Minkowski's inequality, and the restriction to $E_{\be ,M}$, the contribution to \eqref{WL43} coming from $w_2$ is bounded by
\begin{align*}
		\beta \sum_{j=1}^J \norm{W_{\beta,\delta}(1)}_{L^2(I_j)}^3 \left( \int_0^1 \norm{w_2(t)}_{L^2(I_j)} \, dt \right)
		&\lesssim
		\delta \beta^{1/2} \sum_{j=1}^J \norm{W_{\beta,\delta}(1)}_{L^2(I_j)} \left( \int_0^1 \norm{w_2(t)}_{L^2(I_j)} \, dt \right)
		\\
		&\les
		\delta \beta^{1/2} \norm{W_{\beta,\delta}(1)}_{L^2(\mathbb{T})} \left( \sum_{j=1}^J \left( \int_0^1 \norm{w_2(t)}_{L^2(I_j)} \, dt \right)^2 \right)^{1/2}
		\\
		&\les
		\delta \beta^{1/2} \norm{W_{\beta,\delta}(1)}_{L^2(\mathbb{T})} \left( \sum_{j=1}^J \int_0^1 \norm{w_2(t)}_{L^2(I_j)}^2 \, dt  \right)^{1/2}
		\\
		&\lesssim \delta \beta^{1/2} \norm{W_{\beta,\delta}(1)}_{L^2(\mathbb{T})} \left( \sum_{j=1}^J \int_0^1 \beta^{-1+2\alpha}\norm{\dot{V}_{\beta}(t)}_{L^2(I_j)}^2 \, dt  \right)^{1/2}
		\\
		&\les \delta \beta^{\alpha} \norm{W_{\beta,\delta}(1)}_{L^2(\mathbb{T})} \lVert\dot{V}_{\beta}\rVert_{L^2_tL^2_x}
		\\
		 &\les
		  \delta \beta^{\alpha} \lVert\dot{V}_{\beta}\rVert_{L^2_tL^2_x}^2
		  \\
		 &\les \delta M \beta^{-1/2 + \alpha}.
	\end{align*}
This completes the proof of \eqref{UL4}.
\end{proof}

\begin{proof}[Proof of Proposition~\ref{PROP:part3}]
Fix $0<\dl<\dl_0$, where $\dl_0$ arises from Lemma~\ref{LEM:Uprops}, and $M\geq M_0$, where $M_0$ comes from Lemma~\ref{LEM:part3F}.
We begin by writing 
\begin{align}
\begin{split}
I(Y_{\be},V_{\be})  =& \bigg[ \s\be \big\{  \|V_{\be}(1)\|_{L^{4}}^{4} -  \|U_{\be,\dl}(1)\|_{L^{4}}^{4} \big\}  \\
 &\,\,\,\,+\s \be \|U_{\be,\dl}(1)\|_{L^{4}}^{4}   \bigg]\ind_{\{ \int_{\T}|Y_{\be}+V_{\be}|^2 dx \leq K\be^{-\frac 12} \}} -\tfrac{1-\frac{\eps}{2}}{2} \|\dot{V}_{\be}\|_{L^{2}_{t}H^{1}_{\be}}^{2}.
  \end{split}  \label{Idiff1}
\end{align}
We consider each of these three terms separately.

Now, by Sobolev embedding, interpolation, \eqref{L2control}, \eqref{Vbebd1}, and the restriction to $E_{\be,M}$, we have 
\begin{align}
\be \|V_{\be}(1)\|_{L^4}^{4}  & 
 \les \be^{\frac 12} \|V_{\be}(1)\|_{L^2}^{3} \|V_{\be}(1)\|_{H^{1}_{\be}} 
 \les \be^{-\frac 14} K_{\max}^{\frac 32} \|\dot{V}_{\be}\|_{L^{2}_{t} H^{1}_{\be}}  
 \les \be^{-\frac{1}{2}}K_{\max}^{\frac 32} M^{\frac 12}. \label{VL4bd}
\end{align}
On the event $\{ \int_{\T}|Y_{\be}+V_{\be}|^2 dx \leq K\be^{-\frac 12} \}$, \eqref{UL4}, Young's inequality and \eqref{VL4bd} imply
\begin{align}
&\s \be ( \|V_{\be}(1)\|_{L^4}^{4} - \| U_{\be,\dl}(1)\|_{L^{4}}^{4}) \notag  \\
& \leq \s \be \big( \|V_{\be}(1)\|_{L^4}^{4} - \| U_{\be,\dl}(1)-V_{\be}(1)+V_{\be}(1)\|_{L^{4}}^{4}\big)\notag  \\
& \leq -2\s \be\int_{\T}  \Re( (U_{\be,\dl}(1)-V_{\be}(1)) \cj{V_{\be}(1)}) | V_{\be}(1)|^2 dx  \notag \\
& \hphantom{XX} - 2\s \be\int_{\T}  \Re( (U_{\be,\dl}(1)-V_{\be}(1)) \cj{V_{\be}(1)}) | U_{\be,\dl}(1)-V_{\be}(1)+V_{\be}(1)|^2  dx   \notag \\
& \leq C\s\be(\eta^{-3}+\wt{\eta}^{-\frac{1}{3}})\|U_{\be,\dl}(1)-V_{\be}(1)\|_{L^4}^{4} + C\s\be(\eta+\wt{\eta})\|V_{\be}(1)\|_{L^4}^{4} \notag \\
& \leq C\s(\eta^{-3}+\wt{\eta}^{-\frac{1}{3}}) M\dl^{\frac12}\be^{-\frac12} +  C \s(\eta+\wt{\eta})K_{\max}^{\frac 32} M^{\frac 12}\be^{-\frac 12} \notag  \\
& \leq C\s M^{\frac{5}{8}}  K_{\max}^{\frac{3}{8}}  \dl^{\frac{1}{8}} \max(K_{\max}^3, M\dl)^{\frac{1}{4}}\be^{-\frac{1}{2}},  \label{L4diffs}
\end{align}

where in the last inequality we chose $\eta,\wt{\eta}>0$ so that both terms are equal.

On the event $\{\int_{\T}|Y_{\be}+V_{\be}|^2 dx  \leq K\be^{-\frac 12}\}$, we have 
\begin{align}
\begin{split}
K\be^{-\frac{1}{2}} &\geq \|Y_{\be}(1)+U_{\be,\dl}(1)+(W_{\be, \dl^{\frac 12}}(1)-W_{\be,\dl}(1))+W_{\be, \dl}(1)\|_{L^2}^{2} \\
& = \|Y_{\be}(1)+W_{\be,\dl}(1)\|_{L^2}^{2} +\| U_{\be,\dl}(1)\|_{L^2}^{2} + 2\big\{ \jb{Y_{\be}(1),U_{\be,\dl}(1)}_{L^2}+ \jb{U_{\be,\dl}(1),W_{\be,\dl}(1)}_{L^2}\big\} \\
& \hphantom{XXX} + 2\jb{Y_{\be}(1)+V_{\be}(1), W_{\be,\dl^{\frac12}}(1)-W_{\be,\dl}(1)}_{L^2} - \|W_{\be,\dl^{\frac12}}(1) -W_{\be,\dl}(1)\|_{L^2}^{2}.
\end{split} \label{massdecomp}
\end{align}
By rearranging for $\|U_{\be,\dl}(1)\|^2_{L^2}$ and using \eqref{Ufact1}, \eqref{Ufact3}, and the restriction to the event $\{\int_{\T}|Y_{\be}+V_{\be}|^2 dx  \leq K\be^{-\frac 12}\}$, we see that 
\begin{align}
\begin{split}
\|U_{\be,\dl}(1)\|_{L^2}^{2} &\leq \cj{L}:= K\be^{-\frac 12} -\|Y_{\be}(1)+W_{\be,\dl}(1)\|_{L^2}^{2} + C\be^{-\frac 12} [K_{\max}^{\frac{1}{2}}M^{\frac 12}\min(1, M^{\frac 14}\dl^{-\frac 18}\be^{\frac{1}{8}-\frac{\al}{4}})+M\dl^{\frac 14}] \\
& \hphantom{XX} + 2K_{\max}^{\frac 12}\be^{-\frac 14} \|W_{\be,\dl^{\frac12}}(1)-W_{\be,\dl}(1)\|_{L^2} + \|W_{\be,\dl^{\frac12}}(1)-W_{\be,\dl}(1)\|_{L^2}^{2}.
\end{split} \label{UL2bd}
\end{align}
Let $$[U_{\be,\dl}(1)]:=\int_{\T} U_{\be,\dl}(1)dx.$$
Then, 
\begin{align*}
\|U_{\be,\dl}(1)-[U_{\be,\dl}(1)]\|_{L^{2}}^{2}  = \|U_{\be,\dl}(1)\|_{L^{2}}^{2} -|[ U_{\be,\dl}(1)]|^2 \leq \cj{L}.
\end{align*}
By Cauchy--Schwarz, \eqref{Edl} and the restriction to $E_{\be,M}$, we have
\begin{align}
|[U_{\be,\dl}(1)]| \les |\EE_{\dl^{\frac{1}{2}}}^{c}|^{\frac{1}{2}}\| U_{\be,\dl}(1)\|_{L^2} \les M^{\frac{1}{2}}\be^{-\frac 14}\min(1,M^{\frac 12}\dl^{-\frac 14}\be^{\frac 14 -\frac{\al}{2}}). \label{Umean}
\end{align}
Therefore, 
\begin{align}
\begin{split}
&\s\be \| U_{\be,\dl}(1)\|_{L^{4}}^{4}  \ind_{\{ \int_{\T}|Y_{\be}+V_{\be}|^2 dx \leq K\be^{-\frac 12} \}} \\
&\leq  (1+\eps_1)  \s\be\|U_{\be,\dl}(1) - [U_{\be,\dl}(1)]\|_{L^4}^{4}  \ind_{\{\|U_{\be,\dl}(1)-[U_{\be,\dl}(1)]\|_{L^{2}}^{2}   \leq \cj{L}\}} +C\eps_1^{-3}\s \be |[U_{\be,\dl}(1)]|^{4}    \\
& \leq (1+\eps_1)  \s\be\|U_{\be,\dl}(1) - [U_{\be,\dl}(1)]\|_{L^4}^{4}\ind_{\{\|U_{\be,\dl}(1)-[U_{\be,\dl}(1)]\|_{L^{2}}^{2}   \leq \cj{L}\}} +C\eps_{1}^{-3}\s M^2 \min(1,M^2 \dl^{-1} \be^{1-2\al})
\end{split} \label{UL42}
\end{align}
for any $0<\eps_1\leq1$.

Combining \eqref{Idiff1}, \eqref{L4diffs}, and \eqref{UL42}, we have shown that
\begin{align}
\begin{split}
I(Y_{\be},V_{\be}) &\leq (1+\eps_1)  \s\be\|U_{\be,\dl}(1) - [U_{\be,\dl}(1)]\|_{L^4}^{4}\ind_{\{\|U_{\be,\dl}(1)-[U_{\be,\dl}(1)]\|_{L^{2}}^{2}   \leq \cj{L}\}}  - \tfrac{1 - \frac{\eps}{2}}{2} \|\dot{V}_{\be}\|_{L^{2}_{t}H^{1}_{\be}}^{2} \\
&\hphantom{X}+ C\s M^{\frac{5}{8}}  K_{\max}^{\frac{3}{8}}  \dl^{\frac{1}{8}} \max(K_{\max}^3, M\dl)^{\frac{1}{4}}\be^{-\frac{1}{2}}+C\eps_{1}^{-3}\s M^2 \min(1,M^2 \dl^{-1} \be^{1-2\al}).
\end{split} \label{IL4ests}
\end{align}

We now focus on the term $\|\dot{V}_{\be}\|_{L^{2}_{t}H^{1}_{\be}}^{2}$, which we write as 
\begin{align}
\begin{split}
- \tfrac{1 - \frac{\eps}{2}}{2} \|\dot{V}_{\be}\|_{L^{2}_{t}H^{1}_{\be}}^{2} &= -\tfrac{1-\eps}{2}\|\dot{V}_{\be}\|_{L^{2}_{t}H^{1}_{\be}}^{2} - \tfrac{\eps}{4} \|\dot{V}_{\be}\|_{L^{2}_{t}H^{1}_{\be}}^{2} \\
 & = -\tfrac{1-\eps}{2} \big\{  \|\dot{V}_{\be}\|_{L^{2}_{t}H^{1}_{\be}}^{2} -\|\dot{U}_{\be,\dl}\|_{L^{2}_{t}H^{1}_{\be}}^{2} -\|\dot{W}_{\be,\dl}\|_{L^{2}_{t}H^{1}_{\be}}^{2} \big\} \\
 & \hphantom{sX}  -\tfrac{1-\eps}{2}\|\dot{U}_{\be,\dl}\|_{L^{2}_{t}H^{1}_{\be}}^{2}-\tfrac{1-\eps}{2}\|\dot{W}_{\be,\dl}\|_{L^{2}_{t}H^{1}_{\be}}^{2} - \tfrac{\eps}{4} \|\dot{V}_{\be}\|_{L^{2}_{t}H^{1}_{\be}}^{2}. 
 \end{split} \label{VL2H1}
\end{align}
First, by \eqref{Vbebd1},
\begin{align}
-\tfrac{1-\eps}{2}\|\dot{U}_{\be,\dl}\|_{L^{2}_{t}H^{1}_{\be}}^{2} &\leq -\tfrac{1-\eps}{2}\|U_{\be,\dl}(1)\|_{H^{1}_{\be}}^{2} \notag\\
& = -\tfrac{1-\eps}{2}\|U_{\be,\dl}(1) - [ U_{\be,\dl}(1)]\|_{H^{1}_{\be}}^{2} - \tfrac{1-\eps}{2}|[ U_{\be,\dl}(1)]|^2  \notag\\ 
& \leq -\tfrac{1-\eps}{2}\|U_{\be,\dl}(1) - [ U_{\be,\dl}(1)]\|_{H^{1}_{\be}}^{2}. \label{UL2H1bd}
\end{align}

Next, using the orthogonality \eqref{Uorthog}, we have 
\begin{align}
&\int_{0}^{1} \|\dot{V}_{\be}(t)\|_{H^1_{\be}}^{2} dt - \int_{0}^{1} \|\dot{U}_{\be,\dl}(t)\|_{H^1_{\be}}^{2} dt -\int_{0}^{1} \|\dot{W}_{\be,\dl}(t)\|_{H^1_{\be}}^{2} dt  \notag \\
& =  \int_{0}^{1} \|\dot{V}_{\be}(t)\|_{H^1_{\be}}^{2} dt - \int_{0}^{1} \|\dot{U}_{\be,\dl}(t)+\dot{W}_{\be,\dl}(t)\|_{H^{1}_{\be}}^{2}dt  \notag\\
& = -2\int_0^1 \jb{ \dot{V}_{\be}(t) , \dot{W}_{\be,\dl}(t)-\dot{W}_{\be,\dl^{\frac 12}}(t)   }_{H^{1}_{\be}}dt - \|\dot{W}_{\be,\dl}-\dot{W}_{\be,\dl^{\frac 12}}\|_{L^2_{t} H^{1}_{\be}}^{2}. \label{L2H1beterms}
\end{align}
We further compute the first term in \eqref{L2H1beterms}, with 
\begin{align}
&\int_0^1 \jb{ \dot{V}_{\be}(t) , \dot{W}_{\be,\dl}(t)-\dot{W}_{\be,\dl^{\frac 12}}(t)   }_{H^{1}_{\be}}dt \notag\\
& = \int_0^1 \jb{ \dot{V}_{\be}(t) , (\chi_{\dl,\be}\circ F - \chi_{\dl^{\frac{1}{2}},\be}\circ F)\dot{V}_{\be}(t)    }_{L^2}dt \notag \\
&  \hphantom{XX} +\be \int_0^1 \jb{\dx  \dot{V}_{\be}(t) , (\chi_{\dl,\be}\circ F - \chi_{\dl^{\frac{1}{2}},\be}\circ F)\dx \dot{V}_{\be}(t)    }_{L^2}dt \notag\\
& \hphantom{XX} +\be^{\frac{3}{2}} \int_0^1 \jb{  \dx \dot{V}_{\be}(t) ,  (\dx F)(\dl^{-1} \chi'_{\dl,\be}\circ F - \dl^{-\frac{1}{2}}\chi'_{\dl^{\frac{1}{2}},\be}\circ F) \dot{V}_{\be}(t)    }_{L^2}dt \notag\\
& \leq \be^{\frac{3}{2}} \int_0^1 \jb{  \dx \dot{V}_{\be}(t) ,  (\dx F)(\dl^{-1} \chi'_{\dl,\be}\circ F - \dl^{-\frac{1}{2}}\chi'_{\dl^{\frac{1}{2}},\be}\circ F) \dot{V}_{\be}(t)    }_{L^2}dt, \label{crosstermL2H1}
\end{align}
where the inequality follows from the fact that 
\begin{align*}
\chi(\dl^{-1}y) - \chi(\dl^{-\frac{1}{2}}y) \leq 0 \quad \text{for all} \quad y\geq 0.
\end{align*}
By Cauchy--Schwarz, the restriction to the event $E_{\be,M}$, and \eqref{dxWdot1},
\begin{align*}
\eqref{crosstermL2H1}& \les \be \int_{0}^{1} \|\dot{V}_{\be}(t)\|_{H^{1}_{\be}} \Big(  \dl^{-1}\| (\dx F)\chi'_{\dl,\be}(F(t,\cdot))\dot{V}_{\be}(t)\|_{L^2}  + \dl^{-\frac{1}{2}}\| (\dx F)\chi'_{\dl^{\frac12},\be}(F(t,\cdot))\dot{V}_{\be}(t)\|_{L^2} \Big) dt  \\
& \les M^{\frac{1}{2}}\be^{\frac34} \sum_{\eta\in  \{ \dl, \dl^{\frac 12}\}} \eta^{-1} \bigg( \int_{0}^{1} \|(\dx F)\chi'_{\eta,\be}(F(t,\cdot))\dot{V}_{\be}(t)\|_{L^2}^{2}dt \bigg)^{\frac 12} \\
& \les M^{\frac{1}{2}}\be^{\frac34} \sum_{\eta\in  \{ \dl, \dl^{\frac 12}\}} \eta^{-1}  \bigg( \int_{0}^{1} \sum_{j=1}^{J}  \|(\dx F)\chi'_{\eta,\be}(F(t,\cdot))\dot{V}_{\be}(t)\|_{L^2(I_j)}^{2}dt\bigg)^{\frac 12} \\
& \les M^{\frac{1}{2}}\be^{-\frac 14 +\al} \sum_{\eta\in  \{ \dl, \dl^{\frac 12}\}}  \bigg( \int_{0}^{1}  \|\dot{V}_{\be}(t)\|_{L^2}^{2} dt \bigg)^{\frac 12} \\
& \les M \be^{-\frac 12+\al}.
\end{align*}
Therefore,
\begin{align}
-\tfrac{1-\eps}{2} \big\{  \|\dot{V}_{\be}\|_{L^{2}_{t}H^{1}_{\be}}^{2} -\|\dot{U}_{\be,\dl}\|_{L^{2}_{t}H^{1}_{\be}}^{2} -\|\dot{W}_{\be,\dl}\|_{L^{2}_{t}H^{1}_{\be}}^{2} \big\}  \leq  CM\be^{-\frac 12 + \al} +\tfrac{1}{2} \| \dot{W}_{\be,\dl}-\dot{W}_{\be,\dl^{\frac 12}}\|_{L^2_{t}H^{1}_{\be}}^2. \label{diffL2H1bd}
\end{align}
Combining \eqref{IL4ests}, \eqref{VL2H1}, \eqref{UL2H1bd}, \eqref{diffL2H1bd}, with \eqref{AA02},
we find
\begin{align}
\begin{split}
I(Y_{\be},V_{\be}) &\leq  A_{\g}(\cj{L}, \be, (1+\eps_1)\s)_{+}  - \tfrac{1 - \eps}{2} \|\dot{W}_{\be,\dl}\|_{L^{2}_{t}H^{1}_{\be}}^{2} \\
&\hphantom{XX}+ C  \be^{-\frac{1}{2}} \big[ M\be^{\al}+ \s  M^{\frac{5}{8}}  K_{\max}^{\frac{3}{8}}  \dl^{\frac{1}{8}} \max(K_{\max}^3, M\dl)^{\frac{1}{4}}\big] -\tfrac{\eps}{4} \|\dot{V}_{\be}\|_{L^{2}_{t}H^{1}_{\be}}^{2}\\
&\hphantom{XX} +\tfrac{1}{2} \| \dot{W}_{\be,\dl}-\dot{W}_{\be,\dl^{\frac 12}}\|_{L^2_{t}H^{1}_{\be}}^2 +C\eps_{1}^{-3}\s M^2 \min(1,M^2 \dl^{-1} \be^{1-2\al}),
\end{split} \label{IbdL2H1}
\end{align}
where $\g:=\frac{1}{2}(1-\eps)$. By \eqref{WbyV} and the restriction to $E_{\be,M}$, we have
\begin{align}
\|\dot{W}_{\be,\dl}-\dot{W}_{\be,\dl^{\frac 12}}\|_{L^2_{t} H^{1}_{\be}}^{2} \leq C M\be^{-\frac 12}, \label{Wtildebd}
\end{align}
uniformly in $0<\dl<1$.
Thus, from \eqref{ALip}, \eqref{UL2bd} and \eqref{Wtildebd},
\begin{align*}
I(Y_{\be},V_{\be}) &\leq  A_{\g}(K\be^{-\frac 12} -\| Y_{\be}(1) + W_{\be,\dl}(1)\|_{L^2}^{2}, \be, (1+\eps_1)\s)_{+} - \tfrac{1 - \eps}{2} \|\dot{W}_{\be,\dl}\|_{L^{2}_{t}H^{1}_{\be}}^{2} \\
&\hphantom{XX}+C\s^2A_0 (K_{\max}^2+M^2)\be^{-\frac12}[ M\dl^{\frac 14}+K_{\max}\eps_2+(K_{\max}M)^{\frac 12}\min(1, M^{\frac 14}\dl^{-\frac 18}\be^{\frac 18  -\frac{\al}{4}})] \\
&\hphantom{XX}+ C  \be^{-\frac{1}{2}} \big[ M\be^{\al}+ \s M^{\frac{5}{8}}  K_{\max}^{\frac{3}{8}}  \dl^{\frac{1}{8}} \max(K_{\max}^3, M\dl)^{\frac{1}{4}}\big] -\tfrac{\eps}{4} \|\dot{V}_{\be}\|_{L^{2}_{t}H^{1}_{\be}}^{2}\\
&\hphantom{XX}+C \s^2A_0 \eps_{2}^{-1}(K_{\max}^2+M^2)\|\dot{W}_{\be,\dl}-\dot{W}_{\be,\dl^{\frac 12}}\|_{L^2_{t} H^{1}_{\be}}^{2}\\
&\hphantom{XX}+C\eps_{1}^{-3}\s M^2 \min(1,M^2 \dl^{-1} \be^{1-2\al}),
\end{align*}
for any $0<\eps_2\leq \s^2A_0$, where we also absorbed the term $\frac12\| \dot{W}_{\be,\dl}-\dot{W}_{\be,\dl^{\frac 12}}\|_{L^2_{t}H^{1}_{\be}}^2$ from \eqref{IbdL2H1} into the term with $\eps_2^{-1}$.  Notice that all terms of size $\be^{-\frac 12}$ have a corresponding small constant so that they can be controlled by the negative term $-\tfrac{\eps}{8} \|\dot{V}_{\be}\|_{L^{2}_{t}H^{1}_{\be}}^{2}$ in view of \eqref{EbM}. 
By Young's inequality, 
\begin{align*}
C\s^2 A_0 (K_{\max}^2+M^2)(K_{\max}M)^{\frac 12}\be^{-\frac12}&\min(1, M^{\frac 14}\dl^{-\frac 18}\be^{\frac 18  -\frac{\al}{4}})  \\  
& \leq C\s^2A_0 (K_{\max}^3+M^3)M^{\frac 14}\dl^{-\frac 18} \be^{-\frac{1}{2} + \frac 18  -\frac{\al}{4}} \\
& \leq \eps_3 C(\s,A_0,K,M)\dl^{-\frac{1}{7+2\al}} \be^{-\frac{1}{2}}+ \eps_{3}^{-\frac{7+2\al}{1-2\al}}\be^{\frac 12}.
\end{align*}
Recalling the lower bound in the event $E_{\be,M}$ in \eqref{EbM}, we see that by choosing $0< \dl_{\ast}(K,M,\eps,A_0,\s)=\dl_{\ast}\leq \dl_0$, $\eps_2=\eps_2(K,M,\eps,A_0, \s)>0$, $\eps_3=\eps_3(\dl,K,M,\eps,A_0,\s)>0$, and Young's inequality, we can absorb some of the error terms obtaining
\begin{align*}
\begin{split}
I(Y_{\be},V_{\be}) &\leq  A_{\g}(K\be^{-\frac 12} -\| Y_{\be}(1) + W_{\be,\dl}(1)\|_{L^2}^{2}, \be, (1+\eps_1)\s)_{+} - \tfrac{1 - \eps}{2} \|\dot{W}_{\be,\dl}\|_{L^{2}_{t}H^{1}_{\be}}^{2} \\
&\hphantom{X}  -\tfrac{\eps}{8} \|\dot{V}_{\be}\|_{L^{2}_{t}H^{1}_{\be}}^{2} +C\s^2  A_0\eps_{2}^{-1}(K_{\max}^2+M^2)\|\dot{W}_{\be,\dl}-\dot{W}_{\be,\dl^{\frac 12}}\|_{L^2_{t} H^{1}_{\be}}^{2}\\
&\hphantom{X}+C\eps_{1}^{-3}\s M^2 \min(1,M^2 \dl^{-1} \be^{1-2\al})+[\eps_{3}^{-\frac{7+2\al}{1-2\al}}+\eps_4^{-\frac{1-\al}{\al}}]\be^{\frac 12}
\end{split}
\end{align*}
where we also used Young's inequality in the form $CM\be^{\al-\frac12}\leq \frac{\eps}{16M}\be^{-\frac12}+\eps_4^{-\frac{1-\al}{\al}}\be^{\frac12}$, with $\eps_4= \eps_4(M,\eps):=\frac{\eps}{16M}(CM)^{-\frac{1}{1-\al}}>0$, i.e., $\eps_4$ depends only on $M$ and $\eps$ (and $\al$). 
This completes the proof of the proposition.
\end{proof}

\begin{proposition}\label{PROP:Upper}
Let $\al=\frac 14$ and define 
\begin{align}
q(\eps,\be)  = \tfrac{1+\eps+C\eps^{-1}\be^{\frac 12}}{1-2\eps}. \label{qdef}
\end{align}
Let $0<\eps,\eps_1\ll 1$, let $M\geq M_0$, where $M_0=M_0(K,\s,\eps)\gg 1$ is given in \eqref{M0} below, and let $\dl_{\ast}$, $\eps_2$, and $\eps_4$ be as in Proposition~\ref{PROP:part3} for this $M$. Then, there exist $N=N(K,\s,\eps, \eps_2,M)\geq 1$ and $\be_0(\s,K)>0$, with $\eps_3:=\min_{1\leq k\leq N}\eps_3(\dl_{\ast}^{4^{k}},K,M,\eps,A_0,\s)$, where $\eps_3(\dl,K,M,\eps,A_0,\s)$ is as in Proposition~\ref{PROP:part3}, such that, for all $0<\be<\be_0(\s,K)$, we have
\begin{align}
\begin{split}
\log \wt{Z}_{\be,\s,K} \leq &\,  \frac{1}{q(\eps,\be)} \log \E_{\mu_{\be}}\bigg[ \exp\bigg(  q(\eps,\be)A_{\frac{1-\eps}{2}}(K\be^{-\frac 12}-\|u\|_{L^2}^{2}, \be, (1+\eps_1)\s)_{+}\bigg)\bigg] 
\\
&\hphantom{XXX}+ C(K,\s,\eps, \eps_2,M)  +C\eps_{1}^{-3}\s M^4 \dl_{\ast}^{-4^{N}} \be^{\frac 12}+[\eps_{3}^{-15}+\eps_4^{-3}]\be^{\frac 12}.
\end{split} \label{Zupperbd}
\end{align}
\end{proposition}
\begin{proof}
We first need to control the terms with the differences $\dot{W}_{\be,\dl}-\dot{W}_{\be,\dl^{1/2}}$. To this end, we need to choose the right value for the parameter $\dl$.
Fix $N\in \mathbb{N}$ to be chosen later and let $\dl_{\ast}$ be as in Proposition~\ref{PROP:part3} (recall that $0<\dl_{\ast}\ll 1$). Let $\{\dl_{k}\}_{k=1}^{N}$ be defined by $\dl_{k}=\dl_{\ast}^{4^{k}}$ for all $k\in \{1,\ldots, N\}$. Note that
\begin{align}
\dl_{\ast}^{4^{N}} \leq \dl_{k} \leq \dl_{\ast}^{4} \label{dlbd}
\end{align}
for all $k\in \{1,\ldots, N\}$. Moreover, since $\dl_{k+1}^{\frac 12}=\dl_{k}^{2}$ and $\dl_{k}<\frac 12$, we have $2\dl_{k+1}^{\frac 12}<\dl_{k}$, so that the intervals $[\dl_{k},2\dl_{k}^{\frac 12}]$, $k\in \{1,\ldots,N\}$, are pairwise disjoint. Recall that, for $y\geq 0$, the function $\chi(\dl^{-\frac 12}y)-\chi(\dl^{-1}y)$ is supported in $[\dl,2\dl^{\frac 12}]$.
Consider 
\begin{align}
\mathcal{W}_{\be} : = \sum_{k=1}^{N} \big[ W_{\be,\dl_{k}^{1/2}}-W_{\be, \dl_{k}}\big].
\end{align}
By similar arguments based on the support property of the functions $\chi(\dl^{-\frac 12}y)-\chi(\dl^{-1} y)$, we observe the orthogonality 
\begin{align}
\jb{\dot{W}_{\be,\dl_{k}^{1/2}}-\dot{W}_{\be, \dl_{k}}, \dot{W}_{\be,\dl_{j}^{1/2}}-\dot{W}_{\be, \dl_{j}}}_{L^{2}_{t}H^{1}_{\be}} =0 
\end{align}
whenever $k\neq j$, $k,j\in \{1, \ldots, N\}$. Therefore, 
\begin{align}
\| \dot{\mathcal{W}}_{\be}\|_{L^{2}_{t} H^{1}_{\be}}^{2} = \sum_{k=1}^{N} \|\dot{W}_{\be,\dl_{k}^{1/2}}-\dot{W}_{\be, \dl_{k}}\|_{L^2_{t} H^{1}_{\be}}^{2}. \label{WWorthog}
\end{align}
Meanwhile, we see that 
\begin{align*}
\dot{\mathcal{W}}_{\be} = \dot{V}_{\be} \sum_{k=1}^{N} [ \chi_{\dl_{k}^{1/2},\be} \circ F - \chi_{\dl_{k},\be}\circ F],
\end{align*}
and by the disjoint supports of the summands, we have the pointwise bound 
\begin{align}
|\dot{\mathcal{W}}_{\be}| \leq 2 |\dot{V}_{\be}| . \label{WWptwise}
\end{align}
Moreover, by the triangle inequality and \eqref{dxWdot2}, 
\begin{align}
\be \bigg\| \dx \bigg( \sum_{k=1}^{N} [ \chi_{\dl_{k}^{1/2},\be} \circ F - \chi_{\dl_{k},\be}\circ F]\bigg) \dot{V}_{\be}\bigg\|_{L^{2}_{t,x}}^{2} & \les \sum_{j\in \{\frac 12, 1\}} \bigg( \sum_{k=1}^{N} \be \dl_{k}^{-j} \| (\dx F) \chi'_{\dl^{j}_{k},\be}(F) \dot{V}_{\be}\|_{L^{2}_{t,x}} \bigg)^{2} \notag \\
& \leq CN^{2} \be^{2\al} \|\dot{V}_{\be}\|_{L^2_{t,x}}^{2}. \label{WWdxbd}
\end{align}
Thus, \eqref{WWptwise} and \eqref{WWdxbd} imply 
\begin{align}
\|\dot{\mathcal{W}}_{\be} \|_{L^{2}_{t}H^{1}_{\be}}^{2} \leq C(1+N^2 \be^{2\al}) \|\dot{V}_{\be}\|_{L^2_{t}H^{1}_{\be}}^{2}. \label{WWbd}
\end{align}
Therefore, combining \eqref{WWorthog} and \eqref{WWbd}, we have 
\begin{align*}
\sum_{k=1}^{N} \E_{\mu_{\be}} \big[  \ind_{D_{\be} \cap E_{\be,M}}\|\dot{W}_{\be,\dl_{k}^{1/2}}-\dot{W}_{\be, \dl_{k}}\|_{L^2_{t} H^{1}_{\be}}^{2} \big] & = 
\E\bigg[  \ind_{D_{\be} \cap E_{\be,M}}\sum_{k=1}^{N} \|\dot{W}_{\be,\dl_{k}^{1/2}}-\dot{W}_{\be, \dl_{k}}\|_{L^2_{t} H^{1}_{\be}}^{2} \bigg]\\
 &\leq C(1+N^2 \be^{2\al})\E[ \ind_{D_{\be} \cap E_{\be,M}}\|\dot{V}_{\be}\|_{L^{2}_{t}H^{1}_{\be}}^{2}] \\
& \leq C(1+N^2 \be^{2\al})M\be^{-\frac 12} \PP(D_{\be} \cap E_{\be,M}).
\end{align*}
It follows that there exists $k_{\ast} \in \{1,\ldots, N\}$ such that 
\begin{align}
 \E \big[  \ind_{D_{\be} \cap E_{\be,M}}\|\dot{W}_{\be,\dl_{k_{\ast}}^{1/2}}-\dot{W}_{\be, \dl_{k_{\ast}}}\|_{L^2_{t} H^{1}_{\be}}^{2} \big]  \leq C(N^{-1}+N\be^{2\al})M\be^{-\frac 12} \PP(D_{\be} \cap E_{\be,M}). \label{WWbdfinal}
\end{align}
Whilst $k_{\ast}$ and (hence) $\dl_{k_{\ast}}$ depend on $\be$, \eqref{dlbd} provides (non-random) upper and lower bounds for $\dl_{k_{\ast}}$ which are uniform in $\be$.

Now, we begin putting everything together: by \eqref{almostopt21}, \eqref{Gbd1}, \eqref{Bbd}, Lemma~\ref{LEM:part0}, Lemma~\ref{LEM:part01}, Lemma~\ref{LEM:part3F}, \eqref{EbM}, \eqref{WbyV}, and Proposition~\ref{PROP:part3}, we have 
\begin{align*}
\log \wt{Z}_{\be,\s,K} 
\leq& \E_{\mu_{\be}}\big[  A_{\g}(K\be^{-\frac 12} -\| Y_{\be}(1) + W_{\be,\dl_{k_{\ast}}}(1)\|_{L^2}^{2}, \be, (1+\eps_1)\s)_{+} 
\\ &\hphantom{XXXXX}- \tfrac{1 - 2\eps}{2(1+\eps+C\eps^{-1}\be^{2\al})} \|\dot{W}_{\be,\dl_{k_{\ast}}}\|_{L^{2}_{t}H^{1}_{\be}}^{2} \big] \\
& + C(K,\s,\eps) + C\s^2  A_0\eps_{2}^{-1}(K_{\max}^2+M^2)M\big[N^{-1}+N\be^{2\al}\big]\be^{-\frac 12} \PP(D_{\be}\cap E_{\be,M}) \\
&  +C\eps_{1}^{-3}\s M^2 \min(1,M^2 \dl_{\ast}^{-4^{N}} \be^{1-2\al})+[\eps_{3}^{-\frac{7+2\al}{1-2\al}}+\eps_4^{-\frac{1-\al}{\al}}]\be^{\frac 12}  \\
&- \E\big[ \tfrac{\eps}{16} \|\dot{V}_{\be}\|_{L^{2}_{t}H^{1}_{\be}}^{2} \ind_{D_{\be} \cap E_{\be,M}}\big]  -\E\big[ \tfrac{\eps}{2} \|\dot{V}_{\be}\|_{L^{2}_{t}H^{1}_{\be}}^{2} \ind_{E_{\be,M,>}}\big] + C\eps^{-1}\s^2 K_{\max}^{3}\PP(E_{\be,M,>})\be^{-\frac{1}{2}} \\
\leq& \E_{\mu_{\be}}\big[  A_{\g}(K\be^{-\frac 12} -\| Y_{\be}(1) + W_{\be,\dl_{k_{\ast}}}(1)\|_{L^2}^{2}, \be, (1+\eps_1)\s)_{+} 
\\ &\hphantom{XXXXX}- \tfrac{1 -2 \eps}{2(1+\eps+C\eps^{-1}\be^{2\al})} \|\dot{W}_{\be,\dl_{k_{\ast}}}\|_{L^{2}_{t}H^{1}_{\be}}^{2} \big] \\
& + C(K,\s,\eps) + C\s^2  A_0\eps_{2}^{-1}(K_{\max}^2+M^2)MN\be^{2\al-\frac{1}{2}} \\
&  +C\eps_{1}^{-3}\s M^2 \min(1,M^2 \dl_{\ast}^{-4^{N}} \be^{1-2\al})+[\eps_{3}^{-\frac{7+2\al}{1-2\al}}+\eps_4^{-\frac{1-\al}{\al}}]\be^{\frac 12},
\end{align*}
where in the second inequality we increased $M_0=M_0( K,\s,\eps)\gg 1$ by choosing 
\begin{align}
M_0 = C\eps^{-2}(1+\s^2)K_{\max}^3 \label{M0}
\end{align}
 so that for any $M\geq M_0$,
\begin{align*}
C\eps^{-1} \s^{2} K_{\max}^{3} \leq \tfrac{\eps}{2}M,
\end{align*}
and we chose $N=N(K,\s, \eps, \eps_2, M)$ sufficiently large so that 
\begin{align*}
C\s^2 A_0 \eps_2^{-1} (K_{\max}^2+M^2) M N^{-1} \leq \frac{\eps}{32 M}.
\end{align*}

We now choose $\al=\tfrac{1}{4}$ and use \eqref{dlbd} to get 
\begin{align*}
\log\wt{Z}_{\be,\s,K}  \leq&\, \E_{\mu_{\be}}\big[  A_{\g}(K\be^{-\frac 12} -\| Y_{\be}(1) + W_{\be,\dl_{k_{\ast}}}(1)\|_{L^2}^{2}, \be, (1+\eps_1)\s)_{+} 
\\ &\hphantom{XXXXX}- \tfrac{1 -2 \eps}{2(1+\eps+C\eps^{-1}\be^{\frac12})} \|\dot{W}_{\be,\dl_{k_{\ast}}}\|_{L^{2}_{t}H^{1}_{\be}}^{2} \big] \\
& + C(K,\s,\eps,\eps_2,M)   +C\eps_{1}^{-3}\s M^4 \dl_{\ast}^{-4^{N}} \be^{\frac 12}+[\eps_{3}^{-15}+\eps_4^{-3}]\be^{\frac 12}\\
\leq &\, \tfrac{1}{q(\eps,\be)}\E_{\mu_{\be}}\big[  q(\eps,\be) A_{\g}(K\be^{-\frac 12} -\| Y_{\be}(1) + W_{\be,\dl_{k_{\ast}}}(1)\|_{L^2}^{2}, \be, (1+\eps_1)\s)_{+} 
\\ &\hphantom{XXXXX}- \tfrac{1}{2} \|\dot{W}_{\be,\dl_{k_{\ast}}}\|_{L^{2}_{t}H^{1}_{\be}}^{2} \big] \\
& + C(K,\s,\eps,\eps_2,M)   +C\eps_{1}^{-3}\s M^4 \dl_{\ast}^{-4^{N}} \be^{\frac 12}+[\eps_{3}^{-15}+\eps_4^{-3}]\be^{\frac 12}.
\end{align*}
The upper bound \eqref{Zupperbd} now follows from Lemma~\ref{LEM:Wdrift} and the variational formula (Lemma~\ref{LEM:var3}).
\end{proof}

\begin{remark}\rm \label{RMK:3decomp}
The bound \eqref{WWbdfinal} suggests that instead of \eqref{U}, we should view the almost optimisers $V_{\be}$ as having a decomposition
\begin{align*}
V_{\be} = W_{\be,\dl} + U_{\be,\dl} + ( W_{\be,\dl^{\frac 12}}-W_{\be,\dl}).
\end{align*}
The first two terms enjoy the crucial orthogonality of \eqref{Uorthog} while the last term is a small perturbation on the (large) event $D_{\be}\cap E_{\be,M,>}^{c}$.
Notice that we may include the event $E_{\be,M,<}$ since by its definition \eqref{E<} and \eqref{WbyV}, we have 
\begin{align*}
\| \dot{W}_{\be,\dl^{\frac 12}}-\dot{W}_{\be,\dl}\|_{L^{2}_{t}H^{1}_{\be}}^{2} \leq O(\eps \be^{-\frac 12}),
\end{align*}
on $E_{\be,M,<}$.
\end{remark}

\begin{remark}\rm
Note that in Proposition~\ref{PROP:part3}, $\eps_3$ depends badly on $\dl$ in the explicit way $\eps_3\sim \dl^{\ta}$ for some $\ta>0$, so that the error term $\eps_3^{-\frac{7+2\al}{1-2\al}}\be^{\frac12}$ in Proposition~\ref{PROP:part3} grows like a negative power of $\dl$. This is why we need the uniform in $\be$ lower bound in \eqref{dlbd}.
\end{remark}

\subsection{The case $K<\frac{c_{\M}}{2}$}\label{SUBSEC:smallK}

In this subsection, we focus on the case $K<\frac{c_{\M}}{2}$ and describe how the upper bound of Proposition \ref{PROP:Upper} changes in this situation. Indeed, in view of Lemma~\ref{LEM:MbKmeas}, even in the case $\s = 0$, we cannot expect \eqref{Zupperbd} to always be sharp. This is what leads to the distinction between \textit{admissible} and $\be$-\textit{finite} pairs in Definition~\ref{DEF:admis}. To keep the discussion (relatively) short, we just describe how to modify the arguments of this section in order to obtain the sharp bound of Proposition \ref{PROP:UpperK} below.

To this end, we define
\begin{align}
\mathaccent"7D Z_{\be,\s,K}:=\E_{\mu_{\be}}\bigg[\exp\bigg(\bigg(\s\be\int_{\T}|u|^4dx+\be^{-\frac12}I_{\M}(K)\bigg)\ind_{M_{\be,K}}(u)\bigg)\bigg]. \label{ZK}
\end{align}
Note that $\wt{Z}_{\be,\s,K}$ in \eqref{rhotilde} corresponds to removing the term $\be^{-\frac12}I_{\M}(K)$ from \eqref{ZK}.

\begin{proposition}\label{PROP:UpperK}
Let $q(\eps,\be)$ be as in \eqref{qdef}, and let $0<K<\frac{c_{\M}}{2}$. Let $0<\eps,\eps_1\ll 1$ and $0<\eps_5<\frac{c_{\M}}{2}-K$, let $M\ge M_0=M_0(K,\s,\eps,\eps_5)\gg 1$ (which might be bigger than the one in \eqref{M0}), and let $\dl_{\ast}$, $\eps_2$, and $\eps_4$ be as in Proposition~\ref{PROP:part3} for this $M$. Up to further decreasing $\dl_{\ast}$, depending on $M$ and $\eps_5$, there exist $N=N(K,\s,\eps,\eps_2,M,\eps_5)\geq 1$ and $\be_0=\be_0(K,\s,\eps,\eps_2,M,\eps_5)>0$, with $\eps_3:=\min_{1\leq k\leq N}\eps_3(\dl_{\ast}^{4^{k}},K,M,\eps,A_0,\s)$, where $\eps_3(\dl,K,M,\eps,A_0,\s)$ is as in Proposition~\ref{PROP:part3}, such that, for all $0<\be<\be_0$, we have
\begin{align}
\begin{split}
\log Z_{\be,\s,K} \leq &\, \frac{1}{q(\eps,\be)} \log \bigg( \E_{\mu_{\be}}\Big[ \exp\Big(  q(\eps,\be)A_{\frac{1-\eps}{2}}(K\be^{-\frac 12}-\|u\|_{L^2}^{2}, \be, (1+\eps_1)\s)_{+}\Big)\ind_{M_{\be,K+\eps_5}}(u)\Big] \\
&\hphantom{XXXXXXXXXXX} + e^{-q(\eps,\be)\be^{-\frac12}I_{\M}(K)}\bigg)\\
&+\eps\be^{-\frac12}+ C(K,\s,\eps, \eps_2,M,\eps_5)  +C\eps_{1}^{-3}\s M^4 \dl_{\ast}^{-4^{N}} \be^{\frac 12}+[\eps_{3}^{-15}+\eps_4^{-3}]\be^{\frac 12}.
\end{split} \label{ZupperK}
\end{align}
\end{proposition}

\begin{proof}
For simplicity, we write $\g=\frac{1-\eps}{2}$ and $q=q(\eps,\be)$.

\smallskip
\noi
By \eqref{expind}, we have
\begin{align}
e^{\be^{-\frac12}I_{\M}(K)}Z_{\be,\s,K}=\mathaccent"7D Z_{\be,\s,K}-\mu_{\be}(M_{\be,K}^{c}). \label{ZZK}
\end{align}
Since $0\leq \mu_{\be}(M_{\be,K}^{c})\leq 1$, it follows from \eqref{ZZK} that
\begin{align}
\begin{split}
\log Z_{\be,\s,K}&\leq \log\mathaccent"7D Z_{\be,\s,K}-\be^{-\frac12}I_{\M}(K)\\
&=\log\big(e^{-\be^{-\frac12}I_{\M}(K)} \mathaccent"7D Z_{\be,\s,K}\big)\\
&=\log\Big(Z_{\be,\s,K}\big(1 + \mu_{\be}(M_{\be,K}^{c})e^{-\be^{-\frac12}I_{\M}(K)}Z_{\be,\s,K}^{-1}\big)\Big) \\
&\leq \log Z_{\be,\s,K}+\log\big(1+e^{-\be^{-\frac12}I_{\M}(K)}Z_{\be,\s,K}^{-1}\big).
\end{split}\label{ZKcomp1}
\end{align}
Moreover, as $\exp(\s\be\int_{\T}|u|^4dx)\geq 1$, we have $Z_{\be,\s,K}\geq \mu_{\be}(M_{\be,K})$, and thus, by \eqref{MbKmeas}, $e^{-\be^{-\frac12}I_{\M}(K)}Z_{\be,\s,K}^{-1}\leq C(K)\be^{-\frac14}$ for all $\be>0$ sufficiently small. Hence, \eqref{ZKcomp1} yields
\begin{align}
0\leq \log\mathaccent"7D Z_{\be,\s,K}-\be^{-\frac12}I_{\M}(K)-\log Z_{\be,\s,K}\leq \tfrac14|\log\be|+C(K) \label{ZKcomp}
\end{align}
for all $\be>0$ sufficiently small. 

We claim that
\begin{align}
\begin{split}
\log\mathaccent"7D Z_{\be,\s,K}\leq&\, \frac{1}{q}\log\E_{\mu_{\be}}\Big[\exp\Big(q A_{\g}(K\be^{-\frac12}-\|u\|_{L^2}^2,\be,(1+\eps_1)\s)_{+}+q\be^{-\frac12}I_{\M}(K)\ind_{M_{\be,K+\eps_5}}(u)\Big)\Big]\\
&+\eps\be^{-\frac12}+ C(K,\s,\eps, \eps_2,M,\eps_5)  +C\eps_{1}^{-3}\s M^4 \dl_{\ast}^{-4^{N}} \be^{\frac 12}+[\eps_{3}^{-15}+\eps_4^{-3}]\be^{\frac 12}.
\end{split}\label{ZKupper}
\end{align}
Assuming \eqref{ZKupper}, we conclude the proof as follows. For convenience of notation, write 
$$\mathcal{A}(u):=A_{\g}(K\be^{-\frac12}-\|u\|_{L^2}^2,\be,(1+\eps_1)\s)_{+}.$$ Since $A_{\g}(L,\be,\s)=0$ for $L\leq 0$, the argument in the exponential in \eqref{ZKupper} vanishes on $M_{\be,K+\eps_5}^{c}$, and hence
\begin{align*}
&\E_{\mu_{\be}}\Big[\exp\Big(q \mathcal{A}(u)+q\be^{-\frac12}I_{\M}(K)\ind_{M_{\be,K+\eps_5}}(u)\Big)\Big] \\
& = e^{q\be^{-\frac12}I_{\M}(K)}\E_{\mu_{\be}}\Big[e^{q\mathcal{A}(u)}\ind_{M_{\be,K+\eps_5}}(u)\Big]+\mu_{\be}(M_{\be,K+\eps_5}^{c})\\
&\leq e^{q\be^{-\frac12}I_{\M}(K)}\Big(\E_{\mu_{\be}}\Big[e^{q\mathcal{A}(u)}\ind_{M_{\be,K+\eps_5}}(u)\Big]+e^{-q\be^{-\frac12}I_{\M}(K)}\Big).
\end{align*}
Then, \eqref{ZupperK} follows from \eqref{ZKupper} and the first inequality in \eqref{ZKcomp1}.

\smallskip

It remains to prove \eqref{ZKupper}, which is the analogue of \eqref{Zupperbd} for $\mathaccent"7D Z_{\be,\s,K}$. We only describe the changes in the arguments of this section.

Since the exponent in \eqref{ZK} is non-negative, the variational formula (Lemma~\ref{LEM:var3}) yields
\begin{align}
\log \mathaccent"7D Z_{\be,\s,K} = \sup_{\dr \in \mathbb H_a}
\E\bigg[ \bigg(  \s \be \int_{\T}|Y_{\be}+\Dr_{\be}|^4 dx+\be^{-\frac12}I_{\M}(K)\bigg)
\ind_{M_{\be,K}}(Y_{\be}+\Dr_{\be})
- \frac{1}{2} \int_0^1 \| \dr(t) \|_{L^2_x}^2 dt \bigg]
\label{varZK}
\end{align}
in place of \eqref{varwtZ}. We let $V_{\be}$ be a $\be$-almost optimiser for \eqref{varZK}, namely, \eqref{almostopt} holds with $\mathaccent"7D Z_{\be,\s,K}$ in place of $\wt{Z}_{\be,\s,K}$ and with $\wt{G}(Y_{\be},V_{\be})+\wt J(Y_{\be},V_{\be})$ in place of $\wt{G}(Y_{\be},V_{\be})$, where
\begin{align}
\wt{J}(Y_{\be},V_{\be}):=\be^{-\frac12}I_{\M}(K)\ind_{M_{\be,K}}(Y_{\be}(1)+V_{\be}(1)). \label{Jdef}
\end{align}
Proceeding as in the estimates leading to \eqref{Gbd1}, we obtain, as in \eqref{almostopt21} and \eqref{Gbd1},
\begin{align}
\log\mathaccent"7D Z_{\be,\s,K}\leq \E_{\mu_{\be}}\big[B_{\be}(K,Y_{\be},\eps)+I(Y_{\be},V_{\be})+\wt{J}(Y_{\be},V_{\be})\big]+\be+C(1+K)\s, \label{GbdK}
\end{align}
where $I(Y_{\be},V_{\be})$ is as in \eqref{Idefn}.

\smallskip
\noi
Since the exponent in \eqref{ZK} is non-negative, we have $\log\mathaccent"7D Z_{\be,\s,K}\geq 0$. Moreover, $\wt{J}(Y_{\be},V_{\be})\leq \be^{-\frac12}I_{\M}(K)$. Hence, the proof of Lemma~\ref{LEM:unifbdV} applies to the almost optimisers of \eqref{varZK}, with $C(\s,K)$ in \eqref{probbd0} and \eqref{probbd} replaced by $C(\s,K)+8I_{\M}(K)$. In particular, Lemma~\ref{LEM:unifbdV} and \eqref{FbMc} remain true (with constants depending only on $K$ and $\s$).

\smallskip

Lemmas~\ref{LEM:part0}, \ref{LEM:part01}, and~\ref{LEM:part3F} and Proposition~\ref{PROP:part3} are pathwise bounds on $I(Y_{\be},V_{\be})$, which has the same form as before. Hence, they hold without any change (in the case of Proposition~\ref{PROP:part3}, for any $0<\dl<\dl_{\ast}$). In particular, with $N$, $\dl_{k}=\dl_{\ast}^{4^k}$, and $k_{\ast}$ as in the proof of Proposition~\ref{PROP:Upper}, the term $\E_{\mu_{\be}}[B_{\be}(K,Y_{\be},\eps)+I(Y_{\be},V_{\be})]$ in \eqref{GbdK} is estimated exactly as in that proof. We write
\begin{align*}
W_{\be}:=W_{\be,\dl_{k_{\ast}}}(1) \qquad \text{and} \qquad \wt{W}_{\be}:=W_{\be,\dl_{k_{\ast}}^{1/2}}(1)-W_{\be,\dl_{k_{\ast}}}(1).
\end{align*}
It remains to control the new term $\wt{J}(Y_{\be},V_{\be})$. We show that, up to acceptable errors, it can be replaced by $\be^{-\frac12}I_{\M}(K)\ind_{M_{\be,K+\eps_5}}(Y_{\be}(1)+W_{\be})$, which is a function of $Y_{\be}(1)+W_{\be}$ only. To this end, we consider the same events as in Subsections~\ref{SEC:Upperprelims}--\ref{SEC:bulk}.

\smallskip
\noi
\textit{(i) The event $D_{\be}^{c}$.} Since $\|f\|_{L^2(\T)}\leq \|f\|_{L^4(\T)}$, this event contains the event $\{\|\be^{\frac14}Y_{\be}\|_{L^2}^{2}\geq K_{\max}\}$ treated in Lemma~\ref{LEM:part0}. By \eqref{Dbprob}, we have
\begin{align*}
\E_{\mu_{\be}}\big[\wt{J}(Y_{\be},V_{\be})\ind_{D_{\be}^{c}}\big]\leq \be^{-\frac12}I_{\M}(K)e^{-C\be^{-\frac18}}\leq 1
\end{align*}
for all $\be>0$ sufficiently small.

\smallskip
\noi
\textit{(ii) The event $D_{\be}\cap E_{\be,M,>}$.} In the proof of Proposition~\ref{PROP:Upper}, we already bounded an error term of the form $C\eps^{-1}\s^{2}K_{\max}^{3}\PP(E_{\be,M,>})\be^{-\frac12}$, so the addition of $\wt{J}(Y_{\be},V_{\be})\leq \be^{-\frac12}I_{\M}(K)$ just changes this constant $C$ into $C + O(I_\M(K))$, and can be estimated in the same way, up to increasing the value of 
$M_0$ in \eqref{M0}. 

\smallskip
\noi
\textit{(iii) The event $D_{\be}\cap E_{\be,M,<}$.} By \eqref{Vbebd1}, \eqref{E<}, and \eqref{WbyV}, we have $\|V_{\be}(1)\|_{L^2}^{2}\leq M^{-1}\be^{-\frac12}$ and $\|W_{\be}\|_{L^2}^{2}\leq 2M^{-1}\be^{-\frac12}$ on $E_{\be,M,<}$, for all $\be>0$ sufficiently small. Hence, on $E_{\be,M,<}\cap\{Y_{\be}(1)+V_{\be}(1)\in M_{\be,K}\}$, we have
\begin{align*}
\|Y_{\be}(1)+W_{\be}\|_{L^2}\leq \|Y_{\be}(1)+V_{\be}(1)\|_{L^2}+\|V_{\be}(1)\|_{L^2}+\|W_{\be}\|_{L^2}\leq (K^{\frac12}+3M^{-\frac12})\be^{-\frac14},
\end{align*}
and thus, up to increasing $M_0$, $\|Y_{\be}(1)+W_{\be}\|_{L^2}^{2}\leq(K+\eps_5)\be^{-\frac12}$. Therefore, we have the pathwise bound
\begin{align}
\wt{J}(Y_{\be},V_{\be})\ind_{E_{\be,M,<}}\leq \be^{-\frac12}I_{\M}(K)\ind_{M_{\be,K+\eps_5}}(Y_{\be}(1)+W_{\be}). \label{JEless}
\end{align}

\smallskip
\noi
\textit{(iv) The event $D_{\be}\cap E_{\be,M}$.} On this event intersected with $\{Y_{\be}(1)+V_{\be}(1)\in M_{\be,K}\}$, we use \eqref{massdecomp} with $\dl=\dl_{k_{\ast}}$, but instead of rearranging for $\|U_{\be,\dl}(1)\|_{L^2}^{2}$ as in \eqref{UL2bd}, we drop this non-negative term and rearrange for $\|Y_{\be}(1)+W_{\be}\|_{L^2}^{2}$. By \eqref{Ufact1}, \eqref{Ufact3}, \eqref{dlbd}, and the Cauchy--Schwarz inequality (recall that $\al=\frac14$), we obtain
\begin{align*}
\|Y_{\be}(1)+W_{\be}\|_{L^2}^{2}\leq K\be^{-\frac12}+C\be^{-\frac12}\big[K_{\max}^{\frac12}M^{\frac34}\dl_{\ast}^{-\frac{4^{N}}{8}}\be^{\frac{1}{16}}+M\dl_{\ast}\big]+2K^{\frac12}\be^{-\frac14}\|\wt{W}_{\be}\|_{L^2}+\|\wt{W}_{\be}\|_{L^2}^{2}.
\end{align*}
Up to decreasing $\dl_{\ast}$ (depending on $M$ and $\eps_5$), we have, for all $\be>0$ sufficiently small,
\begin{align}
\|Y_{\be}(1)+W_{\be}\|_{L^2}^{2}\leq K\be^{-\frac12}+\tfrac{\eps_5}{2}\be^{-\frac12}+2K^{\frac12}\be^{-\frac14}\|\wt{W}_{\be}\|_{L^2}+\|\wt{W}_{\be}\|_{L^2}^{2}. \label{YWK}
\end{align}
On the event $\{\|\wt{W}_{\be}\|_{L^2}^{2}\leq \frac{\eps_5^{2}}{64K_{\max}}\be^{-\frac12}\}$, we have $\|Y_{\be}(1)+W_{\be}\|_{L^2}^{2}\leq (K+\eps_5)\be^{-\frac12}$. On the complementary event, we use $\wt{J}(Y_{\be},V_{\be})\leq \be^{-\frac12}I_{\M}(K)$. By Markov's inequality, \eqref{Vbebd1}, and \eqref{WWbdfinal}, we have (for $\alpha = \frac14$),
\begin{align}
\PP\Big(D_{\be}\cap E_{\be,M}\cap\big\{\|\wt{W}_{\be}\|_{L^2}^{2}> \tfrac{\eps_5^{2}}{64K_{\max}}\be^{-\frac12}\big\}\Big)&\leq \frac{64K_{\max}\be^{\frac12}}{\eps_5^{2}}\E\Big[\ind_{D_{\be}\cap E_{\be,M}}\|\dot{W}_{\be,\dl_{k_{\ast}}^{1/2}}-\dot{W}_{\be,\dl_{k_{\ast}}}\|_{L^2_tH^1_{\be}}^{2}\Big]\notag\\
&\leq CK_{\max}M\eps_5^{-2}(N^{-1}+N\be^{\frac12}). \label{WtK}
\end{align}
Up to making $N$ bigger, in addition to the condition imposed in the proof of Proposition~\ref{PROP:Upper}, we have $CI_{\M}(K)K_{\max}M\eps_5^{-2}N^{-1}\leq \eps$. From \eqref{YWK} and \eqref{WtK}, we obtain
\begin{align}
\E_{\mu_{\be}}\big[\wt{J}(Y_{\be},V_{\be})\ind_{D_{\be}\cap E_{\be,M}}\big]\leq \E_{\mu_{\be}}\big[\be^{-\frac12}I_{\M}(K)\ind_{M_{\be,K+\eps_5}}(Y_{\be}(1)+W_{\be})\big]+\eps\be^{-\frac12}+C(K,M,\eps_5,N). \label{JEM}
\end{align}

\smallskip

{In conclusion,} since $\be^{-\frac12}I_{\M}(K)\ind_{M_{\be,K+\eps_5}}(Y_{\be}(1)+W_{\be})\geq 0$, we may add this term on the events in (i) and (ii). Combining (i)--(iv) with \eqref{GbdK} and arguing as in the proof of Proposition~\ref{PROP:Upper} (up to increasing $M_0$), we obtain
\begin{align*}
\log \mathaccent"7D Z_{\be,\s,K}  \leq&\, \E_{\mu_{\be}}\Big[  A_{\g}(K\be^{-\frac 12} -\| Y_{\be}(1) + W_{\be}\|_{L^2}^{2}, \be, (1+\eps_1)\s)_{+} +\be^{-\frac12}I_{\M}(K)\ind_{M_{\be,K+\eps_5}}(Y_{\be}(1)+W_{\be})
\\ &\hphantom{XXXXX}- \tfrac{1}{2q} \|\dot{W}_{\be,\dl_{k_{\ast}}}\|_{L^{2}_{t}H^{1}_{\be}}^{2} \Big]  +\eps\be^{-\frac12}+ C(K,\s,\eps,\eps_2,M,\eps_5) \\
&+C\eps_{1}^{-3}\s M^4 \dl_{\ast}^{-4^{N}} \be^{\frac 12}+[\eps_{3}^{-15}+\eps_4^{-3}]\be^{\frac 12}.
\end{align*}
Finally, \eqref{ZKupper} follows from Lemma~\ref{LEM:Wdrift} and the variational formula (Lemma~\ref{LEM:var3}), applied to the non-negative functional $u\mapsto q A_{\g}(K\be^{-\frac12}-\|u\|_{L^2}^2,\be,(1+\eps_1)\s)_{+}+q\be^{-\frac12}I_{\M}(K)\ind_{M_{\be,K+\eps_5}}(u)$, as at the end of the proof of Proposition~\ref{PROP:Upper}.
\end{proof}

\section{The critical threshold for uniform normalisability}\label{SEC:upperlower}

In this section, we use the tilted Gaussian measures $\mu_{\be,\ld}$ and the results of Subsection~\ref{SUBSEC:tilted}.

\subsection{Upper bound}
In this subsection, we find conditions on $(\s, K)$ for which the quantity 
\begin{align}
\E_{\mu_{\be}}\bigg[ \exp\bigg( q A_{\g}(K\be^{-\frac 12}-\|u\|_{L^2}^{2}, \be, (1+\eps_1)\s)_{+}\bigg)\bigg] \label{EA1}
\end{align}
is finite, uniformly in $0<\be \ll 1$, where $\g=\frac{1-\eps}{2}$ and $q=q(\eps,\be)$ is as in \eqref{qdef}. Recall that \eqref{EA1} appears in the upper bound \eqref{Zupperbd}. The main result of this subsection is Proposition~\ref{PROP:upper}. We make use of the function $H$ in \eqref{H} and the results of Subsection~\ref{SUBSEC:thresholds}.

By \eqref{GHform}, and since $F_{0,\M}(\eta_x)+\eta_x(K-x)=-I_{\M}(K-x)$ for $0\leq x<K$ by \eqref{IMvar}, where $\eta_x$ is as in \eqref{ld0}, we have
\begin{align}
G_{\M}(\s,K)=\max_{x\in[x_0,K)}\big[H(x)+F_{0,\M}(\eta_x)+\eta_x(K-x)\big]
\label{GHform2}
\end{align}
for $K>x_0(\s)$.

\begin{proposition}\label{PROP:upper}
Let $\s>0$, $K>0$, and let $\be_0 (\s,K)$ be as in Proposition~\ref{PROP:Upper}. Then,  for all $\eps,\eps_1>0$ sufficiently small, depending only on $\s$ and $K$, the following holds:

\begin{itemize}
\item[\textup{(i)}]
\textup{(Low mass regime)}
If $K< x_0 (\s)$, where $x_0(\s)$ is defined in \eqref{x0}, we have
\begin{align*}
\E_{\mu_{\be}}\bigg[ \exp\bigg( qA_{\g}(K\be^{-\frac 12}-\|u\|_{L^2}^{2}, \be, (1+\eps_1)\s)_{+}\bigg)\bigg] = 1,
\end{align*}
for all $0<\be <\be_0 (\s,K)$. 

\smallskip

\item[\textup{(ii)}]
\textup{(High mass regime)}
If $x_{0}(\s)\leq K <K_{c,\M}(\s)$, where $K_{c,\M}(\s)>0$ is defined in Proposition~\ref{LEM:maxima}, then 
 \begin{align*}
\limsup_{\be \to 0 }\E_{\mu_{\be}}\bigg[ \exp\bigg(q A_{\g}(K\be^{-\frac 12}-\|u\|_{L^2}^{2}, \be, (1+\eps_1)\s)_{+}\bigg)\bigg]  \leq 1.
\end{align*}

\smallskip

\item[\textup{(iii)}]
\textup{(Inadmissible pairs)}
If $(\s,K)$ is inadmissible (see Definition~\ref{DEF:admis}), then
\begin{align*}
&\limsup_{\be \to 0 }\be^{\frac12}\log\E_{\mu_{\be}}\bigg[ \exp\bigg(q A_{\g}(K\be^{-\frac 12}-\|u\|_{L^2}^{2}, \be, (1+\eps_1)\s)_{+}\\
&\hphantom{XXXXXXXXXXXXX}+q\be^{-\frac12}I_{\M}(K)\ind_{M_{\be,K+\eps}}(u)\bigg)\bigg]  \leq G_{\M}(\s,K)+I_{\M}(K)+C(\eps+\eps_1),
\end{align*}
where $C=C(\s,K)>0$ does not depend on $\eps$ and $\eps_1$.

\end{itemize}
\end{proposition}

\begin{proof}

Given $0<\eps,\eps_1 \ll 1$, let 
\begin{align*}
x_0 (\s; \eps,\eps_1) : = \tfrac{1-\eps}{(1+\eps_1)\s \sqrt{2A_0}} =\tfrac{1-\eps}{1+\eps_1} x_0 (\s).
\end{align*}
By \eqref{Arescale} and \eqref{AA01}, $x_0(\s;\eps,\eps_1)$ is the positive root of $x\mapsto A_{\g}(x\be^{-\frac12},\be,(1+\eps_1)\s)$, where $\g=\frac{1-\eps}{2}$. First, we assume that $K< x_0 (\s)$. As $x_0 (\s; \eps,\eps_1)$ converges to $x_0 (\s)$ as $\eps,\eps_1\to 0$, we can find $\eps^{\ast},\eps^{\ast}_1>0$ such that for all $\eps<\eps^{\ast}$ and $\eps_1<\eps_1^{\ast}$, we have $K\leq x_0 (\s;\eps,\eps_1)$.
 Then, the event $\{u : K-x_0 (\s;\eps,\eps_1)\leq \be^{\frac 12}\|u\|_{L^{2}}^{2}\}$ is of full $\mu_{\be}$ measure and thus by \eqref{Arescale} and \eqref{AA01},
\begin{align*}
 A_{\frac{1-\eps}{2}}(K\be^{-\frac 12}-\|u\|_{L^2}^{2}, \be, (1+\eps_1)\s)_{+} = 0 \quad \mu_{\be}\text{-a.s.}
\end{align*}
This proves part (i) of the proposition.

Now assume that $x_0 (\s)\le K$, and that either $K<K_{c,\M}(\s)$, as in (ii), or $(\s,K)$ is inadmissible, as in (iii) (recall that $K>x_0(\s)$ in the latter case).
Additionally, as $H(0)=0$, for any $x_0 (\s)\leq y<K$,
\begin{align}
\begin{split}
\int_{0}^{\infty} \be^{-\frac 12}H'(x) e^{\be^{-\frac 12}H(x)} \ind_{\{ x<y \}}dx = \int_{0}^{y} \frac{d}{dx} \Big( e^{\be^{-\frac 12}H(x)} \Big) dx  = e^{\be^{-\frac 12}H(y)} - 1.
\end{split} \label{Hint}
\end{align}
Now, for any $\eps,\eps_1>0$ sufficiently small, \eqref{Arescale} and the analogue of \eqref{Hint} for $qH_{\eps,\eps_1}$ (with $x_0(\s;\eps,\eps_1)$ in place of $x_0(\s)$) imply that, for any measurable set $E\supseteq M_{\be,K}$,
\begin{align}
\begin{split}
&\E_{\mu_{\be}}\bigg[ \exp\bigg(qA_{\g}(K\be^{-\frac 12}-\|u\|_{L^2}^{2}, \be, (1+\eps_1)\s)_{+}\bigg)\ind_{E}(u)\bigg] \\
 &=\E_{\mu_{\be}}\Big[ \exp(\be^{-\frac 12}qH_{\eps,\eps_1}(K-\be^{\frac 12}\|u\|_{L^2}^2))\ind_{E}(u)\Big] \\
 & = \int_{E} \ind_{\{ K-\be^{\frac 12} \|u\|_{L^2}^2 \geq x_0(\s; \eps,\eps_1) \}} e^{\be^{-\frac{1}{2}}qH_{\eps,\eps_1}(K-\be^{\frac 12} \|u\|_{L^2}^2)}d\mu_{\be}(u)\\
 &\hphantom{=}+\mu_{\be}\big(E\cap\{ K-\be^{\frac 12} \|u\|_{L^2}^2<x_0(\s; \eps,\eps_1)\}\big)
    \\
    & = \int_{E} \ind_{\{ K-\be^{\frac 12} \|u\|_{L^2}^2 \geq x_0(\s; \eps,\eps_1) \}} \int_{x_0(\s;\eps,\eps_1)}^{K-\be^{\frac 12} \|u\|_{L^2}^2} \be^{-\frac 12} qH_{\eps,\eps_1}'(x) e^{\be^{-\frac 12}qH_{\eps,\eps_1}(x)} dx d\mu_{\be} +\mu_{\be}(E)  \\
& = \mathscr{I}_{\be}+\mu_{\be}(E),
\end{split} \label{EAE}
\end{align}
where, since $\{\|u\|_{L^2}^2\leq \be^{-\frac12}(K-x)\}\subseteq M_{\be,K}\subseteq E$ for $x\geq 0$,
\begin{align*}
\mathscr{I}_{\be}:=\int_{x_{0}(\s;\eps,\eps_1)}^{K} \be^{-\frac 12} qH_{\eps,\eps_1}'(x) \exp(\be^{-\frac 12}qH_{\eps,\eps_1}(x)) \, \mu_{\be}\big( \|u\|_{L^{2}}^{2} \leq \be^{-\frac 12}(K-x)\big)dx,
\end{align*}
and
\begin{align}
H_{\eps,\eps_1}(x) =
\begin{cases}
x\big(\frac{(1+\eps_1)^2\s^{2}A_0}{1-\eps} x^2- \frac{1-\eps}{2}\big) & \quad \text{for} \quad x>x_0(\s;\eps,\eps_1), \\
0 & \quad \text{for} \quad x\leq x_0(\s;\eps,\eps_1);
\end{cases} \label{Heps}
\end{align}
namely, $H_{\eps,\eps_1}$ is defined as in \eqref{H}, with $\s$, $A_0=A_0^{\frac12}$, $\frac12$, and $x_0$ replaced by $(1+\eps_1)\s$, $A_0^{\g}=\frac{A_0}{1-\eps}$ (see \eqref{AA01}), $\g$, and $x_0(\s;\eps,\eps_1)$, respectively, so that $H_{\eps,\eps_1}(x)=\be^{\frac12}A_{\g}(x\be^{-\frac12},\be,(1+\eps_1)\s)_+$ by \eqref{Arescale}.
By Lemma~\ref{LEM:ldx}, 
\begin{align*}
& \int_{x_0 (\s; \eps,\eps_1)}^{K} \be^{-\frac 12} qH_{\eps,\eps_1}'(x) \exp(\be^{-\frac 12}qH_{\eps,\eps_1}(x)) \, \mu_{\be}\big( \|u\|_{L^{2}}^{2} \leq \be^{-\frac 12}(K-x)\big)dx \\
& \leq  \int_{x_0 (\s; \eps,\eps_1)}^{K} \be^{-\frac 12} qH_{\eps,\eps_1}'(x) \exp\big(\be^{-\frac 12}\{  qH_{\eps,\eps_1}(x) +F_{\be}(\ld_{x})+\ld_x (K-x)    \}\big) dx,
\end{align*}
where $\ld_x$ is as defined in \eqref{ldxdef}. Now, by \eqref{errorFbe}, we have
\begin{align*}
& \int_{x_0 (\s; \eps,\eps_1)}^{K} \be^{-\frac 12} qH_{\eps,\eps_1}'(x) \exp\big(\be^{-\frac 12}\{  qH_{\eps,\eps_1}(x) +F_{\be}(\ld_{x})+\ld_x(K-x)    \}\big) dx \\
 &\leq \int_{x_0 (\s; \eps,\eps_1)}^{K} \be^{-\frac 12} qH_{\eps,\eps_1}'(x) \exp\big(\be^{-\frac 12}\{  qH_{\eps,\eps_1}(x) +F_{0}(\eta_{x})+\eta_x (K-x)+C\be^{\frac12}\log(2 + \eta_x)\}\big) dx \\
 &\les \int_{x_0 (\s; \eps,\eps_1)}^{K} \be^{-\frac 12} qH_{\eps,\eps_1}'(x) \exp\big(\be^{-\frac 12}\{  qH_{\eps,\eps_1}(x) +F_{0}(\eta_{x})+(1+C\be^{\frac12})\eta_x (K-x)   \}\big) dx,
\end{align*}
where, in the last step, we used that $\log(2+\eta_x)\les 1+\eta_x(K-x)$ for $0\leq x<K$, which follows from \eqref{ld0}.
Recall from \eqref{IMvar} and \eqref{ld0} that $F_{0}(\eta_x)+\eta_x(K-x)=-I_{\M}(K-x)$ for $0\leq x<K$. Moreover, by \eqref{IMdef} and \eqref{ld0}, we have $0\leq\eta_x(K-x)\leq I_{\M}(K-x)+\frac{c_{\M}}{2}$ for $0\leq x<K$. Hence, for $\be \ll 1$, 
we have
\begin{align}
F_{0}(\eta_x)+(1+C\be^{\frac12})\eta_x(K-x)\leq -(1-C\be^{\frac12})I_{\M}(K-x)+\tfrac{c_{\M}}{2}C\be^{\frac12}. %
\label{Fdelta}
\end{align}

We split the above integration region into the two disjoint intervals $(x_0 (\s; \eps,\eps_1), x_0(\s))$ and $(x_0(\s), K)$ (the latter is empty if $K=x_0(\s)$).
We consider the latter contribution first. By \eqref{qdef} and \eqref{H}, we have 
\begin{align}
\begin{split}
qH_{\eps,\eps_1}(x)-H(x) &=  (q-1)H_{\eps,\eps_1}(x) + H_{\eps,\eps_1}(x) -H(x) \\
&
\leq  c_0(K,\s)(\eps + \eps^{-1}\be^{\frac 12})+c(K,\s) (\eps_1+\eps), 
\end{split}\label{Hdiff}
\end{align}
where $c(K,\s)= K(\tfrac{1}{2}+ 3K^2\s^2 A_0)$ for all $x\in (x_0(\s),K)$. Then, by \eqref{Fdelta}, and since $H\geq 0$ and $H(x)-I_{\M}(K-x)\leq G_{\M}(\s,K)$ for $x\in[x_0(\s),K)$ (see \eqref{GHform}), \eqref{Hdiff} implies 
\begin{align}
& \int_{x_0(\s)}^{K}  \be^{-\frac 12} qH_{\eps,\eps_1}'(x) \exp\big(\be^{-\frac 12}\{  qH_{\eps,\eps_1}(x) +F_{0}(\eta_{x})+(1+C\be^{\frac12})\eta_x (K-x)    \}\big) dx \notag \\
 & \leq e^{O(1)}e^{O(\eps^{-1})} e^{O((\eps_1+\eps) \be^{-\frac12})}  \int_{x_0(\s)}^{K}  \be^{-\frac 12} qH_{\eps,\eps_1}'(x) \exp\big((1-C\be^{\frac12})\be^{-\frac 12}\{  H(x) -I_{\M}(K-x)    \}\big) dx  \notag \\
 & \les_{\s,K} \be^{-\frac{1}{2}}e^{O(\eps^{-1})}  e^{(c(K,\s)+c_0)(\eps_1+\eps) \be^{-\frac12}} e^{(1-C\be^{\frac12})G_{\M}(\s,K)\be^{-\frac{1}{2}}}.
 \label{outregion}
\end{align}
Now, we consider the contribution from the error region $(x_0 (\s; \eps,\eps_1), x_0(\s))$. As $H_{\eps,\eps_1}$ is increasing on this interval, it follows from \eqref{Heps} and \eqref{x0} that, for $0<\eps,\eps_1 \ll 1$ (depending on $\s$),
\begin{align}
H_{\eps,\eps_1}(x) \leq H_{\eps,\eps_1}(x_0(\s))= \tfrac{1}{2}x_{0}(\s)\tfrac{(1+\eps_1)^2-(1-\eps)^2}{1-\eps} \leq 2x_{0}(\s) (\eps_1+\eps) \label{Hepsbd}
\end{align}
everywhere on this interval. %
Moreover, since $I_\M$ is nonincreasing and $K-x\leq K-x_0(\s;\eps,\eps_1)$ on the same interval, it follows from \eqref{Fdelta} and \eqref{Hepsbd} that
\begin{align}
\begin{split}
&\int_{x_0 (\s; \eps,\eps_1)}^{x_0(\s)}  \be^{-\frac 12} qH_{\eps,\eps_1}'(x) \exp\big(\be^{-\frac 12}\{  qH_{\eps,\eps_1}(x) +F_{0}(\eta_{x})+(1+C\be^{\frac12})\eta_x (K-x)    \}\big) dx  \\
&\les \be^{-\frac 12}\exp\big( \be^{-\frac 12}\{-(1-C\be^{\frac12}) I_{\M}\big(K-x_0(\s;\eps,\eps_1)\big) +4x_0(\s)(\eps+\eps_1)\}\big).
\end{split} \label{errregion}
\end{align}

We now distinguish the two cases. If $x_0(\s)< K<K_{c,\M}(\s)$, then, by Proposition~\ref{LEM:maxima}, we have 
\begin{align}
G_{\M}(\s,K) <0, \label{Gneg}
\end{align}
and so by \eqref{outregion} and \eqref{errregion}, we have that 
\begin{align*}
\mathscr{I}_\be \les \be^{-\frac{1}{2}}e^{O(\eps^{-1})}  e^{O(\eps_1+\eps) \be^{-\frac12}} \Big(e^{G_{\M}(\s,K)\be^{-\frac{1}{2}}} + \exp\big( -\tfrac12 \be^{-\frac 12}I_{\M}\big(K-x_0(\s;\eps,\eps_1)\big)\big)\Big) \to 0
\end{align*}
as $\be \to 0$, as long as $\eps_1+\eps \ll \min(|G_\M(\s,K)|,I_{\M}\big(K-x_0(\s))) $, where $I_{\M}(K-x_0(\s))>0$ since $K-x_0(\s)<\frac{c_{\M}}{2}$ by Proposition~\ref{LEM:maxima}. If $K=x_0(\s)$, then the region $(x_0(\s),K)$ is empty, and so, by \eqref{errregion}, $\mathscr{I}_\be\les \be^{-\frac12}\exp\big(-\frac12\be^{-\frac12}I_{\M}(K-x_0(\s;\eps,\eps_1))\big)\to0$ for $0<\eps,\eps_1\ll1$, since $K-x_0(\s;\eps,\eps_1)\to0$ as $\eps,\eps_1\to0$, while $I_{\M}(y)\to\infty$ as $y\to0^+$.
 Therefore, 
 (ii) follows from \eqref{EAE} with $E=L^2(\T)$.

If instead $(\s,K)$ is inadmissible, then $K>x_0(\s)$, and, since $I_{\M}$ is Lipschitz on $[K-x_0(\s),\infty)$ and $x_0(\s)-x_0(\s;\eps,\eps_1)\leq x_0(\s)(\eps+\eps_1)$, we have by \eqref{GHform} that 
\begin{align*}
-I_{\M}(K-x_0(\s;\eps,\eps_1))&= -I_{\M}(K-x_0(\s))+O(\eps+\eps_1)\\
&=H(x_0(\s))-I_{\M}(K-x_0(\s))+O(\eps+\eps_1)\\
&\le G_{\M}(\s,K)+O(\eps+\eps_1).
\end{align*}
Hence, by \eqref{outregion} and \eqref{errregion}, we have
\begin{equation}
 \mathscr{I}_{\be} \les \be^{-\frac{1}{2}}e^{O(\eps^{-1})} e^{O(\eps_1+\eps)\be^{-\frac12}} e^{G_{\M}(\s,K)\be^{-\frac{1}{2}}}, 
\end{equation}
which implies that 
\begin{align}\label{SCRILOG}
\limsup_{\be\to0}\be^{\frac12}\log \mathscr{I}_{\be}\leq G_{\M}(\s,K)+C(\eps+\eps_1)
\end{align}
for some constant $C$.
Moreover, since $A_{\g}(K\be^{-\frac 12}-\|u\|_{L^2}^{2}, \be, (1+\eps_1)\s)_{+}=0$ outside $M_{\be,K}\subseteq M_{\be,K+\eps}$, it follows from \eqref{EAE} with $E=M_{\be,K+\eps}$ that the expectation in (iii) is equal to
\begin{align} \label{LongToLog}
e^{q\be^{-\frac12}I_{\M}(K)}\big(\mathscr{I}_{\be}+\mu_{\be}(M_{\be,K+\eps})\big)+\mu_{\be}(M_{\be,K+\eps}^{c}).
\end{align}
We have that 
$$ \limsup_{\be\to0}\be^{\frac12}\log \mu_{\be}(M_{\be,K+\eps}) \leq -I_{\M}(K+ \eps ) \le -I_{\M}(K) + C\eps < G_{\M}(\s,K) $$
for $\eps$ small enough%
. Therefore, 
\begin{align*}
\limsup_{\be\to0} \be^\frac12 \log\Big[e^{q\be^{-\frac12}I_{\M}(K)}\big(\mathscr{I}_{\be}+\mu_{\be}(M_{\be,K+\eps})\big)\Big] \le \frac{1+\eps}{1-2\eps} I_{\M}(K) + G_{\M}(\s,K) + C(\eps+\eps_1) > 0,
\end{align*}
since $(\s,K)$ is inadmissible. Moreover, since $\mu_{\be}(M_{\be,K+\eps}^{c}) < 1$, the same holds for $\limsup_{\be\to0}  \be^\frac12 \log(\eqref{LongToLog})$, from which (iii) follows.
\end{proof}

\subsection{Lower bound}\label{SUBSEC:lower}

In this subsection, we establish the lower bound for the partition function.

\begin{proposition}\label{PROP:lower}
Fix $K,\s>0$ and let $\ld\geq 0$ be such that\footnote{This implies that $\frac{c_{\M}}{2\sqrt{1+2\ld}}<K$.}
\begin{align}
K-\tfrac{c_{\M}}{2\sqrt{1+2\ld}} >x_{0}(\s). \label{ldK5}
\end{align}
Then, for any $\be>0$ sufficiently small, we have
\begin{align}
\log Z_{\be,\s ,K}  \geq \be^{-\frac{1}{2}} \Big\{ \be^{\frac 12}A\big(  (K-\tfrac{c_{\M}}{2\sqrt{1+2\ld}})\be^{-\frac 12},\be,\s \big)_{+} - I_{\M}\big(\tfrac{c_{\M}}{2\sqrt{1+2\ld}}\big) -c\eps \Big\} + C(K,\s,\eps,\ld),
\label{Zlower}
\end{align}
where $0<\eps\ll 1$ is arbitrary, and $c=c(K,\s)>0$ is a constant independent of $\eps$ and $\be$, while $C(K,\s,\eps,\ld)\in\R$ does not depend on $\be$. \end{proposition}
As we need a number of preliminary results, we postpone the proof of Proposition~\ref{PROP:lower} to the end of this section.
To avoid repetition, the formulas in this subsection are written only for $\M=\CC$. They also hold for $\M=\R$, after the straightforward modifications.

We first recall some facts from Section \ref{SEC:2}. Given $L,\be,\s>0$, 
\begin{align}
Q_{\be}(x) : = L\be^{-\frac 12}\s^{\frac 12} Q(L \be^{-\frac{1}{2}}\s x) \label{Qbe2}
\end{align}
is an optimiser for $A(L\be^{-\frac 12} , \be ,\s)$ which is positive, even and exponentially decaying as $|x|\to \infty$. By viewing $\T \sim [-\frac 12, \frac 12]$, we may see the restriction of $Q_{\be}$ onto $[-\frac 12, \frac 12]$ as a function on the circle. It then follows from \eqref{Qbe2} and the exponential decay of $Q$ that for any $1\leq p<\infty$, 
\begin{align}
\begin{split}
 \|Q_{\be}\|_{L^p(\T)}^{p}  & =  \int_{-\frac 12}^{\frac 12} |Q_{\be}(x) |^{p} dx  \\
 & = \int_{\R}  |Q_{\be}(x) |^{p} dx -L^{p-1}\be^{-\frac{p-1}{2}}\s^{\frac{p}{2}-1} \int_{|x|>\frac{1}{2}L\be^{-\frac 12}\s} |Q(x)|^{p} dx \\
 & = \|Q_{\be}\|_{L^p(\R)}^{p} +O( e^{-CL\be^{-\frac 12}})
 \end{split} \label{QbeLp}
\end{align}
for some $C=C(\s,p)>0$. We also note that for any $0\leq s\leq 1$, there is a constant $C>0$ only depending on $s$, such that 
\begin{align}
\| Q_{\be} \|_{\dot{H}^{s}(\T)}^2 \leq C \|Q_{\be}\|_{\dot{H}^{s}(\R)}^2 = CL\be^{-\frac 12} (L\be^{-\frac 12} \s)^{2s}\|Q\|_{\dot{H}^{s}(\R)}^2. \label{QbeHs}
\end{align}
See for instance \cite[Remark 2.4]{LW}.

We will use the variational formula (Lemma~\ref{LEM:var3}) with respect to the tilted Gaussian measure $\mu_{\be,\ld}$, $\ld>-\frac 12$, with the notation of Subsection~\ref{SUBSEC:tilted} (see \eqref{YW}, \eqref{Wickld5}, \eqref{abeld5}, and Lemma~\ref{LEM:Drld}).
Note that under the assumption \eqref{ldK5},  
\begin{align}
\sup_{\ld>\frac{c_{\M}^2-4K^2}{8K^2}}(1+2\ld)^{-\frac{1}{2}} \leq C(K)<\infty \label{ldbd}
\end{align}
for some constant $C(K)>0$.

We define 
\begin{align}
R_{\be,\ld}(u)  : = \s \be \int_{\T} :\! |u|^{4}\! :_{\ld} dx. \label{Rbeld}
\end{align}
Then, as in \eqref{RR2}, on the event $\{ \int_{\T} |u|^2 dx \leq K\be^{-\frac 12}\}$, we have 
\begin{align}
\bigg| \s \be \int_{\T} |u|^4 dx  -R_{\be,\ld}(u)\bigg|  \les \s \big( K \be^{\frac 12} a_{\be,\ld}+(\be^{\frac{1}{2}}a_{\be,\ld})^2 \big) \les \s ( K^2 +(1+2\ld)^{-1}) \label{Rbeld2}
\end{align}
for $\be>0$ sufficiently small.

\begin{proof}[Proof of Proposition~\ref{PROP:lower}]
Fix $K,\s>0$ and $\ld\geq 0$ satisfying \eqref{ldK5}.
By Lemma~\ref{LEM:tilted}, for every $N > 0$, we have 
\begin{align}
\begin{split}
\log Z_{\be,\s,K} & = \log \E_{\mu_{\be}} \bigg[ \exp\bigg( \s \be \int_{\T}|u|^4 dx \bigg)  \ind_{M_{\be,K}}(u)\bigg]  \\
& = \be^{-\frac 12} F_{\be}(\ld)  + \log\E_{\mu_{\be,\ld}} \bigg[ \exp\bigg( \s \be \int_{\T}|u|^4 dx + \ld \|u\|_{L^2}^{2}\bigg)\ind_{M_{\be,K}}(u) \bigg] \\
& \ge \be^{-\frac 12} F_{\be}(\ld)  + \log\bigg(\E_{\mu_{\be,\ld}} \bigg[ \exp\bigg(\Big(\s \be \int_{\T}|u|^4 dx + \ld \|u\|_{L^2}^{2}\Big)\ind_{M_{\be,K}}(u) \\
& \hphantom{\ge \be^{-\frac 12} F_{\be}(\ld)  + \log\bigg(\E_{\mu_{\be,\ld}} \bigg[ \exp\bigg(} -  N \ind_{M_{\be,K}^c}(u)\bigg)\bigg] - e^{-N}\bigg),
\end{split} \label{lower1}
\end{align}
where we recall that $F_{\be}(\ld)$ is defined in \eqref{Fbedef} and that $M_{\be,K}$ is the mass cut-off event in \eqref{MbeK}. We will choose $N$ at the end of the proof, so that  $e^{-N}$ becomes an error term. 
The main goal now is to provide a lower bound on the second term on RHS\eqref{lower1}. 
For this, we use the variational formula (Lemma~\ref{LEM:var3}) with respect to the Gaussian measure $\mu_{\be,\ld}$ to bound the expectation in the last line of \eqref{lower1} from below, and we make a choice of drift $V_{\be}$.

Let $Q_{\be}$ be as defined in \eqref{Qbe2} with 
\begin{align}
L=L(K,\be,\ld)= K-\be^{\frac 12}a_{\be,\ld}. \label{Lchoice}
\end{align}
By first choosing $\ld\geq 0$ satisfying \eqref{ldK5} and then using \eqref{abeld2}, we may choose $\be_0 =\be_0(K,\s,\ld)\ll 1$ such that for all $0<\be \leq \be_0 (K,\s,\ld)$, we have $L>x_{0}(\s)$.

Note that this choice of $L$ is well-defined in view of \eqref{ldK5}.
Namely, $Q_{\be}\in H^{1}(\T)$, satisfies 
\begin{align}
\| Q_{\be}\|_{L^{2}(\R)}^{2} =L\be^{-\frac 12}, \label{Qmass}
\end{align}
and  is an optimiser for $A( L\be^{-\frac 12},\be ,\s)$. 
Given $0<\eps\ll 1$, we define $b=\sqrt{1-\eps}$. Then, recalling the definition of $\EE_{\be,\s,\frac12,\R}$ in \eqref{Adef}, we have 
\begin{align}
\begin{split}
\EE_{\be,\s,\frac12,\R}(bQ_{\be}) &= (1-\eps) A(L\be^{-\frac 12},\be,\s) -\eps b^{2} \be\s \int_{\R}Q_{\be}^{4} dx  \\
& = (1-\eps) A(L\be^{-\frac 12},\be,\s) +O(\eps \be^{-\frac 12}).
\end{split} \label{bQ}
\end{align}

For $t\in [0,1]$, we choose 
\begin{align}
V_{\be}(t,x) = t bQ_{\be}(x),
\end{align}
where we view $Q_{\be}$ as a function on the circle. Note that $V_{\be}$ is deterministic and as $Q_{\be}\in H^{1}(\T)$, $V_{\be}\in \mathbb{H}^{1}_{a}$.
Let
\begin{align*}
F_{\be,\ld}:=\bigg\{\int_{\T}|Y_{\be,\ld}+bQ_{\be}|^2dx\leq K\be^{-\frac12}\bigg\},
\end{align*}
and
\begin{align}
\Xi_N:=\E\Big[\big(N+\ld\,\|Y_{\be,\ld}+bQ_{\be}\|_{L^2(\T)}^2\big)\ind_{F_{\be,\ld}^{c}}\Big]. \label{XiNdef}
\end{align}
Since
\begin{align*}
& \Big(\s \be \int_{\T}|u|^4 dx + \ld \|u\|_{L^2}^{2}\Big)\ind_{M_{\be,K}}(u) -  N \ind_{M_{\be,K}^c}(u) \\
& = \bigg(\s\be\int_{\T}|u|^4dx\bigg)\ind_{M_{\be,K}}(u)+\ld\|u\|_{L^2}^2-\big(N+\ld\,\|u\|_{L^2}^2\big)\ind_{M_{\be,K}^{c}}(u),
\end{align*}
it follows from Lemma~\ref{LEM:var3}, \eqref{Rbeld}, and \eqref{Rbeld2} that
\begin{align}
\begin{split}
 & \log\E_{\mu_{\be,\ld}} \bigg[ \exp\bigg(\Big(\s \be \int_{\T}|u|^4 dx + \ld \|u\|_{L^2}^{2}\Big)\ind_{M_{\be,K}}(u) -  N \ind_{M_{\be,K}^c}(u)\bigg)\bigg]  \\
 & \geq \E \bigg[ R_{\be,\ld}(Y_{\be,\ld}+bQ_{\be})\ind_{F_{\be,\ld}} + \ld \|Y_{\be,\ld}+bQ_{\be}\|_{L^{2}(\T)}^{2}  \\
 & \hphantom{XXXXX}-\tfrac{1}{2} (1+2\ld) \| b Q_{\be}\|_{L^2(\T)}^{2}  - \tfrac{1}{2} \be \| b Q_{\be}\|_{\dot{H}^{1}(\T)}^{2} \bigg] -\Xi_N + C(\s,K,\ld),
 \end{split} \label{lower2}
\end{align}
where, by \eqref{Rbeld2}, $C(\s,K,\ld)\in\R$ does not depend on $\be>0$. As $Y_{\be,\ld}(x)$ is a mean-zero random variable for each fixed $x\in \T \sim [-\frac 12,\frac 12]$, we have 
\begin{align*}
\E[ \jb{Y_{\be,\ld}, Q_{\be}}_{L^2(\T)}]=0,
\end{align*}
and thus, it follows from \eqref{lower2}, \eqref{QbeLp}, and \eqref{QbeHs} that
\begin{align}
& \log\E_{\mu_{\be,\ld}} \bigg[ \exp\bigg(\Big(\s \be \int_{\T}|u|^4 dx + \ld \|u\|_{L^2}^{2}\Big)\ind_{M_{\be,K}}(u) -  N \ind_{M_{\be,K}^c}(u)\bigg)\bigg] \notag \\
& \geq \E\Big[ R_{\be,\ld}(Y_{\be,\ld}+bQ_{\be})\ind_{F_{\be,\ld}}\Big] \notag \\
& \hphantom{X} + \ld a_{\be,\ld} -\tfrac{b^2}{2} \|Q_{\be}\|_{H^1_{\be}(\R)}^{2} +C(\s,K,\ld) +O(e^{-cK\be^{-\frac 12}}) -\Xi_N. \label{lower3}
\end{align}
We focus now on the first term on RHS\eqref{lower3}, for which we need to (1) control the term $R_{\be,\ld}$, and (2) deal with the mass cut-off.
Using the expansion
\begin{align}
\begin{split}
R_{\be, \ld} (Y_{\be,\ld} + bQ_{\be} )  & = 
 \s\be \int_{\T}  :\! |Y_{\be,\ld}|^4 \!:_{\ld}   dx
+ 4\s\be \int_{\T}  \Re\big(:\! |Y_{\be,\ld}|^2 Y_{\be,\ld} \!:_{\ld}\big)  b Q_{\be}  \, dx \\
&\hphantom{X}
+4\s \be \int_{\T}  :\! |Y_{\be,\ld}|^2 \!:_{\ld}  (bQ_{\be})^2 \, dx
+2\s \be \int_{\T}  \Re\big(Y_{\be,\ld}^2\big)  (bQ_{\be})^2 \, dx
\\
&\hphantom{X}
+ 4\s \be \int_{\T} \Re\big(Y_{\be,\ld}\big)  (bQ_{\be})^3 \, dx
+ b^{4}\s \be \int_{\T} Q_{\be}^4 \, dx,
\end{split}
\label{RR3be}
\end{align}	
 the (deterministic) estimates in Lemma~\ref{LEM:Dr1}, \eqref{QbeLp} and \eqref{QbeHs}, we have 
\begin{align}
\bigg|R_{\be, \ld} (Y_{\be,\ld} + bQ_{\be} )  -b^{4}\s \be \int_{\R} Q_{\be}^4 \, dx \bigg| & \leq C(\dl) X_{\be,\ld} +  \dl \| \be^{\frac 14}Q_{\be}\|_{H^{\frac 12}(\T)}^{2}  +C \| \be^{\frac 14}Q_{\be}\|_{L^2 (\T)}^{8} \notag\\
& \leq C(\dl)X_{\be,\ld}  +C\dl L^2 \s \|Q\|_{\dot{H}^{\frac 12}}^{2} \be^{-\frac 12} + C\jb{L}^{4} +O( e^{-CL\be^{-\frac 12}}),
 \label{Rbdbelow}
\end{align}
for any $\dl>0$ and where
\begin{align}
\begin{split}
X_{\be,\ld} & : = \| \be^{\frac 14}Y_{\be,\ld}\|_{L^7}^{7} + \|\be^{\frac{1}{2}} :\! |Y_{\be,\ld}|^{2} \!:_{\ld} \|_{L^3}^{3} + \|\be^{\frac{1}{2}} Y_{\be,\ld}^{2} \|_{L^3}^{3} \\
& \hphantom{: =} + \|\be^{\frac 34}:\! |Y_{\be,\ld}|^2Y_{\be,\ld}\!:_{\ld}\|_{L^2}^{2}  + \be\bigg| \int_{\T} :\! |Y_{\be,\ld}|^{4} \! :_{\ld}  dx \bigg|.
\end{split} \label{Xdef}
\end{align}
The estimate \eqref{Rbdbelow} will be sufficient. 

We now move on to handling the mass cut-off. Recall that 
\begin{align*}
F_{\be, \ld} = \bigg\{ \int_{\T} |Y_{\be,\ld}+bQ_{\be}|^2 dx \leq K\be^{-\frac 12}\bigg\}.
\end{align*}
By expanding the square in the above and using \eqref{Lchoice}, \eqref{Qmass}, and \eqref{Wickld5} we see that 
\begin{align}
F_{\be,\ld} \supseteq\bigg\{  \int_{\T} :\! |Y_{\be,\ld}|^{2} \!:_{\ld}dx +2b \,\Re\int_{\T} Q_{\be} Y_{\be,\ld}dx \leq \eps (K-\be^{\frac 12}a_{\be,\ld})\be^{-\frac 12}   \bigg\}. 
\end{align}
Therefore, 
\begin{align}
\begin{split}
\mathbb{P}(F_{\be,\ld}^{c})  \leq&\, \mathbb{P} \bigg( \bigg| \be^{\frac 12}\int_{\T} :\! |Y_{\be,\ld}|^{2} \!:_{\ld}dx \bigg| \geq  \tfrac{\eps}{2} (K-\be^{\frac 12}a_{\be,\ld})\bigg) \\
& + \mathbb{P} \bigg(  \bigg| \be^{\frac 12}\int_{\T} Q_{\be} Y_{\be,\ld}dx \bigg| \geq  \tfrac{\eps}{4b} (K-\be^{\frac 12}a_{\be,\ld}) \bigg). 
\end{split} \label{prob1}
\end{align}
It follows from \eqref{L2probY} and \eqref{ldbd} that 
\begin{align}
 \mathbb{P} \bigg( \bigg| \be^{\frac 12}\int_{\T} :\! |Y_{\be,\ld}|^{2} \!:_{\ld}dx \bigg| \geq  \tfrac{\eps}{2} (K-\be^{\frac 12}a_{\be,\ld})\bigg) \leq \exp( -C(K,\eps)(K- \tfrac{c_{\M}}{2\sqrt{1+2\ld}})\be^{-\frac{1}{4}}) \label{prob12}
\end{align}
for some constant $C(K,\eps)>0$. Now by \eqref{YW}, \eqref{ldbd}, \eqref{QbeLp} and \eqref{Qbe2}, 
\begin{align*}
\E\bigg[ \bigg|\be^{\frac 12}\int_{\T} Y_{\be,\ld}(x) Q_{\be}(x) dx \bigg|^{p} \bigg] & =\E\bigg[ \bigg|\sum_{n\in \Z} \bigg( \int_{\T} \frac{\be^{\frac 12} Q_{\be}(x)e_{n}(x)}{\jb{n}_{\be,\ld}}dx \bigg) g_{n} \bigg|^{p} \bigg] \\
& \les p^{\frac p2} \E\bigg[ \bigg|\sum_{n\in \Z} \bigg( \int_{\T} \frac{\be^{\frac 12} Q_{\be}(x)e_{n}(x)}{\jb{n}_{\be,\ld}}dx \bigg) g_{n} \bigg|^{2} \bigg]^{\frac p2} \\
& \les p^{\frac p2} \bigg( \sum_{n\in \Z}\frac{1}{\jb{n}_{\be,\ld}^2} \bigg| \int_{\T} \be^{\frac 12}Q_{\be}(x) e_n (x) dx \bigg|^{2} \bigg)^{\frac p2} \\
& \les  p^{\frac p2} \bigg( \sum_{n\in \Z}\frac{1}{\jb{n}_{\be,\ld}^2} \|\be^{\frac 12}Q_{\be}\|_{L^1(\R)}^{2} \bigg)^{\frac p2} \\
& \les (pC(K)\be^{\frac 14})^{\frac{p}{2}},
\end{align*}
for any $1\leq p<\infty$. It then follows that 
\begin{align}
 \mathbb{P} \bigg( \bigg| \be^{\frac 12}\int_{\T} Q_{\be} Y_{\be,\ld}dx \bigg| \geq   \tfrac{\eps}{4b} (K-\be^{\frac 12}a_{\be,\ld})\bigg) \leq \exp( -C(K,\eps)(K- \tfrac{c_{\M}}{2\sqrt{1+2\ld}})\be^{-\frac{1}{4}}). \label{prob22}
\end{align}
Combining \eqref{prob12} and \eqref{prob22}, we get from \eqref{prob1} that 
\begin{align}
\mathbb{P}(F_{\be,\ld}^{c})  \leq \exp( -C(K,\eps)(K- \tfrac{c_{\M}}{2\sqrt{1+2\ld}})\be^{-\frac{1}{4}}). \label{probAc}
\end{align}

Returning to \eqref{lower3}, using \eqref{Rbdbelow}, \eqref{Xdef}, Lemma~\ref{LEM:Drld} and \eqref{abeld5}, \eqref{probAc} and choosing $\dl=\dl(K,\s, \eps)>0$ sufficiently small, we get 
\begin{align}
& \log\E_{\mu_{\be,\ld}} \bigg[ \exp\bigg(\Big(\s \be \int_{\T}|u|^4 dx + \ld \|u\|_{L^2}^{2}\Big)\ind_{M_{\be,K}}(u) -  N \ind_{M_{\be,K}^c}(u)\bigg)\bigg] \notag \\
&\geq  b^{4} \s \be \int_{\R}Q_{\be}^{4}dx   - \frac{b^2}{2}\|Q_{\be}\|_{H_{\be}^{1}(\R)}^{2} -C\dl L^2 \s \|Q\|_{\dot{H}^{\frac 12}}^{2} \be^{-\frac 12} \notag \\
& \hphantom{X} +\ld a_{\be,\ld} + C(K,\s,\eps,\dl) -\Xi_N \notag \\
& \geq (1-\eps) A( L\be^{-\frac 12},\be, \s)_{+} +\ld a_{\be,\ld} -c \eps \be^{-\frac 12}+ C(K,\s,\eps) -\Xi_N . \label{lower4}
\end{align}
Recall from \eqref{Arescale} and \eqref{Lchoice} that 
\begin{align}
A( L\be^{-\frac 12},\be, \s)_{+} \les_{K,\s} \be^{-\frac{1}{2}}. \label{lower5}
\end{align}
It remains to estimate $\Xi_N$. By \eqref{Ybds} (with $p=4$ and $r=2$), \eqref{Qmass}, $\|bQ_{\be}\|_{L^2(\T)}^2\leq \|Q_{\be}\|_{L^2(\R)}^2$, and $L\leq K$, we have
\begin{align*}
\E\big[\|Y_{\be,\ld}+bQ_{\be}\|_{L^2(\T)}^4\big]\leq 8\big(C_{4,2,\ld}+K^2\big)\be^{-1}\leq C(K,\ld)\be^{-1}.
\end{align*}
Hence, by Cauchy--Schwarz and \eqref{probAc}, we have
\begin{align}
\begin{split}
\Xi_N & \leq N\,\mathbb{P}(F_{\be,\ld}^{c})+|\ld|\,\E\big[\|Y_{\be,\ld}+bQ_{\be}\|_{L^2(\T)}^4\big]^{\frac12}\,\mathbb{P}(F_{\be,\ld}^{c})^{\frac12} \\
& \leq C(K,\ld)\big(N+\be^{-\frac 12}\big)\exp\Big( -\tfrac12 C(K,\eps)\big(K- \tfrac{c_{\M}}{2\sqrt{1+2\ld}}\big)\be^{-\frac{1}{4}}\Big).
\end{split} \label{XiNbd}
\end{align}
We now choose $N=\be^{-1}$. Inserting \eqref{XiNbd} in \eqref{lower4}, up to changing the constant $C(K,\s,\eps)$, for $\be \ll 1$ we obtain 
\begin{align}
& \log\E_{\mu_{\be,\ld}} \bigg[ \exp\bigg(\Big(\s \be \int_{\T}|u|^4 dx + \ld \|u\|_{L^2}^{2}\Big)\ind_{M_{\be,K}}(u) -  N \ind_{M_{\be,K}^c}(u)\bigg)\bigg] \notag \\
&\ge (1-\eps) A( L\be^{-\frac 12},\be, \s)_{+} +\ld a_{\be,\ld} -c \eps \be^{-\frac 12}+ C(K,\s,\eps).
\end{align}
Inserting this into \eqref{lower1}, since $\be^{-1} \gg \be^{-\frac12}$, in view of \eqref{Arescale}, up to increasing $c$ we obtain that 
$$ \log Z_{\be,\s,K} \ge 
\be^{-\frac 12} F_{\be}(\ld)  + (1-\eps) A( L\be^{-\frac 12},\be, \s)_{+} +\ld a_{\be,\ld} -c \eps \be^{-\frac 12}+ C(K,\s,\eps). $$

Finally, \eqref{Zlower} follows from the last display by using \eqref{lower5}, \eqref{Fbe}, \eqref{FbeC}, \eqref{Rbebd}, \eqref{tiltedL2}, \eqref{abeld2}, \eqref{ALip}, and \eqref{IMvar}, which completes the proof of Proposition~\ref{PROP:lower}.
\end{proof}

\subsection{Proof of Proposition~\ref{THM:Z}}\label{SEC:ZBEA}
Fix $\s>0$ and let $K_{c,\M}(\s)$ be as in Proposition~\ref{LEM:maxima}, so that $(\s,K)$ is $\be$-finite if and only if $K<K_{c,\M}(\s)$, and $\be$-infinite if and only if $K>K_{c,\M}(\s)$.
First suppose that $K<K_{c,\M}(\s)$. Then, combining \eqref{Zupperbd} with Proposition~\ref{PROP:upper}, we have 
\begin{align*}
\limsup_{\be \to 0} \wt{Z}_{\be,\s,K} \leq C(K,\s,\eps) <\infty .
\end{align*}
This establishes \eqref{THMZ1}. 

The $\be$-infinite case is a consequence of the following more precise statement, which holds for all inadmissible pairs $(\s,K)$ (see Definition~\ref{DEF:admis}), and which will also be used in Sections~\ref{SEC:convabove0} and~\ref{SEC:convabove}. For $K>0$, we let $\mathaccent"7D Z_{\be,\s,K}$ be as in \eqref{ZK}, i.e.
\begin{align*}
\mathaccent"7D Z_{\be,\s,K}=\E_{\mu_{\be}}\bigg[\exp\bigg(\bigg(\s\be\int_{\T}|u|^4dx+\be^{-\frac12}I_{\M}(K)\bigg)\ind_{M_{\be,K}}(u)\bigg)\bigg].
\end{align*}
Note that, when $K\geq\frac{c_{\M}}{2}$, we have $I_{\M}(K)=0$, and so $\mathaccent"7D Z_{\be,\s,K}=\wt{Z}_{\be,\s,K}$.

\begin{proposition}\label{PROP:ZGK}
Let $(\s,K)$ be inadmissible, let $0<\eps_1\leq\eps\ll1$, depending on $\s$ and $K$, let $\wt{\s}:=(1+\eps_1)\s$, and define
\begin{align}
Z_{\be;A} = Z_{\be;A}(\s,K,\eps,\eps_1):=\E_{\mu_{\be}}\Big[\exp\Big(A_{\frac{1-\eps}{2}}(K\be^{-\frac12}-\|u\|_{L^2}^2,\be,\wt{\s})_{+}+\be^{-\frac12}I_{\M}(K)\ind_{M_{\be,K+\eps}}(u)\Big)\Big]. \label{ZbeAdef}
\end{align}
Then, there exists $\be_1=\be_1(\s,K,\eps,\eps_1)>0$ such that, for all $0<\be<\be_1$, we have
\begin{align}
\log\mathaccent"7D Z_{\be,\s,K}=\big(G_{\M}(\s,K)+I_{\M}(K)\big)\be^{-\frac12}+O(\eps\be^{-\frac12})=\log Z_{\be;A}+O(\eps\be^{-\frac12}), \label{ZrateK}
\end{align}
where the implicit constants depend only on $\s$ and $K$. Moreover,
\begin{align}
\lim_{\be\to0}\be^{\frac12}\log\big(e^{\be^{-\frac12}I_{\M}(K)}Z_{\be,\s,K}\big)=G_{\M}(\s,K)+I_{\M}(K)>0; \label{ZrateK2}
\end{align}
and in particular, 
$$\lim_{\be\to0}\be^{\frac12}\log Z_{\be,\s,K}=G_{\M}(\s,K).$$
\end{proposition}

\begin{proof}
Let $(\s,K)$ be inadmissible. By Proposition~\ref{PROP:admthr}, the maximum in the definition \eqref{G} of $G_{\M}(\s,K)$ is attained at some $x_0<x_{1}(\s,K)<K$. By \eqref{K-x1}, we have that  $K-x_1(\s,K) <\frac{c_{\M}}{2}$. We then choose $\ld>0$ such that
\begin{align*}
\frac{c_{\M}}{2\sqrt{1+2\ld}} = K-x_{1}(\s,K),
\end{align*}
which satisfies \eqref{ldK5} since $x_1(\s,K)>x_0(\s)$. Then, it follows from \eqref{HtoA} and \eqref{GHform} that
\begin{align*}
 \be^{\frac 12}A\big(  (K-\tfrac{c_{\M}}{2\sqrt{1+2\ld}})\be^{-\frac 12},\be,\s \big)_{+} - I_{\M}\big(\tfrac{c_{\M}}{2\sqrt{1+2\ld}}\big) = H(x_1)-I_{\M}(K-x_1) = G_{\M}(\s,K).
\end{align*}
Thus, since $\ld$ depends only on $\s$ and $K$, the lower bound \eqref{Zlower} yields
\begin{align}
\log Z_{\be,\s,K}\geq\big(G_{\M}(\s,K)-c\eps\big)\be^{-\frac12}-C(K,\s,\eps) \label{ZGKlower}
\end{align}
for all $\be>0$ sufficiently small, where $c=c(K,\s)>0$ does not depend on $\eps$. Moreover, by \eqref{expind} (see \eqref{ZZtildes} and \eqref{ZZK}), we have
\begin{align}
e^{\be^{-\frac12}I_{\M}(K)}Z_{\be,\s,K}\leq\mathaccent"7D Z_{\be,\s,K}, \label{ZZKleq}
\end{align}
and so 
\begin{align}
\log\mathaccent"7D Z_{\be,\s,K}\geq\big(G_{\M}(\s,K)+I_{\M}(K)-c\eps\big)\be^{-\frac12}-C(K,\s,\eps). \label{ZKlowerb}
\end{align}

Next, on the event $\{\|u\|_{L^2}^2\leq(K-x_1)\be^{-\frac12}\}\subseteq M_{\be,K}\subseteq M_{\be,K+\eps}$, by the monotonicity of $L\mapsto A_{\frac{1-\eps}{2}}(L,\be,\s)_{+}$, by \eqref{Arescale}, \eqref{AA01}, and by \eqref{HtoA}, we have 
$$A_{\frac{1-\eps}{2}}(K\be^{-\frac12}-\|u\|_{L^2}^2,\be,\wt{\s})_{+}\geq A_{\frac12}(x_1\be^{-\frac12},\be,\s)_{+}=\be^{-\frac12}H(x_1).$$ Hence, by \eqref{MbKmeas} with $K-x_1\in(0,\frac{c_{\M}}{2})$ in place of $K$, and by the formula for $G_\M$ \eqref{GHform},
\begin{align}
\log Z_{\be;A}&\geq\be^{-\frac12}\big(H(x_1)+I_{\M}(K)\big)+\log\mu_{\be}\big(M_{\be,K-x_1}\big)\nonumber\\
&\geq\big(G_{\M}(\s,K)+I_{\M}(K)\big)\be^{-\frac12}-\tfrac14|\log\be|-C(K,\s) \label{ZbeAlower}
\end{align}
for all $\be>0$ sufficiently small.

As for the upper bounds, if $K\geq\frac{c_{\M}}{2}$, then $\mathaccent"7D Z_{\be,\s,K}=\wt{Z}_{\be,\s,K}$, and we apply \eqref{Zupperbd} in Proposition~\ref{PROP:Upper}.
If instead $K<\frac{c_{\M}}{2}$, we apply \eqref{ZKupper}  with $\eps_5=\eps$. In both cases, we obtain
\begin{align}
& \limsup_{\be\to0}\be^\frac12 {\log\mathaccent"7D Z_{\be,\s,K}} \nonumber\\
 &\le \limsup_{\be\to0}\be^\frac12\log\E_{\mu_{\be}}\bigg[ \exp\bigg(q A_{\g}(K\be^{-\frac 12}-\|u\|_{L^2}^{2}, \be, (1+\eps_1)\s)_{+}\nonumber\\
 &\hphantom{\le \limsup_{\be\to0}\be^\frac12\log\E_{\mu_{\be}}\bigg[ \exp\bigg(}+q\be^{-\frac12}I_{\M}(K)\ind_{M_{\be,K+\eps}}(u)\bigg)\bigg] + O(\eps)\nonumber\\
 &\le G_{\M}(\s,K)+I_{\M}(K)+O(\eps), \label{ZKupperb}
\end{align}
in view of Proposition~\ref{PROP:upper}\,(iii). Moreover, since $q\geq 1$, by Proposition~\ref{PROP:upper}\,(iii) once again,  
\begin{align}
\limsup_{\be\to0}\be^{\frac12}\log Z_{\be;A}\leq G_{\M}(\s,K)+I_{\M}(K)+O(\eps). \label{ZbeAupper}
\end{align}

Combining the lower bounds \eqref{ZGKlower}, \eqref{ZKlowerb}, and \eqref{ZbeAlower} with the upper bounds \eqref{ZKupperb} and \eqref{ZbeAupper} (and with \eqref{ZZKleq}), together with the arbitrariness of $\eps$, we obtain \eqref{ZrateK}  and \eqref{ZrateK2}.
\end{proof}

\begin{corollary}\label{COR:Zinfty}
If $(\s,K)$ is $\be$-infinite, namely, if $K>K_{c,\M}(\s)$, then \eqref{THMZ2} holds.
\end{corollary}

\begin{proof}
Suppose that $K>K_{c,\M}(\s)$. Then, by Proposition~\ref{LEM:maxima}, we have
\begin{align}
G_{\M}(\s,K) >0. \label{Gpos}
\end{align}
In particular, since $K>K_{c,\M}(\s)>x_0(\s)$ and $I_{\M}(K)\geq0$, the pair $(\s,K)$ is inadmissible, and so, by \eqref{ZrateK2}, we have $\lim_{\be\to0}\be^{\frac12}\log Z_{\be,\s,K}=G_{\M}(\s,K)>0$. Hence, \eqref{THMZ2} follows from $\wt{Z}_{\be,\s,K}\geq Z_{\be,\s,K}$.
\end{proof}

This completes the proof of Proposition~\ref{THM:Z}.

\section{Below the threshold: the low mass case}\label{SEC:low}

In this section, we fix $(\s,K)$ admissible such that $0<K\leq\frac{c_{\M}}{2}$. 
 Recall the measure $\rho_{\be,\s,K}$ we are working with:
\begin{align*}
d\rho_{\be,\s, K}(u)=Z_{\be,\s,K}^{-1} \exp\bigg( \be \s \int_{\T} |u|^4 dx \bigg) \ind_{M_{\be,K}}d\mu_{\be}(u),
\end{align*}
where 
\begin{align}
M_{\be,K} : = \bigg\{ \int_{\T} |u|^2 dx \leq K\be^{-\frac 12}\bigg\} \label{MbeK}
\end{align}
is the mass cut-off event. The goal in this section will be to prove the following convergence result.

\begin{theorem}\label{THM:K12}
Let $\M=\R$ or $\M=\CC$, $\s>0$, and $0<K\leq\frac{c_{\M}}{2}$ be such that $(\s,K)$ is admissible in the sense of Definition~\ref{DEF:admis}, namely, by Proposition~\ref{PROP:admthr}, 
\begin{align*}
0 <K<\min\big( \frac{c_{\M}}{2}, K_{*,\M}(\s)\big)
\end{align*}
 or $K=\frac{c_{\M}}{2}<K_{c,\M}(\s)$, where $K_{*,\M}(\s)$ is as in \eqref{Kstar}. Then for any $\dl> 0$, $\rho_{\be,\s, K}$ converges weakly in $H^{-\frac 12-\dl}(\T)$ to the white noise with covariance $\big(\frac{2K}{c_{\M}}\big)^{2}$.
\end{theorem}

\subsection{Convergence when $K<\frac{c_{\M}}{2}$}

In this subsection, our goal is to prove Theorem~\ref{THM:K12} when $K<\frac{c_{\M}}{2}$. We then consider the case $K=\frac{c_{\M}}{2}$ in Subsection~\ref{SEC:KcM2}.

Fix $(\s,K)$ as in Theorem~\ref{THM:K12}.
We define a new pair $(\wt{\s},\wt{K})$ by
\begin{align}
\wt{\s} = 
\big(\tfrac{2K}{c_{\M}}\big)^2 \s
\quad \text{and} \quad \wt{K} = \tfrac{c_{\M}}{2}. \label{wtpair}
\end{align}
The following lemma shows that the pair $(\s, K)$ is admissible if and only if the pair $(\wt{\s}, \wt{K})$ is admissible.

\begin{lemma}\label{LEM:admisscale}
Let $0<K\leq \frac{c_{\M}}{2}$ and $\s>0$. Then, the pair $(\s,K)$ is admissible in the sense of Definition~\ref{DEF:admis} (namely, it satisfies the conditions of Theorem~\ref{THM:K12}) if and only if the pair $(\wt{\s}, \wt{K})$, defined in \eqref{wtpair}, is admissible. Moreover, in this case, the pair $(p\wt{\s}, \wt{K})$ is also admissible for any $p>1$ sufficiently close to $1$.
\end{lemma}

\begin{proof}
Since $\wt K=\frac{c_{\M}}{2}$, we have $\sqrt{3\wt K^2-3c_{\M}\wt K+c_{\M}^2}=\frac{c_{\M}}{2}$ in \eqref{scritK}, and hence
\begin{align*}
x_{0,\textup{crit}}(\wt{K}) = \frac{c_{\M}}{3\sqrt3} \qquad \text{and} \qquad \s_{\textup{crit}}(\wt{K}) = \frac{3\sqrt3}{\sqrt{2A_0}\,c_{\M}}.
\end{align*}
By Proposition~\ref{PROP:admthr} and \eqref{scritKset}, as $\wt{K}=\frac{c_{\M}}{2}$, the pair $(\wt{\s}, \wt{K})$ is admissible if and only if $\wt{\s}<\s_{\textup{crit}}(\wt{K})$, that is, since $x_0(\s)=\frac{1}{\s\sqrt{2A_0}}$ by \eqref{x0}, if and only if
\begin{align*}
x_0(\wt\s)=\Big(\frac{c_{\M}}{2K}\Big)^2x_0(\s)>\frac{c_{\M}}{3\sqrt3}
\qquad \Longleftrightarrow \qquad K<K_{*,\M}(\s),
\end{align*}
where $K_{*,\M}(\s)$ is as in \eqref{Kstar}. If $K<\frac{c_{\M}}{2}$, then, by Proposition~\ref{PROP:admthr}, the last condition holds if and only if $(\s,K)$ is admissible, while if $K=\frac{c_{\M}}{2}$, then $(\wt\s,\wt K)=(\s,K)$. This proves the first claim. As the inequality $\wt\s<\s_{\textup{crit}}(\wt K)$ is strict, we also have $p\wt\s<\s_{\textup{crit}}(\wt K)$ for any $p>1$ sufficiently close to $1$, and so $(p\wt\s,\wt K)$ is admissible by Proposition~\ref{PROP:admthr} and \eqref{scritKset}.
\end{proof}

We now rewrite the measure without the potential energy contribution in terms of a suitable tilted Gaussian measure.

\begin{lemma}\label{LEM:tiltcond}  
Let $\ld>-\frac{1}{2}$ be chosen such that 
\begin{align}
\frac{c_{\M}}{2\sqrt{1+2\ld}} = K. \label{ldK}
\end{align}
Then, for any $\be>0$ and $G$ measurable with $G\ind_{M_{\be,K}}\in L^1(d\mu_{\be})$, we have 
\begin{align}
\frac{\E_{\mu_{\be}}\big[ G(u) \ind_{M_{\be,K}}\big]}{\mu_{\be}(M_{\be,K})}  =  \frac{\E_{\mu_{\be,\ld}}\Big[ G(u) e^{\ld \wick_{\be,\ld}(u) } \ind_{\{  \wick_{\be,\ld}(u)\leq -\C(\be,\ld)\be^{-\frac12}\}} \Big]}{ \E_{\mu_{\be,\ld}}\Big[ e^{\ld \wick_{\be,\ld}(u)} \ind_{\{  \wick_{\be,\ld}(u)\leq -\C(\be,\ld)\be^{-\frac12}\}}  \Big] }, \label{mubtilt}
\end{align}
where $\C(\be,\ld)$ is as in \eqref{abeld2}, and $\wick_{\be,\ld}(u)$ is as in \eqref{Wickld}.
\end{lemma}
\begin{proof}
The proof is immediate from Lemmas~\ref{LEM:tilted} and \ref{LEM:tiltedmass}, and using \eqref{Wickld} with \eqref{tiltedL2}.
\end{proof}

Note that \eqref{ldK} has the unique solution $\ld=\frac12\big(\frac{c_{\M}^2}{4K^2}-1\big)$, which satisfies $\ld\geq 0$ since $K\leq \frac{c_{\M}}{2}$, with $\ld>0$ if and only if $K<\frac{c_{\M}}{2}$.

\begin{lemma}\label{LEM:K12main}
Let $(\s,K)$ satisfy the hypotheses of Theorem~\ref{THM:K12} with $K<\frac{c_{\M}}{2}$, and let $\ld>0$ be given by \eqref{ldK}. Given $\eps_0>0$, let $\mathcal{P}_{\eps_0, \be,\s}$ denote the event
\begin{align}
\mathcal{P}_{\eps_0,\be,\s}= \bigg\{\bigg|  \s \be \int_{\T} |u|^4 dx -\s \be \E_{\mu_{\be,\ld}} \bigg[ \int_{\T} |u|^4 dx \bigg]  \bigg|>\eps_0\bigg\}.
\label{PL4far}
\end{align}
Then, there exist $\wt{\be}_0>0$, $\wt{\eps}_0>0$ and $c>0$, such that for all $0<\be<\wt{\be}_0$ and $0<\eps_0 \leq \wt{\eps}_0$, we have
\begin{align}
\mu_{\be,\ld}( \mathcal{P}_{\eps_0,\be,\s}) \les e^{-c\eps_0\be^{-\frac 18}},  \label{Psetmeasure}
\end{align}
and
\begin{align}
\int e^{\s \be \int_{\T} |u|^4 dx }&e^{\ld  \wick_{\be,\ld}(u)} \ind_{\mathcal{P}_{\eps_0,\be,\s}}\ind_{\{  \wick_{\be,\ld}(u)\leq-\C(\be,\ld)\be^{-\frac12}\}} d\mu_{\be,\ld}(u)  \les e^{ -c\eps_0 \be^{-\frac 18}}.
\label{Psetfar}
\end{align}
\end{lemma}
\begin{proof}

We first prove \eqref{Psetmeasure}. From \eqref{wick4}, with the Wick ordering taken with respect to $\mu_{\be,\ld}$, we have
\begin{align*}
 \s \be \int_{\T} |u|^4 dx -\s \be \E_{\mu_{\be,\ld}} \bigg[ \int_{\T} |u|^4 dx \bigg]
 = \s \be^{\frac14}\cdot\be^{\frac 34} \int_{\T} :\! |u|^{4} \!:_{\ld}  dx  +4\s\, (\be^{\frac12} a_{\be,\ld})\,  \be^{\frac14}\cdot\be^{\frac14}\wick_{\be,\ld}(u),
\end{align*}
where the coefficient $4$ is replaced by $6$ when $\M=\R$. As  $\be^{\frac12}a_{\be,\ld}$ converges as $\be\to0$ by \eqref{abeld5}, it follows from Lemma~\ref{LEM:hyp} and Chebyshev's inequality (as in the proof of \eqref{Dbprob}), that
\begin{align*}
\mu_{\be,\ld}( \mathcal{P}_{\eps_0,\be,\s})\les e^{-c(\eps_0\be^{-\frac14})^{\frac12}}\leq e^{-c\eps_0\be^{-\frac18}}
\end{align*}
for $0<\eps_0\leq1$ and all $\be>0$ sufficiently small, with $c=c(\s,K)>0$. This proves \eqref{Psetmeasure}.

We move on to \eqref{Psetfar}.
First, we note that if the law of a random variable $u$ is $\mu_{\be,\ld}$, then the rescaled random variable $v:=u\sqrt{1+2\ld}$ has law $\mu_{\wt{\be}}$, where $\wt{\be}:= \frac{\be}{1+2\ld}$.
From \eqref{Wickld} and \eqref{tiltedL2}, we have 
\begin{align*}
 \wick_{\be,\ld}\big( \tfrac{v}{\sqrt{1+2\ld}}\big) &= \tfrac{1}{1+2\ld} \int_{\T} |v|^2 dx - \E_{\mu_{\be,\ld}}[ \|u\|_{L^2}^{2}] = \tfrac{1}{1+2\ld} \int_{\T} |v|^2 dx -\tfrac{1}{1+2\ld}\E_{\mu_{\wt{\be}}}[ \|v\|_{L^2}^2]  =:\tfrac{1}{1+2\ld}\wick_{\wt{\be}}(v).
\end{align*}
Therefore, using \eqref{abeld2}, and the rescalings described above,
\begin{align}
&\int e^{\s \be \int_{\T} |u|^4 dx }e^{\ld \wick_{\be,\ld}(u)} \ind_{\mathcal{P}_{\eps_0,\be,\s}}\ind_{\{  \wick_{\be,\ld}(u)\leq -\C(\be,\ld)\be^{-\frac12}\}} d\mu_{\be,\ld}(u) \notag \\
& \leq e^{-\ld \be^{-\frac 12}   \C(\be,\ld)}\int e^{\s \be \int_{\T} |u|^4 dx }\ind_{\mathcal{P}_{\eps_0,\be,\s}}\ind_{\{  \wick_{\be,\ld}(u)\leq -\C(\be,\ld)\be^{-\frac12}\}} d\mu_{\be,\ld}(u) \notag   \\ 
& \leq e^{-\ld \be^{-\frac 12}   \C(\be,\ld)}  \int e^{\frac{\s}{1+2\ld} \wt{\be} \int_{\T} |v|^4 dx } \ind_{\mathcal{P}_{\eps_0,  \wt{\be},\frac{\s}{1+2\ld}}}\ind_{\{ \wick_{\wt{\be}}(v)\leq (K\sqrt{1+2\ld}-\frac{c_{\M}}{2})\wt{\be}^{-\frac 12}-\C(\wt{\be},0)\wt{\be}^{-\frac 12}\}} d\mu_{\wt{\be}}(v)  \notag \\
& \leq e^{-\ld \be^{-\frac 12}   \C(\be,\ld)} \int e^{\frac{\s}{1+2\ld} \wt{\be} \int_{\T} |v|^4 dx }\ind_{\mathcal{P}_{\eps_0, \wt{\be},\frac{\s}{1+2\ld}}}\ind_{\{\int_{\T} |v|^2 dx\leq K\sqrt{1+2\ld}\wt{\be}^{-\frac 12}\}}d\mu_{\wt{\be}}(v) \notag \\
& =e^{-\ld \be^{-\frac 12}   \C(\be,\ld)} \int e^{\wt{\s} \wt{\be} \int_{\T} |v|^4 dx }\ind_{\mathcal{P}_{\eps_0, \wt{\be}, \wt{\s}}}\ind_{\{\int_{\T} |v|^2 dx\leq \wt{K}\wt{\be}^{-\frac 12}\}}d\mu_{\wt{\be}}(v), \label{Pepsbd1}
\end{align}
where $\wt{\s}:= \frac{\s}{1+2\ld}=\big(\tfrac{2K}{c_{\M}}\big)^2 \s$ and $\wt{K}:=K\sqrt{1+2\ld}=\frac{c_{\M}}{2}$. By the choice of $\ld$ in \eqref{ldK}, it follows from Lemma~\ref{LEM:admisscale} that the pair $(\wt{\s}, \wt{K})$ is admissible.

We split the integral in \eqref{Pepsbd1} into the following two parts.

\medskip
\noi
\underline{\textbf{Case 1}:} In this case, we further restrict \eqref{Pepsbd1} to the region
\begin{align}
\wt{\s} \wt{\be} \int_{\T} |v|^4 dx < 2\, \E_{\mu_{\wt{\be}}}\bigg[ \wt{\be}\wt{\s} \int_{\T}|v|^4 dx \bigg].
\label{L4case1}
\end{align}
Recall from \eqref{wick4} and \eqref{ab2} that
\begin{align}
\E_{\mu_{\wt{\be}}}\bigg[ \wt{\be}\wt{\s} \int_{\T}|v|^4 dx \bigg]  = \kappa_{\M}\wt{\s}\wt{\be} a_{\wt{\be}}^{2} =\tfrac14\kappa_{\M}c_{\M}^2\wt{\s} +O(\wt{\be}^{\frac 12}), \qquad \text{where} \quad \kappa_{\R}:=3 \ \ \text{and} \ \ \kappa_{\CC}:=2, \label{L4exp}
\end{align}
as $\be\to 0$. As the event $\mathcal{P}_{\eps_0,\wt\be,\wt\s}$ (defined as in \eqref{PL4far} with $\mu_{\be,\ld}$ replaced by $\mu_{\wt\be}$) is the image of $\mathcal{P}_{\eps_0,\be,\s}$ under the rescaling $u\mapsto v$, \eqref{Psetmeasure}, \eqref{L4case1}, and \eqref{L4exp} give
\begin{align*}
 \int e^{\wt{\s} \wt{\be} \int_{\T} |v|^4 dx }\ind_{\mathcal{P}_{\eps_0, \wt{\be},\wt{\s}}} \ind_{\{    \wt{\s} \wt{\be} \int_{\T}| v|^4 dx <2\, \E_{\mu_{\wt{\be}}}[ \wt{\be}\wt{\s} \int_{\T}|v|^4 dx ]    \}}\ind_{M_{\wt{\be},\wt{K}}}d\mu_{\wt{\be}}(v)  & \les  e^{\tfrac12\kappa_{\M}c_{\M}^2\wt{\s}} \mu_{\wt{\be}}( \mathcal{P}_{\eps_0, \wt{\be}, \wt{\s}})  \les e^{-c\eps_0 \be^{-\frac 18}}.
\end{align*}

\medskip
\noi
\underline{\textbf{Case 2}:} Here we restrict \eqref{Pepsbd1} to the region where 
\begin{align*}
\wt{\s} \wt{\be} \int_{\T} |v|^4 dx \geq 2\,  \E_{\mu_{\wt{\be}}}\bigg[ \wt{\be}\wt{\s} \int_{\T}|v|^4 dx \bigg] = 2( \tfrac14\kappa_{\M}c_{\M}^2 \wt{\s}  +o_{\wt{\be}}(1)).
\end{align*}
We thus need to bound
\begin{align}
\int e^{\wt{\s} \wt{\be} \int_{\T} |v|^4 dx } \ind_{\{   \wt{\s}\wt{\be}\|v\|_{L^4}^{4} \geq 2( \tfrac14\kappa_{\M}c_{\M}^2 \wt{\s}  +o_{\wt{\be}}(1))   \}}\ind_{\{\int_{\T} |v|^2 dx\leq \wt{K}\wt{\be}^{-\frac 12}\}}d\mu_{\wt{\be}}(v). \label{Pepsbd2}
\end{align}
By the second part of Lemma~\ref{LEM:admisscale}, we can fix $p>1$, depending only on $\s$ and $K$, such that the pair $(p\wt{\s}, \wt{K})$ is also admissible. In particular, by \eqref{THMZ1} of Proposition~\ref{THM:Z} applied to the pair $(p\wt\s,\wt K)$, there exists $\be_1>0$ such that $\sup_{0<\wt\be<\be_1}\wt Z_{\wt\be,p\wt\s,\wt K}<\infty$. Moreover, by \eqref{L4exp}, for $\be>0$ sufficiently small, the event in \eqref{Pepsbd2} is contained in $$\big\{\wt\s\wt\be\int_{\T}|v|^4dx-\E_{\mu_{\wt\be}}\big[\wt\s\wt\be\int_{\T}|v|^4dx\big]\geq\tfrac18\kappa_{\M}c_{\M}^2\wt\s\big\},$$ whose $\mu_{\wt\be}$-probability is $\les e^{-c\be^{-\frac18}}$ by the argument in the proof of \eqref{Psetmeasure}. Hence, by H\"{o}lder's inequality, we have
\begin{align*}
\eqref{Pepsbd2} &\leq \bigg( \int e^{p\wt{\s} \wt{\be} \int_{\T} |v|^4 dx } \ind_{\{\int_{\T}| v|^2 dx\leq \wt{K}\wt{\be}^{-\frac 12}\}}d\mu_{\wt{\be}}(v) \bigg)^{\frac{1}{p}} \mu_{\wt{\be}}\big( \wt{\s}\wt{\be}\|v\|_{L^4}^{4} \geq 2( \tfrac14\kappa_{\M}c_{\M}^2 \wt{\s}  +o_{\wt{\be}}(1))\big)^{\frac{1}{p'}} \\
& \les \wt{Z}_{\wt{\be}, p\wt{\s}, \wt{K}}^{\frac 1p} e^{-\frac{c}{p'}\be^{-\frac 18}} \\
& \leq C(\wt{\s},\wt{K}) e^{-\frac{c}{p'}\be^{-\frac 18}},
\end{align*}
where $C(\wt{\s},\wt{K}) >0$ and $c>0$ are uniform in $\wt{\be}<\be_1$. Combining the two cases with \eqref{Pepsbd1} and choosing $\wt{\eps}_0$ sufficiently small only depending on $(K,\s)$, we obtain \eqref{Psetfar}.
\end{proof}

\begin{lemma}\label{LEM:denom} Given $p>0$ and $\eps>0$, there exists $\be_0 =\be_0(\eps,p)>0$ such that for all $0<\be<\be_0$, it holds that
\begin{align*}
\E_{\mu_{\be,\ld}} \Big[ e^{p\ld  \wick_{\be,\ld}(u)}\ind_{\{ \wick_{\be,\ld}(u)\leq -\mathcal{C}(\be,\ld)\be^{-\frac 12}\}}\Big] =\tfrac{\be^{\frac 14}}{\ld p} f_{\be,\ld;\M}(0)(1+O(\eps)) + r_{\be}(\eps),
\end{align*}
where $r_{\be}(\eps) \les \exp(-\ld p \eps \be^{-\frac 14})$ for any $\ld>0$ satisfying \eqref{ldK}.
\end{lemma}

\begin{proof}
Fix $\eps>0$ and $p>0$ and let $\be_0$ be chosen so small that $\C(\be,\ld)\be^{-\frac 14}<\eps$. 
Then, by Lemma~\ref{LEM:CLT} (ii), we have 
\begin{align*}
\E_{\mu_{\be,\ld}} \big[ e^{p\ld  \wick_{\be,\ld}(u)}\ind_{\{ \wick_{\be,\ld}(u)\leq -\mathcal{C}(\be,\ld)\be^{-\frac 12}\}}\big] & = \int_{-\infty}^{-\C(\be,\ld)\be^{-\frac 14}} e^{\ld p \be^{-\frac 14}x}  f_{\be,\ld;\M}(x)dx  = \textup{I}+ \textup{II},
\end{align*}
where 
\begin{align*}
 \textup{I} &:= \int_{-\infty}^{-\eps} \exp( \ld p \be^{-\frac 14}x) f_{\be,\ld;\M}(x)dx, \\ 
   \textup{II}& := \int_{-\eps}^{-\C(\be,\ld)\be^{-\frac 14}} \exp( \ld p \be^{-\frac 14}x) f_{\be,\ld;\M}(x)dx.
\end{align*}
The term $\textup{I}$ gives rise to part of the error term $r_{\be}(\eps)$, since $$\textup{I}\leq e^{-\ld p\eps\be^{-\frac14}}\int_{\R}f_{\be,\ld;\M}(x)dx=e^{-\ld p\eps\be^{-\frac14}}.$$ For the second term $\textup{II}$, we split it into two terms writing $f_{\be,\ld;\M}(x)=f_{\be,\ld;\M}(0)+( f_{\be,\ld;\M}(x)-f_{\be,\ld;\M}(0))$.
For the first part from $f_{\be,\ld;\M}(0)$, we have
\begin{align*}
f_{\be,\ld;\M}(0)\int_{-\eps}^{-\C(\be,\ld)\be^{-\frac 14}} \exp( \ld p \be^{-\frac 14}x)  dx
&= \frac{\be^{\frac{1}{4}}}{\ld p}f_{\be,\ld;\M}(0) \int_{-\ld p \eps \be^{-\frac 14}}^{-\ld p \C(\be,\ld)\be^{-\frac12}} e^{y}dy  \\
&=  \frac{\be^{\frac{1}{4}}}{\ld p}f_{\be,\ld;\M}(0)\Big[1 +O\big(\ld p\,\C(\be,\ld)\be^{-\frac 12}\big) + O\big(e^{-\ld p\eps \be^{-\frac 14}}\big) \Big].
\end{align*}
For the next term, we use the mean value theorem and the uniform bound on $f'_{\be,\ld;\M}$ from Lemma~\ref{LEM:CLT} (ii) to obtain
\begin{align*}
|f_{\be,\ld;\M}(x)-f_{\be,\ld;\M}(0)| \leq |x| \|f'_{\be,\ld;\M}\|_{L^{\infty}} \les \eps, \qquad -\eps\leq x\leq 0,
\end{align*}
uniformly in $\be>0$ sufficiently small. Hence, the second part of $\textup{II}$ is bounded by $C\eps\int_{-\infty}^{0}e^{\ld p\be^{-\frac14}x}dx=C\eps\frac{\be^{\frac14}}{\ld p}$, which, in view of \eqref{density0}, is of the form $\frac{\be^{\frac14}}{\ld p}f_{\be,\ld;\M}(0)\,O(\eps)$. Combining the above estimates completes the proof.
\end{proof}

We now show that the $L^4$-potential part does not contribute to the limit. 

\begin{lemma}\label{LEM:K12L4}
Let $(\s,K)$ satisfy the hypotheses of Theorem~\ref{THM:K12} with $K<\frac{c_{\M}}{2}$, and let $\ld>0$ be as in \eqref{ldK}. Then, given any $F:\mathcal{D}'(\T)\to \R$ Borel and bounded, we have 
\begin{align*}
\lim_{\be\to 0}  
\frac{\E_{\mu_{\be,\ld}}\bigg[\Big|e^{\s \be\int_{\T}|u|^4 dx}- e^{\E_{\mu_{\be,\ld}}[\s\be\int_{\T}|u|^4 dx] }\Big|     F(u) e^{\ld  \wick_{\be,\ld}(u) } \ind_{\{  \wick_{\be,\ld}(u)\leq  -\C(\be,\ld)\be^{-\frac12}\}}\bigg] }{\E_{\mu_{\be,\ld}}\Big[ e^{\ld  \wick_{\be,\ld}(u)} \ind_{\{  \wick_{\be,\ld}(u)\leq -\C(\be,\ld)\be^{-\frac12}\}}  \Big] } =0.
\end{align*}
\end{lemma}
\begin{proof}

Let $0<\eps_0\leq \wt{\eps}_0$, where $\wt{\eps}_0$ is as in Lemma~\ref{LEM:K12main}.
It follows from \eqref{wick4}, \eqref{abeld}, and \eqref{ldK} that
\begin{align}
\E_{\mu_{\be,\ld}}\bigg[\s\be\int_{\T}|u|^4 dx\bigg]  =\kappa_{\M}\s \be a_{\be,\ld}^{2} \to \kappa_{\M}\s K^2 \label{expL4}
\end{align}
as $\be\to 0$, where $\kappa_{\M}$ is as in \eqref{L4exp}.
Thus, 
\begin{align}
\begin{split}
& \frac{\E_{\mu_{\be,\ld}}\bigg[\Big|e^{\s \be\int_{\T}|u|^4 dx}- e^{\E_{\mu_{\be,\ld}}[\s\be\int_{\T}|u|^4 dx] }\Big| | F(u)|   e^{\ld  \wick_{\be,\ld}(u) } \ind_{\mathcal{P}^{c}_{\eps_0,\be,\s}} \ind_{\{  \wick_{\be,\ld}(u)\leq  -\C(\be,\ld)\be^{-\frac12}\}}\bigg]}{\E_{\mu_{\be,\ld}}\Big[ e^{\ld  \wick_{\be,\ld}(u)} \ind_{\{  \wick_{\be,\ld}(u)\leq  -\C(\be,\ld)\be^{-\frac12}\}}  \Big]} \\
& \les \eps_0 \|F\|_{L^{\infty}},
\end{split} \label{L4eps0}
\end{align}
uniformly in all $\be>0$ sufficiently small. Next, by Lemma~\ref{LEM:denom} and Lemma~\ref{LEM:K12main}, we have 
\begin{align}
\begin{split}
& \frac{\E_{\mu_{\be,\ld}}\bigg[\Big|e^{\s \be\int_{\T}|u|^4 dx}- e^{\E_{\mu_{\be,\ld}}[\s\be\int_{\T}|u|^4 dx] }\Big|    |F(u)| e^{\ld  \wick_{\be,\ld}(u) } \ind_{\mathcal{P}_{\eps_0,\be,\s}} \ind_{\{  \wick_{\be,\ld}(u)\leq-\C(\be,\ld)\be^{-\frac12}\}}\bigg]}{\E_{\mu_{\be,\ld}}\Big[ e^{\ld  \wick_{\be,\ld}(u)} \ind_{\{  \wick_{\be,\ld}(u)\leq-\C(\be,\ld)\be^{-\frac12}\}}  \Big]} \\
& \les\be^{-\frac 14} e^{ -c\eps_0 \be^{-\frac 18}} \|F\|_{L^{\infty}}.
\end{split} \label{L4eps02}
\end{align}
Combining \eqref{L4eps0} and \eqref{L4eps02}, we get 
\begin{align*}
\limsup_{\be\to 0}  
\bigg| \frac{\E_{\mu_{\be,\ld}}\bigg[\Big|e^{\s \be\int_{\T}|u|^4 dx}- e^{\E_{\mu_{\be,\ld}}[\s\be\int_{\T}|u|^4 dx] }\Big|     F(u) e^{\ld  \wick_{\be,\ld}(u) } \ind_{\{  \wick_{\be,\ld}(u)\leq -\C(\be,\ld)\be^{-\frac12}\}}\bigg] }{\E_{\mu_{\be,\ld}}\Big[ e^{\ld  \wick_{\be,\ld}(u)} \ind_{\{  \wick_{\be,\ld}(u)\leq -\C(\be,\ld)\be^{-\frac12}\}}  \Big] } \bigg| \les \eps_0 \|F\|_{L^{\infty}},
\end{align*}
and since $\eps_0>0$ was arbitrary, this completes the proof. 
\end{proof}

The following proposition shows that the potential energy in $\rho_{\be,\s,K}$ does not play any role in the limit as $\be\to 0$.

\begin{proposition}\label{PROP:rhoismu}
Let $(\s,K)$ satisfy the hypotheses of Theorem~\ref{THM:K12} with $K<\frac{c_{\M}}{2}$, and let $\mu_{\be,K}$ denote the Gaussian measure $\mu_{\be}$ conditioned on $M_{\be,K}$, that is, 
$$d\mu_{\be,K}=\mu_{\be}(M_{\be,K})^{-1}\ind_{M_{\be,K}}d\mu_{\be}.$$ Then, for every $\dl>0$ and every $F:H^{-\frac 12-\dl}(\T)\to \R$ bounded and Lipschitz, we have 
\begin{align}
\E_{\rho_{\be,\s,K}}[F(u) ]  = \E_{\mu_{\be,K}}[F(u)]+o_{\be}(1). \label{rhoismu}
\end{align}
\end{proposition}

\begin{proof}
With $F(u)\equiv 1$, Lemma~\ref{LEM:tiltcond}, Lemma~\ref{LEM:K12L4}, and \eqref{expL4} imply that 
\begin{align}
\lim_{\be \to 0 } \frac{Z_{\be,\s,K}}{\mu_{\be}(M_{\be,K})} = e^{\kappa_{\M}\s K^2}. \label{ratio1}
\end{align}
For $F$ Borel and bounded, and using Lemma~\ref{LEM:tiltcond}, we have
\begin{align*}
\E_{\rho_{\be,\s,K}}[F(u) ] & = \frac{\mu_{\be}(M_{\be,K})}{Z_{\be,\s,K}} \frac{  \E_{\mu_{\be}}\big[ e^{\be \s \int_{\T}|u|^4 dx}F(u) \ind_{M_{\be,K}}  \big]}{\mu_{\be}(M_{\be,K})} \\
& =  \frac{\mu_{\be}(M_{\be,K})}{Z_{\be,\s,K}} e^{\kappa_{\M}\s\be a_{\be,\ld}^2}
 \frac{\E_{\mu_{\be,\ld}}\bigg[    F(u) e^{\ld  \wick_{\be,\ld}(u) } \ind_{\{  \wick_{\be,\ld}(u)\leq  -\C(\be,\ld)\be^{-\frac12}\}}\bigg] }{\E_{\mu_{\be,\ld}}\Big[ e^{\ld  \wick_{\be,\ld}(u)} \ind_{\{  \wick_{\be,\ld}(u)\leq -\C(\be,\ld)\be^{-\frac12}\}}  \Big] }  \\
  & \hphantom{XX}+ \frac{\mu_{\be}(M_{\be,K})}{Z_{\be,\s,K}} \frac{\E_{\mu_{\be,\ld}}\bigg[  \big( e^{\be \s \int_{\T}|u|^4 dx} - e^{\kappa_{\M}\s\be a_{\be,\ld}^2} \big) F(u) e^{\ld  \wick_{\be,\ld}(u) } \ind_{\{  \wick_{\be,\ld}(u)\leq  -\C(\be,\ld)\be^{-\frac12}\}}\bigg] }{\E_{\mu_{\be,\ld}}\Big[ e^{\ld  \wick_{\be,\ld}(u)} \ind_{\{  \wick_{\be,\ld}(u)\leq -\C(\be,\ld)\be^{-\frac12}\}}  \Big] }.
\end{align*}
By Lemma~\ref{LEM:K12L4}, \eqref{expL4} and \eqref{ratio1}, the second term above converges to zero as $\be\to 0$. Recalling \eqref{mubtilt}, we have 
\begin{align*}
\frac{\E_{\mu_{\be,\ld}}\bigg[    F(u) e^{\ld  \wick_{\be,\ld}(u) } \ind_{\{  \wick_{\be,\ld}(u)\leq  -\C(\be,\ld)\be^{-\frac12}\}}\bigg] }{\E_{\mu_{\be,\ld}}\Big[ e^{\ld  \wick_{\be,\ld}(u)} \ind_{\{  \wick_{\be,\ld}(u)\leq -\C(\be,\ld)\be^{-\frac12}\}}  \Big] }   = \frac{1}{ \mu_{\be}(M_{\be,K})}\E_{\mu_{\be}}[F(u) \ind_{M_{\be,K}}] = \E_{\mu_{\be,K}}[F(u)],
\end{align*}
where $\mu_{\be,K}$ is the Gaussian measure $\mu_{\be}$ conditioned on the event $M_{\be,K}$. Putting everything together completes the proof of \eqref{rhoismu}.
\end{proof}

Our goal in this subsection is to complete the proof of Theorem~\ref{THM:K12}. By Proposition~\ref{PROP:rhoismu}, it is enough to study the convergence of the conditioned Gaussian measures $\mu_{\be,K}$ as $\be\to 0$.

We give the details in the complex-valued case $\M=\CC$; the real-valued case follows from the same argument, and we indicate the necessary modifications along the way.
Given $N\in \N$, we set $\P_{\leq N}:=\pi_N$ and $\P_{>N}:=\Id-\pi_N$, and we define 
\begin{align*}
E_{N}  &= \P_{\leq N} L^2(\T) = \text{span}\{ e_{n} \, :\,|n|\leq N\},\\
E^{\perp}_{N} & = \P_{> N} L^2(\T) =\overline{\text{span}} \{ e_{n} \, :\, |n|>N\}.
\end{align*}
For $\ld>-\frac 12$, we decompose 
\begin{align}
d\mu_{\be,\ld} = d\mu_{\be, \ld, N} \otimes d\mu_{\be, \ld, N}^{\perp},
\end{align}
where $\mu_{\be,\ld,N}$ and $\mu_{\be,\ld,N}^{\perp}$ denote the laws of $\P_{\leq N}u$ and $\P_{>N}u$, respectively, for $u$ distributed according to $\mu_{\be,\ld}$ (namely, the marginal distributions of $\mu_{\be,\ld}$ on $E_{N}$ and $E_{N}^{\perp}$); when $\ld=0$, we simply write $\mu_{\be,N}$ and $\mu_{\be,N}^{\perp}$. For $u$ distributed according to $\mu_{\be,\ld}$, we write $\wick_{\be,\ld}(\P_{\leq N}u):=\|\P_{\leq N}u\|_{L^2}^2-\E_{\mu_{\be,\ld}}\big[\|\P_{\leq N}u\|_{L^2}^2\big]$, and similarly for $\wick_{\be,\ld}(\P_{>N}u)$.
Orthogonality implies
\begin{align} \label{WickPN}
\wick_{\be,\ld}(u) =  \wick_{\be,\ld}(\P_{\leq N}u)  +  \wick_{\be,\ld}(\P_{>N}u).
\end{align}
We need a version of Lemma~\ref{LEM:CLT} for the random variable $\be^{\frac 14}\wick_{\be,\ld}(u_{N}^{\perp})$ where $u_{N}^{\perp}$ is distributed according to $\mu_{\be,\ld,N}^{\perp}$.

\begin{lemma} \label{LEM:CLTN}
Fix $N\in \N$ and $\ld>-\frac 12$ and suppose that $\textup{Law}(u) = \mu_{\be,\ld}$.
There exists $\be_0>0$ small such that for all $0<\be <\be_0$, the following hold: \\
\textup{(i)} $\textup{Law}\big(\be^{\frac 14} \wick_{\be,\ld}(\P_{> N}u)\big)$ converges weakly to \eqref{normallimit} as $\be \to 0$,\\
\textup{(ii)} $\textup{Law}\big(\be^{\frac 14} \wick_{\be,\ld}(\P_{> N}u)\big)$ has a density $f^{\perp}_{\be,\ld,N;\M}$ with respect to Lebesgue measure on $\R$. \\
\textup{(iii)}  $f_{\be,\ld,N;\M}^{\perp}(y)\to f_{0,\ld;\M}(y)$ uniformly in $y$ as $\be\to0$.
\end{lemma}

\begin{proof}
We argue as in the proof of Lemma~\ref{LEM:CLT}. We have
\begin{align*}
\be^{\frac 14}\wick_{\be,\ld}(\P_{>N}u) = \sum_{|n|>N} \frac{\be^{\frac 14}}{1+2\ld+4\pi^2\be n^2}\big(|g^{\M}_n|^2-c_{\M}\big),
\end{align*}
and, as in \eqref{CLTvar} and \eqref{CLTcum},
\begin{align*}
\E\big[(\be^{\frac 14}\wick_{\be,\ld}(\P_{>N}u))^2\big] = 2c_{\M}\sum_{|n|>N} \bigg(\frac{\be^{\frac 14}}{1+2\ld+4\pi^2\be n^2}\bigg)^2 \longrightarrow \frac{c_{\M}}{2(1+2\ld)^{\frac 32}}
\end{align*}
as $\be\to0$, while 
$$\E\big[(\be^{\frac 14}\wick_{\be,\ld}(\P_{>N}u))^4\big]-3\E\big[(\be^{\frac 14}\wick_{\be,\ld}(\P_{>N}u))^2\big]^2=48c_{\M}\sum_{|n|>N}\bigg(\frac{\be^{\frac 14}}{1+2\ld+4\pi^2\be n^2}\bigg)^4\les\be^{\frac 12}.$$ Hence, the argument in the proof of Lemma~\ref{LEM:CLT} (based on Remark~\ref{RMK:3thm1d}) yields (i)--(iii).
\end{proof}

We now prove Theorem~\ref{THM:K12} in the case when $K<\frac{c_{\M}}{2}$. 

\begin{proof}[Proof of Theorem~\ref{THM:K12} when $K<\frac{c_{\M}}{2}$]
It follows from Proposition~\ref{PROP:rhoismu} that we only need to prove that the conditioned Gaussian measures $\mu_{\be,K}$ converge weakly to a limit and characterise that limit. Our proof is direct so we verify these simultaneously. 

Given $\dl>0$, let $F:H^{-\frac 12-\dl}(\T)\to \R$ be continuous and bounded. Let $\ld$ be as in \eqref{ldK}.
For fixed $N\in \N$, \eqref{titled2}, \eqref{WickPN}, \eqref{Fbedef}, \eqref{FRbe}, and \eqref{tiltedL2} give
\begin{align}
\begin{split}
&\E_{\mu_{\be,K}}[F(\P_{\leq N}u)]  \\
& = e^{o_{\be}(1)}e^{\be^{-\frac 12}F_{0,\M}(\ld)} \mu_{\be}(M_{\be,K})^{-1} \int F(\P_{\leq N}u) \ind_{M_{\be,K}} e^{\ld \|u\|_{L^2}^{2}}d\mu_{\be,\ld}(u) \\
& = e^{o_{\be}(1)} e^{ \be^{-\frac 12}\big\{F_{0,\M}(\ld) +\ld K\big\}} \mu_{\be}(M_{\be,K})^{-1} \\
&\hphantom{X} \times \int_{E_N} F(u_N) e^{\ld  \wick_{\be,\ld}(u_N)}\int_{E_{N}^{\perp}}  \ind_{ \{ \|u_{N}^{\perp}\|_{L^2}^{2} \leq K\be^{-\frac 12}-\|u_N\|_{L^2}^{2}   \} }e^{\ld  \wick_{\be,\ld}(u_{N}^{\perp})}  d\mu_{\be,\ld,N}^{\perp}(u_{N}^{\perp}) d\mu_{\be,\ld,N}(u_N).
\end{split} \label{mubeK1}
\end{align}
Focusing on the inner integral, by the changes of variables $y\mapsto -y$ and $y\mapsto \be^{\frac14}\ld^{-1}y$, we have
\begin{align*}
&\int_{E_{N}^{\perp}}\ind_{ \{ \|u_{N}^{\perp}\|_{L^2}^{2} \leq K\be^{-\frac 12}-\|u_N\|_{L^2}^{2}   \} }e^{\ld  \wick_{\be,\ld}(u_{N}^{\perp})}  d\mu_{\be,\ld,N}^{\perp}(u_{N}^{\perp})  \\
 & = \int_{E_{N}^{\perp}}\ind_{ \{ \be^{\frac 14} \wick_{\be,\ld}(u_{N}^{\perp})  \leq -\be^{-\frac 14}\C(\be,\ld)-\be^{\frac 14}  \wick_{\be,\ld}(u_{N})   \} }e^{\ld  \wick_{\be,\ld}(u_{N}^{\perp})}  d\mu_{\be,\ld,N}^{\perp}(u_{N}^{\perp})  \\
 & = \int_{\be^{\frac 14} \wick_{\be,\ld}(u_N)+\be^{-\frac 14}\C(\be,\ld)}^{\infty} e^{-\ld \be^{-\frac{1}{4}}y}f_{\be,\ld,N}^{\perp}(-y)dy \\
 & = \be^{\frac 14}\ld^{-1} \int_{\ld  \wick_{\be,\ld}(u_N)+\ld\be^{-\frac12}\C(\be,\ld)}^{\infty} e^{-y}f_{\be,\ld,N}^{\perp}(-\be^{\frac 14}\ld^{-1}y)dy  \\
 & =  \be^{\frac 14}\ld^{-1} \int_{\ld  \wick_{\be,\ld}(u_N)+\ld\be^{-\frac12}\C(\be,\ld)}^{\infty} e^{-y}f_{0,\ld;\M}(\be^{\frac 14}\ld^{-1}y)dy  \\
 & \hphantom{XX}+ \be^{\frac 14}\ld^{-1} \int_{\ld  \wick_{\be,\ld}(u_N)+\ld\be^{-\frac12}\C(\be,\ld)}^{\infty} e^{-y}[f_{\be,\ld, N}^{\perp}(-\be^{\frac 14}\ld^{-1}y)-f_{0,\ld;\M}(-\be^{\frac 14}\ld^{-1}y)]dy,
\end{align*}
where $f^{\perp}_{\be,\ld,N}=f^{\perp}_{\be,\ld,N;\M}$ is as in Lemma~\ref{LEM:CLTN}.
We control the error term in the last line by
\begin{align*}
&\bigg|\be^{\frac 14}\ld^{-1}\int_{\ld  \wick_{\be,\ld}(u_N)+\ld\be^{-\frac12}\C(\be,\ld)}^{\infty} e^{-y} \big[ f_{\be,\ld,N}^{\perp}(-\be^{\frac 14}\ld^{-1}y) - f_{0,\ld;\M}(-\be^{\frac 14}\ld^{-1}y)\big]dy\bigg|  \\
& \leq \be^{\frac 14}\ld^{-1}  e^{-\ld  \wick_{\be,\ld}(u_N)}e^{-\ld\be^{-\frac12}\C(\be,\ld)}\|f_{\be,\ld,N}^{\perp}-f_{0,\ld;\M}\|_{L^{\infty}(\R)}.
\end{align*}
As for the first term, we continue peeling off some error terms as follows:
\begin{align*}
&\be^{\frac 14}\ld^{-1} \int_{\ld \wick_{\be,\ld}(u_N)+\ld\be^{-\frac12}\C(\be,\ld)}^{\infty} e^{-y}f_{0,\ld;\M}(\be^{\frac 14}\ld^{-1}y)dy  \\
& = \be^{\frac 14}\ld^{-1} e^{-\ld \wick_{\be,\ld}(u_N)}\int_{\ld\be^{-\frac12}\C(\be,\ld)}^{\infty} e^{-y}f_{0,\ld;\M}(\be^{\frac 14}\ld^{-1}y+\be^{\frac 14}\wick_{\be,\ld}(u_N))dy  \\
& =  \be^{\frac 14}\ld^{-1} e^{-\ld \wick_{\be,\ld}(u_N)}\int_{0}^{\infty} e^{-y}f_{0,\ld;\M}(\be^{\frac 14}\ld^{-1}y+\be^{\frac 14}\wick_{\be,\ld}(u_N))dy + O\Big(\be^{-\frac 14}  e^{-\ld \wick_{\be,\ld}(u_N)} \C(\be,\ld) \Big) \\
& = \be^{\frac 14}\ld^{-1} e^{-\ld \wick_{\be,\ld}(u_N)}f_{0,\ld;\M}(\be^{\frac 14}\wick_{\be,\ld}(u_N)) +O(\be^{\frac 12}e^{-\ld \wick_{\be,\ld}(u_N)})+ O\Big(\be^{-\frac 14}  e^{-\ld \wick_{\be,\ld}(u_N)} \C(\be,\ld) \Big).
\end{align*}

Inserting all of this back into \eqref{mubeK1} and using \eqref{MbKmeas}, we get
\begin{align*}
&\E_{\mu_{\be,K}}[F(\P_{\leq N}u)] \\
& =e^{o_{\be}(1)}e^{ -\be^{-\frac 12}I_{\M}(K)} \mu_{\be}(M_{\be,K})^{-1}  \be^{\frac 14}\ld^{-1} \int_{E_{N}} F(u_{N})f_{0,\ld;\M}(\be^{\frac 14}\wick_{\be,\ld}(u_N))d\mu_{\be,\ld,N}(u_N) +o_{\be}(1) \\
& =e^{o_{\be}(1)}  \int_{E_{N}} F(u_{N}) \frac{f_{0,\ld;\M}(\be^{\frac 14}\wick_{\be,\ld}(u_N))}{f_{0,\ld;\M}(0)} d\mu_{\be,\ld,N}(u_N)+o_{\be}(1) \\
& = e^{o_{\be}(1)}f_{0,\ld;\M}(0)^{-1} \, \E_{\mathbb{P}} \Big[  F(X_{\be,N}(\o)) f_{0,\ld;\M}(Y_{\be,N}(\o)) \Big]+o_{\be}(1),
\end{align*}
where we defined the random variables
\begin{align*}
X_{\be,N}(\o;x) : = \sum_{|n|\leq N} \frac{g_{n}(\o)}{\jb{n}_{\be,\ld}}e_{n}(x) \quad \text{and} \quad Y_{\be,N}(\o):=\be^{\frac 14} \sum_{|n|\leq N} \frac{ |g_{n}(\o)|^2-c_{\M}}{1+2\ld+4\pi^{2} \be n^2}.
\end{align*}
Note that $X_{\be,N}(\o)\to X_{0,N}(\o)$ almost surely in $H^{-\frac 12-\dl}(\T)$, where 
\begin{align*}
X_{0,N}(\o) : = \frac{1}{\sqrt{1+2\ld}} \sum_{|n|\leq N} g_{n}(\o)e_{n}.
\end{align*}
Moreover, $Y_{\be,N}\to 0$ almost surely. Thus, by dominated convergence,
\begin{align*}
\lim_{\be\to 0} \E_{\mu_{\be,K}}[F(\P_{\leq N}u)] &=f_{0,\ld;\M}(0)^{-1} \E_{\PP}[ F(X_{0,N}(\o))f_{0,\ld;\M}(0)]  = \E_{\mu_{0,\ld}}[F(\P_{\leq N}u)],
\end{align*}
where $\mu_{0,\ld}$ is the white noise measure with covariance $(1+2\ld)^{-1}=\big(\frac{2K}{c_{\M}}\big)^2$. As this holds for every $N\in \N$, the finite-dimensional marginals of $\mu_{\be,K}$ converge to those of $\mu_{0,\ld}$.

It remains to show that the family $\{\mu_{\be,K}\}_{0<\be<1}$ is tight in $H^{-\frac12-\dl}(\T)$. 
We use this elementary fact: if $g$ is a random variable with $\E[|g|^2]\leq c_{\M}$, then for every $R \ge 0$, 
$$ \E[ |g|^2 \ind_{|g|\le R}] \les \PP(\{|g| \le R\}),$$
where the implicit constant depends only on $c_{\M}$. Indeed, the left-hand side is at most $R^2\,\PP(\{|g|\le R\})$, and, when $R\geq 2\sqrt{c_{\M}}$, then also  
$$\E[ |g|^2 \ind_{|g|\le R}] \le \E[|g|^2] \le c_{\M}\leq \tfrac43 c_{\M}\PP(\{|g|\le R\}),$$ 
by Chebyshev's inequality.
Fix $n \in \Z$. Under $\mu_\be$, we have that $\ft u (n), \ft u (m)$ are independent whenever $n\neq m$ when $\M=\CC$, and whenever $m\neq \pm n$ when $\M=\R$ (in which case $\ft u(-n)=\cj{\ft u(n)}$). Write $\check M = M(u) - |\ft u (n)|^2$ when $\M = \CC$ or $n=0$, and $\check M = M(u) - 2|\ft u (n)|^2$ when $\M=\R$ and $n\neq 0$, which does not depend on $\ft u (n)$. We have that (when $\M=\R$ and $n\neq 0$, $|\ft u(n)|^2$ is replaced by $2|\ft u(n)|^2$ in the indicator functions below) 
\begin{align*}
\E_{\mu_{\be,K}}\big[|\ft u(n)|^2\big]&=\frac{\E_{\mu_{\be}}\big[|\ft u(n)|^2\ind_{M_{\be,K}}\big]}{\mu_{\be}(M_{\be,K})}\\
&=\frac{\E_{\mu_{\be}}\big[|\ft u(n)|^2\ind_{|\ft u(n)|^2 \le K \be^{-\frac12} -\check M }\big]}{\E_{\mu_{\be}}\big[\ind_{|\ft u(n)|^2 \le K \be^{-\frac12} -\check M }\big]} \\ 
&=\frac{\E_{\mu_{\be}}\Big[\E\big[|\ft u(n)|^2\ind_{|\ft u(n)|^2 \le K \be^{-\frac12} -\check M }\big| \check M\big]\Big]}{\E_{\mu_{\be}}\Big[\E\big[\ind_{|\ft u(n)|^2 \le K \be^{-\frac12} -\check M }\big| \check M\big]\Big]} \\
&\les \frac{\E_{\mu_{\be}}\Big[\E\big[\ind_{|\ft u(n)|^2 \le K \be^{-\frac12} -\check M }\big| \check M\big]\Big]}{\E_{\mu_{\be}}\Big[\E\big[\ind_{|\ft u(n)|^2 \le K \be^{-\frac12} -\check M }\big| \check M\big]\Big]} \\
&\les 1,
\end{align*}
where the implicit constant does not depend on $n$ and $\be$. 
Therefore, for any $\frac12<s<\frac12+\dl$, we have that 
$$\E_{\mu_{\be,K}}\big[\|u\|_{H^{-s}}^2\big] \les 1,  $$
which implies, by Chebyshev's inequality and the compactness of the embedding $H^{-s}(\T)\hookrightarrow H^{-\frac12-\dl}(\T)$, that the family is tight in $H^{-\frac12 - \dl}$. 
Since the finite-dimensional marginals of $\mu_{\be,K}$ converge to those of $\mu_{0,\ld}$, it follows that $\mu_{\be,K}$ converges weakly to $\mu_{0,\ld}$ in $H^{-\frac12-\dl}(\T)$. Together with Proposition~\ref{PROP:rhoismu}, this completes the proof of Theorem~\ref{THM:K12} when $K<\frac{c_{\M}}{2}$.

\end{proof}

\subsection{Convergence when $K=\frac{c_{\M}}{2}$}\label{SEC:KcM2}

In this case, we do not need to tilt the Gaussian measure as the optimal choice of $\ld$ is zero. However, we need to slightly modify some of the arguments in the previous subsection. 
In the following, we let $p>1$ be sufficiently close to $1$, chosen depending only on $A_0$ and $\s$. Given $\s>0$, we define in this subsection $\wt{\s}:=p\s$. We first give a replacement for Lemma~\ref{LEM:admisscale}.

\begin{lemma}\label{LEM:admisscale2}
Let $\s>0$ be such that the pair $(\s,\frac{c_{\M}}{2})$ is admissible in the sense of Definition~\ref{DEF:admis}. There exists a choice of $p=p(A_0, \s)>1$, sufficiently close to one, such that the pair $(\wt{\s}, \frac{c_{\M}}{2})$ is also admissible.
\end{lemma}
\begin{proof}
As $(\s,\frac{c_{\M}}{2})$ is admissible, by Proposition~\ref{PROP:admthr} and \eqref{scritKset}, we see that $\s<\s_{\text{crit}}(\frac{c_{\M}}{2})$. Now if we choose $\dl>0$ such that $\dl< \frac{\s_{\text{crit}}(\frac{c_{\M}}{2})-\s}{\s}$, then $p:=1+\dl$ satisfies the required properties.
\end{proof}

\begin{proof}[Proof of Theorem~\ref{THM:K12} when $K=\frac{c_{\M}}{2}$]

With Lemma~\ref{LEM:admisscale2} in hand, we can verify a similar statement as in Lemma~\ref{LEM:K12main} when $K=\frac{c_{\M}}{2}$. In this case, we work directly on the measure $\rho_{\be,\s,\frac{c_{\M}}{2}}$, as we do not need to tilt: namely, we take $\ld=0$ in Lemmas~\ref{LEM:K12main} and~\ref{LEM:K12L4}, so that no rescaling is needed and the pair $(\wt\s,\wt K)$ of Lemma~\ref{LEM:K12main} is replaced by $(\s,\frac{c_{\M}}{2})$, while the lower bound on the denominator provided by Lemma~\ref{LEM:denom} is replaced by \eqref{mub1/2}. The result of Lemma~\ref{LEM:admisscale2} allows us to complete Case 2 in that proof. This then implies a version of Proposition~\ref{PROP:rhoismu} when $K=\frac{c_{\M}}{2}$; namely, $\rho_{\be,\s,\frac{c_{\M}}{2}}$ has the same limit as $\mu_{\be,\frac{c_{\M}}{2}}$.

We now focus on the convergence of $\mu_{\be,\frac{c_{\M}}{2}}$. By \eqref{mub1/2}, we have $\mu_{\be}(M_{\be,\frac{c_{\M}}{2}})=\frac12+o_{\be}(1)$.
We proceed in a similar way as when $K<\frac{c_{\M}}{2}$.
Fix $N\in \N$ and let $F:H^{-\frac 12-\dl}(\T)\to \R$ be continuous and bounded. We denote by $\Phi^{\perp}_{\be,N}(y):=\int_{-\infty}^{y}f^{\perp}_{\be,0,N;\M}(z)dz$ the distribution function of $\be^{\frac14}\wick_{\be}(u_N^{\perp})$, where $u_N^{\perp}$ is distributed according to $\mu^{\perp}_{\be,N}$, and we let $X_{\be,N}$ and $Y_{\be,N}$ be as in the proof of the case $K<\frac{c_{\M}}{2}$, with $\ld=0$. Then, by \eqref{WickPN} and \eqref{mub1/2}, we have
\begin{align*}
&\E_{\mu_{\be,\frac{c_{\M}}{2}}}[ F(\P_{\leq N}u)] \\
& = \frac{1}{\mu_{\be}(M_{\be,\frac{c_{\M}}{2}})}\int_{E_N} F(u_N) \int_{E_{N}^{\perp}} \ind_{\{ \be^{\frac 14}\wick_{\be}(u_N^{\perp})\leq -\be^{\frac 14}\wick_{\be}(u_N)-\be^{-\frac 14}\C(\be,0)\}} d\mu_{\be,N}^{\perp}(u_{N}^{\perp})d\mu_{\be,N}(u_{N}) \\
& = \frac{1}{\mu_{\be}(M_{\be,\frac{c_{\M}}{2}})} \int_{E_N}F(u_N)\,\Phi^{\perp}_{\be,N}\big(-\be^{\frac 14}\wick_{\be}(u_N)-\be^{-\frac 14}\C(\be,0)\big)\, d\mu_{\be,N}(u_N) \\
& =2\,\E_{\PP}\big[F(X_{\be,N}(\o))\, \Phi^{\perp}_{\be,N}(-Y_{\be,N}(\o))\big]+o_{\be}(1),
\end{align*}
where in the last step we also used that $\|f^{\perp}_{\be,0,N;\M}\|_{L^{\infty}}\les 1$ uniformly in small $\be>0$, by Lemma~\ref{LEM:CLTN}\,(iii). Now, by Lemma~\ref{LEM:CLTN}\,(i) and (iii), we have
\begin{align*}
\big|\Phi^{\perp}_{\be,N}(-Y_{\be,N})-\tfrac12\big|\leq \|f^{\perp}_{\be,0,N;\M}\|_{L^{\infty}}|Y_{\be,N}|+\big|\Phi^{\perp}_{\be,N}(0)-\tfrac12\big|\to 0
\end{align*}
almost surely as $\be\to0$, since $Y_{\be,N}\to 0$ almost surely. Moreover, $X_{\be,N}\to X_{0,N}:=\sum_{|n|\leq N}g_{n}e_{n}$ almost surely. Hence, by the dominated convergence theorem,
\begin{align*}
\lim_{\be\to 0}\E_{\mu_{\be,\frac{c_{\M}}{2}}} [F(\P_{\leq N}u)] = \E_{\PP}[F(X_{0,N}(\o))]= \E_{\mu_{0}}[F(\P_{\leq N}u)],
\end{align*}
where $\mu_{0}$ is the white noise measure with unit covariance (that is, with covariance $(\frac{2K}{c_{\M}})^2$ for $K=\frac{c_{\M}}{2}$).
As $N$ was arbitrary, the tightness argument at the end of the proof in the case $K<\frac{c_{\M}}{2}$, which applies verbatim to $\mu_{\be,\frac{c_{\M}}{2}}$, completes the proof of Theorem~\ref{THM:K12} when $K=\frac{c_{\M}}{2} <K_{c,\M}(\s)$.
\end{proof}

\subsection{\texorpdfstring{Proofs of Theorems~\ref{INTRO:THM:main}\,(i) and~\ref{INTRO:THM:Z}}{Proofs of Theorems 1.1 (i) and 1.2}}\label{SUBSEC:proofsintro}

In this subsection, we complete the proofs of Theorem~\ref{INTRO:THM:main}\,(i) and of Theorem~\ref{INTRO:THM:Z}. Recall from Remark~\ref{RMK:sstar} that, for $\s\neq\s_*(K)$, the pair $(\s,K)$ is admissible if and only if $\s<\s_*(K)$, and inadmissible if and only if $\s>\s_*(K)$. Recall also that, in view of \eqref{gauss2}, the white noise with covariance $\big(\frac{2K}{c_{\M}}\big)^2$ in Theorem~\ref{THM:K12}, namely, the law of $\frac{2K}{c_{\M}}\sum_{n\in\Z}g^{\M}_ne^{2\pi inx}$, is the measure $\mu_{\frac{c_{\M}^2}{8K^2}}$ in Theorem~\ref{INTRO:THM:main}, and that the white noise with unit covariance in Corollary~\ref{COR:belowlimit} is $\mu_{\frac12}$.

\begin{proof}[Proof of Theorem~\ref{INTRO:THM:main}\,(i)]
Let $0<\s<\s_*(K)$, so that $(\s,K)$ is admissible. If $K\leq\frac{c_{\M}}{2}$, then, by Theorem~\ref{THM:K12}, $\rho_{\be,\s,K}$ converges weakly in $H^{-\frac12-\dl}(\T)$ to $\mu_{\frac{c_{\M}^2}{8K^2}}$ for every $\dl>0$, while, if $K>\frac{c_{\M}}{2}$, then, by Corollary~\ref{COR:belowlimit}, $\rho_{\be,\s,K}$ converges weakly in $H^{-\frac12-\dl}(\T)$ to $\mu_{\frac12}$. Since $H^{-\frac12-\dl}(\T)$ embeds continuously into the space of distributions, the claim follows.
\end{proof}

\begin{proof}[Proof of Theorem~\ref{INTRO:THM:Z}]
(i) Let $\s<\s_*(K)$ and $K<\frac{c_{\M}}{2}$. Then, $(\s,K)$ satisfies the hypotheses of Theorem~\ref{THM:K12} with $K<\frac{c_{\M}}{2}$. Let $\ld>0$ be as in \eqref{ldK}. By \eqref{ratio1} and \eqref{L4exp}, and by Lemma~\ref{LEM:MbKmeas}, we have
\begin{align*}
\lim_{\be\to0}\be^{-\frac14}e^{\be^{-\frac12}I_{\M}(K)}Z_{\be,\s,K}&=\lim_{\be\to0}\frac{Z_{\be,\s,K}}{\mu_\be(M_{\be,K})}\cdot\lim_{\be\to0}\be^{-\frac14}e^{\be^{-\frac12}I_{\M}(K)}\mu_\be(M_{\be,K})\\
&=e^{(1+\frac{2}{c_{\M}})\s K^2}f_{0,\ld;\M}(0)\frac{8K^2}{c_{\M}^2-4K^2}.
\end{align*}
By \eqref{normallimit} and \eqref{ldK}, $f_{0,\ld;\M}$ is the density of the centred Gaussian with variance $\frac{c_{\M}}{2(1+2\ld)^{\frac32}}=\frac{4K^3}{c_{\M}^2}$, so that $f_{0,\ld;\M}(0)=\frac{c_{\M}}{2\sqrt{2\pi}K^{\frac32}}$. Since $I_{\M}(K)=\frac{(c_{\M}-2K)^2}{8K}$, this proves \eqref{INTRO:Zbelow}.

\smallskip
\noi
(ii) Let $\s<\s_*(K)$ and $K\geq\frac{c_{\M}}{2}$. Then, $(\s,K)$ is admissible, and hence $\be$-finite by Proposition~\ref{PROP:admthr}\,(i), and so $\limsup_{\be\to0}Z_{\be,\s,K}<\infty$ by Theorem~\ref{THM:41}. Moreover, $Z_{\be,\s,K}\geq\mu_\be(M_{\be,K})$. If $K=\frac{c_{\M}}{2}$, then $\mu_\be(M_{\be,K})\to\frac12$ by \eqref{mub1/2}, while, if $K>\frac{c_{\M}}{2}$, then $\mu_\be(M_{\be,K})\to1$ by \eqref{ab2} and Chebyshev's inequality. This proves \eqref{partitionFinite}.

\smallskip
\noi
(iii) Let $\s>\s_*(K)$. Then, $(\s,K)$ is inadmissible, and so, by Proposition~\ref{PROP:ZGK}, $\lim_{\be\to0}\be^{\frac12}\log Z_{\be,\s,K}=G_{\M}(\s,K)$. Since $A_0=\frac16$ (see Remark~\ref{RMK:sstar}) and by \eqref{IMdef}, the function in the supremum in \eqref{INTRO:Zrate} is $\frac{\s^2x^3}{6}-\frac x2-I_{\M}(K-x)$. Therefore, by \eqref{G}, its supremum over $[x_0(\s),K)$ is $G_{\M}(\s,K)$. On the other hand, for $0<x<x_0(\s)=\frac{\sqrt3}{\s}$, we have $\frac{\s^2x^3}{6}-\frac x2=x\big(\frac{\s^2x^2}{6}-\frac12\big)<0$ and $I_{\M}(K-x)\geq I_{\M}(K)$, since $I_{\M}$ is nonincreasing. Hence, on $(0,x_0(\s))$, the function in \eqref{INTRO:Zrate} is smaller than $-I_{\M}(K)<G_{\M}(\s,K)$, where the last inequality holds since $(\s,K)$ is inadmissible. Therefore, the supremum in \eqref{INTRO:Zrate} is equal to $G_{\M}(\s,K)$, which proves \eqref{INTRO:Zrate}.
\end{proof}

\section{Above the critical threshold: Analysis of the almost optimisers}
\label{SEC:convabove0}

The goal of this section and the next is to prove the following convergence result for the characteristic function of the measure $\rho_{\be, \s,K}$, which concludes the proof of Theorem~\ref{INTRO:THM:main}\,(ii).

\begin{theorem}\label{THM:CFconv}

Let $\M\in\{\R,\CC\}$, and let $\s>0$ and $K>0$ be such that $(\s,K)$ is inadmissible (see Definition~\ref{DEF:admis}), namely, by Proposition~\ref{PROP:admthr}, $K>K_{c,\M}(\s)$ if $K\geq \frac{c_{\M}}{2}$, and $K>K_{*,\M}(\s)$ if $K<\frac{c_{\M}}{2}$. Then, for any $\phi \in C^{\infty}(\T)$,
\begin{align}
\begin{split}
\lim_{\be\to 0 }\int & e^{i\jb{u, \phi}_{L^2}} d\rho_{\be,\s,K}(u) \\
&= e^{-\frac{(K-x_1(\s,K))^2}{2}\|\phi\|_{L^2(\T)}^2} \frac{1}{2\pi}\int_{0}^{2\pi} \int_{\T} \exp\bigg(  i  \bigg( \displaystyle{\int_{\R}} Q_{1,x_1,\frac 12}dx\bigg)  \textup{Re}[ \cj{\phi(y)} e^{i\ta}  ]  \bigg) dy d\ta
\end{split} \label{CFlimit}
\end{align}
if $\M = \CC$, and
\begin{align}
\begin{split}
\lim_{\be\to 0 }\int & e^{i\jb{u, \phi}_{L^2}} d\rho_{\be,\s,K}(u) \\
&= e^{-2(K-x_1(\s,K))^2\|\phi\|_{L^2(\T)}^2} \int_{\T} \cos\bigg( \bigg( \displaystyle{\int_{\R}} Q_{1,x_1,\frac 12}dx\bigg) \phi(y) \bigg) dy
\end{split} \label{CFlimitR}
\end{align}
if $\M = \R$ (in which case $\phi$ is real-valued).

\end{theorem}

Actually, we only perform the proof in the complex-valued case $\M=\CC$ (so that $c_{\M}=2$), and we write $\rho_{\be,\s,K}=\rho^{\CC}_{\be,\s,K}$. 
Indeed, many of the arguments simplify in the real-valued case, so we present full details in the more involved setting. 

In this section, we analyse the behaviour of the almost optimisers for the variational problem, and reduce the problem to showing the convergence to a Gaussian for the radiation measure \eqref{rhoouter} defined below. 

\subsection{Further information on almost optimisers}

In the remainder of this section and in Section~\ref{SEC:convabove}, we consider inadmissible pairs $(\s,K)$, namely, by Definition~\ref{DEF:admis} and Proposition~\ref{PROP:admthr}, pairs with $G_{\M}(\s,K)+I_{\M}(K)>0$; equivalently, $K>K_{c,\M}(\s)$ when $K\geq\frac{c_{\M}}{2}$, and $K>K_{*,\M}(\s)$ when $0<K<\frac{c_{\M}}{2}$. 

As discussed in Subsection~\ref{SEC:ZBEA}, we may consider all cases for $K$ simultaneously by working with the probability measure
\begin{align}
d\Hrho_{\be,\s,K}=\mathaccent"7D Z_{\be,\s,K}^{-1}\exp\bigg(\bigg(\s\be\int_{\T}|u|^4dx+\be^{-\frac12}I_{\M}(K)\bigg)\ind_{M_{\be,K}}(u)\bigg)d\mu_{\be}, \label{rhoK}
\end{align}
where $\mathaccent"7D Z_{\be,\s,K}$ is the normalisation constant for $\Hrho_{\be,\s,K}$.
Recall that $I_{\M}(K)=0$ for $K\geq\frac{c_{\M}}{2}$, so that $\mathaccent"7D Z_{\be,\s,K}=\wt{Z}_{\be,\s,K}$ and $\Hrho_{\be,\s,K}=\wt{\rho}_{\be,\s,K}$ in this case. By \eqref{expind}, as in \eqref{ZZK}, we have, for all $K>0$,
\begin{align}
\mathaccent"7D Z_{\be,\s,K}-e^{\be^{-\frac12}I_{\M}(K)}Z_{\be,\s,K}=\mu_{\be}(M_{\be,K}^{c}), \label{ZZK2}
\end{align}
and, more generally, for any measurable set $A\subset L^2(\T)$,
\begin{align}
e^{\be^{-\frac12}I_{\M}(K)}Z_{\be,\s,K}\,\rho_{\be,\s,K}(A)=\mathaccent"7D Z_{\be,\s,K}\,\Hrho_{\be,\s,K}(A)-\mu_{\be}(A\cap M_{\be,K}^{c}). \label{rhorhoK}
\end{align}
The variational formula for $\log\mathaccent"7D Z_{\be,\s,K}$ is \eqref{varZK}, and, as the exponent in \eqref{rhoK} is $\TT$-invariant, Remark~\ref{RMK:Sinv} also applies to $\Hrho_{\be,\s,K}$.

The following result justifies the definition and utility of the measures $\Hrho_{\be,\s,K}$ in \eqref{rhoK}.

\begin{proposition}\label{LEM:weakcheck}
Let $(\s,K)$ be such that either $K>\frac{c_{\M}}{2}$, or $(\s,K)$ is inadmissible. Then,
\begin{align}
\sup_{A}\big|\rho_{\be,\s,K}(A)-\Hrho_{\be,\s,K}(A)\big|
\leq \frac{\mu_{\be}(M_{\be,K}^{c})}{e^{\be^{-\frac12}I_{\M}(K)}Z_{\be,\s,K}}
\longrightarrow 0 \quad \text{as } \be\to 0, \label{TVcheck}
\end{align}
where the supremum is over all measurable sets $A$. In particular, for any sequence $\be_k\to0$ and any probability measure $\nu$ on $H^{-\frac12-\dl}(\T)$, $\rho_{\be_k,\s,K}$ converges weakly to $\nu$ if and only if $\Hrho_{\be_k,\s,K}$ converges weakly to $\nu$.
\end{proposition}

\begin{proof}
Combining \eqref{rhorhoK} and \eqref{ZZK2}, we find that 
\begin{align*}
\rho_{\be,\s,K}(A)-\Hrho_{\be,\s,K}(A) = \frac{ \mu_{\be}(M_{\be,K}^{c})  }{e^{\be^{-\frac12}I_{\M}(K)}Z_{\be,\s,K}}   \Hrho_{\be,\s,K}(A) 
-\frac{ \mu_{\be}( A \cap M_{\be,K}^{c})  }{e^{\be^{-\frac12}I_{\M}(K)}Z_{\be,\s,K}}
\end{align*}
so that the inequality in \eqref{TVcheck} follows. If $(\s,K)$ is inadmissible,  by \eqref{ZrateK2} and \eqref{ZZK2}, $e^{\be^{-\frac12}I_{\M}(K)}Z_{\be,\s,K}$  diverges like $$\exp(\be^{-\frac 12}(G_{\M}(\s,K)+I_{\M}(K))+o(\be^{-\frac12})),$$ where $G_{\M}(\s,K)+I_{\M}(K)>0$. This justifies the limit $\be\to0$ in \eqref{TVcheck} in this case. Otherwise, if $K>\frac{c_{\M}}{2}$ and $(\s,K)$ is admissible, 
we have $I_{\M}(K)=0$. 
In view of a similar computation as in \eqref{L2probY}, we have
\begin{align}
\lim_{\be\to0} \mu_{\be}(M_{\be,K}^{c})=0 \quad \text{when} \quad K>\tfrac{c_{\M}}{2}. \label{Zwt2}
\end{align}
Therefore, from \eqref{Zwt2}, we have
\begin{align}
Z_{\be,\s,K}=\int_{M_{\be,K}} e^{\s \be \int_{\T} |u|^4  dx}d\mu_{\be} \geq \mu_{\be}(M_{\be,K}) \geq \tfrac{1}{2} \label{Zlowerbd}
\end{align}
for all $\be$ sufficiently small. Namely, $Z_{\be,\s,K}$ is bounded below uniformly in small $\be>0$. Combining \eqref{Zwt2} and \eqref{Zlowerbd} then justifies the convergence in \eqref{TVcheck}.

The norm on the left-hand side of \eqref{TVcheck} is that of total variation which implies that any weak limit of $\rho_{\be_k,\s,K}$ agrees with that of $\Hrho_{\be_k,\s,K}$, and vice versa. 
\end{proof}

In the following, we fix an inadmissible pair $(\s,K)$. From Proposition~\ref{PROP:admthr}, the maximum in \eqref{G} is attained at the unique point $x_1=x_1(\s,K)$ in \eqref{x1formula}, which satisfies \eqref{K-x1}. We then choose $\ld=\ld(\s,K)\geq 0$ via:
\begin{align}
 \tfrac{c_{\M}}{2\sqrt{1+2\ld}} = K-x_1. \label{ldchoice}
\end{align}
Note that from \eqref{K-x1}, it holds that $\ld>0$.
To avoid overburdening the notation, we simply write $\ld$ in place of $\ld(\s,K)$, and fix this choice for the remainder of the section.

We want to understand fine properties of almost optimisers for the variational formula associated to \eqref{rhoK}. 
We let $M(u) : =\|u\|_{L^2}^{2}$ and define
\begin{align}
M_{\ld}(\be):=M_{\ld}= \frac{c_{\M}\be^{-\frac{1}{2}}}{2\sqrt{1+2\ld}}, \label{Mld}
\end{align}
as the typical mass of the tilted Gaussian field.
In view of our choice of $\ld$, we have 
\begin{align}
A(K\be^{-\frac 12}-M_{\ld}, \be,\wt{\s})_{+} = A(K\be^{-\frac 12}-M_{\ld}, \be,\wt{\s})=\be^{-\frac 12} H_{\wt{\s}}(K- \be^{\frac 12}M_{\ld}) > 0, \label{Apos}
\end{align}
uniformly in small $\be>0$.
Then, it follows from \eqref{HtoA}, with \eqref{IMvar}, \eqref{ld0}, and \eqref{G}, that
\begin{align}
G_{\M}(\s,K)  = \be^{\frac 12} A(K\be^{-\frac 12}-M_{\ld}, \be,\s) +F_{0,\M}(\ld)  +\ld  \be^{\frac 12} M_{\ld},
\label{GMdef}
\end{align}
where we note that the first term on the right-hand side involves $\s$ and not $\wt{\s}$.

\begin{lemma}\label{LEM:ZbeA}
Let $\eps>0$ and $W$ be an $O(\eps \be^{-\frac 12})$-almost optimiser for the variational formula associated to the measure 
\begin{align}
\begin{split}
d\nu_{\be,A} &= Z_{\be;A}^{-1}  e^{\mathsf{G}(u)} d\mu_{\be}, \\
 \mathsf{G}(u):= A_{\frac{1-\eps}{2}}(K\be^{-\frac 12}-&M(u), \be,\wt{\s})_{+}+\be^{-\frac12}I_{\M}(K)\ind_{M_{\be,K+\eps}}(u), 
 \end{split}\label{nubeA} 
\end{align}
with $Z_{\be;A}$ as in \eqref{ZbeAdef}, namely, 
\begin{align}
\log Z_{\be;A} \leq  \E\Big[ \mathsf{G}(Y_{\be}+W) -  \tfrac{1}{2}\| \dot{W}\|_{L^2_{t} H^{1}_{\be }}^{2}\Big] +O(\eps \be^{-\frac 12}), \label{Wopt00}
\end{align}
where $Y_{\be}$ is the Gaussian stochastic process defined in \eqref{P2}.
Then, there exists $\kappa_0 = \kappa_0(\s,K)\in (0,1)$ such that for each $0<\kappa<\kappa_0$, there exists $m(\kappa)>0$, such that for all $0<\eps \ll m(\kk)$ and all sufficiently small $\be>0$ (depending on $\s$, $K$, $\eps$, and $\eps_1$), it holds that
\begin{align}
\mathbb{P} \big( \big| M( Y_{\be} + W)- M_{\ld} \big| >\kappa \be^{-\frac 12}\big)   \leq C(K,\s)\, m(\kk)^{-1} [ \eps +\be^{\frac 12}]. 
\label{ProbW}
\end{align}
\end{lemma}

\begin{proof}
Note that it follows immediately from \eqref{ZrateK} that, for $0<\be<\be_1(\s,K,\eps,\eps_1)$, 
\begin{align}
\log Z_{\be;A} = \big(G_{\M}(\s,K)+I_{\M}(K)\big)\be^{-\frac 12} +O(\eps \be^{-\frac 12}). \label{ZbeA}
\end{align}
For $\kappa>0$, define the event 
\begin{align}
\mathfrak{B}_{\kappa}= \{ u \in L^2(\T) \,:\, | M(u) - M_{\ld}| >\kappa\be^{-\frac 12}\}. \label{Bkappa}
\end{align}
We first show that, by choosing $\Ld=\Ld(\kappa,\be)>0$ (see \eqref{Ldchoice} below), it holds that
\begin{align}
\log \E_{\nu_{\be,A}}[ e^{\Ld \ind_{\mathfrak{B}_{\kappa}}}]  \leq C(K,\s) +O(\eps \be^{-\frac 12}) \label{logEA}
\end{align}
uniformly in both $0<\be<\be_0(K,\s,\eps,\eps_1)$ and $0<\kappa<\kappa_0$.
Using \eqref{nubeA}, we have
\begin{align}
\begin{split}
\E_{\nu_{\be,A}}[ e^{\Ld \ind_{\mathfrak{B}_{\kappa}}}] 
& = Z_{\be;A}^{-1} \int e^{\Ld \ind_{\mathfrak{B}_{\kappa}}} e^{\mathsf{G}(u)} d\mu_{\be}  \\
& = e^{\Ld} Z_{\be;A}^{-1} \int_{\mathfrak{B}_{\kappa}}  e^{\mathsf{G}(u)} d\mu_{\be} + Z_{\be;A}^{-1}  \int_{\mathfrak{B}_{\kappa}^{c}}  e^{\mathsf{G}(u)} d\mu_{\be}.
\end{split} \label{EnubeABtau}
\end{align}

  Using \eqref{HtoA}, \eqref{Hdiff}, \eqref{EAE}, and arguing as in the proof of Proposition~\ref{PROP:upper}, and writing $\wt{H}(x):=H(x)+I_{\M}(K)$, we then have
\begin{align}
\begin{split}
& \int_{\mathfrak{B}_{\kappa}}  e^{\mathsf{G}(u)} d\mu_{\be} \leq \mu_{\be}(\mathfrak{B}_{\kappa}) + e^{c_0 (\eps+\eps_1)\be^{-\frac 12}}   \\&+e^{O(\eps \be^{-\frac 12})} \int_{x_{0}(\s)}^{K} \be^{-\frac12} H'(x) e^{\be^{-\frac 12}\wt{H}(x)} \mu_{\be}( \{\be^{\frac12}M(u) \leq K-x  \}\cap \{ |M(u)-M_{\ld}|>\kappa\be^{-\frac 12}\})dx.
\end{split}\label{Btau}
\end{align}
Note that the error region $(x_0(\s;\eps,\eps_1), x_0(\s))$ can be controlled by $e^{c_0 (\eps+\eps_1)\be^{-\frac 12}}$ for some $c_0>0$ by using \eqref{Hepsbd} and since $F_{0}(\eta_x)+\eta_x(K-x)+I_{\M}(K)=I_{\M}(K)-I_{\M}(K-x)\leq 0$ (see \eqref{IMvar}. 
Similarly, when $K<\frac{c_{\M}}{2}$, the term $\be^{-\frac12}I_{\M}(K)\ind_{M_{\be,K+\eps}}$ in $\mathsf{G}$ only contributes $e^{\be^{-\frac12}I_{\M}(K)}\mu_{\be}(M_{\be,K+\eps})\leq e^{C\eps\be^{-\frac12}}$ to the first term on the right-hand side, by \eqref{MbKmeas} and since $I_{\M}$ is Lipschitz near $K$.

Let
\begin{align}
G(x) : =  H(x) +F_{0,\mathcal{M}}(\eta_{x})+\eta_x (K-x)+I_{\M}(K),\label{Gfn2}
\end{align}
which is continuous on $[x_0,K)$ and $C^2$ on $(x_0,K)\setminus\{K-\frac{c_{\M}}{2}\}$.
Moreover, by Proposition~\ref{PROP:admthr}, $G$ has a unique global maximum at  $x_0  (\s)<x_1<K$ and $G(x_1)=G_{\M}(\s,K)+I_{\M}(K)>0$.

In
\eqref{Btau}, we further decompose with
\begin{align}
\mu_{\be}&( \{\be^{\frac12}M(u) \leq K-x  \}\cap \{ |M(u)-M_{\ld}|>\kappa\be^{-\frac 12}\}) \notag \\
& =  \mu_{\be}( \be^{\frac12}M(u) \leq  \min(K-x , \be^{\frac 12}M_{\ld}-\kappa)) + \mu_{\be}( \be^{\frac 12}M_{\ld}+\kappa<\be^{\frac 12}M(u) <K-x). \label{Btau2}
\end{align}
Consider the contribution to \eqref{Btau} from the second term in \eqref{Btau2}. Recall that $\ld$ was chosen so that $K-\be^{\frac 12}M_{\ld}=x_1$, and thus by choosing $\kappa_0$ sufficiently small so that $\kappa_0<x_1-x_0$, the restrictions here impose that $x<x_{1}-\kappa$. Then, we continue as in the proof of Proposition \ref{PROP:upper} using 
\begin{align*}
\mu_{\be}( \be^{\frac 12}M_{\ld}+\kappa<\be^{\frac 12}M(u) <K-x) \leq \mu_{\be}(\be^{\frac 12}M(u) <K-x)
\end{align*}
and
\eqref{mubeFupper} and bound this contribution to \eqref{Btau} by
\begin{align}
C(K,\s) e^{O(\eps \be^{-\frac 12})} \int_{x_0}^{x_1-\kappa} \be^{-\frac 12}H'(x)e^{\be^{-\frac 12}G(x)}dx. \label{Btau3}
\end{align}
As $G$ has a unique global maximum at $x_1$ on $[x_0,K)$, there exists $0<m(\kappa)< \min(1,G(x_1)/2)$ such that 
\begin{align}
G(x) \leq G(x_1)-m(\kappa) \quad \text{for all} \quad |x-x_1|\geq \kappa . \label{Btau35}
\end{align}
Thus, 
\begin{align*}
\eqref{Btau3} \les  e^{\be^{-\frac 12}[G(x_1)-m(\kappa)]+O(\eps \be^{-\frac 12})}.
\end{align*}
For the contribution from the first term in \eqref{Btau2}, we have two cases: if $\be^{\frac 12}M_{\ld}-\kappa \leq K-x$, then we have $x\leq x_1+\kappa$. Consequently, we write
\begin{align*}
&\int_{x_{0}(\s)}^{x_1+\kappa} \be^{-\frac12} H'(x) e^{\be^{-\frac 12}\wt{H}(x)} \mu_{\be}( \be^{\frac 12}M(u) \leq \be^{\frac 12}M_{\ld}-\kappa )dx \\
& = \mu_{\be}( \be^{\frac 12}M(u) \leq \be^{\frac 12}M_{\ld}-\kappa ) \bigg\{ \int_{x_{0}(\s)}^{x_1-\kappa} \be^{-\frac12} H'(x) e^{\be^{-\frac 12}\wt{H}(x)} dx  +
 \int_{x_{1}-\kappa}^{x_1+\kappa} \be^{-\frac12} H'(x) e^{\be^{-\frac 12}\wt{H}(x)} dx  \bigg\}.
\end{align*}
The contribution from the first term above can be handled as in the contribution from the second term as we have the restriction $x\leq x_1 -\kappa$. For the second term, we use \eqref{LDP1} and that $H$ is non-decreasing to obtain
\begin{align*}
&  \mu_{\be}( \be^{\frac 12}M(u) \leq \be^{\frac 12}M_{\ld}-\kappa ) \int_{x_{1}-\kappa}^{x_1+\kappa} \be^{-\frac12} H'(x) e^{\be^{-\frac 12}\wt{H}(x)} dx   \\
 & \les \kappa \be^{-\frac 12} \exp\big( \be^{-\frac 12} \{  \wt{H}(x_1+\kappa)+F_{0,\M}(\eta_{x_1+\kappa}) + \eta_{x_1+\kappa}(K-x_1-\kappa)    \}\big) \\
 & \les \kappa \be^{-\frac 12}  \exp\big( \be^{-\frac 12} G(x_1+\kappa)\big).
\end{align*}
Thus, with \eqref{ZbeA} and  \eqref{Btau35}, for this part we have
\begin{align*}
&e^{ O(\eps \be^{-\frac 12})} Z_{\be;A}^{-1}\int_{x_{0}(\s)}^{x_1+\kappa} \be^{-\frac12} H'(x) e^{\be^{-\frac 12}\wt{H}(x)} \mu_{\be}( \be^{\frac 12}M(u) \leq \be^{\frac 12}M_{\ld}-\kappa )dx \\
&\les e^{\be^{-\frac 12}[ G(x_1+\kappa)-G(x_1)] + O(\eps \be^{-\frac 12})}  \les e^{-\be^{-\frac 12}m(\kappa)+ O(\eps \be^{-\frac 12})}.
\end{align*}
Otherwise, if $\be^{\frac 12}M_{\ld}-\kappa> K-x$, then we have the restriction $x>x_1+\kappa$ and by reducing $m(\kappa)$ if necessary, the inequality in \eqref{Btau35} also holds for $x\in (x_1+\kappa,K)$. 
Thus, combined with \eqref{ZbeA}, we have shown that 
\begin{align}
e^{O(\eps \be^{-\frac 12})} Z_{\be;A}^{-1} e^{\Ld}  \int_{\mathfrak{B}_{\kappa}}  e^{\mathsf{G}(u)} d\mu_{\be} \les e^{\Ld} e^{-m(\kappa)\be^{-\frac 12}+ O(\eps \be^{-\frac 12})}. \label{Btaubd}
\end{align}

Similar to \eqref{Btau}, we also find
\begin{align*}
&\int_{\mathfrak{B}_{\kappa}^{c}}  e^{\mathsf{G}(u)} d\mu_{\be}\leq \mu_{\be}(\mathfrak{B}_{\kappa}^{c}) + e^{c_0 (\eps+\eps_1)\be^{-\frac 12}} +\\
&+ e^{O(\eps \be^{-\frac 12})} \int_{x_{0}(\s)}^{K} \be^{-\frac12} H'(x) e^{\be^{-\frac 12}\wt{H}(x)} \mu_{\be}( \{\be^{\frac12}M(u) \leq K-x  \}\cap \{ |M(u)-M_{\ld}|\leq \kappa\be^{-\frac 12}\})dx. 
 \end{align*}
 There is no contribution from the interval in $x$ where $K-x \leq \be^{\frac 12}M_{\ld}-\kappa$. Thus, we assume that $x< x_1+ \kappa$. If $\be^{\frac 12} M_{\ld}+\kappa <K-x$, which is equivalent to $x<x_1 -\kappa$, then we are in a similar situation as in \eqref{Btau} where we are far from the global maximum and thus we have an upper bound like \eqref{Btaubd}. In the remaining region where $\be^{\frac 12}M_{\ld}+\kappa>K-x$, equivalently, $x>x_1-\kappa$, we now have $x\in (x_1 -\kappa,x_1+\kappa)$. By reducing $\kappa_0$ if necessary, since $G$ has a (local) maximum at $x=x_1$, we simply use the upper bound $G(x) \leq G(x_1)$ and thus we obtain
 \begin{align*}
&\int_{\mathfrak{B}_{\kappa}^{c}}  e^{\mathsf{G}(u)} d\mu_{\be}\les  e^{ \be^{-\frac 12}[G(x_1)+O(\eps)]} ( \kappa\be^{-\frac 12} + e^{-m(\kappa)\be^{-\frac 12}}). 
 \end{align*}
 
 Returning to \eqref{EnubeABtau}, we have shown that 
 \begin{align*}
\E_{\nu_{\be,A}}[ e^{\Ld \ind_{\mathfrak{B}_{\kappa}}}]  &\leq C(K,\s)e^{O(\eps \be^{-\frac 12})} \big\{e^{\Ld} e^{-m(\kappa)\be^{-\frac 12}}+\kappa\be^{-\frac 12}+e^{-m(\kappa)\be^{-\frac 12}}  \big\} \\
& \leq C(K,\s)e^{O(\eps \be^{-\frac 12})}\big\{ 1+e^{\Ld} e^{-m(\kappa)\be^{-\frac 12}}\big\} \\
& \les  C(K,\s)e^{O(\eps \be^{-\frac 12})}
\end{align*}
provided that we choose 
\begin{align}
\Ld<m(\kappa)\be^{-\frac 12}. \label{Ldchoice}
\end{align}
Taking logarithms, we get \eqref{logEA}.

We now prove \eqref{ProbW}.
Let $W$ be an $O(\eps\be^{-\frac 12})$-almost optimiser as in the statement of the lemma, and let $\mathsf{G}$ be as in \eqref{nubeA}. By the variational formula \eqref{P3}, we have 
\begin{align}
\begin{split}
\log \E_{\nu_{\be,A}}[ e^{\Ld \ind_{\mathfrak{B}_{\kappa}}}] &= \log \E_{\mu_{\be}}[ e^{\Ld \ind_{\mathfrak{B}_{\kappa}}} e^{\mathsf{G}(u)}] -\log \E_{\mu_{\be}}[e^{\mathsf{G}(u)}]  \\
& = \sup_{\W} \E[ \Ld \ind_{\mathfrak{B}_{\kappa}}(Y_{\be}+\W)+\mathsf{G}(Y_{\be}+\W)-\tfrac{1}{2}\|\dot{\W}\|_{L^{2}_{t}H^{1}_{\be}}^2 ] \\
& \hphantom{XXX}- \sup_{\W} \E[\mathsf{G}(Y_{\be}+\W)-\tfrac{1}{2}\|\dot{\W}\|_{L^{2}_{t}H^{1}_{\be}}^2 ] \\
& \geq  \sup_{\W} \E[ \Ld \ind_{\mathfrak{B}_{\kappa}}(Y_{\be}+\W)+\mathsf{G}(Y_{\be}+\W)-\tfrac{1}{2}\|\dot{\W}\|_{L^{2}_{t}H^{1}_{\be}}^2 ]  \\
& \hphantom{XXX}- \E[\mathsf{G}(Y_{\be}+W)-\tfrac{1}{2}\|\dot{W}\|_{L^{2}_{t}H^{1}_{\be}}^2 ]  +O(\eps\be^{-\frac 12}) \\
& \geq  \E[ \Ld \ind_{\mathfrak{B}_{\kappa}}(Y_{\be}+W)+\mathsf{G}(Y_{\be}+W)-\tfrac{1}{2}\|\dot{W}\|_{L^{2}_{t}H^{1}_{\be}}^2 ]  \\
& \hphantom{XXX}- \E[\mathsf{G}(Y_{\be}+W)-\tfrac{1}{2}\|\dot{W}\|_{L^{2}_{t}H^{1}_{\be}}^2 ]  +O(\eps\be^{-\frac 12})  \\
& =\Ld \PP( Y_{\be}+W\in \mathfrak{B}_{\kappa})+O(\eps\be^{-\frac 12}),
\end{split} \label{logtrick}
\end{align}
where in the first inequality we used that $W$ is an $O(\eps \be^{-\frac12})$-almost optimiser, and the second inequality follows from testing the supremum with $\mathcal{W}=W$.
Rearranging, dividing by $\Ld$ and choosing $\Ld = \frac{1}{2}m(\kappa)\be^{-\frac 12}$ establishes \eqref{ProbW}.
\end{proof}

\begin{lemma}\label{LEM:MassWdl}
Let $\kappa_0$ be as in Lemma~\ref{LEM:ZbeA}, $0<\kappa<\kappa_0$, and assume that $\eps<\eps_0(\kk) \ll \min( \kappa, [m(\kappa)\wedge m(2\kk)])^2$ and let $\be_1(\s,K,\eps,\eps_1)$ be as in Proposition~\ref{PROP:ZGK}.
Let $V_{\be}$ be an $\eps^2$-almost optimiser for the variational formula associated to $\log \mathaccent"7D Z_{\be,\s,K}$ (see \eqref{varZK}). For $\dl_{\ast}$ as in Proposition~\ref{PROP:part3} (further decreased as in Proposition~\ref{PROP:UpperK}, with $\eps_5=\eps$, when $K<\frac{c_{\M}}{2}$), let $\cj{\dl}_{\ast}:= \dl_{k_{\ast}}$ as given from \eqref{WWbdfinal}.
We decompose 
\begin{align}
V_{\be} = W_{\be}+U_{\be} \label{Vdecompld}
\end{align}
where $W_{\be}:=W_{\be,\cj{\dl}^{1/2}_{\ast}}$ and $U_{\be}:=U_{\be,\cj{\dl}_{\ast}}$ are defined as in \eqref{Wdef} and \eqref{U}, respectively. Let $M\geq M_0$, and let $D_{\be}$ and $E_{\be,M}$ be the events defined in \eqref{Dbe} and \eqref{EbM}, respectively.
Then for every $0<\be<\be_1(\s,K,\eps,\eps_1)$, with $$\wt{J}_{\be}:=\be^{-\frac12}I_{\M}(K)\ind_{M_{\be,K+\eps}}(Y_{\be}(1)+W_{\be,\cj{\dl}_{\ast}}(1)),$$ it holds that
\begin{align}
\log \mathaccent"7D Z_{\be,\s,K} 
&= \E\bigg[ \bigg( \s \be \|U_{\be}(1)-[U_{\be}(1)]\|_{L^{4}}^4 
-\tfrac{1-\eps}{2}\| \dot{U}_{\be}\|_{L^{2}_{t}H^{1}_{\be}}^{2}   \bigg) \ind_{\{M(Y_{\be}(1)+V_{\be}(1))\leq K\be^{-\frac 12}\}\cap D_{\be}\cap E_{\be,M}} \notag \\
& \hphantom{XXXXX}   -\tfrac{1-\eps}{2}\|\dot{W}_{\be,\cj{\dl}_{\ast}}\|_{L^{2}_{t}H^{1}_{\be}}^{2}+\wt{J}_{\be}\bigg] +O(\eps \be^{-\frac 12}) +O(\eps^{-3}\be^{\frac 12}).
\label{ZbeldU}
\end{align}
Furthermore, it holds that
\begin{align}
\PP( |M(Y_{\be}(1)+W_{\be,\cj{\dl}_{\ast}}(1))-M_{\ld}|> \kk\be^{-\frac 12})\leq  C(K,\s)m(\kappa)^{-1}(\eps +\be^{\frac 12}), 
\label{MassW}\\
\bigg| \tfrac{1-\eps}{2}\E\Big[ \|\dot{W}_{\be,\cj{\dl}_{\ast}}\|_{L^{2}_{t}H^{1}_{\be}}^{2} \Big] + \be^{-\frac 12}F_{0,\M}(\ld) + \ld M_{\ld}\bigg| \leq O( \kk \be^{-\frac 12})+O(\eps^{-3}\be^{\frac 12}). \label{MassW2}
\end{align}
\end{lemma}

\begin{proof}
 We revisit the analysis in Section~\ref{SEC:upper}.
Define
\begin{align*}
    G_{0}(Y_{\be},V_{\be}):= \s\be \|Y_{\be}(1)+V_{\be}(1)\|_{L^4}^4 \ind_{M_{\be,K}}(Y_{\be}(1)+V_{\be}(1))+\wt{J}(Y_{\be},V_{\be})  -\tfrac12 \| \dot{V}_{\be}\|_{L^2_t H^{1}_{\be}}^2.
\end{align*}
 Let $V_{\be}$ be an $\eps^2$-almost optimiser for the variational formula for $\mathaccent"7D Z_{\be,\s,K}$ (see \eqref{varZK}), namely, 
  \begin{align}
 \Big| \E_{\mu_{\be}} \Big[ G_{0}(Y_{\be},V_{\be})\Big]
 &- \log \mathaccent"7D Z_{\be,\s,K}\Big| \leq \eps^2. 
 \label{MassW1}
\end{align}
  It follows from \eqref{ZrateK} that \eqref{MassW1} implies
  \begin{align}
 \Big| \E_{\mu_{\be}} \Big[ G_{0}(Y_{\be},V_{\be}) \Big]- \log Z_{\be;A}\Big| 
 & \leq O( \eps \be^{-\frac 12}) +O(\eps^{-3}\be^{\frac 12}). \label{MassW1b}
\end{align}

By following the arguments in Subsections \ref{SEC:Upperprelims}--\ref{SUBSEC:smallK}, we get
\begin{align}
\E[ G_{0}(Y_{\be}, V_{\be})]
&\leq \E\bigg[ \bigg( \s \be \|U_{\be}(1)-[U_{\be}(1)]\|_{L^{4}}^4 
-\tfrac{1-\eps}{2}\| \dot{U}_{\be}\|_{L^{2}_{t}H^{1}_{\be}}^{2}   \bigg) \ind_{\{M(Y_{\be}(1)+V_{\be}(1))\leq K\be^{-\frac 12}\}}\ind_{D_{\be}\cap E_{\be,M}}  \notag \\
& \hphantom{XXX}  -\tfrac{1-\eps}{2}\|\dot{W}_{\be,\cj{\dl}_{\ast}} \|_{L^{2}_{t}H^{1}_{\be}}^{2}+\wt{J}_{\be}  \bigg]  +O(\eps \be^{-\frac 12}) +O(\eps^{-1}\be^{\frac 12}).\label{ZbeldU2}
\end{align}

Proceeding further in the steps of Propositions~\ref{PROP:part3} and \ref{PROP:Upper}, we further bound \eqref{ZbeldU2} by
\begin{align}
& \E[ G_{0}(Y_{\be}, V_{\be})] \notag   \\
 &\leq \text{RHS} \eqref{ZbeldU2} \notag \\
 & \leq \tfrac{1}{q(\eps,\be)} \E\big[ q(\eps,\be)A_{\frac{1-\eps}{2}}(K\be^{-\frac 12}-M(Y_{\be}+W_{\be,\cj{\dl}_{\ast}}), \be,\wt{\s})_{+} \ind_{D_{\be}\cap E_{\be,M}} +q(\eps,\be)\wt{J}_{\be} \notag \\
 & \hphantom{\leq \tfrac{1}{q(\eps,\be)} \E\big[} - \tfrac 12 \|\dot{W}_{\be,\cj{\dl}_{\ast}}\|_{L^2_{t}H^{1}_{\be}}^{2} \big] +O(\eps \be^{-\frac 12}) +O(\eps^{-1}\be^{\frac 12}) \notag \\
 & \leq   \tfrac{1}{q(\eps,\be)} \log \E_{\mu_{\be}}\Big[ \exp\big( q(\eps,\be)\mathsf{G}(u)\big)\Big]   +O(\eps \be^{-\frac 12}) +O(\eps^{-1}\be^{\frac 12}) \notag  \\
 &\leq   \log \E_{\mu_{\be}}\Big[ \exp\big( \mathsf{G}(u)\big)\Big]   +O(\eps \be^{-\frac 12}) +O(\eps^{-3}\be^{\frac 12}) \notag  \\
 & = \log Z_{\be;A}+O(\eps \be^{-\frac 12}) +O(\eps^{-3}\be^{\frac 12}), \label{GZbeA}
\end{align}
where in the second to last step we removed the factor $q(\eps,\be)$ as in the proof of Proposition~\ref{PROP:ZGK}, and in the last step we used \eqref{ZbeAdef}. 

Combining \eqref{MassW1}, \eqref{MassW1b} and \eqref{ZrateK}, we thus find that 
\begin{align}
\log \mathaccent"7D Z_{\be,\s,K} = \log Z_{\be;A}+O(\eps \be^{-\frac 12}) +O(\eps^{-1}\be^{\frac 12})
\label{Zsame}
\end{align} 
and with \eqref{GZbeA} we also obtain that 
\begin{align}
 \bigg|  \E\bigg[ \mathsf{G}(Y_{\be}+W_{\be,\cj{\dl}_{\ast}})  -\tfrac{1-\eps}{2}\|\dot{W}_{\be,\cj{\dl}_{\ast}}\|_{L^{2}_{t}H^{1}_{\be}}^{2}\bigg]  -\log Z_{\be;A}\bigg|   \leq O(\eps \be^{-\frac 12}) +O(\eps^{-3}\be^{\frac 12}).\label{ZbeldU22}
\end{align}
In view of \eqref{ZbeldU22} and \eqref{ZrateK}, we have shown that in fact $W_{\be,\cj{\dl}_{\ast}}$ is an $O(\eps \be^{-\frac 12})$-almost optimiser for the variational formula associated to $Z_{\be;A}$, and thus by Lemma~\ref{LEM:ZbeA}, we conclude \eqref{MassW}.

Lastly, we establish \eqref{MassW2}. To this end, we note that 
\begin{align}
\E\Big[ \big| A_{\frac{1-\eps}{2}}(K\be^{-\frac{1}{2}}-M(Y_{\be}+W_{\be,\cj{\dl}_{\ast}}),\be,\wt{\s})_{+}-A_{\frac{1-\eps}{2}}(K\be^{-\frac 12}-M_{\ld},\be,\wt{\s})_{+}\big| \Big] \leq O([ \eps^{\frac 12}+\kk] \be^{-\frac 12}).
\label{Aclose}
\end{align}
Indeed, by denoting
\begin{align*}
\mathcal{A}_{\be}: = A_{\frac{1-\eps}{2}}(K\be^{-\frac{1}{2}}-M(Y_{\be}+W_{\be,\cj{\dl}_{\ast}}),\be,\wt{\s})_{+}-A_{\frac{1-\eps}{2}}(K\be^{-\frac 12}-M_{\ld},\be,\wt{\s})_{+},
\end{align*} 
on the one hand, we have by \eqref{Arescale} and \eqref{MassW} that
\begin{align*}
\E\big[ |\A_{\be}|\ind_{Y_{\be}+W_{\be,\cj{\dl}_{\ast}}\in \mathfrak{B}_{\kappa}}\big] 
&\leq C(K,\s) \be^{-\frac 12} 
\PP( Y_{\be}+W_{\be,\cj{\dl}_{\ast}}\in \mathfrak{B}_{\kappa})  \\
&\leq C(K,\s) m(\kk)^{-1}( \eps \be^{-\frac 12}+1)  \\
& = O( \eps^{\frac 12} \be^{-\frac 12}).
\end{align*}
On the other hand, by \eqref{ALip}, we have
\begin{align*}
|\A_{\be}|\ind_{Y_{\be}+W_{\be,\cj{\dl}_{\ast}}\in \mathfrak{B}^{c}_{\kappa}}  \leq C(K,\s)|M(Y_{\be}+W_{\be,\cj{\dl}_{\ast}})-M_{\ld}| \ind_{Y_{\be}+W_{\be,\cj{\dl}_{\ast}}\in \mathfrak{B}^{c}_{\kappa}}  \leq O(\kk \be^{-\frac 12}).
\end{align*}
Combining these estimates establishes \eqref{Aclose}. Moreover, since $M_{\be,K+\eps}^{c}\subseteq\mathfrak{B}_{\kappa}$ (as $M_{\ld}=(K-x_1)\be^{-\frac12}$ and $\kappa<\kappa_0<x_1$), \eqref{MassW} gives, as in the bound on $\E\big[ |\A_{\be}|\ind_{Y_{\be}+W_{\be,\cj{\dl}_{\ast}}\in \mathfrak{B}_{\kappa}}\big]$ above,
\begin{align}
\E[\wt{J}_{\be}]=\be^{-\frac12}I_{\M}(K)\big(1-\PP(Y_{\be}+W_{\be,\cj{\dl}_{\ast}}\notin M_{\be,K+\eps})\big)=\be^{-\frac12}I_{\M}(K)+O(\eps^{\frac12}\be^{-\frac12}). \label{Jclose}
\end{align}
Then, \eqref{MassW2} follows by using \eqref{Aclose} and \eqref{Jclose} in \eqref{ZbeldU22} along with \eqref{Mld},\eqref{ZrateK}, and \eqref{GMdef}.
\end{proof}

 We now show that, with high probability, $U_{\be}$ almost optimises \eqref{Adef}.

\begin{lemma}[Optimality of $U_{\be}$]\label{LEM:Uopt}
Let $\kk_0=\kk_0(\s,K)>0$ be as in Lemma~\ref{LEM:ZbeA}, let $0<\kk<\kk_0$, let $0<\eps<\eps_0(\kk) \ll \min( \kappa, [m(\kappa)\wedge m(2\kk)])^2$  and $\be\ll \eps^{4}$. 
Define $\wt{U}_{\be}(t): = U_{\be}(t) - [ U_{\be}(t)]$ and recall that  
\begin{align*}
\EE_{\be,\s,\g}(\wt{U}_{\be}) 
= \s \be \| \wt{U}_{\be}(1)\|_{L^{4}}^{4} - 
\tfrac{1-\eps}{2} \| \wt{U}_{\be}(1)\|_{ H^{1}_{\be}}^{2}.
\end{align*}
Then, there is a constant $\wt{c}_{K,\s}>0$ such that
\begin{align}
\PP\big( A(K\be^{-\frac 12}-M_{\ld},\be,\wt{\s}) -\EE_{\be,\s,\g}(\wt{U}_{\be})> \kk^{\frac 12} \be^{-\frac 12}\big) &\leq  O(\kk^{\frac 12}), \label{Aevent}\\
\PP\big( K\be^{-\frac 12}-M_{\ld} -M(\wt{U}_{\be}(1))>\wt{c}_{K,\s}\kk^{\frac 12} \be^{-\frac 12}\big) &\leq   O(\kk^{\frac 12}), \label{Aevent2}\\
\PP\big( M(\wt{U}_{\be}(1))>K\be^{-\frac 12}-M_{\ld}+   \kappa^{\frac 12} \be^{-\frac 12}\big) &\leq O(\kk^{\frac 12})  . \label{Aevent3}
\end{align}
In particular, there is an event $\Sigma_{\be,\eps,\kappa}$, contained in $D_{\be}\cap E_{\be,M}$, with
\begin{align}
\PP( \Sigma_{\be,\eps,\kappa}^{c}) \leq  O(\kk^{\frac 12}) \label{Sigmaset}
\end{align}
and such that on this event, it holds that
\begin{align}
\begin{split}
A(K\be^{-\frac 12}-M_{\ld},\be,\wt{\s}) - \kk^{\frac 12} \be^{-\frac 12} \leq \EE_{\be,\s,\g}(\wt{U}_{\be}), \\
|K\be^{-\frac 12}-M_{\ld} -M(\wt{U}_{\be}(1))| \leq  (\wt{c}_{K,\s}+1)\kk^{\frac 12}\be^{-\frac 12}.
\end{split}\label{Uao}
\end{align}
\end{lemma}

\begin{proof}
We define $\Sigma_{\be,\eps,\kappa}$ as the intersection of $D_{\be}\cap E_{\be,M}$ with the complements of the events in \eqref{Aevent}, \eqref{Aevent2}, \eqref{Aevent3}, and \eqref{MassW}. Then \eqref{Uao} holds on $\Sigma_{\be,\eps,\kappa}$, and \eqref{Sigmaset} follows from these estimates together with \eqref{Ubec}. 

It remains to prove \eqref{Aevent}, \eqref{Aevent2}, and \eqref{Aevent3}. 

We begin with \eqref{Aevent}. 
It follows from \eqref{ZbeldU}, together with \eqref{MassW2}, \eqref{Jclose}, \eqref{ZrateK}, \eqref{GMdef}, and \eqref{Arescale}, that
\begin{align}
\begin{split}
A(K\be^{-\frac 12}-M_{\ld}, \be ,\wt{\s})\leq  & \E\big[ \EE(\wt{U}_{\be}) \ind_{\{M(Y_{\be}(1)+V_{\be}(1))\leq K\be^{-\frac 12}\}} \ind_{D_{\be}\cap E_{\be,M}}\big]  \\
&+  O(\kappa\be^{-\frac 12}) + O( \eps^{-3} \be^{\frac 12}) .
\end{split} \label{Ulower}
\end{align}
To  simplify the notation, we define 
\begin{align*}
\mathfrak{U}_{\be} := \mathfrak{U}_{\be,\eps,\kappa, K, \s} :=\{M(Y_{\be}(1)+V_{\be}(1))\leq K\be^{-\frac 12}\}\cap D_{\be} \cap E_{\be,M} .
\end{align*}
We first estimate the probability of the event $\mathfrak{U}_{\be}^{c}$.
 As $V_{\be}$ is an $\eps^{2}$-almost optimiser for the variational formula for $\Hrho_{\be,\s,K}$,  Proposition~\ref{PROP:TV} combined with \eqref{rhoK} and \eqref{ZrateK} imply 
 \begin{align}
\PP( M(Y_{\be}(1)+V_{\be}(1)) >\wt{K}\be^{-\frac 12}) \leq \eps + e^{-\frac 12 (G_{\M}(\s,K)+I_{\M}(K))\be^{-\frac 12}}
\label{Aevent1718}
\end{align}
for any $\wt{K}\geq K$.
Next, by \eqref{Dbprob} and \eqref{FbMc}, we have 
\begin{align}
\PP( D_{\be}^{c} \cup E_{\be,M,>}) = O( \eps^{\frac 32} + e^{-C\be^{-\frac 18}}). \label{Aevent1719}
\end{align}
Continuing, \eqref{Vbebd1}, \eqref{WbyV} and \eqref{MassW} give
\begin{align*}
\PP( E_{\be,M,<}) & \leq \PP( M(W_{\be,\dl}) \leq (1+\eps + \eps^{-1}\be^{\frac 12})M^{-1}\be^{-\frac 12}) \\
& \leq\PP( \{M(W_{\be,\dl}) \leq (1+\eps + \eps^{-1}\be^{\frac 12})M^{-1}\be^{-\frac 12}\} \cap \{ Y_{\be}+W_{\be,\dl}\in \mathfrak{B}_{\kk}^{c}\}) + \PP(Y_{\be}+W_{\be,\dl}\in \mathfrak{B}_{\kk}) \\
& \leq \PP\big( M(Y_{\be}(1)) \leq  [ K-x_1 +O(\kk+M^{-\frac12})]\be^{-\frac 12}\big) + C(K,\s)m(\kk)^{-1}[ \eps +\be^{\frac 12}].
\end{align*}
Since $K-x_1<\frac{c_{\M}}{2}$ by \eqref{K-x1}, by reducing $\kk_0$ and enlarging $M_0$ if necessary, we may assume that $K-x_1 +O(\kk+M^{-\frac12})<\frac{c_{\M}}{2}$. Then, by using \eqref{LDP1}, we obtain
\begin{align*}
\PP\big( M(Y_{\be}(1)) \leq  [ K-x_1 +O(\kk+M^{-\frac12})]\be^{-\frac 12}\big) \les  e^{-c(\s,K)\be^{-\frac 12}}
\end{align*}
for some $c(\s,K)>0$.
Combining this with \eqref{Aevent1718} and \eqref{Aevent1719}, we obtain
\begin{align}
\PP( \mathfrak{U}_{\be}^{c})  = O( m(\kk)^{-1}[ \eps+ \be^{\frac 12}]), \label{Ubec}
\end{align}
and hence
\begin{align*}
\PP&\big( A(K\be^{-\frac 12}-M_{\ld},\be,\wt{\s}) -\EE(\wt{U}_{\be})> \kk^{\frac 12} \be^{-\frac 12}\big) \\
& \leq \PP\big( \{ A(K\be^{-\frac 12}-M_{\ld},\be,\wt{\s}) -\EE(\wt{U}_{\be})> \kk^{\frac 12} \be^{-\frac 12} \} \cap \mathfrak{U}_{\be}\big)+O( m(\kk)^{-1}[ \eps+ \be^{\frac 12}]).
\end{align*}
Set $X_{\be}:=A(K\be^{-\frac 12}-M_{\ld},\be,\wt{\s}) -\EE(\wt{U}_{\be})$. As $X_\be$ need not be nonnegative, we apply Markov's inequality to $|X_\be|=X_\be+2(X_\be)_-\geq (X_\be)_+$. By \eqref{Ulower} and \eqref{Apos}, we have $\E[X_\be\ind_{\mathfrak{U}_\be}]\leq O(\kk\be^{-\frac12})+O(\eps^{-3}\be^{\frac12})$. We claim that
\begin{align}
\E[(X_\be)_-\ind_{\mathfrak{U}_\be}] = O(\kk\be^{-\frac12}). \label{Xneg}
\end{align}
Assuming \eqref{Xneg}, Markov's inequality gives
\begin{align*}
\PP\big( \{ X_\be>\kk^{\frac 12} \be^{-\frac 12} \} \cap \mathfrak{U}_{\be}\big)
\leq (\kk^{\frac 12} \be^{-\frac 12})^{-1} \E \big[ \big( X_\be +2(X_\be)_- \big) \ind_{\mathfrak{U}_{\be}} \big]
\leq O( \kk^{\frac 12})  + O(  \kk^{-\frac 12}\eps^{-3} \be)= O(\kk^{\frac 12}).
\end{align*}
To prove \eqref{Xneg}, recall $\wt{W}_\be:=W_{\be,\dl^{1/2}}(1)-W_{\be,\dl}(1)$ with $\dl=\cj{\dl}_\ast$. On $\mathfrak{U}_\be$, \eqref{UL2bd} gives $M(\wt{U}_\be(1))\leq \cj{L}$, so that, by \eqref{AA02} and the monotonicity of $L\mapsto A_\g(L,\be,\s)_+$, we have $\EE(\wt{U}_\be)\leq A_\g(\cj{L},\be,\s)_+$. Moreover, by \eqref{Arescale} and \eqref{AA01}, $A_\g(x_1\be^{-\frac12},\be,\s)_+\leq A(x_1\be^{-\frac12},\be,\wt{\s})+C\eps\be^{-\frac12}$ and hence on $\mathfrak{U}_\be$,
\begin{align*}
(X_\be)_-\leq C\be\,\cj{L}^{2}\,(\cj{L}-x_1\be^{-\frac12})_+ + C\eps\be^{-\frac12}.
\end{align*}
By \eqref{UL2bd}, if $\cj{\dl}_\ast$ is chosen small enough depending on $M$ and $\kk$, then, for $\be$ small, $$\cj{L}-x_1\be^{-\frac12}\leq (M_\ld-M(Y_\be(1)+W_{\be,\dl}(1)))_+ +\kk\be^{-\frac12}+C(K)\big(\be^{-\frac14}\|\wt{W}_\be\|_{L^2}+\| \wt{W}_\be\|_{L^2}^2\big).$$ Using the restriction to $E_{\be,M}$, by \eqref{Vbebd1} and \eqref{WbyV},  we also have  
$$\be\cj{L}^2\leq C(K)(1+M\be^{\frac12}\|\wt{W}_\be\|_{L^2}^2).$$ 

Combining these inequalities, on $\mathfrak{U}_\be$, we have
\begin{align*}
(X_\be)_-\leq C\Big[(M_\ld-M(Y_\be(1)+W_{\be,\dl}(1)))_+ +(\kk+\eps)\be^{-\frac12}+\be^{-\frac14}\|\wt{W}_\be\|_{L^2}+M^{2}\|\wt{W}_\be\|_{L^2}^2\Big].
\end{align*}
Since $(M_\ld-M(Y_\be(1)+W_{\be,\dl}(1)))_+\leq \kk\be^{-\frac12}+M_\ld\ind_{\{Y_\be+W_{\be,\dl}\in\mathfrak{B}_\kk\}}$, \eqref{MassW}, \eqref{WWbdfinal} and the Cauchy--Schwarz inequality yield
\begin{align*}
\E[(X_\be)_-\ind_{\mathfrak{U}_\be}]\leq C\Big[\kk+\eps+m(\kk)^{-1}(\eps+\be^{\frac12})+\big((N^{-1}+N\be^{2\al})M\big)^{\frac12}+M^{3}(N^{-1}+N\be^{2\al})\Big]\be^{-\frac12},
\end{align*}
which gives \eqref{Xneg}, provided that $N$ (in \eqref{WWbdfinal}) is chosen large enough depending on $M$ and $\kk$, and $\be$ is small enough. This completes the proof of \eqref{Aevent}.

We move on to \eqref{Aevent2}. Let $0<\zeta_0<x_1-x_0$ to be chosen later.
Then, on the event that
\begin{align*}
K\be^{-\frac 12}-M_{\ld}-M(\wt{U}_{\be}(1)) > \zeta_0 \be^{-\frac 12},
\end{align*}
since $\mathcal{E}_{\be,\s,\g}(\wt{U}_{\be})\leq A_{\g}(M(\wt{U}_{\be}(1)), \be,\s)_{+}$ by \eqref{AA02} and $L\mapsto A_{\g}(L,\be,\s)_+$ is non-decreasing, we have
\begin{align*}
A_{\g}(K\be^{-\frac 12}-M_{\ld},\be,\s)_{+} - \mathcal{E}_{\be,\s,\g}(\wt{U}_{\be}) & \geq A_{\g}(K\be^{-\frac 12}-M_{\ld},\be,\s)_{+} -A_{\g}(M(\wt{U}_{\be}(1)), \be,\s)_{+} \\
& \geq  A_{\g}(K\be^{-\frac 12}-M_{\ld},\be,\s)_{+}-A_{\g}(K\be^{-\frac 12}-M_{\ld}-\zeta_0 \be^{-\frac 12} , \be,\s)_{+} \\
& \geq c_{K,\s}\zeta_0 \be^{-\frac 12}.
\end{align*}
Thus, by setting $\zeta_0 = 2c_{K,\s}^{-1}\kk^{\frac 12}=: \wt{c}_{K,\s}\kk^{\frac 12}$ and using that $C(K,\s)\eps<\kk^{\frac12}$, we have
\begin{align*}
\PP(K\be^{-\frac 12}-M_{\ld}-M(\wt{U}_{\be}(1)) >  \wt{c}_{K,\s} \kk^{\frac 12} \be^{-\frac 12}) \leq \PP(A(K\be^{-\frac 12}-M_{\ld},\be,\wt{\s}) - \mathcal{E}_{\be,\s,\g}(\wt{U}_{\be}) > \kk^{\frac 12}\be^{-\frac 12}),
\end{align*}
yielding \eqref{Aevent2} by \eqref{Aevent}.

For \eqref{Aevent3}, we write 
\begin{align*}
\mathfrak{M}_{\be,\kk} :  =\{ M(\wt{U}_{\be}(1))>K\be^{-\frac 12}-M_{\ld}+   \kappa^{\frac 12} \be^{-\frac 12} \}.
\end{align*}
Then, by using \eqref{MassW} and \eqref{Ubec},
\begin{align*}
\PP( \mathfrak{M}_{\be,\kk}) &\leq \PP( \mathfrak{M}_{\be,\kk} \cap D_{\be}\cap E_{\be,M}\cap \{Y_{\be}+W_{\be,\dl}\in \mathfrak{B}_{\kk}^{c}\}) + \PP(D_{\be}^{c}\cup E_{\be,M}^{c} \cup \{Y_{\be}+W_{\be,\dl}\in \mathfrak{B}_{\kk}\}) \\
& \leq  \PP( \mathfrak{M}_{\be,\kk} \cap D_{\be}\cap E_{\be,M}\cap \{Y_{\be}+W_{\be,\dl}\in \mathfrak{B}_{\kk}^{c}\}) + O( m(\kk)^{-1}[\eps+\be^{\frac 12}]).
\end{align*}
For the first term, we use Markov's inequality, \eqref{WWbdfinal}, \eqref{massdecomp}, \eqref{Umean}, and \eqref{Aevent1718} to obtain
\begin{align*}
&\PP( \mathfrak{M}_{\be,\kk} \cap D_{\be}\cap E_{\be,M}\cap \{Y_{\be}+W_{\be,\dl}\in \mathfrak{B}_{\kk}^{c}\})  \\
& \leq \PP( M(Y_{\be}+V_{\be}) > [K+\kk] \be^{-\frac 12})  + \PP\big(  D_{\be} \cap E_{\be,M} \cap \{\|\dot{W}_{\be,\dl_{k_{\ast}}^{1/2}}-\dot{W}_{\be, \dl_{k_{\ast}}}\|_{L^2_{t} H^{1}_{\be}}^{2} >N^{-\frac12}M\be^{-\frac 12}\}\big)  \\
& \leq O(\kk^{\frac 12}).
\end{align*}
This completes the proof of \eqref{Aevent3}.
\end{proof}

\begin{proposition} 
There exists $\wt{c}_{K,\s}'>0$ such that the following holds:
Let $\kk_0$, $\kk$, and $\eps$ be as in Lemma~\ref{LEM:Uopt}, with the additional condition that $0<\eps<\eps_0(\s,K)$ with $\eps_0 (\s,K)$ from  Lemma~\ref{LEM:StabilityT}. 
Let $\wt{\be}_0 =\min(\be_1(\s,K,\eps,\eps_1), \be_0(\s,K,\wt{c}_{K,\s}'\kk^{\frac 12}))$, where $\be_1(\s,K,\eps,\eps_1)$ is given in Proposition~\ref{PROP:ZGK} and $\be_0( \s,K,\wt{c}_{K,\s}'\kk^{\frac 12})$ is given in Lemma~\ref{LEM:StabilityT}. Then, there exists an event $\Sigma_{\be,\eps,\kk}$ such that 
\begin{align}
\PP( \Sigma_{\be,\eps,\kappa}^{c}) \leq O(\kk^{\frac 12}) \label{Sigmaset2}
\end{align}
and there exist random variables $y_{\be}\in (-\frac 12,\frac 12)$ and $\ta_{\be}\in [0,2\pi)$ such that for all $0<\be <\wt{\be}_0$, on $\Sigma_{\be,\eps,\kk}$, 
\begin{align}
    \| \wt{U}_{\be}(1) - e^{i\ta_{\be}}\tau_{y_{\be}} Q^{\chi}
    _{\be,x_1} \|_{H^{1}_{\be}(\T)} \leq C(\s,K) [\ef(\wt{c}_{K,\s}'\kk^{\frac 12})+\eps]\be^{-\frac 14},
\end{align}
where $Q^{\chi}_{\be,x_{1}}:= Q^{\chi}_{\be, x_{1}(\s,K),\frac 12}$ is as defined in \eqref{Qrho} with $x_1(\s,K)$ the unique maximiser from Proposition~\ref{PROP:admthr}, and $\ef(x)\to 0$ as $x\to 0$.
\end{proposition}
\begin{proof}
Let $\Sigma_{\be,\eps,\kk}$ be as in Lemma~\ref{LEM:Uopt}, which then satisfies \eqref{Sigmaset2}. In particular, on $\Sigma_{\be,\eps,\kk}$, \eqref{Uao} holds.   Define 
\begin{align}
d_{\be}(u) : = \inf_{y_0\in (-\frac 12,\frac 12), \ta \in [0,2\pi)} \| u- e^{i\ta} \tau_{y_0} Q^{\chi}_{\be,x_1}\|_{H^{1}_{\be}(\T)},
\end{align}
which is the $H^{1}_{\be}$-distance to the manifold generated by the ground state soliton $Q^{\chi}_{\be,x_1}$. Recall that $K\be^{-\frac12}-M_\ld = x_1\be^{-\frac12}$ and note that, by \eqref{Arescale} and \eqref{AA01}, $A_{\g}(x_1\be^{-\frac12},\be,\s)_{+}\leq A(x_1\be^{-\frac12},\be,\wt{\s})+C(K,\s)\eps\be^{-\frac12}$ with $\g=\frac{1-\eps}{2}$. Hence, setting $\wt{c}_{K,\s}':=2\max(1, \frac{\wt{c}_{K,\s}+1}{x_1})$ and $\eta := \wt{c}_{K,\s}'\kk^{\frac 12}$, the conditions \eqref{Uao} imply that $u=\wt{U}_{\be}(1)$ (which has mean zero) satisfies \eqref{StabuT} with $L=x_1$, provided that $C(K,\s)\eps<\kk^{\frac12}$ and $\kk_0$ is small enough so that $\eta<\eta_0$. Applying Lemma~\ref{LEM:StabilityT}, there exist $(y_{0},\ta_0) \in (-\frac 12,\frac 12)\times [0,2\pi)$ such that
\begin{align}
d_{\be}( \wt{U}_{\be}(1)) \leq \| \wt{U}_{\be}(1)- e^{i\ta_0} \tau_{y_0} Q^{\chi}_{\be,x_1}\|_{H^{1}_{\be}(\T)} < C(\s,x_1)[\ef(\wt{c}_{K,\s}'\kk^{\frac 12})+\eps ]\be^{-\frac 14},
\label{dsolU}
\end{align}
which completes the proof.
\end{proof}

\subsection[On the joint law of the Gaussian field and almost optimisers: preliminaries]{On the joint law of the Gaussian field and almost optimisers: preliminaries}\label{SUBSEC:jointlaw}

Throughout this section, we fix an $\eps^2$-almost optimiser $V_\be$ for the variational formula associated to $\log \mathaccent"7D Z_{\be,\s,K}$, and recall the decomposition 
$$ V_{\be} = W_{\be}+U_{\be} $$
as in \eqref{Vdecompld} and let $\wt{U}_{\be}:= U_{\be}-\int_{\T}U_{\be}dx$. Moreover, by the discussion in Remark~\ref{RMK:Sinv}, we may assume that $\Law(V_\be)$ is invariant under the map 
$$ \TT_{y_0,\ta}:  V_\be \mapsto e^{i\ta} V_\be(\cdot - y_0) $$
for every $(y_0, \ta) \in \T^2$.

\begin{lemma}\label{LEM:ThetaLaw}
Let $0<\eps_6\leq \eps_2$, where $\eps_2$ is as in Proposition~\ref{orthogonalDecomposition} with $L=x_1$ and $\g=\frac12$, and let $\mathcal{U}_{\eps_6}=\mathcal{U}^{\be}_{\eps_6}$ be as in \eqref{Ueps}. Define the map
    $$ \Phi: \mathcal{U}_{\eps_6} \to \T^2 \cong [-\tfrac12,\tfrac12) \times [0,2\pi)$$
    given by
    $$ \Phi(u) := (\Phi_1(u),\Phi_2(u)) = ( y_0, \ta),$$
    where $(v,  y_0, \ta)$ is the only triple with $v\in V_{\eps_1}$ (see Proposition~\ref{orthogonalDecomposition}) such that
    $$ u = e^{i\ta}v(\cdot - y_0) + e^{i\ta}Q^{\chi}_{\be,x_1}(\cdot - y_0).$$
    Then 
    \begin{align}
        \Law(\Phi(\wt{U}_\be)| \wt{U}_\be \in \mathcal{U}_{\eps_6}) = \tfrac{1}{2\pi} dy_0 d\ta. \label{Lawinvariance}
    \end{align}
\end{lemma}
\begin{proof}
    From the uniqueness of the decomposition in Proposition \ref{orthogonalDecomposition}, it is clear that for every $(y',\ta') \in \T^2$,
    \begin{align}
\Phi( \TT_{y', \ta'}u)  =\Phi(u) + (y',\ta'). \label{Drtrans}
\end{align}
    We also have that $\TT_{y',\ta'}u \in \mathcal{U}_{\eps_6} $ if and only if $u \in \mathcal{U}_{\eps_6}$. Moreover, by the definition of $U_\be$ (see \eqref{Wdef} and \eqref{U}), we have that $\Law(U_\be)$, and also $\Law( \wt{U}_{\be})$, are translation and phase invariant. Therefore, for every bounded function $F: \T^2 \to \R$, and for every $(y',\ta') \in \T^2$,  it follows from \eqref{Drtrans} that 
    \begin{align*}
        &\int_{\T^2} F(y_0,\ta) d  \Law(\Phi(\wt{U}_\be)| \wt{U}_\be \in \mathcal{U}_{\eps_6})(y_0, \ta) \\
        &= \E\Big[F(\Phi(\wt{U}_\be))\Big| \wt{U}_\be \in \mathcal{U}_{\eps_6} \Big] \\
        &= \E\Big[F(\Phi( \TT_{y',\ta'}\wt{U}_\be))| \TT_{y',\ta'}\wt{U}_\be \in \mathcal{U}_{\eps_6} \Big]\\
        &= \E\Big[F(\Phi(\wt{U}_\be) + ( y', \ta')) | \wt{U}_\be \in \mathcal{U}_{\eps_6} \Big] \\
        &= \int_{\T^2} F(y_0+y',\ta+\ta') d  \Law(\Phi(\wt{U}_\be)| \wt{U}_\be \in \mathcal{U}_{\eps_6})(y_0,\ta).
    \end{align*}
    Therefore, $\Law(\Phi(\wt{U}_\be)| \wt{U}_\be \in \mathcal{U}_{\eps_6})$ is a probability measure on the Borel sets of $\T^2$ which is invariant under translations, i.e.\ it is (a) Haar measure on $\T^2$. By uniqueness of the Haar measure, we then deduce \eqref{Lawinvariance}.
\end{proof}

We now define a family of sets where the phase and centre of the soliton are ``approximately constant''. 
Given $\eta>0$, we define 
\begin{align}
    \eta_{\be}: = \lfloor\eta \be^{-\frac 12}\rfloor \be^{\frac 12}, \label{etabeta}
\end{align}
so that $\eta_{\be}\be^{-\frac 12}$ is an integer. In particular, we impose that $2\be^{\frac 12}\leq \eta$ so that $\lfloor\eta \be^{-\frac 12}\rfloor \geq 1$ which implies the simple inequality:
\begin{align}
\eta^{-1}\be^{\frac 12}\leq  \frac{1}{\lfloor\eta \be^{-\frac 12}\rfloor} \leq \frac{1}{\eta \be^{-\frac 12}-1 } \leq \frac{\eta^{-1}\be^{\frac 12}}{1-\eta^{-1}\be^{\frac 12}} \leq 2\eta^{-1}\be^{\frac 12} \quad  \implies \quad \eta_{\be}^{-1}\be^{\frac 12}\sim \eta^{-1}\be^{\frac12}.
   \label{etabeta2}
\end{align}
We fix $\eta= \frac{2\pi}{n}$ for some integer $n\gg 1$ (see Lemma~\ref{LEM:Ekhdisjoint}), and define the intervals
$$ I^k_- = (-\tfrac12 + (k-1) \eta_{\be}^{-1} \beta^\frac12, -\tfrac12 + k \eta_{\be}^{-1} \beta^\frac12), \quad  J^h_- = ((h-1) \eta, h \eta), $$
where $1 \le k \le \eta_{\be} \beta^{-\frac12}$, $1 \le h \le \frac{2\pi}{\eta}$, and we set 
$$R_{-}^{k,h}:= I^k_- \times J^h_- \subset \T^2 \cong [-\tfrac12,\tfrac12) \times [0,2\pi).$$
Note that $\partial I_{-}^{k}=\{ y_{k,1}, y_{k,2}\}$, where $y_{k,1}:=-\frac 12+(k-1)\eta_{\be}^{-1}\be^{\frac 12}$ and $y_{k,2}:=y_{k,1}+\eta_{\be}^{-1}\be^{\frac 12}$. 
For $c\le 1$, we also use the notation $cI^k_-$ to denote the ``inner'' interval 
\begin{align}
    cI^k_- = \{ x \in I^k_-: d(x,\partial I^k_-) > \tfrac{1-c}{ 2} |I^k_-|\} \label{cinterval}
\end{align}
and similarly for $J^h_-$.
We note that the rectangles $R_{-}^{k,h}$
cover $\T^2$ once the endpoints are added.
We also define 
$$ I^k_+ = (-\tfrac12 + k \eta_{\be}^{-1} \beta^\frac12, \tfrac12 + (k-1) \eta_{\be}^{-1} \beta^\frac12), \quad J^h_+ = (h \eta, 2\pi + (h-1) \eta), $$
with the understanding that these intervals are intended as subsets of the circle.

For $1 \le k \le \eta_{\be} \beta^{-\frac12}$ and $1 \le h \le \frac{2\pi}{\eta}$, we then define the events
\begin{align}
        E_{k,h} &=E_{k,h}^{-} \cap E^{\partial}_{k}\cap \{ u\in C^0(\T)\} \cap E_{k}^{+}, \label{Ekh}
\end{align}
where we used the shorthand $x_1 =x_1(\s,K)$ and we defined
\begin{align}
E_{k,h}^{-}&: =\{ u\ind_{I^k_-} \in \mathcal{U}_{\eta} \} \cap \{ \Phi(u\ind_{I^k_-}) \in R_{-}^{k,h}\} \cap \Big\{ \Big| \medint\int_{\T} |u|^2\ind_{I_{-}^k}dx - \be^{-\frac12} x_1\Big| \le \eta \be^{-\frac12}\Big\} , \label{Ekh-}\\
E_{k}^{+}&:=   \Big\{ \max_{k'\neq k} \be \medint\int |u|^4 \ind_{I^{k'}_-}dx \le \tfrac{1}{4}x_1^2\eta \be^{-\frac12} \Big\}
\label{Ekh+}, \\
E_{k}^{\partial}& : =\bigg\{  \max_{y\in \partial I_{-}^{k}} \bigg|\lim_{\eps\to 0} \frac{1}{2\eps} \int_{y-\eps}^{y+\eps} u(x)dx \bigg|  \leq \eta\be^{-\frac 12}\bigg\}.\label{Ekhbdry}
\end{align}
Note that the event $E^{\partial}_{k} $ is a rigorous definition of the event
\begin{align*}
 \Big\{ \max_{y\in \partial I_{-}^{k}} \big|u(y)\big| \le   \eta\be^{-\frac12}\Big\}
\end{align*}
which would, in general, be ill-defined as a subset of $L^2(\T)$.

We now study properties of the events $E_{k,h}$, culminating in Proposition~\ref{PROP:Eprob} below.

\begin{lemma}\label{LEM:Ekhdisjoint} 
Let $0<\eta< \frac 14 x_1$. Then, the events $E_{k,h}$, for $1\leq k \leq \eta_{\be}\be^{-\frac 12}$ and $1\leq h \leq \frac{2\pi}{\eta}$, are pairwise disjoint. 
\end{lemma}
\begin{proof}
For fixed $k$, the rectangles $R_{-}^{k,h}$, $1\leq h\leq \frac{2\pi}{\eta}$, are pairwise disjoint, and so the events $E_{k,h}$ and $E_{k,h'}$ are disjoint for $h\neq h'$ by \eqref{Ekh-}. Hence, it is enough to notice that the events 
\begin{align}
E^{-,+}_{k}: = E_{k}^{+} \cap \Big\{ \Big| \medint\int_{\T} |u|^2\ind_{I_{-}^k}dx - \be^{-\frac12} x_1\Big| \le \eta \be^{-\frac12}\Big\}  \label{Ak-}
\end{align}
are disjoint as $k$ varies. To see this, suppose for contradiction that there are $k_1\neq k_2$ such that $E^{-,+}_{k_1}\cap E_{k_2}^{-,+}$ is nonempty and let $u$ belong to this intersection.  
As $u$ belongs to $E_{k_1}^{-,+}$, we have 
\begin{align*}
\be^{\frac 12}\| u \|_{L^2(I_{-}^{k_1})}^2  \geq x_1 -\eta.
\end{align*}
Meanwhile, by viewing $u$ as an element of $E_{k_2}^{+}$, we see that 
\begin{align*}
 \be \|u  \|_{L^4( I_{-}^{k_1} ) }^{4} \leq \tfrac{1}{4}x_1^2  \eta \be^{-\frac 12}.
\end{align*}
Thus, by H\"{o}lder's inequality and \eqref{etabeta2}, we have 
\begin{align*}
(x_1-\eta)^2 \leq \be\| u \|_{L^2(I_{-}^{k_1})}^4  \leq  \be |I_{-}^{k_1}| \| u\|_{L^{4}(I_{-}^{k_1})}^{4}
  \leq  \be \cdot 2\eta^{-1}\be^{\frac 12} \cdot \be^{-1}\cdot \tfrac{1}{4}x_1^2 \eta \be^{-\frac 12} =\tfrac{1}{2}x_1^2.
\end{align*}
As $\eta<\tfrac{1}{4}x_1$, this inequality would force $\tfrac{9}{16}x_1^2 \leq (x_1-\eta)^2  \leq \tfrac{1}{2}x_1^2$, which is absurd. This completes the proof.
\end{proof}

\begin{lemma}\label{LEM:Ekhinclude}
    For $0<\be \ll \eta^4 \ll 1$ and $1 \le k \le \eta_{\be} \beta^{-\frac12}$, $1 \le h \le \frac{2\pi}{\eta}$, we have that
    \begin{align*}
        &\{ Y_\be  + V_\be \in E_{k,h} \}
        \\
        &\supseteq \{ Y_\be \in C^0(\T) \} \cap \{ \| Y_\be \|_{L^\infty(\T)} \le \eta^4 \be^{-\frac12}\} \\
        &\phantom{\supseteq\ } \cap
        \{ \be \|W_{\be}\|_{L^4}^{4} \le \eta^{16} \be^{-\frac12}\} \cap \bigcap_{k'=1}^{\eta_{\be} \be^{-\frac12}} \Big\{  \max_{x\in \partial I_{-}^{k'}} \big|W_\be(x)\big| \le \eta^2\be^{-\frac12}\Big\}
        \\
        &\phantom{\supseteq\ } \cap \{ \| U_\be \|_{H^1_\be} \le \eta^{-1}\be^{-\frac14}\} \cap \{ U_\be \in \mathcal{U}_{\eta^4} \} \cap \{ \Phi(U_\be) \in (1 - \eta^{\frac12}) R_-^{k,h}  \} \cap \bigcap_{k'=1}^{\eta_{\be} \be^{-\frac12}} \Big\{ \max_{x\in \partial I_{-}^{k'}} \big|U_\be(x)\big| \le \eta^2\be^{-\frac12}\Big\} .
    \end{align*}
\end{lemma}
\begin{proof}
    We call $S$ the event on the right-hand side. We show that $Y_{\be}+V_{\be}$ then belongs to each of the subsets that $E_{k,h}$ is composed of (see \eqref{Ekh}).
    
     On the event $S$, we have that 
    \begin{align*}
        \be \| Y_\be \|_{L^4 (I^{k_0}_-) }^4& \le \be \| Y_\be \|_{L^\infty}^4 |I^{k_0}_-| \le \be \eta^{16} \be^{-2} \cdot \eta_{\be}^{-1}\be^\frac12  \les \eta^{15}\be^{-\frac 12},    
        \end{align*}
        for any $1\leq k_0\leq \eta_{\be}\be^{-\frac 12}$.
        In particular, 
        \begin{align}
\be^{\frac 12}\| Y_\be \|_{L^2 (I^{k_0}_-) }^{2} \les \be^{\frac 12}|I^{k_0}_{-}|^{\frac 12}\| Y_\be \|_{L^4 (I^{k_0}_-) }^{2} \les \eta^{7}. \label{YIkL2}
\end{align}
    Therefore, by H\"older, for every $k_0$ we have that on the event $S$,
    \begin{align} 
\be^\frac12 \| Y_\be + W_\be \|_{L^2(I^{k_0}_-)}^2 & \les \be^{\frac 12}\|Y_{\be}\|_{L^{2}(I^{k_0}_{-})}^{2}+ \be^{\frac 12}|I_{-}^{k_0}|^{\frac 12} \|W_{\be}\|_{L^{4} (I_{-}^{k_0})  }^{2}
 \les \eta^{7}, \label{Y+WIknorm} \\
 \be \| Y_\be + W_\be \|_{L^4(I^{k_0}_-)}^{4} &\les \be  \| Y_\be \|_{L^4(I^{k_0}_-)}^{4} + \be  \| W_\be \|_{L^4(I^{k_0}_-)}^{4} \les  \eta^{15}\be^{-\frac 12}. \label{Y+WIknorm2}
    \end{align}
    Moreover, since $U_\be \in \mathcal{U}_{\eta^4}^\be$ and $\Phi(U_\be) \in (1 - \eta^{\frac12}) R_-^{k,h}$, the pair $(x_0,\ta):=\Phi(U_\be) \in (1-\eta^{\frac12})R_-^{k,h}$ satisfies (by \eqref{coordinatesContractionBound} in Proposition~\ref{orthogonalDecomposition}) 
    \begin{equation} \label{UclosetoQ}
        \be^\frac12 \|U_\be - e^{i\ta}Q(\cdot-x_0) \|_{L^2}^2 \les \eta^8,
    \end{equation} 
    where we used $Q$ as a shorthand for $Q^{\chi}_{\be,x_1}$.
    Note that since $x_0\in (1-\eta^{\frac 12})I^{k}_{-}$, \eqref{Qbe}, a rescaling, and the exponential decay of $Q$ imply     \begin{align}
\be^{\frac 12}\| Q^{\chi}_{\be,x_1}(\cdot - x_0)\|_{L^2(I_{+}^{k})}^{2}  \les \exp( - c\be^{-\frac 12} d(x_0, \partial I_{-}^{k})) \les \exp(-c\eta^{-\frac 12}) \les \eta^{7}. \label{Qouter}
\end{align}

Now from \eqref{Y+WIknorm}, \eqref{UclosetoQ} and \eqref{Qouter}, we also have that 
    \begin{align*}
        &\be^\frac12 \|(Y_{\be}+V_\be)\ind_{I^k_-} - e^{i\ta}Q(\cdot-x_0) \|_{L^2}^2 \\
        &
        \les \be^{\frac 12}\|U_\be\ind_{I^k_-} - e^{i\ta}Q(\cdot-x_0) \|_{L^2}^2 + \be^\frac12 \| Y_\be + W_\be \|_{L^2(I^k_-)}^2 \\
        &\les \be^{\frac 12} \|U_\be - e^{i\ta}Q(\cdot-x_0) \|_{L^2}^2 +\be^{\frac 12} \| Q(\cdot-x_0)\ind_{I^k_+} \|_{L^2}^2+ \be^\frac12 \| Y_\be + W_\be \|_{L^2(I^k_-)}^2 \\
        &\les \eta^8 + \eta^{7} + \eta^7.
    \end{align*}
    Thus, as long as $\eta$ is small enough, we have that $(Y_{\be}+V_\be)\ind_{I^k_-} \in \mathcal{U}_{\eta}.$ 
    Moreover, for $(x_0,\ta)\in (1-\eta^{\frac12})R_-^{k,h}$ as above, we have that
    \begin{align*}
        \eta^{\frac{7}{2}} &\gtrsim \be^{\frac 14} \| (Y_{\be}+V_\be)\ind_{I^k_-} - e^{i\Phi_2((Y_{\be}+V_\be)\ind_{I^k_-})}Q(\cdot - \Phi_1((Y_{\be}+V_\be)\ind_{I^k_-})) \|_{L^2} \\
        &\ge - \be^{\frac 14} \| (Y_{\be}+V_\be)\ind_{I^k_-} - e^{i\ta}Q(\cdot-x_0) \|_{L^2} \\
        &\hphantom{\ge}\ + \be^{\frac 14} \| e^{i\ta}Q(\cdot-x_0)- e^{i\Phi_2((Y_{\be}+V_\be)\ind_{I^k_-})}Q(\cdot - \Phi_1((Y_{\be}+V_\be)\ind_{I^k_-})) \|_{L^2} \\
        &\ge \be^{\frac 14}\| e^{i\ta}Q(\cdot-x_0)- e^{i\Phi_2((Y_{\be}+V_\be)\ind_{I^k_-})}Q(\cdot - \Phi_1((Y_{\be}+V_\be)\ind_{I^k_-})) \|_{L^2} - C\eta^{\frac{7}{2}},
    \end{align*}
    which implies that
    $$ \be^\frac14 \| e^{i\ta}Q(\cdot-x_0)- e^{i\Phi_2((Y_{\be}+V_\be)\ind_{I^k_-})}Q(\cdot - \Phi_1((Y_{\be}+V_\be)\ind_{I^k_-})) \|_{L^2} \les \eta^{\frac{7}{2}},$$
    from which, by Lemma~\ref{LEM:solparam} and for $\eta$ small enough, we obtain that
    $$ |\ta - \Phi_2((Y_{\be}+V_\be)\ind_{I^k_-})| + \be^{-\frac12}|x_0 - \Phi_1((Y_{\be}+V_\be)\ind_{I^k_-})| \les \eta^{\frac 72}.$$
    In particular, for $\eta \ll 1$, we deduce that
    $$ |\ta - \Phi_2((Y_{\be}+V_\be)\ind_{I^k_-})| < \tfrac{1}{2} \eta^{\frac{3}{2}} \quad \text{and} \quad |x_0 - \Phi_1((Y_{\be}+V_\be)\ind_{I^k_-})| < \tfrac12 \eta^{-\frac12}\be^{\frac12}.$$
    Since $(x_0,\ta) \in(1 - \eta^{\frac12}) R_-^{k,h}$, \eqref{cinterval} and \eqref{etabeta2} give $d(x_0,\partial I^k_-)> \frac12\eta^{\frac12}|I^k_-|\geq \frac12\eta^{-\frac12}\be^{\frac12}$ and $d(\ta,\partial J^h_-)> \frac12\eta^{\frac32}$, and thus
    $$ \Phi((Y_{\be}+V_\be)\ind_{I^k_-}) \in R_{-}^{k,h}. $$
    Now, by \eqref{Y+WIknorm}, \eqref{UclosetoQ} and the estimates above, we have
    \begin{align*}
   \bigg| \int_{I_{-}^{k}} |Y_{\be}+V_{\be}|^2 dx- x_1\be^{-\frac 12}\bigg| & \leq  \bigg| \int_{I_{-}^{k}}  (\tau_{x_0} Q)^2 dx- x_1\be^{-\frac 12}\bigg| +O(\eta^{\frac 72}\be^{-\frac 12}) \\
   & = \int_{\R\setminus I_{-}^{k}} (\tau_{x_0}Q)^2 dx + O(\eta^{\frac 72}\be^{-\frac 12})  \\
   & \leq \int_{|x| \ges \be^{\frac 12}\eta^{-\frac12}} Q(x)^2 dx + O(\eta^{\frac 72}\be^{-\frac 12})  \\
   & \les \be^{-\frac 12}e^{-c\eta^{-\frac12}} + O(\eta^{\frac 72}\be^{-\frac 12}) \\
   & \leq \eta \be^{-\frac 12},
    \end{align*}
    for $\eta$ small enough.
    
Next, the condition $Y_{\be}+V_\be \in C^0$ follows directly from $Y_\be \in C^0$ and the embedding $H^1_\be \embeds C^0$.
    Moreover, for every $x \in \partial I^k_\pm$, we have that 
    \begin{align*}
        |Y_{\be}(x) + V_\be(x)| &= |Y_\be(x) + W_\be(x) + U_\be(x)|\le \eta^4 \be^{-\frac12} + \eta^2 \be^{-\frac12} + \eta^2 \be^{-\frac12} \le \eta \be^{-\frac 12}
    \end{align*}
    for $\eta$ small enough. 
    
    Finally, for $k'\neq k$, by \eqref{GNSInomean} we have that
    \begin{align*}
        \be\|U_\be\|_{L^4(I^{k'}_-)}^4 \les \eta \be^{\frac12} \| U_\be \|_{L^2(I^{k'}_-)}^4 + \be \| U_\be \|_{L^2(I^{k'}_-)}^3 \|\dx U_\be\|_{L^2(I^{k'}_-)}.
    \end{align*}
    Moreover, from \eqref{UclosetoQ} and \eqref{Qouter}, we have that 
    \begin{align*}
        \be^\frac14 \| U_\be \|_{L^2(I^{k'}_-)} \les \eta^4 + \be^\frac14 \|Q(\cdot - x_0) \|_{L^2(I^{k'}_-)} \les \eta^{\frac 72}.
    \end{align*}
    Therefore, recalling that on $S$ we have that $ \| U_\be \|_{H^1_\be} \le \eta^{-1}\be^{-\frac14}$, we have that 
    \begin{align*}
        \be\|U_\be\|_{L^4(I^{k'}_-)}^4 \les \eta^{15}\be^{-\frac12} + \eta^{\frac{19}{2}}\be^{-\frac12} \les \eta^{\frac{19}{2}}\be^{-\frac12}.
    \end{align*}
    Together with \eqref{Y+WIknorm2}, we obtain that for every $k' \neq k$, on the event $S$,
    $$ \be \| Y_\be+V_\be \|_{L^4(I^{k'}_-)}^4 \le 8\be \| Y_\be+W_\be \|_{L^4(I^{k'}_-)}^4+8\be \| U_\be \|_{L^4(I^{k'}_-)}^4 \le \tfrac14 x_1^2\eta \be^{-\frac12},$$
    for any $\eta$ small enough, namely $Y_\be+V_\be\in E_k^+$. This completes the proof.
\end{proof}

\begin{proposition} \label{PROP:Eprob}
Define 
\begin{align*}
    \mathfrak{E}: =\bigcup_{k=1}^{\eta_{\be} \beta^{-\frac 12}} \bigcup_{h=1}^{\frac{2\pi}{\eta}} E_{k,h}. 
\end{align*}
    Then, by reducing $\eps_0>0$ so that $\eps_0\ll_{\s,K}\eta^{8}$, and choosing $\kk_0 =\kk_0(\eta)$ such that $\mathfrak{e}(\wt{c}_{K,\s}'\kk^{\frac 12}) \ll \eta^4$ for all $0<\kk<\kk_0$, there exists $\be_0>0$ such that, for all $0<\be<\be_0$, it holds that
    \begin{align}
   \Hrho_{\be,\s, K}(\mathfrak{E})\geq 1-  C'(\eta^{\frac 12} + \kk^{\frac 12}), \label{ProbE}
\end{align}
for some $C'=C'(\s,K)>0$. Moreover, 
\begin{align}
\Hrho_{\be,\s, K}(E_{k,h})&= \frac{\eta}{2\pi} \frac{1}{ \lfloor\eta \be^{-\frac 12}\rfloor }(1 - \Hrho_{\be,\s,K}( \mathfrak{E}^{c})),  \label{ProbEkh} \\
|\Hrho_{\be,\s, K}(E_{k,h})- \rho_{\be,\s, K}(E_{k,h})\big| & \les e^{-\frac12 (G_{\M}(\s,K)+I_{\M}(K))\be^{-\frac 12}}, \label{ProbEkh2}
\end{align}
for all $1\leq k\leq \eta_{\be}\be^{-\frac 12}$ and $1\leq h \leq \frac{2\pi}{\eta}$.
\end{proposition}

\begin{proof}
 We first claim that 
 \begin{align}
 \begin{split}
     \{ U_{\be}\in \,&\U_{\eta^4}\} \cap \{ \Phi(U_{\be})\in (1-\eta^{\frac 12})R_{-}^{k,h}\} \cap \bigg( \bigcap_{k'=1}^{\eta_{\be}\be^{-\frac 12}} \bigg\{ \max_{x\in \partial I_{-}^{k'}}|U_{\be}(x)|\leq \eta^{2}\be^{-\frac 12}\bigg\} \bigg)\\
     & \supseteq \{ U_{\be}\in \U_{\eta^4}\}  \cap \bigg( \bigcap_{k'=1}^{\eta_{\be}\be^{-\frac 12}} \bigg\{   \max_{x\in \partial I_{-}^{k'}}\big|U_{\be}-e^{i\Phi_2[U_{\be}]}\tau_{\Phi_1[U_{\be}]}Q_{\be,x_1,\frac 12}^{\chi} \big|(x)  \leq \tfrac{1}{2}\eta^2 \be^{-\frac 12}   \bigg\} \\
     & \hphantom{XXXXXXX} \cap \{ \Phi(U_{\be}) \in (1-\eta^{\frac 12})R_{-}^{k,h}\}.
     \end{split} \label{ProbE3}
 \end{align}
 Note that, for the right-hand side of \eqref{ProbE3}, the first event $\{ U_{\be}\in \U_{\eta^4}\}$ ensures that the translations and phases appearing in the second event exist and are well-defined. 
 
 Assume that $\o$ belongs to the event on the right-hand side of \eqref{ProbE3}. Then, for every $1\leq k'\leq \eta_{\be}\be^{-\frac12}$, we have that
 \begin{align}
   \max_{x\in \partial I_{-}^{k'}}\big|U_{\be}(x)\big|   \leq \tfrac 12 \eta^2 \be^{-\frac 12} + \max_{x\in \partial I_{-}^{k'}} (\tau_{\Phi_{1}[U_{\be}]}Q_{\be,x_1,\frac 12}^{\chi})(x). \label{ProbE4}
 \end{align}
Now from the third condition in \eqref{ProbE3}, we get that $\Phi_{1}(U_{\be})\in (1-\eta^{\frac 12})I_-^{k}$ which implies, with \eqref{etabeta2} and \eqref{cinterval}, that $d( \Phi_1[U_\be], \partial I_{-}^{k'})\geq d( \Phi_1[U_\be], \partial I_{-}^{k}) > \frac{1}{2}\eta^{-\frac 12}\be^{\frac 12}$ for every $k'$. Therefore, by the exponential decay of $Q_{1,x_1,\frac 12}$, we have
\begin{align*}
    \max_{x\in \partial I_{-}^{k'}} (\tau_{\Phi_{1}[U_{\be}]}Q_{\be,x_1,\frac 12}^{\chi})(x) \les \be^{-\frac 12}\exp( -c d( \Phi_1[U_\be], \partial I_{-}^{k'})\be^{-\frac 12}) \leq  \be^{-\frac 12} \exp(-c' \eta^{-\frac 12}) \leq \tfrac{1}{2}\eta^2 \be^{-\frac 12}
\end{align*}
for every $\eta\ll 1$. Inserting this bound back into \eqref{ProbE4} completes the proof of \eqref{ProbE3}. 

Combining Lemma~\ref{LEM:Ekhinclude} and \eqref{ProbE3}, we find
\begin{align}
\begin{split}
        &\{ Y_\be  + V_\be \in E_{k,h} \}
        \\
        &\supseteq \{ Y_\be \in C^0(\T) \} \cap \{ \| Y_\be \|_{L^\infty(\T)} \le \eta^4 \be^{-\frac12}\} \\
        &\phantom{\supseteq\ } \cap \{ \be \|W_{\be}\|_{L^4}^4 \le \eta^{16} \be^{-\frac12}\} \cap \bigcap_{k'=1}^{\eta_{\be} \be^{-\frac12}} \Big\{ \big|W_\be(y_{k',2})\big| \le \eta^2\be^{-\frac12}\Big\} \\
        &\phantom{\supseteq\ }\cap \{ \| U_\be \|_{H^1_\be} \le \eta^{-1}\be^{-\frac14}\} \cap \{ U_{\be}\in \U_{\eta^4}\}  \cap \bigg( \bigcap_{k'=1}^{\eta_{\be}\be^{-\frac 12}} \bigg\{   \max_{x\in \partial I_{-}^{k'}}\big|U_{\be}-e^{i\Phi_2[U_{\be}]}\tau_{\Phi_1[U_{\be}]}Q_{\be,x_1,\frac 12}^{\chi} \big|(x)  \leq \tfrac{1}{2}\eta^2 \be^{-\frac 12}   \bigg\} \\
     & \hphantom{X} \cap \{ \Phi(U_{\be}) \in (1-\eta^{\frac 12})R_{-}^{k,h}\} =: \Sigma_{\be,\eta}^{(1)}(k,h),
     \end{split} \label{ProbE5}
\end{align}
where we used that $\bigcup_{k'}\partial I^{k'}_- = \{y_{k',2}\}_{k'}$.
Note that all the events in the intersection defining $\Sigma_{\be,\eta}^{(1)}(k,h)$ in \eqref{ProbE5}, except for the last one, do not depend on $(k,h)$. Denoting their intersection by $\Sigma_{\be,\eta}^{(0)}$, we have
\begin{align*}
\Sigma_{\be,\eta}^{(1)}(k,h) &= \Sigma_{\be,\eta}^{(0)} \cap \{ \Phi(U_{\be}) \in (1-\eta^{\frac 12})R_{-}^{k,h}\}, \\
\bigcup_{k,h}\Sigma_{\be,\eta}^{(1)}(k,h) &= \Sigma_{\be,\eta}^{(0)} \cap \Big\{ \Phi(U_{\be}) \in \bigcup_{k,h}(1-\eta^{\frac 12})R_{-}^{k,h}\Big\},
\end{align*}
where the union is over $1\leq k\leq \eta_{\be}\be^{-\frac 12}$ and $1\leq h\leq \frac{2\pi}{\eta}$. Since $\mathfrak{E}=\bigcup_{k,h}E_{k,h}$, \eqref{ProbE5} gives $\{Y_\be+V_\be\in \mathfrak{E}\}\supseteq \bigcup_{k,h}\Sigma_{\be,\eta}^{(1)}(k,h)$. Therefore, as $V_{\be}$ is an $O(\eps^2)$-almost optimiser for the variational formula associated to $\mathaccent"7D Z_{\be,\s,K}$, it follows from Proposition~\ref{PROP:TV} that
\begin{align}
\begin{split}
   \Hrho_{\be,\s,K}(\mathfrak{E}^{c}) & \leq  \text{Law}(Y_{\be}+V_{\be})( \mathfrak{E}^{c}) +O(\eps) \\
   & \leq \PP\Big( \Big(\bigcup_{k,h}\Sigma_{\be,\eta}^{(1)}(k,h)\Big)^{c}\Big) + O(\eps)\\
   & \leq \PP\big( ( \Sigma_{\be,\eta}^{(0)})^{c}\big) + \PP\Big( \{U_{\be}\in \U_{\eta^4}\} \cap \Big\{ \Phi(U_{\be}) \notin \bigcup_{k,h}(1-\eta^{\frac 12})R_{-}^{k,h}\Big\}\Big) + O(\eps),
\end{split} \label{ProbE0}
\end{align}
where we used that $\{U_{\be}\in \U_{\eta^4}\}$ is one of the events defining $\Sigma_{\be,\eta}^{(0)}$ (this ensures that $\Phi(U_\be)$ is well defined).
It thus remains to control the probabilities of the complements of the events defining $\Sigma_{\be,\eta}^{(0)}$, and the last probability on the right-hand side of \eqref{ProbE0}. Note that the event $\{Y_{\be}\in C^{0}(\T)\}$ is of full probability. 

It follows from \eqref{YLinfty} and Markov's inequality that 
\begin{align}
    \PP( \|Y_{\be}\|_{L^{\infty}(\T)}>\eta^{4}\be^{-\frac 12}) \les \eta^{-4}\be^{\frac 14-}. \label{ProbE6}
\end{align}

Now we consider the events in \eqref{ProbE5} which include $W_{\be}$.
Let $\mathcal{W}_{\be,\eta}: = \{ \be \|W_{\be}\|_{L^{4}}^{4} \leq \eta^{16}\be^{-\frac 12}\}$. 
Recalling the definitions \eqref{Dbe}, \eqref{EbM}, \eqref{E>} and \eqref{E<} with $M_0=M_0(\eps,\s,K)$ chosen as in \eqref{M0}, by \eqref{Dbprob} and \eqref{FbMc}, we have 
\begin{align*}
    \PP\big(  \W_{\be,\eta}^{c} \big) 
     &\leq \PP(\W_{\be,\eta}^{c} \cap D_{\be}\cap E_{\be,M_0}\big)+  \PP(\W_{\be,\eta}^{c} \cap E_{\be,M_0,<}\big) + \PP(E_{\be,M_0,>}) +\PP(D_{\be}^{c}) \\
     & \leq \PP(\W_{\be,\eta}^{c} \cap D_{\be}\cap E_{\be,M_0}\big)+  \PP(\W_{\be,\eta}^{c} \cap E_{\be,M_0,<}\big) + C\eps^{2}+e^{-C\be^{-\frac 18}}.
\end{align*}
On the event $E_{\be,M_0,<}$, the Gagliardo--Nirenberg inequality with \eqref{Vbebd1} and \eqref{WbyV}  implies 
\begin{align*}
    \be\|W_{\be}\|_{L^4}^{4} & \leq \be^{\frac 12} \|W_{\be}\|_{L^2}^{3} \|W_{\be}\|_{H^{1}_{\be}}  \les \be^{\frac 12}(\tfrac{1}{M_0}\be^{-\frac 12}+ \tfrac{1}{\eps M_0})^2 \les \eps^{4}\be^{-\frac 12}+\eps^{2} \be^{\frac 12} \les \eps^{2} \be^{-\frac 12},
\end{align*}
where the implicit constant depends on $\s, K$. By choosing $\eps_0\ll \eta^{8}$, we see that for all $0<\eps\leq \eps_0$, the event $\W_{\be,\eta}^{c} \cap E_{\be,M_0,<}$ is empty. Similarly, on the event $D_{\be}\cap E_{\be,M_0}$, \eqref{UL4} (with $\dl=\cj{\dl}_{\ast}\leq \dl_{\ast}$) and \eqref{M0} imply 
\begin{align*}
     \be\|W_{\be}\|_{L^4}^{4} \les M_0  \dl_{\ast}^{\frac 12}\be^{-\frac 12} \les \eps^{48} \be^{-\frac 12}.
\end{align*}
As $\eps \ll \eta$, we see that the event $\W_{\be,\eta}^{c}\cap D_{\be}\cap E_{\be,M_0}$ is empty. Therefore, 
\begin{align}
    \PP( \mathcal{W}_{\be,\eta}^{c}) \les \eps^2 + e^{-C\be^{-\frac 18}}. \label{ProbE7}
\end{align}

For the $L^{\infty}$-part of $W_{\be}$ at the points $\{y_{k,2}\}_{k}=\bigcup_{k'}\partial I^{k'}_-$, we use the translation invariance of the law of $W_{\be}$:
\begin{align}
\begin{split}
    &\PP\bigg(  \bigcup_{k=1}^{\eta_{\be}\be^{-\frac 12}} \{ |W_{\be}(y_{k,2})| >\eta^2 \be^{-\frac 12}\} \bigg)  \\
    & \leq \PP(\W_{\be,\eta}^{c})+\PP\bigg(  \bigcup_{k=1}^{\eta_{\be}\be^{-\frac 12}} \Big( \{ |W_{\be}(y_{k,2})| >\eta^2 \be^{-\frac 12}\}\cap\W_{\be,\eta} \Big)  \bigg)   \\
        &\leq \PP(\W_{\be,\eta}^{c})+\sum_{k=1}^{\eta_{\be}\be^{-\frac 12}} \PP( \{|W_{\be}(y_{k,2})|>\eta^{2}\be^{-\frac 12} \}\cap \W_{\be,\eta} ) \\
        & \leq \PP(\W_{\be,\eta}^{c})+\sum_{k=1}^{\eta_{\be}\be^{-\frac 12}} \PP( \{|W_{\be}(y_{k,2})|>\eta^{2}\be^{-\frac 12} \} \vert \W_{\be,\eta} ) \PP( \W_{\be,\eta})\\
            &\leq \PP(\W_{\be,\eta}^{c})+\sum_{k=1}^{\eta_{\be}\be^{-\frac 12}}\eta^{-8}\be^{2}\, \E\big[  |W_{\be}(y_{k,2})|^4 \big\vert \be \|W_{\be}\|_{L^4}^{4} \leq \eta^{16}\be^{-\frac 12} \big ]\\
    &\leq \PP(\W_{\be,\eta}^{c})+\sum_{k=1}^{\eta_{\be}\be^{-\frac 12}}\eta^{-8}\be^{2}\, \E\big[ \|W_{\be}\|_{L^4}^{4} \big\vert \be \|W_{\be}\|_{L^4}^{4} \leq \eta^{16}\be^{-\frac 12} \big ]\\
    &\leq \PP(\W_{\be,\eta}^{c})+ \eta_{\be}\be^{-\frac 12} \cdot  \eta^{8}\be^{\frac 12} \\
    & \les \eps^{2} + e^{-C\be^{-\frac 18}} +\eta^{9} \les \eta^{9}+e^{-C\be^{-\frac 18}}.
    \end{split}\label{ProbE8}
\end{align}
Next, as $\mathfrak{e}(a)\to 0$ as $a\to 0$, we may choose $\kk_0(\eta)>0$ such that $\mathfrak{e}(\wt{c}_{K,\s}'\kk^{\frac 12})\ll \eta^4$ for all $\kk<\kk_0 (\eta)$. Then, since $\eps\ll\eta^{8}$, it follows from \eqref{dsolU}, \eqref{Umean}, and \eqref{Sigmaset2} that, for $\be$ small enough,
\begin{align}
    \PP(U_{\be}\notin \U_{\eta^4})  \leq \PP( \Sigma_{\be,\eps,\kk}^{c}) \les \kk^{\frac 12}.  \label{ProbE9}
\end{align}
Similarly, on $\Sigma_{\be,\eps,\kk}$, by \eqref{dsolU}, \eqref{Umean} and since $\|Q^{\chi}_{\be,x_1}\|_{H^{1}_{\be}}\les \be^{-\frac14}$, we have $\|U_\be\|_{H^1_\be}\leq \|\wt{U}_\be\|_{H^1_\be}+|[U_\be]|\leq C(\s,K)\be^{-\frac14}\leq \eta^{-1}\be^{-\frac14}$ for $\eta$ and $\be$ sufficiently small, so that
\begin{align}
\PP\big(\|U_\be\|_{H^1_\be}>\eta^{-1}\be^{-\frac14}\big)\leq \PP( \Sigma_{\be,\eps,\kk}^{c}) \les \kk^{\frac 12}. \label{UH1largeprob}
\end{align}
Moreover, by Lemma~\ref{LEM:ThetaLaw}, conditionally on $\{U_{\be}\in \U_{\eta^4}\}$, $\Phi(U_{\be})$ is uniformly distributed on $\T^2\cong [-\tfrac 12,\tfrac 12)\times [0,2\pi)$. The rectangles $R_{-}^{k,h}$ partition $\T^2$ up to a set of measure zero, and, by \eqref{cinterval}, $|(1-\eta^{\frac 12})R_{-}^{k,h}| = (1-\eta^{\frac 12})^{2}|R_{-}^{k,h}|$. Hence
\begin{align}
\begin{split}
    \PP\Big( \{U_{\be}\in \U_{\eta^4}\} \cap \Big\{ \Phi(U_{\be}) \notin \bigcup_{k,h}(1-\eta^{\frac 12})R_{-}^{k,h}\Big\}\Big)
    &\leq \PP\Big( \Phi(U_{\be}) \notin \bigcup_{k,h}(1-\eta^{\frac 12})R_{-}^{k,h} \,\Big\vert\, U_{\be}\in \U_{\eta^4}\Big) \\
    & = \frac{1}{2\pi}\Big| \T^2 \setminus \bigcup_{k,h}(1-\eta^{\frac 12})R_{-}^{k,h}\Big|
     = 1-(1-\eta^{\frac 12})^{2} \leq 2\eta^{\frac 12}.
\end{split} \label{ProbE10}
\end{align}
Next, fix $x\in \T$. Using the $\TT$-invariance of the law of $U_{\be}$ and the set $\U_{\eta^4}$, and \eqref{Drtrans}, we have 
\begin{align*}
    \E\bigg[& \big|U_{\be}(x)-\TT_{ \Phi_1[U_{\be}], \Phi_{2}[U_{\be}]} Q_{\be,x_1,\frac 12}^{\chi}(x) \big|^2 \bigg \vert  U_{\be}\in \U_{\eta^4} \bigg] \\
    & =  \E\bigg[ \big| \TT_{y,\ta} U_{\be}(x)-\TT_{ \Phi_1[\TT_{y,\ta} U_{\be}], \Phi_{2}[ \TT_{y,\ta} U_{\be}]} Q_{\be,x_1,\frac 12}^{\chi}(x) \big|^2 \bigg \vert  \TT_{y,\ta} U_{\be}\in \U_{\eta^4} \bigg] \\
    & = \E\bigg[ \big| \TT_{y,\ta} U_{\be}(x)-\TT_{y,\ta}\TT_{ \Phi_1[ U_{\be}], \Phi_{2}[  U_{\be}]} Q_{\be,x_1,\frac 12}^{\chi}(x) \big|^2 \bigg \vert   U_{\be}\in \U_{\eta^4} \bigg]  \\
    & = \E\bigg[ \big| \tau_{y} U_{\be}(x)-\tau_{y}\TT_{ \Phi_1[ U_{\be}], \Phi_{2}[  U_{\be}]} Q_{\be,x_1,\frac 12}^{\chi}(x) \big|^2 \bigg \vert   U_{\be}\in \U_{\eta^4} \bigg],
\end{align*}
for any $(y,\ta)\in \T^2$. Therefore, by a change of variables and \eqref{coordinatesContractionBound} in Proposition~\ref{orthogonalDecomposition} (with $\eps_*=\eta^4$), we obtain
\begin{align}
    \E\bigg[& \big|U_{\be}(x)-\TT_{ \Phi_1[U_{\be}], \Phi_{2}[U_{\be}]} Q_{\be,x_1,\frac 12}^{\chi}(x) \big|^2 \bigg \vert  U_{\be}\in \U_{\eta^4} \bigg] \notag\\
    & = \int_{\T}\E\bigg[ \big| \tau_{y} U_{\be}(x)-\tau_{y}\TT_{ \Phi_1[ U_{\be}], \Phi_{2}[  U_{\be}]} Q_{\be,x_1,\frac 12}^{\chi}(x) \big|^2 \bigg \vert   U_{\be}\in \U_{\eta^4} \bigg]dy\notag \\
    & = \int_{\T}\E\bigg[ \big|  U_{\be}(y)-\TT_{ \Phi_1[ U_{\be}], \Phi_{2}[  U_{\be}]} Q_{\be,x_1,\frac 12}^{\chi}(y) \big|^2 \bigg \vert   U_{\be}\in \U_{\eta^4} \bigg]dy \notag\\
    & = \E\bigg[ \big\| U_{\be}-\TT_{ \Phi_1[ U_{\be}], \Phi_{2}[  U_{\be}]} Q_{\be,x_1,\frac 12}^{\chi} \big\|_{L^2(\T)}^2 \bigg \vert   U_{\be}\in \U_{\eta^4} \bigg] \notag\\
   & \les \eta^{8} \be^{-\frac 12}.\label{ProbE28}
\end{align}
Then, by Chebyshev's inequality and \eqref{ProbE28}, we have
\begin{align}
    &\PP \bigg( \bigcup_{k=1}^{\eta_{\be}\be^{-\frac 12}} \bigg\{   \max_{x\in \partial I_{-}^{k}}\big|U_{\be}-e^{i\Phi_2[U_{\be}]}\tau_{\Phi_1[U_{\be}]}Q_{\be,x_1,\frac 12}^{\chi} \big|(x)  > \tfrac{1}{2}\eta^2 \be^{-\frac 12}   \bigg\} \bigg)  \notag \\
    & \leq \PP \bigg( \bigcup_{k=1}^{\eta_{\be}\be^{-\frac 12}} \bigg\{   \max_{x\in \partial I_{-}^{k}}\big|U_{\be}-e^{i\Phi_2[U_{\be}]}\tau_{\Phi_1[U_{\be}]}Q_{\be,x_1,\frac 12}^{\chi} \big|(x)  > \tfrac{1}{2}\eta^2 \be^{-\frac 12}   \bigg\} \bigg\vert U_{\be}\in \U_{\eta^4} \bigg)+ \PP(U_{\be}\notin \U_{\eta^4}) \notag \\
    & \leq \sum_{k=1}^{\eta_{\be}\be^{-\frac 12}}\PP \bigg(   \max_{x\in \partial I_{-}^{k}}\big|U_{\be}-e^{i\Phi_2[U_{\be}]}\tau_{\Phi_1[U_{\be}]}Q_{\be,x_1,\frac 12}^{\chi} \big|(x)  > \tfrac{1}{2}\eta^2 \be^{-\frac 12} \bigg\vert U_{\be}\in \U_{\eta^4} \bigg) + O(\kk^{\frac 12}) \notag \\
    & \leq \sum_{k=1}^{\eta_{\be}\be^{-\frac 12}}  8\eta^{-4}\be \max_{x\in \partial I_{-}^{k}}\E\bigg[ \big|U_{\be}-e^{i\Phi_2[U_{\be}]}\tau_{\Phi_1[U_{\be}]}Q_{\be,x_1,\frac 12}^{\chi} \big|^2(x) \bigg \vert  U_{\be}\in \U_{\eta^4} \bigg] +O(\kk^{\frac 12}) \notag\\
    & \les \eta^{5}+\kk^{\frac 12}. \label{ProbE11}
\end{align}
Returning to \eqref{ProbE0} and using \eqref{ProbE6}, \eqref{ProbE7}, \eqref{ProbE8}, \eqref{ProbE9}, \eqref{UH1largeprob}, \eqref{ProbE10}, and \eqref{ProbE11}, we obtain
\begin{align*}
\Hrho_{\be,\s,K}(\mathfrak{E}^{c}) \les \eta^{-4}\be^{\frac 14-} + \eta^{9} + \eta^{\frac 12} + \eta^{5}+\kk^{\frac 12} + \eps + e^{-C\be^{-\frac 18}}.
\end{align*}
Recalling that $\eps\leq \eps_0 \ll \eta^{8}$ and reducing $\be_0$ so that $\eta^{-4}\be^{\frac 14-} < \eta^{\frac 12}$, we obtain \eqref{ProbE}. 

We now establish \eqref{ProbEkh}. First, for notational convenience, we define $k_{\max}:= \eta_{\be}\be^{-\frac 12}$ and $h_{\max}=\frac{2\pi}{\eta}$. Using \eqref{Drtrans} and that 
$$\tau_{k\eta_{\be}^{-1}\be^{\frac 12}}\ind_{I^{k_{\max}-k}_{-}} = \ind_{I^{k_{\max}}_{-}}$$
for any integer $0\leq k <k_{\max}$, we see that 
\begin{align*}
\mathcal{T}_{k\eta_{\be}^{-1}\be^{\frac 12}, h \eta} u\in E_{k_{\max},h_{\max}} \quad \iff \quad u \in E_{k_{\max}-k, h_{\max}-h}
\end{align*}
for any integers $0\leq k <k_{\max}$ and $0\leq h< h_{\max}$. 
Therefore, as the measure $\Hrho_{\be,\s,K}$ is $\mathcal{T}$-invariant, it follows that 
\begin{align}
\Hrho_{\be,\s,K}(E_{k,h}) = \Hrho_{\be,\s,K}( E_{k_{\max}, h_{\max}})  \label{Ekhmeasequal}
\end{align}
for all $1\leq k \leq k_{\max}$ and $1\leq h\leq  h_{\max}$. Thus, by Lemma~\ref{LEM:Ekhdisjoint}, we have
\begin{align*}
\Hrho_{\be,\s,K}( \mathfrak{E}) = \sum_{k=1}^{k_{\max}} \sum_{h=1}^{h_{\max}} \Hrho_{\be,\s,K}( E_{k,h}) =  \Hrho_{\be,\s,K}( E_{k_{\max}, h_{\max}})  \lfloor\eta \be^{-\frac 12}\rfloor  \tfrac{2\pi}{\eta}.
\end{align*}
Rearranging, we then obtain
\begin{align*}
 \Hrho_{\be,\s,K}( E_{k_{\max}, h_{\max}})  =\frac{\eta}{2\pi} \frac{1}{ \lfloor\eta \be^{-\frac 12}\rfloor } \Hrho_{\be,\s,K}( \mathfrak{E})  
 = \frac{\eta}{2\pi} \frac{1}{ \lfloor\eta \be^{-\frac 12}\rfloor }(1 - \Hrho_{\be,\s,K}( \mathfrak{E}^{c})), 
\end{align*}
which proves \eqref{ProbEkh}.

 Lastly, \eqref{ProbEkh2} follows immediately from the inequality in \eqref{TVcheck}, together with \eqref{ZrateK2} and $\mu_{\be}(M_{\be,K}^{c})\leq 1$.
This completes the proof.
\end{proof}

\subsection{Reduction to the radiation measure}\label{SEC:reductions}

\medskip
We first initialise all of the small constants: 
\begin{align}
\begin{split}
&\text{given} \,  0<\eta\ll \eta_0:=  \min( \tfrac 14 x_1 ,\tfrac 12 ( K-x_1)) \,\,  \text{from Proposition~\ref{PROP:Eprob} and Lemma~\ref{LEM:Ekhdisjoint}}\\ 
&\text{we fix}\,\, \kk_0= \kk_0(\eta)>0\, \text{which satisfies} \, \kk_{0}\to 0, \, \text{as}\, \eta \to 0 \,,\, \text{then}\,\, 0<\kk<\kk_0 \,, \\
&\text{followed by}\, 0<\eps<\eps_0(\kk,\eta) \,\text{and}\, \eps_1:=\eps, \\
&\text{and we let} \, 0<\be\leq \be(\eta,\kk,\eps)\leq c(K,\s) \min(\eta, \eps)^{6} \ll 1, \\
&\text{where}\, \be(\eta,\kk,\eps)\, \text{is also chosen so small that Proposition~\ref{PROP:Eprob} applies for all}\, 0<\be\leq \be(\eta,\kk,\eps). 
\end{split} \label{params}
\end{align}

In the following, inequalities $\les$ may depend on $(\s,K)$. 
By Lemma~\ref{LEM:Ekhdisjoint}, \eqref{ProbE}, and \eqref{ProbEkh2}, we have 
\begin{align}
\int e^{i\jb{u, \phi}_{L^2}} d\rho_{\be,\s,K}(u)  = \sum_{k=1}^{ \eta_{\be}\be^{-\frac 12}} \sum_{h=1}^{\frac{2\pi}{\eta}} \int e^{i\jb{u, \phi}_{L^2}} \ind_{E_{k,h}}(u) d\rho_{\be,\s,K}(u)  +O( \eta^{\frac 12} +\kk_0^{\frac 12}). \label{CF1}
\end{align}
To simplify notation, in the following we define $F_{\phi}(u) =e^{i\jb{u,\phi}_{L^2}}$ and we may assume that $\phi \not \equiv 0$.

For each fixed $1\leq k\leq k_{\max}$ and $1\leq h\leq h_{\max}$, we apply the Markov property (Lemma~\ref{LEM:Vmarkov}) to the measure $\ind_{E_{k,h}}d\rho_{\be,\s,K}$; below, $\mu_{\pm,\be}[y_a,y_b]:=\mu_{\pm}[y_a,y_b]$ and $\mu_{\partial,\be}:=\mu_{\partial}$ denote the measures in \eqref{mu_pm} and \eqref{mu_b} with $\ld=1$. Namely, for each of the terms in the above sum, we define 
\begin{align}
\V_{\be,k,h}(u) &: = \ind_{E_{k}^{\partial}\cap C^{0}(\T)}(u) \ind_{E_{k}^{+}}(u) \rho_{\be,\s,K}(E_{k,h})^{-1}  Z_{\be,\s,K}^{-1}     e^{\s \be \int |u|^4 \ind_{I_+^k} dx  }\ind_{M_{\be,K}}(u),  \\
\V_{-,\be,k,h}(u)& : =  \ind_{E_{k,h}^{-}}(u)e^{\s \be \int |u|^4 \ind_{I_-^k} dx  }.
\end{align}
Then, it is clear that 
\begin{align*}
\int \V_{\be,k,h}(u)\V_{-,\be,k,h}(R_{-}u) d\mu_{\be}(u) = 1 
\end{align*}
so that we may apply Lemma~\ref{LEM:Vmarkov}:
\begin{align}
 & \rho_{\be,\s,K}(E_{k,h})^{-1} \int  F_{\phi}(u)\ind_{E_{k,h}}(u) d\rho_{\be,\s,K}(u) \notag  \\
 & =\iint_{\{ \V_{-,\be,k,h}>0\}} \ind_{E_{k,h}^{-}}(u_-)  \notag \\
  & \hphantom{XXX} \times \bigg(   \int_{\{  \V_{\be,k,h}>0\}}    F_{\phi}(u_{-}\oplus u_{+})  d\rho_{\V_{\be,k,h}}[u_{-},y_a,y_b](u_{+})   \bigg) d\nu_{-,\be,k,h}[y_a,y_b](u_{-}) d\nu_{\partial,\be,k,h} (y_a,y_b), \label{CFkh1}
\end{align}
where 
\begin{align}
d\rho_{\V_{\be,k,h}}[u_-,y_a,y_b](u_+) &= \frac{ \V_{\be,k,h}(u_- \oplus u_+) }{ Z^{+}_{\be,k,h}[u_-, y_a,y_b]}d\mu_{+,\be}[y_a,y_b](u_+) \label{rhoouter} \\
d\nu_{-,\be,k,h}[y_a,y_b](u_-) &  = \frac{\V_{-,\be,k,h}(u_{-}) Z^{+}_{\be,k,h}[u_-, y_a,y_b]}{  Z^{\partial}_{\be,k,h}[y_a,y_b]} d\mu_{-,\be}[y_a,y_b](u_-), \\
d\nu_{\partial, \be,k,h}(y_a,y_b) & =  Z^{\partial}_{\be,k,h}[y_a,y_b] d\mu_{\partial, \be}(y_a,y_b),
\end{align}
and
\begin{align}
 Z^{+}_{\be,k,h}[u_-, y_a,y_b] & : = \int \V_{\be,k,h}(u_- \oplus u_+) d\mu_{+,\be}[y_a,y_b](u_+) ,  \label{Z+} \\
 Z^{\partial}_{\be,k,h}[y_a,y_b]  & : = \iint \V_{\be,k,h}(u_- \oplus u_+) \V_{-,\be,k,h}(u_-) d\mu_{+,\be}[y_a,y_b](u_+) d\mu_{-,\be}[y_a,y_b](u_-)\notag \\
  &\, = \int \V_{-,\be,k,h}(u_{-}) Z^{+}_{\be,k,h}[u_-,y_a,y_b] d\mu_{-,\be}[y_a,y_b](u_-). 
\end{align}
By Lemma~\ref{LEM:bdrysmall}, we then have
\begin{align}
\eqref{CFkh1} & = \int  \ind_{\{|y_a|,|y_b|\leq \eta \be^{-\frac 12}\}}   \int F_{\phi_{-}}(u_-)  \ind_{E_{k,h}^{-}}(u_-) \notag  \\
&\hphantom{X} \bigg( \int F_{\phi_{+}}(u_+) \ind_{E_{k}^{+}}(u_+) \ind_{M_{\be,K}}(u_- \oplus u_+)   d\rho_{\V_{\be,k,h}}[u_-,y_a,y_b](u_+) \bigg) d\nu_{-,\be,k,h}[y_a,y_b](u_-) d\nu_{\partial, \be,k,h}(y_a,y_b) \notag \\
& = : \vp_{\be,k,h}[\phi_{-}, \phi_{+}], \label{vpkh}
\end{align}  
where we have used that $F_{\phi}(u_- \oplus u_+) = F_{\phi_{-}}(u_-)F_{\phi_{+}}(u_+)$ since $\phi=\phi_{-}+\phi_{+}$ with 
$\phi_{\pm}: = \phi \ind_{I^{k}_{\pm}}$.
We first handle the contribution from $F_{\phi_{-}}(u_-)$. By Proposition~\ref{orthogonalDecomposition}, each $u_-\in E_{k,h}^{-}$ admits the decomposition
\begin{align*}
u_- = e^{i \Phi_2(u_-)  }\tau_{ \Phi_1(u_{-}) } Q_{\be,x_1,\frac 12}^{\chi}+ e^{i\Phi_2(u_{-}) }\tau_{\Phi_1(u_{-})}v_{u_-},
\end{align*}
for some $v_{u_-}\in L^2(\T)$ satisfying 
\begin{align}
\be^{\frac 14} \|v_{u_-}\|_{L^2(\T)} \les \eta \label{vu-L2}
\end{align}
and for some $(\Phi_1(u_{-}),\Phi_2(u_{-}))\in R_{-}^{k,h}$. In particular, we have 
\begin{align}
| y_{k,\be}-\Phi_1(u_{-})| < \tfrac 12\eta_{\be}^{-1}\be^{\frac 12} \quad \text{and} \quad |\Phi_2(u_{-}) - h\eta| <\eta,
\label{solitonparams1}
\end{align}
where $y_{k,\be}:=-\frac 12+(k-\frac 12)\eta_{\be}^{-1}\be^{\frac 12}$. 

By \eqref{vu-L2} and the mean value theorem, we have 
\begin{align}
\big| F_{\phi_{-}}(u_-) - F_{\phi_{-}}( e^{i \Phi_2(u_-)  }\tau_{ \Phi_1(u_{-}) } Q_{\be,x_1,\frac 12}^{\chi}) \big| & \les \|\phi\|_{L^{\infty}} \| \tau_{\Phi_1(u_-)}v_{u_-}\|_{L^1(I_{-}^{k})} \notag  \\
& \les  \|\phi\|_{L^{\infty}}  |I_{-}^{k}|^{\frac 12} \| v_{u_-}\|_{L^2 (\T)}  \notag \\
& \les  \eta^{\frac 12}  \|\phi\|_{L^{\infty}} \label{vu-L21}
\end{align}
with implicit constant uniform in $\be$. Similarly, using \eqref{solitonparams1}, we find
\begin{align}
\big| F_{\phi_{-}}( e^{i \Phi_2(u_-)  }\tau_{ \Phi_1(u_{-}) } Q_{\be,x_1,\frac 12}^{\chi})-F_{\phi_{-}}( e^{i h\eta  }\tau_{ \Phi_1(u_{-}) } Q_{\be,x_1,\frac 12}^{\chi}) \big| & \les \|\phi\|_{L^{\infty}} \|Q_{\be, x_1,\frac 12}^{\chi}\|_{L^1 (\R)} | \Phi_2(u_-) - h\eta| \notag \\
& \les \eta \|\phi\|_{L^{\infty}} \label{vu-L22}
\end{align}
uniformly in $\be$.  Next, 
 \eqref{solitonparams1} and the exponential decay of $Q_{1,x_1,\frac 12}$ give $\|\tau_{y_{k,\be}}Q^{\chi}_{\be,x_1,\frac 12}\|_{L^1(\T\setminus I^{k}_{-})}\les e^{-c\eta^{-1}}$. Moreover, since $u_-$ vanishes outside $I^k_-$, we have $\tau_{\Phi_1(u_-)}Q^{\chi}_{\be,x_1,\frac 12}=-\tau_{\Phi_1(u_-)}v_{u_-}$ on $\T\setminus I^k_-$, so that \eqref{vu-L2} gives $\be^{\frac 14}\|\tau_{\Phi_1(u_-)}Q^{\chi}_{\be,x_1,\frac 12}\|_{L^2(\T\setminus I^k_-)}\les \eta.$ Then, by the exponential decay of $Q_{1,x_1,\frac 12}$, this implies $$\|\tau_{\Phi_1(u_-)}Q^{\chi}_{\be,x_1,\frac 12}\|_{L^1(\T\setminus I^k_-)}\les \eta.$$ Therefore,
\begin{align}
\big| F_{\phi_{-}}( &e^{i h\eta  }\tau_{ \Phi_1(u_{-}) } Q_{\be,x_1,\frac 12}^{\chi})-F_{\phi_{-}}( e^{i h\eta  }\tau_{y_{k,\be} } Q_{\be,x_1,\frac 12}^{\chi}) \big|  \notag \\
& \leq \big| \jb{\phi, e^{ih\eta}(\tau_{\Phi_1(u_{-})}Q_{\be,x_1,\frac 12}^{\chi}- \tau_{y_{k,\be}}Q_{\be,x_1,\frac 12}^{\chi})}_{L^2}\big| +\|\phi\|_{L^{\infty}} \sum_{y\in\{\Phi_1(u_{-}),\, y_{k,\be}\}} \|\tau_{y}Q_{\be,x_1,\frac 12}^{\chi}\|_{L^1(\T\setminus I_{-}^{k})} \notag \\
& \les \|\phi'\|_{L^{\infty}} |\Phi_1(u_{-})-y_{k,\be}| \, \|Q_{\be,x_1,\frac 12}^{\chi}\|_{L^1(\R)} + (\eta+e^{-c\eta^{-1}}) \|\phi\|_{L^{\infty}} \notag \\
& \les \eta^{-1} \be^{\frac 12}  \|\phi'\|_{L^{\infty}} +\eta \|\phi\|_{L^{\infty}}. \label{vu-L23}
\end{align}

Combining \eqref{vu-L21}, \eqref{vu-L22}, and \eqref{vu-L23}, we then obtain
\begin{align}
\big| F_{\phi_{-}}(u_-)  - F_{\phi_{-}}( e^{i h\eta  }\tau_{ y_{k,\be} } Q_{\be,x_1,\frac 12}^{\chi})\big|  \les ( \eta^{-\frac 32}\be^{\frac 12} + \eta^{\frac 12})\|\phi\|_{W^{1,\infty}}. \label{vu-L24}
\end{align}
Next,  we have 
\begin{align*}
\jb{\phi_{-},e^{i h\eta  }\tau_{ y_{k,\be} } Q_{\be,x_1,\frac 12}^{\chi}}_{\R} & = \text{Re} \int_{y_{k,\be}-\frac 12 \eta_{\be}^{-1} \be^{\frac 12}}^{y_{k,\be}+\frac 12 \eta_{\be}^{-1}\be^{\frac 12}} \cj{ e^{-ih\eta}\phi(x)} Q_{\be,x_1,\frac 12}(x-y_{k,\be})dx \\
& =  \text{Re} \int_{-\frac 12 \eta_{\be}^{-1} \be^{\frac 12}}^{\frac 12 \eta_{\be}^{-1}\be^{\frac 12}} \cj{ e^{-ih\eta}\tau_{-y_{k,\be}}\phi(x)} Q_{\be,x_1,\frac 12}(x)dx \\
& = \text{Re} \big(\cj{ e^{-ih\eta}\phi(y_{k,\be})}     \big) \bigg( \int_{\R} Q_{1,x_1,\frac 12}dx\bigg) \\
&  \hphantom{XX} - \text{Re} \big(\cj{ e^{-ih\eta}\phi(y_{k,\be})}     \big)  \int_{|x|>\frac 12 \eta_{\be}^{-1}} Q_{1,x_1,\frac 12} dx  \\
& \hphantom{XX} + \text{Re} \int_{-\frac 12 \eta_{\be}^{-1}}^{\frac 12 \eta_{\be}^{-1}}  
 \cj{ e^{-ih\eta} [\phi( \be^{\frac 12}x+y_{k,\be}) -\phi(  y_{k,\be}) ]} Q_{1,x_1,\frac 12}(x)dx  \\
 & = \text{Re} \big(\cj{ e^{-ih\eta}\phi(y_{k,\be})}     \big) \bigg( \int_{\R} Q_{1,x_1,\frac 12}dx\bigg)+O\big(  e^{-c\eta^{-1}} \|\phi\|_{L^{\infty}}+  \be^{\frac 12}\|\phi'\|_{L^{\infty}}\big).
\end{align*}
Combining this with \eqref{vu-L24}, we get
\begin{align}
\Big| F_{\phi_{-}}(u_-) - e^{i \text{Re} (\cj{ e^{-ih\eta}\phi(y_{k,\be})}   )( \int_{\R} Q_{1,x_1,\frac 12}dx)}\Big| \les  (\eta^{-\frac 32} \be^{\frac 12}+\eta^{\frac 12})\|\phi\|_{W^{1,\infty}}.
\end{align}
Therefore, 
\begin{align}
\begin{split}
\sum_{k=1}^{k_{\max}}\sum_{h=1}^{h_{\max}} &\rho_{\be,\s,K}(E_{k,h}) \vp_{\be,k,h}[\phi_-, \phi_{+}]  \\
& = \sum_{k=1}^{k_{\max}}\sum_{h=1}^{h_{\max}} \rho_{\be,\s,K}(E_{k,h})  e^{i \text{Re} (e^{ih\eta}\cj{\phi(y_{k,\be})}   )( \int_{\R} Q_{1,x_1,\frac 12}dx)} 
 \vp_{\be,k,h}[0, \phi_{+}]    \\
 & \hphantom{XXXXXXXX}+ O\big(  (\eta^{-\frac 32} \be^{\frac 12}+\eta^{\frac 12})\|\phi\|_{W^{1,\infty}}\big).
 \end{split} \label{CF2}
\end{align}  
We have reduced now to studying $\vp_{\be,k,h}[0, \phi_{+}] $. In the next section, we focus on the probability measure $\rho_{\V_{\be,k,h}}[u_-, y_a,y_b]$, for which we need to control the potential energy term.

\section{Above the critical threshold: Study of the radiation measure}\label{SEC:convabove}

\subsection{Change of variables}
We begin by studying the probability measure $\rho_{\V_{\be,k,h}}[u_-, y_a,y_b]$ defined in \eqref{rhoouter}, with $(u_-, y_a,y_b)$ fixed belonging to the set 
\begin{align}
\mathcal{G}_{\be,k} = \bigg\{  (u_{-},y_a,y_b) \,:\, |y_a|,|y_b|\leq \eta \be^{-\frac 12}  \quad \text{and} \quad \bigg| \be^{\frac 12 }\int_{I_{-}^{k}} |u_-|^2 dx -x_1\bigg| \leq \eta  \bigg\}.
\label{yaybu-}
\end{align}
In view of Lemma~\ref{LEM:bdrysmall} and \eqref{yaybu-}, we have
\begin{align*}
\V_{\be,k,h}(u_- \oplus u_+) & =  \ind_{E_{k}^{+}}(u_+) \rho_{\be,\s,K}(E_{k,h})^{-1}  Z_{\be,\s,K}^{-1}     e^{\s \be \int |u_+|^4 \ind_{I_+^k} dx  }\ind_{\{M(u_+) \leq K\be^{-\frac 12} - M(u_-)\}} , 
\end{align*}
for a.e. $u_-$.

In the following, it will be convenient to define 
\begin{align}
\mu_{+,1}^{0} : = \text{Law}(X_{+}) = \mu_{+}[0,0],
\end{align}
where the equality follows from \eqref{mu_pm}. We set $\mu_{+}^{0}:=\mu_{+,1}^{0}$.
For any test function $F$, we have
\begin{align}
\begin{split}
\int  &F(u_+) d\rho_{\V_{\be,k,h}}[u_-,y_a,y_b] (u_{+})  \\
&=  \frac{ \int F(u_+)e^{\s \be \int_{I_{+}^{k}}|u_+|^4 dx} \ind_{\{M(u_+)\leq K\be^{-\frac 12}-M(u_-)\} \cap E_{k}^{+}} d\mu_{+}[y_a,y_b] }{ \int e^{\s \be \int_{I_{+}^{k}}|u_+|^4 dx} \ind_{\{M(u_+)\leq K\be^{-\frac 12}-M(u_-)\} \cap E_{k}^{+}} d\mu_{+}[y_a,y_b]  } \\
& =  \frac{ \int F(X_{+}+h_{\be})e^{\s \be \int_{I_{+}^{k}}|X_+ +h_{\be}|^4 dx} \ind_{\{M(\cdot)\leq K\be^{-\frac 12}-M(u_-)\} \cap E_{k}^{+}} (X_{+}+h_{\be}) d\mu_{+}^{0} }{ \int e^{\s \be \int_{I_{+}^{k}}|X_{+}+h_{\be}|^4 dx} \ind_{\{M(\cdot )\leq K\be^{-\frac 12}-M(u_-)\} \cap E_{k}^{+}}(X_{+}+h_{\be}) d\mu_{+}^{0} }
\end{split}
\label{COVlinear}
\end{align}
where we have used the shorthand $h_{\be,1,a,b}[y_a,y_b]=:h_{\be}$.

We now expand the potential energy term: 
\begin{align}
\begin{split}
\s& \be \int_{I_{+}^{k}} |X_+ +h_{\be}|^4 dx  \\ 
& = \s \be \int_{I_{+}^{k}} |X_{+}|^4  dx + 4\s \be\int_{I_{+}^{k}} \text{Re} \big( X_+ \cj{h_{\be}} \big) |X_{+}|^2 dx +\s \be \int_{I_{+}^{k}} | h_{\be}|^4 dx\\
& \hphantom{XX} + 2\s \be \int_{I_{+}^{k}}  |X_{+}|^2 |h_{\be}|^2 dx + 4\s \be\int_{I_{+}^{k}} \text{Re} \big( X_+ \cj{h_{\be}} \big)^2   dx  + 4\s \be\int_{I_{+}^{k}} \text{Re} \big( X_+ \cj{h_{\be}} \big) |h_{\be}|^2  dx  
\end{split} 
\label{X4expand}
\end{align}
Of the above terms, the worst is the last one which is linear in $X_{+}$ (or equivalently, cubic in $h_{\be}$). Indeed, this term has mean zero, but its typical size is of order $\eta^{3} \be^{-\frac 14}$, which is not small. Next, the quadratic in $X_+$ term with $\be |X_+|^2 |h_{\be}|^2$ is on average of order $\eta^{2}$, which is uniform in $\be$, but not vanishing as $\be\to 0$. The same is true for the factor $\be \text{Re} \big( X_+ \cj{h_{\be}} \big)^2$. 

Unrelated to the expansion \eqref{X4expand}, there is an additional linear term which we need to remove. This term comes from the mismatch between the density of the tilting, which depends only on the $L^2$-norm of the Gaussian $X_{+}$, and the mass cut-off which involves 
$$\|X_{+}+h_{\be}\|_{L^2}^{2}= \|X_{+}\|_{L^2}^{2} + 2\jb{X_{+},h_{\be}}+\|h_{\be}\|_{L^2}^{2}.$$
The linear term $\jb{X_{+},h_{\be}}$ causes an issue later as  the mass cut-off no longer implies the negativity of $:\! |X_{+}|^2 \!:$. Compare this to \eqref{mubtilt} where no linear term arises.

We will perform a change of base Gaussian measure to remove the linear in $X_{+}$ factor and absorb these quadratic factors. As the factor $\be \text{Re} \big( X_+ \cj{h_{\be}} \big)^2$ cannot be written as a multiple of $|X_{+}|^2$, we need to pass to the variables $(\Re X_{+}, \Im X_{+})$ and view $\mu_{+}^{0}$ as the product measure 
\begin{align*}
\mu_{+}^{0} = \text{Law} ( \Re X_{+}) \otimes \text{Law}( \Im X_{+}).
\end{align*}

We introduce the following new function $v_{\be}$, whose effect will be to change the mean of the Gaussian measure $\mu_{+}^{0} $ so that the linear-in-$X_{+}$ term disappears. Moreover, through the addition of an extra term in its definition, it will produce in the tilted density the same linear term $2\ld_{\be}\jb{\wt{X},f_{\be}}$ which appears in the mass cut-off (see \eqref{COVouter} and \eqref{WickboundX}), which would otherwise generate more problematic terms.

To define this correction, we need some preliminary notation.
We define 
\begin{align}
m_{\be}^{K,u_-} :  = K-\be^{\frac 12}M(u_-).
\end{align}
In view of \eqref{yaybu-}, we have  
\begin{align}
|m_{\be}^{K,u_-} - (K-x_1)| \leq \eta. \label{massKu}
\end{align}

\begin{proposition}\label{PROP:vconstruction}
Let $0<\be \ll \eta \ll 1$, $L_{+}\geq \frac 12$, and suppose that $|y_a|\vee |y_b| \les \eta \be^{-\frac 12}$ and that \eqref{massKu} holds. Let $h_{\be}:= h_{\be,1,a,b}[y_a, y_b]$ as defined in \eqref{hformula} and $I_{+}$ be an interval with length $L_{+}$.
Then, there exists a solution $v_{\be}\in C^2(I_{+})$ to the boundary value problem
\begin{align}
\begin{cases}
(1-\be \dx^2) v_{\be} = 4 \s \be |v_{\be}+h_{\be}|^2 (v_{\be}+h_{\be}) -2\ld_{\be}[v_{\be}+h_{\be}](v_{\be}+h_{\be}),  \quad x\in I_{+}\\
v_{\be}\vert_{\partial I_{+}} =0
\end{cases} \label{vPDE}
\end{align}
where 
\begin{align}
\ld_{\be}=\ld_{\be}[v_{\be}+h_{\be}] &: = \ld^{0} + \ld_{\be}^{1}, \label{lambdav}
\end{align} 
with 
\begin{align}
\ld^{0} &: = \frac{1-(K-x_1)^2 }{2(K-x_1)^2} \notag  \\
 \ld_{\be}^{1} &=\ld_{\be}^{1}[v_{\be};u_-,y_a,y_b] : =   \frac{  b[v_{\be}](2(K-x_1)-b[v_{\be}])   }{ 2  (K-x_1)^2 ( K-x_1-b[v_{\be}])^{2} }, \notag  \\
  b[v_{\be}] & = b[v_{\be}; u_-, y_a,y_b]:= \be^{\frac 12}M(v_{\be}+h_{\be})  -( x_1- \be^{\frac 12}M(u_-)), \notag
 \end{align}
and such that 
\begin{align}
|v_{\be}(x)| \les \eta\be^{-\frac 12}e^{-\be^{-\frac 12}d(x, \partial I_{+})}. \label{vBD}
\end{align}
\end{proposition}

\begin{remark}\rm
In our applications, we will always have the assumption $L_{+}\geq \frac 12$ as $I_{+}$ will be the interval $I_{+}^{k}$. Making this assumption above serves to simplify exponential error terms since
$$e^{-c \ld^{\frac 12}\be^{-\frac 12}L_{+}}  \les e^{-\frac 12 c \ld^{\frac 12}\be^{-\frac 12}}  $$
when $L_{+} \geq \frac 12$, which is exponentially decaying as $\be \to 0$.
\end{remark}

\begin{proof}
First, it follows from \eqref{K-x1} that $\ld^0>0$.
Consider the map $\G[v]:C^{0}(I_{+})\to C^{0}(I_{+})$ defined by
\begin{align}
\begin{split}
\G[v] (x) &=  (1+2\ld^{0}-\be\dx^2)^{-1} \big(  4\s \be |v+h_{\be}|^2 (v+h_{\be}) -2\ld_{\be}^{1}(v+h_{\be}) -2\ld^{0}h_{\be} \big)   \\
&=\int_{I_{+}} \Cf_{\be,1+2\ld^{0}}(x,y)  \big(  4\s \be |v+h_{\be}|^2 (v+h_{\be}) -2\ld_{\be}^{1}(v+h_{\be}) -2\ld^0 h_{\be}\big)   (y)dy. 
\end{split}
\label{vmapGamma}
\end{align}
A computation shows that 
\begin{align}
\Cf_{\be,\ld}(x,y) \les \ld^{-\frac 12}\be^{-\frac 12}e^{- \ld^{\frac 12} \be^{-\frac 12}|x-y|}\label{Greensbd}
\end{align}
for any $\ld >0$.
Define the weighted norm
\begin{align}
\|u\|_{C_{w}(I_{+})} = \sup_{x\in I_{+}}  \eta^{-1}\be^{\frac 12}e^{ \be^{-\frac 12}d(x,\partial I_{+})} |u(x)|,
\label{Cwnorm}
\end{align}
and let 
\begin{align*}
B =\Big\{ u\in C^{0}(I_{+}) \,:\, \big\|u +2\ld^{0}(1+2\ld^0 -\be\dx^{2})^{-1}h_{\be} \big\|_{C_{w}(I_{+})} \leq 1\Big\}.
\end{align*}
It is clear that $B$ is a closed subset of the Banach space $C_{w}(I_{+})$ and hence a complete metric space. We will apply the contraction mapping theorem to construct a unique fixed point of the map in \eqref{vmapGamma}.

We first show that, by choosing $\eta>0$ sufficiently small, $\G$ maps $B$ into $B$. Using \eqref{hbound} and \eqref{Greensbd}, we have 
\begin{align*}
\| (1+2\ld^0 -\be\dx^{2})^{-1}h_{\be} \big\|_{C_{w}(I_{+})} \les 1.
\end{align*}
In particular, for $v\in B$, for all $\eta=\eta(K,\s)>0$ sufficiently small, we have $|b[v]|<\frac 12 (K-x_1)$ and hence, also by \eqref{massKu},
\begin{align}
|\ld^{1}_{\be}[v]| \les |b[v]| \les \eta. \label{ld1small}
\end{align}
Then, by \eqref{hbound}, \eqref{Greensbd}, and \eqref{Cwnorm}, we have
\begin{align*}
|\G[v](x)+2\ld^0 (1+2\ld^0 - \be\dx^2)^{-1}h_{\be}(x) | &\les   \int_{I_{+}} |\Cf_{\be,1+2\ld^0}(x,y)| \big( \eta^{3}\be^{-\frac 12} e^{-3\be^{-\frac 12}d(y,\partial I_{+})} \\
& \hphantom{XXXXXXXXXXXX} + \eta^{2}\be^{-\frac 12} e^{-\be^{-\frac 12}d(y,\partial I_{+})}\big) dy \\
& \les  \eta^{2}\be^{-\frac 12}e^{-\be^{-\frac 12}d(x,\partial I_{+})}.
\end{align*}
Thus, by choosing $\eta\ll 1$ independently of $\be$, we find $\G[v]\in B$.
Next, let $v_1,v_2\in B$. 
We have 
\begin{align*}
|b[v_1]-b[v_2]| \les \be^{\frac 12}|M(v_1+h_{\be})-M(v_2+h_{\be})|  \les \eta^{2} \|v_1-v_2\|_{C_{w}(I_{+})}.
\end{align*}
Then, by a similar argument, we have 
\begin{align*}
| \G[v_1]-\G[v_2]|(x) \les \eta^{2}\be^{-\frac 12} e^{-\be^{-\frac 12}d(x,\partial I_{+})}\|v_1-v_2\|_{C_{w}(I_{+})}.
\end{align*}
For $\eta\ll 1$, we conclude that $\G:B\to B$ is a strict contraction and hence there is a unique $v\in B$ such that $v=\G[v]$.
To show that $v\in C^2(I_{+})$, we recall that $\Cf_{\be,1+2\ld^0}(\cdot,y)$ satisfies $(1+2\ld^0-\be\dx^2)\Cf_{\be,1+2\ld^0}(\cdot,y)= \dl_{y}$ with Dirichlet boundary conditions, so that
\begin{align*}
(1+2\ld^0-\be\dx^2)\G[v](x)  =\big(4\s \be |v+h_{\be}|^2 (v+h_{\be}) - 2\ld_{\be}^1 (v+h_{\be})-2\ld^0 h_{\be}\big)(x) \in C^{0}(I_{+}).
\end{align*}
This completes the proof.
\end{proof}

\begin{remark}\rm
By reducing $\eta>0$ if necessary, it follows from \eqref{ld1small} that 
\begin{align}
\ld_{\be}=\ld^0+\ld_{\be}^{1} >0. \label{ldbepos}
\end{align}
Whilst the choice of $\ld_{\be}$ seems opaque, it is chosen so that it satisfies 
\begin{align}
\frac{1}{\sqrt{1+2\ld_{\be}}} = m_{\be}^{K,u_{-}}-\be^{\frac 12}M(v_{\be}+h_{\be}). \label{ldreason}
\end{align}
\end{remark}

Next, to handle the quadratic in $X_{+}$-terms, we construct a perturbed covariance operator and study its properties.
Fix $\ld>0$. 
We define the operator acting on the real-valued inner product space $L^2(I_{+})\times L^2(I_{+})$ by
\begin{align}
L(\be,\ld) &=L(\be,\ld; f_1,f_2) \notag \\
& := L_0(\be,\ld )+ Q_{\be}:=
\begin{bmatrix}
\ld-\be\dx^2  & 0\\
0 & \ld-\be\dx^2
\end{bmatrix}-4\s \be \begin{bmatrix}
3f_1^2 +f_2^2 & 2f_1 f_2\\
2f_1 f_2 & f_1^2+3f_2^2
\end{bmatrix}, \label{Lbe}
\end{align}
where $f_1,f_2 \in C_{w}(I_{+})$. In this notation, $L_{0}(\be,\ld) = L(\be,\ld; 0 ,0 )$.
Our goal is to show that $L(\be,\ld)$ is invertible and that this inverse has a continuous integral kernel with good integrability on the diagonal.
To this end, we define
\begin{align}
R_{0}(\be,\ld):=L_{0}(\be,\ld)^{-1}= 
\begin{bmatrix}
(\ld-\be\dx^2)^{-1} & 0\\
0 &  (\ld-\be\dx^2 )^{-1}
\end{bmatrix}, \label{R0}
\end{align}
where the operator $(\ld-\be\dx^2)^{-1}$ is the integral operator with kernel given by $\Cf_{\be,\ld}(x,y)$ in \eqref{Greens1}. Namely, we view $(\ld-\be\dx^2)$ on $L^2(I_{+})$ with Dirichlet boundary conditions.
In order to construct $L(\be,\ld)^{-1}$, we first need some estimates. As we will deal with fractional powers of the resolvent $R_{0}(\be,\ld)$, it will be convenient to recall the eigenfunctions and eigenvalues in \eqref{Ifourier} for $(\ld-\be \dx^2)^{-1}$. Then, given a smooth function on $I_{+}$, we may define 
\begin{align}
(\ld-\be\dx^2)^{-\g} f(x)  = \sum_{n=1}^{\infty} \frac{1}{  \mathsf{k}_{n,+}^{2\g}} \ft f(n) e_{n}(x),  \label{FourierI+}
\end{align}
for $\g\in \R$,
where 
\begin{align*}
\ft f(n) = \int_{I_{+}} f(y) e_{n}(y) dy, \quad \mathsf{k}_{n,+}^{2} = \ld+\be\big( \tfrac{n\pi}{L_{+}}\big)^2.
\end{align*}
We then define 
\begin{align}
R_{0}(\be,\ld)^{\g}= 
\begin{bmatrix}
(\ld-\be\dx^2)^{-\g} & 0\\
0 &  (\ld-\be\dx^2 )^{-\g}
\end{bmatrix}. \label{R0g}
\end{align}
We will need some properties of the square-root $\sqrt{R_{0}(\be,\ld)}$. Using the identity 
\begin{align*}
s^{-\frac 12} =\frac{1}{\sqrt{\pi}}\int_{0}^{\infty} t^{-\frac 12}e^{-ts} dt,
\end{align*}
we have a formula for the kernel $K_{\be}(x,y)$ of the operator $(\ld-\be\dx^{2})^{-\frac 12}$
\begin{align}
K_{\be}(x,y) = \frac{1}{\sqrt{\pi}}\int_{0}^{\infty} t^{-\frac 12}e^{-\ld t}  p_{I_{+}}(\be t,x,y) dt, \label{Kkernel}
\end{align}
where $p_{I_{+}}(t,x,y)$ is the kernel of the heat semi-group $e^{t\dx^2}$ on $I_{+}$ (with Dirichlet boundary conditions). In particular, by the maximum principle, it follows that $p_{I_{+}}(t,\cdot,\cdot) \geq 0$, and hence $K_{\be}(x,y)\geq 0$ and moreover, since $\|e^{t\dx^2}\|_{L^{\infty} \to L^{\infty}} \leq 1$, duality implies $\|e^{t\dx^2}\|_{L^{1} \to L^{1}} \leq 1$. It then follows from \eqref{Kkernel} that 
\begin{align}
\| (\ld-\be\dx^{2})^{-\frac 12} \|_{L^1\to L^1} \leq \ld^{-\frac 12}, \label{L1L1R12}
\end{align}
and therefore
\begin{align}
\sup_{x\in I_{+}} \int_{I_{+}}K_{\be}(x,y) dy  \leq \ld^{-\frac 12} \label{KL1Linf}
\end{align}
uniformly in $\be$.

We record the following auxiliary estimates.

\begin{lemma} 
Let $\be>0$, $0<\eta<1$, and $q_1,q_2\in C_{w}(I_{+})$. Then, for any $0\leq \g<\frac 14$, we have 
\begin{align}
\| (\ld-\be\dx^2)^{-\frac 12+\g}(\be q_1 q_2) (\ld-\be \dx^{2})^{-\frac 12+\g}\|_{\HS} 
&\les \ld^{-\frac 34+2\g}  \eta^2  \|q_1 \|_{C_{w}(I_{+})}\|q_2 \|_{C_{w}(I_{+})}, \label{HSbd2}  \\
\| (\ld-\be\dx^2)^{-\frac 12}(\be q_1 q_2) (\ld-\be \dx^{2})^{-\frac 12}\|_{L^1 \to L^1}  & \les \ld^{-1}\eta^{2}  \|q_1 \|_{C_{w}(I_{+})}\|q_2 \|_{C_{w}(I_{+})}.
\label{QL1L1}
\end{align}
\end{lemma}

\begin{proof}
First, we consider \eqref{HSbd2}.
Note that, by \eqref{Cwnorm},
\begin{align}
|\be q_1 q_2(x)|\leq \eta^{2}e^{-2\be^{-\frac 12}d(x,\partial I_{+})}\|q_1\|_{C_{w}(I_+)}\|q_2\|_{C_{w}(I_+)}, \qquad x\in I_{+}. \label{beq1q2}
\end{align}
Then,
\begin{align*}
\| (\ld-\be\dx^2)^{-\frac 12+\g}(\be q_1 q_2) (\ld-\be \dx^{2})^{-\frac 12+\g}\|_{\HS}^2 & = \sum_{n=1}^{\infty} \| (\ld-\be\dx^2)^{-\frac 12+\g}(\be q_1 q_2) (\ld-\be \dx^{2})^{-\frac 12+\g} e_{n}\|_{L^2}^2 \\
& = \sum_{n=1}^{\infty} \frac{1}{ \mathsf{k}_{n,+}^{4(\frac 12-\g)}} \| (\ld-\be\dx^2)^{-\frac 12+\g} \be q_1 q_2 e_{n}\|_{L^2}^{2} \\
& \les \ld^{-\frac 32+4\g} \be^{-\frac 12} \|\be  q_1 q_2 \|_{L^{2}}^{2}  \\
& \les \ld^{-\frac 32+4\g} \eta^{4} \|q_1\|^2_{C_{w}(I_+)} \|q_2\|^2_{C_{w}(I_+)}.
\end{align*}
This proves \eqref{HSbd2}. 

For \eqref{QL1L1}, we let $h\in L^1(I_{+})$. Then, using \eqref{beq1q2} and \eqref{KL1Linf}, we have
\begin{align*}
\int_{I_{+}}& | (\ld-\be\dx^2)^{-\frac 12} (\be q_1 q_2) (\ld-\be\dx^2)^{-\frac 12}h|(x)dx   \\
& \leq \eta^{2} \|q_1\|_{C_{w}(I_+)} \|q_2\|_{C_{w}(I_+)} \iiint_{(I_{+})^{3}}  |K_{\be}(x,y)||K_{\be}(y,z)| |h(z)|d z dydx \\
& \leq \eta^{2} \|q_1\|_{C_{w}(I_+)} \|q_2\|_{C_{w}(I_+)} \int_{I_+} |h(z)|  \iint_{(I_{+})^2 }  |K_{\be}(x,y)||K_{\be}(y,z)| dx dy        dz  \\
& \leq  \eta^{2} \ld^{-1} \|q_1\|_{C_{w}(I_+)} \|q_2\|_{C_{w}(I_+)} \|h\|_{L^1(I_+)},
\end{align*}
uniformly in $\be$. This shows \eqref{QL1L1} and completes the proof of the lemma.
\end{proof}

We now have the following.

\begin{proposition}\label{PROP:resolvent}
Let $\be,\eta>0$ and $\ld\geq \frac 12$. Assume that $f_1,f_2\in C_{w}(I_{+})$ with $\|f_j\|_{C_{w}(I_{+})} \leq c_0$ for some $c_0>0$ and $j=1,2$. Then, there exists $\eta_0=\eta_0 (c_0)>0$, not depending upon $\ld$ and $\be$, such that for all $0<\eta \leq \eta_0$, the following assertions hold:

\smallskip
\noi
\textup{(i)} It holds that 
\begin{align}
\tfrac{1}{2} \jb{L_0(\be,\ld)V,V} \leq  \jb{ L(\be,\ld) V, V} \leq \tfrac{3}{2} \jb{L_0(\be,\ld)V,V} \label{Lquadform}
\end{align}
for any $V\in H^{1}_0(I_{+})\times H^{1}_0(I_{+})$.

\smallskip
\noi
\textup{(ii)} the inverse $$R(\be,\ld)= R(\be,\ld;f_1,f_2)=L(\be,\ld;f_1,f_2)^{-1}$$ is a non-negative, symmetric, trace-class operator on $L^2(I_{+})\times L^2(I_{+})$.

\smallskip
\noi
\textup{(iii)}
$R(\be,\ld)$ admits an integral kernel $\mathfrak{R}_{\be,\ld}(x,y)= \mathfrak{R}_{\be,\ld}(x,y;f_1,f_2)$ which is continuous on $I_{+}\times I_{+}$ and satisfies
\begin{align}
\| \mathfrak{R}_{\be,\ld}(x,y)-\mathfrak{C}_{\be,\ld}(x,y) \Id \|_{L^{2}_{x,y}(I_{+}\times I_{+})}& \les \eta^{2} ,\label{HSkernels}   \\
\| \mathfrak{R}_{\be,\ld}(x,y)-\mathfrak{C}_{\be,\ld}(x,y) \Id \|_{L^{\infty}_{x,y}(I_{+}\times I_{+})} & \les  \eta^{2} \be^{-\frac 12}, \label{KHs}\\
\| R(\be,\ld)-R_{0}(\be,\ld) \|_{ L^1(I_{+})\to L^1(I_{+}) } & \les  \eta^{2} , \quad \| R(\be,\ld) \|_{ L^1(I_{+})\to L^1(I_{+}) }\les 1, \label{RL1L1}\\
\| \mathfrak{R}_{\be,\ld}(x,x)-\mathfrak{C}_{\be,\ld}(x,x) \Id \|_{L^{1}_{x}(I_{+})} & \les  \eta^{2}, \label{KHsL1} 
\end{align}
with implicit constants uniform in $\be>0$, $\ld\geq \frac 12$, and $|I_{+}|\geq \frac 12$.
\end{proposition}

The uniformity in $\be$ of the estimate \eqref{HSkernels} is not shared by the free kernel $\mathfrak{C}_{\be,\ld}(x,y)$ since it follows from \eqref{Greens1} that
\begin{align*}
\| \mathfrak{C}_{\be,\ld}(x,y)\|_{L^{2}_{x,y}(I_+ \times I_+)} \sim \ld^{-\frac 34} \be^{-\frac 14},
\end{align*}
which is not uniform in $\be$.

\begin{proof}
Firstly, \eqref{Lquadform} follows from the decomposition \eqref{Lbe} and that $\|Q_{\be}\|_{L^{\infty}}\les \eta^2$. By choosing $\eta$ sufficiently small, we can absorb the contribution $\jb{Q_{\be}V,V}$ into that of $\ld \|V\|_{L^2}^2$.

By the resolvent identity, we formally arrive at the series expansion
\begin{align}
R(\be,\ld) &= R_{0}(\be,\ld) + \sum_{\l=1}^{\infty} (-1)^{\l} \big( R_{0}(\be,\ld)Q_{\be} \big)^{\l}R_{0}(\be,\ld) \notag \\
& = R_{0}(\be,\ld) +\sum_{\l=1}^{\infty} (-1)^{\l}  \sqrt{R_{0}(\be,\ld)}   \big(\sqrt{R_0(\be,\ld)}Q_{\be}\sqrt{R_0 (\be,\ld)}\big)^{\l} \sqrt{R_{0}(\be,\ld)}. \label{Neumann}
\end{align} 
Provided that this series converges, it defines a two-sided inverse of $L(\be,\ld)$.
For any $0<\eta<1$ sufficiently small depending only on $c_0$, \eqref{HSbd2} shows that the series above converges in operator norm, uniformly in $\be>0$ and $\ld\geq \frac 12$. This inverse is symmetric in view of the Neumann series expansion (notice that $Q_{\be}$ is symmetric) in \eqref{Neumann} and is positive since 
\begin{align}
\big|\jb{ [R(\be,\ld)-R_{0}(\be,\ld)]f,f} \big|&\leq  \sum_{\l=1}^{\infty} \big| \jb{  \big(\sqrt{R_0(\be,\ld)}Q_{\be}\sqrt{R_0 (\be,\ld)}\big)^{\l} \sqrt{R_0(\be,\ld)}f, \sqrt{R_0(\be,\ld)}f } \big|  \notag \\
& \leq \sum_{\l=1}^{\infty} \|\sqrt{R_0(\be,\ld)}Q_{\be}\sqrt{R_0 (\be,\ld)}\|_{L^2 \to L^2}^{\l} \|\sqrt{ R_{0}(\be,\ld)}f\|_{L^2}^{2} \notag \\
& \les  \eta^{2}  \|\sqrt{ R_{0}(\be,\ld)}f\|_{L^2}^{2} \notag  \\
& = \eta^{2}  \jb{R_{0}(\be,\ld)f,f}. \label{S<1bd}
\end{align}
In particular, $0\leq R(\be,\ld)\leq (1+C\eta^{2})R_{0}(\be,\ld)$, so that $R(\be,\ld)$ is trace class since $R_{0}(\be,\ld)$ is.
This proves part (ii). 

We move on to (iii).
Using \eqref{HSbd2}, the series $R(\be,\ld)-R_{0}(\be,\ld)$ also converges in Hilbert--Schmidt norm 
since by the ideal property of the Hilbert--Schmidt norm, we have 
\begin{align*}
& \| \sqrt{R_0 (\be,\ld)} (\sqrt{R_0(\be,\ld)} Q_{\be}\sqrt{R_0(\be,\ld)})^{\l} \sqrt{R_0(\be,\ld)}\|_{\HS} \\
& \quad \leq \|\sqrt{R_0(\be,\ld)}\|_{L^2 \to L^2}^{2} \|\sqrt{R_0(\be,\ld)} Q_{\be}\sqrt{R_0(\be,\ld)}\|_{\HS}^{\l} \\
& \quad \les (\eta c_0 )^{2\l},
\end{align*}
uniformly in $\ld\geq \frac 12$ and $\be>0$. By summing the geometric series, this shows that 
\begin{align}
\|R(\be,\ld)-R_{0}(\be,\ld)\|_{\HS}\les c_0^{2} \eta^{2}. \label{HSRdiff}
\end{align}
Thus, $R(\be,\ld)$ admits an integral kernel $\mathfrak{R}_{\be,\ld}(x,y)\in L^2(I_{+}\times I_{+})$
\begin{align*}
\mathfrak{R}_{\be,\ld}(x,y) = \begin{bmatrix}
\mathfrak{R}^{11}_{\be,\ld}(x,y)& \mathfrak{R}^{12}_{\be,\ld}(x,y)\\
\mathfrak{R}^{21}_{\be,\ld}(x,y) &  \mathfrak{R}^{22}_{\be,\ld}(x,y)
\end{bmatrix},
\end{align*} 
with $\mathfrak{R}_{\be,\ld}^{21}(x,y)= \mathfrak{R}_{\be,\ld}^{12}(y,x)$,
 and \eqref{HSRdiff} implies \eqref{HSkernels}.
 For $\l=1$, we have 
 $$R_{0}(\be,\ld)^{-\frac 12-\g} R_{0}(\be,\ld)Q_{\be}R_{0}(\be,\ld)R_{0}(\be,\ld)^{-\frac 12-\g}=R_{0}(\be,\ld)^{\frac 12-\g}Q_{\be}R_{0}(\be,\ld)^{\frac 12-\g},$$ 
 which is controlled by \eqref{HSbd2}. Now, for $\l\geq 2$, writing 
 \begin{align*}
R_{0}(\be,\ld)^{-\frac 12-\g}& (R_{0}(\be,\ld)Q_{\be})^{\l}R_{0}(\be,\ld)R_{0}(\be,\ld)^{-\frac 12-\g} \\
& = R_{0}(\be,\ld)^{\frac 12-\g}Q_{\be}R_{0}(\be,\ld)^{\frac 12} \cdot (R_{0}(\be,\ld)^{\frac 12} Q_{\be}R_{0}(\be,\ld)^{\frac 12})^{\l-2}\cdot R_{0}(\be,\ld)^{\frac 12}Q_{\be}R_{0}(\be,\ld)^{\frac 12-\g}
\end{align*}
and using \eqref{HSbd2}, we see that the series for $R(\be,\ld)-R_{0}(\be,\ld)$ also converges as a Hilbert--Schmidt operator from $H^{-\al}\times H^{-\al}$ to $H^{\al}\times H^{\al}$, for any $\al<\frac 34$. In particular, this implies that the kernel of $R(\be,\ld)-R_{0}(\be,\ld)$ belongs to $H^{\frac{3}{4}-}\otimes H^{\frac 34-}$. Namely, $\jb{\partial_{x}}^{\frac 34-}\jb{\partial_{y}}^{\frac 34-}[ R(\be,\ld)-R_{0}(\be,\ld)](x,y)\in L^2(I_{+}\times I_{+})$.
 Since $H^{\frac 34-}\otimes H^{\frac 34-}$ embeds into continuous functions and $\mathfrak{C}_{\be,\ld}$ is continuous, it follows that $\mathfrak{R}_{\be,\ld}(x,y)$ is continuous on $I_{+}\times I_{+}$.

Lastly, we establish \eqref{KHs}, \eqref{RL1L1}, and \eqref{KHsL1}. 
By Cauchy--Schwarz and \eqref{HSbd2} with $\g=0$, we get 
\begin{align*}
\|[&\mathfrak{R}_{\be,\ld}-\mathfrak{C}_{\be,\ld} \Id ](x,y)\|_{L^{\infty}_{x,y}}  \\
& \les \sup_{x,y\in I_{+}} \sum_{\l=1}^{\infty}\|\sqrt{R_{0}(\be,\ld)}\dl_{x}\|_{L^2}  \|\sqrt{R_{0}(\be,\ld)}\dl_{y}\|_{L^2}\| \sqrt{R_0(\be,\ld)}Q_{\be}\sqrt{R_0 (\be,\ld)}\|_{L^2 \to L^2}^{\l} \\
& \les \bigg( \sum_{n=1}^{\infty} \frac{1}{\mathsf{k}_{n,+}^2}\bigg) \sum_{\l=1}^{\infty} ( Cc_0^2 \eta^2 )^{\l} \\
& \les \eta^{2} \ld^{-\frac 12}\be^{-\frac 12}.
\end{align*}
Since $\ld\geq \frac 12$, this gives \eqref{KHs}. 
For \eqref{RL1L1}, we  control the difference $R(\be,\ld)-R_{0}(\be,\ld)$ using the Neumann series \eqref{Neumann}: by \eqref{L1L1R12} and \eqref{QL1L1}, the $\l$-th term has $L^1\to L^1$ norm at most $\ld^{-1}(C c_0^{2}\ld^{-1}\eta^{2})^{\l}$, and summing over $\l\geq 1$ gives the first bound in \eqref{RL1L1}. The free operator $R_{0}(\be,\ld)$ is also $L^1$-bounded, with $\|R_{0}(\be,\ld)\|_{L^1\to L^1}\leq \ld^{-1}$ in view of \eqref{L1L1R12}. Together, this shows the second bound in \eqref{RL1L1}.

For \eqref{KHsL1}, we consider the $\l=1$ term separately from the rest of the series. We have 
\begin{align*}
\int_{I_{+}} |\jb{ \dl_x , R_{0}(\be,\ld)Q_{\be}R_{0}(\be,\ld)\dl_{x}}| dx & \les \int_{I_{+}}\int_{I_{+}} |\mathfrak{C}_{\be,\ld}(x,y)\mathfrak{C}_{\be,\ld}(y,x)| |Q_{\be}(y)|dy  dx \\
& \les \eta^{2}\ld^{-1}\be^{-1} \int_{I_+}\int_{I_{+}} e^{-2\ld^{\frac 12}\be^{-\frac 12}|x-y|} e^{-2\be^{-\frac 12} d(y,\partial I_{+})} dydx  \\
& \les \eta^2.
\end{align*}
Now we suppose that $\l\geq 2$. For $f\in L^{\infty}(I_{+})$, using \eqref{HSbd2}, we have 
\begin{align*}
|\jb{ f , \jb{\dl_x, &\sqrt{R_{0}(\be,\ld)}    (\sqrt{R_{0}(\be,\ld)}Q_{\be} \sqrt{R_{0}(\be,\ld)})^{\l} \sqrt{R_{0}(\be,\ld)}\dl_{x}}}| \\
& \les  |\tr\{  \sqrt{R_{0}(\be,\ld)}f  \sqrt{R_{0}(\be,\ld)} (\sqrt{R_{0}(\be,\ld)}Q_{\be} \sqrt{R_{0}(\be,\ld)})^{\l} \}| \\
& \les \|\sqrt{R_{0}(\be,\ld)}f  \sqrt{R_{0}(\be,\ld)}\|_{L^2 \to L^2} \|\sqrt{R_{0}(\be,\ld)}Q_{\be} \sqrt{R_{0}(\be,\ld)}\|_{\HS}^{\l} \\
& \les \|f\|_{L^{\infty}}  (C\eta^{2})^{\l}.
\end{align*}
By summation over $\l\geq 2$ and duality, we conclude \eqref{KHsL1}.
\end{proof}

We also define the resolvent operator
\begin{align}
R(\be,1+2\ld_{\be}) : = R\big(\be , 1+2\ld_{\be}; \Re( v_{\be}+h_{\be}), \Im ( v_{\be}+h_{\be})\big) \label{COVop}
\end{align}
where $\ld_{\be}$ is as defined in \eqref{lambdav},
which, by Proposition~\ref{PROP:resolvent}, is well-defined, and satisfies the properties (i)--(iii), in view of \eqref{hbound} and \eqref{vBD}.

We now make the change of measure. 

\begin{proposition}\label{PROP:COV}
Define $\mu_{v_{\be},\ld_\be,+}=\mu_{v_{\be},\ld_\be,+}[u_-, y_a,y_b]$ to be the Gaussian measure on $L^2(I_{+})$ with mean $v_{\be}$ and covariance operator in \eqref{COVop}. Then, we have 
\begin{align}
\begin{split}
\frac{d\mu_{+}^{0}   }{ d   \mu_{v_{\be},\ld_{\be}, +}}=  Z_{v_{\be},\be, +}^{-1} \exp\Big(   \tfrac{1}{2} \jb{ L(\be,1)\vec{v}_{\be},\vec{v}_{\be}}& +\ld_{\be}\|X-v_{\be}\|_{L^2}^2  \\
& +\tfrac{1}{2}\jb{Q_{\be}\vec{X},\vec{X}}-\jb{   (L_{0}(\be,1)+Q_{\be})\vec{v}_{\be}, \vec{X}   }    \Big)
\end{split}
\label{COV1}
\end{align}
where $\vec{v}_{\be}= (\Re v_{\be}, \Im v_{\be})$, $\vec{X}=(\Re X, \Im X)$ and 
\begin{align*}
Z_{v_{\be},\be,+} & : = \int  \exp\Big(  \tfrac{1}{2} \jb{ L(\be,1)\vec{v}_{\be},\vec{v}_{\be}} +\ld_{\be}\|X-v_{\be}\|_{L^2}^2 \\
& \hphantom{XXXXXXXXX} +\tfrac{1}{2}\jb{Q_{\be}\vec{X},\vec{X}}-\jb{   (L_{0}(\be,1)+Q_{\be})\vec{v}_{\be}, \vec{X}   }    \Big) d\mu_{v_{\be},\ld_{\be},+}(X).
\end{align*}
Consequently, for any test function $F$ it holds that
\begin{align}
 &\frac{ \int F(X_{+}+h_{\be})e^{\s \be \int_{I_{+}^{k}}|X_+ +h_{\be}|^4 dx} \ind_{\{M(\cdot)\leq K\be^{-\frac 12}-M(u_-)\} \cap E_{k}^{+}} (X_{+}+h_{\be}) d\mu_{+}^{0} }{ \int e^{\s \be \int_{I_{+}^{k}}|X_{+}+h_{\be}|^4 dx} \ind_{\{M(\cdot )\leq K\be^{-\frac 12}-M(u_-)\} \cap E_{k}^{+}}(X_{+}+h_{\be}) d\mu_{+}^{0} } \notag  \\
 & = \frac{
 \left( \begin{multlined}
  \int F(\wt{X}+f_{\be})e^{\s \be \int_{I_{+}^{k}}| \wt{X}|^4 dx +4\s \be \int_{I_{+}^{k}} \textup{Re}( \wt{X} \cj{f_{\be}}) |\wt{X}|^2 dx  }
  \\ 
  \hphantom{XXXX} \times e^{\ld_{\be}\int_{I_{+}^{k}}|\wt{X}|^2 dx +2\ld_{\be}\jb{ \wt{X}, f_{\be}}} \ind_{\{M(\cdot)\leq  m_{\be}^{K, u_-}\be^{-\frac 12}\} \cap E_{k}^{+}} (\wt{X}+f_{\be}) 
  d\mu_{v_{\be},\ld_{\be},+}(X)  
  \end{multlined} \right)
  }
  {  \left( \begin{multlined}
  \int e^{\s \be \int_{I_{+}^{k}}| \wt{X}|^4 dx +4\s \be \int_{I_{+}^{k}} \textup{Re}( \wt{X} \cj{f_{\be}}) |\wt{X}|^2 dx }
  \\ 
  \hphantom{XXXX} \times e^{\ld_{\be}\int_{I_{+}^{k}}|\wt{X}|^2 dx +2\ld_{\be}\jb{ \wt{X}, f_{\be}}} \ind_{\{M(\cdot)\leq  m_{\be}^{K, u_-}\be^{-\frac 12}\} \cap E_{k}^{+}} (\wt{X}+f_{\be}) 
  d\mu_{v_{\be},\ld_{\be},+}(X)  
  \end{multlined} \right)  }  ,
 \label{COVouter}
\end{align}
where we defined 
\begin{align}
\wt{X} : = X-v_{\be} \quad \text{and} \quad f_{\be}:=v_{\be}+h_{\be}.
\end{align}

\end{proposition}
\begin{proof}
Using \eqref{Gaussfullchange}, we chain together the steps of passing from mean zero to mean $v$, and going from the covariance operator $R_0(\be,1)$ to the covariance operator in \eqref{COVop}. The formula \eqref{COV1} for the Radon--Nikodym derivative follows as soon as we verify the assumptions of Proposition~\ref{PROP:CM} and Proposition~\ref{PROP:covshift}. In the notation of \eqref{Gaussfullchange}, we set $x=\vec{v}_{\be}$, $R=R(\be,1+2\ld_{\be})$, and $Q= R_{0}(\be,1)$. In order to apply Proposition~\ref{PROP:CM}, we need $\vec{v}_{\be}\in R(\be,1+2\ld_{\be})^{\frac 12}(L^2\times L^2)$, i.e.~$\vec{v}_{\be}$ belongs to the form domain of $L(\be,1+2\ld_{\be})$. By \eqref{Lquadform}, this is equivalent to $\jb{ L(\be,1)\vec{v}_{\be},\vec{v}_{\be}}<+\infty$, which follows from \eqref{vPDE}, \eqref{vBD}, and \eqref{hbound}.
Next, $Q=R_{0}(\be,1)\in \mathcal{J}^{+}_{1}(L^2 \times L^2)$ with $\text{Ker}Q =\{0\}$, and by Proposition~\ref{PROP:resolvent} (ii), $R\in \mathcal{J}^{+}_{1}(L^2 \times L^2)$, and also satisfies $\text{Ker}R =\{0\}$. Moreover, since $R^{-1}=L_{0}(\be,1)+2\ld_{\be} \Id +Q_{\be}$, we have
\begin{align*}
S& := I -\sqrt{L_0(\be,1)}R(\be,1+2\ld_{\be}) \sqrt{L_0 (\be,1)} \\
& = \sqrt{L_0(\be,1)}R(\be,1+2\ld_{\be})^{\frac 12}\cdot R(\be,1+2\ld_{\be})^{\frac 12}(2\ld_{\be}+Q_{\be})\cdot \sqrt{R_0 (\be,1)}.
\end{align*}
By \eqref{Lquadform}, $\sqrt{L_0(\be,1)}R(\be,1+2\ld_{\be})^{\frac 12}$ is bounded with bounded inverse. Next, as $R(\be,1+2\ld_{\be})^{\frac 12}$ and $\sqrt{R_0(\be,1)}$ are Hilbert--Schmidt and $2\ld_{\be}\Id+Q_{\be}$ is bounded, $S$ belongs to $\mathcal{J}_{1}(L^2\times L^2)$. Finally, $I-S=\big(\sqrt{L_0(\be,1)}R^{\frac 12}\big)\big(\sqrt{L_0(\be,1)}R^{\frac 12}\big)^{*}$ is positive with bounded inverse, so that $S<1$.

The formula \eqref{COVouter} is then a direct computation using \eqref{COV1}, \eqref{vPDE},  and expanding the potential term $|X+h_{\be}|^{4}= |\wt{X}+f_{\be}|^{4}$ as in \eqref{X4expand}.
\end{proof}

Note that by combining \eqref{hbound}, \eqref{yaybu-}, and \eqref{vBD}, we have 
\begin{align}
|f_{\be}(x)|  \les \eta \be^{-\frac 12} e^{-\be^{-\frac 12}d(x,\partial I_{+}^{k})} \label{fbeBD}
\end{align}
for any $x\in I_{+}^{k}$.

\subsection{Preliminaries}

In the following, we seek to compute
\begin{align}
\E_{\mu_{v_{\be},\ld_{\be},+}}\bigg[ \s \be \int_{I_{+}^{k}} |\wt{X}|^4 dx \bigg] \quad \text{and} \quad \E_{\mu_{v_{\be},\ld_{\be},+}}\bigg[ 4\s \be \int_{I_{+}^{k}} \text{Re}( \wt{X}\cj{f_{\be}}) |\wt{X}|^2 dx \bigg].
\end{align}
To shorten the notation, we define 
\begin{align}
\vk_{\be} :=1+2\ld_{\be}  . \label{vkbe}
\end{align}
For all sufficiently small $\eta$, \eqref{lambdav} and \eqref{ld1small} imply 
\begin{align}
\vk_{\be} \in \bigg[ \frac{1}{2(K-x_1)^2}, \frac{2}{(K-x_1)^2}   \bigg]. \label{vkbeBD}
\end{align}
 We will typically use this lower bound in the following without further explicit reference.

\begin{lemma}
We have
\begin{align}
\E_{\mu_{v_{\be},\ld_{\be},+}}\bigg[ \s \be \int_{I_{+}^{k}} |\wt{X}|^4 dx \bigg]  &=\s \be \int_{I_{+}^{k}}   \Big[\big(\textup{tr}\, \mathfrak{R}_{\be,\vk_{\be}}(x,x)\big)^2 +2 \textup{tr}\, \big( \mathfrak{R}_{\be,\vk_{\be}}(x,x)^{2}\big)\Big] dx  \les 1 \label{L4X}
\end{align}
uniformly in $(u_{-},y_a,y_b)$ and $\be$.
\end{lemma}

\begin{proof}
Recall that we view $\wt{X}(x)$ as the pair $(\wt{X}_1(x), \wt{X}_2(x))$, which is mean-zero, jointly Gaussian with covariance $\mathfrak{R}_{\be,\vk_{\be}}(x,x)$. Thus,  
\begin{align}
\begin{split}
\E_{\mu_{v_{\be},\ld_{\be},+}}[ |\wt{X}(x)|^{2} ]& =\E_{\mu_{v_{\be},\ld_{\be},+}}[ \wt{X}_{1}(x)^2 + \wt{X}_{2}(x)^2 ]=  \tr \mathfrak{R}_{\be,\vk_{\be}}(x,x),  \\
    \E_{\mu_{v_{\be},\ld_{\be},+}}[ |\wt{X}(x)|^{4} ] &= \big(\tr \mathfrak{R}_{\be,\vk_{\be}}(x,x)\big)^2 +2 \tr \big( \mathfrak{R}_{\be,\vk_{\be}}(x,x)^{2}\big).
\end{split} \label{Gaussian24}
\end{align} 
Then, \eqref{L4X} follows from Tonelli's theorem. As for the inequality, we use \eqref{KHs} and \eqref{KHsL1} to replace $\mathfrak{R}_{\be,\vk_{\be}}(x,x)$ by $\mathfrak{C}_{\be,\vk_{\be}}(x,x)\Id$ on the diagonal and then use \eqref{Greensbd} and \eqref{vkbeBD}.
\end{proof}

We now want to define Wick powers of the fields $\wt{X}(x)= (\wt{X}_1(x), \wt{X}_{2}(x))$, for each fixed $x\in I_{+}^{k}$. The random variable $(\wt{X}_1(x), \wt{X}_{2}(x))$ is jointly Gaussian with mean zero and covariance matrix $\mathfrak{R}_{\be,\vk_{\be}}(x,x)$. Whilst this covariance matrix is symmetric it is not diagonal and thus we need to recall how to define Wick powers in such a setup. Our goal is to simply understand the Wick powers for $|\wt{X}|^{2}, |\wt{X}|^{4}$, $|\wt{X}|^2 \wt{X}_1$, and $|\wt{X}|^2 \wt{X}_2$.

Let $Y=(Y_1,Y_2)\sim \mathcal{N}(0,A)$, where $A\in \R^{2\times 2}$ is positive-definite and symmetric. We write $A$ as 
\begin{align*}
A= 
\begin{bmatrix}
a & b\\
b & c
\end{bmatrix}.
\end{align*}
For $p,q\in \N\cup\{0\}$, we define the Wick polynomials $ :\! Y_1^{p} Y_{2}^{q}\!:_{A}$ via the generating function
\begin{align}
T_{t_1,t_2}(Y_1,Y_2): =e^{t_1 Y_1 + t_2 Y_2-\frac 12 (at_1^2+2bt_1 t_2+c t_2^2)} =\sum_{p,q=0}^{\infty} \frac{  t_{1}^{p} t_{2}^{q}  }{ p! q!}  :\! Y_1^{p} Y_{2}^{q}\!:_{A}. \label{WickA}
\end{align}
More precisely, 
\begin{align*}
 :\! Y_1^{p} Y_{2}^{q}\!:_{A} = \frac{ \partial^{p+q}T_{t_1,t_2}(Y_1,Y_2)}{ \partial t_1^{p} \partial t_2^{q}}\bigg\vert_{t_1=t_2=0}.
\end{align*}

We list a few useful special cases:
\begin{align}
\begin{split}
 :\! Y_1^{2} \!:_{A}  = Y_1^2 -a, &\qquad  :\! Y_2^{2} \!:_{A}  = Y_2^2 -c, \qquad   :\! Y_1 Y_2 \!:_{A}=Y_1 Y_2 -b,\\
  :\! Y_1^{4} \!:_{A} = Y_1^4 -6aY_1^2 + 3a^2, &\qquad  :\! Y_2^{4} \!:_{A} = Y_2^4 -6cY_2^2 + 3c^2, \\
     :\! Y_1^{3} \!:_{A} = Y_1^3 -3a Y_1, &\qquad :\! Y_2^{2} Y_1 \!:_{A} =( Y_{2}^{2}-c)Y_1 -2bY_2,\\
   :\! Y_1^{2}Y_2^2 \!:_{A}  = Y_1^2 Y_2^2 &- cY_1^2 -aY^2_2 -4b Y_1 Y_2 +ac+2b^2.
\end{split} \label{WickpowersA}
\end{align}

\begin{lemma}
Let $p_1,p_2,q_1,q_2 \in \N\cup\{0\}$, and suppose $A,B\in \R^{2\times 2}$ are positive-definite and symmetric matrices. Let $(Y_1,Y_2)\sim \mathcal{N}(0,A)$ and $(Z_1,Z_2)\sim \mathcal{N}(0,B)$ be such that $(Y_1,Y_2,Z_1,Z_2)$ is jointly Gaussian. Then,
\begin{align}
\begin{split}
\E\big[ :\! &Y_1^{p_1} Y_{2}^{q_1}\!:_{A}  \,\,  :\! Z_1^{p_2} Z_{2}^{q_2}\!:_{B}  \big]  \\
&= \ind_{\{p_1+q_1=p_2+q_2\}}\, p_1 ! q_1 ! \sum_{\l}  \binom{p_2}{p_2-p_1+\l}\binom{q_2}{\l} \\
& \hphantom{XXXXX} \times ( \E[Y_1 Z_1])^{p_1-\l} ( \E[Y_1 Z_2])^{\l} ( \E[Y_2 Z_1])^{p_2-p_1+\l} ( \E[Y_2 Z_2])^{q_2-\l},
\end{split}
\label{WickExp}
\end{align}
where the sum runs over all integers $\max(0,p_1-p_2)\leq \l\leq \min(p_1,q_2)$. When $p_1=p_2$ and $q_1=q_2$, this reduces to
\begin{align*}
\E\big[ :\! Y_1^{p_1} Y_{2}^{q_1}\!:_{A}  \,\,  :\! Z_1^{p_1} Z_{2}^{q_1}\!:_{B}  \big] = p_1 ! q_1 ! \sum_{\l=0}^{p_1 \wedge q_1}  \binom{p_1}{\l}\binom{q_1}{\l} ( \E[Y_1 Z_1])^{p_1-\l} ( \E[Y_2 Z_2])^{q_1-\l} ( \E[Y_1 Z_2]\E[Y_2 Z_1])^{\l}.
\end{align*}
In particular, 
\begin{align}
\E\big[ :\! Y_j^{p} \!:_{A}  \,\,  :\! Z_j^{q}\!:_{B}  \big] = \dl_{pq} p! ( \E[ Y_{j} Z_j])^{p} \label{Wickcontract}
\end{align}
for each $j=1,2$.
\end{lemma}

\begin{proof}
Write $C_{ij}:=\E[Y_iZ_j]$ and $C=(C_{ij})$. For $t,s\in \R^2$, $t\cdot Y+s\cdot Z$ is a centred
Gaussian with variance $t^{\top}At+s^{\top}Bs+2t^{\top}Cs$, so that
\begin{align*}
\E\big[T_{t_1,t_2}(Y_1,Y_2)\,T_{s_1,s_2}(Z_1,Z_2)\big]
= e^{C_{11}t_1s_1+C_{12}t_1s_2+C_{21}t_2s_1+C_{22}t_2s_2}.
\end{align*}
Expanding both sides in powers of $(t_1,t_2,s_1,s_2)$, using \eqref{WickA}, and comparing the coefficients of $t_1^{p_1}t_2^{q_1}s_1^{p_2}s_2^{q_2}$
yields \eqref{WickExp}: a non-zero term requires $p_1+q_1=p_2+q_2$, and with
$\l$ the power of $C_{12}$, the powers of $C_{11}$, $C_{21}$, $C_{22}$ are
$p_1-\l$, $p_2-p_1+\l$, $q_2-\l$, respectively. The remaining identities are
special cases.
\end{proof}

Using \eqref{WickpowersA}, we obtain
\begin{align}
\begin{split}
 &|\wt{X}(x)|^2  = :\! \wt{X}_1(x)^{2} \!: +:\! \wt{X}_2(x)^{2} \!: +\tr \mathfrak{R}_{\be,\vk_{\be}}(x,x) , \\
 &   |\wt{X}(x)|^4  = :\! \wt{X}_1(x)^{4} \!: +:\! \wt{X}_2(x)^{4} \!:   +2 :\! \wt{X}_1(x)^{2}\wt{X}_2(x)^2  \!:  +    8\mathfrak{R}^{12}_{\be,\vk_{\be}}(x,x)  :\! \wt{X}_1(x)\wt{X}_2(x)  \!:  \\
 & \hphantom{XXXXX} +2( 3\mathfrak{R}^{11}_{\be,\vk_{\be}}+\mathfrak{R}^{22}_{\be,\vk_{\be}})(x,x) :\! \wt{X}_1(x)^{2} \!: +2( \mathfrak{R}^{11}_{\be,\vk_{\be}}+3\mathfrak{R}^{22}_{\be,\vk_{\be}})(x,x) :\! \wt{X}_2(x)^{2} \!:  \\
  & \hphantom{XXXXX}  + \big(\tr \mathfrak{R}_{\be,\vk_{\be}}(x,x)\big)^2 +2 \tr \big( \mathfrak{R}_{\be,\vk_{\be}}(x,x)^{2}\big), \\
  & |\wt{X}(x)|^2 \wt{X}_1 (x)  =: \! \wt{X}_1(x)^{3} \!:  + :\! \wt{X}_2(x)^{2} \wt{X}_{1}(x) \!:  \\
  &\hphantom{XXXXXXXXXX} + ( 3\mathfrak{R}^{11}_{\be,\vk_{\be}}+\mathfrak{R}^{22}_{\be,\vk_{\be}})(x,x) \wt{X}_1(x) + 2\mathfrak{R}^{12}_{\be,\vk_{\be}}(x,x)\wt{X}_2(x).
\end{split} \label{WickpowersX}
\end{align}

\begin{proposition}\label{PROP:L4LDP}
Given  $\be ,\eta, \dl>0$, let $\be\ll \eta$.
Define
\begin{align*}
\mathcal{P}^{+,4}_{\be, \eta,k}(\dl) &: = \bigg\{  \bigg| \s \be \int_{I^{k}_{+}} |\wt{X}|^4 dx - \E_{  \mu_{v_{\be},\ld_{\be},+}}\bigg[ \s \be \int_{I^{k}_{+}}|\wt{X}|^4 dx \bigg]  \bigg| \leq  \dl \bigg\}, \\
\mathcal{P}^{+,3}_{\be, \eta,k}(\dl)& : = \bigg\{  \bigg| \s \be \int_{I^{k}_{+}} \textup{Re}( \wt{X}\cj{f_{\be}})|\wt{X}|^{2} dx   \bigg| \leq  \dl \bigg\}.
\end{align*}
Then, there exists $c_0 =c_0(\s,K)>0$ such that
\begin{align}
 \mu_{v_{\be},\ld_{\be},+} ( \mathcal{P}^{+,4}_{\be, \eta,k}(\dl)^{c})& \les e^{-c_0 \dl^{\frac 12} \be^{-\frac 18}}, \label{P4prob} \\
  \mu_{v_{\be},\ld_{\be},+} ( \mathcal{P}^{+,3}_{\be, \eta,k}(\dl)^{c})& \les e^{-c_0 \dl^{\frac{2}{3}}\eta^{-\frac{2}{3}} \be^{-\frac 16} }, \label{P3prob}
\end{align}
where the implicit constant is uniform in $\be$ and $(u_{-},y_a,y_b)\in \mathcal{G}_{\be,k}$.
\end{proposition}

\begin{proof}
We begin with \eqref{P4prob}.
By \eqref{WickpowersX} and \eqref{L4X}, we have 
\begin{align}
\begin{split}
&\s \be \int_{I^{k}_{+}} |\wt{X}|^4 dx - \E_{  \mu_{v_{\be},\ld_{\be},+}}\bigg[ \s \be \int_{I^{k}_{+}}|\wt{X}|^4 dx \bigg]  \\
& = \s \be \int_{I^{k}_{+}}   :\! \wt{X}_1(x)^{4} \!: +:\! \wt{X}_2(x)^{4} \!:   +2 :\! \wt{X}_1(x)^{2}\wt{X}_2(x)^2  \!:  +    8\mathfrak{R}^{12}_{\be,\vk_{\be}}(x,x)  :\! \wt{X}_1(x)\wt{X}_2(x)  \!:  \\
 & \hphantom{XXXXX} +2( 3\mathfrak{R}^{11}_{\be,\vk_{\be}}+\mathfrak{R}^{22}_{\be,\vk_{\be}})(x,x) :\! \wt{X}_1(x)^{2} \!: +2( \mathfrak{R}^{11}_{\be,\vk_{\be}}+3\mathfrak{R}^{22}_{\be,\vk_{\be}})(x,x) :\! \wt{X}_2(x)^{2} \!:  dx.
 \end{split} \label{wick42}
\end{align}

We estimate each of these terms using the moment method.

By the Wiener chaos estimate, \eqref{Wickcontract}, \eqref{Greensbd}, \eqref{HSkernels}, and \eqref{KHs},  we have
\begin{align*}
\E \bigg[  \bigg| \be \int_{I^{k}_{+}} :\! \wt{X}_1(x)^4 \! : dx \bigg|^{p} \bigg] 
& \les p^{2p} \,\E \bigg[  \bigg| \be \int_{I^{k}_{+}} :\! \wt{X}_1(x)^4 \! : dx \bigg|^{2} \bigg]^{\frac p2}  \\
& \les  p^{2p}\, \bigg( \be^2  \int_{I^{k}_{+}} \int_{I^{k}_{+}}  \mathfrak{R}^{11}_{\be,\vk_{\be}}(x,y)^{4} dx dy \bigg)^{\frac p2} \\
& \les  p^{2p}\, \bigg( \be^2  \int_{I^{k}_{+}} \int_{I^{k}_{+}}  \mathfrak{C}_{\be,\vk_{\be}}(x,y)^4+ [\mathfrak{R}^{11}_{\be,\vk_{\be}} -\mathfrak{C}_{\be,\vk_{\be}}] ^{4}(x,y) dx dy \bigg)^{\frac p2}  \\
 & \les p^{2p}\, \Big(   \be^{\frac 12}+   \be^2 \|  \mathfrak{R}^{11}_{\be,\vk_{\be}} -\mathfrak{C}_{\be,\vk_{\be}}\|_{L^{\infty}_{x,y}}^{2} \|\mathfrak{R}^{11}_{\be,\vk_{\be}} -\mathfrak{C}_{\be,\vk_{\be}}\|_{L^{2}_{x,y}}^{2} \Big)^{\frac p2}  \\
 & \les  p^{2p}\be^{\frac p4}.
\end{align*}
We have a similar bound for the contribution from $ :\! \wt{X}_2(x)^4 \! : $.

We move on to the term $:\! \wt{X}_1(x)^{2}\wt{X}_2(x)^2  \!: $. 
 Using \eqref{WickExp}, we have 
\begin{align*}
\E\big[ &:\! \wt{X}_1(x)^{2}\wt{X}_2(x)^2  \!: :\! \wt{X}_1(y)^{2}\wt{X}_2(y)^2  \!:   \big]  \\
& = 4 \sum_{\l=0}^{2}  \binom{2}{\l}^{2} \mathfrak{R}^{11}_{\be,\vk_{\be}}(x,y)^{2-\l}\mathfrak{R}^{22}_{\be,\vk_{\be}}(x,y)^{2-\l} \mathfrak{R}^{12}_{\be,\vk_{\be}}(x,y)^{\l}\mathfrak{R}^{21}_{\be,\vk_{\be}}(x,y)^{\l}.
\end{align*}
As the off-diagonal components $\mathfrak{R}^{12}_{\be,\vk_{\be}}(x,y)$ and $\mathfrak{R}^{21}_{\be,\vk_{\be}}(x,y)$ automatically satisfy \eqref{HSkernels} and \eqref{KHs}, we see that the main contribution comes from the $\l=0$ term which by Cauchy's inequality is controlled by 
\begin{align*}
 \mathfrak{C}_{\be,\vk_{\be}}(x,y)^{4}+ [\mathfrak{R}^{11}_{\be,\vk_{\be}} -\mathfrak{C}_{\be,\vk_{\be}}] ^{4}(x,y)+ [\mathfrak{R}^{22}_{\be,\vk_{\be}} -\mathfrak{C}_{\be,\vk_{\be}}] ^{4}(x,y)
\end{align*}
and thus the same estimates as for $ :\! \wt{X}_1(x)^4 \! : $ apply and thus we find
\begin{align*}
\E \bigg[  \bigg| \be \int_{I^{k}_{+}} :\! \wt{X}_1(x)^{2}\wt{X}_2(x)^2  \!: dx \bigg|^{p} \bigg] \les p^{2p}\be^{\frac p4}.
\end{align*}

Next, we consider the term $\mathfrak{R}^{12}_{\be,\vk_{\be}}(x,x)  :\! \wt{X}_1(x)\wt{X}_2(x)  \!:$. 
By the Wiener chaos estimate, \eqref{WickExp}, \eqref{Greensbd}, \eqref{HSkernels}, and \eqref{KHs},  we have
\begin{align*}
\E \bigg[ & \bigg| \be \int_{I^{k}_{+}} \mathfrak{R}^{12}_{\be,\vk_{\be}}(x,x)  :\! \wt{X}_1(x)\wt{X}_2(x)  \!: dx \bigg|^{p} \bigg]  \\
& \les  p^{p}\, \bigg( \be^2  \int_{I^{k}_{+}} \int_{I^{k}_{+}}  \mathfrak{R}^{12}_{\be,\vk_{\be}}(x,x) \mathfrak{R}^{12}_{\be,\vk_{\be}}(y,y) \E[:\! \wt{X}_1(x)\wt{X}_2(x)  \!::\! \wt{X}_1(y)\wt{X}_2(y)  \!:]   dx dy \bigg)^{\frac p2} \\
& \les  p^{p}\, \bigg( \be^2 \| \mathfrak{R}^{12}_{\be,\vk_{\be}} \|_{L^{\infty}}^{2}   \int_{I^{k}_{+}} \int_{I^{k}_{+}}   \sum_{i,j=1}^{2}  \mathfrak{R}^{ij}_{\be,\vk_{\be}}(x,y)^{2}  dx dy \bigg)^{\frac p2} \\ 
& \les p^{p}\, \Big( \eta^{4} \be +   \eta^{4}\be  \int_{I^{k}_{+}} \int_{I^{k}_{+}}    \mathfrak{C}_{\be,\vk_{\be}}(x,y)^{2}  dx dy \Big)^{\frac p2}  \\
 & \les  p^{p}( \be^{\frac 14}\eta^{2})^{p}.
\end{align*}

Next, we consider the pure second order Wick powers. We have
 \begin{align*}
\E \bigg[ & \bigg| \be \int_{I^{k}_{+}} ( 3\mathfrak{R}^{11}_{\be,\vk_{\be}}+\mathfrak{R}^{22}_{\be,\vk_{\be}})(x,x)   :\! \wt{X}_1(x)^2  \!: dx \bigg|^{p} \bigg]  \\
& \les  p^{p}\, \bigg( \be^2 \big(  \|\mathfrak{R}^{11}_{\be,\vk_{\be}}\|_{L^{\infty}}+ \|\mathfrak{R}^{22}_{\be,\vk_{\be}}\|_{L^{\infty}}\big)^{2}  \int_{I^{k}_{+}} \int_{I^{k}_{+}} \big| \E[:\! \wt{X}_1(x)^2  \!::\! \wt{X}_1(y)^2  \!:]  \big|  dx dy \bigg)^{\frac p2} \\
& \les  p^{p}\, \bigg( \be   \int_{I^{k}_{+}} \int_{I^{k}_{+}}    \mathfrak{R}^{11}_{\be,\vk_{\be}}(x,y)^{2}  dx dy \bigg)^{\frac p2} \\
 & \les p^{p}\, \Big( \eta^{4} \be +  \be  \int_{I^{k}_{+}} \int_{I^{k}_{+}}    \mathfrak{C}_{\be,\vk_{\be}}(x,y)^{2}  dx dy \Big)^{\frac p2}  \\
 & \les  p^{p} \be^{\frac p4}.
\end{align*}
A similar bound holds for the term with $:\! \wt{X}_2(x)^2  \!:$.

Collating all the contributions establishes
\begin{align*}
\E \bigg[ \bigg|\s \be \int_{I^{k}_{+}} |\wt{X}|^4 dx - \E_{  \mu_{v_{\be},\ld_{\be},+}}\bigg[ \s \be \int_{I^{k}_{+}}|\wt{X}|^4 dx \bigg] \bigg|^{p} \bigg] \les (p^{2}\be^{\frac 14})^{p}.
\end{align*}
The exponential decay bound then follows by the Markov inequality and choosing $p\sim \dl^{\frac 12}\be^{-\frac 18}$.

We now consider \eqref{P3prob}, expanding as 
\begin{align}
\begin{split}
\s &\be \int_{I^{k}_{+}} \textup{Re}( \wt{X}\cj{f_{\be}})|\wt{X}|^{2} dx  \\
& = \s \be \int_{I_{+}^{k}} f_{\be,1} :\! \wt{X}_{1}^{3} \!:  + f_{\be,2} :\! \wt{X}_{2}^{3} \!:  dx +  \s \be \int_{I_{+}^{k}} f_{\be,2} :\! \wt{X}_{1}^{2}\wt{X}_2 \!:  + f_{\be,1} :\!  \wt{X}_{1} \wt{X}_{2}^{2} \!:  dx  \\
& \hphantom{XX} + \s \be \int_{I_{+}^{k}} \big[f_{\be,1}(3 \mathfrak{R}^{11}_{\be ,\vk_{\be}} +\mathfrak{R}^{22}_{\be ,\vk_{\be}})(x,x)+2f_{\be,2}\mathfrak{R}^{12}_{\be ,\vk_{\be}} (x,x)  \big]\wt{X}_1dx  \\
& \hphantom{XX}  +   \s \be \int_{I_{+}^{k}} \big[f_{\be,2}(\mathfrak{R}^{11}_{\be ,\vk_{\be}} +3\mathfrak{R}^{22}_{\be ,\vk_{\be}})(x,x)+2f_{\be,1}\mathfrak{R}^{12}_{\be ,\vk_{\be}} (x,x) \big] \wt{X}_2dx,
\end{split} \label{cubicWick}
\end{align}
where $f_{\be,1}:=\Re f_{\be}$ and $f_{\be,2}= \Im f_{\be}$.
As in the estimates for \eqref{P4prob}, the Wiener chaos estimate allows us to reduce to estimating only second moments of these terms. 
Moreover, we only consider the contributions of the three terms $:\! \wt{X}_{1}^{3} \!:$, $ :\! \wt{X}_{1}^{2}\wt{X}_2 \!: $, and $\wt{X}_1$, as the contributions from the remaining terms are handled similarly.
Notice that by \eqref{vkbeBD}, $2\sqrt{\vk_{\be}} \geq 1$, which will ensure that we can apply Lemma~\ref{LEM:beta1bd}.
By \eqref{Wickcontract}, \eqref{fbeBD}, \eqref{HSkernels}, and \eqref{KHs}, we have 
\begin{align*}
\E \bigg[ \bigg| \s \be \int_{I_{+}^{k}}f_{\be,1} :\! \wt{X}_{1}^{3} \!: dx \bigg|^{2}  \bigg]& \les \be^{2} \int_{I_{+}^{k}} \int_{I_{+}^{k}}  |f_{\be,1}(x)| |f_{\be,1}(y)| |\mathfrak{R}^{11}_{\be,\vk_{\be}}(x,y)|^{3} dx dy \\
& \les \eta^{2} \be^{\frac 12} \int_{I_{+}^{k}} \int_{I_{+}^{k}} e^{-\be^{-\frac 12}d(x,\partial I_{+}^{k})}e^{-\be^{-\frac 12}d(y,\partial I_{+}^{k})}  \mathfrak{R}^{11}_{\be,\vk_{\be}}(x,y)^{2} dx dy  \\
& \les \eta^{2} \be^{\frac 12} \int_{I_{+}^{k}} \int_{I_{+}^{k}} e^{-\be^{-\frac 12}d(x,\partial I_{+}^{k})}e^{-\be^{-\frac 12}d(y,\partial I_{+}^{k})}  \mathfrak{C}_{\be,\vk_{\be}}(x,y)^{2} dx dy + \eta^{4} \be^{\frac 12} \\
& \les \eta^{2} \be^{-\frac 12} \int_{I_{+}^{k}} \int_{I_{+}^{k}} e^{-\be^{-\frac 12}d(x,\partial I_{+}^{k})}e^{-\be^{-\frac 12}d(y,\partial I_{+}^{k})} e^{-\be^{-\frac 12} |x-y|} dx dy + \eta^{4} \be^{\frac 12}  \\
& \les \eta^{2} \be^{\frac 12}.
\end{align*} 
Next, using also \eqref{WickExp}, we have 
\begin{align*}
&\E \bigg[ \bigg| \s \be \int_{I_{+}^{k}}f_{\be,2} :\! \wt{X}_{1}^{2}\wt{X}_{2} \!: dx \bigg|^{2}  \bigg] \\
& \les \eta^{2} \be \int_{I_{+}^{k}} \int_{I_{+}^{k}} e^{-\be^{-\frac 12}d(x,\partial I_{+}^{k})}e^{-\be^{-\frac 12}d(y,\partial I_{+}^{k})} \big( |\mathfrak{R}^{11}_{\be,\vk_{\be}}(x,y)\mathfrak{R}^{12}_{\be,\vk_{\be}}(x,y)\mathfrak{R}^{21}_{\be,\vk_{\be}}(x,y)| \\
& \hphantom{XXXXXXXXXXXXXXXXXXXXXXXXXX}  +|\mathfrak{R}^{22}_{\be,\vk_{\be}}(x,y)| \mathfrak{R}^{11}_{\be,\vk_{\be}}(x,y)^{2}\big) dx dy \\
& \les \eta^{2} \be \| \mathfrak{R}^{11}_{\be,\vk_{\be}}\|_{L^{\infty}_{x,y}} \| \mathfrak{R}^{12}_{\be,\vk_{\be}}\|_{L^{2}_{x,y}}^{2} +\eta^{2} \be \| \mathfrak{R}^{22}_{\be,\vk_{\be}}\|_{L^{\infty}_{x,y}}  \int_{I_{+}^{k}} \int_{I_{+}^{k}} e^{-\be^{-\frac 12}d(x,\partial I_{+}^{k})}e^{-\be^{-\frac 12}d(y,\partial I_{+}^{k})}  \mathfrak{R}^{11}_{\be,\vk_{\be}}(x,y)^2 dx dy     \\
& \les \eta^{2} \be^{\frac 12}.
\end{align*} 
Lastly, by \eqref{fbeBD}, \eqref{Greensbd}, and \eqref{KHs}, we have the pointwise estimate
\begin{align*}
\big|\big[f_{\be,1}(3 \mathfrak{R}^{11}_{\be ,\vk_{\be}} +\mathfrak{R}^{22}_{\be ,\vk_{\be}})(x,x)+2f_{\be,2}\mathfrak{R}^{12}_{\be ,\vk_{\be}} (x,x)  \big]\big| \les \eta\be^{-1} e^{-\be^{-\frac 12}d(x,\partial I_{+}^{k})},
\end{align*}
which then implies
\begin{align*}
\E \bigg[ &\bigg|  \s \be \int_{I_{+}^{k}} \big[f_{\be,1}(3 \mathfrak{R}^{11}_{\be ,\vk_{\be}} +\mathfrak{R}^{22}_{\be ,\vk_{\be}})(x,x)+2f_{\be,2}\mathfrak{R}^{12}_{\be ,\vk_{\be}} (x,x)  \big]\wt{X}_1dx \bigg|^{2}  \bigg] \\
& \les \eta^{2}  \int_{I_{+}^{k}} \int_{I_{+}^{k}} e^{-\be^{-\frac 12}d(x,\partial I_{+}^{k})}e^{-\be^{-\frac 12}d(y,\partial I_{+}^{k})}  |\mathfrak{R}_{\be,\vk_{\be}}^{11}(x,y)|   dx dy   \\
& \les \eta^{2} \be^{\frac 12}.
\end{align*} 
Combining the cases as for \eqref{P4prob} and choosing $p\sim \dl^{\frac 23} \eta^{-\frac 23}\be^{-\frac 16}$ then gives \eqref{P3prob}.
\end{proof}

We also have a favourable control on the measure of the complement of the event $E_{k}^{+}$. It will be convenient in the following to define the events
\begin{align}
E_{k}^{+}(\g) : = \bigg\{  \max_{k'\neq k} \be \int_{I^{k'}_{-}}|u|^4 dx \leq \g x_1^{2}\eta \be^{-\frac 12}\bigg\}, 
\label{Ekg+}
\end{align}
for $\g>0$. We then see that $E^{+}_{k} = E^{+}_{k}(\frac 14)$.

\begin{lemma}
Let $\eta,\be$ be as in \eqref{params}, $\g>\frac{1}{10^{4}}$, and assume that $(u_{-},y_a,y_b)\in \mathcal{G}_{\be,k}$.
Then, there exists $c=c(K,\s)>0$ such that
\begin{align}
 \mu_{v_{\be}, \ld_{\be},+}\bigg(   \max_{k'\neq k} \be \int_{I^{k'}_{-}} |(u-v_{\be})+f_{\be}|^4 dx  > \g x_1^2 \eta \be^{-\frac 12}   \bigg) &\les e^{-c \eta \be^{-\frac 12}} ,\label{mu+E+} 
\end{align}
where the implicit constants are uniform in $(u_{-},y_a,y_b)\in \mathcal{G}_{\be,k}$.
\end{lemma}

\begin{proof}
Fix $\g>\frac{1}{10^{4}}$.
It follows from \eqref{fbeBD} and the fact that $| I_{-}^{k'}| = \eta_{\be}^{-1} \be^{\frac 12}\leq 2\eta^{-1} \be^{\frac 12}$ that 
\begin{align}
\max_{k'\neq k} \be \int_{I_{-}^{k'}}|f_{\be}|^4 dx \les \eta^{3} \be^{-\frac 12}.
\end{align}
By reducing $\eta>0$ if necessary, it follows that 
\begin{align}
\text{LHS} \eqref{mu+E+} \leq \mu_{v_{\be}, \ld_{\be},+}\bigg(   \max_{k'\neq k} \be \int_{I^{k'}_{-}} |(u-v_{\be})|^4 dx  > \frac{1}{2}\g  x_1^2 \eta \be^{-\frac 12}   \bigg) .
\label{mu+E+2}
\end{align}
We claim that 
\begin{align}
 \max_{k'\neq k}\mu_{v_{\be},\ld_{\be},+}\bigg( \be \int_{I^{k'}_{-}}|(u-v_{\be})|^4 dx > \tfrac 12\g x_1^2 \eta \be^{-\frac 12}\bigg) \les  e^{-c \eta \be^{-\frac 12}}. 
 \label{mu+E+1}
\end{align}
Given \eqref{mu+E+1}, we conclude \eqref{mu+E+} by using \eqref{mu+E+2} and the union bound
\begin{align*}
\text{RHS} \eqref{mu+E+2} \leq \sum_{k'\neq k} \mu_{v_{\be},\ld_{\be},+}\bigg( \be \int_{I^{k'}_{-}}|(u-v_{\be})|^4 dx > \tfrac 12\g x_1^2 \eta \be^{-\frac 12}\bigg) \les \eta \be^{-\frac 12} e^{-c \eta \be^{-\frac 12}}  \les  e^{-\frac 12 c \eta \be^{-\frac 12}}.
\end{align*}
By Chebyshev's inequality, for $2\leq p<\infty$ to be chosen later and for fixed $k'\neq k$, the Wiener chaos estimate, Cauchy--Schwarz, \eqref{Greensbd}, and \eqref{KHs} imply
\begin{align}
\mu_{v_{\be},\ld_{\be},+} &\bigg( \be \int_{I^{k'}_{-}}|(u-v_{\be})|^4 dx > \tfrac{1}{2}\g x_1^2 \eta \be^{-\frac 12}\bigg)  \notag  \\
& \les \eta^{-p}\be^{\frac{3p}{2}} \E \bigg[ \bigg(  \int_{I^{k'}_{-}}|\wt{X}|^4 dx \bigg)^{p}\bigg] \notag \\
&\les p^{2p} \eta^{-p}\be^{\frac{3p}{2}} \E \bigg[ \bigg(  \int_{I^{k'}_{-}}|\wt{X}|^4 dx \bigg)^{2}\bigg]^{\frac{p}{2}}  \notag \\
& \les p^{2p}\eta^{-p}\be^{\frac{3p}{2}}  \bigg(  \int_{I^{k'}_{-}} \int_{I^{k'}_{-}} \E[ |\wt{X}(x)|^4 |\wt{X}(y)|^4  ] dx  dy\bigg)^{\frac p2} \notag \\
& \les p^{2p}\eta^{-p}\be^{\frac{3p}{2}}  \bigg(  \int_{I^{k'}_{-}} \int_{I^{k'}_{-}} \E[ |\wt{X}(x)|^8]^{\frac 12} \E[ |\wt{X}(y)|^8  ]^{\frac 12} dx  dy\bigg)^{\frac p2} \notag \\
& \les  p^{2p}\eta^{-p}\be^{\frac{3p}{2}}  \bigg(  \int_{I^{k'}_{-}} \mathfrak{R}^{11}_{\be,\vk_{\be}}(x,x)^{2}+\mathfrak{R}^{22}_{\be,\vk_{\be}}(x,x)^{2}  dx \bigg)^{p} \notag \\
& \les p^{2p} \eta^{-p}\be^{\frac{3p}{2}}\Big( |I_{-}^{k'}| \be^{-1} \Big)^{p} \notag  \\
& \les p^{2p}  \eta^{-2p}\be^{p}. \notag
\end{align}
This completes the proof of \eqref{mu+E+1} by optimising over $2\leq p <\infty$.
\end{proof}

\subsection{Removing the potential}

We perform some preliminary reductions and estimates in order to remove the potential terms from the radiation measure in \eqref{COVouter}, which will be crucial in Subsection~\ref{SEC:CDF} below.

To ease the notation, we define the Wick product
\begin{align}
\wick_{\be,\ld_{\be},k}(\wt{X})  = \int_{I_{+}^{k}} :\! \wt{X}_1 (x)^2 \! :  +:\! \wt{X}_2 (x)^2 \! : dx, 
\end{align} 
the ``Gaussian'' part,
\begin{align*}
\mathcal{D}_{\be,k} (\wt{X})=\mathcal{D}_{\be,k} [u_-, y_a,y_b](\wt{X})=e^{\ld_{\be}\wick_{\be,\ld_{\be},k}(\wt{X}) +2\ld_{\be}  \jb{\wt{X},f_{\be}} } \ind_{\{M(\cdot)\leq  m_{\be}^{K, u_-}\be^{-\frac 12}\} \cap E_{k}^{+}} (\wt{X}+f_{\be}),
\end{align*}
and the normalisation constant
\begin{align*}
&\mathcal{Z}_{\be, \ld_{\be},k}=\mathcal{Z}_{\be,\ld_{\be},k}[u_-, y_a,y_b]  := \int e^{\s \be \int_{I_{+}^{k}}| \wt{X}|^4 dx +4\s \be \int_{I_{+}^{k}} \textup{Re}( \wt{X} \cj{f_{\be}}) |\wt{X}|^2 dx} \mathcal{D}_{\be,k} (\wt{X})    d\mu_{v_{\be},\ld_{\be},+}(X).
\end{align*} 
We also define the event 
\begin{align}
\mathcal{P}_{\be,\eta,k}^{+} : =
 \bigg\{   \bigg|  4\s \be \int_{I_{+}^{k}} \text{Re}( \wt{X}\cj{f_{\be}}) |\wt{X}|^2 dx+\s \be \int_{I^{k}_{+}} |\wt{X}|^4 dx - \E_{  \mu_{v_{\be},\ld_{\be},+}}\bigg[ \s \be \int_{I^{k}_{+}}|\wt{X}|^4 dx \bigg]  \bigg| \leq \be^{\frac{1}{20}}   \bigg\}.
\end{align}
It follows from \eqref{P4prob} and \eqref{P3prob} (with $\dl\ll \be^{\frac{1}{20}}$) that 
\begin{align}
\mu_{v_{\be},\ld_{\be},+}\big( (\mathcal{P}_{\be,\eta,k}^{+})^{c} \big) \les e^{-c_0 \be^{-\frac{1}{10}}}. \label{Farprob}
\end{align}
Then, for any bounded, Lipschitz function $F$, we have
\begin{align}
&\text{RHS} \eqref{COVouter}   \notag  \\
& =\frac{1}{\mathcal{Z}_{\be, \ld_{\be},k}}  \int  \big[F(\wt{X}+f_{\be})-F(\wt{X})\big] e^{\s \be \int_{I_{+}^{k}}| \wt{X}|^4 dx +4\s \be \int_{I_{+}^{k}} \textup{Re}( \wt{X} \cj{f_{\be}}) |\wt{X}|^2 dx  } \mathcal{D}_{\be,k}(\wt{X})d\mu_{v_{\be},\ld_{\be},+}(X)  \notag   \\
& +\frac{1}{\mathcal{Z}_{\be, \ld_{\be}, k}}  \int F(\wt{X}) e^{\E[\s \be \int_{I_{+}^{k}}| \wt{X}|^4 dx]  } \mathcal{D}_{\be,k} (\wt{X}) d\mu_{v_{\be},\ld_{\be},+}(X)  \notag \\
&  +   \frac{1}{\mathcal{Z}_{\be, \ld_{\be},k}}  \int F(\wt{X})  \ind_{\mathcal{P}^{+}_{\be,\eta,k}}(\wt{X})
\bigg\{  
 e^{\s \be \int_{I_{+}^{k}} |\wt{X}|^4 dx+ 4\s \be \int_{I_{+}^{k}} \text{Re}( \wt{X}\cj{f_{\be}}) |\wt{X}|^2 dx }   \notag  \\
  & \hphantom{XXXXXXXXXXXXXXXXXXXX}- e^{ \E[\s \be \int_{I_{+}^{k}} |\wt{X}|^4 dx]    }\bigg\} 
 \mathcal{D}_{\be,k} (\wt{X}) d\mu_{v_{\be},\ld_{\be},+}(X)  \notag \\
&  -   \frac{1}{\mathcal{Z}_{\be, \ld_{\be},k}}  \int F(\wt{X}) e^{\E[\s \be \int_{I_{+}^{k}}| \wt{X}|^4 dx]  }  \ind_{(\mathcal{P}^{+}_{\be,\eta,k})^{c}}(\wt{X})
 \mathcal{D}_{\be,k} (\wt{X}) d\mu_{v_{\be},\ld_{\be},+}(X)  \notag \\
 &  + \frac{1}{\mathcal{Z}_{\be, \ld_{\be},k}}  \int F(\wt{X}) e^{ \s \be \int_{I_{+}^{k}}| \wt{X}|^4 dx + 4\s \be \int_{I_{+}^{k}} \text{Re}( \wt{X}\cj{f_{\be}}) |\wt{X}|^2 dx  }  \ind_{(\mathcal{P}^{+}_{\be,\eta,k})^{c}}(\wt{X})
 \mathcal{D}_{\be,k} (\wt{X}) d\mu_{v_{\be},\ld_{\be},+}(X) \notag  \\
 & =: \sum_{j=1}^{5} \vp_{\be,k,h}^{(j)}[F]. \label{vpdecomp}
\end{align}
The main term is $ \vp_{\be,k,h}^{(2)}[F]$, where we will show that 
$\{  \vp_{\be,k,h}^{(j)}[F]\}_{j=1,3,4,5}$ do not influence the limit as $\be\to0$.

We study the contributions from $\{  \vp_{\be,k,h}^{(j)}[F]\}_{j=3,4,5}$ in this section; the contribution of $\vp_{\be,k,h}^{(1)}[F]$ is estimated in \eqref{small1} below.

\medskip

\noi
$\bullet$ \textbf{Contribution from $ \vp_{\be,k,h}^{(3)}[F]$}

\medskip

\noi
We use the following elementary fact: $e^{x} - e^{y} = (x-y) e^{y} \int_{0}^{1} e^{t (x-y)}dt$
for any $x,y\in \R$.  Then, by the restriction to $\mathcal{P}_{\be,\eta,k}^{+}$ followed by using \eqref{COVouter}, we have 
\begin{align}
 |\vp_{\be,k,h}^{(3)}[F]| &\les \be^{\frac{1}{20}}  \frac{ \|F\|_{L^{\infty}}}{\mathcal{Z}_{\be, \ld_{\be},k}}  \int  e^{ \s \be \int_{I_{+}^{k}}| \wt{X}|^4 dx + 4\s \be \int_{I_{+}^{k}} \text{Re}( \wt{X}\cj{f_{\be}}) |\wt{X}|^2 dx  }  \ind_{\mathcal{P}^{+}_{\be,\eta,k}}(\wt{X})
 \mathcal{D}_{\be,k} (\wt{X}) d\mu_{v_{\be},\ld_{\be},+}(X)  \notag\\
 & \les \be^{\frac{1}{20}}  \|F\|_{L^{\infty}}\int_{\{  \V_{\be,k,h}>0\}}    1  \, d\rho_{\V_{\be,k,h}}[u_{-},y_a,y_b](u_{+}), \label{vp3F}
\end{align}
with implicit constant uniform in $(u_{-},y_a, y_b)\in \mathcal{G}_{\be,k}$.

\medskip

\noi
$\bullet$ \textbf{Contribution from $ \vp_{\be,k,h}^{(4)}[F]$ and $ \vp_{\be,k,h}^{(5)}[F]$}

\medskip

\noi
We first rewrite the mass cut-off event. Using \eqref{WickpowersX}, we have 
\begin{align*}
M(\wt{X}+f_{\be}) \leq m_{\be}^{K,u_-}\be^{-\frac 12}  
\end{align*}
is equivalent to
\begin{align}
\wick_{\be,\ld_{\be},k}(\wt{X})+ 2\jb{\wt{X},f_{\be}}  \leq \mathscr{M}_{\be}, \label{WickboundX}
\end{align}
where
\begin{align}
\mathscr{M}_{\be}= \mathscr{M}_{\be}[u_{-},y_a,y_b] := \be^{-\frac 12}\bigg[ m_{\be}^{K,u_{-}}-\be^{\frac 12}M(f_{\be}) - \be^{\frac 12}\int_{I_{+}^{k}} \tr  \mathfrak{R}_{\be,\vk_{\be}}(x,x)dx\bigg].   
\label{Mscrdef}
\end{align}
In view of the choice of $\ld_{\be}$ in \eqref{ldreason}, the definition \eqref{Mscrdef}, \eqref{Wickmass} (applied on $I_{+}^{k}$ with $\ld=\vk_{\be}$), \eqref{KHsL1}, and $|I_{+}^{k}| = 1-|I_{-}^{k}|=1-\eta_{\be}^{-1}\be^{\frac 12}$, we have
\begin{align}
\mathscr{M}_{\be} = \vk_{\be}^{-\frac 12}\be^{-\frac 12}|I_{-}^{k}| + O(1) = \vk_{\be}^{-\frac 12}\eta_{\be}^{-1} + O(1), \qquad \text{in particular} \qquad |\mathscr{M}_{\be}| \les \eta^{-1},
\label{Wickmass1}
\end{align}
uniformly in $(u_{-}, y_a,y_{b})$ and $\be$. In particular, \eqref{WickboundX}, \eqref{Wickmass1}, and \eqref{ldbepos} imply
\begin{align}
\mathcal{D}_{\be,k} (\wt{X}) \le e^{\ld_{\be}\mathscr{M}_{\be}} \ind_{\{M(\cdot)\leq  m_{\be}^{K, u_-}\be^{-\frac 12}\} \cap E_{k}^{+}} (\wt{X}+f_{\be}). \label{Dbekbd}
\end{align}
The deterministic factor $e^{\ld_{\be}\mathscr{M}_{\be}}\le e^{C\eta^{-1}}$ is bounded uniformly in $\be$ (but not in $\eta$), so we keep track of it below. Notice that it cancels in the ratios defining $\vp^{(j)}_{\be,k,h}[F]$.

Using \eqref{L4X}, \eqref{WickboundX}, \eqref{Dbekbd}, and \eqref{Farprob}, we have 
\begin{align}
  \bigg|\int F(\wt{X}) e^{\E[\s \be \int_{I_{+}^{k}}| \wt{X}|^4 dx]  }  &\ind_{(\mathcal{P}^{+}_{\be,\eta,k})^{c}}(\wt{X})
 \mathcal{D}_{\be,k} (\wt{X}) d\mu_{v_{\be},\ld_{\be},+}(X) \bigg| \notag  \\
 &\les e^{\ld_{\be}\mathscr{M}_{\be}}\|F\|_{L^{\infty}} \mu_{v_{\be},\ld_{\be},+}\big( (\mathcal{P}_{\be,\eta,k}^{+})^{c} \big)  \notag \\
 & \les e^{\ld_{\be}\mathscr{M}_{\be}} e^{-c_0 \be^{-\frac{1}{10}}}\|F\|_{L^{\infty}}. \label{phi4bd1}
\end{align}

To complete the bounds for $\vp^{(4)}_{\be,k,h}$ and $\vp^{(5)}_{\be,k,h}$, we need to  control the partition function $\mathcal{Z}_{\be,\ld_{\be},k}$.

\begin{proposition}\label{PROP:phi5}
By reducing $\eta_0$ if necessary, for all $0<\eta\ll \eta_0$ and $\be>0$ as in \eqref{params}, it holds that
\begin{align}
\int  e^{ 2 \s \be \big[ \int_{I_{+}^{k}}| \wt{X}|^4 dx + 4 \int_{I_{+}^{k}} \textup{Re}( \wt{X}\cj{f_{\be}}) |\wt{X}|^2 dx \big]  }  \ind_{\{M(\cdot)\leq  m_{\be}^{K, u_-}\be^{-\frac 12}\} \cap E_{k}^{+}} (\wt{X}+f_{\be}) d\mu_{v_{\be},\ld_{\be},+}(X) \les 1 \label{phi5bd}
\end{align}
uniformly in $\be$ and $(u_{-},y_a,y_b)\in \mathcal{G}_{\be,k}$ and $k$.
\end{proposition}

Assuming \eqref{phi5bd}, by \eqref{phi4bd1}, Cauchy--Schwarz, \eqref{Dbekbd}, and \eqref{Farprob}, we then conclude that
\begin{align}
| \vp_{\be,k,h}^{(4)}[F]|+| \vp_{\be,k,h}^{(5)}[F]| \les \mathcal{Z}_{\be,\ld_{\be},k}^{-1} e^{\ld_{\be}\mathscr{M}_{\be}} e^{-\frac 12 c_0 \be^{-\frac{1}{10}}} \|F\|_{L^{\infty}}.  \label{phi41}
\end{align}

We need to deal with the quartic and cubic terms in the exponential in \eqref{phi5bd} differently. For the cubic term, we only use the cut-off to the event $E_{k}^{+}$ and proceed with Gaussian estimates.
 For the quartic term we use the variational formula (Lemma~\ref{LEM:var3}) in the context of $L^2(I_{+}^{k})$ and the covariance operator $R(\be,1+2\ld_{\be})$. The key input that rescues this argument is the restriction to $E_{k}^{+}$ which allows us to use the improved Gagliardo--Nirenberg inequality (Lemma~\ref{LEM:GNimproved}). We recall elements of this setup here along with some preliminary results. 
 
 We define the centred Gaussian process
 \begin{align*}
Y(t) = R(\be,1+2\ld_{\be})^{\frac 12}B(t),
\end{align*}
where here $B(t)$ denotes a cylindrical Wiener process on $L^2(I_{+}^{k})\times L^2(I_{+}^{k})$, so that $Y(1)$ has the same law as $\wt{X}=X-v_{\be}$ under $\mu_{v_{\be},\ld_{\be},+}$, namely, the centred Gaussian measure with covariance operator $R(\be,1+2\ld_{\be})$.
 For the variational formula, the drifts are of the form
 \begin{align*}
I(\ta)(t)  = \int_{0}^{t} R(\be,1+2\ld_{\be})^{\frac 12}\ta(t')dt'.
\end{align*}
We will use the change-of-variables $V(t) = I(\ta)(t)$. 
 We use the shorthand $Y$ in place of $Y(1)$ and similarly for $V$. 
 We also use the notation $Y_{1}, Y_{2}$ to denote the real and imaginary components of $Y$, and similarly for $V$.
 
 Given $s\geq 0$, we define the $L^2$-based Dirichlet Sobolev spaces via
 \begin{align}
H^{s}_{\be,D}(I_{+}^{k}) = D( (1-\be \dx^{2})^{\frac s2}), \quad \| u\|_{H^{s}_{\be,D}(I_{+}^{k})} = \| (1-\be \dx^{2})^{\frac s2}u\|_{L^2(I_{+}^{k})}.
\end{align}
The $L^p$-Sobolev embeddings hold in this setting under the same conditions as in the periodic case.

\begin{lemma}
Let $2\leq p\leq \frac{2}{1-2s}$ when $0\leq s<\frac 12$, any finite $p$ when $s=\frac 12$, and $p= \infty$ when $s>\frac 12$. Then, 
\begin{align*}
\|u\|_{L^{p}(I_{+}^{k})}\les \|u\|_{H^{s}_{1,D}},
\end{align*}
where the implicit constant  is independent of $\be$ and $k$.
\end{lemma}

\begin{proof}
Write $I_{+}^{k}=(a,a+L)$ and $u=\sum_{n\geq 1}a_n\sin\big(\tfrac{n\pi}{L}(x-a)\big)$.
The odd extension $\wt u$ of $u$ about $x=a$ to the circle $\T_{2L}:=\R/2L\Z$ satisfies
\begin{align*}
\|\wt u\|_{H^{s}(\T_{2L})}^{2}=2\|u\|_{H^{s}_{1,D}(I_{+}^{k})}^{2} \qquad  \text{and} \qquad 
\|\wt u\|_{L^{p}(\T_{2L})}=2^{\frac1p}\|u\|_{L^{p}(I_{+}^{k})}.
\end{align*}
Moreover, setting $g(y):=\wt u(2Ly)$, $y\in\T$, we have
$\|\wt u\|_{L^{p}(\T_{2L})}=(2L)^{\frac1p}\|g\|_{L^{p}(\T)}$ and, since $2L\geq 1$,
$\|g\|_{H^{s}(\T)}\leq (2L)^{s-\frac12}\|\wt u\|_{H^{s}(\T_{2L})}$.
Hence, by the Sobolev inequality on $\T$ \cite{BeO},
\begin{align*}
\|u\|_{L^{p}(I_{+}^{k})}\leq 2^{\frac12-\frac1p}(2L)^{\frac1p+s-\frac12}C_{p,s}\|u\|_{H^{s}_{1,D}(I_{+}^{k})}
\leq 2^{s}C_{p,s}\|u\|_{H^{s}_{1,D}(I_{+}^{k})},
\end{align*}
where we used $\frac1p+s-\frac12\geq 0$ in the range above and $\frac12\leq L=|I_{+}^{k}|\leq 1$,
which holds under \eqref{params}. This completes the proof.
\end{proof}

\begin{lemma}  \label{LEM:DrI}
	
\textup{(i)} 
Let $1 \le p, r < \infty$.
Then, 
we have 
\begin{align}
\E 
\Bigg[ &
\Bigg(  \be^\frac 14\|Y\|_{L^r (I_{+}^{k})}
+ \max_{j=1,2}\be^\frac 12\|:\!Y_{j}^{2}\!:\|_{L^r(I_{+}^{k})}
+ \be^\frac 12\|:\!Y_{1}Y_{2}\!:\|_{L^r(I_{+}^{k})}
+\max_{j=1,2} \be^{\frac 34} \| :\! Y_{j}^3 \!: \|_{L^r(I_{+}^{k})}  \notag
\\
& 
+\max_{j\neq j'}
\be^\frac 34\| :\! Y_{j}^2 Y_{j'} \!:  \|_{L^r(I_{+}^{k})} +
  \be^\frac 34\bigg|\int_{I_{+}^{k}}|Y|^4dx  - \E_{\mu_{ v_{\be},\ld_{\be},+}}\bigg[ \int_{I_{+}^{k}}|Y|^4dx \bigg]  \bigg|\bigg)^p
\Bigg]
\leq C_{p, r} <\infty,
\label{P4I}
\end{align}

\noi
uniformly in small $\b > 0$. 	
\smallskip
	
\noi
\textup{(ii)} 
For any $\dr \in \Ha$ and $0\leq s\leq 1$, we have
\begin{align}
 \| V(1)\|_{H^{s}_{1,D}(I_{+}^{k})}^2 \les \be^{-s} \int_0^1 \|  \dot{V}(t') \|_{H^1_{\be,D}(I_{+}^{k})}^2dt',
\label{CMI}
\end{align}

\noi
where the implicit constant is independent of $0 < \be \le 1$.

\end{lemma}

\begin{proof}
The bound on the last term in \eqref{P4I} was established in the course of the proof of Proposition~\ref{PROP:L4LDP} (see \eqref{wick42} and the moment bounds following it). The bounds on the remaining terms follow as in the proof of \eqref{P4} in Lemma~\ref{LEM:Dr} (see \eqref{P41}), since, by \eqref{WickExp}, \eqref{Greensbd}, and \eqref{KHs}, each Wick product $:\!Y_{j}^{2}\!:$, $:\!Y_{1}Y_{2}\!:$, $:\!Y_{j}^{3}\!:$, $:\!Y_{j}^{2}Y_{j'}\!:$ of degree $m$ (and $Y_j$, with $m=1$) satisfies $\E\big[|{:\!\cdots\!:}(x)|^{2}\big]\les \be^{-\frac m2}$ uniformly in $x\in I_{+}^{k}$; we omit the details.
The bound \eqref{CMI} follows as in \eqref{CM} with the additional ingredient of \eqref{Lquadform}.
\end{proof}

Similarly to Lemma \ref{LEM:Dr1}, we use the following pathwise bounds.
We state them here for clarity, and we have omitted the proofs since they are identical to those in Lemma \ref{LEM:Dr1}.

\begin{lemma} \label{LEM:Dr1I}
Let $\dl > 0$.
There exist $c(\dl) > 0$ and $C> 0$ such that 
\begin{align}
\begin{split}
\bigg| \be \int_{I_{+}^{k}}  ZV dx  \bigg|
&\les  \|\be^{\frac 34}Z \|_{L^2}^2  
+ 
 \| \be^\frac 14 V \|_{ L^2}^2,  \quad Z\in \{  :\! Y_1^{3}\!:,  :\! Y_2^{3}\!:, :\! Y_1^{2}Y_2\!:, :\! Y_1 Y_2^{2}\!: \}  
\end{split}
\label{Y1I}\\
\bigg| \be \int_{I_{+}^{k}} Z V^2 dx \bigg|
&\le c(\dl) \| \be^{\frac 12} Z \|_{L^3}^3  
+ C \dl \Big(
\| \be^\frac 14 V \|_{ H^{\frac 12}_{1,D}}^2 + 
\|\be^\frac 14 V\|_{L^2}^4   \Big),   \quad Z\in \{  :\! Y_1^{2}\!:,  :\! Y_2^{2}\!:, :\! Y_1 Y_2\!: \}
\label{Y2I} \\
\begin{split}
 \be  \int_{I_{+}^{k}}  |Y V ^3|    dx
&\le c(\dl) \|\be^{\frac 14} Y \|_{L^7}^7
+ C\dl \Big( \| \be^\frac 14 V \|_{ H^{\frac 12}_{1,D}}^2 + 
\| \be^\frac 14 V \|_{L^2}^8   \Big), 
\end{split}
\label{Y3I}
\end{align}

\noi
uniformly in $\be > 0$.
\end{lemma}

\begin{proof}[Proof of Proposition~\ref{PROP:phi5}]
Using \eqref{fbeBD}, we have $\be \int_{I^{k'}_{-}}|f_{\be}|^4dx\les \eta^{4}\be^{-\frac 12}$ for $k'\neq k$ and $M(f_{\be})\les \eta^{2}\be^{-\frac 12}$. Hence, by Minkowski's inequality, for $\eta>0$ sufficiently small depending on $x_1$ and $K$, we have
\begin{align*}
\wt{X}+f_{\be}\in \big\{ M(\cdot)\leq m_{\be}^{K,u_{-}}\be^{-\frac 12}\big\} \cap E_{k}^{+}
\quad \LRA \quad
  \wt{X} \in \big\{ M(\cdot)\leq (m_{\be}^{K,u_{-}}+C\eta )\be^{-\frac 12}\big\} \cap E_{k}^{+} (\tfrac{1}{2}),
\end{align*}
where the event $E_{k}^+(\frac 12)$ is defined in \eqref{Ekg+}.
Using \eqref{expind} and Cauchy--Schwarz, \eqref{phi5bd} is then implied by the following two estimates:
\begin{align}
\int  e^{ 4\s \be \big( \int_{I_{+}^{k}}| \wt{X}|^4 dx \big)   \ind_{ \{  M(\cdot)\leq (m_{\be}^{K,u_{-}}+C\eta )\be^{-\frac 12}  \} \cap  E_{k}^{+} (\frac{1}{2}) }(\wt{X}) }  d\mu_{v_{\be},\ld_{\be},+}(X)& \les 1,  \label{phi5bd3} \\
\int  e^{ 16 \s \be \big( \int_{I_{+}^{k}}  \textup{Re}( \wt{X}\cj{f_{\be}}) |\wt{X}|^2 dx \big) }\ind_{   E_{k}^{+} (\frac{1}{2}) }(\wt{X})  d\mu_{v_{\be},\ld_{\be},+}(X)& \les 1,  \label{phi5bd4}
\end{align}
uniformly in $\be$ and $(u_{-},y_a,y_b,k)$.

To prove \eqref{phi5bd3}, we apply the variational formula (Lemma~\ref{LEM:var3}) in the setting of $L^2(I_{+}^{k})$ and the covariance operator $R(\be,1+2\ld_{\be})$ in \eqref{COVop}:
\begin{align}
 \log  \big[  \text{LHS} \eqref{phi5bd3}  \big]
= \sup_{\dr \in \mathbb H_a}
\E_{\PP}\bigg[ F(Y(1) +  I(\dr)(1)) - \frac{1}{2} \int_0^1 \| \dr(t) \|_{L^2_x}^2 dt \bigg], 
\label{P33}
\end{align}
where 
\begin{align*}
F(Y) : = 4 \s \be \bigg( \int_{I_{+}^{k}}| Y|^4 dx \bigg)  \ind_{ \{  M(\cdot)\leq (m_{\be}^{K,u_{-}}+C\eta )\be^{-\frac 12}  \} \cap E_{k}^{+} (\frac{1}{2}) }(Y).
\end{align*}

Using the change-of-variables $V=V(1) = I(\ta)(1)$, and \eqref{Lquadform}, we have 
\begin{align}
\text{RHS}\eqref{P33} \leq \sup_{\dr \in \mathbb H_a}
\E\bigg[ F(Y +  V) - \frac{1}{4} \int_{0}^{1}  \| \dot{V}(t)\|_{H^{1}_{\be,D}(I_{+}^{k})}^{2} dt \bigg] \label{P34}
\end{align}
where $Y=Y(1)$.

On the mass cut-off event,  since $m_{\be}^{K,u_{-}}\leq K$ uniformly in $u_{-}$ and $C\eta\leq K$, we have $\|\be^{\frac 14}(Y+V)\|_{L^2 (I_{+}^{k})}^2\leq m_{\be}^{K,u_{-}}+C\eta\leq 2K$, and hence
\begin{align}
\|\be^{\frac 14}V\|_{L^2 (I_{+}^{k})} \les K^{\frac 12} + \|\be^{\frac 14} Y\|_{L^2 (I_{+}^{k})}. \label{P3mass}
\end{align}

Let
\[
  B_k^+ = \big( E_k^+ (\tfrac{1}{100}) \big)^{c}.
\]
Then,
\begin{itemize}
  \item $\displaystyle \ind_{E_k^+(\frac 12)}(Y + V)\, \ind_{(B_k^+)^c}(Y) \le \ind_{ E_k^+(2)}(V)$;
  \item on $E_k^+(\frac 12)$, $\|Y + V\|_{L^4(I_{+}^{k})}^4 \lesssim \beta^{-2}$, since $I_{+}^{k}$ is covered by $O(\eta\be^{-\frac 12})$ of the intervals $I^{k'}_{-}$.
\end{itemize}
Hence
\begin{align*}
  F(Y + V)
  &\lesssim \beta \|Y + V\|_{L^4(I_{+}^{k})}^4\ind_{E_k^+(\frac 12)}(Y + V) \lesssim \beta^{-1},
\end{align*}
and therefore by \eqref{mu+E+1} (with $\g=\frac{1}{50}$) and the union bound, as in the proof of \eqref{mu+E+},
\begin{align*}
  \mathbb{E} \Big[ F(Y + V)\, \ind_{B_k^+}(Y) \Big]
  &\lesssim  \be^{-1}  \PP( Y\in B_{k}^{+}) \lesssim \exp\big(-c\eta \beta^{-\frac 12}\big)\, \beta^{-1}  \les 1.
\end{align*}
By these considerations, we see that 
\begin{align}
\text{RHS}\eqref{P34}&\leq \sup_{\dr \in \mathbb H_a}
\E\bigg[ F(Y +  V)\ind_{(B_k^{+})^{c}}(Y) - \frac{1}{4} \int_{0}^{1}  \| \dot{V}(t)\|_{H^{1}_{\be,D}(I_{+}^{k})}^{2} dt  \bigg]  + O(1)  \notag\\
& \leq \sup_{\dr \in \mathbb H_a}
\E\bigg[ \bigg(4\s \be \int_{I_{+}^{k}} |Y+V|^{4} dx \bigg) \ind_{\eqref{P3mass}}  \ind_{ E_k^+(2)}(V) - \frac{1}{4} \int_{0}^{1}  \| \dot{V}(t)\|_{H^{1}_{\be,D}(I_{+}^{k})}^{2} dt  \bigg]  + O(1). \label{phi5bd31}
\end{align}
It remains to control \eqref{phi5bd31}. Fix such a drift $V$.
As in \eqref{X4expand}, we have
\begin{align}
\begin{split}
\s& \be \int_{I_{+}^{k}} |Y +V|^4 dx  \\ 
& = \s \be \int_{I_{+}^{k}} |Y|^4  dx + 4\s \be\int_{I_{+}^{k}} \text{Re} \big( Y \cj{V} \big) |Y|^2 dx +\s \be \int_{I_{+}^{k}} | V|^4 dx\\
& \hphantom{XX} + 2\s \be \int_{I_{+}^{k}}  |Y|^2 |V|^2 dx + 4\s \be\int_{I_{+}^{k}} \text{Re} \big( Y \cj{V} \big)^2   dx  + 4\s \be\int_{I_{+}^{k}} \text{Re} \big( Y \cj{V} \big) |V|^2  dx   \\
& = :\sum_{j=1}^{6} \I_{j}(Y,V).
\end{split} 
\label{X4expand2}
\end{align}
We control the contribution to \eqref{phi5bd31} from each of these terms separately. 

For $\I_{1}(Y,V)$, we use \eqref{L4X} and \eqref{P4I}. For $\I_{2}(Y,V)$, we expand as in \eqref{cubicWick}, where the factors $f_{\be,\l}$ are replaced by $V_{\l}$, $\l=1,2$. We then use the estimate \eqref{Y1I} for the terms which involve third order Wiener chaoses.
The factors of $\be^{\frac 14}V$ in $H^{1/2}_{1,D}$ are controlled by using \eqref{CMI} while the $L^2$-norms of $\be^{\frac 14}V$ are controlled using \eqref{P3mass}.
For the first order terms in \eqref{cubicWick}, we end up with the same estimate by using \eqref{Greensbd} and Cauchy's inequality. 
For $\I_{4}(Y,V)$ and $\I_{5}(Y,V)$, we use \eqref{WickpowersX} and \eqref{WickpowersA} (for the cross term $Y_1 Y_2 V_1V_2$ appearing in $\I_{5}(Y,V)$), and then estimate with \eqref{Y2I}. For  $\I_{6}(Y,V)$, we control using \eqref{Y3I}.  None of these estimates make use of the restriction  $V\in E_{k}^{+}(2)$. 

It remains to control $\I_{3}(Y,V)$, for which we do need the restriction $V\in E_{k}^{+}(2)$. Since $|I^{k'}_{-}| = \eta_{\be}^{-1}\be^{\frac 12}\geq \eta^{-1}\be^{\frac 12}$, every interval $I\subseteq I_{+}^{k}$ with $|I|\leq \eta^{-1}\be^{\frac 12}$ is contained in the union of at most two of the intervals $I^{k'}_{-}$, $k'\neq k$; hence $V\in E_{k}^{+}(2)$ implies $\be\int_{I}|V|^4dx\leq 4x_1^2\eta\be^{-\frac 12}$ for all such $I$. Therefore, Lemma~\ref{LEM:GNimproved}, applied with $\eta$ replaced by $\eta':=8\max(1,x_1^2)\,\eta$, gives
\begin{align*}
4|\I_{3}(Y,V)| \ind_{\eqref{P3mass}}  \ind_{ E_k^+(2)}(V)
&= \bigg(4\s \be \int_{I_{+}^{k}}|V|^{4} dx  \bigg)  \ind_{\eqref{P3mass}}  \ind_{ E_k^+(2)}(V)
 \les \eta^{\frac 12} \|V\|_{H^{1}_{\be,D}(I_{+}^{k})}^{2},
\end{align*}
where the implicit constant depends only on $\s$ and $x_1$. 
The contribution from this entire term can then be absorbed by the drift factor in \eqref{phi5bd31} for any $\eta>0$ sufficiently small.
As $V$ was arbitrary, this completes the proof of \eqref{phi5bd3}.

We now prove \eqref{phi5bd4}. On the event $E_k^{+}(\frac{1}{2})$, we have
\begin{align}
\max_{k'\neq k}\| \wt{X}\|_{L^{4}(I_{-}^{k'})} \les \eta^{\frac 14} \be^{-\frac 38}. \label{phi5bd41}
\end{align}
Using that $\bigcup_{k'\neq k} I_{-}^{k'} = I_{+}^{k}$, up to endpoints, and that, for $x\in I_{-}^{k'}$ with $k'\neq k$, $d(x,\partial I_{+}^{k})\geq (|k-k'|-1)_{+}\,\eta_{\be}^{-1}\be^{\frac 12}$ (with $|k-k'|$ understood cyclically), along with \eqref{fbeBD}, interpolation, and \eqref{phi5bd41},  it then follows that
\begin{align*}
\bigg| \be \int_{I_{+}^{k}} \text{Re}( \wt{X} \cj{f_{\be}}) |\wt{X}|^2 dx \bigg| 
&\les \be \int_{I_{+}^{k}} |f_{\be}| |\wt{X}|^{3} dx  \\
& \les \eta \be^{\frac 12} \int_{I_{+}^{k}} e^{-\be^{-\frac 12} d(x,\partial I_{+}^{k})}  |\wt{X}(x)|^3 dx \\
& \les \eta \be^{\frac 12} \sum_{k' =1}^{k_{\max}} e^{-c\frac{(|k-k'|-1)_{+}}{\eta}} \int_{I_{-}^{k'}} |\wt{X}(x)|^3 dx \\
&\les \eta \be^{\frac 12} \sum_{k' =1}^{k_{\max}} e^{-c\frac{(|k-k'|-1)_{+}}{\eta}} \|\wt{X}\|_{L^{4}(I_{-}^{k'})} \|\wt{X}\|_{L^{\frac{8}{3}}(I_{-}^{k'})}^2  \\
& \les \eta^{\frac 54} \be^{\frac 18} \sum_{k'=1}^{k_{\max}}e^{-c\frac{(|k-k'|-1)_{+}}{\eta}}\|\wt{X}\|_{L^{\frac{8}{3}}(I_{-}^{k'})}^2 .
\end{align*}
Now, for any $2\leq p<\infty$, using Minkowski's inequality, \eqref{Gaussian24}, \eqref{Greensbd}, \eqref{KHs}, and \eqref{etabeta2}, we have
\begin{align*}
\bigg\| \ind_{E_{k}^{+}(\frac{1}{2})}(\wt{X})  \be \int_{I_{+}^{k}} \text{Re}( \wt{X} \cj{f_{\be}}) |\wt{X}|^2 dx  \bigg\|_{L^{p}(d\mu_{v_{\be},\ld_{\be},+})}
 & \les \eta^{\frac 54}\be^{\frac 18} \bigg\| \sum_{k'=1}^{k_{\max}}e^{-c\frac{(|k-k'|-1)_{+}}{\eta}}\|\wt{X}\|_{L^{\frac{8}{3}}(I_{-}^{k'})}^2  \bigg\|_{L^{p}(d\mu_{v_{\be},\ld_{\be},+})} \\
 & \les \eta^{\frac 54}\be^{\frac 18} \sum_{k'=1 }^{k_{\max}} e^{-c\frac{(|k-k'|-1)_{+}}{\eta}} 
 \Big\|   \|\wt{X}\|_{L^{\frac{8}{3}}(I_{-}^{k'})}  \Big\|^{2}_{L^{2p}(d\mu_{v_{\be},\ld_{\be},+})}  \\
 &\les \eta^{\frac 54}\be^{\frac 18} \max_{k'=1,\ldots, k_{\max}}\Big\|   \|\wt{X}(x)\|_{L^{2p}(d\mu_{v_{\be},\ld_{\be},+})}   \Big\|_{L^{\frac{8}{3}}(I_{-}^{k'})}^{2} \\
 &\les p\eta^{\frac 54}\be^{\frac 18}  \max_{k'=1,\ldots, k_{\max}}\Big\|   \|\wt{X}(x)\|_{L^{2}(d\mu_{v_{\be},\ld_{\be},+})}   \Big\|_{L^{\frac{8}{3}}(I_{-}^{k'})}^{2} \\
 & \les  p\eta^{\frac 54}\be^{\frac 18}  \cdot \be^{-\frac 12}\cdot  |I_{-}^{k_{\max}}|^{\frac 34} \\
 &\les p \eta^{\frac 12},
\end{align*}
uniformly in $\be$. Then, by expanding the exponential in a Taylor series, we have
\begin{align*}
\int  & e^{ 16 \s \be \big( \int_{I_{+}^{k}}  \textup{Re}( \wt{X}\cj{f_{\be}}) |\wt{X}|^2 dx \big) }\ind_{   E_{k}^{+} (\frac{1}{2}) }(\wt{X})   d\mu_{v_{\be},\ld_{\be},+}(X) \\
& \leq \sum_{m=0}^{\infty} \frac{(16 \s)^{m}}{m!}\bigg\| \ind_{E_{k}^{+}(\frac{1}{2})}(\wt{X})  \be \int_{I_{+}^{k}} \text{Re}( \wt{X} \cj{f_{\be}}) |\wt{X}|^2 dx  \bigg\|_{L^{m}(d\mu_{v_{\be},\ld_{\be},+})}^{m} \\
&\leq  \sum_{m=0}^{\infty} \frac{(16 \s)^{m}}{m!} (C\eta^{\frac 12}m)^{m} \\
& \leq  \sum_{m=0}^{\infty}  (C\s \eta^{\frac 12})^{m}  <\infty,
\end{align*}
uniformly in $\be$ as soon as $\eta>0$ is small enough. This proves \eqref{phi5bd4} and then completes the proof of the proposition.
\end{proof}

\begin{proposition}
It holds that
\begin{align}
\begin{split}
&\mathcal{Z}_{\be,\ld_{\be},k}  \\
&=(1+O(\be^{\frac{1}{20}}))   e^{\E[\s \be \int_{I_{+}^{k}}| \wt{X}|^4 dx]  }  \int 
e^{\ld_{\be} \big[ \wick_{\be,\ld_{\be},k}(\wt{X}) +2  \jb{\wt{X},f_{\be}}\big] } \ind_{\{M(\cdot)\leq  m_{\be}^{K, u_-}\be^{-\frac 12}\} } (\wt{X}+f_{\be})d\mu_{v_{\be},\ld_{\be},+}(X)
\\  &\hphantom{XXX}+  O\big(e^{\ld_{\be}\mathscr{M}_{\be}}e^{-\frac 12 c_0 \be^{-\frac{1}{10}}}\big),
\end{split} \label{Zphibd}
\end{align}
uniformly in $\be$ and $(u_{-},y_a,y_b)\in \mathcal{G}_{\be,k}$ and $k$.
\end{proposition}

\begin{proof}
Mimicking our decomposition of $\vp_{\be,k,h}[0,\phi_+]$, we write 
\begin{align*}
&\mathcal{Z}_{\be,\ld_{\be},k}  - e^{\E[\s \be \int_{I_{+}^{k}}| \wt{X}|^4 dx]  } \int e^{\ld_{\be}\wick_{\be,\ld_{\be},k}(\wt{X}) +2\ld_{\be}  \jb{\wt{X},f_{\be}} } \ind_{\{M(\cdot)\leq  m_{\be}^{K, u_-}\be^{-\frac 12}\} } (\wt{X}+f_{\be})d\mu_{v_{\be},\ld_{\be},+}(X)    \\ 
 &  = \int \bigg(  e^{ \s \be \int_{I_{+}^{k}}| \wt{X}|^4 dx + 4\s \be \int_{I_{+}^{k}} \text{Re}( \wt{X}\cj{f_{\be}}) |\wt{X}|^2 dx  }    - e^{\E[\s \be \int_{I_{+}^{k}}| \wt{X}|^4 dx]  }  \bigg)  \ind_{(\mathcal{P}^{+}_{\be,\eta,k})^c}\mathcal{D}_{\be,k} (\wt{X}) d\mu_{v_{\be},\ld_{\be},+}(X)  \\
 & \hphantom{XX}  + \int \bigg(  e^{ \s \be \int_{I_{+}^{k}}| \wt{X}|^4 dx + 4\s \be \int_{I_{+}^{k}} \text{Re}( \wt{X}\cj{f_{\be}}) |\wt{X}|^2 dx  }    - e^{\E[\s \be \int_{I_{+}^{k}}| \wt{X}|^4 dx]  }  \bigg)  \ind_{\mathcal{P}^{+}_{\be,\eta,k}}\mathcal{D}_{\be,k} (\wt{X}) d\mu_{v_{\be},\ld_{\be},+}(X) \\ 
 & \hphantom{XX} - e^{\E[\s \be \int_{I_{+}^{k}}| \wt{X}|^4 dx]  } \int e^{\ld_{\be}\wick_{\be,\ld_{\be},k}(\wt{X}) +2\ld_{\be}  \jb{\wt{X},f_{\be}} } \ind_{\{M(\cdot)\leq  m_{\be}^{K, u_-}\be^{-\frac 12}\}  \cap (E_{k}^{+})^{c}} (\wt{X}+f_{\be})d\mu_{v_{\be},\ld_{\be},+}(X)
 \\
 &  = \I_1 + \I_{2} +\I_{3}.
\end{align*}

First,  it follows from \eqref{WickboundX}, \eqref{Wickmass1}, \eqref{L4X}, and \eqref{mu+E+} that 
\begin{align*}
|\I_{3}| \les e^{\ld_{\be}\mathscr{M}_{\be}} e^{-c\eta \be^{-\frac 12}}.
\end{align*}
Next, we have 
\begin{align*}
| \I_{2}| \les \be^{\frac{1}{20}} e^{\E[\s \be \int_{I_{+}^{k}}| \wt{X}|^4 dx]  }  \int 
e^{\ld_{\be} \big[ \wick_{\be,\ld_{\be},k}(\wt{X}) +2  \jb{\wt{X},f_{\be}}\big] } \ind_{\{M(\cdot)\leq  m_{\be}^{K, u_-}\be^{-\frac 12}\} } (\wt{X}+f_{\be})d\mu_{v_{\be},\ld_{\be},+}(X).
\end{align*}
For $\I_1$, using \eqref{Farprob}, Cauchy--Schwarz, and \eqref{phi5bd}, we have 
\begin{align*}
&|\I_{1}| \les \int  e^{ \s \be \int_{I_{+}^{k}}| \wt{X}|^4 dx + 4\s \be \int_{I_{+}^{k}} \text{Re}( \wt{X}\cj{f_{\be}}) |\wt{X}|^2 dx  } \ind_{(\mathcal{P}^{+}_{\be,\eta,k})^c}  \mathcal{D}_{\be,k} (\wt{X}) d\mu_{v_{\be},\ld_{\be},+}(X)   \\
& \hphantom{XXXXXXX}+ e^{\ld_{\be}\mathscr{M}_{\be}}\mu_{v_{\be},\ld_{\be},+}( (\mathcal{P}^{+}_{\be,\eta,k})^c) \\
& \les e^{\ld_{\be}\mathscr{M}_{\be}} \int  e^{ \s \be \int_{I_{+}^{k}}| \wt{X}|^4 dx + 4\s \be \int_{I_{+}^{k}} \text{Re}( \wt{X}\cj{f_{\be}}) |\wt{X}|^2 dx  }  \ind_{(\mathcal{P}^{+}_{\be,\eta,k})^c}\ind_{\{M(\cdot)\leq  m_{\be}^{K, u_-}\be^{-\frac 12}\} \cap E_{k}^{+}} (\wt{X}+f_{\be}) d\mu_{v_{\be},\ld_{\be},+}(X)  \\
& \hphantom{XXXXXXX}+ e^{\ld_{\be}\mathscr{M}_{\be}}e^{-c_0 \be^{-\frac{1}{10}}} \\
& \les  e^{\ld_{\be}\mathscr{M}_{\be}} e^{-\frac 12 c_0 \be^{-\frac{1}{10}}} \bigg( 1+ \bigg(\int  e^{ 2\s \be \int_{I_{+}^{k}}| \wt{X}|^4 dx + 8\s \be \int_{I_{+}^{k}} \text{Re}( \wt{X}\cj{f_{\be}}) |\wt{X}|^2 dx  } \\
&   \hphantom{XXXXXXXXXXXXXXXX}\times \ind_{\{M(\cdot)\leq  m_{\be}^{K, u_-}\be^{-\frac 12}\} \cap E_{k}^{+}} (\wt{X}+f_{\be}) d\mu_{v_{\be},\ld_{\be},+}(X)  \bigg)^{\frac 12} \bigg) \\
& \les  e^{\ld_{\be}\mathscr{M}_{\be}} e^{-\frac 12 c_0 \be^{-\frac{1}{10}}} .
\end{align*}
This completes the proof of \eqref{Zphibd}.
\end{proof}

In order to further study $\mathcal{Z}_{\be,\ld_{\be},k}$ and also the main contribution $\vp^{(2)}_{\be,k,h}[F]$ in the next subsection, we will apply the fourth-moment theorem (Proposition~\ref{PROP:3thm}) to the vector 
\begin{align}
\vec{B}_{\be}(\wt{X}) : = (B_{1,\be}(\wt{X}), B_{2,\be}(\wt{X})) = \big( \jb{\wt{X}, \phi}, \ld_{\be}\be^{\frac 14} \wick_{\be,\ld_{\be},k}(\wt{X})+ 2\ld_{\be}\jb{\wt{X}, \be^{\frac 14}f_{\be}}\big).  \label{Bvector}
\end{align}	
We prepare for this by making the following computations, which will be used to verify the assumptions of Proposition~\ref{PROP:3thm}.

\begin{lemma} \label{LEM:3thmcov}
It holds that
\begin{align}
\E[ B_{1,\be}(\wt{X})^{2}] & =\vk_{\be}^{-1}\|\phi\|_{L^{2}(\T)}^{2}  + O( \eta^{2} \|\phi\|_{H^{2}(\T)}^{2}), \label{3thm1}  \\
|\E[ B_{1,\be}(\wt{X})B_{2,\be}(\wt{X})] |& \les \be^{\frac 14} \|\phi\|_{L^{\infty}(\T)},  \label{3thm2}  \\
\E[ B_{2,\be}(\wt{X})^{2}] & =  \ld_{\be}^{2} \vk_{\be}^{-\frac 32} +O(\eta^2+\eta^{-2}\be^{\frac 12}) , \label{3thm3} \\
\E[ \Pi_{2}(B_{2,\be}(\wt{X}))^{2}] &=   \ld_{\be}^{2} \vk_{\be}^{-\frac 32} +O(\eta^{2}\be^{\frac 14}+\eta^{-2}\be^{\frac 12}),  \label{3thm4} \\
\E[ \Pi_{2}(B_{2,\be}(\wt{X}))^{4}]& = 3 \big( \ld_{\be}^{2} \vk_{\be}^{-\frac 32}\big)^{2}+O(\eta^2 \be^{\frac 14}+\eta^{-2}\be^{\frac 12}),\label{3thm5}
\end{align}
where the implicit constants only depend on $\be$ through $\vk_{\be}$ and are uniform in  $(u_{-},y_a,y_b)\in \mathcal{G}_{\be,k}$ and $k$.
\end{lemma}
\begin{proof}
We begin with the simpler second moments. 

Let $(\phi_1, \phi_2): =(\Re \phi, \Im \phi) $. By Cauchy--Schwarz, \eqref{HSkernels}, and \eqref{ldbepos}, we have
\begin{align*}
\E[  B_{1,\be}(\wt{X})^{2} ] & = \jb{\phi_1 , R^{11}(\be,1+2\ld_{\be}) \phi_1} 
+ 2 \jb{\phi_1 , R^{12}(\be,1+2\ld_{\be}) \phi_2} +  \jb{\phi_2 , R^{22}(\be,1+2\ld_{\be}) \phi_2} \\
& =  \jb{\phi_1 , R_{0}(\be,1+2\ld_{\be}) \phi_1} 
+  \jb{\phi_2 , R_{0}(\be,1+2\ld_{\be}) \phi_2}   +  O( \eta^{2} \|\phi\|_{L^{2}(\T)}^{2})\\
&  = \vk_{\be}^{-1}\|\phi\|_{L^{2}(I_{+}^{k})}^{2}  +  O( \eta^{2}\|\phi\|_{H^{2}(\T)}^{2}) \\
&  = \vk_{\be}^{-1}\|\phi\|_{L^{2}(\T)}^{2}  + O( \eta^{2}\|\phi\|_{H^{2}(\T)}^{2}).
\end{align*}
  This establishes \eqref{3thm1}.

For \eqref{3thm2}, we use \eqref{ld1small}, \eqref{Greensbd}, \eqref{fbeBD}, and  \eqref{RL1L1},
\begin{align*}
\E[ B_{1,\be}(\wt{X})B_{2,\be}(\wt{X})]&  =  2\ld_{\be} \E\big[  \jb{\wt{X},\phi} \jb{\wt{X}, \be^{\frac 14}f_{\be}}\big] \\
& = 2\ld_{\be} \be^{\frac 14} \sum_{i,j=1}^{2}\jb{\phi_i , R^{ij}(\be,1+2\ld_{\be})f_{\be,j}}  \\  
& \les\be^{\frac 14} \|\phi\|_{L^{\infty}} \| R(\be,1+2\ld_{\be})\|_{L^1\to L^1} \|f_{\be}\|_{L^1}\\
& \les \be^{\frac 14} \|\phi\|_{L^{\infty}}. 
\end{align*}
This proves \eqref{3thm2}. 

We move on to \eqref{3thm3}, for which we have 
\begin{align*}
\E[ B_{2,\be}(\wt{X})^{2}]& =  \ld_{\be}^{2}\be^{\frac 12} \E[ \wick_{\be,\ld_{\be},k}(\wt{X})^{2}] + 4\ld_{\be}^{2}\be^{\frac 12} \E[ \jb{\wt{X},f_{\be}}^{2}].  
\end{align*}
For the latter term, we use \eqref{S<1bd} and \eqref{fbeBD} to obtain
\begin{align*}
\E[ \jb{\wt{X},f_{\be}}^{2}]  =  \jb{f_{\be}, R(\be,1+2\ld_{\be})f_{\be}}  \le  \|R(\be,1+2\ld_{\be})\|_{L^{2}\to L^2} \|f_{\be}\|_{L^{2}(I_{+}^{k})}^{2}  = O( \eta^{2}\be^{-\frac 12} ). 
\end{align*}
We move on to the quadratic Wick power term.  
We will heavily use the following consequence of \eqref{Greensbd} and \eqref{HSkernels}:
\begin{align}
\begin{split}
\max_{j=1,2}\bigg| &\iint_{I_{+}^{k}\times I_{+}^{k}}   \mathfrak{R}^{jj}_{\be,\vk_{\be}}(x,y)^2 -   \mathfrak{C}_{\be,\vk_{\be}}(x,y)^2  dxdy    \bigg|  \\
& \les  \| \mathfrak{R}_{\be,\vk_{\be}}-\mathfrak{C}_{\be,\vk_{\be}} \Id \|_{L^{2}_{x,y}} \Big(  \| \mathfrak{C}_{\be,\vk_{\be}}\|_{L^2_{x,y}}+ \| \mathfrak{R}_{\be,\vk_{\be}}-\mathfrak{C}_{\be,\vk_{\be}} \Id \|_{L^{2}_{x,y}}  \Big) \les \eta^{2}\be^{-\frac 14}.
\end{split} \label{3thm6}
\end{align}

By Wick's theorem and \eqref{HSkernels} and \eqref{3thm6}, we have 
\begin{align*}
 \E[ \wick_{\be,\ld_{\be},k}(\wt{X})^{2}]   &= 2 \iint_{I_{+}^{k}\times I_{+}^{k}}  \mathfrak{R}^{11}_{\be,\vk_{\be}}(x,y)^2+  \mathfrak{R}^{22}_{\be,\vk_{\be}}(x,y)^2+2 \mathfrak{R}^{12}_{\be,\vk_{\be}}(x,y)^2 dx dy \\
 &  =4 \iint_{I_{+}^{k}\times I_{+}^{k}} \mathfrak{C}_{\be,\vk_{\be}}(x,y)^{2}dx dy +O(\eta^{2} \be^{-\frac 14}).
\end{align*} 
To simplify this further, we use \eqref{Greens1}, which shows that, up to exponentially small errors, 
$$\mathfrak{C}_{\be,\vk_{\be}}(x,y)=\tfrac 12 \vk_{\be}^{-\frac 12}\be^{-\frac 12}e^{-\vk_{\be}^{\frac 12}\be^{-\frac 12}|x-y|}\big(1+O(e^{-2\vk_{\be}^{\frac 12}\be^{-\frac 12}d(x,\partial I_{+}^{k})}+e^{-2\vk_{\be}^{\frac 12}\be^{-\frac 12}d(y,\partial I_{+}^{k})})\big),$$ and find
\begin{align}
 & \iint_{I_{+}^{k}\times I_{+}^{k}} \mathfrak{C}_{\be,\vk_{\be}}(x,y)^{2}dx dy \notag \\
 &  = \tfrac 14 \vk_{\be}^{-1} \be^{-1} \iint_{I_{+}^{k}\times I_{+}^{k}} e^{-2\vk_{\be}^{\frac 12}\be^{-\frac 12}|x-y|} +e^{-2\vk_{\be}^{\frac 12}\be^{-\frac 12}(1-|x-y|)} dxdy + O( \vk_{\be}^{-2})\notag \\
 &= \tfrac 14 \vk_{\be}^{-1} \be^{-1} \iint_{\T \times \T} e^{-2\vk_{\be}^{\frac 12}\be^{-\frac 12}|x-y|} +e^{-2\vk_{\be}^{\frac 12}\be^{-\frac 12}(1-|x-y|)} dxdy  + O( \vk_{\be}^{-1}\eta^{-2}) \notag \\
 & = \tfrac 14 \vk_{\be}^{-\frac 32} \be^{-\frac 12} + O( \vk_{\be}^{-1}\eta^{-2}). \label{3thm7}
\end{align}
Hence $\E[ \wick_{\be,\ld_{\be},k}(\wt{X})^{2}] = \vk_{\be}^{-\frac 32}\be^{-\frac 12}+O(\eta^{2}\be^{-\frac 14}+\eta^{-2})$. Since $\Pi_{2}(B_{2,\be}(\wt{X}))=\ld_{\be}\be^{\frac 14}\wick_{\be,\ld_{\be},k}(\wt{X})$, this proves \eqref{3thm4} and, together with the bound on $\E[ \jb{\wt{X},f_{\be}}^{2}]$, also \eqref{3thm3}.

Finally, we consider \eqref{3thm5}. For shorthand, we define $W_{j}(x) = :\! \wt{X}_{j}(x)^{2}\!:$, $j=1,2$, and $W:=W_{1}+W_{2}$, so that 
\begin{align*}
\wick_{\be,\ld_{\be},k}(\wt{X}) = \int_{I_{+}^{k}} W_{1}(x) +W_{2}(x)dx.
\end{align*}
We also set 
\begin{align}
A_{ij} = \mathfrak{R}_{\be,\vk_{\be}}^{11}(x_i , x_j), \quad B_{ij} =  \mathfrak{R}_{\be,\vk_{\be}}^{22}(x_i , x_j), \quad D_{ij} = \mathfrak{R}_{\be,\vk_{\be}}^{12}(x_i , x_j). 
\label{ABD}
\end{align}
For $\al =(\al_1,\ldots, \al_{4})\in \{1,2\}^{4}$, we set $C_{ij}^{\al}= \mathfrak{R}^{\al_i \al_j}_{\be,\vk_{\be}}(x_i,x_j)$. 
Given a symmetric $4\times 4$ matrix $C=(C_{ij})$, we set 
\begin{align}
\begin{split}
\mathscr P(C) =& 4( C_{12}^{2} C_{34}^{2} + C_{13}^{2}C_{24}^{2} + C_{14}^{2}C_{23}^{2}) \\
& + 16 ( C_{12}C_{23}C_{34}C_{14}+C_{12}C_{24}C_{34}C_{13}+ C_{13}C_{23}C_{24}C_{14}) \\
& =: \mathscr P^{(1)}(C) + \mathscr P^{(2)}(C).
\end{split} \label{PhiC}
\end{align}
Then, Wick's theorem gives
\begin{align*}
\E\bigg[ \prod_{j=1}^{4}W(x_j)\bigg] = \sum_{\al\in \{1,2\}^{4}}\E\bigg[ \prod_{j=1}^{4}W_{\al_{j}}(x_j)\bigg] = \sum_{\al\in \{1,2\}^{4}}\mathscr P(C^{\al}).
\end{align*}
We now separate out those terms which involve an even number of $W_1$ and/or $W_2$. 
Given a subset $S\subset \{1,2,3,4\}$, we define
\begin{align*}
E(S) = \E\bigg[   \prod_{i\in S}W_{1}(x_i) \prod_{j\notin S}W_{2}(x_j)  \bigg] , 
\end{align*}
and 
\begin{align*}
E_{\text{even}} = \mathscr P( A) +\mathscr P(B) + \sum_{|S|=2} E(S), \quad E_{\text{odd}} =  \sum_{|S|=1} E(S)+\sum_{|S|=3} E(S) 
\end{align*}
so that 
\begin{align*}
\E\bigg[ \prod_{j=1}^{4}W(x_j)\bigg]  = E_{\text{even}}+ E_{\text{odd}}.
\end{align*}
In particular, 
\begin{align}
\begin{split}
\sum_{|S|=2}E(S) &=\sum_{\{ i,j\}} 4\big( A_{ij}^{2} B_{k\l}^{2}+D_{ik}^{2} D_{j\l}^{2} + D_{i\l}^{2} D_{jk}^{2}\big) \\
&\hphantom{XXXXX}   + \sum_{\{ i,j\}} 16 \big(A_{ij}B_{k\l}D_{jk}D_{i\l}+ A_{ij}B_{k\l}D_{j\l}D_{ik} + D_{ik}D_{jk}D_{j\l}D_{i\l}\big) \\
& = \sum_{\{ i,j\}} 4 A_{ij}^{2} B_{k\l}^{2} +\sum_{\{ i,j\}} 4\big( D_{ik}^{2} D_{j\l}^{2} + D_{i\l}^{2} D_{jk}^{2}\big) \\
& \hphantom{XX} + \sum_{\{ i,j\}} 16 \big(A_{ij}B_{k\l}D_{jk}D_{i\l}+ A_{ij}B_{k\l}D_{j\l}D_{ik} + D_{ik}D_{jk}D_{j\l}D_{i\l}\big) \\
& = : E_{\text{even}}^{(1)} +  E_{\text{even}}^{(2)}+ E_{\text{even}}^{(3)},
\end{split}\label{Eeven}
\end{align}
where we note that there are six terms in the summation over $\{i,j\}$ and once $\{i,j\}$ are fixed, this determines uniquely $\{k,\l\}$.

We then have 
\begin{align*}
\E[ \Pi_{2}(B_{2,\be}(\wt{X}))^{4} ]
& = \ld_{\be}^{4} \be \iiiint_{ (I_{+}^{k})^{4}} \E\bigg[ \prod_{j=1}^{4}W(x_j)\bigg]  dx_1 dx_2 dx_3 dx_4 \\
& =  \ld_{\be}^{4} \be \iiiint_{ (I_{+}^{k})^{4}} \big( \mathscr P^{(1)}(A) + \mathscr P^{(1)}(B) +E_{\text{even}}^{(1)}   \big) dx_1 dx_2 dx_3 dx_4 \\
& \hphantom{XX} +  \ld_{\be}^{4} \be \iiiint_{ (I_{+}^{k})^{4}} \big(  \mathscr P^{(2)}(A) + \mathscr P^{(2)}(B) + E_{\text{even}}^{(2)}+E_{\text{even}}^{(3)} +E_{\text{odd}}  \big) dx_1 dx_2 dx_3 dx_4  \\
& = : \I_{1} + \I_{2}.
\end{align*}

Recalling \eqref{ABD}, \eqref{PhiC}, and \eqref{Eeven}, and using \eqref{3thm6} and \eqref{3thm7}, we have 
\begin{align*}
\I_{1}  & = \ld_{\be}^{4} \be \bigg\{  12 \bigg( \iint_{  (I_{+}^{k})^{2}} \mathfrak{R}^{11}_{\be,\vk_{\be}}(x,y)^{2} dxdy \bigg)^{2}+12 \bigg( \iint_{  (I_{+}^{k})^{2}} \mathfrak{R}^{22}_{\be,\vk_{\be}}(x,y)^{2} dxdy \bigg)^{2}  \\
& \hphantom{XXXXX} +24 \bigg( \iint_{  (I_{+}^{k})^{2}} \mathfrak{R}^{11}_{\be,\vk_{\be}}(x,y)^{2} dxdy \bigg)\bigg( \iint_{  (I_{+}^{k})^{2}} \mathfrak{R}^{22}_{\be,\vk_{\be}}(x,y)^{2} dxdy \bigg) \bigg\} \\
&  = \ld_{\be}^{4} \be \big\{ 48 (\tfrac 14 \vk_{\be}^{-\frac 32}\be^{-\frac 12})^{2} + O(\eta^{2} \be^{-\frac 34}+\eta^{-2}\be^{-\frac 12})\big\} \\
& = 3 \ld_{\be}^{4} \vk_{\be}^{-3}+ O( \eta^{2}\be^{\frac 14}+\eta^{-2}\be^{\frac 12}).
\end{align*}
It remains to estimate $\I_{2}$. Without loss of generality, we only need to consider the contributions from $\mathscr P^{(2)}(A)$, $E_{\text{even}}^{(2)}$, $E_{\text{even}}^{(3)}$, and $E_{\text{odd}}$. 
These remaining terms are composed of two types. The first is that of the pairings which are of the form
\begin{align*}
\be \bigg( \iint_{(I_{+}^k)^{2}} \mathfrak{R}_{\be,\vk_{\be}}^{12}(x,y)^2 dx dy \bigg)  \bigg( \iint_{(I_{+}^k)^{2}} \mathfrak{R}_{\be,\vk_{\be}}^{jj}(x,y)^2 dx dy \bigg) 
\end{align*}
for $j=1,2$, or 
\begin{align*}
\be \bigg( \iint_{(I_{+}^k)^{2}} \mathfrak{R}_{\be,\vk_{\be}}^{12}(x,y)^2 dx dy \bigg)^{2}.
\end{align*}
Using \eqref{HSkernels}, \eqref{Greensbd}, and \eqref{3thm6}, these terms are bounded by $O(\eta^4 \be^{\frac 12})$.  The second type consists of the cycles
\begin{align}
\be \iiiint_{ (I_{+}^{k})^{4}}  \mathfrak{K}_{1}(x_1,x_2) \mathfrak{K}_{2}(x_2,x_3) \mathfrak{K}_{3}(x_3,x_4) \mathfrak{K}_{4}(x_4,x_1) dx_1 dx_2 dx_3 dx_4  \label{cycleterms}
\end{align}
where (i) $\mathfrak{K}_{j}= \mathfrak{C}_{\be,\vk_{\be}}$ for all $j=1,2,3,4$, or
(ii) at least one kernel $\mathfrak{K}_{j}$ is either $\mathfrak{R}^{11}_{\be,\vk_{\be}}-\mathfrak{C}_{\be,\vk_{\be}}$, $\mathfrak{R}^{22}_{\be,\vk_{\be}}-\mathfrak{C}_{\be,\vk_{\be}}$, or $\mathfrak{R}^{12}_{\be,\vk_{\be}}$.
Consider first case (i). Using the representation
\begin{align*}
\mathfrak{C}_{\be,\vk_{\be}}(x,y) = \int_{0}^{\infty}  p_{ t}(\vk_{\be};x,y)dt,
\end{align*}
where $  p_{t}(\vk_{\be}, x,y)$ is the kernel of the heat semi-group $e^{-t(\vk_{\be}-\be\dx^2)}$, we have 
\begin{align*}
\be &\iiiint_{ (I_{+}^{k})^{4}}  \mathfrak{C}_{\be,\vk_{\be}}(x_1,x_2) \mathfrak{C}_{\be,\vk_{\be}}(x_2,x_3) \mathfrak{C}_{\be,\vk_{\be}}(x_3,x_4) \mathfrak{C}_{\be,\vk_{\be}}(x_4,x_1) dx_1 dx_2 dx_3 dx_4  \\
& = \be \iiiint_{(\R_{+})^4}  \iiiint_{ (I_{+}^{k})^{4}}p_{ t_1}(\vk_{\be} ; x_1,x_2) p_{ t_2}(\vk_{\be};x_2,x_3) p_{ t_3}(\vk_{\be} ; x_3,x_4) p_{ t_4}(\vk_{\be} ; x_4,x_1) d\vec{x} d\vec{t} \\
& =  \be \iiiint_{(\R_{+})^4}  \int_{I_{+}^{k}} p_{t_1+t_2+t_3+t_4} (\vk_{\be}; x_1,x_1)dx_1 dt_1 dt_2 dt_3 dt_4 \\
& \les \be^{\frac 12} \iiiint_{(\R_{+})^4} \frac{1}{ (t_1+t_2+t_3+t_4)^{\frac 12}} e^{-(t_1+t_2+t_3+t_4)\vk_{\be}} dt_1 dt_2 dt_3 dt_4 \\
& \les \be^{\frac 12} \bigg( \int_{0}^{\infty} e^{-s\vk_{\be}}ds \bigg)^{3} \bigg( \int_{0}^{\infty} s^{-\frac 12} e^{-s\vk_{\be}}ds \bigg) \\
& \les \be^{\frac 12},
\end{align*} 
 where in the second equality we used the semi-group property:
 \begin{align*}
\int_{I_+^{k}} p_{t_1}(x,y) p_{t_2}(y,z) dy = p_{t_1+t_2}(x,z)
\end{align*}
for $t_1, t_2>0$ and in the first inequality we used that $p_{t}(0; x,y) \leq (4\pi \be t)^{-\frac 12}e^{-|x-y|^2/(4\be t)}$.
Consider now case (ii). Without loss of generality, assume that $\mathfrak{K}_{1}$ is of the previous form. Then, by Cauchy--Schwarz, \eqref{HSkernels} and \eqref{Greensbd}, we have 
\begin{align*}
\eqref{cycleterms}& \leq \be \bigg( \iiiint_{ (I_{+}^{k})^{4}}  \mathfrak{K}_{1}(x_1,x_2)^2   \mathfrak{K}_{3}(x_3,x_4)^2 d\vec{x} \bigg)^{\frac 12} \bigg( \iiiint_{ (I_{+}^{k})^{4}}  \mathfrak{K}_{2}(x_2,x_3)^2   \mathfrak{K}_{4}(x_4,x_1)^2 d\vec{x} \bigg)^{\frac 12}  \\
& = \be \prod_{j=1}^{4} \| \mathfrak{K}_{j}\|_{L^{2}_{x,y}} \les \eta^{2} \be^{\frac 14},
\end{align*}
where the above bound follows from considering the worst case that the remaining three kernels are the free kernels $\mathfrak{C}_{\be,\vk_{\be}}$.
This completes the proof of \eqref{3thm5}.
\end{proof}

\subsection{Convergence of the characteristic function}\label{SEC:CDF}
In this subsection, we collect our estimates and show Theorem \ref{THM:CFconv}, by taking the limit of the expression \eqref{vpkh} as $\beta \to 0$. 

We start by focusing on the inner integral 
$$\int F_{\phi_{+}}(u_+) \ind_{E_{k}^{+}}(u_+) \ind_{M_{\be,K}}(u_- \oplus u_+)   d\rho_{\V_{\be,k,h}}[u_-,y_a,y_b](u_+),$$
and showing that, as $\eta\to 0$ (with $\be\le \be(\eta,\kk,\eps)$), this converges uniformly (in the parameters $u_-, y_a,y_b$, $k$, and $h$) to the quantity 
$$ e^{-\frac{(K-x_1(\s,K))^2}{2}\|\phi\|_{L^2(\T)}^2}.$$
More precisely, we have the following.

\begin{proposition}\label{PROP:unifconv}
    Let $\eta > 0$, $\mathcal{G}_{\be,k}$ be as in \eqref{yaybu-}, and let $\kappa_0(\eta), \be(\eta,\kk,\eps), \eps_0(\kappa,\eta)$ be as in \eqref{params}. Define the quantity 
    \begin{equation}
    \begin{multlined}
        \omega(\eta) := \sup_{\substack{0<\kk<\kk_0(\eta),\ 0<\eps<\eps_0(\kk,\eta), \\ \be \le \be(\eta,\kk,\eps), \\
        k \in \{1, \dotsc, k_{\max{}}\},\\
        h \in \{1, \dotsc, h_{\max{}}\}, \\
        (u_-, y_a,y_b) \in \mathcal{G}_{\be,k}}} \bigg| \int \Big(F_{\phi_{+}}(u_+) - e^{-\frac{(K-x_1(\s,K))^2}{2}\|\phi\|_{L^2(\T)}^2}\Big) \vspace{-25pt}\\
        \hphantom{XXXXXXXXXXXXXX}\times \ind_{E_{k}^{+}}(u_+) \ind_{M_{\be,K}}(u_- \oplus u_+)   d\rho_{\V_{\be,k,h}}[u_-,y_a,y_b](u_+)\bigg|.\vspace{10pt}
    \end{multlined} 
    \end{equation}
    Then, 
    $$ \omega(\eta) \to 0 \text{ as } \eta \to 0.$$
\end{proposition}
\begin{proof}
    Suppose by contradiction that the conclusion does not hold. Let $\eta_n$ be a sequence such that $\eta_n \to 0$, and 
    $$ \lim_{n \to \infty} \omega(\eta_n) =: 2\mathfrak{a} > 0.$$
    Then, there exist sequences $\kk_n\in(0,\kk_0(\eta_n))$, $\eps_n\to 0$ with $\eps_n<\eps_0(\kk_n,\eta_n)$, $\be_n \le \be(\eta_n,\kk_n,\eps_n) \to 0$, $k_n\in \{1, \dotsc, k_{\max}\}$, $h_n\in \{1, \dotsc, h_{\max}\}$, and $(u_{-,n}, y_{a,n},y_{b,n})\in \mathcal{G}_{\be_n,k_n}$
    such that for every $n \in \N$,
    \begin{align}
        \begin{split}
             \bigg| \int  \Big(F_{\phi_{+}}(u_+) -& e^{-\frac{(K-x_1(\s,K))^2}{2}\|\phi\|_{L^2(\T)}^2} \Big)\vspace{-25pt} \ind_{E_{k}^{+}}(u_+) \\
             & \times \ind_{M_{\be,K}}(u_{-,n} \oplus u_+)   d\rho_{\V_{\be,k,h}}[u_{-,n},y_{a,n},y_{b,n}](u_+) \bigg| \ge \mathfrak{a}. 
        \end{split}\label{charcontraquant}
    \end{align}
    In what follows, we show that \eqref{charcontraquant} leads to a contradiction. Abusing notation, we remove the subscripts $n$ in the rest of the proof.
    
To the left-hand side of \eqref{charcontraquant}, we apply \eqref{COVlinear} and Proposition~\ref{PROP:COV} with the test function
\begin{align}
F(u_+) := F_{\phi_{+}}(u_+) - e^{-\frac{(K-x_1(\s,K))^2}{2}\|\phi\|_{L^2(\T)}^2} \label{Ftest}
\end{align}
to obtain the right-hand side of \eqref{COVouter}. We then further decompose as in \eqref{vpdecomp} so that we find
\begin{align}
\text{LHS} \eqref{charcontraquant} =\bigg|\sum_{j=1}^{5} \vp^{(j)}_{\be, k,h}[F]\bigg|. \label{smalldecomp}
\end{align}
As $\|f_{\be}\|_{L^1}\les \eta$ and $\rho_{\V_{\be,k,h}}[u_-, y_a,y_b]$ is a probability measure, we have
\begin{align}
 |\vp^{(1)}_{\be, k,h}[F]| \leq |\jb{f_{\be},\phi}|  \les \eta \|\phi\|_{L^{\infty}}. \label{small1}
\end{align}
Next, as in \eqref{vp3F}, we have 
\begin{align}
 |\vp^{(3)}_{\be, k,h}[F]| \les \be^{\frac{1}{20}}. \label{small2}
\end{align}
To proceed further, we will apply the fourth-moment theorem (Proposition~\ref{PROP:3thm}) to the vector $\vec{B}_{\be}$ in \eqref{Bvector}. 
In view of \eqref{lambdav}, \eqref{ld1small}, \eqref{vkbe}, and \eqref{Wickmass1}, we have 
\begin{align}
\big| \vk_{\be}^{-1} - (K-x_1)^2\big| + |\ld_{\be}-\ld^{0}| \les \eta, \qquad |\mathscr{M}_{\be}| \les \eta^{-1}. \label{limitsldvk}
\end{align}
Therefore, along the given sequence, we have $\vk_{\be}^{-1}\to \vk_{0}^{-1}:=(K-x_1)^2$, $\ld_{\be}\to \ld^0$, and $\be^{\frac 14}\mathscr{M}_{\be}\to 0$ (since $\be\les \eta^{6}$ by \eqref{params}). It then follows from Lemma~\ref{LEM:3thmcov} and Proposition~\ref{PROP:3thm}, that, by passing to a subsequence in $(\eta_n)$, for all $n$ sufficiently large, the random vector $(B_{1,\be},B_{2,\be})$ admits a density $q_{\be}(x,y)$ on $\R^2$ such that 
\begin{align}
 \| q_{\be} - q_{0}\|_{L^{\infty}(\R^2)} + \| q_{\be} - q_{0}\|_{W^{1,1}(\R^2)} < 2^{-n}, \label{densityconv}
\end{align}
where 
\begin{align}
q_{0}(x,y) :=q_0^{(1)}(x) q_0^{(2)}(y):= \frac{1}{\sqrt{2\pi a_{11}}}e^{-\frac{x^2}{2 a_{11}}} \frac{1}{\sqrt{2\pi a_{22}}}e^{-\frac{y^2}{2 a_{22}}} ,
\label{q0density}
\end{align}
where $a_{11}: = \vk^{-1}_0 \|\phi\|_{L^2}^{2}$ and $a_{22} : = (\ld^0)^{2} \vk_{0}^{-\frac 32}$.

Using the density $q_{\be}$, we will  first compute the asymptotics of the partition function $\mathcal{Z}_{\be,\ld_{\be},k}$. We first record a tail bound: for $g\in W^{1,1}(\R^2)$ and a.e.\ $y\in \R$, we have $\int_{\R}|g(x,y)|dx\leq \|\partial_y g\|_{L^1(\R^2)}$. Hence, by \eqref{densityconv}, for any $R>0$ and a.e.\ $y\in\R$,
\begin{align}
\int_{|x|>R}q_{\be}(x,y)dx \leq \int_{|x|>R}q_{0}(x,y)dx + 2^{-n} \les e^{-\frac{R^2}{2a_{11}}}+2^{-n}. \label{qtail}
\end{align}
Recalling \eqref{Zphibd} and \eqref{WickboundX}, we have
\begin{align}
&e^{-\E[\s \be \int_{I_+^{k}}|\wt{X}|^{4}dx]} \mathcal{Z}_{\be,\ld_{\be},k} \notag \\
& =  (1+O(\be^{\frac{1}{20}}))   \int
e^{ \be^{-\frac 14}B_{2,\be}(\wt{X}) } \ind_{\{ B_{2,\be}(\wt{X}) \leq \be^{\frac 14} \ld_{\be}\mathscr{M}_{\be}  \} } (\wt{X})d\mu_{v_{\be},\ld_{\be},+}(X)+  O\big(e^{\ld_{\be}\mathscr{M}_{\be}}e^{-\frac 12 c_0 \be^{-\frac{1}{10}}}\big) \notag\\
 & =(1+O(\be^{\frac{1}{20}}))   \int
e^{ \be^{-\frac 14}B_{2,\be}(\wt{X}) } \ind_{\{ B_{2,\be}(\wt{X}) \leq \be^{\frac 14} \ld_{\be}\mathscr{M}_{\be}  \}  \cap \{ |B_{1,\be}(\wt{X})| \leq 2^{\frac{n}{2}}\}} (\wt{X})d\mu_{v_{\be},\ld_{\be},+}(X) \notag \\
&\hphantom{XX} 
+  O\big(e^{\ld_{\be}\mathscr{M}_{\be}}e^{-\frac 12 c_0 \be^{-\frac{1}{10}}}\big) \notag \\
&  \hphantom{XX} +(1+O(\be^{\frac{1}{20}}))   \int
e^{ \be^{-\frac 14}B_{2,\be}(\wt{X}) } \ind_{\{ B_{2,\be}(\wt{X}) \leq \be^{\frac 14} \ld_{\be}\mathscr{M}_{\be}  \}  \cap \{ |B_{1,\be}(\wt{X})| >2^{\frac{n}{2}}\}} (\wt{X})d\mu_{v_{\be},\ld_{\be},+}(X) \notag\\
& = (1+O(\be^{\frac{1}{20}}))   \iint_{\R^2}
e^{ \be^{-\frac 14}y } \ind_{\{y\leq \be^{\frac 14} \ld_{\be}\mathscr{M}_{\be}  \}  \cap \{ |x| \leq 2^{\frac{n}{2}}\}} (x,y) q_{\be}(x,y) dx dy
+  O\big(e^{\ld_{\be}\mathscr{M}_{\be}}e^{-\frac 12 c_0 \be^{-\frac{1}{10}}}\big)  \notag\\
& \hphantom{XX} + O\big( \be^{\frac 14} e^{\ld_{\be}\mathscr{M}_{\be}} (e^{-c(a_{11})2^{n}}+2^{-n})\big) \notag   \\
& = (1+O(\be^{\frac{1}{20}}))   \iint_{\R^2}
e^{ \be^{-\frac 14}y } \ind_{\{y\leq \be^{\frac 14} \ld_{\be}\mathscr{M}_{\be}  \}  \cap \{ |x| \leq 2^{\frac{n}{2}}\}} (x,y) q_{\be}(x,y) dx dy
+  o(\be^{\frac 14}e^{\ld_{\be}\mathscr{M}_{\be}}), \label{Zasymp0}
\end{align}
where, for the term restricted to $\{ |B_{1,\be}(\wt{X})|>2^{\frac n2}\}$, we used \eqref{qtail} and $\int_{\R} e^{ \be^{-\frac 14}y } \ind_{\{y\leq \be^{\frac 14} \ld_{\be}\mathscr{M}_{\be}  \}}dy=\be^{\frac 14}e^{\ld_{\be}\mathscr{M}_{\be}}$.
We study the integral term in \eqref{Zasymp0} further. First, by \eqref{densityconv}, we have
\begin{align*}
 & \bigg|\iint_{\R^2}   e^{ \be^{-\frac 14}y } \ind_{\{y\leq \be^{\frac 14} \ld_{\be}\mathscr{M}_{\be}  \}  \cap \{ |x| \leq 2^{\frac{n}{2}}\}} (x,y) \big[ q_{\be}(x,y) -q_0(x,y)\big] dx dy \bigg| \\
 & \leq 2^{\frac{n}{2}+1}  \|q_{\be}-q_0\|_{L^{\infty}} \int_{\R} e^{ \be^{-\frac 14}y } \ind_{\{y\leq \be^{\frac 14} \ld_{\be}\mathscr{M}_{\be}  \} }dy \\
 & \leq 2\be^{\frac 14}2^{-\frac{n}{2}} e^{\ld_{\be}\mathscr{M}_{\be}} .
\end{align*}
Next, since $q_0^{(2)}$ is smooth and even, $q_0^{(2)}(\be^{\frac 14}s)=q_0^{(2)}(0)+O(\be^{\frac 12}s^2)$, and thus
\begin{align*}
&\iint_{\R^2}   e^{ \be^{-\frac 14}y } \ind_{\{y\leq \be^{\frac 14} \ld_{\be}\mathscr{M}_{\be}  \}  \cap \{ |x| \leq 2^{\frac{n}{2}}\}} (x,y) q_0(x,y) dx dy \\
& =  \bigg( \int_{\R}  e^{ \be^{-\frac 14}y } \ind_{\{y\leq \be^{\frac 14} \ld_{\be}\mathscr{M}_{\be}  \}} q_0^{(2)}(y)dy \bigg) \bigg( \int_{|x|\leq 2^{\frac{n}{2}}} q_0^{(1)}(x)dx \bigg) \\
& = \tfrac{\be^{\frac 14}}{\sqrt{2\pi a_{22}}} e^{\ld_{\be}\mathscr{M}_{\be}} \Big( 1+O\big(\be^{\frac 12}(1+\mathscr{M}_{\be}^{2})\big) +O( e^{-c(a_{11})2^{n}})\Big).
\end{align*}
We thus conclude, using also $\be^{\frac 12}\mathscr{M}_{\be}^{2}\les \be^{\frac 12}\eta^{-2}\to 0$ by \eqref{limitsldvk}, that
\begin{align}
\mathcal{Z}_{\be,\ld_{\be},k}
 = \be^{\frac 14} e^{\E[\s \be \int_{I_+^{k}}|\wt{X}|^{4}dx]} e^{\ld_{\be}\mathscr{M}_{\be}} \Big( \tfrac{1}{\sqrt{2\pi a_{22}}}  +o(1) \Big).
 \label{Zasymp}
\end{align}
Inserting this into \eqref{phi41} and using \eqref{L4X}, we see that 
\begin{align}
| \vp_{\be,k,h}^{(4)}[F]|+| \vp_{\be,k,h}^{(5)}[F]| \les  \be^{-\frac 14}  e^{-\frac 12 c_0 \be^{-\frac{1}{10}}} \|F\|_{L^{\infty}} \les e^{-c_0' \be^{-\frac{1}{10}}}.  \label{small45}
\end{align}
It remains to consider the term $\vp_{\be,k,h}^{(2)}[F]$, for which, using \eqref{Zasymp}, we have
\begin{align*}
&\vp_{\be,k,h}^{(2)}[F] = \mathcal{Z}_{\be,\ld_{\be},k}^{-1} e^{\E[\s \be \int_{I_+^{k}}|\wt{X}|^{4}dx]} \int  F(B_{1,\be}(\wt{X}))
e^{ \be^{-\frac 14}B_{2,\be}(\wt{X}) } \ind_{\{ B_{2,\be}(\wt{X}) \leq  \be^{\frac 14} \ld_{\be}\mathscr{M}_{\be}  \} } (\wt{X})d\mu_{v_{\be},\ld_{\be},+}(X) \\
& \hphantom{XXXXXXXXX} + O\big(\be^{-\frac 14}e^{-c\eta\be^{-\frac 12}}\big) \\
& =  \mathcal{Z}_{\be,\ld_{\be},k}^{-1} e^{\E[\s \be \int_{I_+^{k}}|\wt{X}|^{4}dx]} \int  F(B_{1,\be}(\wt{X}))
e^{ \be^{-\frac 14}B_{2,\be}(\wt{X}) }  \\
&\hphantom{XXXXXXXXXXXXXXXX} \times  \ind_{\{ B_{2,\be}(\wt{X}) \leq  \be^{\frac 14} \ld_{\be}\mathscr{M}_{\be}  \} \cap\{ |B_{1,\be}(\wt{X})| \leq 2^{\frac{n}{2}}\} } (\wt{X})d\mu_{v_{\be},\ld_{\be},+}(X) \\
& \hphantom{XX} + O( e^{-c(a_{11})2^{n}}+2^{-n}+\be^{-\frac 14}e^{-c\eta\be^{-\frac 12}}) \\
& = \mathcal{Z}_{\be,\ld_{\be},k}^{-1} e^{\E[\s \be \int_{I_+^{k}}|\wt{X}|^{4}dx]} \iint_{\R^2}  F(x)
e^{ \be^{-\frac 14}y } \ind_{\{ y \leq  \be^{\frac 14} \ld_{\be}\mathscr{M}_{\be}  \} \cap\{ |x| \leq 2^{\frac{n}{2}}\} } (x,y) q_{\be}(x,y) dx dy\\
&  \hphantom{XX}+ O( e^{-c(a_{11})2^{n}}+2^{-n}+\be^{-\frac 14}e^{-c\eta\be^{-\frac 12}}) ,
\end{align*}
where the error terms follow from $\|F\|_{L^{\infty}}\les 1$, \eqref{qtail}, and \eqref{Zasymp}. 
Again, we pause and study the integral term more closely. First, we have
\begin{align}
\bigg|\iint_{\R^2}  F(x)
&e^{ \be^{-\frac 14}y } \ind_{\{ y \leq  \be^{\frac 14} \ld_{\be}\mathscr{M}_{\be}  \} \cap\{ |x| \leq 2^{\frac{n}{2}}\} } (x,y) \big[ q_{\be}(x,y)-q_0(x,y)\big] dx dy \bigg| \notag \\
& \les 2^{\frac{n}{2}} \|q_{\be}-q_0\|_{L^{\infty}}   \int_{\R}  
e^{ \be^{-\frac 14}y } \ind_{\{ y \leq  \be^{\frac 14} \ld_{\be}\mathscr{M}_{\be}  \}  } dy \notag \\
& \les 2^{-\frac{n}{2}} \be^{\frac 14}e^{\ld_{\be}\mathscr{M}_{\be}}.  \label{small21}
\end{align}

Next, in view of \eqref{Ftest} and \eqref{q0density}, we see that 
\begin{align*}
\int_{\R} F(x) q_0^{(1)}(x)dx = 0,
\end{align*}
and hence
\begin{align}
\iint_{\R^2}  & F(x)
e^{ \be^{-\frac 14}y } \ind_{\{ y \leq  \be^{\frac 14} \ld_{\be}\mathscr{M}_{\be}  \} \cap\{ |x| \leq 2^{\frac{n}{2}}\} } (x,y) q_0(x,y) dx dy \notag  \\
& = -\iint_{\R^2}  F(x)
e^{ \be^{-\frac 14}y } \ind_{\{ y \leq  \be^{\frac 14} \ld_{\be}\mathscr{M}_{\be}  \} \cap\{ |x| > 2^{\frac{n}{2}}\} } (x,y) q_0(x,y) dx dy \notag \\
&  =O(\be^{\frac 14}e^{\ld_{\be}\mathscr{M}_{\be}}e^{-c(a_{11})2^{n}}). \label{small22}
\end{align}
Combining \eqref{small21} and \eqref{small22} with \eqref{Zasymp} and \eqref{L4X}, we find
\begin{align}
| \vp^{(2)}_{\be,k,h}[F]| = O(2^{-\frac{n}{2}}+\be^{-\frac 14}e^{-c\eta\be^{-\frac 12}}). \label{smallvp2}
\end{align}

Now, we combine \eqref{smalldecomp}, \eqref{small1}, \eqref{small2}, \eqref{small45}, and \eqref{smallvp2}, and, since $\be^{-\frac 14}e^{-c\eta\be^{-\frac 12}}\les \be^{\frac{1}{20}}$ by \eqref{params}, we obtain
\begin{align}
\text{LHS} \eqref{charcontraquant} \les \eta \|\phi\|_{L^{\infty}}+\be^{\frac{1}{20}} +2^{-\frac{n}{2}}. \label{charcontraquant1}
\end{align}
By sending $n\to \infty$ (with $\eta_{n},\be_{n} \to 0$), we see that \eqref{charcontraquant1} contradicts \eqref{charcontraquant}. This completes the proof.
\end{proof}

Finally, we prove Theorem~\ref{THM:CFconv}.

\begin{proof}[Proof of Theorem~\ref{THM:CFconv}]
From Proposition~\ref{PROP:unifconv} and the fact that $\rho_{\V_{\be,k,h}}, \nu_{-,\be,k,h}[y_a,y_b]$, and $\nu_{\partial, \be,k,h}$ are probability measures, we have 
\begin{align}
\bigg| \vp_{\be,k,h}[0,\phi_{+}] - e^{-\frac{(K-x_1(\s,K))^2}{2}\|\phi\|_{L^2(\T)}^2}\bigg| \leq \o(\eta).
\end{align}
Then, returning to \eqref{CF2} (recall also \eqref{CF1}) and using \eqref{ProbE}, \eqref{ProbEkh}, and \eqref{ProbEkh2}, we have
\begin{align}
\begin{split}
\sum_{k=1}^{k_{\max}}&\sum_{h=1}^{h_{\max}} \rho_{\be,\s,K}(E_{k,h}) \vp_{\be,k,h}[\phi_-, \phi_{+}]  \\
& =   e^{-\frac{(K-x_1(\s,K))^2}{2}\|\phi\|_{L^2(\T)}^2}\sum_{k=1}^{k_{\max}}\sum_{h=1}^{h_{\max}}  \frac{\eta}{2\pi} \frac{1}{ \eta_{\be}\be^{-\frac 12} }  e^{i \text{Re} (e^{ih\eta}\cj{\phi(y_{k,\be})}   )( \int_{\R} Q_{1,x_1,\frac 12}dx)}    \\
 & \hphantom{XXX} +O(\eta^{\frac 12}+\kk_0(\eta)^{\frac 12}+\be^{-\frac 12}e^{-\frac 12 (G_{\M}(\s,K)+I_{\M}(K))\be^{-\frac 12}}) \\
 & \hphantom{XXX} + O\big(  (\eta^{-\frac 32} \be^{\frac 12}+\eta^{\frac 12})\|\phi\|_{W^{1,\infty}}\big) +O(\o(\eta)).
 \end{split} \label{CF22}
\end{align}  
Notice that the double summation on the right-hand side of \eqref{CF22} is a Riemann sum for
\begin{align*}
\frac{1}{2\pi}\int_{0}^{2\pi}\int_{\T} \exp\bigg( i\,\textup{Re}\big(e^{i\ta}\cj{\phi(y)}\big)\int_{\R} Q_{1,x_1,\frac 12}dx \bigg)dy\, d\ta,
\end{align*}
since the rectangles $R^{k,h}_{-}$ have normalised measure $\frac{\eta}{2\pi}\eta_{\be}^{-1}\be^{\frac 12}$ and $\phi$ is continuous.
Therefore, taking $\be\to 0$, followed by $\eta\to 0$, proves \eqref{CFlimit}.
This completes the proof of Theorem~\ref{THM:CFconv}.
\end{proof}

\begin{proof}[Proof of Theorem~\ref{INTRO:THM:main}\,(ii)]
This is an immediate consequence of Theorem~\ref{THM:CFconv}, together with the equivalence of weak convergence and convergence of the characteristic functions provided by L\'evy's continuity theorem on the space of distributions \cite{Fernique67, Meyer66}.
\end{proof}

\end{document}